\documentclass[10pt,a4paper,reqno,oneside]{amsart}
\usepackage[margin=18mm,footskip=9mm]{geometry}
\usepackage{unicode-math}
\usepackage{booktabs}
\usepackage{xcolor}
\usepackage[font=small,labelfont=bf,labelsep=period]{caption}
\usepackage{tikz}
\usetikzlibrary{arrows.meta}
\usepackage[hidelinks,bookmarksnumbered,bookmarksdepth=2]{hyperref}

\newif\ifshowchanges
\showchangesfalse
\newcommand{\msrevisioncolor}{\ifshowchanges\color{blue}\fi}

\hypersetup{
  pdftitle={Optimal Rates of Distributional Approximation for Maximum Score Estimators and Choice of Maximizers},
  pdfauthor={Masaaki Imaizumi and Hirofumi Ota},
  pdfsubject={Maximum score estimation},
  pdfkeywords={Maximum score estimation, cube-root asymptotics, Berry--Esseen bounds, selection rules}
}

\allowdisplaybreaks[2]
\AtBeginDocument{\lefthyphenmin=3\relax\righthyphenmin=3\relax\hyphenpenalty=200\relax}
\numberwithin{equation}{section}
\AddToHook{cmd/thebibliography/after}{\raggedright}

\theoremstyle{plain}
\newtheorem{theorem}{Theorem}[section]
\newtheorem{lemma}[theorem]{Lemma}
\newtheorem{proposition}[theorem]{Proposition}
\newtheorem{corollary}[theorem]{Corollary}
\theoremstyle{remark}

\AddToHook{cmd/deferred@thm@head/after}{\leavevmode}

\newcommand{\R}{\mathbb R}\newcommand{\E}{\mathbb E}\newcommand{\PP}{\mathbb P}
\newcommand{\Z}{\mathbb Z}
\newcommand{\Lip}{\operatorname{Lip}}\newcommand{\Var}{\operatorname{Var}}
\newcommand{\Law}{\mathcal L}
\newcommand{\argmax}{\operatorname*{arg\,max}}\newcommand{\sgn}{\operatorname{sgn}}
\newcommand{\dd}{\,\mathrm d}
\newcommand{\one}{\mathbf 1}\newcommand{\eps}{\varepsilon}
\newcommand{\Fin}{\hfill$\mdlgwhtsquare$}
\newcommand{\sph}{\mathbb S}
\newcommand{\diam}{\operatorname{diam}}
\newcommand{\ddo}{\mathrm{d}}
\newcommand{\co}{\operatorname{conv}}
\newcommand{\wt}{\widetilde}
\newcommand{\oneb}[1]{\mathbf 1_{\{#1\}}}
\newcommand{\sgnM}{\mathcal J}
\newcommand{\mcol}{\mathcal M}
\newcommand{\Vn}{\|V\|_\infty}
\newcommand{\appr}{\lesssim_{\!L}}
\newcommand{\EE}{\mathbf E}
\newcommand{\raw}{\mathsf W_z}
\newcommand{\Ec}{\mathbb E_c}
\newcommand{\Pc}{\mathbb P_c}
\newcommand{\Eq}{\mathbb E_q}
\newcommand{\Pq}{\mathbb P_q}
\newcommand{\tr}{\operatorname{tr}}

\newcommand{\db}{\mathcal D_B}
\newcommand{\II}{\mathrm{Id}}
\newcommand{\Cov}{\operatorname{Cov}}
\newcommand{\starle}{\lesssim_{*}}
\newcommand{\vn}{\upsilon}
\newcommand{\wh}{\widehat}
\newcommand{\Itwo}{\mathfrak I}
\newcommand{\tb}{t_*}
\newcommand{\bsz}{b_*}
\newcommand{\Oinf}{O(h^\infty)}

\newcommand{\Mabs}{\mathfrak M}

\newcommand{\key}[1]{\textbf{#1}}
\newcommand{\msstep}[1]{\par\addvspace{2pt plus 1pt minus .5pt}\noindent\refstepcounter{subsubsection}\label{a:#1}%
  \textup{\thesubsubsection.}\nobreak\enspace\ignorespaces}
\newcommand{\msguide}[1]{\par\smallskip\noindent #1\par\smallskip}
\newcommand{\hlbox}[1]{\par\smallskip #1\par}
\newcounter{msrule}
\renewcommand{\themsrule}{\Alph{msrule}}
\newcommand{\mschoice}[1]{\leavevmode\refstepcounter{msrule}\label{rule:#1}\key{(\themsrule)}}
\newcommand{\msruleref}[1]{\hyperref[rule:#1]{(\ref*{rule:#1})}}
\newcommand{\msref}[2]{\hyperref[#1]{#2\ref*{#1}}}
\newcommand{\mseq}[1]{\hyperref[eq:#1]{(#1)}}
\newcommand{\mssection}[1]{\hyperref[sec:#1]{\S\,\ref*{sec:#1}}}
\newcommand{\msapp}[1]{\hyperref[app:#1]{Appendix~#1}}

\newcommand{\sitem}[2]{\hyperref[#1]{\ref*{#1}} & \hyperref[#1]{#2} & \hyperref[#1]{\pageref*{#1}}\\}
\newcommand{\proofpart}[1]{%
 \setcounter{section}{0}%
 \renewcommand{\thesection}{#1\arabic{section}}%
 \renewcommand{\theHsection}{proof.#1.\arabic{section}}%
 \renewcommand{\theHtheorem}{\theHsection.\arabic{theorem}}%
 \renewcommand{\theHequation}{\theHsection.\arabic{equation}}%
 \renewcommand{\theequation}{\thesection.\arabic{equation}}}

\tikzset{
  msdiagram/.style={x=1mm,y=-.92mm,font=\small},
  mstxt/.style={font=\small,align=center,inner sep=0pt,outer sep=0pt},
  mshead/.style={mstxt,font=\small\bfseries},
  msformula/.style={mstxt,font=\normalsize},
  msbox/.style={draw=black!70,line width=.5pt},
  msruleline/.style={draw=black!40,line width=.4pt},
  msarrow/.style={-{Stealth[length=1.8mm,width=1.6mm]},line width=.6pt}
}
\newcommand{\msProofFrame}{%
  \draw[msbox,fill=black!4] (0,0) rectangle (154,11);
  \draw[msbox] (0,16) rectangle (154,36);
  \draw[msbox] (0,41) rectangle (154,70);
  \draw[msbox,fill=black!4] (0,75) rectangle (154,86);
  \foreach \y in {0,75}{
    \draw[msruleline] (77,\y+1.5) -- (77,\y+9.5);
  }
  \draw[msarrow] (77,70.4) -- (77,74.6);
}
\newcommand{\msProofPath}[1]{%
  \foreach \y in {11,36}{
    \draw[msarrow] (#1,\y+.4) -- (#1,\y+4.6);
  }
}
\newcommand{\msProofTop}[2]{%
  \node[mshead] at (38.5,5.5) {#1};
  \node[msformula] at (115.5,5.5) {#2};
}
\newcommand{\msProofResult}[2]{%
  \node[mshead] at (38.5,80.5) {#1};
  \node[msformula] at (115.5,80.5) {#2};
}

\makeatletter
\renewcommand{\subsection}{\@startsection{subsection}{2}%
  \z@{.55\linespacing\@plus.25\linespacing}{.18\linespacing}%
  {\normalfont\bfseries}}

\renewcommand{\@settitle}{%
  \begingroup\setlength{\topskip}{18pt}\centering\LARGE\bfseries\@title\par\endgroup}
\renewcommand{\@setauthors}{%
  \begingroup
  \medskip\centering
  \def\and{\hspace{12mm}}%
  \authors\par
  \endgroup}
\newcommand{\msAuthor}[2]{%
  \begin{tabular}[t]{@{}c@{}}
    \large #1\\[2pt]
    \small\begin{tabular}[t]{@{}c@{}}#2\end{tabular}
  \end{tabular}}
\makeatother

\title[Optimal Rates of Distributional Approximation]{Optimal Rates of Distributional Approximation for\\
Maximum Score Estimators and Choice of Maximizers}
\author[Masaaki Imaizumi]{\msAuthor{Masaaki Imaizumi}{%
  The University of Tokyo\\
  RIKEN AIP and Kyoto University}}
\author[Hirofumi Ota]{\msAuthor{Hirofumi Ota}{%
  The University of Tokyo}}
\date{}

\begin{document}
\begin{abstract}\small
\noindent
We study rates of distributional approximation for Manski's maximum score estimator in a binary choice model. The sample score typically has multiple maximizers, yet all measurable selection rules yield the same limiting distribution under cube-root normalization. Whether the choice of maximizer affects the accuracy of this approximation remains unclear. We first establish a distributional approximation error of order $n^{-2/3}$ in both the first Wasserstein distance and the total variation norm by selecting the maximizer with the largest projection onto an independent uniform direction. This rate is faster than the classical Berry--Esseen rate for standardized sums. We then show that fixing the direction yields an error of order $n^{-1/3}$, whereas randomizing its sign with equal probabilities restores the faster rate. We establish the optimality of the faster rate among translation-equivariant selection rules based only on the set of maximizers and characterize the rules attaining it in terms of distributional asymmetry. For the uniform direction rule, we interpolate between Poisson samples of different mean sizes to identify first-order cancellations and derive a second-order expansion with a nonzero leading coefficient.

\end{abstract}

\maketitle

% Display spacing for the main text and supplement.
\setlength{\abovedisplayskip}{4pt plus 2pt minus 1pt}
\setlength{\belowdisplayskip}{\abovedisplayskip}
\setlength{\abovedisplayshortskip}{0pt plus 2pt}
\setlength{\belowdisplayshortskip}{2pt plus 2pt minus 1pt}
\setlength{\jot}{2pt}
\setlength{\intextsep}{10pt plus 3pt minus 2pt}
\setlength{\textfloatsep}{12pt plus 3pt minus 2pt}

\section{Introduction}\label{sec:intro}
Manski's maximum score estimator~\cite{Manski} fits a binary choice model by choosing the decision boundary that correctly classifies the largest number of observations, without specifying a functional form for the response probability. Manski~\cite{Manski85} established strong consistency under a conditional median restriction on the error and suitable identification conditions. Kim and Pollard~\cite[Theorem~1.1 and Example~6.4]{KP} derived the limiting distribution using their theory of cube-root asymptotics. Let $n$ denote the sample size. Write $\beta\in\R^d$ for the coefficient vector, $\beta_0\in\R^d$ for its true value, and $\widehat\beta_n\in\R^d$ for the maximum score estimator. Under suitable regularity conditions,
\[
 n^{1/3}(\widehat\beta_n-\beta_0)\xrightarrow{d}U_*,
\]
where $U_*$ is the almost surely unique maximizer of a Gaussian process with quadratic drift on $\R^d$.

An important aspect of maximum score estimation in finite samples is the choice of maximizer. The sample score is piecewise constant in the coefficient vector and typically has multiple maximizers. The search algorithm or its stopping criterion often determines which maximizer is reported (Manski and Thompson~\cite{MT}, Blevins~\cite{Blevins}). We call the procedure for choosing a maximizer a \emph{selection rule}. Although the resulting estimate can depend on the selection rule, all measurable selection rules yield the same limiting distribution because $U_*$ is almost surely unique. For example, Patra et al.~\cite{PSS} allow arbitrary maximizers in both the original and the bootstrap samples, and Cattaneo et al.~\cite{CJN} also allow approximate maximizers. The limiting distribution alone, however, does not determine whether the accuracy of the approximation depends on the selection rule.

Previous work has examined how rapidly distributional approximation errors decrease with sample size. The classical Berry--Esseen bound for standardized sums of i.i.d.\ variables with positive variance and finite third absolute moment is of order $n^{-1/2}$. Shao and Zhang~\cite{SZ} obtain the same order uniformly over convex sets for smooth M-estimators under suitable conditions in fixed dimension. In a cube-root problem, Han and Kato~\cite{HK} obtain a Kolmogorov bound of order $n^{-1/3}$ up to logarithmic factors for approximation by a Chernoff-type limit at a regular interior point in isotonic regression. A local score comparison suggests the same $n^{-1/3}$ scale for maximum score estimation. In the uniform spherical model of Section~\ref{sec:setting}, with fixed dimension $d\ge2$, consider a candidate at distance $n^{-1/3}$ from the true coefficient in a fixed direction. Its predictions differ from those at the true coefficient with probability of order $n^{-1/3}$. The expected number of observations contributing to the score difference is thus of order $n^{2/3}$. The Berry--Esseen bound based on third absolute moments for this single standardized difference is of order $(n^{2/3})^{-1/2}=n^{-1/3}$ (Appendix~\ref{sec:two-cumulant}).

Our first result establishes a distributional approximation error of order $n^{-2/3}$, the square of the scale suggested by the local score comparison. The rule selects the maximizer with the largest projection onto a direction drawn uniformly from the unit sphere, independently of the sample. Theorem~\ref{thm:sharp} gives
\[
 W_1\!\left(\Law\big(n^{1/3}(\widehat\beta_n-\beta_0)\big),\Law(U_*)\right)
 \asymp n^{-2/3}.
\]
Here $W_1$ denotes the first Wasserstein distance between probability distributions, and $\Law(Y)$ denotes the law of a random variable or random vector $Y$. Matching upper and lower bounds also hold in the total variation norm. In particular, probabilities of all Borel sets can be approximated with uniform error $O(n^{-2/3})$. The exponent $2/3$ exceeds the classical Berry--Esseen exponent $1/2$, although the estimator itself converges at the cube-root rate.

Our second result isolates the effect of the selection rule while keeping the data and the score fixed. Consider the maximizers with the largest and smallest first coordinates. The first rule always selects the former. The second selects each of the two maximizers with probability $1/2$, independently of the sample. Table~\ref{tab:equiv} gives
\[
 W_1\!\left(\Law\big(n^{1/3}(\widehat\beta_n-\beta_0)\big),\Law(U_*)\right)
 \asymp
 \begin{cases}
n^{-1/3} & \text{for a fixed direction},\\
n^{-2/3} & \text{for a fixed direction with a random sign}.
 \end{cases}
\]
The same two rates hold in total variation. The two rules yield identical radial distributions for every sample size. Randomizing the sign of the direction thus improves the approximation for the full vector without changing its radial law.

\subsection{First-order cancellation in the choice of maximizer}\label{sec:why-rate}
To explain how the selection rule affects the distributional approximation error, we first consider a two-candidate problem and then extend the comparison to the full search region.

In the uniform spherical model the true coefficient is $\beta_0=0$. Set $r_n=n^{-1/3}$ and compare $0$ with $r_nx$ for fixed $x\in\R^d\setminus\{0\}$ and $r_n|x|<1/2$. For simplicity, let the {sample size $N\in\mathbb N_0=\{0,1,\ldots\}$} be Poisson with mean $n$, independently of the observations. {For each sample, $S_N:B(0,1/2)\to\Z$ is the score function, with $S_0\equiv0$. Its value $S_N(\beta)$} counts correct classifications up to an additive term independent of $\beta$ (Section~\ref{sec:setting}). Write $Y_{n,x}=r_n\{S_N(r_nx)-S_N(0)\}{{}\in r_n\Z}$ for the normalized difference. If a tie is resolved in favor of $r_nx$ with probability $q\in[0,1]$, {the selection probability $p_n:[0,1]\to[0,1]$ for this fixed $x$ is}
\[
 p_n(q)=\PP(Y_{n,x}>0)+q\,\PP(Y_{n,x}=0).
\]
Let {$g_x:\R\to[0,\infty)$} denote the density of the limiting normal distribution of $Y_{n,x}$ and set {$p_*=\int_0^\infty g_x(u)\dd u\in(0,1)$}.

Taking $q=1/2$ as the reference gives the exact decomposition
\[
 p_n(q)-p_*
=\underbrace{\left(q-\tfrac12\right)\PP(Y_{n,x}=0)}_{\text{effect of unequal tie breaking}}+\underbrace{\bigl\{p_n(1/2)-p_*\bigr\}}_{\text{error under equal allocation}}.
\]
The first term is proportional to the tie probability. Rounding illustrates the cancellation in the second term. Since the score difference is integer valued, $Y_{n,x}$ lies on a lattice of mesh $r_n$. Rounding a normal variable with the limiting distribution to the nearest lattice point maps $[-r_n/2,r_n/2)$ to zero. This reduces the probability of a positive value by the mass of $[0,r_n/2)$. Assigning half the probability of a tie to each candidate cancels this reduction to first order.

For $Y_{n,x}$ itself, Appendix~\ref{sec:midpoint} gives
\begin{equation}\label{eq:two-local}
 \begin{aligned}
 \PP(Y_{n,x}>0)&=p_*-\tfrac12 g_x(0)r_n+O_x(r_n^2),\\
 \PP(Y_{n,x}=0)&=g_x(0)r_n+O_x(r_n^2).
 \end{aligned}
\end{equation}
The expansion also uses cancellation between positive and negative contributions to the score difference, which removes the term of first order in $r_n$ from the third cumulant of $Y_{n,x}$ (Appendix~\ref{sec:two-cumulant}). Substitution of \eqref{eq:two-local} gives
\begin{equation}\label{eq:two-choice}
 p_n(q)-p_*=\left(q-\tfrac12\right)g_x(0)r_n+O_x(r_n^2).
\end{equation}
Since $g_x(0)>0$, any fixed $q\ne1/2$ yields $|p_n(q)-p_*|\asymp n^{-1/3}$. Equal selection probabilities in the event of a tie cancel the first-order term, giving $|p_n(1/2)-p_*|=O_x(n^{-2/3})$.

The same decomposition applies to the maximum score estimator over the full search region. Fix {a unit vector $u\in\sph^{d-1}$} with $u^\top x>0$. Independently of the sample, choose $u$ with probability $q$ and $-u$ with probability $1-q$, and select the maximizer with the largest projection onto the chosen direction. For the two candidates above, this rule selects $r_nx$ with probability $q$ in the event of a tie.

We now return to a fixed sample size $n$. {Write $\mathcal P(E)$ for the Borel probability measures on $E$. Let $\mu_{n,q}\in\mathcal P(\R^d)$} denote the law of $n^{1/3}(\widehat\beta_n-\beta_0)$ under this rule over the full search region, and let {$\mu_*=\Law(U_*)\in\mathcal P(\R^d)$}. Since $\mu_{n,q}=q\mu_{n,1}+(1-q)\mu_{n,0}$, we have
\begin{equation}\label{eq:sign-decomp}
 \mu_{n,q}-\mu_*
 =\underbrace{\left(q-\tfrac12\right)(\mu_{n,1}-\mu_{n,0})}_{\text{effect of directional preference}}
 +\underbrace{(\mu_{n,1/2}-\mu_*)}_{\text{error under symmetric selection}}.
\end{equation}
{\msrevisioncolor We use $W_1$ for laws with finite first moments and set $d_{\rm TV}(\mu,\nu)=\|\mu-\nu\|_{(0)}$ with the full total variation norm of Section~\ref{sec:notation}. For either distance $\mathsf d$,} Theorem~\ref{thm:rules}, Corollary~\ref{cor:inversion} and Appendix~\ref{sec:tv-coarse} give
\[
 \mathsf d(\mu_{n,1},\mu_{n,0})\asymp n^{-1/3},\qquad
 \mathsf d(\mu_{n,1/2},\mu_*)\asymp n^{-2/3},
 \qquad \mathsf d\in\{W_1,d_{\rm TV}\}.
\]
The distance between the laws for opposite directions plays the role of the tie probability in the two-candidate problem. In both cases, setting $q=1/2$ eliminates the contribution of order $n^{-1/3}$.

The main difficulty is to establish the order of the remaining error. A uniform direction can be generated by choosing an axis uniformly and then choosing either orientation with equal probability. For this rule, Section~\ref{sec:proof} exploits cancellation between contributions from ties and adjacent score levels, controls the effects of multiple and arbitrarily close maximizers, and shows that the second-order term is nonzero. Section~\ref{sec:uniform} extends the rate to a broader class of rules, including the rule that chooses between $u$ and $-u$ with equal probability.

\subsection{Symmetrization and the optimal rate of approximation}\label{sec:contribution}
To extend \eqref{eq:sign-decomp} to general selection rules, we rewrite both terms using reflection through the origin. {For $\mu\in\mathcal P(\R^d)$ its reflection $\check\mu\in\mathcal P(\R^d)$ satisfies $\check\mu(B)=\mu(-B)$ for Borel $B$. Thus $\check\mu$ is the law of $-Y$ when $Y\sim\mu$.}

In the uniform spherical model, the set of maximizers and its reflection have the same law. Reflection interchanges $u$ and $-u$ in Section~\ref{sec:why-rate}, so $\check\mu_{n,q}=\mu_{n,1-q}$. Hence
\[
 (q-\tfrac12)(\mu_{n,1}-\mu_{n,0})=\tfrac12(\mu_{n,q}-\check\mu_{n,q}),\qquad
 \mu_{n,1/2}=\tfrac12(\mu_{n,q}+\check\mu_{n,q}).
\]
Thus \eqref{eq:sign-decomp} separates the asymmetry of the law from the approximation error after symmetrization.

{\msrevisioncolor Let $K_n\subset\R^d$ be the set of maximizers in normalized coordinates. Given the sample, a selection rule $Q$ draws a point from $K_n$ according to the probability kernel $Q(K_n,\cdot)$ of Section~\ref{sec:rules}. Its unconditional law $\mu_n^Q=\E[Q(K_n,\cdot)]$ and its symmetrization $\bar\mu_n^Q=(\mu_n^Q+\check\mu_n^Q)/2$ belong to $\mathcal P(\R^d)$.} Adding and subtracting $\bar\mu_n^Q$ gives
\begin{equation}\label{eq:sym-decomp}
 \mu_n^Q-\mu_*
 =\underbrace{\tfrac12(\mu_n^Q-\check\mu_n^Q)}_{\text{effect of distributional asymmetry}}
 +\underbrace{(\bar\mu_n^Q-\mu_*)}_{\text{error after symmetrization}}.
\end{equation}
Equation \eqref{eq:sym-decomp} requires no equivariance. Symmetry makes the first term vanish, yet the second can still be large. For example, selecting the maximizer farthest from the origin gives a symmetric law with error of order $n^{-1/3}$ (Table~\ref{tab:equiv}).

To control the second term uniformly, we exclude such dependence on the absolute location of the set. We consider \emph{translation-equivariant} rules, for which translating the set shifts the law of the selected point by the same amount. The rule may still use the sample size and the shape and size of the set.

To obtain $\bar\mu_n^Q$, apply $Q$ to the set or its reflection with equal probability and reflect the selected point back in the latter case. The resulting rule is equivariant under both translations and reflection through the origin. By Theorem~\ref{thm:rules} and Corollary~\ref{cor:inversion}, $\mathsf d(\bar\mu_n^Q,\mu_*)\asymp n^{-2/3}$ uniformly over translation-equivariant $Q$ for $\mathsf d\in\{W_1,d_{\rm TV}\}$.

Since $\mathsf d(\mu_n^Q,\bar\mu_n^Q)=\tfrac12\mathsf d(\mu_n^Q,\check\mu_n^Q)$ by duality (Section~\ref{sec:notation}), the reverse triangle inequality yields
\[
 \mathsf d(\mu_n^Q,\mu_*)=\tfrac12\mathsf d(\mu_n^Q,\check\mu_n^Q)+O(n^{-2/3}).
\]
Symmetrization preserves the radial law. By Theorem~\ref{thm:rules}, the radial error is of order $n^{-2/3}$. It bounds the vector error from below because taking norms cannot increase either distance. Hence
\[
 \mathsf d(\mu_n^Q,\mu_*)
 \asymp n^{-2/3}+\mathsf d(\mu_n^Q,\check\mu_n^Q).
\]
A translation-equivariant rule attains the optimal rate $n^{-2/3}$ in $\mathsf d$ if and only if $\mathsf d(\mu_n^Q,\check\mu_n^Q)=O(n^{-2/3})$. Reflection equivariance suffices because $\mu_n^Q=\check\mu_n^Q$ for every $n$ (Corollary~\ref{cor:inversion}).

For any measurable selection rule, Imaizumi and Otsu (2026)~\cite[Corollary~6.3]{IO} give a $W_1$ bound for approximation by the maximizer of a Gaussian process that depends on $n$. Our target is a fixed limiting law. For translation-equivariant rules in the uniform spherical model, we obtain sharp rates in both distances.

\subsection{Notation}\label{sec:notation}\label{sec:tv}
We write $\Law(Y)$ for the law of a random variable $Y$ and $\oneb{A}$ for the indicator of an event $A$. The Euclidean norm is denoted by $|x|${. For $x\in\R^k$ and $r\ge0$, $B(x,r)$} and $\overline B(x,r)$ are the open and closed balls centered at $x$ with radius $r$. {Write $\II_k$ for the $k\times k$ identity matrix, omitting the subscript when clear.} For a real symmetric {matrix $T\in\R^{k\times k}$,} $T\succeq0$ means that it is positive semidefinite.

{For $E=\R^d$ or $[0,\infty)$, let $\mathcal P_1(E)$ consist of the laws in $\mathcal P(E)$ with finite first moment. For $\mu,\nu\in\mathcal P_1(E)$, let $\Pi(\mu,\nu)\subset\mathcal P(E\times E)$} be the set of their couplings. Write $\Lip(F)$ for the Lipschitz constant of a {function $F:E\to\R$. The first Wasserstein distance $W_1:\mathcal P_1(E)^2\to[0,\infty)$ is}
\[
 W_1(\mu,\nu)
 =\inf_{\pi\in\Pi(\mu,\nu)}\int |x-y|\dd\pi(x,y)
 =\sup_{\Lip(F)\le1}\left|\int F\dd(\mu-\nu)\right|.
\]
{Write $\mathcal M(E)$ for the finite signed Borel measures on $E$. For $\lambda\in\mathcal M(E)$} with total variation measure $|\lambda|$ and $q\ge0$, define the weighted total variation norm by
\[
 \|\lambda\|_{(q)}
 =\int (1+|x|)^q\dd|\lambda|(x)
 =\sup_{|f(x)|\le(1+|x|)^q}\left|\int f\dd\lambda\right|.
\]
The supremum runs over {measurable $f:E\to\R$ for which the integral exists. We allow $+\infty$ and use the norm on the subspace where it is finite.} At $q=0$ this is the usual total variation norm. For probability measures $\mu,\nu$, we have $\|\mu-\nu\|_{(0)}=2\sup_B|\mu(B)-\nu(B)|$, where $B$ ranges over all Borel sets. We use the same convention on the half-line.

Positive constants $c,C$ may change from line to line and may depend on the fixed dimension and model assumptions unless otherwise indicated. We write $A\lesssim B$ if $A\le CB$ and use $A\asymp B$ and $A=\Theta(B)$ for two-sided bounds.
\section{Setting and main results}\label{sec:results}
We first study how the selection rule affects the rate of distributional approximation in the uniform spherical model (Sections~\ref{sec:setting}--\ref{sec:rules}). We then fix the rule based on an independent uniform direction and vary the response curve (Section~\ref{sec:drift}) and the covariate distribution (Section~\ref{sec:model}).

\subsection{Maximum score estimation and selection rules}\label{sec:setting}\label{sec:sphere}
{For integers $d\ge2$ and $n\ge1$, we observe $n$ independent copies} $(V_i,X_i,D_i)_{i=1}^n$ of $(V,X,D)\in\R^d\times\R\times\{-1,1\}$, where $V$ and $X$ are independent. With {$\sigma\in\mathcal P(\sph^{d-1})$ denoting the uniform law on $\sph^{d-1}=\{u\in\R^d:\allowbreak |u|=1\}$}, assume
\[
 V\sim\sigma,\qquad X\sim\operatorname{Unif}[-1,1],\qquad
 \PP(D=a\mid V,X)=\frac{1-aX}{2},\quad a\in\{-1,1\}.
\]
The classifier predicts $D=1$ when $V^\top\beta>X$ and $D=-1$ otherwise. Subtracting the number of negative responses from the number of correct classifications gives {the score function $S_n:B(0,1/2)\to\Z$}
\[
 S_n(\beta)=\sum_{i=1}^n D_i\oneb{V_i^\top\beta>X_i},
 \qquad \beta\in B(0,1/2).
\]
Since $n^{-1}\E[S_n(\beta)-S_n(0)]=-|\beta|^2/(4d)$, the population maximizer is $\beta_0=0$.

To specify the set of maximizers, we work in the coordinates of the normalized estimation error. Put $r_n=n^{-1/3}$. Removing the hyperplanes $V_i^\top x=X_i/r_n$ ($i=1,\ldots,n$) from the ball $B(0,1/(2r_n))$ leaves connected components that we call open cells. Let $K_n$ be the closure of the union of open cells on which $S_n(r_nx)$ attains its maximum. {Thus $K_n$ is a nonempty compact subset of $\overline B(0,1/(2r_n))$. This convention amounts} to assigning each boundary point the highest score of any adjacent open cell. The value so assigned can differ from the raw indicator formula at that point.

Select a point {$\widetilde U_n\in K_n$} by a measurable rule and define the maximum score estimator by {$\widehat\beta_n=r_n\widetilde U_n\in\overline B(0,1/2)$}. Thus $\widetilde U_n=n^{1/3}(\widehat\beta_n-\beta_0)$ since $\beta_0=0$. The rule may use randomization independent of the sample. All distributions below average over this randomization.

We consider five rules for selecting a point from $K_n$. The first three maximize a projection, and the other two compare distances from a reference point. {Given the sample and the randomization used to resolve ties, let $U_n(\cdot):\sph^{d-1}\to K_n$ satisfy}
\[
 U_n(u)\in\argmax_{x\in K_n}u^\top x.
\]
For each fixed $u$, this point is almost surely unique (see the discussion preceding Corollary~\ref{pr:symmetric}).

Let $\Theta\sim\sigma$ and $\varepsilon\sim\operatorname{Unif}\{-1,1\}$ be independent of the sample, and let {$c(K_n)\in\R^d$} be the center of the smallest ball containing $K_n$.

\par\medskip\noindent{\small%
\setlength{\tabcolsep}{0pt}\renewcommand{\arraystretch}{1.15}%
\begin{tabular*}{\linewidth}{@{\extracolsep{\fill}}cll@{}}
\toprule
\key{Rule} & \key{Selection criterion} & \key{Selected point $\widetilde U_n$}\\ \midrule
\mschoice{uniform} & Independent uniform direction & $U_n(\Theta)$\\
\mschoice{fixed} & Fixed direction & $U_n(u)$\\
\mschoice{sign} & Fixed direction with a random sign & $U_n(\varepsilon u)$\\
\mschoice{center} & Closest to the center ${c(K_n)}$ & Any point in $\operatorname*{arg\,min}_{x\in K_n}|x-{c(K_n)}|$\\
\mschoice{outer} & Farthest from the origin & Any point in $\argmax_{x\in K_n}|x|$\\ \bottomrule
\end{tabular*}}\par\smallskip

If several candidates remain, choose the one with the largest projection onto a uniform direction independent of the sample and all previous randomization. Unless otherwise stated, we use rule~\msruleref{uniform} and write
\[
 U_n=U_n(\Theta){{}\in K_n},\qquad \widehat\beta_n=r_n U_n.
\]
The selected point is almost surely unique and measurable (Lemma~\ref{lem:selection}). For total variation bounds it is important to use this point itself. Any approximation supported on a countable set would be mutually singular with the limit, which has a continuous density.

To assess the accuracy of each rule, we compare the law of the selected point with the common limiting law. Let {${\msrevisioncolor \mathbf e_1}\in\R^d$} be the first coordinate vector and set {$m_d=\E|{\msrevisioncolor \mathbf e_1}^\top V|>0$}. Let $G_0$ be {a centered Gaussian process with continuous paths $\R^d\to\R$. Specify its covariance by}
\[
 \Cov(G_0(x),G_0(y))=\frac{m_d}{4}(|x|+|y|-|x-y|),\qquad x,y\in\R^d
\]
{and define the drifted process $G:\R^d\to\R$ and its maximizer by}
\[
 G(x)=G_0(x)-\frac{|x|^2}{4d},\qquad U_*=\argmax_{x\in\R^d}G(x).
\]
{The maximizer $U_*\in\R^d$} exists and is unique almost surely (Supplement~\ref{sec:metric}). For every measurable selection rule, $\widetilde U_n\xrightarrow{d}U_*$ (Proposition~\ref{pr:allrules}).

For rule~\msruleref{uniform}, write $U_n=n^{1/3}(\widehat\beta_n-\beta_0)$ and {let $U\in\R^d$ denote its limit in the model under consideration. For the vector in $\R^d$ and its radius in $[0,\infty)$, respectively, define the first Wasserstein errors $\Delta_n,\rho_n\in[0,\infty)$ by}
\[
 \Delta_n=W_1(\Law(U_n),\Law(U)),\qquad
 \rho_n=W_1(\Law(|U_n|),\Law(|U|)).
\]
In the uniform spherical model, $U=U_*$. We write $\mu_n=\Law(U_n)$ and $\mu_*=\Law(U_*)$.

\subsection{The rate under selection by an independent uniform direction}\label{sec:sharpmain}\label{sec:inference}
Under rule~\msruleref{uniform}, the laws of $U_n$ and $U_*$ are both rotation invariant. The $1$-Lipschitz map $x\mapsto|x|$ gives $\rho_n\le\Delta_n$. An optimal coupling of the radii with a shared independent uniform direction gives the reverse inequality (Supplement~\ref{sec:poissonstatement}).

\begin{theorem}[Distributional approximation and rate of convergence]\label{thm:sharp}
Under rule~\msruleref{uniform} in the uniform spherical model of Section~\ref{sec:setting}, the following assertions hold.

\noindent (i) For some $0<c_d<\infty$,
\[
 \Delta_n=\rho_n=c_d n^{-2/3}+o(n^{-2/3}).
\]

\noindent (ii) There exists an orthogonally invariant {nonzero signed measure $\Xi\in\mathcal M(\R^d)$} with total mass zero and a continuous density such that, for each fixed $q\ge0$,
\begin{equation}
 \|\mu_n-\mu_*-n^{-2/3}\Xi\|_{(q)}=o(n^{-2/3}).
 \label{eq:sharpTV}
\end{equation}

\noindent (iii) {Define $A:[0,\infty)\to\R$ by $A(t)=\Xi(\overline B(0,t))$}. For some $t_0>0$ we have $A(t_0)>0$, and
\[
 \sup_{t\ge0}\left|\PP(|U_n|\le t)-\PP(|U_*|\le t)\right|
 =n^{-2/3}\sup_{t\ge0}|A(t)|+o(n^{-2/3}).
\]
\end{theorem}

Part (ii) gives the leading term for both distances. In particular, $\|\mu_n-\mu_*\|_{(0)}=n^{-2/3}\|\Xi\|_{(0)}+o(n^{-2/3})$, with $\|\Xi\|_{(0)}>0$. Section~\ref{sec:proof} outlines the derivation of $\Xi$ and the proof that $A(t_0)>0$ (Supplement~\ref{sec:opt}, Theorems~\ref{thm:cw5} and~\ref{thm:sharp6}). Taking $q=0$ in \eqref{eq:sharpTV} and evaluating the measures on closed balls centered at the origin gives, uniformly in $t\ge0$,
\[
 \PP(|U_n|\le t)-\PP(|U_*|\le t)=n^{-2/3}A(t)+o(n^{-2/3}).
\]
The supremum of the absolute difference of the distribution functions gives (iii). Its integral over $[0,\infty)$ equals $\rho_n$. The bound with $q=1$ controls the integrated remainder, giving $c_d=\int_0^\infty|A(t)|\dd t$ in (i) (Supplement~\ref{sec:radial}).

Evaluating this expansion at quantiles of the limiting radius gives the coverage probability of a confidence ball.

\begin{corollary}[Coverage of confidence balls]\label{cor:coverage}
For each $0<\alpha<1$, there is {a unique radius $r_\alpha\in(0,\infty)$} such that $\PP(|U_*|\le r_\alpha)=1-\alpha$. Uniformly in $\alpha$,
\[
 \PP\!\left(\beta_0\in\overline B(\widehat\beta_n,n^{-1/3}r_\alpha)\right)
 =1-\alpha+n^{-2/3}A(r_\alpha)+o(n^{-2/3}).
\]
Moreover, for some $0<\alpha_1<\alpha_2<1$ we have $\inf_{\alpha_1\le\alpha\le\alpha_2}A(r_\alpha)>0$.
\end{corollary}

Thus, over a range of confidence levels, coverage exceeds the nominal level by an amount of order $n^{-2/3}$ (Supplement~\ref{sec:covproof}).

\subsection{Optimality among translation-equivariant selection rules}\label{sec:rules}\label{sec:selection-effect}
We now consider rules that use only the set of maximizers $K_n$. Equip the space {$\mathcal K_d$} of nonempty compact sets $K\subset\R^d$ with the Borel $\sigma$-field induced by the Hausdorff metric. In this class, a selection rule is represented by a measurable probability kernel {$Q:\mathcal K_d\times\mathcal B(\R^d)\to[0,1]$} {with $Q(K,\cdot)\in\mathcal P(\R^d)$ and $Q(K,K)=1$} for every $K$. {Here $\mathcal B(\R^d)$ is the Borel $\sigma$-field on $\R^d$.} Given the sample, the conditional law of the selected point {$Y_n^Q\in K_n$} is $Q(K_n,\cdot)$. {We denote the kernels of rules~\msruleref{uniform} and~\msruleref{outer} by $Q^\sigma$ and $Q_{\rm out}$, respectively, with ties resolved as in Section~\ref{sec:setting}.}

A rule is \key{translation equivariant} if, for every $K$, Borel set $B\subset\R^d$ and vector $a\in\R^d$, it satisfies $Q(K+a,B+a)=Q(K,B)$. Denote this class by $\mathcal Q_{\mathrm{tr}}$.

With the total variation norm of Section~\ref{sec:notation}, write $d_{\rm TV}(\mu,\nu)=\|\mu-\nu\|_{(0)}$. For $\mathsf d\in\{W_1,d_{\rm TV}\}$, define the radial error, the vector error and the departure from symmetry about the origin, respectively, by
\[
 \rho_{n,\mathsf d}^Q=\mathsf d(\Law(|Y_n^Q|),\Law(|U_*|)),\qquad
 \Delta_{n,\mathsf d}^Q=\mathsf d(\Law(Y_n^Q),\mu_*),\qquad
 \omega_{n,\mathsf d}^Q=\mathsf d(\Law(Y_n^Q),\Law(-Y_n^Q)).
\]
When we omit the subscript $\mathsf d$, the distance is $W_1$.

\begin{theorem}[Rates for translation-equivariant selection rules]\label{thm:rules}
In the uniform spherical model of Section~\ref{sec:setting}, the following bounds hold for all $Q\in\mathcal Q_{\rm tr}$ and $\mathsf d\in\{W_1,d_{\rm TV}\}$. The rule $Q$ may depend on $n$. The comparison constants and the minimum sample size depend only on the dimension.
\begin{equation}
 \rho_{n,\mathsf d}^Q\asymp n^{-2/3},\qquad
 \Delta_{n,\mathsf d}^Q\asymp n^{-2/3}+\omega_{n,\mathsf d}^Q .
 \label{eq:selection-rates}
\end{equation}
Thus for each $\mathsf d$, we have $\Delta_{n,\mathsf d}^Q\asymp n^{-2/3}$ if and only if $\omega_{n,\mathsf d}^Q=O(n^{-2/3})$ in the same distance. More precisely,
\[
 \max\{c n^{-2/3},\tfrac12\omega_{n,\mathsf d}^Q\}
 \le\Delta_{n,\mathsf d}^Q\le\min\{C n^{-1/3},\tfrac12\omega_{n,\mathsf d}^Q+C n^{-2/3}\}.
\]
The radial distribution functions also satisfy $\sup_{t\ge0}|\PP(|Y_n^Q|\le t)-\PP(|U_*|\le t)|\asymp n^{-2/3}$.
\end{theorem}

Corollary~\ref{cor:coverage} gives overcoverage throughout an interval for rule~\msruleref{uniform}. For all large $n$ and every $Q\in\mathcal Q_{\rm tr}$, overcoverage of order $n^{-2/3}$ occurs at some level in a fixed interval, possibly a different level for each $n$ and $Q$ (Supplement~\ref{sec:rules-consequences}).

For the vector, $n^{2/3}\omega_{n,\mathsf d}^Q\to\infty$ implies $\Delta_{n,\mathsf d}^Q/\omega_{n,\mathsf d}^Q\to1/2$. Section~\ref{sec:uniform} outlines the proof. The radial bounds are proved in Supplement~\ref{be:uniform} and Appendix~\ref{O:sec:highuniform}, and the vector bounds in Appendices~\ref{sec:rules-inversion} and~\ref{sec:tv-coarse}.

\begin{corollary}[Reflection equivariance and the optimal rate]\label{cor:inversion}
Under the assumptions of Theorem~\ref{thm:rules}, suppose that $Q$ is also \key{equivariant under reflection through the origin}, that is, for all $K,B$ we have $Q(-K,-B)=Q(K,B)$. Then for either choice of $\mathsf d\in\{W_1,d_{\rm TV}\}$,
\[
 \omega_{n,\mathsf d}^Q=0,\qquad
 \Delta_{n,\mathsf d}^Q\asymp\rho_{n,\mathsf d}^Q\asymp n^{-2/3}.
\]
\end{corollary}
\begin{proof}
Since $K_n$ and $-K_n$ have the same law, $\PP(-Y_n^Q\in B)=\E Q(-K_n,B)=\PP(Y_n^Q\in B)$. Thus for each $n$ both measures of asymmetry vanish, and \eqref{eq:selection-rates} gives the result.
\end{proof}

Rule~\msruleref{uniform} satisfies the assumptions of Corollary~\ref{cor:inversion}. Combining this observation with the lower bounds in Theorem~\ref{thm:rules} yields
\[
 \inf_{Q\in\mathcal Q_{\rm tr}}\rho_{n,\mathsf d}^Q
 \asymp\inf_{Q\in\mathcal Q_{\rm tr}}\Delta_{n,\mathsf d}^Q
 \asymp n^{-2/3}\qquad(\mathsf d\in\{W_1,d_{\rm TV}\}).
\]
These bounds establish the optimal rate and leave the minimum leading constant undetermined.

Table~\ref{tab:equiv} shows which of the five rules attain the optimal rate for the radius and which attain it for the full vector. Rules~\msruleref{uniform}, \msruleref{sign} and \msruleref{center} satisfy both equivariance conditions and attain the optimal rate for both errors by Corollary~\ref{cor:inversion}.

Passing from \msruleref{fixed} to \msruleref{sign} randomizes the sign of the direction and improves the vector rate from $n^{-1/3}$ to $n^{-2/3}$. The radial law is identical under \msruleref{uniform}, \msruleref{fixed} and \msruleref{sign} for every $n$ (Corollary~\ref{pr:symmetric}). Rule~\msruleref{outer} is reflection equivariant but lies outside $\mathcal Q_{\rm tr}$. Its radial and vector errors are both of order $n^{-1/3}$ (Proposition~\ref{pr:allrules}, equation~\eqref{eq:T3}, Supplement~\ref{sec:rules-consequences} and Appendix~\ref{sec:tv-coarse}).

\begin{table}[htbp]
\centering
\caption{Equivariance and rates in the uniform spherical model. The rates apply to both $W_1$ and $d_{\rm TV}$.}\label{tab:equiv}
{\small
\setlength{\tabcolsep}{0pt}\renewcommand{\arraystretch}{1.15}
\begin{tabular*}{\linewidth}{@{\extracolsep{\fill}}lcccc@{}}
\toprule
\key{Selection rule} & \key{Translation} & \key{Reflection} & \key{Radius} $\rho_{n,\mathsf d}^Q$ & \key{Vector} $\Delta_{n,\mathsf d}^Q$\\ \midrule
\msruleref{uniform} Independent uniform direction & $\checkmark$ & $\checkmark$ & $\asymp n^{-2/3}$ & $\asymp n^{-2/3}$\\
\msruleref{fixed} Fixed direction & $\checkmark$ & $\times$ & $\asymp n^{-2/3}$ & $\asymp n^{-1/3}$\\
\msruleref{sign} Random sign of a fixed direction & $\checkmark$ & $\checkmark$ & $\asymp n^{-2/3}$ & $\asymp n^{-2/3}$\\
\msruleref{center} Closest to the center ${c(K_n)}$ & $\checkmark$ & $\checkmark$ & $\asymp n^{-2/3}$ & $\asymp n^{-2/3}$\\
\msruleref{outer} Farthest from the origin & $\times$ & $\checkmark$ & $\asymp n^{-1/3}$ & $\asymp n^{-1/3}$\\ \bottomrule
\end{tabular*}\par}
\smallskip
{\raggedright\footnotesize
A check mark ($\checkmark$) indicates equivariance, and $\times$ indicates its absence. In \msruleref{fixed} and \msruleref{sign}, the direction $u$ remains fixed when the set is transformed.\par}
\end{table}

The comparison between rules~\msruleref{fixed} and~\msruleref{sign} extends to unequal sign probabilities. {\msrevisioncolor For fixed $u\in\sph^{d-1}$, let $Q$ select $U_n(u)$ with probability $q_n\in[0,1]$ and $U_n(-u)$ with probability $1-q_n$, drawing the sign independently of the sample.} Then
\[
 \Delta_{n,\mathsf d}^Q\asymp n^{-2/3}+|2{\msrevisioncolor q_n}-1|\,n^{-1/3}
 \qquad(\mathsf d\in\{W_1,d_{\rm TV}\}).
\]
The vector error attains the optimal rate $n^{-2/3}$ if and only if
\[
 |{\msrevisioncolor q_n}-1/2|=O(n^{-1/3}).
\]
For example, ${\msrevisioncolor q_n}=1/2+n^{-1/3}/4$ attains the optimal rate although the rule fails reflection equivariance for every $n$ (Appendix~\ref{sec:tv-coarse}).

\subsection{The response curve and the rate of convergence}\label{sec:drift}
We next fix rule~\msruleref{uniform} and isolate the effect of the response curve near the decision boundary. In the model of Section~\ref{sec:setting}, we preserve the slope at $X=0$ and replace the conditional mean by
\[
 \E[D\mid V,X]=-X-c\,b(X)\chi(X).
\]
Fix $0<|c|\le1/4$ {and define $b:\R\to\R$ by either formula below, using the continuous extension $b(0)=0$. Only its restriction to $[-1,1]$ enters the model. Here $\chi:\R\to[0,1]$} is a smooth even function that equals $1$ on $|t|\le1/4$ and $0$ on $|t|\ge1/2$.

\begin{theorem}[Response curves and distributional approximation]\label{thm:drift}
In the modified model, use rule~\msruleref{uniform} based on an independent uniform direction. In both cases below, $U_n$ has limiting law $\mu_*$, and
\[
 \Delta_n=\rho_n\asymp
 \begin{cases}
 n^{-\alpha/3} & b(t)=t|t|^\alpha,\quad 0<\alpha<2,\\[3pt]
 n^{-2/3}\log n & b(t)=t^3\log(1/|t|).
 \end{cases}
\]
\end{theorem}

The limiting law is the same as in Theorem~\ref{thm:sharp}, but the rates differ. Let $r_n=n^{-1/3}$ and fix $t\ne0$. For sufficiently large $n$ we have $\chi(r_nt)=1$. At $X=r_nt$, the ratio of the magnitudes of the nonlinear and linear terms is then
\[
 \frac{|c\,b(r_nt)|}{|r_nt|}.
\]
In Theorem~\ref{thm:drift} the approximation error has the same order as this ratio, namely $r_n^\alpha$ and $r_n^2\log(1/r_n)$, respectively. In the second example the logarithmic factor persists even though the response curve belongs to $C^{2,\gamma}$ for every $0<\gamma<1$.

At the endpoint $\alpha=2$, excluded from Theorem~\ref{thm:drift}, the first Wasserstein distance between the two radial laws before and after perturbation has the same order $n^{-2/3}$ as the approximation error in Theorem~\ref{thm:sharp} (Supplement~\ref{sec:driftproof}, Proposition~\ref{pr:responsecompare}, equation~\eqref{eq:Dr2}). The two contributions are then of the same order, so the comparison alone cannot rule out cancellation in the perturbed model.

\subsection{Extension to Gaussian covariates}\label{sec:model}\label{sec:gausssetting}
We extend the uniform spherical model to Gaussian covariates under rule~\msruleref{uniform}. The estimation error still has scale $n^{-1/3}$, and a linear transformation of the limit in the uniform spherical model gives the new limiting distribution. Depending on the covariance structure, a first-order term may arise in the vector approximation alone.

As in Section~\ref{sec:setting}, the observations are i.i.d.\ with $D\in\{-1,1\}$. The covariates $(V,X)\in\R^d\times\R$ are jointly Gaussian with mean zero and positive definite covariance matrix. For the true coefficient $\beta_0\in\R^d$, define the {index $Z\in\R$} and the conditional mean response by
\[
 Z=X-V^\top\beta_0,\qquad \E[D\mid V,X]=-m(Z).
\]
The odd function $m:\R\to[-1,1]$ satisfies $zm(z)>0$ for $z\ne0$. Near the origin, $m(z)=m'(0)z+O(|z|^3)$ with $m'(0)>0$. Both logit and probit links satisfy these conditions. The search domain is {a fixed bounded open set $\mathcal B\subset\R^d$ containing $\beta_0$. As in Section~\ref{sec:setting}, select $\widehat\beta_n$ from the closure of the union of maximizing open cells in $\mathcal B$.}

Regress $V$ on $Z$ and denote the {coefficient by $a\in\R^d$ and the residual by $V_0\in\R^d$}. Let {$f:\R\to[0,\infty)$ be the density of $Z$ and let $R\in[0,\infty)$} be the length of a standard $d$-dimensional Gaussian vector. Define
\[
 a=\frac{\Cov(V,Z)}{\Var Z},\quad V_0=V-aZ,\quad
 \Sigma_0=\Cov(V_0),\quad
 \ell=\left(\frac{\E R}{2f(0)m'(0)^2d^2}\right)^{1/3}.
\]
{The covariance of $(V,Z)$ is positive definite, hence so is its Schur complement $\Sigma_0\in\R^{d\times d}$. Also $\ell>0$. In terms} of the limit $U_*$ in the uniform spherical model,
\[
 U_n=n^{1/3}(\widehat\beta_n-\beta_0)\ \xrightarrow{d}\ U,
 \qquad U\ \overset{\rm law}=\ \ell\Sigma_0^{-1/2}U_* .
\]
The density $f(0)$ at the decision boundary and the slope $m'(0)$ of the response curve determine the scale $\ell$. The residual covariance matrix $\Sigma_0$ determines the scaling in each direction.

{Let $p_U:\R^d\to[0,\infty)$ be the density of $U$, with gradient $\nabla p_U:\R^d\to\R^d$. Define $b_a:\R^d\to\R$ by}
\[
 b_a(z)=(a^\top z)\big\{(d+1)p_U(z)+z^\top\nabla p_U(z)\big\},\qquad z\in\R^d.
\]
Consider the class of test functions $\mathcal F_1=\{F:\R^d\to\R\mid\Lip(F)\le1,\ F(0)=0\}$.

\begin{theorem}[First-order expansion for Gaussian covariates]\label{thm:main}
In the Gaussian covariate model above, apply rule~\msruleref{uniform} using an independent uniform direction in the original coefficient space. Then
\[
 \sup_{F\in\mathcal F_1}\left|\E F(U_n)-\E F(U)-n^{-1/3}\int_{\R^d}F(z)b_a(z)\dd z\right|
 =O(n^{-2/3}).
\]
In particular, with $C_a=\sup_{F\in\mathcal F_1}\big|\int_{\R^d}F(z)b_a(z)\dd z\big|$,
\[
 \Delta_n=C_a n^{-1/3}+O(n^{-2/3}),\qquad \rho_n=O(n^{-2/3}).
\]
The constant $C_a$ is finite and is positive if and only if $\Cov(V,Z)\ne0$. Consequently,
\begin{equation}
 \Delta_n=\begin{cases}
 O(n^{-2/3}) & \Cov(V,Z)=0,\\
 \Theta(n^{-1/3}) & \Cov(V,Z)\ne0 .
 \end{cases}\label{eq:normal-rates}
\end{equation}
\end{theorem}

The first-order correction $b_a$ explains why the vector and radial rates can differ. It arises from the inverse projective transformation back to the original coordinates after comparison with the uniform spherical model (Supplement~\ref{sec:geo}, equation~\eqref{eq:G4}, and Supplement~\ref{sec:finish}, equation~\eqref{eq:G19}). Since $U$ is symmetric about the origin, $p_U$ is even and $b_a$ is odd. Thus the first-order term vanishes for every {radial test $F(z)=g(|z|)$ with $g:[0,\infty)\to\R$ and $F b_a$ integrable}. For $a\ne0$, the projection $F(z)=a^\top z/|a|$ detects this term. Since $b_a(z)=\operatorname{div}\{(a^\top z)z\,p_U(z)\}$, integration by parts gives
\[
 \int_{\R^d} F(z)b_a(z)\dd z=-\frac{\E[(a^\top U)^2]}{|a|}<0
\]
so a first-order term remains in the vector error. Supplements~\ref{sec:gaussprep}--\ref{sec:flatnew} prove the expansion, and Corollary~\ref{cor:gauss} gives the first-order coefficient.

To isolate the role of $a$, we vary the covariance while keeping the limiting law fixed. Take independent $V_0\sim N(0,\II)$ and $Z\sim N(0,1)$, fix the response curve $m$, and set
\[
 \beta_0=0,\qquad X=Z,\qquad V=V_0+aZ,\qquad a\in\R^d.
\]
Since $\Sigma_0=\II$, the limiting law is that of $\ell U_*$ for every $a$. Yet $\Cov(V,Z)=a$, so \eqref{eq:normal-rates} gives a vector error $\Delta_n$ of $O(n^{-2/3})$ when $a=0$ and $\Theta(n^{-1/3})$ when $a\ne0$.

\begin{table}[htbp]
\centering
\caption{First Wasserstein distances across models for rule~\msruleref{uniform} (independent uniform direction).}\label{tab:rates}
{\small
\setlength{\tabcolsep}{0pt}\renewcommand{\arraystretch}{1.15}
\begin{tabular*}{\linewidth}{@{\extracolsep{\fill}}llccl@{}}
\toprule
\key{Model} & \key{Condition} & \key{Radius} $\rho_n$ & \key{Vector} $\Delta_n$ & \key{Result}\\ \midrule
Uniform spherical & $\E[D\mid V,X]=-X$ & $\asymp n^{-2/3}$ & $\asymp n^{-2/3}$ & Thm.~\ref{thm:sharp}\\ \midrule
Modified response & $b(t)=t|t|^\alpha$ ($0<\alpha<2$) & $\asymp n^{-\alpha/3}$ & $\asymp n^{-\alpha/3}$ & Thm.~\ref{thm:drift}\\
& $b(t)=t^3\log(1/|t|)$ & $\asymp n^{-2/3}\log n$ & $\asymp n^{-2/3}\log n$ & Thm.~\ref{thm:drift}\\ \midrule
Gaussian covariates & $\Cov(V,Z)=0$ & $O(n^{-2/3})$ & $O(n^{-2/3})$ & Thm.~\ref{thm:main}\\
& $\Cov(V,Z)\ne0$ & $O(n^{-2/3})$ & $\asymp n^{-1/3}$ & Thm.~\ref{thm:main}\\ \bottomrule
\end{tabular*}
\par\smallskip
\noindent\parbox{\linewidth}{Here $\asymp$ indicates matching upper and lower bounds and $O$ an upper bound. For the modified response in Section~\ref{sec:drift} we use $\E[D\mid V,X]=-X-c\,b(X)\chi(X)$. For Gaussian covariates we set $Z=X-V^\top\beta_0$.}}
\end{table}

\section{Proof outline for Theorem \texorpdfstring{\ref*{thm:sharp}}{2.1}}\label{sec:proof}
For rule~\msruleref{uniform} in the uniform spherical model, the key assertion of Theorem~\ref{thm:sharp} is that, for each fixed $q\ge0$,
\[
 \|\mu_n-\mu_*-n^{-2/3}\Xi\|_{(q)}=o(n^{-2/3}),\qquad \Xi\ne0.
\]

Bounding the expected displacement of a maximizer can obscure cancellation in the difference between the two laws. {\msrevisioncolor Consider two coupled maximizers $U',Y'$ taking values in $\{x,y\}$ for distinct $x,y\in\R^d$. Put $p=\PP(U'=x,Y'=y)$ and $p'=\PP(U'=y,Y'=x)$.} The expected distance between the maximizers is $|x-y|(p+p')$, whereas the first Wasserstein distance between the laws is $|x-y|\,|p-p'|$. Every coupling has mismatch probability at least $|{\msrevisioncolor \PP(U'=x)-\PP(Y'=x)}|=|p-p'|$. Matching the common mass at each point attains this bound.

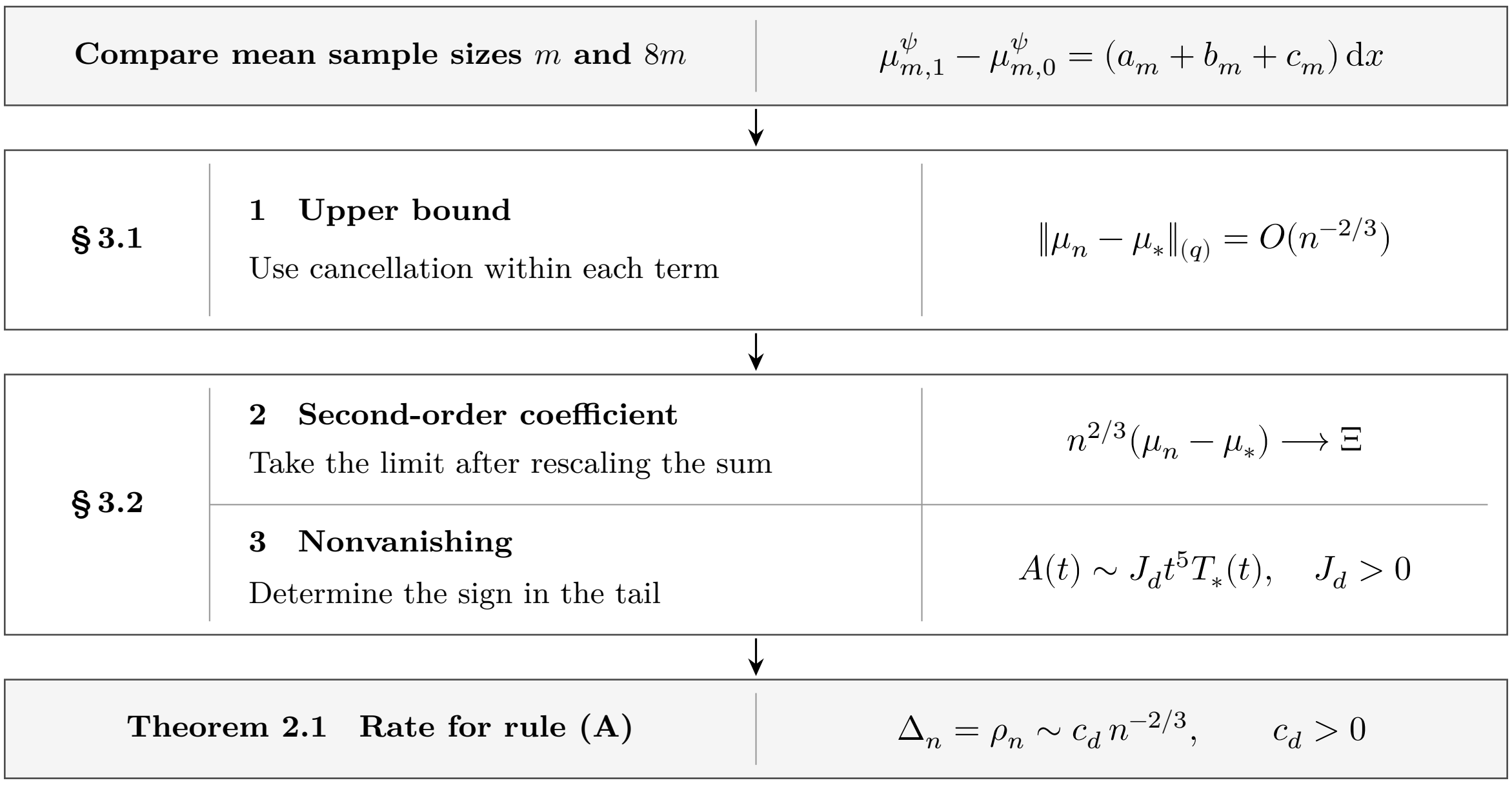
\begin{figure}[htbp]
\centering
\begin{tikzpicture}[msdiagram]
\msProofFrame
\msProofPath{77}
\msProofTop{Compare mean sample sizes $m$ and $8m$}
  {$\mu_{m,1}^{\psi}-\mu_{m,0}^{\psi}=(a_m+b_m+c_m)\dd x$}
\foreach \x in {21,94}{
  \draw[msruleline] (\x,17.5) -- (\x,34.5);
  \draw[msruleline] (\x,42.5) -- (\x,68.5);
}
\draw[msruleline] (21,55.5) -- (152,55.5);
\node[mshead] at (10.5,26) {\mssection{decomp}};
\node[mshead] at (10.5,55.5) {\mssection{coef-existence}};
\node[mshead,anchor=west] at (25,22.9) {1\quad Upper bound};
\node[mstxt,anchor=west] at (25,29.1) {Use cancellation within each term};
\node[msformula] at (124,26) {$\|\mu_n-\mu_*\|_{(q)}=O(n^{-2/3})$};
\node[mshead,anchor=west] at (25,45.4) {2\quad Second-order coefficient};
\node[mstxt,anchor=west] at (25,51.1) {Take the limit after rescaling the sum};
\node[msformula] at (124,48.25) {$n^{2/3}(\mu_n-\mu_*)\longrightarrow\Xi$};
\node[mshead,anchor=west] at (25,59.9) {3\quad \hyperref[sec:sharpProof]{Nonvanishing}};
\node[mstxt,anchor=west] at (25,65.6) {Determine the sign in the tail};
\node[msformula] at (124,62.75) {$A(t)\sim J_dt^5 T_*(t),\quad J_d>0$};
\msProofResult{\msref{thm:sharp}{Theorem~}\quad Rate for rule~\msruleref{uniform}}
  {$\Delta_n=\rho_n\sim c_d\,n^{-2/3},\qquad c_d>0$}
\end{tikzpicture}
\caption{Proof of Theorem~\ref{thm:sharp}. {\msrevisioncolor Section~\ref{sec:decomp} defines the interpolating law $\mu_{m,\tau}^{\psi}$ and the terms $a_m,b_m,c_m$. Section~\ref{sec:coef-existence} shows that their contributions do not cancel completely by comparing $A(t)$ with $t^5T_*(t)$, where $T_*(t)=\PP(|U_*|>t)$ and the limiting ratio is $J_d>0$.}}
\label{fig:overview}
\end{figure}

We therefore compare signed measures. In Figure~\ref{fig:overview}, Step 1 bounds three terms separately (Section~\ref{sec:decomp}). Steps 2 and 3 identify the limit of their rescaled sum and prove that it is nonzero (Section~\ref{sec:coef-existence}).

\subsection{An upper bound on the distributional approximation error}\label{sec:decomp}
We compare the expected maxima at two sample sizes. Differentiating the two terms in this comparison yields information about the extreme projections of the maximizing set. A third term accounts for the point selected by rule~\msruleref{uniform}.

We interpolate between Poisson samples with {means $m$ and $8m$ for real $m>0$}. This eightfold increase halves the score increment from $2\delta$ to $\delta$, where $\delta=(8m)^{-1/3}$. For $\tau\in[0,1]$, {draw independent counts $N_1,N_2\in\mathbb N_0$}
\[
 N_1\sim\operatorname{Pois}(8m\tau),\qquad
 N_2\sim\operatorname{Pois}\bigl(m(1-\tau)\bigr).
\]
Independently of these counts, generate two independent samples from the model in Section~\ref{sec:setting}, with scores $S^{(1)},S^{(2)}$. {Define the local score $G_{m,\tau}:B_\xi\to\delta\Z$ on the search ball specified below by}
\[
 G_{m,\tau}(x):=\sum_{\ell=1}^2\ell\delta
 \big\{S^{(\ell)}_{N_\ell}(\ell\delta x)-S^{(\ell)}_{N_\ell}(0)\big\}.
\]
Only two-unit observations remain at $\tau=0$ and only one-unit observations at $\tau=1$.

We average over the center of a common search ball to control high frequencies in Fourier inversion (Appendix~\ref{a:E66}). Choose a smooth radial {probability density $\psi:\R^d\to[0,\infty)$} supported on the unit ball. Draw independent $\xi\sim\psi$ and $\Theta\sim\sigma$, independently of both samples and $N_1,N_2$. Assume $1/(16\delta)>1$ and use the same search ball $B_\xi=B(\xi,1/(16\delta))$ throughout the interpolation. {Since $|\xi|\le1$ almost surely, $\ell\delta x\in B(0,1/2)$ for $x\in B_\xi$ and $\ell=1,2$. Let $K_{m,\tau}^\xi\subset\overline B_\xi$ be the nonempty compact set obtained by taking the closure} of the union of open cells in $B_\xi$ on which $G_{m,\tau}$ is maximal. {Under rule~\msruleref{uniform} define the selected point $U_{m,\tau}^\xi\in K_{m,\tau}^\xi$ and its law $\mu_{m,\tau}^\psi\in\mathcal P(\R^d)$ by}
\[
 U_{m,\tau}^\xi\in\argmax_{x\in K_{m,\tau}^\xi}\Theta^\top x,\qquad
 \mu_{m,\tau}^\psi:=\Law(U_{m,\tau}^\xi).
\]
Thus, for any Borel set $A\subseteq\R^d$, we have $\mu_{m,\tau}^\psi(A)=\int_{\R^d}\PP(U_{m,\tau}^z\in A)\psi(z)\dd z$.

To differentiate the expected maximum with respect to $\tau$, we first compute the effect of adding one observation. An observation of type $\ell$ defines a hyperplane {$(v,t)=(V,X/(\ell\delta))\in\sph^{d-1}\times\R$}. On its two sides $v^\top x\gtrless t$, take the suprema over open cells in $B_\xi$ of the process $G_{m,\tau}$ and denote them by $G_+,G_-$, respectively. {When both sides are nonempty, $G_\pm\in\delta\Z$ and adding} an observation with response $s=\pm1$ changes the integer gap {$M:=(G_+-G_-)/\delta\in\Z$} to $M+\ell s$.

We perturb the response probabilities so that a derivative of the expected maximum encodes the extreme projections of the maximizing set. For $\eta\in\R^d$ and $\rho=|\eta|$, hold the hyperplanes fixed and, only for $|t|\le3/(8\delta)$, perturb the response probabilities to
\[
 \PP_\lambda(D=s\mid V,t,\ell)=\tfrac12-\tfrac12\ell\delta s\,u_\lambda(t),\qquad
 u_\lambda(t)=t+\lambda g_\rho(t),\qquad g_\rho(t)=-2\rho\sin(\rho t).
\]
{For fixed $\rho\ge0$, both $u_\lambda$ and $g_\rho$ map $\R$ to $\R$. We view $J_\tau$, $\mathcal A_\tau$ and $\mathcal B_\tau$ below as real functions of $\lambda$ near zero, suppressing $\rho$.} Taking the supremum over open cells and averaging also over the center $\xi$, set $J_\tau(\lambda):=\E_{\tau,\lambda}^\psi[\sup_{x\in B_\xi}G_{m,\tau}(x)]$.

With $z_+=\max\{z,0\}$, adding this observation changes the maximum by
\[
 \delta\big\{(M+\ell s)_+-M_+-\ell s\oneb{t<0}\big\}.
\]
The last term subtracts the change at the origin. {Use the product measure $\dd\nu=\dd\sigma(v)\dd t/2$ on $\sph^{d-1}\times\R$. Planes with $|t|>3/(8\delta)$ miss $B_\xi$ and contribute zero.} {On this band the two hyperplane intensities} are $\tau\delta^{-2}\dd\nu$ and $(1-\tau)(2\delta)^{-2}\dd\nu$. Integrating the expected increments against the $\tau$-derivatives of these intensities gives $\partial_\tau J_\tau(\lambda)$.

For $|M|\ge2$, one observation can produce a tie but cannot reverse the order. The increment is then linear in $\ell s$. Its conditional expectation is proportional to $\ell^2$ since $\E_\lambda[\ell D\mid V,t,\ell]=-\ell^2\delta u_\lambda(t)$. The intensity derivatives have ratio $1:(-1/4)$, so these contributions cancel. {Only ties and unit gaps remain. Define $\gamma:\Z\to\{-1,0,2\}$ and $b:\Z\to\{-1,0,1\}$ on integer gaps by}
\[
 \gamma(k)=2\oneb{k=0}-\oneb{|k|=1},\qquad b(k)=\oneb{k=-1}-\oneb{k=1}.
\]
{If either side is empty, take the increment and both integrands below to be zero.} The common and asymmetric parts of the response probabilities give the two terms in the following identity (Proposition~\ref{be:ladder} with $k=2$).
\[
 \partial_\tau J_\tau(\lambda)
 =\underbrace{\frac{1}{8\delta}\E_{\tau,\lambda}^\psi\!\int\gamma(M)\dd\nu}_{\displaystyle\mathcal A_\tau(\lambda)}
 +\underbrace{\frac14\E_{\tau,\lambda}^\psi\!\int u_\lambda(t)b(M)\dd\nu}_{\displaystyle\mathcal B_\tau(\lambda)} .
\]

To recover the law of the selected maximizer, we first relate $\partial_\lambda J_\tau(0)$ to the extreme projections of the maximizing set. At either endpoint $\tau\in\{0,1\}$, all observations have the same step size. Set $K=K_{m,\tau}^\xi$ and draw $v\sim\sigma$ independently of all other variables. For almost every cut through the ball, $M\ge0$ if and only if $t<\max_{x\in K}v^\top x$. Likewise, $M>0$ if and only if $t<\min_{x\in K}v^\top x$. Since $g_\rho(t)=2\,\frac{\ddo}{\ddo t}\cos(\rho t)$, integrating over $t$ recovers the cosines at these projections. Their expectations agree by symmetry of $v$. {Proposition~\ref{be:ladder} gives the identity for $T_\tau:[0,\infty)\to\R$. Rotation invariance makes the characteristic function $\widehat\mu_{m,\tau}^\psi:\R^d\to\mathbb C$ radial and real.}
\[
 \begin{aligned}
 T_\tau(\rho)&:=\E_{\tau,0}^\psi\!\left[\cos\!\left(\rho\max_{x\in K}v^\top x\right)\right]
 =1-\partial_\lambda J_\tau(0),\\
 \widehat\mu_{m,\tau}^\psi(\eta)&:=\int_{\R^d}e^{i\eta^\top x}\mu_{m,\tau}^\psi(\dd x)
 =\E_{\tau,0}^\psi[\cos(\rho v^\top U_{m,\tau}^\xi)].
 \end{aligned}
\]
The quantity $T_\tau$ uses the largest projection along $v$. Under rule~\msruleref{uniform}, we instead select a maximizer along an independent direction $\Theta$ and project this point onto $v$. {Denote the resulting difference by $S_\tau:[0,\infty)\to\R$, where $S_\tau(\rho)=\widehat\mu_{m,\tau}^\psi(\eta)-T_\tau(\rho)$ and the subscript denotes interpolation time.} {Define the radial functions $a_m,b_m,c_m:\R^d\to\R$ by inverting the following Fourier transforms}
\begin{equation}
 \begin{aligned}
 \widehat a_m(\eta)&:=-\int_0^1\partial_\lambda\mathcal A_\tau(0)\dd\tau,\qquad
 \widehat b_m(\eta):=-\int_0^1\partial_\lambda\mathcal B_\tau(0)\dd\tau,\\
 \widehat c_m(\eta)&:=S_1(\rho)-S_0(\rho).
 \end{aligned}
 \label{eq:abc-definition}
\end{equation}
In $\mathcal B_\tau$ we differentiate both the law of the observations and $u_\lambda(t)$ (see \eqref{be:mix}). The series representation of expectations for a Poisson sample of finite intensity allows us to interchange the mixed derivatives. Hence
\[
 \widehat\mu_{m,1}^\psi(\eta)-\widehat\mu_{m,0}^\psi(\eta)
 =-\int_0^1\partial_\lambda\partial_\tau J_\tau(0)\dd\tau+S_1(\rho)-S_0(\rho)
 =\widehat a_m(\eta)+\widehat b_m(\eta)+\widehat c_m(\eta).
\]
{\msrevisioncolor For $j=0,1$, let $\mathcal W_j\ge0$ be the random half-width of the set within $j$ levels of the maximum, averaged over directions as in Supplement~\ref{be:tools}.} Then $\int\gamma(M)\dd\nu=3\mathcal W_0-\mathcal W_1$. {\msrevisioncolor Equations \eqref{eq:S7} and \eqref{eq:S35} define $C_W^\psi,R_{Q,\tau},R_{Y,\tau}$ and $\mathcal R$ as real functions of the frequency $\rho$, here taken nonnegative. The first integrates the covariance of $3\mathcal W_0-\mathcal W_1$ with the likelihood score for $\sin(\rho\,\cdot)$ over $\tau$. In $\mathcal B_\tau$ the labels $Q$ and $Y$ indicate differentiation of the law and of $u_\lambda$, respectively. The label $Q$ is unrelated to the selection rule.} Using $g_\rho=-2\rho\sin(\rho\,\cdot)$ and \eqref{eq:S35} gives
\[
 \widehat a_m=\frac{\rho}{4\delta} C_W^\psi(\rho),\quad
 \widehat b_m=-\frac14\int_0^1 (R_{Q,\tau}+R_{Y,\tau})\dd\tau,\quad
 \widehat b_m+\widehat c_m=\mathcal R(\rho).
\]
By \eqref{eq:S38} and \eqref{eq:S8} all three transforms are integrable. {For $f=a_m,b_m,c_m$ we abbreviate $\widehat f(\rho {\msrevisioncolor \mathbf e_1})$ to $\widehat f(\rho)$ and use $f(x)=(2\pi)^{-d}\int_{\R^d}e^{-i\eta^\top x}\widehat f(\eta)\dd\eta$. Fourier inversion yields}
\begin{equation}
 \mu_{m,1}^\psi-\mu_{m,0}^\psi=(a_m+b_m+c_m)\dd x.
 \label{eq:one-step-law}
\end{equation}

By \eqref{eq:one-step-law}, it suffices to bound $a_m$, $b_m$ and $c_m$ separately. Table~\ref{tab:four-terms} identifies the cancellation used to bound each term in \eqref{eq:abc-definition}.

\begin{table}[htbp]
\centering
\caption{The three terms in a single comparison of laws and the sources of cancellation}\label{tab:four-terms}
{\small
\setlength{\tabcolsep}{0pt}\renewcommand{\arraystretch}{1.32}
\begin{tabular*}{\linewidth}{@{\extracolsep{\fill}}clll@{}}
\toprule
\key{Term} & \key{Fourier transform} & \key{Source} & \key{Cancellation}\\ \midrule
$a_m$ & $-\int_0^1\partial_\lambda\mathcal A_\tau(0)\dd\tau$ & Common weight $1/2$ & Second difference at gaps $0,\pm1$\\
$b_m$ & $-\int_0^1\partial_\lambda\mathcal B_\tau(0)\dd\tau$ & Response imbalance & Reversal of unit gaps\\
$c_m$ & $S_1(\rho)-S_0(\rho)$ & Selection direction & Two-point reduction and reflection\\ \bottomrule
\end{tabular*}}
\end{table}

The factor $\delta^{-1}$ in $\widehat a_m$ requires control of $C_W^\psi$ to order $\delta^3$. The second difference defined by $\gamma$ eliminates the constant and linear terms in the gap. In Supplement~\ref{sec:split} we insert observations to transfer differences in the gap to differences in observation counts while retaining the constraints that the candidates attain the maximum. For $b_m$ we compare the two orientations of a unit gap. Insertion changes both the count weights and the event that the candidates attain the maximum. A change in the latter requires a third candidate, whose contribution we bound by reflecting the sample and the inserted hyperplane together. For $c_m$ we approximate the set of maximizers by two points and pair configurations at reflected positions to cancel the first-order change.

Write $\|f\|_{(q)}:=\|f(x)\dd x\|_{(q)}$. The derivative bounds in \eqref{eq:S8} allow us to apply \eqref{eq:S24} separately to $b_m,c_m$. For each fixed $q\ge0$ both norms are $O_q(\delta^2)$. The proof of Proposition~\ref{be:oct} bounds the difference between the two endpoint laws by the same order before restoring the original center. Hence \eqref{eq:one-step-law} gives
\[
 \|a_m\|_{(q)}+\|b_m\|_{(q)}+\|c_m\|_{(q)}\lesssim_q m^{-2/3}.
\]
For $m_j=8^jn$, $j\ge0$, sum \eqref{eq:one-step-law} over $j$. The sum telescopes once the original search balls are restored, giving the limiting law minus the initial law. The error from restoring the balls decays faster than any inverse power of the sample size. The error from returning to a fixed sample size is $O_q(n^{-1})$ (Supplement~\ref{a:M68}, equation~\eqref{eq:P6}).{ Thus for every fixed $q\ge0$ we have the following expansion with remainder $\varepsilon_n\in\mathcal M(\R^d)$.}
\[
 \mu_n-\mu_*=-\sum_{j=0}^\infty(a_{m_j}+b_{m_j}+c_{m_j})\dd x+\varepsilon_n,
 \qquad \|\varepsilon_n\|_{(q)}=o(n^{-2/3}).
\]
Since $\sum_{j\ge0}m_j^{-2/3}=\tfrac43 n^{-2/3}$, we obtain $\|\mu_n-\mu_*\|_{(q)}=O(n^{-2/3})$.

\subsection{Second-order expansion and optimality of the rate}\label{sec:coef-existence}\label{sec:sharpProof}
To detect cancellation across the three terms, we study the limit of their signed sum. Set $\tilde h=(8n)^{-2/3}$, the square of the finer increment, {and define the signed measure}
\begin{equation}
 \Gamma_{\tilde h}:=\frac{\mu_{n,1}^\psi-\mu_{n,0}^\psi}{\tilde h}
 =\frac{(a_n+b_n+c_n)\dd x}{\tilde h}.
 \label{eq:gamma-def}
\end{equation}
Supplement~\ref{sec:opt} makes the same comparison at fixed sample sizes and divides by the square of the coarser increment, $n^{-2/3}=4\tilde h$. {Set $\nu_n=n^{2/3}(\mu_n-\mu_*)$. The measures $\Gamma_{\tilde h},\nu_n$ and $\mathfrak D_n$ below belong to $\mathcal M(\R^d)$ and have finite $\|\cdot\|_{(q)}$ for every fixed $q\ge0$. In each such norm the preceding bounds give}
\begin{equation}
 \mathfrak D_n:=n^{2/3}(\mu_{8n}-\mu_n)
 =\tfrac14\nu_{8n}-\nu_n=\tfrac14\Gamma_{\tilde h}+o(1).
 \label{eq:main-step-scale}
\end{equation}
At each $\rho\ge0$, the limits of $\widehat a_n,\widehat b_n,\widehat c_n$ divided by $\tilde h$ are, respectively,
\begin{equation}
 \frac{\rho}{4} C_\infty(\rho),\qquad
 -\frac{F_Q(g_\rho)+F_Y(g_\rho)}{2},\qquad
 3\widehat g_d(\rho).
 \label{eq:main-step-terms}
\end{equation}
{{\msrevisioncolor We restrict the odd function $C_\infty:\R\to\R$ of Supplement~\ref{sec:pairlim} to $\rho\ge0$. For the even Schwartz function $g_d:\R\to\R$ in \eqref{eq:gaplaw}, $\widehat g_d(\rho)=\int_{\R}e^{i\rho t}g_d(t)\dd t$ is a one-dimensional Fourier transform.}} For the first term, only even levels occur at $\tau=0$. For $\tau=\tilde h w$ with $w\ge0$ fixed, we track the parity of the number of one-unit observations separating the two candidates. Combining this contribution with that from times bounded away from zero gives $C_\infty=\lim\tilde h^{-3/2} C_W^\psi$ (equations \eqref{eq:S38} and \eqref{eq:cwparity}, Theorem~\ref{thm:cw5}). {\msrevisioncolor The real functionals $F_Q,F_Y$ in \eqref{eq:pairlim} act on smooth odd $g:\R\to\R$ for which $g,g^\prime$ grow at most polynomially. They compare Gaussian maxima on opposite sides of a hyperplane.} For the third term we apply \eqref{eq:gaplaw} at $n,8n$. By \eqref{eq:P4} the difference in search balls contributes $o(\tilde h)$, so the leading terms of $S_0,S_1$ are $-4\tilde h\widehat g_d,-\tilde h\widehat g_d$, respectively.

Equations~\eqref{be:profile24}, \eqref{eq:P6} and \eqref{eq:main-step-scale} give relative compactness of $\Gamma_{\tilde h}$ in each weighted norm (Proposition~\ref{pr:secondcompact}). {\msrevisioncolor At $\eta\in\R^d$ with $|\eta|=\rho$, the Fourier transform of any subsequential limit equals the sum in \eqref{eq:main-step-terms}. For the radial Schwartz function $f_d:\R^d\to\R$ in \eqref{eq:cw5}, this sum is} $-3\widehat f_d(\rho {\msrevisioncolor \mathbf e_1})$. Uniqueness of the Fourier transform therefore yields, for $\Xi(\dd x)=f_d(x)\dd x$,
\begin{equation}
 \|\Gamma_{\tilde h}+3\Xi\|_{(q)}\longrightarrow0 .
 \label{eq:gamma-limit}
\end{equation}
Thus $\mathfrak D_n\to-3\Xi/4$. Iterating \eqref{eq:main-step-scale} and using the uniform bound from Section~\ref{sec:decomp} to pass the limit through the sum gives
\begin{equation}
 n^{2/3}(\mu_n-\mu_*)=-\sum_{j=0}^\infty 4^{-j}\mathfrak D_{8^jn}
 \longrightarrow \frac34\sum_{j=0}^\infty4^{-j}\Xi=\Xi
 \label{eq:telescoped-limit}
\end{equation}
in weighted total variation.

To show that the three contributions to $\Xi$ do not cancel, we evaluate $\Xi$ on balls of increasing radius. Set $A(t)=\Xi(\overline B(0,t))$ and $T_*(t)=\PP(|U_*|>t)$. Since $\Xi$ has total mass zero by \eqref{eq:cw5}, $A(t)=-\Xi(\{x:|x|>t\})$. A negative correction in the tail thus gives a positive correction for the ball. Equation \eqref{eq:hardgauss} and Theorem~\ref{thm:sharp6}, equation~\eqref{eq:ratio40}, give
\begin{equation}
 \log T_*(t)=-I_dt^3+o(t^3),\qquad
 A(t)=(J_d+o(1))t^5 T_*(t),\qquad I_d,J_d>0 .
 \label{eq:weight-main}
\end{equation}
Here $I_d$ is the minimum cost of shifting the mean of the Gaussian field so that the unit vector ${\msrevisioncolor \mathbf e_1}$ maximizes the mean score. {For the minimum-norm shift $g$ in the real space $L^2(\sph^{d-1}\times\R,\nu)$ subject to \eqref{eq:mdcontact},} equation~\eqref{eq:mdsign} gives $I_d=\|g\|_2^2/2$ and $24J_d=\int(4t g^3-g^4)\dd\nu>0$. {Here $\|g\|_2$ is its $L^2(\nu)$ norm and $t$ in the integral is the intercept in $\dd\nu=\dd\sigma(v)\dd t/2$.} To evaluate the sum of the three terms, we write it as integrals over ties on a grid. Conditional on $|U_*|\ge R$, each fixed linear functional of the rescaled Gaussian noise concentrates around its value at the shift $g$ rotated to the direction of $U_*$ (Proposition~\ref{pr:dircoef}). The contact condition \eqref{eq:mdcontact} cancels the projection terms, leaving $-24J_d$ (equations \eqref{eq:transfer6} and \eqref{eq:ref6}).

Since $J_d>0$, \eqref{eq:weight-main} gives $A(t)>0$ for all sufficiently large $t$. Hence $\Xi\ne0$ and $c_d=\int_0^\infty|A(t)|\dd t>0$. We obtain $\Delta_n=\rho_n\sim c_d n^{-2/3}$ by \eqref{be:metrics}.

For the next section we need a radial test that detects the tail correction even after the selection rule changes. Exponential weights concentrate the comparison at large radii. {Fix $H>2b_*+1$ with $b_*=(3I_d)^{-1/2}$. For each deterministic $R>0$ define $F_R:\R^d\to[1,e^{HR^3}]$ by} $F_R(x)=\exp\{R^2\min(|x|,HR)\}$ {and set $D_R=\E F_R(U_*)\in[1,e^{HR^3}]$}. Then
\[
 \int F_R\dd\Xi=-\int_0^{HR}R^2 e^{R^2t} A(t)\dd t,\qquad
 D_R-1=\int_0^{HR}R^2 e^{R^2t} T_*(t)\dd t .
\]
After the substitution $t=Rb$, the weight in the second integral concentrates at the maximizer of $b-I_db^3$, namely $b_*$. Taking the ratio of the two integrals and using \eqref{eq:weight-main} gives (see \eqref{merge:baseline})
\begin{equation}
 \lim_{R\to\infty}\frac{\int F_R\dd\Xi}{R^5D_R}
 =-J_d b_*^5<0 .
 \label{eq:sph-sign}
\end{equation}
\section{Proof outline for Theorem \texorpdfstring{\ref*{thm:rules}}{2.3}}\label{sec:uniform}
Under translation equivariance, moving the set of maximizers without changing its shape leaves the law of the selected point relative to its center unchanged. We use this restriction to determine the order of the radial error, then symmetrize by reflection through the origin to bound the vector error.

Two configurations illustrate how translation equivariance limits the effect of selection on the radius. For $u\in\sph^{d-1}$, suppose that the sets
\[
 K_-=\{-2u,-u\},\qquad K_+=\{u,2u\}=K_-+3u
\]
occur with probabilities $1-\alpha$ and $\alpha$, where $0<\alpha<1$. The probability of selecting the point with larger projection along $u$, {denoted by $p\in[0,1]$}, is the same in both configurations. This point is closer to the origin in $K_-$ and farther away in $K_+$. {For a radial test $F:\R^d\to\R$ given by $F(x)=f(|x|)$ with measurable $f:[0,\infty)\to\R$,} the change in expectation relative to rule~\msruleref{uniform} ($p=1/2$) is therefore
\[
 (2\alpha-1)(p-1/2)\{f(2)-f(1)\}.
\]
If $\alpha=1/2$, the two changes cancel for every $p$. If the rule is also reflection equivariant, $K_+=-K_-$ interchanges the roles of the endpoints, forcing $p=1-p$ and hence $p=1/2$.

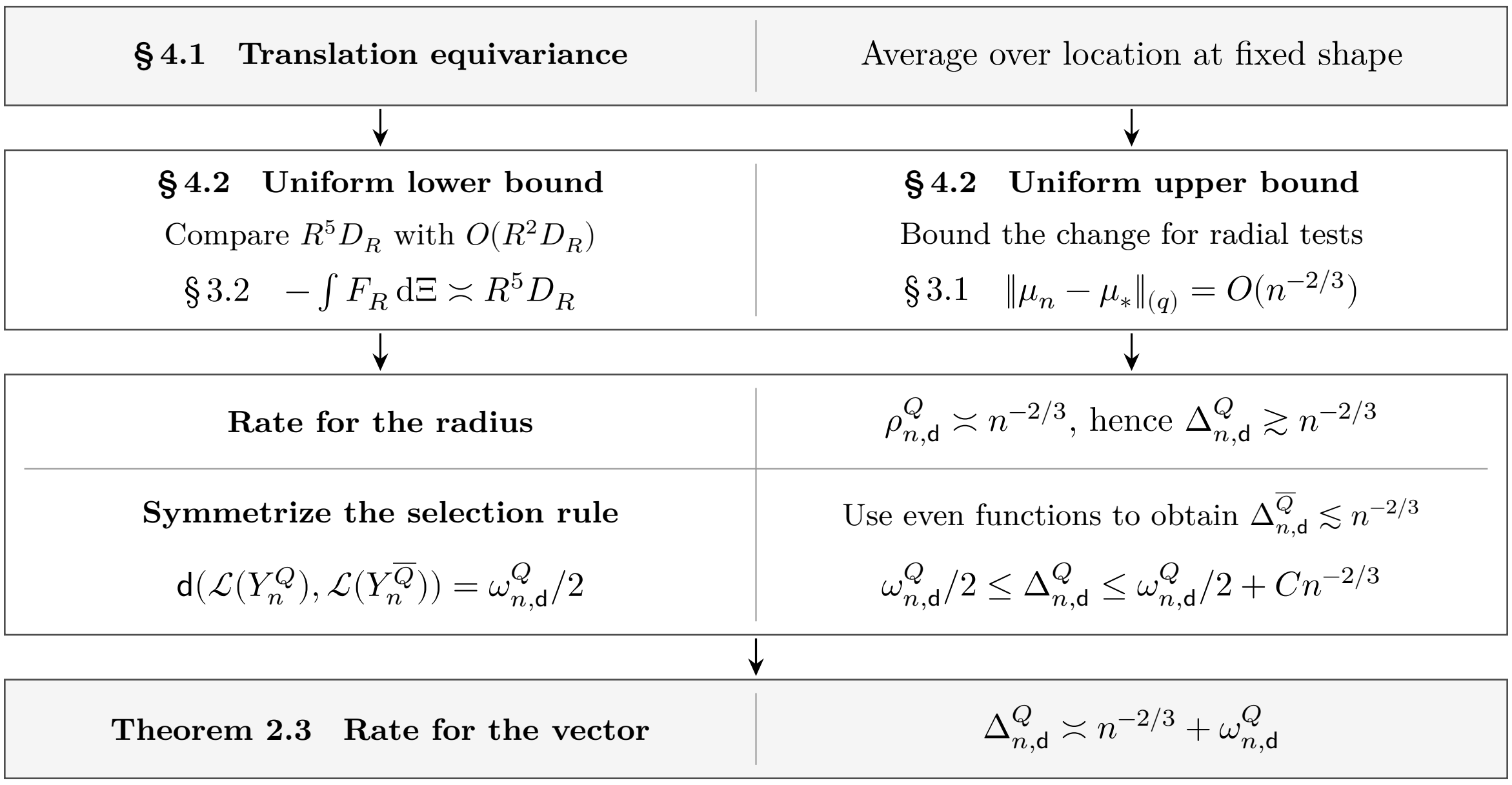
\begin{figure}[htbp]
\centering
\begin{tikzpicture}[msdiagram]
\msProofFrame
\msProofPath{38.5}
\msProofPath{115.5}
\msProofTop{\mssection{shape-compare}\quad Translation equivariance}
  {Average over location at fixed shape}
\draw[msruleline] (77,17.5) -- (77,34.5);
\node[mshead] at (38.5,19.8) {\mssection{uniform-lower}\quad Uniform lower bound};
\node[mshead] at (115.5,19.8) {\mssection{uniform-upper}\quad Uniform upper bound};
\node[mstxt] at (38.5,25.6) {Compare $R^5D_R$ with $O(R^2D_R)$};
\node[mstxt] at (115.5,25.6) {Bound the change for radial tests};
\node[msformula] at (38.5,31.8) {\mssection{sharpProof}\quad $-\int F_R\dd\Xi\asymp R^5 D_R$};
\node[msformula] at (115.5,31.8) {\mssection{decomp}\quad $\|\mu_n-\mu_*\|_{(q)}=O(n^{-2/3})$};
\draw[msruleline] (77,42.5) -- (77,68.5);
\draw[msruleline] (2,51.5) -- (152,51.5);
\node[mshead] at (38.5,46.25) {Rate for the radius};
\node[msformula] at (115.5,46.25) {$\rho_{n,\mathsf d}^Q\asymp n^{-2/3}$, hence $\Delta_{n,\mathsf d}^Q\gtrsim n^{-2/3}$};
\node[mshead] at (38.5,56.6) {Symmetrize the selection rule};
\node[mstxt] at (115.5,56.6) {Use even functions to obtain $\Delta_{n,\mathsf d}^{\overline Q}\lesssim n^{-2/3}$};
\node[msformula] at (38.5,64.6) {$\mathsf d(\Law(Y_n^Q),\Law(Y_n^{\overline Q}))=\omega_{n,\mathsf d}^Q/2$};
\node[msformula] at (115.5,64.6) {$\omega_{n,\mathsf d}^Q/2\le\Delta_{n,\mathsf d}^Q\le\omega_{n,\mathsf d}^Q/2+Cn^{-2/3}$};
\msProofResult{\msref{thm:rules}{Theorem~}\quad Rate for the vector}
  {$\Delta_{n,\mathsf d}^Q\asymp n^{-2/3}+\omega_{n,\mathsf d}^Q$}
\end{tikzpicture}
\caption{Proof of Theorem~\ref{thm:rules}. The radial lower bound holds for every translation-equivariant rule. {\msrevisioncolor For the vector upper bound, the symmetrized kernel $\overline Q$ defined at the end of Section~\ref{sec:uniform-upper} reduces the comparison to even tests, which may depend on direction.} Both arguments apply to $W_1$ and $d_{\rm TV}$.}
\label{fig:selection-map}
\end{figure}

For the actual set $K_n$, shape may convey some information about location. We therefore average over location before bounding the gain in expectation from a selection rule that depends on shape. Denote the points selected by rule~\msruleref{uniform} and by $Q\in\mathcal Q_{\mathrm{tr}}$ by $U_n,Y_n^Q$, respectively. Write
\[
 \E F(U_*)-\E F(Y_n^Q)
=\underbrace{\E F(U_*)-\E F(U_n)}_{\text{error under rule (A)}}-\underbrace{\{\E F(Y_n^Q)-\E F(U_n)\}}_{\text{gain from changing the rule}}.
\]
For the radial lower bound in the upper part of Figure~\ref{fig:selection-map}, we construct a test function for which the first term strictly exceeds the maximum gain over all admissible rules. For the upper bound, we control the absolute gain over the entire class of test functions defining the distance.

% Split the common radial comparison from the vector conclusions.

\subsection{Averaging over location at fixed shape}\label{sec:shape-compare}
Averaging $|F(Y_n^Q)-F(U_n)|$ precludes cancellation between differences of opposite signs. Bounding the gain by the diameter gives only $\E[\diam K_n]\asymp n^{-1/3}$ even for $1$-Lipschitz functions (Proposition~\ref{pr:allrules}). To capture the cancellation we fix the shape and average over location.

{Let $c:\mathcal K_d\to\R^d$ map a set to the center of its smallest enclosing ball and put $\mathcal K_0=\{T\in\mathcal K_d:c(T)=0\}$. We call $T_n=K_n-c(K_n)\in\mathcal K_0$ the shape,} retaining both scale and orientation. By translation equivariance, for every Borel set $B$,
\begin{equation}
\PP(Y_n^Q-{c(K_n)}\in B\mid\text{sample})=Q(K_n,{c(K_n)}+B)=Q(T_n,B).
 \label{eq:kernel-conditional}
\end{equation}
Thus, {given a shape $T\in\mathcal K_0$}, the relative position of the selected point has the same distribution for every location of the center. {For radial Lipschitz $F:\R^d\to\R$, use a regular conditional law of $c(K_n)$ given $T_n$ to define $g_T:T\to\R$ for $\Law(T_n)$-almost every $T$ by}
\[
 g_T(x):=\E[F({c(K_n)}+x)\mid T_n=T].
\]
By \eqref{eq:kernel-conditional}, the conditional expectation $\E[F(Y_n^Q)\mid T_n=T]$ is the average of $g_T$ under $Q(T,\cdot)$. Translation equivariance requires averaging over the center \emph{before} maximizing over $x\in T$. {The largest gain over rule~\msruleref{uniform} is the following real-valued functional of $F$.}
\begin{equation}
 \mathcal G_n(F):=\sup_{Q\in\mathcal Q_{\mathrm{tr}}}
 \{\E F(Y_n^Q)-\E F(U_n)\}
 =\E\max_{x\in T_n}g_{T_n}(x)-\E F(U_n)
 \label{eq:selection-gain}
\end{equation}
(Appendix~\ref{L:sec:reduce}). Indeed, the measurable maximum theorem gives a measurable selection rule that assigns a maximizer to each shape. Translating the selected point by the center yields a translation-equivariant rule. Maximizing before averaging would allow the rule to depend on the center. For a strictly increasing function of the radius, this would yield rule~\msruleref{outer}.

To see how this order of operations leads to cancellation, {choose an ordered diameter pair $(x_T,y_T)\in T^2$ measurably for each shape. Set $v(T)=(x_T-y_T)/2$, so $v:\mathcal K_0\to\R^d$. Translating the pair for $T_n$ by $c(K_n)$ gives endpoints $X_n^\pm=P_n\pm v(T_n)\in\R^d$ with midpoint $P_n\in\R^d$, generally distinct from $c(K_n)$.} Translating a set with midpoint $p$ by $-2p$ moves the midpoint to $-p$, preserving the shape and the order of the endpoints. {For even $F$, the difference $d_T:\R^d\to\R$ in endpoint values changes sign under this translation.}
\[
 d_T(p):=F(p+v(T))-F(p-v(T)),\qquad d_T(-p)=-d_T(p).
\]
Given $T_n=T$, {let $\lambda_T,\lambda_T^-\in\mathcal P(\R^d)$ be the conditional laws of $P_n$ and $-P_n$, respectively.} Then
\[
 \E[d_T(P_n)\mid T_n=T]=\tfrac12\int_{\R^d}d_T(p)\,(\lambda_T-\lambda_T^-)(\dd p) .
\]
If these were the only two maximizers, rule~\msruleref{uniform} would choose them with equal probabilities. At fixed shape $T$, the largest gain would therefore be half the absolute value of the left-hand side. The right-hand side retains only the imbalance in location corresponding to $2\alpha-1$ in the opening example. Reflecting the whole set also changes its shape to $-T$. Consequently, equality in law of $K_n$ and $-K_n$ need not eliminate this imbalance.

\subsection{Bounds uniform over selection rules}\label{sec:uniform-lower}\label{sec:uniform-upper}
For the radial lower bound, we compare the shortfall under rule~\msruleref{uniform} with the largest gain attainable by a translation-equivariant rule, dividing both by $h=n^{-2/3}$. As in Section~\ref{sec:sharpProof}, fix $H>2b_*+1$ and assign large weights to distant maximizers.
\[
 F_R(x)=\exp\{R^2\min(|x|,HR)\},\qquad D_R=\E F_R(U_*).
\]
We first let $n\to\infty$ at fixed $R$. After division by $h$, the limiting shortfall grows as $R^5D_R$, whereas the limsup of the largest gain grows at most as $R^2D_R$. More precisely,
\begin{align}
 \lim_{R\to\infty}\lim_{n\to\infty}
 \frac{D_R-\E F_R(U_n)}{hR^5D_R}&=J_d b_*^5>0,\label{eq:baseline-positive}\\
 \limsup_{n\to\infty}
\frac{\mathcal G_n(F_R)}{hR^5D_R}&\le CR^{-3}\quad\text{for all sufficiently large $R$}.\label{eq:gain-small}
\end{align}
Equation \eqref{eq:baseline-positive} follows from \eqref{eq:sharpTV}, which gives $-\int F_R\dd\Xi$ as the limit of the shortfall divided by $h$, and from \eqref{eq:sph-sign}.

To prove \eqref{eq:gain-small}, focus on sets of maximizers consisting of two small, well-separated clusters. Under rule~\msruleref{uniform}, reversing the direction selects the other cluster except for directions nearly orthogonal to the line joining the diameter endpoints. Each cluster therefore has selection probability close to $1/2$. Bounding the effect of selection within each cluster reduces the problem to a comparison of the endpoints of a diameter. After reflecting the midpoint, the bound on the coefficient of the endpoint difference and the sum of tie densities over distance scales each contribute one factor of $R$. Including the reduction error and all other configurations, the limsup of the gain divided by $hD_R$ is $O(R^2)$ (equation~\eqref{eq:uniformgain102}, Appendix~\ref{O:sec:highresult}).

By \eqref{eq:baseline-positive} and \eqref{eq:gain-small}, we can fix a sufficiently large $R$ such that, for some $c_R>0$ and every sufficiently large $n$,
\[
 \inf_{Q\in\mathcal Q_{\mathrm{tr}}}\{D_R-\E F_R(Y_n^Q)\}
 =D_R-\E F_R(U_n)-\mathcal G_n(F_R)\ge c_R n^{-2/3}.
\]
We fix this single $R$ for all rules, including those that vary with $n$. Dividing $F_R$ by its Lipschitz constant or its supremum norm gives the radial lower bound in $W_1$ or $d_{\rm TV}$, respectively. Integration by parts bounds the shortfall by $(e^{HR^3}-1)$ times the supremum of the absolute difference of the radial distribution functions. This gives the third lower bound.

For the matching upper bound, we control the gain for both $F$ and $-F$. For radial $1$-Lipschitz functions, the difference in endpoint values is bounded by their distance, so we can sum the contributions of nearby candidates by distance scale. This argument fails for the bounded measurable tests used in total variation. Instead, we average over location at fixed shape and control the smoothing error through derivatives of the density. Combining the bound in Section~\ref{sec:decomp} with Theorem~\ref{O:th:uniformup} at polynomial weight of degree zero gives
\[
 \sup_{Q\in\mathcal Q_{\mathrm{tr}}}
 \left\{\rho_n^Q+\big\|\Law(|Y_n^Q|)-\Law(|U_*|)\big\|_{(0)}\right\}\lesssim n^{-2/3}.
\]
The total variation norm also bounds the uniform error of the distribution functions.

The radial lower bound extends to the full vector. For either $\mathsf d\in\{W_1,d_{\rm TV}\}$, taking norms is contractive, so $\rho_{n,\mathsf d}^Q\le\Delta_{n,\mathsf d}^Q$. In $W_1$ we use $\E[\diam K_n]$, and in total variation we compare location densities by diameter scale, obtaining $\Delta_{n,\mathsf d}^Q\lesssim n^{-1/3}$ (Proposition~\ref{pr:allrules}, Appendix~\ref{sec:tv-coarse}).

{\msrevisioncolor For a sharper bound, symmetrize $Q\in\mathcal Q_{\rm tr}$ by reflection to obtain a probability kernel $\overline Q$ on the same spaces as in Section~\ref{sec:rules}. Here $\nu=\Law(Y_n^Q)$, $\check\nu=\Law(-Y_n^Q)$ and $\bar\nu$ below are in $\mathcal P(\R^d)$. Since $K_n$ and $-K_n$ have the same law,}
\[
 \overline Q(K,B)=\tfrac12\{Q(K,B)+Q(-K,-B)\},\qquad
 \bar\nu:=\Law(Y_n^{\overline Q})=\tfrac12(\nu+\check\nu).
\]
Both $\bar\nu$ and $\mu_n$ are symmetric. Replacing $F(x)$ by $\{F(x)+F(-x)\}/2$ preserves the difference of expectations and increases neither the Lipschitz constant nor the supremum norm. It therefore suffices to consider even test functions, which may depend on direction. For instance, $F(x)=|x_1|$ is even and $1$-Lipschitz. We therefore need a comparison that retains orientation.

For small diameters we use equivariance of $\overline Q$ under point reflection about any center. For two well-separated clusters, we retain the difference in selection probabilities and use $d_T(-p)=-d_T(p)$ from Section~\ref{sec:shape-compare}. In total variation we change integration variables so the test functions at the two endpoints are evaluated at the same location, and bound the difference of the coefficients. This gives $\mathsf d(\bar\nu,\mu_n)\lesssim n^{-2/3}$ (Appendix~\ref{sec:rules-inversion}).

The dual representations of the two distances give $\mathsf d(\nu,\bar\nu)=\omega_{n,\mathsf d}^Q/2$. Theorem~\ref{thm:sharp}(i)--(ii) and the triangle inequality imply $\Delta_{n,\mathsf d}^Q\le\omega_{n,\mathsf d}^Q/2+O(n^{-2/3})$. Conversely, symmetry of $\mu_*$ about the origin gives $\omega_{n,\mathsf d}^Q\le2\Delta_{n,\mathsf d}^Q$. Together with the radial lower bound, this proves \eqref{eq:selection-rates}.

\section{Related work}\label{sec:related}
Even exact maximization of the sample score can leave the choice of a maximizer unresolved, as in the mixed integer programming approach of Florios and Skouras~\cite{FS}. Blevins~\cite{Blevins} treats the entire set of maximizers as the estimator. Mukherjee et al.~\cite{MBR} study estimation error in growing dimensions. The likelihood ratio statistic of Rosen and Ura~\cite{RU} does not depend on the selection rule. Seijo and Sen~\cite[Theorem~3.2]{SS} establish joint weak convergence of the lexicographically smallest and largest maximizers when the limiting process may itself have multiple maximizers. Here the limiting process of Kim and Pollard~\cite{KP} has an almost surely unique maximizer. The effect of the finite-sample selection rule appears in the rate of convergence to the common limit.

A different approach to inference in maximum score models is to smooth the score. Horowitz~\cite{H92,H02} gives conditions under which smoothing the score improves the estimation rate and bootstrapping improves the accuracy of tests based on the smoothed estimator. For the original estimator, Delgado et al.~\cite{DRW} propose subsampling tests, and Abrevaya and Huang~\cite{AH} show that the ordinary bootstrap is inconsistent. Patra et al.~\cite{PSS} obtain consistency by model-based smoothing, and Cattaneo et al.~\cite{CJN} by reshaping the objective function. We retain the original score and cube-root normalization and improve distributional accuracy by changing only the selection rule. Corollary~\ref{cor:coverage} gives a second-order coverage expansion for confidence balls, taking the quantiles of the limiting radius as known.

For estimators with cube-root asymptotics, a central issue is the accuracy of the limiting approximation. Han and Kato~\cite{HK} derive Berry--Esseen bounds for approximation by Chernoff-type limits in isotonic regression. Cattaneo et al.~\cite{CCJN} give sufficient conditions for continuity of the distribution function of a Gaussian process maximizer and verify them in the maximum score model.

For any measurable selection rule, Imaizumi and Otsu (2026)~\cite[Corollary~6.3]{IO} bound the first Wasserstein distance from the law of the maximum score estimator to the law of the maximizer of a Gaussian process whose mean and covariance match those of the sample objective. This approximating law depends on the sample size. For approximation by the fixed limit in the uniform spherical model, the worst-case $W_1$ error over all measurable selection rules is of order $n^{-1/3}$ (Proposition~\ref{pr:allrules}). The smallest achievable error among translation-equivariant rules based only on the set of maximizers is of order $n^{-2/3}$ (Theorem~\ref{thm:rules}).

In an example involving a different M-estimator, Imaizumi and Otsu~\cite[Appendix~A.1]{IO} show that convergence in Wasserstein distance can hold even when total variation approximation fails. Theorem~\ref{thm:sharp} gives a second-order expansion in weighted total variation under selection by an independent uniform direction.

The cancellation in Section~\ref{sec:why-rate} has a counterpart in discrete testing. Assigning equal probabilities at a tie gives each selection probability the same form as a mid-$p$ value (Lancaster~\cite{Lancaster}). Davison et al.~\cite[Appendix~B]{DFR} explain how allocating half the probability mass at a tie to each outcome reduces the rounding error from first to second order. In the normal approximation for quadratic forms of G\"otze and Zaitsev~\cite[Theorem~1.1]{GZ}, the first-order term vanishes on balls symmetric about the origin. Here symmetrizing the direction used for selection removes the first-order term in the approximation of the full vector law (Corollary~\ref{cor:inversion}).

A complementary approach relates the law of a selected point to its loss in score. Ota~\cite{Ota} bounds the diameter of the set of near-maximizers of a Gaussian process and their distances from the maximizer. Using the metric defined by the standard deviations of increments, Imaizumi and Otsu~\cite[Theorem~3.3]{IO} bound the first Wasserstein distance to the law of the maximizer by a constant times the square root of the minimum expected loss subject to a prescribed law for the selected point. For Theorem~\ref{thm:sharp}, we compare the laws directly to retain the cancellation between movements in opposite directions described in Section~\ref{sec:proof}.

\section{Conclusion}\label{sec:end}
The choice of maximizer can substantially affect the accuracy of distributional approximation even when all measurable selection rules yield the same limiting distribution. In the uniform spherical model, randomizing the sign of a fixed direction with equal probabilities improves the approximation rate for the normalized estimator from $n^{-1/3}$ to $n^{-2/3}$ in both the first Wasserstein distance and the total variation norm. The radial distribution remains unchanged at every sample size (Corollary~\ref{pr:symmetric}), as does the coverage of the confidence balls in Corollary~\ref{cor:coverage}.

The rate $n^{-2/3}$ is optimal among translation-equivariant selection rules based only on the set of maximizers. Two questions remain open. The first is to determine the smallest attainable leading constant within this class. The second is whether additional sample information can yield a faster rate.

\begingroup
\section*{Use of generative AI}
The authors used ChatGPT (OpenAI) to assist with the development and examination of mathematical arguments, the preparation of proofs, and the writing and revision of the manuscript. The authors take full responsibility for the content of this paper.
\par\endgroup

\renewcommand{\theHsubsection}{\theHsection.\arabic{subsection}}
\renewcommand{\theHsubsubsection}{\theHsubsection.\arabic{subsubsection}}
\newcommand{\srange}[3]{\hyperref[#1]{#2} & \hyperref[#1]{#3} & \hyperref[#1]{\pageref*{#1}}\\}
\section*{Supplement and appendices}\label{supp:start}

\noindent\begin{minipage}{\linewidth}
\small
\setlength{\tabcolsep}{0pt}
\renewcommand{\arraystretch}{1.12}
\begin{tabular*}{\linewidth}{@{\extracolsep{\fill}}llr@{}}
\toprule
\key{Section} & \key{Proofs and supporting results} & \key{Page}\\\midrule
\sitem{be:base}{Theorem~\ref*{thm:sharp} and Corollary~\ref*{cor:coverage}. Radial laws and selection rules} \sitem{be:discrete}{Cancellation for integer scores and mixed derivatives} \sitem{be:gauss}{Gaussian regression conditional on the maximizer} \sitem{be:upper}{Upper bound by sample size comparison and return to fixed samples} \sitem{bl:sharp}{Identification and nonvanishing of the second-order coefficient} \sitem{be:uniform}{Radial bounds in Theorem~\ref*{thm:rules} and confidence balls}
\midrule
\srange{sec:path}{\ref*{sec:path}--\ref*{sec:opt}}{Interpolation, inversion, ties and the second-order coefficient} \srange{app:A}{A--G}{Conditional bounds and score differences in the reference model} \srange{ax:app:A}{\ref*{ax:app:A}--\ref*{ax:app:F}}{Regression and counting conditional on ties} \srange{sec:even}{\ref*{sec:even}--\ref*{sec:flatnew}}{Independent directions and proofs of Theorems~\ref*{thm:drift} and~\ref*{thm:main}} \srange{L:sec:stable}{\ref*{L:sec:stable}--\ref*{O:sec:highuniform}}{Shape and location, exponential tests and bounds for even tests} \srange{sec:rules-inversion}{\ref*{sec:rules-inversion}--\ref*{sec:tv-coarse}}{Vector bounds in Theorem~\ref*{thm:rules}, Corollary~\ref*{cor:inversion} and Table~\ref*{tab:equiv}} \sitem{sec:two-local}{Poisson probabilities and the two-candidate calculation}
\bottomrule
\end{tabular*}
\end{minipage}\par\medskip
The three terms in Figure~\ref{fig:overview} describe the change in law when the sample size changes. We bound their sum in Supplement~\ref{be:upper} and identify the second-order coefficient in Supplements~\ref{bl:sharp} and~\ref{sec:opt}. The uniform lower bound in Figure~\ref{fig:selection-map} uses the tail behavior of this coefficient.
Appendix~\ref{O:sec:highuniform} compares symmetrized vector laws using even tests. Radial tests give the corresponding bound for the radius. Appendix~\ref{sec:rules-inversion} isolates the effect of asymmetry on the vector law, and Appendix~\ref{sec:tv-coarse} bounds total variation without reflection symmetry.
\par
\proofpart{R}

\section{Expansion of the reference law and implications for selection rules}\label{be:base}
\subsection{Notation and maximizers}\label{supp:notation}\label{sec:metric}
Set $e=r_n=n^{-1/3}$ and $h=\delta^2$, with $\delta=e/2$ for comparing $n$ with $8n$ and $\delta=e$ for comparing rules at size $n$. {For $x\in\R^d$ define $h_x:\sph^{d-1}\times\R\to\{-1,0,1\}$ as below. With $(\omega,T_0)=(V,X)$} in Section~\ref{sec:setting}, {the real random field $X_n$ on $B(0,1/(2e))$ records the scaled score difference between $\beta=ex$ and the origin.}
\[
 X_n(x)=e\sum_{i=1}^n D_i h_x(\omega_i,T_{0i}/e),\qquad
 h_x(w,t)=\oneb{w^\top x>t}-\oneb{0>t}.
 \tag{M0}\label{eq:M0}
\]
On boundaries use the upper limit from adjacent open cells. Write $\mu_n=\Law(U_n)$ for rule~\msruleref{uniform} and {\msrevisioncolor $\mu_{{\rm P},n}=\Law(U_{{\rm P},n})$, where $U_{{\rm P},n}\in\R^d$ uses the same rule, scale and search region with an independent Poisson count of mean $n$.}

Write $B(x,r),\overline B(x,r)$ for open and closed balls and $\sigma$ for uniform probability on $\sph^{d-1}$. For nonempty compact $K$, $\diam K,\co K$ denote diameter and convex hull, {and $h_K:\R^d\to\R$ is the support function $h_K(w)=\max_{x\in K}w^\top x$. Choose a measurable maximizer $p_K:\sph^{d-1}\to K$ with ties resolved as specified and set $p_K(w)=p_K(w/|w|)$ for $w\ne0$.} {For $K\in\mathcal K_d$ and Borel $B\subset\R^d$, $Q^\sigma(K,B)=\int\oneb{p_K(w)\in B}\dd\sigma(w)$ and $Q_{\rm out}(K,B)=Q^\sigma(\argmax_{x\in K}|x|,B)$. The choice of $p_K$ on the $\sigma$-null set of ties does not affect either kernel (Lemma~\ref{lem:selection}).} Write $\II$ for the identity, $M^{-\top}=(M^\top)^{-1}$ and $\|v\|_T^2=v^\top Tv$ for positive semidefinite $T\succeq0$.
Constants $c,C>0$ may change and depend on dimension and fixed model assumptions. Write $A\lesssim B$ for $A\le CB$, $A\asymp B$ or $A=\Theta(B)$ for two-sided bounds, $A\appr B$ for $A\le CL^CB$ with $L$ specified locally, and $\Oinf$ for $O_N(h^N)$ for every $N>0$.

{On $\sph^{d-1}\times\R$ take $\dd\nu=\dd\sigma(w)\dd t/2$. Let $W:L^2(\nu)\to L^2(\Omega,\PP)$ be a real linear isonormal Gaussian process. Set} $\kappa=1/(4d)$, $G(x)=W(h_x)-\kappa|x|^2$ and write $U_*=\argmax G$, $\mu_*=\Law(U_*)$. Integrating between intercepts yields $\int th_x\dd\nu=\kappa|x|^2$ and $\|h_x-h_y\|_2^2=m_d|x-y|/2$. Thus the population loss is $\kappa|\beta|^2$ and, on the search ball,
\[
 \E X_n(x)=-\kappa|x|^2,\quad
 \Cov(X_n(x),X_n(y))=K(x,y)-n^{-1}\kappa^2|x|^2|y|^2.
\]
{The covariance kernel $K:\R^d\times\R^d\to\R$ is given by $K(x,y)=\Cov(G(x),G(y))$.} Poissonization removes the product-of-means correction.

\begin{lemma}\label{lem:selection}\label{lem:exist}
The support point selected by an independent uniform direction is measurable, almost surely unique and equivariant under $x\mapsto Ox+a$, $\Theta\mapsto O\Theta$ for orthogonal $O$. The continuous version of $G$ has an almost surely unique maximizer with all moments.
\end{lemma}
\begin{proof}
Rational points in open maximizing cells determine $K_n$ measurably. Use continuity of the enclosing center and measurable maximization for distance and projection. By homogeneity the Lipschitz support function is differentiable in almost every direction, where its gradient is the unique support point. Projections change by the common constant $(O\Theta)^\top a$, giving equivariance and rotation invariance of $(K_n,U_n)$ conditional on the count.

Gaussian increment moments $C_p|x-y|^{p/2}$ ($p>2d$) give continuity. On dyadic annuli of radius $R$ the noise scales as $\sqrt R$ against loss $\ge\kappa R^2$, giving existence and all moments by Fernique's theorem. Positive increment variance gives uniqueness by \cite[Lemma~2.6]{KP}, and isotropy gives rotation invariance.
\end{proof}
\subsection{Second-order expansion, radial error and coverage}\label{sec:radial}\label{sec:poissonstatement}
\label{sec:covproof}
\begin{theorem}[Uniform spherical model]\label{be:main}\label{thm:sphere}
Fix the dimension $d\ge2$ and select using an independent uniform direction as above. There exists a {radial Schwartz function $f_d:\R^d\to\R$} such that
\[
 f_d\not\equiv0,\qquad \int_{\R^d}f_d(x)\dd x=0,\qquad
 \lim_{n\to\infty}\big\|n^{2/3}(\mu_n-\mu_*)-f_d(x)\dd x\big\|_{(q)}=0
 \tag{1}\label{be:signed}
\]
for every fixed $q\ge0$. {In particular, for all $n\ge1$ and with the supremum over measurable $b:\R^d\to\R$,}
\[
 \sup_{|b(x)|\le (1+|x|)^q}
 \left|\E b(U_n)-\E b(U_*)\right|\le C_{d,q}n^{-2/3}.
 \tag{2}\label{be:upperclaim}
\]
Both conclusions hold for $\mu_{{\rm P},n}$ with the same $f_d$ by \eqref{eq:P6}.
\end{theorem}

\begin{proof}[Proof of Theorem~\ref{thm:sharp} and Corollary~\ref{cor:coverage}]
Set $\Xi=f_d\,\dd x$, $\zeta_n=n^{2/3}(\mu_n-\mu_*)-\Xi$. {Define $B_d,A:[0,\infty)\to\R$ and $F_*:[0,\infty)\to[0,1]$ by} $B_d(t)=A(t)=\Xi(\overline B(0,t))$ and $F_*(t)=\PP(|U_*|\le t)$. By \eqref{be:signed}, uniformly in $t\ge0$,
\[
 n^{2/3}\{\PP(|U_n|\le t)-F_*(t)\}=B_d(t)+o(1),\qquad
 n^{2/3}W_1(\mu_n,\mu_*)=n^{2/3}\rho_n\to\int_0^\infty |B_d(t)|\dd t>0.
 \tag{3}\label{be:metrics}
\]
The first error is at most $\|\zeta_n\|_{(0)}$. By isotropy lift coupled radii with a common uniform direction. One-dimensional transport and zero total mass bound the second error by $\int_0^\infty|\zeta_n|(\{|x|>t\})\dd t=\int |x|\dd|\zeta_n|=o(1)$, likewise giving finiteness for $\Xi$. Analyticity of $p_*$ (Theorem~\ref{thm:sharp6}) excludes null open annuli, so $F_*$ is continuous and strictly increasing. Evaluate at the $(1-\alpha)$-quantile. By \eqref{eq:ratio40}, $B_d$ is bounded below by a positive constant on some $[s,t]\subset(0,\infty)$, giving strict positivity for transport and for coverage on $[1-F_*(t),1-F_*(s)]$.
\end{proof}

For the set $K_n$, let $V_n$ be any measurable selection and denote the support point in a fixed direction $u$ by $U_n(u)$.
\begin{proposition}[Diameter and the effect of selection]\label{be:ties}\label{pr:allrules}
We have $\E\diam K_n\asymp_d n^{-1/3}$. For any fixed unit direction $u$, allowing $V_n$ to depend on the sample and auxiliary randomness,
\[
 W_1(\Law(U_n(u)),\mu_*)\asymp
 \sup_{V_n}W_1(\Law(V_n),\mu_*)\asymp n^{-1/3},
 \qquad |U_n(u)|\overset{\rm law}=|U_n| .
\]

If rule~\msruleref{outer} selects $V_n^{\rm out}$, then
\begin{equation}
 W_1\big(\Law(|V_n^{\rm out}|),\Law(|U_*|)\big)\asymp n^{-1/3}.
 \label{eq:T3}
\end{equation}
\end{proposition}
See Supplement~\ref{be:rulesproof} for the proof.
\section{Cancellation for integer scores and the law of the maximizer}\label{be:discrete}
\subsection{Mixed derivatives of the maximum score and integer gaps}\label{be:tools}
For an integer $k\ge2$, set $\delta=(k^3 n)^{-1/3}$, $h=\delta^2$, $\alpha_1=\tau$, $\alpha_k=1-\tau$. Use {an open search ball $B$} containing zero with closure in $B(0,H)$, $k\delta H<1$. {The restricted measure $\nu$ and the intensities $\Lambda_{lD}$ below are on $\sph^{d-1}\times[-H,H]$.} For $0\le\tau\le1$ and {bounded measurable $g:[-H,H]\to\R$, set $u(t)=t+\lambda g(t)$ for $|\lambda|<\epsilon$ with $k\delta(H+\epsilon\|g\|_\infty)<1$} and superpose independent Poisson measures for $l=1,k$ and $D=\pm1$ with
\[
 \dd\Lambda_{lD}=\frac{\alpha_l}{2l^2h}(1-l\delta Du)\dd\nu,\qquad
 X(x)=\delta\sum_i l_i D_i h_x(v_i,t_i).
\]
{For the score $X:B\to\delta\Z$, define $M_\tau:(-\epsilon,\epsilon)\to\R$ by taking $M_\tau(\lambda)$ to be the expected maximum over open cells.} At $\lambda=0$, dividing the intercepts of a Poisson sample of mean $(l\delta)^{-3}$ by $l\delta$ gives the endpoint law ($l=k$ at $\tau=0$, $l=1$ at $\tau=1$).

{For $J=(v,t)\in\sph^{d-1}\times[-H,H]$ cutting $B$ into two nonempty parts, let $m\in\Z$ be} the difference between the two maxima of $X/\delta$ (positive side minus negative). Put {$e_j=\oneb{m=j}\in\{0,1\}$ for $j\in\Z$}, $c_l(m)=\max(-1,\min(m/l,1))$, $K_k=(1-|m|)_+-k^{-2}(k-|m|)_+$ and $B_k=c_1-c_k$. {On empty cuts set $K_k=B_k=e_j=0$ for all $j$. For each integer $j\ge0$, let $A_j\subset\overline B$ be the compact closure of the union of open cells within $j$ steps of the maximum.}
\begin{proposition}[Projections at the top level and comparison of gaps]\label{be:ladder}
{\msrevisioncolor For a bounded measurable $g:[-H,H]\to\R$, let $Z(g)=-\sum_i l_i\delta D_i g(t_i)/(1-l_i\delta D_it_i)$ be the real likelihood score at $\lambda=0$. For an even test function $G:[-H,H]\to\R$ of class $C^1$, set $g=2G'$ and $Y_0=\int G(h_{A_0}(v))\dd\sigma(v)$. Then}
\[
 \begin{aligned}
 2\delta\{\E_0 Y_0-\E_1 Y_0\}
  &=\int_0^1\E_\tau\!\int
 [K_k(m)-\delta t B_k(m)]Z(g)\dd\nu\dd\tau\\
 &\quad-\delta\int_0^1\E_\tau\!\int g(t)B_k(m)\dd\nu\dd\tau .
 \end{aligned}
 \tag{BE1}\label{be:mix}
\]
Here $\E_\tau$ denotes expectation before perturbation.
\end{proposition}
\begin{proof}
The linear bound in the count permits two differentiations of the Poisson series. The first integrates the score increment $L_a=\delta\{(m+a)_+-m_+-a\oneb{0>t}\}$ against the intensity derivative for $a=lD$, taking zero on empty cuts. Otherwise
\[
 L_l+L_{-l}=\delta(l-|m|)_+,\qquad
 L_l-L_{-l}=l\delta(1+c_l(m)-2\oneb{0>t}).
\]
Thus $2\delta\,\partial_\tau M_\tau=\E_{\tau,\lambda}\int(K_k-\delta uB_k)\dd\nu$. Differentiate at $\lambda=0$ and integrate in $\tau$ for the right side of \eqref{be:mix}. At either endpoint, $l\mid m$ for nonempty sides, so $1+c_l(m)=\oneb{m\ge0}+\oneb{m>0}$. As functions of $t$ the indicators end at $h_{A_0}(v)$ and $-h_{A_0}(-v)$ respectively, using the origin indicator on empty cuts. Since $\partial_\lambda\dd\Lambda_{lD}=-Dg(t)\dd\nu/(2l\delta)$,
\[
 -\partial_\lambda M_\tau(0)=\tfrac14\E_\tau\int
 \left(\int_0^{h_{A_0}(v)}+\int_0^{-h_{A_0}(-v)}\right)g(t)\dd t\,\dd\sigma(v)
 =\E_\tau Y_0-G(0)
\]
by evenness. Subtracting gives the left side.
\end{proof}

Henceforth $k=2$, $\gamma=4K_2=2e_0-e_1-e_{-1}$ and $\mathcal W_j=\int h_{A_j}\dd\sigma$. For $G(t)=\cos(\rho t)$ the direction also selects the support point, so $\E Y_0$ can differ from the characteristic function by the term $S_\tau$ in \eqref{eq:S7}.
\subsection{Transferring finite differences under maximization constraints}\label{be:shiftsection}
Split off an independent component of constant numerator $1/8$, independent of $\lambda$, to vary its count. {\msrevisioncolor For bounded measurable $g:[-H,H]\to\R$, use the residual likelihood score} ${\msrevisioncolor Z_{\rm res}(g)}=-\sum_{\rm res}l_i\delta D_i g(t_i)/(7/8-l_i\delta D_i t_i)$ with $2\delta H\le3/4$. Summing the signs cancels the total intensity derivative. {\msrevisioncolor Given the uncolored sample, a point belongs to the residual component with probability $(7/8-l\delta Dt)/(1-l\delta Dt)$. Thus $\E[Z_{\rm res}(g)\mid\text{uncolored sample}]=Z(g)$, so \eqref{be:mix} is unchanged.}

We account separately for count deviations and changes in comparison indicators. {Let $E$ be the state space of the Poisson sample, scores and auxiliary variables. For fixed insertion points, $I,V,T$ act on measurable tests $F:E\to\R$ by composition with the corresponding state maps. Here $I$ is the identity, $V$ adds fixed score increments only, and $T$ inserts one point in each of $r$ independent bands. Draw these points independently from the normalized band intensities, including colors. For counts $N_j$ of means $\lambda_j>0$, put $Q=\prod_{j=1}^r N_j/\lambda_j$. Let $Z$ be a real random variable depending only on outside observations and independent randomness. Averaging also over insertions gives, whenever the terms are integrable,}
\[
 \E[Z(I-V)F]=\E[Z(1-Q)F]+\E[Z(T-V)F],\qquad
 \E(1-Q)^2=\prod_{j=1}^r(1+\lambda_j^{-1})-1.
 \tag{BE2}\label{be:count}
\]
For $F=F_0\prod_i f_i$ with {comparison indicators $f_i:E\to\{0,1\}$} and $TF_0=VF_0$, use common insertion locations to obtain
\[
 (T-V)F=(VF_0)
    \sum_q\left(\prod_{i<q}Vf_i\right)(Tf_q-Vf_q)
                \left(\prod_{i>q}Tf_i\right).
 \tag{BE3}\label{be:first}
\]
The multivariate Mecke formula (\cite{LP}, Theorem~4.4) gives $\E[ZTF]=\E[ZQF]$ (for $r$ insertions in a single band, $Q=N_1(N_1-1)\cdots(N_1-r+1)/\lambda_1^r$). For independent bands, this identity and $\Var N_j=\lambda_j$ give \eqref{be:count}. Telescoping the product gives \eqref{be:first}.

For $E(V)=2I-V-V^{-1}$ the identity $4E(V)=E(V^2)+E(V)^2$ separates a two-step shift, available even for small $\tau$, from a fourth difference. We apply \eqref{be:count}--\eqref{be:first} successively in \ref{a:R16}--\ref{a:R19} and \ref{a:M58}.
\subsection{Signed measures under maximization constraints}
Absorb the maximization constraints into {a finite measure $P$ on the sample space $\Omega$. The measurable map $\pi:\Omega\to E$ records the observations used by the test.}
\begin{theorem}[Signed comparison under maximization constraints]\label{th:kernel36}
For any finite signed or complex measure $\eta$ {on $E$} (in particular $\eta=\pi_\#(ZP)$ for $Z\in L^1(P)$) and any measurable {involution $T:E\to E$},
\[
 \sup_{|F|\le1,\,F\circ T=-F}|\eta(F)|
 =\tfrac12\|\eta-T_\#\eta\|_{\rm TV}=:d_T(\eta). \tag{W}\label{eq:win54}
\]
{The tests are measurable $F:E\to\R$ for signed measures and $F:E\to\mathbb C$ for complex measures.}

To control the centering error, let an overbar denote averaging against a log-concave {probability density $\rho$ supported on a ball $B\subset\R^d$ of radius $r$. Write $\mathcal M_{\mathbb C}(E)$ for the finite complex measures on the observation space $E$. Let $\nu,\chi:B\to\mathcal M_{\mathbb C}(E)$ be integrable kernels, with $\chi$ continuously differentiable in total variation. Let $|\nabla\chi_z|$ denote the variation of the vector measure $(\partial_j\chi_z)_{j=1}^d$ in the Euclidean norm on $\mathbb C^d$. For bounded measurable $m:B\to\mathbb C$ with $m_z=m(z)$ and $b=\|m\|_\infty$, and for $M\in\mathcal M_{\mathbb C}(E)$}, we have the following inequality of variation measures.
\[
 \overline{|\nu-mM|}\le
 \overline{|\nu-m\chi|+2^{d+1}rb|\nabla\chi|}+b|\bar\chi-M|.       \tag{BE4}\label{eq:push50}
\]
Omit the gradient for a fixed location. {Take $M\ge0$ and bounded measurable $F:E\to\mathbb C$, $H:E\to[0,\infty)$ with $M(H)>0$,} and set $F^\circ=F-HM(F)/M(H)$. If the right side is bounded by $aM+\lambda$ {for $a\ge0$ and a finite nonnegative measure $\lambda$ on $E$}, then $\overline{|\nu(F^\circ)|}\le2aM(|F|)+\lambda(|F^\circ|)$. If $\chi\ge0$, the expression under the bar on the right {is $g(z,\cdot)\chi_z$ for measurable $g:B\times E\to[0,\infty)$, and $\overline{\chi(g^k)}\le K^k$ for $K\ge0$ and $k\ge2$}, then taking $M=\bar\chi$ gives $\|\dd\bar\nu/\dd M-\bar m\|_{L^k(M)}\le K$. The contribution from $g>2K$ has mass at most $2^{1-k}K$.

For comparisons on the sample space itself, {\msrevisioncolor write $P=p\nu_{\rm ref}$ with $p\ge0$ and reference measure $\nu_{\rm ref}$ on $\Omega$. For measurable involutions $R_k:\Omega\to\Omega$ preserving $\nu_{\rm ref}$, take measurable $w_k,r_*:\Omega\to[0,1]$ with $w_k\circ R_k=w_k$ and $\sum_k w_k=1-r_*$.} Set $a_k=1\wedge(p\circ R_k/p)$ (zero where $p=0$). For $f\in L^1(P)$,
\[
 P(f)=P(r_*f)+P\sum_k w_k\{(1-a_k)f+\tfrac12a_k(f+f\circ R_k)\}.
 \tag{F2}\label{eq:kernel36}
\]
{\msrevisioncolor If measurable $X_j:\Omega\to[0,1]$} ($1\le j,k\le n<\infty$) satisfy $X_j\circ R_k=X_j$ for $j\ge k$, we can take $r_*=\exp(-\sum_jX_j)$ and $w_k=(1-e^{-X_k})\exp(-\sum_{j>k}X_j)$.

For translations with nonnegative weights, the output density relative to the input law is the sum, over admissible preimages, of each weight times the input-to-output density ratio. Bound each product by a product of factors, one per step. If at each node the factors sum to at most $c_j$ over the next reverse choices, the entire sum is at most $\prod_j c_j$. {For outputs $y\in E$, a common bound $B:E\to[0,\infty)$ factors out of the sum.} Thus for independent uniform integers {$k_j\in\{0,\ldots,b_j\}$ with $b_j\in\mathbb N_0$ and input windows of widths $D_j\ge0$}, the output density is at most
\[
 B(y)\prod_j\min\left(1,\frac{1+\lfloor D_j/\delta_j\rfloor}{1+b_j}\right).
 \tag{BE5}\label{eq:windows50}
\]
Here the density ratio is bounded by $B$. Given the output and preceding reverse choices, {the real-valued input statistic} at step $j$ must depend only on $k_j$ and move in the same direction by at least {$\delta_j>0$ per step}. Densities are taken relative to a translation-invariant reference measure and vanish off the support. Count only preimages in the input support and assume positive density at the output.
When an independent standard normal coordinate and Poisson count of mean $\Lambda>0$ increase by $t$ and an integer $k\ge0$, respectively, their contributions to the log-ratio upper bound at outputs $g,N$ are $|tg|$ and $k(N-\Lambda)_+/\Lambda$. {\msrevisioncolor For any $\Lambda\ge0$, let $\pi_\Lambda:\Z\to[0,1]$ be the Poisson mass function, with $\pi_\Lambda(j)=e^{-\Lambda}\Lambda^j/j!$ for $j\ge0$ ($0^0=1$) and zero otherwise. For $\Lambda>0$, $N,N'\in\Z$ and indicators $I,I'$, put $\ell=\pi_\Lambda(N)I>0$ and $\ell'=\pi_\Lambda(N')I'$.}
Suppose $|N'-N|\le Cr$ and $r\ge1$. {\msrevisioncolor Let $l\ge0$ be any decision margin such that $N'\ge0$ and $I'=0$ imply $l\le Cr$. Then}
\[
 (1-\ell'/\ell)_+\le C'\frac r{\sqrt\Lambda}
 \left(1+\frac{|N-\Lambda|}{\sqrt\Lambda}\right)+\oneb{l\le Cr}.
                                                        \tag{BE6}\label{eq:poisson50}
\]
\par To bound the residual mass with one insertion per scale, consider {a finite measure $\mu$ on $\Omega$ and measurable maps $S_k:\Omega\to\Omega$ and $X_k,\chi_k:\Omega\to[0,1]$} for $1\le k\le n$. Suppose $S_k$ pushes $\oneb{\chi_k>0}\mu$ forward to a measure bounded by $C\mu$ ($C\ge1$) and, on $\chi_k>0$,
\[
 X_k\circ S_k=1,\quad
 \sum_{j>k}\big\{(X_j\circ S_k-X_j)_++(\chi_j-\chi_j\circ S_k)_+\big\}\le C .
\]
Then for $q=(1-e^{-1})e^{-C}/C$,
\[
 \mu[r_*(1+q)^{\sum_k\chi_k}]\le\mu(1),\qquad r_*=\exp(-\textstyle\sum_k X_k).
 \tag{F3}\label{eq:rem36}
\]
\end{theorem}
\begin{proof}
Odd symmetrization in total variation duality gives \eqref{eq:win54}. For \eqref{eq:push50}, split
$\nu_z-m_z M=(\nu_z-m_z\chi_z)+m_z(\chi_z-\bar\chi)+m_z(\bar\chi-M)$.
For independent $z,y\sim\rho$, the change $v=y-z$, $x=z+tv$ has unit Jacobian. Log-concavity and H\"older give, for $0<t<1$,
\[
 \int\rho(x-tv)\rho(x+(1-t)v)\dd v
 \le \rho(x)\int\rho(z)^t\rho(y)^{1-t}\dd v
 \le \rho(x)t^{-dt}(1-t)^{-d(1-t)}\le2^d\rho(x).
\]
Integration along the segment therefore gives
$\overline{|\chi-\bar\chi|}\le\E|\chi_z-\chi_y|\le 2^{d+1}r\,\overline{|\nabla\chi|}$.
Use $M(F^\circ)=0$ and $M(|F^\circ|)\le M(|F|)+|M(F)|$. For $\chi\ge0$, $M=\bar\chi$, conditional Jensen given the observations gives
$|\dd\bar\nu/\dd M-\bar m|\le\hat g=\dd\overline{g\chi}/\dd M$ and $M(\hat g^k)\le\overline{\chi(g^k)}\le K^k$. Also $\overline{\chi(g\oneb{g>2K})}\le(2K)^{1-k}K^k$ for $K>0$.

In \eqref{eq:kernel36}, pair terms with common density $w_k\min(p,p\circ R_k)$. The exponential weights sum by telescoping.

For \eqref{eq:rem36}, put $B_k=\prod_{j>k}e^{-X_j}(1+q)^{\chi_j}$. If $\chi_k>0$, then $B_k\circ S_k\ge e^{-C}B_k$, whence
\[
 \mu[B_k(1-e^{-X_k})]\ge q\mu[B_k\chi_k],\qquad \mu(B_{k-1})\le\mu(B_k).
\]
The latter inequality uses $(1+q)^t\le1+qt$ on $[0,1]$. Iterate it. For \eqref{eq:windows50}, sum over at most $1+\lfloor D_j/\delta_j\rfloor$ reverse choices per step. For the density ratios, use $tg-t^2/2\le|tg|$ and $\pi_\Lambda(N-k)/\pi_\Lambda(N)\le(N/\Lambda)^k$. For \eqref{eq:poisson50}, truncate the downward ratios $i/\Lambda$ and upward ratios $\Lambda/(i+1)$ at one. The sum of the deficits, including moves to negative counts, is at most $Cr(|N-\Lambda|+Cr)/\Lambda$. Use the bound one for $r>\sqrt\Lambda$.
\end{proof}

\section{Local observations of a Gaussian field under score constraints}\label{be:gauss}
\subsection{Decay of the conditional mean}
For $P\ge1$, $|z|\le P$, {the real random field $x\mapsto G(z+x)-G(z)$ on $\R^d$ has the same law as}
$Y_\varpi(x)=W(h_x)-|x|^2/(4d)+\varpi(x)$ {with} $\varpi(x)=-z^\top x/(2d)$. {More generally allow continuous $\varpi:\R^d\to\R$ with $|\varpi(x)|\le L|x|$}, $0\le L\le P$. Write $\mathcal F_r=\sigma(Y_\varpi(x):|x|\le r)$, $0<r\le1$, and use dyadic scales $3P\,2^j$, $j\in\Z$. Let $s_1$ be the largest scale at most $c_d(1+P)^{-6}$.

Write $Q_z,\E_z$ for the law and expectation conditional on $\sup_{u\le|x|<3P}Y_\varpi(x)\le0$, $0<u\le r$, or on finitely many constraints $Y_\varpi(x_i)\le b_i$ at distinct $0<|x_i|<3P$. Require $|b_i|\le4\sqrt t$ if $t\le|x_i|<2t$. For a fixed centered regular simplex with unit vertices $\theta_l$, the simplex condition at $t$ requires a constraint point within $\nu_0t$ of each $(3t/2)\theta_l$. Take $C_1$ sufficiently large and $c_d,\nu_0>0$ sufficiently small depending only on dimension.
Take a dyadic scale $s_1\le\tau\le c_d(1+L)^{-2}$. Choose any subset $\mathcal S$ of scales $C_1r\le t<\tau$ and impose the simplex condition there for finite configurations. With $n_t$ constraints in each shell, we also allow the following weights in place of indicators.
\[
 \frac{\dd Q_z}{\dd\PP}=\frac{W_w}{\E W_w},\qquad
 W_w=\exp\Big\{-\sum_i\Phi_i(Y_\varpi(x_i))\Big\},\qquad
 \Phi_i(y)=\exp((y-b_i)/w).                                    \tag{3a}\label{eq:soft26}
\]
{Here $\Phi_i:\R\to(0,\infty)$, $w>0$} and $w\log(1+n_t)\le\sqrt t$, and the sum runs over the constraint points. {For $0<\eta\le1/10$, define $b_{\mathcal S}:(0,\infty)\to(0,1]$ by}
\[
 b_{\mathcal S}(t)=2^{-\eta\,\#\{s\in\mathcal S:s\ge t\}} .
\]
{For $g:B(0,3P)\to\R$ and $(a,v)\in\R\times\R^d$, write $g(x)=a|x|+v^\top x+g_0(x)$ with $g_0$ on the same domain. Both $B_s$ and $N_{\mathcal S}$ below map such functions to $[0,\infty]$.} Define $B_s(g_0)$ to be the minimum $L^2(\nu)$ norm of a function $f$ satisfying $\langle f,h_x\rangle=g_0(x)$ on $s/2\le|x|\le2s$, $|x|<3P$. Set this minimum to infinity if there is no solution and define
\[
 N_{\mathcal S}(g)^2=\inf_{a,v}\left\{a^2+|v|^2+
    \sum_{s\le3P}\frac{B_s(g_0)^2}{s\,b_{\mathcal S}(s)^2}\right\}.
\]
The sum runs over all dyadic scales $s\le3P$.

Let $s$ be the starting radius of exterior observations, with $4r\le s<3P$ and $t<s/8$ whenever $t\in\mathcal S$. Set $\mathcal G_s=\sigma(Y_\varpi(x):s\le |x|<3P)$. With no exterior observations, take $s=\infty$ and $\mathcal G_s$ trivial, and interpret $1/\sqrt s=0$.
Under $Q=Q_z$, impose on the interior $\mathcal F_r$ and exterior $\mathcal G_s$ the respective additional systems of linear inequalities $A,B$, giving the law $Q'=Q(\cdot\mid A\cap B)$. Empty systems are allowed. Each system is finite or countable, and each left side is a finite linear combination of scores in the corresponding region or a mean-square limit of such combinations.

\begin{theorem}[Conditional correlation decay under score constraints]\label{be:regression}\label{be:mixing27}
We can choose $C>0$ and $\eta\in(0,1/10]$ depending only on the dimension. Suppose $Q(A\cap B)>0$ {and define $\ell:(0,1]\to[1,\infty)$ by $\ell(v)=1+\log(1/v)$. Set} $D=\{\ell(Q(A))\ell(Q(B\mid A))\}^\eta$. Let {$Z=(Z_j)_{j=1}^m\in\R^m$ be a centered vector} jointly Gaussian with the field. {Define $g_j:B(0,3P)\to\R$ by} $g_j(x)=\Cov(Y_\varpi(x),Z_j)$ and $\sigma_j^2=\Var Z_j$ before imposing the constraints.
{For $k$ exterior scores and $Z$, start with smooth tests $G:\R^k\times\R^m\to\R$ whose values and first derivatives grow at most polynomially. Write $\partial_j=\partial_{z_j}$ for differentiation in the second argument} and suppose $N_{\mathcal S}(g_j)<\infty$. For $p\ge2$, set $p_*=2$ if $p=2$ and $p_*=2p$ if $p>2$. Then under $Q'$,
\[
\begin{aligned}
 \|\E'[G\mid\mathcal F_r]-\E'G\|_p
 &\le C\sqrt{pr}\,b_{\mathcal S}(pr)D\\
 &\quad\times\left\{\frac{\|G-\E'G\|_{p_*}}{\sqrt s}
   +\sum_j\left(N_{\mathcal S}(g_j)+\frac{\sigma_j}{\sqrt s}\right)
                      \|\partial_jG\|_{p_*}\right\}.
\end{aligned}                                                   \tag{4}\label{be:joint28}
\]
We also allow limits of $G$ and $\partial_jG$ in $L^{p_*}(Q')$. In particular, for any $L^{p_*}$ function of the exterior alone the sum can be omitted. The constants are independent of both the normalizing constant of $Q_z$ and the interpoint distances.
\end{theorem}

For a local regression bound, impose no extra constraints and take $s=\infty$, a scalar Gaussian $G=\xi$ and $g=\Cov(Y_\varpi,\xi)$. {\msrevisioncolor Apply \eqref{be:joint28} to $\mathcal S_p=\mathcal S\cap[pr,\infty)$. For the second bound only, take all admissible scales and assume that $g$ extends to $B(0,18P)$ with $C^{\lceil(d+1)/2\rceil}$ norm at most $H_g\ge0$.}
\begin{align}
 \|\E_z[\xi\mid\mathcal F_r]-\E_z\xi\|_{L^p(Q_z)}
 &\le C\sqrt{pr}\,b_{\mathcal S}(pr) N_{\mathcal S_p}(g) \tag{4a}\label{be:linreg}\\
 &\le C(1+P)^C {\msrevisioncolor H_g\,(pr)^{1/2+\eta}}. \tag{4b}\label{be:reg}
\end{align}
{\msrevisioncolor For \eqref{be:reg},} $b_{\mathcal S}(pr)\lesssim(pr/\tau)^\eta$, and $N_{\mathcal S_p}(g)\le N_{\mathcal S}(g)\le C(1+P)^C {\msrevisioncolor H_g\,\tau^\eta}$ by \ref{a:A07}.
For finite configurations, differentiating the conditional mean in each threshold with the others fixed gives, for $s\ge r/4$ and $0<t\le s$,
\[
\sum_{|x_i|<2s}\min(1,|x_i|/t)|\partial_{b_i}\E_z\xi|
 \le C N_{\mathcal S}(g)\sqrt{s/t}\,(1+L\sqrt t)b_{\mathcal S}(s).      \tag{4c}\label{be:faceder}
\]
{Shift the Gaussian mean by $\theta\in\R$ times a fixed direction. For $m$ hard constraints let $p_\theta(b)$ be their probability at thresholds $b\in\R^m$, so $p_\theta:\R^m\to[0,1]$. Let $\xi$ be the log-likelihood derivative at $\theta$. Differentiating the Gaussian density gives} $\partial_\theta\partial_{b_i}\log p_\theta(b)=\partial_{b_i}\E_\theta[\xi\mid\text{constraints}]$. Evaluate at admissible thresholds. Apply \eqref{eq:facemoment} once for \eqref{be:faceder}, iteratively for \eqref{eq:tracecharge} and with \eqref{eq:push50} for \eqref{eq:D.39}. For $g(x)=a|x|+v^\top x$ on $|x|<3P$ we have
\[
 N_{\mathcal S}(g)^2\le a^2+|v|^2,\qquad
 g(x)=\langle h_x,f\rangle,\quad
 f(w,t)=\{2a\,\sgn(t)/m_d+2d\,w^\top v\}\oneb{|t|\le3P}.
\]
For perspective on \eqref{be:joint28}, see \cite{CCEL,Johnsen} for variance methods and \cite{Menz,Moench} for related bounds under constraints.

We use this bound to compare two admissible drifts differing by $v^\top x$, $|v|\le CP$, keeping the constraint points and thresholds fixed. Along their linear interpolation, let $a_t$ be the constrained probability of a fixed event $A\in\mathcal F_r$. With no selected scales, for $0<r<1$,
\[
 a_1\le a_0^{1-1/q}\exp(Cq P^2r),\qquad q=r^{-1/2}.
 \tag{5a}\label{be:lininfo}
\]
With $a=0$ above tilt by $\exp(t\xi)$, $\xi=W(f)$, keeping weights fixed as functions of the scores. By equivalence we may take $a_t>0$. Differentiating the normalized tilt (Gaussian exponential moments, cf.~\cite{Pollard}), H\"older with $p=2+\log(1/a_t)$ and \eqref{be:linreg} give
$|a_t'|=|\E_t[\oneb{A}(\E_t[\xi\mid\mathcal F_r]-\E_t\xi)]|\lesssim a_t P\sqrt{r\ell(a_t)}$.
Thus $\sqrt{\ell(a_0)}\le\sqrt{\ell(a_1)}+CP\sqrt r$. Squaring by $(x+y)^2\le qx^2/(q-1)+qy^2$ and using $1/q\le qP^2r$ gives \eqref{be:lininfo} (cf.~\cite[proof of Theorem~1.2]{ATW}).

\subsection{Mechanism of correlation decay}
{\msrevisioncolor Let $Y\in\R^m$ be a finite vector of Gaussian scores and $I\subseteq\{1,\ldots,m\}$ the interior indices. As in step~\ref{a:A09}, condition on any prescribed pins and weight the Gaussian law by the exterior constraints, omitting the penalties on $I$. Under this law let $p_I$ be the marginal density of $Y_I$, and write $\Eq,\Cov_q$ for expectation and covariance given $Y_I=q\in\R^I$. Set $m_F(q)=\Eq F$, $\bar F=\E[F\mid Y]$ and $\nabla=\nabla_q$. For $q$ in the interior of the admissible region, let $H_I(q)=-\nabla_q^2\log p_I(q)\in\R^{I\times I}$ as in \eqref{eq:E13}. For real tests with square-integrable conditional projections and differentiable conditional means, define the bilinear form}
\[
 \Gamma_q(F,G)=\Cov_q(\bar F,\bar G)+
   \nabla m_F^\top H_I^{-1}\nabla m_G .                         \tag{6}\label{be:en}
\]
{\msrevisioncolor For $I=\varnothing$ omit the gradient term. If $F$ is then measurable in $Y$, the form equals $\Cov(F,G)$.} Under observation noise it controls quadratic variation in \eqref{eq:T18}. For ties the supremum of $|\Gamma_q(F,G)|$ over $F=x^\top Y_I$, $\Gamma_q(F,F)\le1$, gives $\|\nabla m_G\|_{H_I^{-1}}$.

\subsection{Comparison of two separated regions}
In Theorem~\ref{be:regression} put $u=\sqrt{r/s}\,b_{\mathcal S}(r)$. For arbitrary $A\in\mathcal F_r$, $B\in\mathcal G_s$ with $a=Q(A)>0$, $b=Q(B)>0$, set $V=\ell(a)\ell(b)$. If $uV^{1/2+\eta}\le c_d$, then
\[
 \left|\frac{Q(A\cap B)}{ab}-1\right|
 \le \E_Q\!\left[\left|\frac{Q(A\mid\mathcal G_s)}a-1\right|\Bigm|B\right]
 \le C u V^{1/2+\eta}.                                      \tag{7b}\label{eq:ratio27}
\]
See \ref{a:A29b}. For $s\le\tau$ with all dyadic $C_1r\le t<s/8$ in $\mathcal S$, $u\lesssim(r/s)^{1/2+\eta}$, giving relative error $o(1)$ for $V=o(s/r)$.

\section{Proof of the upper bound}\label{be:upper}
Set $\delta=n^{-1/3}/2$, $h=\delta^2$ and $L=1+\log(1/h)$.
\begin{proposition}[Effect of an eightfold increase in sample size]\label{be:oct}\label{a:M67}
For every fixed $q\ge0$,
\[
 \|\mu_{{\rm P},8n}-\mu_{{\rm P},n}\|_{(q)}\le C_{d,q}h .
 \tag{8}\label{be:pair}
\]
Moreover, there is a bounded sequence {of radial Schwartz functions $\mathfrak b_n:\R^d\to\R$}, common to all fixed $q$, such that
\[
 \left\|\frac{\mu_{{\rm P},8n}-\mu_{{\rm P},n}}{4h}-\mathfrak b_n(x)\dd x\right\|_{(q)}\to0.
 \tag{8a}\label{be:profile24}
\]
\end{proposition}
\begin{proof}
Apply \eqref{eq:S35} to the averaged endpoint laws $\mu_0^\psi,\mu_1^\psi$ {at $\rho=|\zeta|$ for $\zeta\in\R^d$. Removing short distances at center zero gives a smooth odd function $E=E_n:\R\to\R$. We use $\mathcal R:\R\to\R$ from the same formula.} By Proposition~\ref{pr:spec}, including the center correction, for some $0<\gamma<1/2$,
\[
 \begin{aligned}
  \sup_{|\rho|\le L^3}|C_W^\psi(\rho)-E(\rho)|&\le C h^{3/2+\gamma},\\
  \sup_{|\rho|\le L^3}(1+|\rho|)^k|E^{(j)}(\rho)|&\le C_{j,k}h^{3/2}\qquad(j,k\ge0).
 \end{aligned}
 \tag{10}\label{be:spec}
\]
Take an even $\vartheta\in C_c^\infty((-1,1))$ equal to one on $[-1/2,1/2]$. For $\Delta_n^\psi=(\mu_1^\psi-\mu_0^\psi)/(4h)$ define the approximating density by
\[
 \widehat{\mathfrak b}_n(\zeta)=\frac{\rho E(\rho)}{16h^{3/2}}\vartheta(\rho/L^3)+\frac{\mathcal R(\rho)}{4h}.
\]
By \eqref{be:spec} and \eqref{eq:S8} the profiles are bounded in even Schwartz space. This persists under radial extension (iterate $g'(\rho)/\rho=\int_0^1g''(u\rho)\dd u$ near zero) and inversion. By \eqref{eq:S35}, \eqref{be:spec} on $[0,L^3]$ and \eqref{eq:S38} beyond $L^3/2$, the Fourier $L^1$ error is $O(h^\gamma L^{3(d+1)})$. Inversion on $|x|\le L$, then \eqref{eq:P4} and rapid decay outside, give weighted error
$O_q(h^\gamma L^{4d+3+q}+h^{-1-q/2}e^{-cL^3}+L^{-1})=o(1)$.
Restoring the endpoint balls costs $\Oinf$ by \ref{a:M68}. This proves \eqref{be:profile24} and \eqref{be:pair}.
\end{proof}
\section{Compactness and identification of the coefficient}\label{bl:sharp}
For $\nu_n$ and $\mathfrak D_n$ as in \eqref{eq:main-step-scale}, we obtain from \eqref{eq:S35}, \eqref{eq:S38} and \eqref{eq:P6}, {for each fixed $\rho\in\R$ and the function $\mathscr T_n:\R\to\R$ defined below},
$\widehat{\mathfrak D}_n(\rho {\msrevisioncolor \mathbf e_1})=\mathscr T_n(\rho)+o(1)$ with $\mathscr T_n(\rho)=\rho C_W(\rho)/(16h^{3/2})+\mathcal R(\rho)/(4h)$.
\begin{proposition}[Compactness and identification]\label{pr:secondcompact}\label{a:M74}
The sequences $\mathfrak D_n,\nu_n$ are relatively compact simultaneously in all weighted norms, with radial Schwartz limits. If $\mathscr T_n$ converges pointwise on $(0,\infty)$, then $\nu_n\to f_d\,\dd x$ with $\widehat f_d(\rho {\msrevisioncolor \mathbf e_1})=-\tfrac43\lim_n \mathscr T_n(\rho)$.
\end{proposition}
Since $4h=n^{-2/3}$, \eqref{be:profile24} and \eqref{eq:P6} give $\mathfrak D_n=\mathfrak b_n\dd x+o_{(q)}(1)$. Hence $-\sum_{j\ge0}4^{-j}\mathfrak D_{8^jn}$ converges absolutely in each norm to $\nu_n$ by telescoping and weak convergence (\ref{a:M68}, \eqref{eq:P6}), proving the bound in Theorem~\ref{be:main}. Replacing $\mathfrak D$ by its density approximant costs $o_{(q)}(1)$ in this sum. Both approximants are bounded in Schwartz space, hence relatively compact. Apply Fourier uniqueness and dominated convergence to obtain the factor $-4/3$.\Fin

Theorem~\ref{thm:cw5} and \eqref{eq:reslim} supply the two limits, including the parity correction near time zero. Proposition~\ref{pr:transfer6} represents the coefficient by Gaussian tie integrals, yielding \eqref{eq:ratio40} and nonvanishing by Theorem~\ref{thm:sharp6}.
\section{Optimality across selection rules for maximizers}\label{be:uniform}
Use $h=n^{-2/3}$ and the notation of Section~\ref{sec:sharpProof}. In its integral for $D_R-1$, put $t=Rb$. By \eqref{eq:weight-main} the scaled log integrand converges uniformly on $[\epsilon,H]$ to $\phi(b)=b-I_db^3$ after division by $R^3$. The omitted mass is at most $e^{\epsilon R^3}$, so for $0<\epsilon<\min(b_*,\phi(b_*))$ the normalized weight concentrates at $b_*$ and $D_R\to\infty$. The ratio $B_d(Rb)/(R^5 T_*(Rb))$ is bounded by $C(R^{-5}+b^5)$ and converges uniformly near $b_*$ to $J_db^5$. This proves \eqref{eq:sph-sign} and, by \eqref{be:signed} at fixed $R$,
\[
 \lim_{R\to\infty}\lim_{n\to\infty}\frac{D_R-\E F_R(U_n)}{hR^5 D_R}
 = J_d b_*^5=:J>0 .\tag{Q0}\label{merge:baseline}
\]
{Use the measurable diameter pair $T\mapsto(x_T,y_T)\in T^2$ on $\mathcal K_0$ from Section~\ref{sec:shape-compare}. Translating the pair for $T_n$ by $c(K_n)$ gives $X_n^+,X_n^-$.} {For Borel $F:\R^d\to\R$ with integrable difference} $\Delta F=F(X_n^+)-F(X_n^-)$ and $E\in\sigma(T_n)$, {optimizing over measurable $\beta:\mathcal K_0\to[-1,1]$ by taking the sign of the conditional mean gives}
\[
 2\mathcal H_n(F;E):=\E[\one_E|\E[\Delta F\mid T_n]|]
 =\sup_{|\beta|\le1}|\E[\one_E\beta(T_n)\Delta F]|.\tag{Q4}\label{eq:shape-dual}
\]
{Both $\mathcal H_n$ and $\mathcal D_n$ take values in $[0,\infty)$ on pairs of tests and shape events. For $\mathcal D_n$ take $A\in\sigma(T_n)$ and even Borel $F:\R^d\to\R$ of at most linear growth and put}
\[
 \mathcal D_n(F;A)=\sup_D\left|\E\left[\one_A\int F({c(K_n)}+x)\,D_{T_n}(\dd x)\right]\right|,
 \tag{Q4a}\label{eq:corelift99}
\]
{where the supremum runs over measurable signed kernels $T\mapsto D_T\in\mathcal M(\R^d)$ on $\mathcal K_0$ satisfying} $\operatorname{supp}D_T\subset T$, $D_T(T)=0$ and $|D_T|(T)\le2$. They include differences of translation-equivariant rules. We omit sure events.

\phantomsection\label{be:uniform-lower}\label{be:uniform-upper}\label{sec:rules-consequences}
To bound the radial and coverage errors uniformly as $Q$ ranges over $\mathcal Q_{\rm tr}$, take $D=Q-Q^\sigma$ in \eqref{eq:corelift99}. On $E_n$ of \eqref{L:eq:event}, projection to the endpoints costs $o(h)$ for fixed $R$ by \eqref{L:eq:compexpr} and \eqref{L:eq:boundedlift}. By Corollary~\ref{L:cor:reduce} and Theorem~\ref{O:th:Zhigh}, the complementary contribution and $2\mathcal H_n(F_R;E_n)$ each have limsup at most $CR^2$ after division by $hD_R$. Thus
\[
 \limsup_{n\to\infty}\sup_Q\frac{|\E F_R(Y_n^Q)-\E F_R(U_n)|}{hR^5D_R}
 \le CR^{-3}.\tag{Q6a}\label{eq:uniformgain102}
\]
Fix $R$ so that $CR^{-3}<J/8$ in \eqref{eq:uniformgain102} and the inner limit in \eqref{merge:baseline} exceeds $7J/8$. For $b=HR$ and $B_n^Q(t)=\PP(|Y_n^Q|\le t)-F_*(t)$, all large $n$ satisfy
\[
 \int_0^b R^2e^{R^2t}B_n^Q(t)\dd t
 =D_R-\E F_R(Y_n^Q)\ge c_0 h,\qquad c_0=JR^5D_R/2.\tag{Q7}\label{eq:uniform-test}
\]
Thus $\rho_n^Q$ and $\sup_t |B_n^Q(t)|$ are $\gtrsim h$ by Lipschitz duality and boundedness of the weight. Equation \eqref{O:eq:utv} gives all radial upper bounds, including $\sup_t|B_n^Q(t)|\le C_0 h$. Choose $0<a<b$ with $C_0(e^{R^2a}-1)\le c_0/2$. Restricting \eqref{eq:uniform-test} to $[a,b]$ leaves at least $c_0h/2$, proving $\inf_Q\sup_{a\le t\le b}B_n^Q(t)\gtrsim h$.

{A rule is orthogonally equivariant if $Q(OK,OB)=Q(K,B)$ for every $O\in O(d)$, $K\in\mathcal K_d$ and Borel $B\subset\R^d$. For such rules, including} \msruleref{outer}, isotropy of $K_n$ gives isotropy of $Y_n^Q$. Averaging the dual tests over rotations and lifting radial tests by the norm give $\Delta_n^Q=\rho_n^Q$ and $\|\Law(Y_n^Q)-\mu_*\|_{(q)}=\|\Law(|Y_n^Q|)-\Law(|U_*|)\|_{(q)}$ at every $n$.

\setcounter{section}{0}
\renewcommand{\thesection}{S\arabic{section}}
\renewcommand{\theHsection}{supp.\arabic{section}}
\renewcommand{\theHtheorem}{\theHsection.\arabic{theorem}}
\section*{Distributional differences and the second-order coefficient}\label{be:guide}

\section{Poisson interpolation and a characteristic function identity}\label{sec:path}
\subsection{Step size and observation region}
\msstep{E41}
For the two types of hyperplanes in the interpolation, take $k=2$, $\delta=e/2$, $h=\delta^2$, $L=1+\log(1/h)$ and {\msrevisioncolor $|t|\le H_{\rm obs}=3/(8\delta)$} in Section~\ref{be:discrete}. {\msrevisioncolor We distinguish this intercept cutoff from the search radius $H\le R_*=H_{\max}=1/(16\delta)$. For small $h$, $H_{\rm ext}=H_{\max}+2<H_{\rm obs}$.} The dominant type is the least $l$ with $\alpha_l\ge1/2$.

\msstep{R03}
{\msrevisioncolor On the search ball $B$ use the integer score $S=X/\delta:B\to\Z$} and a uniform direction independent of the ranking in Section~\ref{sec:split}. Hold this direction fixed as the counts vary and take {\msrevisioncolor $Y=Z_{\rm res}(\sin(\rho\,\cdot))\in\R$} from Section~\ref{be:shiftsection}. Assign distinct constant colors to insertions and reflect them together. Before each involution in \ref{a:E55}, integrate out hyperplanes missing the ball, also for the full $Z$. Their independent likelihood score is centered by sign summation. {\msrevisioncolor Use the larger ball for differences and retain $|t|\le H+2$ for centers moving by at most one.} Before and after reflection, excluding score, grid and cutting hyperplanes preserves open-cell suprema on dense countable sets. Keep integer ties, using closure contact only as a necessary condition.

\subsection{Mixed derivatives of the maximum score}
Set $\gamma=4K_2$, $b=-2B_2=e_{-1}-e_1$, zero on empty cuts.
\msstep{E43}
To separate the leading covariance from the three remainders, write the projection endpoints as $a_j=-h_{A_j}(-v)$ and $b_j=h_{A_j}(v)$. For almost every intercept, $|m|\le j\iff a_j<t<b_j$. Since $\tfrac12\int(b_j-a_j)\dd\sigma=\mathcal W_j$,
\[
 \gamma=3e_0-\oneb{|m|\le1},\qquad
 \int\gamma\dd\nu=3\mathcal W_0-\mathcal W_1,\qquad
 b=\oneb{b_0<t<b_1}-\oneb{a_1<t<a_0}.
\]
Let $G_\rho(t)=\cos(\rho t)$ and $g_\rho(t)=-2\rho\sin(\rho t)$. {\msrevisioncolor At $\lambda=0$ let $\E_\tau^\psi$ average also over the center $\xi$ of $B(\xi,R_*)$ with density $\psi$ from \ref{a:E66}. With $m=n$ in Section~\ref{sec:decomp}, write $\mu_\tau^\psi=\mu_{n,\tau}^\psi$ for the law of the selected point and $\mu_\tau$ for the interpolation law with center fixed at zero.} {We regard $S_\tau,R_{Q,\tau},R_{Y,\tau},C_W^\psi$ and $\mathcal R$ below as real functions of $\rho\in\R$, suppressing this argument when convenient. Set}
\[
 \begin{aligned}
 S_\tau&=\widehat\mu_\tau^\psi(\rho {\msrevisioncolor \mathbf e_1})-\E_\tau^\psi Y_0,\\
 R_{Q,\tau}&=\E_\tau^\psi\int b\,t Z(g_\rho)\dd\nu,\quad
 R_{Y,\tau}=\E_\tau^\psi\int b\,g_\rho(t)\dd\nu,\\
 C_W^\psi(\rho)&=\int_0^1\E_\tau^\psi[(3\mathcal W_0-\mathcal W_1)Z(\sin(\rho\,\cdot))]\dd\tau.
 \end{aligned}\tag{S7}\label{eq:S7}
\]
Here ${\msrevisioncolor \mathbf e_1}$ denotes the first coordinate direction. {\msrevisioncolor The factors multiplying $Z$ in \eqref{eq:S7} ignore the colors, so conditioning as in Section~\ref{be:shiftsection} permits replacing $Z$ by $Z_{\rm res}$. Substituting} $K_2=\gamma/4$ and $B_2=-b/2$ into \eqref{be:mix} and using rotational symmetry {with $\eta\in\R^d$ and $\rho=|\eta|$} gives
\[
 \begin{aligned}
 \widehat\mu_1^\psi(\eta)-\widehat\mu_0^\psi(\eta)
   &=\frac{\rho}{4\delta}C_W^\psi(\rho)+\mathcal R(\rho),\\
 \mathcal R&=S_1-S_0-\tfrac14\int_0^1(R_{Q,\tau}+R_{Y,\tau})\dd\tau .
 \end{aligned}                                                 \tag{S35}\label{eq:S35}
\]
\subsection{Bounds for Fourier inversion}\label{sec:required}
\begin{proposition}[Leading covariance and remainders]\label{pr:tail}\label{pr:spec}
The inverse transform of $\mathcal R$ satisfies \eqref{eq:S24}. The center correction and the high-frequency integral in \eqref{eq:S38} are $\Oinf$. At a fixed center, \eqref{be:spec} holds with $E=\sum_{s\ge h^{1-\omega_0}}C_s$ and {\msrevisioncolor $0<\omega_0=\alpha^2$, $\gamma=\alpha/2$ as in \ref{a:M61}--\ref{a:M62}}.
\end{proposition}
Integrate \eqref{eq:S8} in \eqref{eq:S35} for the remainder. The two-ball comparison of Appendix~\ref{app:E} and \eqref{eq:S37} give the second assertion since $L\log^3(2+L)\le L^3/2$ for large $L$. Sections~\ref{sec:split}--\ref{sec:sum} prove the last assertion.

\section{Recovering the distribution and fixing the sample size}\label{sec:fix}
\subsection{Identification of the limiting law}\label{sec:limit}
\msstep{M68}
With the same sample and direction, restoring the endpoint balls changes the selection only if a nonnegative score occurs beyond radius $H_{\max}-1$. By \eqref{eq:P4} this costs $\Oinf$ even with the weight $O_q(e^{-q})$.
For $u=\sum b_i h_{x_i}$, the corresponding centered Poisson score has log characteristic function $-\int u^2\dd\nu/2+O(e\int|u|^3\dd\nu)$, and the original scores have drift $-\kappa|x|^2$. Cover each fixed ball by $O(t^{-d})$ balls of radius $2t$. For $t\ge e^2$, \ref{a:R06} bounds the probability of centered oscillation exceeding $\epsilon$ over distances $\le t$ by $Ct^{-d}\exp(-c\epsilon/\sqrt t)$. Taking the upper limit from open cells preserves this bound and leaves fixed-point laws unchanged almost surely. Set scores to $-1$ outside the closed search ball. Compact process convergence, Lemma~\ref{lem:exist} and tightness by \eqref{eq:P4} imply $U_{{\rm P},n}\Rightarrow U_*$ by \cite[Theorems~2.3 and~2.7]{KP}.

\subsection{De-Poissonization}
We treat the reference model and the constant-density model of Supplement~\ref{sec:flatnew} together. Fix $A,B,b>0$ with $3Ab<1$ and $Bb\le1/2$. Use \eqref{eq:M0} on $|x|<b/e$ with a fixed absolutely continuous law for the independent direction, uniform when identifying the reference limit. For $2/3\le u\le3/2$, take either a Poisson sample of mean $nu$ with density $A$ or a sample of size $n$ with density $uA$ relative to $\dd\sigma(w)\dd T_0$ on $|T_0|\le b$. There $\E[D\mid w,T_0]=-BT_0$. Observations outside this band do not affect selection. The reference parameters are $A=b=1/2$, $B=1$.

\msstep{M69}
To control the effect of fixing the sample size, we use the following tail bound for both sampling schemes and $1\le R\le b/e$.
\begingroup\small
\[
\PP\{\text{some open-cell point in the search ball has norm at least }R\text{ and nonnegative score}\}
                         \le C e^{-cR^3}.                     \tag{P4}\label{eq:P4}
\]
\endgroup
\textit{Proof.} Integrating the signed density from $0$ to $ew^\top x$ gives a mean score of $-uAB|x|^2/(2d)$. In a shell of radius $R$ the mean band count is $O(R/e^2)$ and $eR\le b$. Sum the shell bound of \ref{a:R06} dyadically with $\delta=e$. For the reference Gaussian limit first relax the threshold to $-1$, pass to the limit on a finite net and let the net become dense.\Fin

\msstep{M70}
To compare the two laws as the intensity varies, take {a measurable $f:\R^d\to\R$ with $|f(z)|\le(1+|z|)^q$} and denote its expectations under Poisson and fixed sample sizes by {$\Phi_n,H_n:[2/3,3/2]\to\R$}, respectively.
\begin{proposition}[Scale derivatives and limiting density]\label{pr:density}
{For the Poisson and fixed-size samples the selected points admit respective approximating densities $j_n^{\rm P},j_n^{\rm fix}:[2/3,3/2]\times\R^d\to[0,\infty)$} uniformly bounded in Schwartz space in $z$, as are their first two $u$-derivatives. {For $a\in\{\mathrm P,\mathrm{fix}\}$ define $J_n^a:[2/3,3/2]\to\R$ by $J_n^{a}(u)=\int f(z)j_n^{a}(u,z)\dd z$. We suppress $a$ when clear. Then}
{$\sup_u |H_n(u)-J_n^{\rm fix}(u)|\le C_qe^{-cn}$ and the same bound for $\Phi_n-J_n^{\rm P}$.}
In particular, for $3/4\le u\le5/4$,
$|\Phi_n(u)-H_n(u)|\le C_q/n$.
The reference limit has an orthogonally invariant Schwartz density $p_*$.
\end{proposition}
\begin{proof}
Average $\xi$ with smooth probability density $\psi$ on the unit ball. Set $y=ux-\xi$, $t=uT_0/e-w^\top\xi$. For dyadic $4\le R\le b/(4e)$ and large $n$, $|y|<R$ stays inside the search and $|t|\le R$ implies $|T_0|\le b$. The latter band count is binomial $(n,2AeR)$ or Poisson of mean $2AneR$. Given the count, $(w_i,t_i)$ are i.i.d.\ uniform independently of $u,\xi$. Draw independent Rademacher responses to select {$Y_R\in\overline B(0,R)$ from the maximizing cells in $|y|<R$}. Relative scores and projection order are preserved. {The random likelihood $L_R:[2/3,3/2]\times\overline B(0,1)\to(0,\infty)$ and the density $j_{n,R}$ of $(Y_R+\xi)/u$, with the same domain and codomain as $j_n$, are given by}
\[
 L_R(u,\xi)=\prod_{|t_i|\le R}\{1-BeD_i(t_i+w_i^\top\xi)/u\},\qquad
 j_{n,R}(u,z)=u^d\E[(\psi L_R)(u,uz-Y_R)] .
\]
{Here $\psi L_R$ is extended by zero outside the unit ball in $\xi$. At the largest $R$} the transformed search contains $|x|<c/e$. Taking $j_n=j_{n,R}$ gives the first bound by \eqref{eq:P4}, using the same direction on both balls. For the finitely many smaller $n$, any fixed Gaussian density suffices after increasing the constants.

\msstep{M71}
To bound derivatives independently of the test function, perturb $(u,\xi)$ in a complex polydisc of radius $cR^{-3/2}$. Under the real response law the likelihood factor ratios $1+g_i$ are i.i.d.\ independent of the count $N$, with $\E g_i=0$ and $|g_i|\lesssim e/\sqrt R$ since real factors exceed or equal $1-Bb$. Thus
$\|\prod_{i=1}^N(1+g_i)\|_2^2=\E(1+\E|g_1|^2)^N\le\exp(Ce^2\E N/R)=O(1)$,
{so, in the $L^2$ norm under the response law at the real parameters $(u,\xi)$, Cauchy's formula gives} $\|\partial^\alpha L_R/L_R\|_{2,u,\xi}\lesssim_\alpha R^{3|\alpha|/2}$.
For $R>4$, couple $j_{n,R/2}$ using the same direction and $L_R$, integrating out extra signs. Density integrands and derivatives agree when $Y_R=Y_{R/2}$. A change requires a nonnegative score at $|x|\ge(R/2-1)/u$, with probability $\le Ce^{-cR^3}$ by \eqref{eq:P4}. Differentiate under expectation by exponential count moments. Changing back to $\xi$ leaves polynomial factors on $|z|\le CR$. Thus Cauchy--Schwarz gives
$\sup_u\|\partial_{u,z}^\alpha(j_{n,R}-j_{n,R/2})\|_{L^1(\dd z)}\le C_\alpha e^{-c_\alpha R^3}$.
For $R=4$ omit the smaller ball. Integrating $F=\partial_{u,z}^\alpha(j_{n,R}-j_{n,R/2})$ once per coordinate gives $\|F\|_\infty\le\|\partial_{z_1}\cdots\partial_{z_d}F\|_1$, summable with all polynomial weights since $|z|\le CR$.
\msstep{M72}
For $3/4\le u\le5/4$, we compare the two laws by conditioning on an arrival time. Generate absolute intercepts at Poisson rate $2Anu$ with independent equiprobable signs and uniform normals. Given arrival $n+1$ at $S/(2Anu)$, $S\sim\mathrm{Gamma}(n+1,1)$, the first $n$ unordered locations are i.i.d.\ uniform up to that time. Set $V=n/S$. On $\mathcal E=\{2/3\le uV\le3/2\}$ the time exceeds $b$ since $3Ab<1$, giving density $AuV$ on $[-b,b]$. With unchanged conditional responses the gamma tail and polynomial search radius give
$\Phi_n(u)=\E[\one_{\mathcal E} {J_n^{\rm fix}(uV)}]+O_q(e^{-cn})$
{for the fixed-size approximation. Taylor expansion with bounded second derivative gives $J_n^{\rm fix}(u)+O_q(n^{-1})$} since $\E V=1$, $\Var V=1/(n-1)$ for $n>1$ and Cauchy--Schwarz bounds the discarded linear term exponentially.

For the reference model at $u=1$ with a uniform direction, taking the supremum over $f$ gives
\[
 \|\mu_n-\mu_{{\rm P},n}\|_{(q)}\le C_q n^{-1}. \tag{P6}\label{eq:P6}
\]
By \ref{a:M68} the approximating densities converge weakly to $\mu_*$. Relative compactness of bounded sets in Schwartz space gives $p_*$, invariant by symmetry.
\end{proof}

\section{Finite differences of integer scores and expansion by distance}\label{sec:split}
\subsection{Cutting hyperplane and ranking}
Call the highest-ranked box on each side and each box whose comparison changes in \eqref{be:first} \emph{marks}. A \emph{sequence} records them in order of creation, with shift coefficients and remaining comparisons.

\msstep{R04}
To group sequences by the distances between their marks, first cut the boxes of mesh $h$ {with phase uniform on $[0,h)^d$ by the hyperplane $J=(u,t_J)\in\sph^{d-1}\times\R$}. On each side break ties by projecting box centers onto one independent uniform {direction $\Theta\in\sph^{d-1}$}, fixed throughout. For comparison order see \ref{a:R17}.

For \ref{a:R16}--\ref{a:R19} let $d_{\max}$ be the largest distance of a mark to its nearest predecessor, including the initial pair and truncating each distance below at $h$. {With a common log-uniform phase $\Omega$ on $[1,2)$ independent of the grid phase} let $C_s$ collect sequences with $S\le d_{\max}<2S$, $S=\Omega s$, {$s=2^jL^{-J_{\rm dist}}$, $j\in\Z$, for a fixed large exponent $J_{\rm dist}$}. Include $h/4<s<h$, so $C_W=\sum_s C_s$. Set $p_t=\sqrt{h/t}$, $B_s=hp_s$.

For $s\ge L^{-{J_{\rm dist}}}$ put $b_s=\min(s,s_1)$ with $s_1<1$ fixed and small. For the three types in \ref{a:R19} {let $\widetilde D_{s,v}$ collect each dyadic class $v=2^jh$, $j\ge0$, in} $h b_s^{-M_0}<v<s b_s^{M_0}$, and $A_s$ the remainder {including all fourth differences. The class $v$ covers $[v,2v)$, with $[0,h)$ merged into the first class. Thus $C_s,A_s,\widetilde D_{s,v}:\R\to\R$ are contributions at frequency $\rho$.} Use \hyperref[eq:F1]{(F1)} on $\widetilde D$ and conditional Gaussian bounds on $A_s$. Reflection requires $h/s\le x=v/s\le x_0$, where $x_0$ depends on dimension, partition and direction ball, independently of $M_0,{J_{\rm dist}}$, and may decrease. For $x_0<x\lesssim1$ use the absolute count of \ref{a:R19}.

\msstep{R16}
{For each pair of nonempty box parts on opposite sides, let $m\in\Z$ be the difference of the supremal integer scores over their open cells (positive minus negative) and $\Gamma\in\{0,1\}$ the indicator} that both parts lead their sides under the same ranking at every distance. Raising the positive side by one ($V$) preserves $\Gamma$ and increases $m$ by one. Thus by \ref{a:E43},
\[
 4(3\mathcal W_0-\mathcal W_1)
   =4\int\sum_{\rm pair}\Gamma\gamma(m)\dd\nu(J)
   =\int\sum_{\rm pair}\{E(V^2)+E(V)^2\}(\Gamma e_0)\dd\nu(J).
\]
For $E(V^2)=(I-V_\epsilon)(I-V_{-\epsilon})$ add $\epsilon\sigma$ on side $\sigma=\pm1$ and average over $\epsilon=\pm1$.

\msstep{R17}
For $G=\Gamma e_0$, {use the operators of \eqref{be:count}. The insertion $T_\epsilon$ uses fresh constant colors to match the score shift $V_\epsilon$ at all marks, and $Q_\epsilon\ge0$ is the product of the corresponding count ratios.} To introduce at most one new mark per shift, group the comparison bounds on each undesignated part into one factor. Within the integral {\msrevisioncolor weighted by $Y=Z_{\rm res}(\sin(\rho\,\cdot))$}, \eqref{be:count}--\eqref{be:first} give
\[
 (I-V_\epsilon)(I-V_{-\epsilon})G
 \ \longmapsto\ (I-V_{-\epsilon})\{(1-Q_\epsilon)G+\sum_q D_q\}.
\]
Here $D_q$ is the $q$th summand of \eqref{be:first} including $V_\epsilon F_0$, with ideal scores before the differing factor and actual scores after it. Mark $q$, whose height is within boundedly many steps of an existing mark. Apply the next shift with labels fixed, without conditioning on their selection, since $V_{-\epsilon}$ preserves rankings and $Q_\epsilon$ and commutes with insertion.

Order comparisons by box-center distance from the initial midpoint with independent continuous tie keys for parts on each side. Fix this order before removing empty parts, also for larger balls and fourth differences. Begin the first shift with the two groups of opposite-side parts near the respective initial boxes, in uniformly random order. Use a small fixed fraction of the initial distance as radius so each increment is constant within the group. For a discrepancy designate its highest-ranked box $q$ once and include its ranking indicator in $D_q$, replacing the ranking comparisons individually at the next shift.

\msstep{R18}
To choose insertion bands symmetrically in the projection gaps, let $a_0$ be the smallest distance between box centers on opposite sides. Take the first ball of normals on a fixed finite net where all distinct mark centers have absolute projection gaps at least $c_d$ times their distances. Avoiding finitely many equatorial bands and shrinking the radius ensures existence, constant ordering and independence from mark numbering. Expand directly if $a_0\le C_d h$, choosing $C_d$ after the ball and color subdivision so all dominant bands otherwise have mean at least one.

Prescribe $\pm\epsilon$ in projection order. At each side change choose either endpoint equiprobably and take the band from $ca_0$ to $2ca_0$ inward, $4c<c_d$, even in narrow gaps. If the extreme values agree, choose either extreme equiprobably and use the same band distances outward for an extra switch. Opposite outer values then ensure exact matching modulo the common score offset using increments $(lD/2)\sgn(\omega^\top x-t)$. Each jump uses the dominant type, one two-step or two one-step hyperplanes. Split constant colors equally for each type with equal rates for both signs, assigning distinct colors by uniform permutation. Sample independently with uniform normals in the ball and uniform intercepts in the chosen intervals, as their widths are constant. Matching holds within a small fraction of $a_0$ of each mark for its prescribed sign, possibly differing on a nearby opposite-side group.

Band means $\asymp a_0/h$ bound $1-Q_\epsilon$ by $Cp_{a_0}$ times a fixed-degree polynomial in normalized deviations. With one-step colors, means $\asymp\tau a_0/h$ give {\msrevisioncolor $Cq_{a_0}$. For $t>0$ write $q_t=q_t(\tau)$, with $q_t(0)=1$ and $q_t(\tau)=\min(1,p_t/\sqrt\tau)$ for $\tau>0$.} Expand small means directly and keep these branches expanded under reflection.

\msstep{R19}
We classify sequences by when they reach the largest distance band and where the first discrepancy occurs. Type I comprises sequences with initial distance in the band $[S,2S)$ of \ref{a:R04} and first discrepancy in a nearby opposite-side group. Here $v$ is the distance class between the highest-ranked box in the group and its nearby initial box. For initial distance below $S$ in class $v$, call the sequences first entering the band at the first or second addition types II and III, respectively. These are the three types used for $\widetilde D_{s,v}$.

For small distance ratio $x=v/s$ write $B_s=h p_s=v p_s p_v^2$. Denote the search radius by $H$ and put $C_H=C(1+H)^C$. Bound {\msrevisioncolor $|Y|$} by a centered deviation over width $O(H)$ and incorporate this estimate into the following bounds. Two nearby opposite-side marks restrict the cut width to $Cv$. If another discrepancy occurs at distance $t\ll v$, it must be on the side opposite the nearest mark, since on the same side the actual increments agree. Thus the width is at most $Ct$. Hence \hyperref[eq:S9]{(S9)} gives $p_s p_v$ from the initial and additional marks, and for the other shift we can use
\[
 vp_v+\sum_{t\ge h}\min(t,v)p_t\le Cvp_v.                      \tag{R2}\label{eq:R2}
\]
The sum is dyadic. For type III use this before introducing the distant mark. The contribution of each type is at most $C_H B_s$. We avoid probabilities conditional on selection by fixing each mark and the comparison order, relaxing to necessary high-score events, and then summing by \hyperref[eq:S9]{(S9)}.

Types I and II meet the lower endpoint by the first shift. Including child terms at or above the upper endpoint contributes at most $C_Hvp_sp_v\sum_{t\ge2S}p_t\le C_H B_s\sqrt x$. Under weights determined by the parent labels we can then sum the count term, direct differences, and all discrepancies to recover the last difference $I-V_{-\epsilon}$ by \eqref{be:count}.
If the preceding discrepancy in type III has nearest distance at least $T\gg v$, the same counting argument gives the bound $C_HB_s\sqrt{v/T}$.

\subsection{Mass of each sequence and exterior upper bounds}
\msstep{M58}
We bound the absolute mass of the fourth differences by transferring the four factors of $E(V)^2=(I-V)^2(I-V^{-1})^2$ one at a time. Make the difference between sides one step, using one hyperplane of a distinct one-step color for each switch in \ref{a:R18}. Relative values need only agree at all marks, regardless of the common endpoint constant. Expand directly when the minimum opposite-side distance $a$ is at most $C_dh$ or when $\tau a/h$ is small. In either case the contribution is at most $Cq_a$. If an inserted hyperplane crosses an undesignated part, subdivide the open part further. The increment is constant on each argument defining a previously designated maximum, so we can repeat the product-difference procedure.

Let $j$ be the number of added marks. Of the $1+j$ initial and additional distance classes, let the largest be comparable to $s$ and the smallest be $t$. Whenever the new nearest distance is at most a sufficiently small fixed fraction of the previous minimum, a same-side comparison cannot change because the actual increments agree. The cut width is therefore at most a constant times the initial distance or the updated opposite-side distance. There are at most four updates, so $Ct$ suffices.

Choose one occurrence of the maximum and extract $p_s$. For each remaining class, summing $p_u$ over $u\ge t$ gives $Cp_t$. The minimum opposite-side distance is at least $ct$, so the count term is bounded by $C q_t$. The resulting bound is $C t p_s p_t^j q_t^{4-j}$. Divide by $hp_s$. For $j=0$ we have $t\asymp s$ and $\int_0^1 q_t^4\dd\tau\le2p_t^2$. For $1\le j\le4$, since $p_t\le q_t$,
\[
 \sum_{h\le t\lesssim s}p_t^{j-2}q_t^{4-j}
 \le\sum_{t\ge h}p_t^{-1}\min(1,p_t/\sqrt\tau)^3
 \lesssim\tau^{-1/2}.
\]
We split the dyadic sum at $p_t=\sqrt\tau$. After integration all contributions are bounded by $Chp_s$.
\msstep{M59}
We next bound the mass before reflection and identify the observations needed for local comparisons. For two-step sequences starting in the largest band without an initial nearby opposite-side discrepancy, the first count term costs $Cp_s$, as does a discrepancy since its distance is $\gtrsim s$. With the initial $p_s$ and joint cost $Csp_s$ for last shift and cut width this gives $Chp_s$. Using \ref{a:R19} for the three types gives absolute mass bounds before reflection
\[
 M_{A_s}=hp_s(1+M_0|\log b_s|),\qquad
 M_{\widetilde D_{s,v}}=hp_s.
\]
Even for $s<L^{-{J_{\rm dist}}}$, the sum over all $v$ without separating the three types is bounded by $CLhp_s$.

Fix marks, cut, insertions, phase and comparison keys. Translate to the first center $z$, so phase integration gives $h^{-d}\dd z$ and ranking uses only projections of center differences onto $\Theta$. Retain both discrepancy arguments at each mark and all comparisons in order. {\msrevisioncolor Split parts crossing the local radius. Here $V$ denotes the real weight from local tests and count factors. On each exterior part $i$, retain the tightest real threshold $d_i$ before integrating exterior scores.} These bounds use only the first maximum, marked gaps, artificial increments and at most one step of ranking strictness, hence only local intercepts and auxiliary variables {\msrevisioncolor as in \ref{a:D52}. As in \ref{a:C03} and \ref{a:D04}, $d=(d_i)$ denotes these thresholds and $|d|=\sup_i|d_i|$ in threshold bounds. The indicator $H_I$ requires all relative scores at test points with radii in $I$ to obey the corresponding upper bounds.}

For the three types, Appendix~\ref{app:G} strengthens the absolute bound by the factor $(v/s)^b$ in \eqref{eq:F1}, uniformly over sample-independent $|g|\le1$ with $b>0$ independent of $M_0,{J_{\rm dist}}$.

\section{Distance sums and frequency derivatives}\label{sec:sum}
We control the short-distance error in \eqref{eq:M.52a} separately and sum all other scales by interpolation in \eqref{eq:S45}.

\subsection{Transfer of the remaining long-distance sequences to a Gaussian field}
Fold about the first mark $z$ as in \ref{a:B02}, reversing both normal and response for negative intercepts. The two equiprobable orientations give $\dd\mu=\dd\sigma(\omega)\dd t$ on $t>0$, with $t+\omega^\top z$ in the intensity and $-\sin(\rho(t+\omega^\top z))$ in the likelihood numerator.

\msstep{M49}
To restrict the locations contributing at distances $L^{-{J_{\rm dist}}}\le s\le s_1$, set $l_s=1+\log(1/s)$ and $P=l_s^2$. By \ref{a:M59} the absolute weighted mass of $A_s$ is $O(hp_s l_s)$. With common order and the wider likelihood band, low candidates do not affect designations or bounds. Thus by the outer-annulus gain $Ce^{-cH^3}$ of \ref{a:R13}, shrinking to radius $2P$, retaining $|z|\le P$ and enlarging to $B(z,3P)$ costs $O_K(hp_s s^K)$ for every fixed $K$.

\msstep{M50}
The number of location cubes enters the mass bound only when we omit the exterior comparisons. Take $r\asymp C_ds$ dyadic from $3P$, $c=8r$, $a=64r<3P$ with large $C_d$ and small $s_1$. Marks, initial groups and insertion intercepts lie within $r/10$ of $z$. Use the coefficient $V$ including tests below $r$, exterior bounds $d$ and indicators $H_I$ over radii $I$ as in \ref{a:M59} and \ref{a:C03}. In relative coordinates $V,d$ and countable dense tests on open parts use only observations up to intercept distance $r$ and independent randomness, with no explicit dependence on $z$. By \ref{a:D04} with $b=s$, expand counts of mean $\lambda<1$ directly, truncate the others at $L^{10}(1+\lambda)$ and crossings of the first box at $L^{10}$, at total cost $\Oinf$. Bounded marked gaps then give $|d|\lesssim\delta L^{10}\le s^4$.

Let $\langle\cdot\rangle$ integrate over time, sequences, sample and location $h^{-d}\dd z$ and divide by $hp_s$. For the Poisson law,
\[
 \langle|V|H_{\ge r}\rangle_{\rm P}\le Cl_s,\qquad
 \langle|V|\rangle_{\rm P}\le C(P/r)^d l_s .                  \tag{M.49}\label{eq:M.49}
\]
For the latter bound, in each cube of side $c_dr$ apply \hyperref[eq:S9]{(S9)} to a fixed ball contained in every $B(z,r)$ and containing all marks. The former requires a single count over all of $B(0,2P)$.

\msstep{M51}
The count bound extends to higher moments of normalized sums over bands, including those restricted to small angular regions. Let $B$ be the count on $t\le a$ divided by $a/h$, or a normalized centered sum from Corollary~\ref{co:weight}. In each location cube allow a maximum over $Cs^{-C_2}$ pairs of deterministic parent bands and multiplier families, independent of the sample and marks. {\msrevisioncolor For each parent band choose an intensity scale $a_B>0$ so that its mean count before folding is at most $Ca_B/h$.} Choose affine cuts and parameters after centering each argument, taking suprema over arbitrary bounded multipliers outside the expectation. For these $B$ and fixed sums and products,
\[
 \langle |V|(1+|B|)^k\rangle_{\rm P}
       \le C_k(P/r)^d l_s^{C_k}\le C'_k s^{-D_1},\qquad D_1=d+1 .
                                                               \tag{M.52}\label{eq:M.52}
\]
In the proof of \eqref{eq:M.49}, convert the phase average back to a sum over boxes. Corollary~\ref{co:weight} preserves \eqref{eq:S9} up to logarithmic powers, and the count deviates on scale $\sqrt{a/h}$ with $a\ge h$. Use H\"older for products under $\langle|V|\,\cdot\,\rangle_{\rm P}$.

To control increments uniformly within boxes, take $q=s^{K_2}$, $K_2\ge20$, and let $Q$ range over grid boxes of side $q$ meeting $B(0,3P)$. Enlarge by $C_dq$ to $Q^+$ to include the nearest grid points in the same shell. {\msrevisioncolor In the folded coordinates of \ref{a:B02} and \ref{a:B31}, put $v_x(\omega,t)=\oneb{\omega^\top x>t}$ and $P_a f=\oneb{t\le a}f$. The centered score $S_z^\circ(x)=\sum_j d_j(N_j-\E_z N_j)(P_a v_x)$ on $t\le a$ satisfies}
\[
 B_q=\max_Q\ \sup_{x,y\in Q^+\cap B(0,3P)}
       \frac{|S_z^\circ(x)-S_z^\circ(y)|}{\sqrt{q\vee h}},
 \qquad
 \langle |V|(1+B_q)^k\rangle_{\rm P}\le C_k s^{-D_1}.
                                                        \tag{M.52b}\label{eq:M.52b}
\]
Use open parts and subdivide location cubes at width $q\gg h$. For centers $z_0,x_0$ of a location box and $Q$, a jump requires $|u-\omega^\top(z_0+x_0)|\le C_d q$ in original intercepts. This band has intensity $O(q/h)$, the tests (including $|u-\omega^\top z|\le a$) are affine per orientation and jumps are $\le2\delta$. Apply \eqref{eq:M.52} over the $O((1+P/q)^{2d})$ pairs.

For $|x|,|y|\ge T/8\gg a$ and $l=|x-y|\ge q$, intersect $|u-\omega^\top z_0|\le Ca$ with $|u-\omega^\top(z_0+x)|\le Cl$. At fixed $u-\omega^\top z_0$ the angular width gives band measure $O(a\min(1,l/T))$. Thus \eqref{eq:M.52} applies to $P_a(v_x-v_y)$, also to $P_a\oneb{|\omega^\top x|\le t}$ with $l=a$.

For $|\rho|\le s^{-\theta}$ and $z'\in B(0,P)$, rescale $z,z'$ to a unit cube. With $t=|u-\omega^\top z|\wedge a$ the multiplier $\sin(\rho(t+\omega^\top z'))$ is $O(P|\rho|)$-Lipschitz. Subtracting its value at $t=0$ and dividing by $|\rho|a$ gives a bounded multiplier of Lipschitz constant $O(P(a^{-1}+|\rho|))$ by differentiation (set to zero at $\rho=0$).

\msstep{M52}
To transfer the moment bounds to the law at location zero, apply \eqref{eq:I1}--\eqref{eq:I2} with $g(t)=\sin(\rho t)$, $\lambda=0$, $P=l_s^2$. For $t\le a$ let $N_a$ be the count and $D_z$ the density relative to location zero. The intensity change cancels over signs and the linear log term averages to zero over $z$. Jensen's inequality gives
\[
 |B(0,P)|^{-1}\int_{|z|\le P}D_z\dd z
                   \ge \exp(-CP^2hN_a).                       \tag{M.51}\label{eq:M.51}
\]
On $N_a\le Ca/h$ this is bounded below since $P^2a=O(1)$. For the supremum $B^{(0)}$ over $z'$ centered at zero, the centering change is $O(P\min(a,a_B)/\sqrt{a_B\vee h})=O(P\sqrt a)$ by \eqref{eq:I1}. Hence \eqref{eq:M.52} holds for $B^{(0)}$ at $z$. Multiply \eqref{eq:M.51} by the location-independent $|V|(1+|B^{(0)}|)^k\oneb{N_a\le Ca/h}$ and integrate at zero over samples and sequences. The discarded tail $O(e^{-ca/h})$ absorbs polynomial losses by Cauchy--Schwarz, bounding normalized sums by the count plus its mean.

\msstep{M53}\label{a:M54}\label{a:M55}
For the long-distance comparison, let $\mathrm G$ denote the law obtained by replacing only the contribution from $t>a$ by a Gaussian field. For the hard tests in \eqref{eq:I4} use $\theta_0=0$, $P\le L^2$, $r\gtrsim L^{-{J_{\rm dist}}}$, $|d|\le\delta L^{20}$. The truncation in \ref{a:M50} gives polynomial bounds in $h^{-1}$ on sequence measure and normalization. By \eqref{eq:fixedmass29} and \eqref{eq:M.49} the integrated errors in mass and signed integral are bounded by $CL^C\sqrt{h/r}\,l_s+\Oinf=O_{{J_{\rm dist}},K}(s^K)$ for every fixed $K$. Including \ref{a:M49} gives
\[
 \Mabs=\langle|V|H_{\ge r}\rangle_{\rm G}\le C l_s,\qquad
 A_s(\rho)/(hp_s)=\langle V H_{\ge r}Y\rangle_{\rm G}+O_{{J_{\rm dist}},K}(s^K).
 \tag{M.62}\label{eq:M.62}
\]

\msstep{M57}\label{a:M56}
The bounds in \eqref{eq:M.51}, \eqref{eq:M.52} and \eqref{eq:M.62} verify \eqref{eq:C.3}, so the conditional mean estimate applies. {\msrevisioncolor Write $Q_\rho=C(1+|\rho|)^C$, allowing $C$ to vary. For the decay exponent $\eta_G$ in Theorem~\ref{be:regression}, set $\xi=\eta_G/(1+2\eta_G)$ as in \eqref{eq:C.31}. For $0<\eta<\xi$ take} $K>1/2+\eta$ and multiply \eqref{eq:C.1} by $hp_s=h^{3/2}s^{-1/2}$ to obtain
\[
 |A_s(\rho)|\le C Q_\rho h^{3/2}s^\eta,
         \qquad |\rho|\le\min(L^3,s^{-\theta}).      \tag{M.33}\label{eq:M.33}
\]
Here $\theta>0$ is fixed as in Proposition~\ref{pr:hyb}.\Fin

\subsection{Short- and intermediate-distance sums}
\msstep{M60}
For the short-distance classes $\mathrm f=\{s<h^{1-\omega_0}\}$, use \ref{a:D52} and restore the original maximization constraints by telescoping over shells. By \ref{a:D25}, $UH_{\ge c}$ equals $UG_{\ge c}-\sum_{c\le j<S}V_jH_{\ge2j}$ plus \eqref{eq:D.48}. Multiply by $Y$, integrate and average over independent $S,O$ as in \ref{a:D26}, retaining signs for the last term. The three bounds are \eqref{eq:D.46}, \eqref{eq:D.47} and \eqref{eq:D.51}.

For the last bound include $\Theta$ among the normals of \ref{a:D05} and use lexicographic order in $O^{-1}$ coordinates at the second box. Under \eqref{eq:B1} simultaneous rotation of locations and $O$ controls each equatorial band separately. At fixed exterior comparisons the gap sum in \eqref{eq:B5} separates $k_\nu f_\nu$ into a first-center coefficient and angular test, leaving the fractional part of $C_B$ at the second center. Normalize as in \eqref{eq:T23} before angular averaging in \eqref{eq:T24} to retain \eqref{eq:D.50}.

\msstep{M61}
With $P=L^2$ and $|\rho|\le L^3$, the choice of comparison scale depends on distance. Take $\eps,\zeta$ as in \ref{a:D07}, $D_0=5d+1$ and
\[
 \kappa_{\rm rec}=\min\{\eps/2,\zeta\xi,\zeta\eta_G,\eps/(50d)-C_d\zeta\}>0.
\]
Fix $0<\alpha<\min\{\eps/6,\kappa_{\rm rec}/2,1/(2D_0)\}$ and $\omega_0=\alpha^2$. At short distances use $r\asymp h^{1-\eps}$ and $w=\delta h^{-\alpha}$, so $w/\sqrt r\asymp h^{\eps/2-\alpha}=o(L^{-60})$ and $A(w)=h/w=\delta h^\alpha$ in \eqref{eq:I6}. At intermediate distances use \eqref{eq:D.35} directly.

\msstep{M62}
At a fixed frequency, divide the three error bounds by $h^{1-D_0\omega_0}\delta$. Then \eqref{eq:D.46} contributes $h/(w\delta)=h^\alpha$ up to powers of $L$ and $\Oinf$ errors. In \eqref{eq:D.47} and \eqref{eq:D.51}, absorbing $A=L^{80d}$ in these powers, the combined factor is at most a constant times
\[
 \frac w\delta\left(\frac{\delta}{\sqrt c}+s_*^\xi+s_*^{\eta_G}+s_*^{-C_d}\vn^2\right)
 \lesssim h^{\kappa_{\rm rec}-\alpha}.
\]
Take $\epsilon_s=\sgn C_s(\rho)$ in \ref{a:D52}. Since $\kappa_{\rm rec}-\alpha>\alpha$ and $\alpha-D_0\alpha^2>\alpha/2$, we get $\sum_{s\in\mathrm f}|C_s(\rho)|=O(h^{3/2+\alpha/2})$, proving \eqref{eq:N1}.

At intermediate distances $s_0=h^{1-\omega_0}\le s<L^{-{J_{\rm dist}}}$, we bound the mass with and without the maximization constraints. Take $r\asymp C_ds$ and $a=64r$ as in \ref{a:M50}, now with $P=L^2$. For large ${J_{\rm dist}}$, $hL^K\le r\le L^{-J'}$. {\msrevisioncolor For one band, $\int_s$ sums relative configurations and branches and integrates over cuts, auxiliary variables and time as in \ref{a:D04}. Here $\Vn$ bounds the local weight for each sequence, while $\EE_{\rm P}$ integrates Poisson expectations against $h^{-d}\dd z$ on $|z|\le P$. With $b=s$ the unconstrained mass} $\int_s\Vn\appr s(s/h)^{5d}$ is polynomial, preserving $\Oinf$ errors over $O(L)$ classes. With constraints $\int_s\EE_{\rm P}[|V|H_{\ge r}]\appr hp_s$ by \ref{a:M59}. Thus \ref{a:D52} and \eqref{eq:D.35} give
\[
 |C_s(\rho)|\appr hp_s(\delta+s^{1/2+\xi})+\Oinf
     = h^{3/2}\{\sqrt{h/s}+s^\xi\}+\Oinf .                    \tag{M.52d}\label{eq:M.52d}
\]
With $a_*=\min\{\xi,\omega_0/(2(1-\omega_0))\}>0$, $\sqrt{h/s}\le s^{a_*}$ and $L^C\le s^{-C/{J_{\rm dist}}}$. Since $C,\xi$ are independent of ${J_{\rm dist}}$, large ${J_{\rm dist}}>\max(2,2C/a_*)$ gives $|C_s(\rho)|\lesssim h^{3/2}s^{a_*/2}$. By \ref{a:M62},
\[
 E=\sum_{s\ge s_0} C_s,\qquad
 \sup_{|\rho|\le L^3}|C_W(\rho)-E(\rho)|
        \le C h^{3/2+\alpha/2}.                   \tag{M.52a}\label{eq:M.52a}
\]

\subsection{Common bounds at intermediate and long distances}
\msstep{M63}
Translating the center gives a common bound on frequency derivatives. At intermediate distances set $A_s=C_s$ and omit reflection terms. For $B=A_s,\widetilde D_{s,v}$ use the absolute bound $M_B$ in \ref{a:M59}, taking $M_{A_s}=Lhp_s$ at intermediate distances. For each fixed pair of integers $j,k\ge0$,
\[
             |\partial_\rho^j B(\rho)|\le C_{j,k} M_B(1+|\rho|)^{-k}
                 \quad (|\rho|\le L^3).                       \tag{S45}\label{eq:S45}
\]
\textit{Proof.} Before aggregating, we translate the phase, cut, order and bands with the center. This preserves the relative tests and the count ratios for constant colors. On $|t|\le2H+2$, \ref{a:E62}--\ref{a:E63} give \eqref{eq:S45} up to $H^C$. Double radii as in \ref{a:R47}. The tail in \ref{a:R13} absorbs this factor and yields summability. The endpoint center correction is $\Oinf$ at each order and negligible for $s\le C/\sqrt h$ and $|\rho|\le L^3$.\Fin

\msstep{M64}
Interpolation extends an improved bound at low frequencies to derivatives throughout the frequency range. Let $M_B\lesssim M$, $0<u\le1$, $\theta'>0$ and $|B|\lesssim Mu(1+|\rho|)^C$ for $|\rho|\le\min(L^3,u^{-\theta'})$. For $0<\lambda<\lambda'<1$, \eqref{eq:S45} gives
\[
 \|B\|_{m,k}:=\max_{j\le m}\sup_{|\rho|\le L^3}(1+|\rho|)^k|\partial_\rho^j B(\rho)|\lesssim_{m,k,\lambda}Mu^\lambda .
\]
Indeed $F=(1+\rho^2)^{k/2}B=O(Mu^{\lambda'})$ by interpolation with arbitrary decay inside the window and direct decay outside. All fixed derivatives are $O(M)$. For an integer $a>m$, on an inward interval of length $t=u^{\lambda'/a}$ the Taylor polynomial of degree $a-1$ is $O_a(Mt^a)$. Rescaling and polynomial norm equivalence give $|F^{(j)}|\lesssim_a Mt^{a-j}$. Choose $a$ so that $\lambda'(1-m/a)>\lambda$.

\msstep{M65}
We choose the interpolation exponents so that the distance sum introduces no logarithmic factor. For $s_0\le s\le s_1$, fix $0<\eta<a_*/2$. The intermediate bound and \eqref{eq:M.33} give $|A_s|\lesssim Q_\rho h^{3/2}s^\eta$. Use \ref{a:M64} with $M=h^{3/2}/s$, $u=s^{1+\eta}$ and $\theta'=\theta/(1+\eta)$. Indeed $M_{A_s}/M$ is $L\sqrt s\le L^{1-{J_{\rm dist}}/2}$ at intermediate distances and $\sqrt s(1+M_0|\log s|)$ otherwise. For $\widetilde D_{s,v}$ take $M=hp_s$, $u=(v/s)^b$, $\theta'=1$ by \eqref{eq:F1}.
Assume $M_0b>1/2$ and choose $\max\{1/(1+\eta),1/(2M_0b)\}<\lambda<1$. Then
\[
 \|C_s\|_{m,k}
 \lesssim h^{3/2}s^{(1+\eta)\lambda-1}
     + hp_s\!\!\sum_{v\le s^{1+M_0}}(v/s)^{b\lambda}
 \lesssim h^{3/2}\left(s^{(1+\eta)\lambda-1}+s^{M_0 b\lambda-1/2}\right).
\]
Both exponents are positive. For $s>s_1$ we have $b_s=s_1$, so apply \eqref{eq:S45} directly to the first term and sum the second over $v/s\le s_1^{M_0}$. The combined bound is $O(h^{3/2}s^{-1/2})$. Therefore the dyadic sum satisfies
\[
                   {\|E\|_{m,k}\le C_{m,k} h^{3/2}} .    \tag{P1}\label{eq:P1}
\]

By linearity in the sine test, $E$ is odd. Together with \eqref{eq:M.52a} this proves Proposition~\ref{pr:spec}.\Fin

\section{Comparison of selection rules and lower bounds for ties}\label{be:rulesproof}\label{sec:rulesproof}
\begin{proof}[Proof of Proposition~\ref{be:ties}]
Write $D_n=\diam K_n$, $h=e^2/4$ and {\msrevisioncolor fix a unit vector $u$. Write $\PP_n$ for the sample law at fixed size $n$ and $\PP_{\rm P}$ for its Poisson counterpart of mean $n$.} By \eqref{eq:P4} truncate at $P=(\log n)^2$ with error $\Oinf$. For events $A$ in the band $|T_0|\le p=eP$, the count is within $\sqrt n$ of $np$ except with probability $\Oinf$ by Bernstein, so \eqref{eq:fixband} and the global bound there give
\[
 c\PP_{\rm P}(A)-\Oinf\le\PP_n(A)\le C\PP_{\rm P}(A).\tag{T2}\label{eq:tielaw2}
\]
Summing \eqref{eq:S9} at $\tau=0$ over pairs of high boxes at dyadic separations $s$, with weight $s$ and tail \ref{a:R13} (one radius is $\gtrsim s$ for $s\gg h$), yields $\E D_n\lesssim h+\sum_{s\ge h}s\sqrt{h/s}(1+s)^{-2}\lesssim e$.

For the reverse bound force maximizers in both $B(u,1/8)$ and $B(-2u,1/8)$ and nowhere else up to closure. In the Poisson sample reserve independent constant colors for the layers of \ref{a:R42} at these centers with $\epsilon<\min(1/8,3/C_*)$, and for each sign in the separating band $\omega^\top u>3/4$, $1/4<T_0/e<1/2$. With probability $\ge1/2$ both center scores are within fixed $A$ of the maximum and all reserved counts within $A/e$ of their means $\asymp e^{-2}$ by \eqref{eq:P4}, \ref{a:R06} and Poisson variance.

Add $\lceil3A/e\rceil$ layers. Relative to the equal maximal increments at the centers, exterior scores lose at least $3A$. Add $k$ separating points favoring the lower ball to close the gap $ke\le A$, preserving strict exterior loss. With i.i.d.\ band sequences fixed, the sign and $k$ recover the input counts. Each of the $O(1/e)$ preimages costs a bounded density ratio by Theorem~\ref{th:kernel36} (increments $O(1/e)$). Thus this event has probability $\gtrsim e$ also at fixed size by \eqref{eq:tielaw2}. This proves
\[
 \E D_n\asymp_d e .\tag{T4}\label{eq:tielaw4}
\]
Couple via $|V_n-U_n|\le D_n$ and use \eqref{be:signed}. Rotation and Lemma~\ref{lem:selection} give uniqueness and the same radial law for every fixed direction. {\msrevisioncolor Define $f:\R^d\to[0,1]$ and $g:[0,\infty)\to[0,1]$ by clipping $u^\top x$ and $t-9/8$, respectively, to $[0,1]$.} Then $f(U_n(u))-f(U_n(-u))$ and $g(|V_n^{\rm out}|)-g(|U_n|)$ are nonnegative and at least $7/8,3/4$, respectively, on the two-ball event with independent $\Theta^\top u>1/2$. Reflection for $f$ and \eqref{be:signed} for $g$ give the lower bounds against the limits in both distances.
\end{proof}

\section{Second-order coefficient and lower bound in the uniform spherical model}\label{sec:opt}
\subsection{Tie integrals and variations on finite grids}\label{sec:areacrit}
{Let $A:(\R^d)^3\to[0,\infty)$ give the area of the triangle with vertices $x,y,z$, zero for collinear points. For $K=\{x,y,z\}$ we have}
\[
 d\int h_K(w)^2\dd\sigma(w)-\int|p_K(w)|^2\dd\sigma(w)
       =A(x,y,z)/\pi .                                      \tag{P10}\label{eq:areageom}
\]
{Extend $p_K$ by $p_K(z)=p_K(z/|z|)$ for $z\ne0$. For standard Gaussian $Z\in\R^d$} the left side is $\E[h_K(Z)^2-|p_K(Z)|^2]$. Project onto the plane of the differences, as the common orthogonal component cancels by independence. Gaussian integration by parts on each vertex cone with vector field $h_K p_K$ leaves the shared boundary rays. Each outward edge normal $n_e$ contributes $|e|h_K(n_e)\int_0^\infty r e^{-r^2/2}\dd r/(2\pi)$ from the jump in $p_K$. Sum by the planar divergence theorem to obtain $A/\pi$, also valid for segments by continuity.

On a finite net $T$ of a fixed ball of radius $H\ge8$, consider a tie among $k$ distinct points. {Let $p_\Delta:\R^{k-1}\to[0,\infty)$ denote} the density of the score differences $\Delta=(G(x_i)-G(x_1))_{i=2}^k$ {and use the Gaussian regression law at $\Delta=0$. For each specified measurable integrand $B$ integrable under this law, define}
\[
 [B]_{x_1\ldots x_k}
 =p_{\Delta}(0)\,
   \E\!\left[B\oneb{G(x_1)=\max_{x\in T}G(x)}\mid\Delta=0\right].
 \tag{P11}\label{eq:areagrid}
\]
The covariance of the differences is positive definite by \ref{a:A05} and stationarity of increments. Changing the base point has absolute Jacobian one. For $k=1$ take the density factor to be one.

For $2\le k\le4$, these integrals describe the rescaled limit of weighted probabilities for fixed integer gaps between local maxima. Take small balls $B_i$, open relative to the closed search ball, whose closures have disjoint projections in some direction. {Write $Z_{i,b}\in\overline B_i$} for Poisson maximizers in these balls, with step $b=\delta$ at fixed $\tau>0$, $b=2\delta$ at $\tau=0$. {Let $I_b$ be the event imposing} fixed integer gaps from the first ball maximum in steps of $b$ and upper bounds on the exterior scores within a fixed number of steps of this maximum. Allow different bounds and equality conventions on a finite exterior partition. {For $f\in C_c(\prod_i B_i;\R)$ extended by zero},
\[
 \lim_{b\downarrow0} b^{1-k}\E[\one_{I_b} f(Z_{1,b},\ldots,Z_{k,b})]
  =\lim_T\sum_{x_i\in T\cap B_i} f(x_1,\ldots,x_k)[1]_{x_1\ldots x_k}.
 \tag{P12}\label{eq:areacolor}
\]
On the left select from closures of open cells or from increasingly dense deterministic finite nets. On both sides approximation of each ball and the search ball in Hausdorff distance suffices. Restrict intercepts to $|t|\le H$. Reserve part of the constant color. If we include on the left a fixed finite product of centered counts in fixed bands of other colors multiplied by $b$ or residual likelihood scores {\msrevisioncolor $Z_{\rm res}(g)$} (bounded $g$), the corresponding product of joint Gaussian limits enters the brackets on the right.
\begin{proof}
Order the balls by projection. In gap $j$ reserve an independent positive constant color of step $b$, count $N_j$ of mean $\lambda_j=c_j/b^2$ ($c_j>0$), and location sequence independent of $N_j$. The continuous positive-side {probability $q_j:\overline B(0,H)\to[0,1]$} is independent of $b$ and equals $\oneb{i>j}$ on $B_i$. Subtract $b(\sum_{a\le N_j}\oneb{v_a^\top x>t_a}-\lambda_jq_j(x))$, ignoring common constants. This preserves within-ball rankings. For the resulting maxima $m_{i,b}$ and prescribed adjacent gaps $d_j$ (next minus previous), the required counts are $n_j=\lambda_j+(m_{j,b}-m_{j+1,b})/b+d_j$ with zero mass for negative counts. Since $m_{i,b}=O_P(1)$, $b^2n_j\to c_j$ in probability. Indeed the remaining field and multipliers have a joint Gaussian limit. For any deterministic counts with this normalized limit the centered sums converge to independent Gaussian bridges vanishing on the balls, of covariance $c_j$ times that of the positive-side indicators. Both claims follow from finite-dimensional convergence and \ref{a:M68} since a band of width $t$ has expected count $O(t/b^2)$.

Let $m_i$ denote the within-ball maxima of {the real field $Y^0$ on $\overline B(0,H)$, the limit} of the remaining field plus the bridges. Let $\varphi_j$ denote the densities of mutually independent $\xi_j\sim N(0,c_j)$ independent of $Y^0$ and the multipliers. Then up to a common constant,
\[
 G\stackrel{\mathrm{law}}{=}Y^0+\sum_j\xi_j q_j,\qquad
 b(n_j-\lambda_j)\Rightarrow\beta_j=m_j-m_{j+1},\qquad
 b^{-1}\pi_{\lambda_j}(n_j)\Rightarrow\varphi_j(\beta_j).
\]
Appendix~\ref{sec:poisson-local} gives joint convergence and uniform boundedness of the normalized masses. Higher multiplier moments give uniform integrability. Thus substitute $\beta_j$ for $\xi_j$ and multiply by $\prod_j\varphi_j(\beta_j)$. Use net maxima for the same substitution in the tie integral. The change from adjacent to first-point differences has absolute Jacobian one.

A further unused constant color contributes an independent multiple of $W(h_x)$ to $Y^0$. By \eqref{eq:E2} shift it by a smooth function equal to one and zero on two separated closed rational balls, up to a common constant. Their maximum difference has slope one along a Gaussian coordinate, so a countable cover gives uniqueness within each $B_i$. Similarly shift an exterior closed ball disjoint from the small balls while fixing their values and hence $\beta$. This excludes exterior ties whenever the test is nonzero, since the selected maximizers are then interior. Densification and bounded changes in step levels therefore preserve the limiting decision. Where $f$ vanishes its convergence suffices.
\end{proof}

To bound sums of tie integrals for $W(h_x)+m(x)$ {on a finite net $T$ with mean $m:T\to\R$}, take a sequence $A$ of $k$ distinct points and write $d_i$ for each successive distance to the preceding set. For $p\in A,x\in T$ assume $m(x)-m(p)\le L|x-p|+D_0\sqrt{|x-p|}$ and put $U_r=L+(1+D_0)/\sqrt r$ ($L,D_0\ge0$). Fix an initial sequence $I$ and {write $\E_I B=[B]_I/[1]_I$ for expectation conditional on a tie at the maximum} ($[1]_\varnothing=1,\E_\varnothing=\E$). {Use $\|X\|_{p,A}=(\E_A|X|^p)^{1/p}$. For $r_i>0$ the finite measure $\mu_I$ below acts on pairs of sequences $A$ extending $I$ and Gaussian coordinates. For fixed $X=W(f)$ and $\sigma^2=\Var X$,}
\[
 \mu_I=\sum_{A:\,A_{1:\#I}=I}\frac{[\,\cdot\,]_A}{[1]_I}
 \prod_{i>\max(1,\#I)}\frac{1\wedge(d_i/r_i)}{U_{r_i}},\qquad
 \mu_I(e^{X-\E_I X})\le C_{d,k}(1+\sigma)^{k-\#I}e^{\sigma^2/2}.
                                                        \tag{P13}\label{eq:gridcharge18}
\]
Apply \eqref{eq:pinmore} from the end (sum the single-point masses if $I=\varnothing$), using \eqref{eq:E9} under each tilt. For $G$ on $\overline B(0,H)$ we have $L=2\kappa H,D_0=0$, so the tie mass for $d_i\asymp r_i$ is at most $C_{H,k}\prod_{i=2}^k r_i^{-1/2}$.

Even for sequence-dependent $|f|\le1$ with $\alpha=\|f\|_1<\infty$, taking $I=A$ and using $\sigma^2\le\alpha$ gives $\|X\|_{p,A}\lesssim L\alpha+(D_0+\sqrt p)\sqrt\alpha$ for $p\ge2$.
{\msrevisioncolor Indeed, for $g_x=\langle f,h_x\rangle$ the band between intercepts gives $|g_x-g_y|\le\min(\|h_x-h_y\|_1,\alpha)\le C\min(|x-y|,\alpha)$.} Thus apply \eqref{eq:gridtrace} and \eqref{eq:regbounds6} with $v=\alpha>0$ to $\E_A X=D_g\log C_A$.

To differentiate tie integrals with respect to {the mean $m\in\R^T$ in direction $F\in\R^T$, set} $D_F=F^\top\nabla_m$, $C_A=[1]_A$, and $c_{ij}=C_{\{i,j\}}$. For a polynomial $B$ in finitely many noise coordinates with no dependence on $m$, {define the polynomial $\mathcal W_f B=W(f)B-\partial_f B$ for $f\in L^2(\nu)$ by extending $\partial_f W(u)=\langle f,u\rangle$ linearly and by the product rule.} If $J_x=c+\langle f,h_x\rangle$ agrees on $A$ with $F$, then
\[
 D_F[B]_A=[\mathcal W_f B]_A+
       \sum_{z\notin A}(J_z-F_z)[B]_{A\cup\{z\}}.             \tag{FG2}\label{eq:gridtrace}
\]
For $D_J$ translate the noise, and for $D_{F-J}$ move only the remaining upper bounds. The differences have a nondegenerate density. In particular, for $h(\theta)=(h_x(\theta))_x$ and $a\in L^2(\nu)$, linearity gives $\int a(\theta) D_{h(\theta)}[B]_A\dd\nu(\theta)=[\mathcal W_a B]_A$.

For $j\in A$ choose $f$ in the span of $\{h_i-h_j:i\in A\}$. {The regression interpolant $J=P_AF$ defines a linear map $P_A:\R^T\to\R^T$.} On the tie surface $W(f)=-M_A(F)$, {where $M_A:\R^T\to\R$ evaluates} the bilinear form of the inverse score-difference covariance matrix applied to the vectors of differences of $F,m$ from $j$ (zero for a singleton). Hence
\[
 D_F C_A=-M_A(F)C_A+\sum_{z\notin A}(P_AF(z)-F_z)C_{A\cup\{z\}} .
                                                            \tag{FG2a}\label{eq:regodd6}
\]
In particular, for two points write $r_{ij}=|x_i-x_j|$, $s_{ij}=m_d r_{ij}/2$, $F_{ij}=F_i-F_j$, and similarly for other differences. Then $M_{\{i,j\}}(F)=m_{ij}F_{ij}/s_{ij}$, $P_{\{i,j\}}F(k)=F_j+a_k^{ij}F_{ij}$, and $a_k^{ij}=(1+(r_{jk}-r_{ik})/r_{ij})/2$.

\subsection{Limits of the Fourier terms and the second-order coefficient}\label{sec:pairlim}\label{sec:cw5}
In $R_{Y,\tau},R_{Q,\tau}$ of \eqref{eq:S7} replace $g_\rho$ by {a smooth odd $g:\R\to\R$} and write $R_{Y,\tau}(g),R_{Q,\tau}(g)$. Assume $g,g'$ grow at most polynomially. On a finite net $T$ of the closed ball of radius $H$, for a cut $J=(v,z)$ let $x,y$ denote the maximizers of $G$ on the positive and negative sides, respectively.
Let {$\chi_\eta:[0,\infty)\to[0,1]$ be} a smooth monotone cutoff equal to zero on $[0,\eta]$ and one on $[2\eta,\infty)$. Set terms with one empty side to zero, and put {$g_H\in L^2(\nu)$ with $g_H(w,t)=g(t)\oneb{|t|\le H}$}, $B_Y=g(z)$, and {$B_Q=-zW(g_H)$. Equation \eqref{eq:pairlim} defines real functionals $F_Y,F_Q$ on this class of $g$.}
\begin{theorem}[Second-order expansion]\label{pr:pairlim}\label{thm:projgap}\label{thm:cw5}
{There exist an even Schwartz function $g_d:\R\to\R$ and an odd function $C_\infty:\R\to\R$ such that, for each fixed $\rho\in\R$,}
\[
 -S_0(\rho)/e^2\to\widehat g_d(\rho),\qquad h^{-3/2}C_W(\rho)\to C_\infty(\rho).
 \tag{P14}\label{eq:gaplaw}
\]
For $i=Y,Q$, with net limit as in \eqref{eq:areagrid}, the following limits exist.
\[
 \begin{aligned}
 F_i(g)&=\lim_{\eta\downarrow0}\lim_{H\to\infty}\lim_T\int
 \left.\frac{\dd^2}{\dd a^2}\E\!\left[
 B_i\chi_\eta(|x-y|)\oneb{G(x)-G(y)+a\ge0}\right]\right|_{a=0}\dd\nu(J),\\
 \lim_{n\to\infty}h^{-1}\int_0^1 R_{i,\tau}(g)\dd\tau&=2F_i(g).
 \end{aligned}                                                \tag{P16}\label{eq:pairlim}
\]
Thus \eqref{be:signed} holds except for nonvanishing (Theorem~\ref{thm:sharp6}). We have $\widehat f_d(0)=0$ and, for each $\rho$,
\[
 \widehat f_d(\rho {\msrevisioncolor \mathbf e_1})=-\frac{\rho}{12}C_\infty(\rho)-\widehat g_d(\rho)+\frac{F_Y(g_\rho)+F_Q(g_\rho)}6 .
 \tag{P19}\label{eq:cw5}
\]
\end{theorem}
\begin{proof}
{By \eqref{eq:S8}, $-S_0/e^2$ is bounded in the real even Schwartz space on $\R$. Thus pointwise convergence suffices, since relative compactness in this space gives a limit with a real even Schwartz inverse transform $g_d$.} {\msrevisioncolor For fixed $\rho$ define $B:\mathcal K_d\to\R$ as follows. By \eqref{eq:S7} and \eqref{eq:P4}, $-S_0$ equals $\E B(K)$ up to an exponentially small error, where $K$ is the maximizing set at $\tau=0$ with center zero.}
\[
 B(K)=\int\{\cos(\rho h_K(v))-\int\cos(\rho v^\top p_K(w))\dd\sigma(w)\}\dd\sigma(v).
\]
This vanishes on segments by pairing $v,-v$ and is Hausdorff continuous by uniform convergence of support functions and almost sure convergence of support points (Lemma~\ref{lem:selection}).

{\msrevisioncolor Define $D,M,T:\mathcal K_d\to[0,\infty)$ by $D=\diam K$}, $M=\min_{x\in K}\max_{y\in K}|x-y|$ and ${\msrevisioncolor T(K)}=\max_{x,y,z\in K}\min(|x-y|,|y-z|,|z-x|)$. These continuous statistics give the decreasing edge lengths on triples. Use continuous cutoffs $0\le\chi_t\le1$ switching from zero to one on $[t,2t]$. Weight $B$ by $\chi_{\eta^2}({\msrevisioncolor T(K)})(\chi_\eta(D)+\chi_\eta(M)+\chi_\eta({\msrevisioncolor T(K)}))/3$. Distances are invariant under translation and reflection, so \eqref{eq:S23} controls small diameters and \ref{a:R13} restricts the search to radius $H$. For $D\asymp r$ bounded above and away from zero, $M\ge D/2$ leaves only ${\msrevisioncolor T(K)}\le2\eta$ for small $\eta$. The diameter endpoints cover $K$ within ${\msrevisioncolor T(K)}$, so \eqref{eq:S15}--\eqref{eq:S16} bound the normalized loss by $C_{\rho,r}\sum_{h\le s\lesssim\eta}\sqrt{s/r}$.

On separated triples use a partition of unity on products of small balls and apply \eqref{eq:areacolor} with $k=3,b=e$, zero gaps and divisor $6$. By \eqref{eq:S9}, four $\gamma$-separated maximizers cost $O_{H,\gamma}(e^3)$. Otherwise choose a maximal $\gamma$-separated set, a $\gamma$-net of at most three points. For small $\gamma$, interior support ensures that a nonzero summand requires a global maximizer in each ball. The net and the triple of local maximizers then match within $\gamma$ up to permutation. This event costs $O_{H,\eta}(e^2)$. Apply uniform continuity, letting $e,\gamma$ tend successively to zero, then $H\to\infty,\eta\downarrow0$.

For pairs whose scores differ by one step, the reflection in \ref{a:E61} preserves distances, so \eqref{eq:S23} bounds the error from inserting $\chi_\eta$ by $o_\eta(1)h$ uniformly. Use \eqref{eq:P4} to remove center averaging at the endpoint and sum the two-ball differences in \eqref{eq:S22} to restrict to radius $H$. Absorb the polynomial bound on $|g|+|g'|$ inside the ball into the tail {\msrevisioncolor and remove observations missing the ball from $Z(g)$ by conditional expectation. Before the count shifts, replace $Z(g)$ by $Z_{\rm res}(g)$ using the conditional identity in Section~\ref{be:shiftsection}.}
Decompose $\chi_\eta$ into {weights $w:T^2\to[0,1]$} supported on products of two small separated balls. In \eqref{eq:S19} use a fixed band separating the two entire balls as in \ref{a:E59}. Insert one two-step or two one-step hyperplanes of sign $\epsilon$ from distinct colors. {For normalized band density $f\in L^2(\nu)$ and cut $J=(v,z)$, use vectors $A,d\in\R^T$ and choose} $A_u=c+\langle f,h_u\rangle$ to agree at $x,y$ with $d_u=h_u(J)$. Multiply by $\epsilon/(2h)$ and sum over both signs. {The sums below run over ordered pairs $x,y\in T$ with $v^\top x>z>v^\top y$. For $B=B_i$ the limit} inside the cut integral is the dense-net limit of the following expression.
\[
 2\sum_{x+,y-} w(x,y)D_d[B]_{xy}
 =2\sum_{x+,y-} w(x,y)\left\{
 [\mathcal W_f B]_{xy}+\sum_{q\ne x,y}(A_q-d_q)[B]_{xyq}\right\}.
 \tag{P18}\label{eq:paircharges}
\]
The equality is \eqref{eq:gridtrace}. For this and the two shifts below, the initial gap contributes $\delta$ by \eqref{eq:areacolor}, with a further $\delta$ per shift as follows.

Of the terms in the count correction $(Q_\epsilon-1)/\delta$, only the linear terms contribute to the limit by \eqref{eq:S9}. Their Gaussian limits and that of the residual {\msrevisioncolor $Z_{\rm res}(g)$} are independent by color, with covariances $\langle f_j,h_x\rangle$ against $W(h_x)$ for $f_j=a_0\epsilon f$ (shift of $a_0$ steps, here two) or $-g_H$ (residual). Only these covariances enter, despite the residual variance $8\|g_H\|_2^2/7$. Inside brackets replace the product by $\mathcal W_{f_1}\cdots\mathcal W_{f_m}1$. Indeed both expectations against $e^{W(v)-\|v\|_2^2/2}$ equal $\prod_j\langle f_j,v\rangle$ by Gaussian tilting and integration by parts, for every $v$ in the span of the $h_x$. Use uniqueness of the transform and continuity of the weighted score-difference densities on finite nets.

To evaluate changes in the comparison indicators, localize each discrepancy to a separate small ball disjoint from the cutting and inserted hyperplanes. The actual minus ideal shift $\Delta$, adjusted to vanish at preceding marks, is a common integer on this ball. Fix relative scores, preceding marks and all other gaps. Let $m$ be the top level in the ball relative to a preceding mark on the same side. For each box $i$ write $L_i$ for its tightest bound on $m$ including priority, hence its deficit from the top plus $O(1)$. Thus $L=\min_i L_i=O(1)$. With other comparisons fixed and satisfied, \eqref{be:first} telescopes the products of box indicators to the difference for the tightest bound, before summing over $m$. Thus
\[
 \prod_i\oneb{m+\Delta\le L_i}-\prod_i\oneb{m\le L_i}=\oneb{m+\Delta\le L}-\oneb{m\le L},\quad
 \text{with sum }-\Delta .
\]
All nonzero telescoping summands have the same sign and unit magnitude, so at most one box contributes per $m$, even if it does not maximize locally. Only bounded $m$ occur, each with the same additional factor $\delta$ and tie integral in \eqref{eq:areacolor}. For two discrepancies sum in reverse order. If the second ball lies in the first group include the designated winner's priority in $L_i$. The sum $-\Delta_2$ is independent of $L$, leaving the unique highest-ranked box in the remaining group and giving $(-\Delta_1)(-\Delta_2)$.

In \eqref{eq:S19} the subtraction order is reversed. For a preceding mark $p$ on the same side as $q$, $A_p=d_p=d_q$, so $\E_{\rm ins}\Delta=a_0\epsilon(A_q-d_q)$. Together with the count term this gives \eqref{eq:paircharges}.

For a third point at distance $s\le\zeta$ from the pair, a change requires a cut within width $O(s)$. By \eqref{eq:S20} and \eqref{eq:gridcharge18} both contributions are $O_{H,\eta,g}(\sum_{s\lesssim\zeta}\sqrt s)$. After separation, excluding neighborhoods of width $\gamma$ around the cut and inserted hyperplanes introduces an error of $O_{H,\eta,g,\zeta}(\gamma+h)$ by intercept integration, \eqref{eq:S9}, and \eqref{eq:gridcharge18}. Continuous localization thus allows us to send $\gamma,\zeta$ successively to zero. For integration over $\tau>0$ use the uniform bound of \ref{a:E60}.

Shifting the positive side preserves rankings on both sides. In \eqref{eq:pairlim} the first derivative gives the weighted two-point integral and the second applies $D_d$. This proves \eqref{eq:pairlim}. Applying the support-point limit at both sizes gives $(S_1-S_0)/h\to3\widehat g_d(\rho)$ since $e=2\delta$. By \eqref{eq:S35},
\[
 \lim_n\frac{\mathcal R(\rho)}{4h}
 =\frac34\widehat g_d(\rho)-\frac18\{F_Y(g_\rho)+F_Q(g_\rho)\}.
 \tag{P17}\label{eq:reslim}
\]

It remains to identify the limit of the normalized leading covariance in \eqref{eq:S7}. Take $g(t)=\sin(\rho t)$ or a constant multiple thereof. Apply the weight $w=1$ or $w_b=\chi_1(\cdot/b)$ to the distance between the initial box centers and write $C(w)$ for the resulting covariance. For the expansions of Sections~\ref{sec:split} and~\ref{sec:sum}, on any time interval and for some $b_F>0$,
\[
 \begin{split}
 &\lim_{r\downarrow0}\limsup_{h\downarrow0}h^{-3/2}
       \left|\sum_{s<r} C_s+\sum_{s>1/r} C_s\right|=0,\\
 &|\widetilde D_{s,v}|\le C hp_s (v/s)^{b_F}
                \quad(h\le v\le x_0 s).
 \end{split}                                                  \tag{P20}\label{eq:cwcut}
\]
Here $C_s$ denotes the contribution over the interval. In the first line take the $\limsup$ separately for each weight. The tail bound can be common to all weights. Average the dyadic phases of $s,v$ separately according to a log-uniform law on $[1,2)$, grouping the bottom classes and rounding $L^{-{J_{\rm dist}}}$ to the grid.

Indeed, reflection preserves time, and time integrals such as \eqref{eq:B4} apply to nonnegative bounds. For the three types, since $|tw'(t)|\le C$, take $\psi=w$ in \ref{a:R21} and use \eqref{eq:F1}. Steps \ref{a:R20}--\ref{a:R48} require only $h/v\le1$. For $v=O(h)$ take direct differences. The intermediate range serves only to partition the sum. The initial weight preserves locality and absolute counting in \eqref{eq:M.33}, so for small $s\ge L^{-{J_{\rm dist}}}$, steps \ref{a:M57} and \ref{a:M65} bound the normalized quantity by $C_\rho(s^\eta+s^{M_0 b_F-1/2})$ ($0<\eta<\xi$ and $M_0 b_F>1/2$). For $s<L^{-{J_{\rm dist}}}$ with $w=1$, use \eqref{eq:M.52a} and the preceding intermediate-distance sum $\sum_{s_0\le s<L^{-{J_{\rm dist}}}}s^{a_*/2}\lesssim L^{-{J_{\rm dist}}a_*/2}$. For fixed $b$ the terms with $s<b/4$ eventually vanish. At large distances the same exterior tail suffices. Restoration in \ref{a:D05} also preserves the time restriction.

For $\tau\ge\lambda>0$ the same bounds with constants depending on $\lambda$ apply to the two one-step shifts in $E(V)=(I-V)(I-V^{-1})$. At each switch of \ref{a:R18} use a single one-step hyperplane, {\msrevisioncolor ideal increment $\epsilon\sigma/2$ on side $\sigma\in\{-1,1\}$}, and a bound on the count term of $C_\lambda p_t$, expanding directly at distances at most $C_{d,\lambda}h$. {\msrevisioncolor In type I let $X\in\Z$ be the positive-side maximum minus the negative-side maximum in the local region. Set $e_j=\oneb{X=j}$ and let $\theta\in\{0,1\}$ indicate that the distant witness ranks below the opposite candidate in a tie, as in \ref{a:R23}. In types II and III, $\sigma$ denotes the side of the distant region and $\beta_\epsilon,\beta^\prime_{-\epsilon}\in\tfrac12\Z$ its first and second actual increments. The integer sums} \eqref{eq:R6} and \eqref{eq:R8} for $k=1$ in types I, II, and III are, respectively,
\[
 e_\theta-e_{\theta-1},\quad
 \epsilon\sigma/2-\beta_\epsilon,\quad
 -\epsilon\sigma/2-\beta'_{-\epsilon} .                         \tag{P21}\label{eq:cwunit}
\]
Fractional parts cancel in comparisons. The local shift in \ref{a:R26} preserves the floor of the mean, so the sign reversals from \ref{a:R28} onward apply. Omit \ref{a:M58}. In \ref{a:M59}--\ref{a:M61} there are at most four marks, the relative levels remain bounded, and the colors remain distinct.

Fix $w=w_b$ and $0<\lambda<1$. We first evaluate the two shifts away from time zero, writing $I_h$ for the contribution over $[\lambda,1]$ divided by $h^{3/2}$. With initial pair $i,j$ on the full search region, multiply terms involving a first discrepancy at $q$ by $\chi_\varepsilon(\operatorname{dist}(q,\{i,j\}))$ to obtain $I_h^\varepsilon$ ($\varepsilon\ll b\le1$). Keep count terms unchanged. When the initial distance lies in the largest band, the omitted sequences are type I. Reflection preserves the short distance, so sum \eqref{eq:cwcut} over $s\gtrsim b,\ v\lesssim\varepsilon$. Otherwise the last addition also has distance $\gtrsim b$. The nearby pair receives equal actual increments and the cut separates the two points. The intercept width $Cv$ and \eqref{eq:S9} bound the contribution by $O_{\lambda,g}(h^{-3/2}p_b^2\sum_{v\lesssim\varepsilon}v p_v)$. Hence
\[
 \limsup_{h\downarrow0}|I_h-I_h^\varepsilon|
 \lesssim_{\lambda,g} b^{-1/2}(\varepsilon/b)^{b_F}+b^{-1}\sqrt\varepsilon .
\]
Fix $\varepsilon$ and restrict the search to radius $H$. With common comparison order and insertion bands, a difference upon doubling the ball requires a point within a bounded number of steps of the maximum in the outer annulus. Up to polynomial factors in the radius, the initial pair and the two shifts contribute factors of $p_b,p_\varepsilon,p_\varepsilon$, respectively. At a final short distance $t\ll\varepsilon$ use intercept width $Ct$ (\eqref{eq:R2}). Thus summing the outer annuli by \ref{a:R13} gives normalized error $O_{\lambda,g}(e^{-cH^3}/(\sqrt b\,\varepsilon))$. Excluding a last discrepancy within distance $\zeta\ll\varepsilon$ introduces an error of $O_{H,b,\lambda,\varepsilon,g}(\sqrt\zeta)$ by $\sum_{t\lesssim\zeta}t p_t\lesssim\sqrt{h\zeta}$. The same holds on nets by \eqref{eq:gridcharge18}.

After separation there are no direct expansions. With $k=2,3,4$ marks, gaps and counts give $\delta^{k-1}\delta^{4-k}=\delta^3$. {\msrevisioncolor For the cut $\theta=(v,t)\in\sph^{d-1}\times\R$ set $d=h(\theta)=(h_x(\theta))_{x\in T}\in\R^T$. Start from $[Y]_{ij}$ with $Y=-W(g_H)$.} At each shift, factor out its sign $\epsilon$ and denote the sum of the signed normalized band densities by $f$. {\msrevisioncolor Choose the common offset $c\in\R$ so that $J=(c+\langle f,h_x\rangle)_{x\in T}\in\R^T$ agrees with $d$ on the preceding marks $A$.} Set $r_q=\operatorname{dist}(q,A)$ and apply the following rule successively with $\alpha=\varepsilon,\zeta$.
\[
 [B]_A\longmapsto -\epsilon\left\{
 [\mathcal W_f B]_A+\sum_{q\notin A}\chi_\alpha(r_q)(J_q-d_q)[B]_{A\cup\{q\}}\right\}.
\]
Removing the cutoff factor gives $-\epsilon D_d[B]_A$ by \eqref{eq:gridtrace}. The sign is opposite to that in \eqref{eq:paircharges} because we use $1-Q$ and subtract the ideal shift from the actual shift.

Apply the two rules following \eqref{eq:paircharges} in the separated balls of \eqref{eq:areacolor}. Exactly one shifted $e_0$ fixes the initial gap. Use the reserve color to fix all bounded gaps with conditional mass $O(\delta^{k-1})$. The high points in each ball then approach its unique maximizer and the exterior decisions stabilize on the test support. By \eqref{eq:S9} each further high box costs at most $C\sum_{t\ge h}p_t=O(1)$, giving uniform integrability with multiplicities. Use continuity in the marks on nets by \eqref{eq:gridcharge18}.

Rotate the normals of \ref{a:R18} uniformly and average the admissibility constant and the group radius ratio in \ref{a:R17} over small admissible intervals. This avoids boundary equalities and preserves reflection by absolute projection gaps. Exclude hyperplane neighborhoods as for \eqref{eq:paircharges}. For the insertion counts retain observations beyond $H$. Band widths are bounded below. On a mesh of width $a$ for caps and intercepts the symmetric differences lie in boundary bands of intensity $O_H(a/h)$. Apply \ref{a:R06} to Boolean combinations there at $O_H(a^{-C})$ mesh points. The maximal error for centered counts scaled by $\delta$ is $O_{H,p}((\sqrt a+\sqrt h)\log(2/a))$ in each fixed $L^p$. Send $h,a$ successively to zero.

At radius $H$ average the tie integral above over cuts and auxiliary variables, take the net limit, then send $\zeta\downarrow0$. Denote the result by $K_{H,\varepsilon}$. Under separation the limit is independent of $\tau$ and uniformly bounded, so
\[
 \lim_{h\downarrow0}I_h^\varepsilon=(1-\lambda)\lim_{H\to\infty}K_{H,\varepsilon},
 \qquad \lim_{h\downarrow0}I_h=(1-\lambda)K_w(g),\qquad
 K_w(g)=\lim_{\varepsilon\downarrow0}\lim_{H\to\infty}K_{H,\varepsilon}.
\]
{\msrevisioncolor For fixed $w=w_b$ this defines a real functional $K_w$ on functions $g(t)=c\sin(\rho t)$, $c,\rho\in\R$. The inner limit exists} by summing differences over successive doublings of the ball. Comparing $I_h^\varepsilon$ with $I_h$ at two widths gives the Cauchy criterion for the outer limit.

Keeping $w=w_b$, apply \ref{a:R16} on the remaining interval $0<\tau<\lambda$ to separate the two-step shifts from the fourth differences. The two-step shifts vanish upon taking $h\downarrow0$ and then $\lambda\downarrow0$. Indeed, truncate $s$ by \eqref{eq:cwcut} and exclude $v<\eta$ from the three types with error $O_b(\eta^{b_F})$. Over the retained bands, the integral of the absolute bound in \ref{a:M59} is $O_{b,\eta}(\lambda)$.

For fourth differences in band $s$, write $A_{j,s}(\tau)$ for the contribution per unit time with $j$ discrepancies. By \ref{a:M58}, for $u>0$,
\[
 \begin{aligned}
 h^{-3/2}|A_{j,s}(\tau)|&\lesssim s^{-1/2}\tau^{-1/2}
                          &&(1\le j\le4),\\
 h^{-1/2}|A_{0,s}(hu)|&\lesssim \sqrt s\min\{1,(su)^{-2}\}
                          &&(hu<\lambda).
 \end{aligned}                                               \tag{P22}\label{eq:cwend}
\]
Bound the contribution of the outer shell using \ref{a:R47} and sum over dyadic $s\gtrsim b$. The first bound integrates to $O_b(\sqrt\lambda)$, and at $\tau=hu$ it gives $O_b(\sqrt{h/u})$ per unit $u$. The second bound integrates to $O(s^{-1/2})$. Thus we can extend the sum with no discrepancies by zero and use dominated convergence on $(0,\infty)$. In the pointwise limit for each $u>0$ we can restore all children. Since $w$ depends only on the initial pair, we recover $E(V)^2 e_0/4$.

At $\tau=hu$, the intensity of one-step hyperplanes summed over both signs is $u\dd\nu$. On a fixed ball, condition on these hyperplanes and apply \eqref{eq:areacolor} to the two-step hyperplanes. The Gaussian limit is unchanged. The local density factor is $2\delta$ for matching parity and zero otherwise. Indeed, the limiting local maximizers avoid the finitely many hyperplanes. Shrinking the balls in the intercept integral makes the corresponding increments constant. The one-step likelihood score vanishes. Use \eqref{eq:S9} with width $O(H)$ and color fraction $O(hu)$ to remove the count restriction, then \ref{a:R13} to restore the ball.

Set $D=\|h_x-h_y\|_2^2$. The coefficients of $E(V)^2e_0$ sum to $8,-8$ on even and odd levels, respectively, and the parity sign of the separating count has mean $e^{-2uD}$. Including the oriented cut measure $D/2$, the factor per ordered pair is $(D/2)(2\delta)(8/4)h\,h^{-3/2}e^{-2uD}$, whose integral is one. Thus
\[
 \lim_{h\downarrow0}h^{-3/2}C(w)=K_w(g)+
     \lim_{H\to\infty}\lim_T\sum_{x\ne y} w(|x-y|)[Y]_{xy}.
                                                    \tag{P23}\label{eq:cwparity}
\]
The two-point limit follows from \eqref{eq:areacolor} and comparison of balls. Taking $\lambda\downarrow0$ after the net limit in the error bounds above proves the identity.

To remove the distance cutoff, compare $C(1)$ and $C(w_b)$ before passing to the limit. On both time intervals use \eqref{eq:cwcut} to restrict to $r\le s\le1/r$. For terms with two shifts, if the initial distance is at most $2b\ll r$, the sequence is type II or III with $v\lesssim b$. For fixed $\lambda,r$ the second bound makes these contributions vanish. Fourth differences necessarily involve a discrepancy, so \eqref{eq:cwend} gives $O_r(\sqrt\lambda)$. Specifically, on $[\lambda,1]$ fix $\lambda$, take $h\downarrow0,b\downarrow0$, and then remove the tails. On $(0,\lambda)$ the tail bounds are uniform, so take $\lambda\downarrow0$ and then $r\downarrow0$. Thus the normalized difference vanishes in the successive limits. By \eqref{eq:cwparity} the sequence $C(1)h^{-3/2}$ satisfies the Cauchy criterion. Apply \eqref{eq:reslim} and Proposition~\ref{pr:secondcompact}.
\end{proof}

\subsection{Minimum mean shift and the sign of the quartic term}\label{sec:mdtilt}
By scaling and rotation take $v={\msrevisioncolor \mathbf e_1}$. {For $q=v-x\in\R^d$ define the maps $q\mapsto k_q\in L^2(\nu)$ and $a:\R^d\to\R$ by} $k_q=h_v-h_{v-q}$ and $a(q)=\kappa(2v^\top q-|q|^2)$. Under a shift $f\in L^2(\nu)$, $v$ maximizes the mean score if and only if $\langle f,k_q\rangle\ge a(q)$ for all $q$.

\begin{lemma}[Minimum mean shift and quartic term]\label{lem:mdtilt}\label{bl:energy}
Suppose $d\ge2$. There is a {finite positive measure $\lambda$ on $\R^d$} with no mass at the origin such that, setting {$g=\int k_q\dd\lambda(q)\in L^2(\nu)$},
\[
 \langle g,k_q\rangle\ge a(q)\quad(q\in\R^d),\qquad
 \langle g,k_q\rangle=a(q)\quad(q\in\operatorname{supp}\lambda).
                                                        \tag{MD1}\label{eq:mdcontact}
\]
The function $g$ is the unique minimum-norm mean shift satisfying the above conditions. On the support of $\lambda$ we have $|q|^2\le v^\top q$, and every nonzero $q$ there satisfies $v^\top q\ge5|q|/6$. Moreover,
\[
 I_d=\tfrac12\|g\|_2^2>0,\qquad
 J_d=\frac1{24}\int(4t g^3-g^4)\dd\nu>0 .
                                                        \tag{MD2}\label{eq:mdsign}
\]
With $m_d=\int |w_1|\dd\sigma(w)$,
\[
 I_d\ge\frac{4\kappa^2}{3m_d},\qquad
 J_d\ge \frac{1}{3}\max\left\{I_d^2,\frac{16\kappa^4}{5m_d^3}\right\}>0 .
\]
\end{lemma}
\begin{proof}
To derive the contact conditions, set $c_d=m_d/4$ and $K(q,p)=\langle k_q,k_p\rangle=c_d(|q|+|p|-|q-p|)\ge0$. Fix $M=\sqrt{11}/(3dm_d)$ and, over positive measures on the closed ball $|q|\le3$ of mass at most $M$, maximize the concave functional $\int a\,\dd\lambda-\|\int k_q\dd\lambda(q)\|_2^2/2$.
Weak compactness and continuity of $K$ give a solution. Putting a small mass at $v$ shows the maximum is positive. Remove any mass at the origin. By concavity of the objective we can average the solution over orthogonal transformations fixing $v$. Set $m=\lambda(\R^d)$. {For the residual $R:\R^d\to\R$, variation toward $m\delta_q$ shows that} $R=a-\int K(\cdot,p)\dd\lambda(p)$ attains its maximum $b\ge R(0)=0$ throughout the support.
Since $R<0$ for $|q|>2$, this is also the global maximum. An atom at $q\ne0$ of mass $m_q$ would give a symmetric second difference along a unit direction $z$ bounded below by $2c_dm_q|t|-O_q(t^2)$ by convexity of $|q-p|$. Thus there are no atoms.

{Draw $Q,Q'\in\R^d$} independently from $\lambda/m$, and set $r=|q|$, $u=q/r$, {$U=Q/|Q|\in\sph^{d-1}$}, and $L=c_dm/(2\kappa)=dm_d m/2$. Since there are no atoms and the distance difference quotients are bounded, at a nonzero support point $q\ne0$ the equation $\nabla R=0$ gives
\[
       v-q=L\left(u+\E\frac{Q'-q}{|Q'-q|}\right).              \tag{MD3}\label{eq:mdgrad}
\]
Projection onto $u$ and $u^\perp$ gives $c=v^\top u\ge r$ and $\sqrt{1-c^2}\le L\le\sqrt{11}/6$. Hence $c\ge5/6$ and $\E U=\alpha v$ with $\alpha\ge5/6$.

We show that the mass constraint is inactive. Set $s=|Q'|/r$, $\mu=u^\top Q'/|Q'|$, and $D=|q-Q'|/r$. Subtract the radial component of \eqref{eq:mdgrad} from $R(q)/(\kappa r)$ to obtain
\[
 c=L\E[1+\mu+T]+b/(\kappa r),\qquad T=(s-D)\{1-(s-\mu)/D\}.
\]
If $s\ge1$ then $D-s\le1/(2s)-\mu$, so $T\ge-(1/2-\mu)_+\ge c-1$. The last inequality follows by decomposition along $v$, which gives $c-\mu\le1/6+11/36<1/2$. Approach the infimum of the positive support radii, taking a minimizer if one exists. Since $\PP(s<1)\to0$ and $|T|\le2$, we obtain $c\ge Lc(1+\alpha)-o(1)$ and hence $L\le1/(1+\alpha)\le6/11<\sqrt{11}/6$. As $m<M$, adding mass gives $b=0$, namely \eqref{eq:mdcontact}. Integration gives $\langle f-g,g\rangle\ge0$ for every feasible $f$, proving uniqueness of the minimizer.

The sign of the quartic term can be determined from three independent draws $Q_i$ from $\lambda/m$. {Set $D=\prod_{i=1}^3k_{Q_i}$ on $\sph^{d-1}\times\R$, with values in $\{-1,0,1\}$. Define the positively homogeneous $F:\R^d\to\R$ by taking $F(w)$ to be} the point closest to zero in the smallest interval containing the three $w^\top Q_i$. Then $D(w,\cdot)$ is the signed indicator of the oriented interval from $w^\top v-F(w)$ to $w^\top v$. {Since $a(Q_i)\ge0$, we have $|v-Q_i|\le1$, so $\langle t,D\rangle=\int tD(w,t)\dd\nu(w,t)$ involves only $|t|\le1$. Integrate in $t$, use homogeneity,} and for standard Gaussian $Z$ apply \eqref{eq:E9} to the odd Lipschitz function $Z^\top v-F(Z)$ to obtain
\[
 4\langle t,D\rangle
 =\frac{1-\E_Z(Z^\top v-F(Z))^2}{d}
 \ge4\E_Z a(\nabla F(Z))
 \ge4\PP_Z(F(Z)\ne0)\langle g,D\rangle . \tag{MD4}\label{eq:mdcone}
\]
Indeed, where $F\ne0$ the gradient almost everywhere equals one of the $Q_i$. All $k_q$ have the same sign on overlaps, so \eqref{eq:mdcontact} gives $a(Q_i)=\langle g,k_{Q_i}\rangle\ge\langle g,D\rangle$.

With $u_i=Q_i/|Q_i|$ the pairwise inner products are positive, and since $|\sum_i u_i|\ge5/2$ their average is at least $13/24$. Unless all three signs agree, exactly two pairs have different signs. Hence by concavity of $\arccos$ on $[0,1]$,
\[
 \PP_Z(F(Z)\ne0)=1-\frac1{2\pi}\sum_{i<j}\arccos(u_i^\top u_j)
 \ge1-\frac3{2\pi}\arccos(13/24)>\tfrac12 .
\]
Average \eqref{eq:mdcone} using $m^3\E D=g^3$ to get $4\int tg^3\dd\nu\ge2\int g^4\dd\nu$. As $|q|^2\le v^\top q$, both $v,v-q$ lie in $\overline B(v/2,1/2)$. Thus $g$ is supported on $|t-w^\top v/2|\le1/2$, of mass $1/2$, so $24J_d\ge\int g^4\dd\nu\ge2\|g\|_2^4=8I_d^2$.

For $p=2,4$, put $K_p=\int_0^1(p-1)(1-r)^{p-2}k_{rv}\dd r$. Integrating \eqref{eq:mdcontact} with $a(rv)=\kappa(2r-r^2)$ gives $\langle g,K_p\rangle\ge2\kappa/(p+1)$. For $u=w^\top v\ne0$,
$K_p(w,t)=\sgn(u)(t/u)^{p-1}\oneb{0<t/u<1}$ almost everywhere, so $\int|K_p|^{p/(p-1)}\dd\nu=m_d/(2(p+1))$. H\"older gives $\int|g|^p\dd\nu\ge(2\kappa/(p+1))^p(2(p+1)/m_d)^{p-1}$, yielding both remaining bounds.
\end{proof}

\subsection{Concentration of Gaussian variables conditional on a distant maximizer}\label{sec:gridtail}
{For $\Lambda=R^{3/2}$ define the real field $Y_*(x)=W(h_x)-\Lambda\kappa|x|^2$ on $\R^d$. Its maximizer $X\in\R^d$ satisfies $X\overset{\rm law}=U_*/R$ by scaling. Set} $E_R=\{|X|\ge1\}$, so $\PP(E_R)=T_*(R)$. For $z=\ell u$ with $|u|=1$, $\ell>0$ and $O$ orthogonal with $Ov=u$, set
\[
 g_z(w,t)=\ell g(O^\top w,t/\ell)
   =\ell\int(h_z-h_{\ell O(v-q)})\dd\lambda(q).
\]
By rotational symmetry in Lemma~\ref{lem:mdtilt} this is independent of the choice of $O$. {Since $\|g_z\|_2^2=2I_d\ell^3$, setting $g_0=0$ extends the map $z\mapsto g_z\in L^2(\nu)$ continuously to the origin.} Below $\|\cdot\|_2$ denotes the $L^2(\nu)$ norm.

\begin{proposition}[Conditional concentration at large distances]\label{pr:dircoef}
{\msrevisioncolor Here $\beta=d/(2d+1)\in(0,1/2)$ denotes an exponent.} For sufficiently large $R$,
\[
 -I_d\Lambda^2-C\Lambda^{2\beta}\le\log T_*(R)
        \le-I_d\Lambda^2+C\log\Lambda .
 \tag{MD9}\label{eq:hardgauss}
\]
Moreover, for fixed $1\le p<\infty$,
\[
 \sup_{\|f\|_2\le1}
 \left\|\frac{W(f)}{\Lambda}-\langle f,g_{X/|X|}\rangle
                   \right\|_{L^p(\PP(\cdot\mid E_R))}
 \le C_{d,p}\Lambda^{\beta-1}.
 \tag{MD9a}\label{be:tilt}
\]
Take the supremum over deterministic directions after computing the conditional norm.
\end{proposition}
\begin{proof}
To bound the cost of shifting the mean, consider $\mathcal B_b=\{\sup_{|x|\le2}|W(h_x)|\le b\}$ for $0<b<1$. Talagrand's small-ball lower bound for increments (extended version of \cite{AL24}, Theorem~1) gives $\log\PP(\mathcal B_b)\ge-C b^{-2d}$. Indeed, $h_0=0$, and the canonical metric $(m_d|x-y|/2)^{1/2}$ with diameter $D$ has covering numbers bounded by $C_d\max(1,(D/t)^{2d})$, which satisfies the doubling condition.
Take $b=\Lambda^{-1/(2d+1)}$, $a=b/\Lambda$, and $z=(1+a)v$ and apply the following mean shift.
\[
 {\msrevisioncolor A_{\rm sh}=\Lambda g_z+B\in L^2(\nu)},\qquad B(w,t)=C_0\Lambda\,\sgn(w^\top z-t)\oneb{|w^\top z-t|\le a}.
\]
The first term makes $z$ maximize the mean score (\eqref{eq:mdcontact}). Since $|x|\le1$ implies $|z-x|\ge a$, for $C_0>4/m_d$ we have
\[
 \langle B,h_z-h_x\rangle
 =\frac{C_0\Lambda}2\int\min(a,|w^\top(z-x)|)\dd\sigma
 \ge C_0 b m_d/2>2b .
\]
Thus on $\mathcal B_b$ the shift ensures $E_R$. By symmetry $T_*(R)\ge e^{-{\msrevisioncolor \|A_{\rm sh}\|_2^2}/2}\PP(\mathcal B_b)$. The function $g_z$ is uniformly bounded, and the support of $B$ has measure $a$, so the logarithmic error is $O(\Lambda^2a+b^{-2d})=O(\Lambda^{2\beta})$.

For the upper bound, integrate the inequalities comparing the score at the maximizer $X=\ell Ov$ with the scores at $\ell O(v-q)$ against $\ell\dd\lambda(q)$. By \eqref{eq:mdcontact} we obtain $W(g_X)\ge\Lambda\|g_X\|_2^2$. The continuous version of the field gives this integral representation simultaneously at all points.
For $\|f\|_2\le1$, $b\ge1$, and $s\in\R$ set $A=\Lambda^2 b^3$. Then
\[
 \E\!\left[\oneb{|X|\ge b}
       e^{s(W(f)-\Lambda\langle f,g_X\rangle)}\right]
 \le C A^{d-1}e^{-I_d A+s^2/2}.                             \tag{MD9b}\label{be:tiltmgf}
\]
{\msrevisioncolor Define the likelihood ratio $D:L^2(\nu)\to L^1(\PP)$ by $D(u)=e^{W(u)-\|u\|_2^2/2}$. With} $v_x=\Lambda g_x+sf$, completing the square bounds the integrand by $D(v_X)e^{-I_d\Lambda^2|X|^3+s^2/2}$. Cover each shell $j\le\Lambda^2|x|^3\le j+1$ ($j=A,A+1,\ldots$), with $r^3=j/\Lambda^2$, by $O(j^{d-1})$ balls of radius $r/j$.
Planar rotation and $\|h_z-h_{z'}\|^2=m_d|z-z'|/2$ give $\|v_x-v_{x'}\|\lesssim\sqrt{j|x-x'|/r}$. Thus for each ball $B$ in the cover, tilting at $y\in B$ and using the entropy bound on a unit ball and Gaussian concentration give $\E\sup_{x\in B}D(v_x)=\E\sup_{x\in B}D(v_x-v_y)\le C$. Sum over shells.
Taking $s=0,b=1$ gives \eqref{eq:hardgauss}. Divide by $T_*(R)$ and use $(s,b)=(\pm t,1),(0,1+t^2/\Lambda^2)$. The conditional upper tails of $|W(f)-\Lambda\langle f,g_X\rangle|$ and $\Lambda\sqrt{|X|-1}$ are both bounded by $\min(1,Ce^{C\Lambda^{2\beta}-ct^2})$. Their $p$th moment roots are therefore at most $C_p\Lambda^\beta$.
The same rotation and scaling give $\|g_X-g_{X/|X|}\|_2\le C|X|\sqrt{|X|-1}$, so H\"older's inequality yields \eqref{be:tilt}.
\end{proof}

To compare the limiting tail at nearby radii, {\msrevisioncolor fix $H$ sufficiently large and set $E'_H=\{|\argmax_{|x|\le H}Y_*(x)|\ge1\}$. Define $P_H:(0,\infty)\to[0,1]$ by $P_H(\Lambda)=\PP(E'_H)$ for $\Lambda=R^{3/2}$.} By \eqref{be:tiltmgf} and \eqref{eq:hardgauss}, $\PP(E_H'\triangle E_R)\le\PP(|X|>H)\le e^{-c{\msrevisioncolor \Lambda}^2}T_*(R)^2$. The shift $f=-t\oneb{|t|\le H}$ induces $-\kappa|x|^2$ there and satisfies $\langle f,g_u\rangle=-2I_d$ for all unit $u$ by \eqref{eq:mdcontact}. Gaussian differentiation, Cauchy--Schwarz on the symmetric difference and \eqref{be:tilt} give
$(\log P_H)'({\msrevisioncolor \Lambda})=\E[W(f)\mid E_H']=\E[W(f)\mid E_R]+O(e^{-c'{\msrevisioncolor \Lambda}^2})=-2I_d{\msrevisioncolor \Lambda}+O({\msrevisioncolor \Lambda}^\beta)$. Integrate and restore the exterior to obtain, as $r,s\to\infty$,
\[
 \log\frac{T_*(s)}{T_*(r)}
 =\big(-I_d+O(\min(r,s)^{-3(1-\beta)/2})\big)(s^3-r^3)
       +O(e^{-c\min(r,s)^3}).
 \tag{MD12a}\label{eq:localslope}
\]

\subsection{Gaussian field derivatives with a cutoff on the initial distance}\label{sec:gridcoef}
For a finite net $T=\{x_i\}_{i=1}^N$ and $\Lambda=R^{3/2}>0$, use the notation of \eqref{eq:areagrid} and \eqref{eq:gridtrace} with $P_i=C_{\{i\}}$. Evaluate at {$m_i=m_i^0=-\Lambda\kappa|x_i|^2$} after differentiation. For $h=(h_{x_i}(v,t))_i$, $\chi_{ij}=(h_i-h_j)^2$ and $w_{ij}=w(r_{ij})$, {$w:[0,\infty)\to[0,1]$}, set
\[
T_w=\sum_{i<j}w_{ij}c_{ij},\qquad
 L_w(g)=\sum_{i<j}w_{ij}\int g(t)\chi_{ij}D_h c_{ij}\dd\nu .
\]
{Here $T_w\in\R$ and $L_w$ is a real linear functional on locally integrable $g:\R\to\R$. For smooth even $G:\R\to\R$ set} $g=2G'$, $F(x)=\int G(v^\top x)\dd\sigma(v)$, and {$F_i=F(x_i)$ for the resulting $F:\R^d\to\R$}. For $I=\{i,j,k\}$ define
\[
 \pi_i^{ijk}=\frac{\pi-\angle(x_j-x_i,x_k-x_i)}{2\pi},\qquad
 B_G(I)=\int G(\max_{p\in I}v^\top x_p)\dd\sigma(v)-\sum_{p\in I}\pi_p^{ijk} F_p .
\]
Here $\pi_i^{ijk}$ is the probability of selecting $i$ with a uniform direction. The formula also applies to collinear points. Let $\bar w_I$ be the mean of the three edge weights. Using $M_w$ defined in \eqref{eq:quartic6} below, set
\[
 \begin{aligned}
 \mathcal A_w(F;T)
  &=D_F\{M_w+4L_w(-\Lambda t)-2T_w\}\\
  &\quad+4L_w(g)-24\sum_{|I|=3}\bar w_I B_G(I)C_I .
 \end{aligned}                                                \tag{FG1}\label{eq:gridcoef}
\]
Take $D_F$ with $-\Lambda t$ fixed. By \eqref{eq:weakbias6} the right side is independent of the choice of $G$. {For general grid values the same right side defines $\mathcal A_w(\cdot;T):\R^T\to\R$, identifying functions with their restrictions to $T$.} We suppress $T$ below.

For each triple $I=\{i,j,k\}$, {the linear forms $J_{I,w},U_{I,w}:\R^I\to\R$ use only the values on $I$. Combine the three pairwise contributions to the first variation by setting}
\[
 J_{I,w}(F)=\sum_{\{i,j\}\subset I} w_{ij}
  \left\{F_j+a_k^{ij}F_{ij}-\sum_{p\in I}(1-2\pi_p^{ijk})F_p\right\}.
\]
Then
\[
 L_w(g)=-\sum_{i<j}w_{ij}\frac{m_{ij}F_{ij}}{s_{ij}}c_{ij}
      +\sum_{|I|=3}\big\{J_{I,w}(F)+6\bar w_I B_G(I)\big\}C_I .
                                                 \tag{FG3}\label{eq:gridcubic}
\]
We have $\int g\chi_{ij}(h_i-h_j)\dd\nu=F_{ij}$. Oriented integration from the projection of $j$ to the median of the three projections gives $\int g\chi_{ij}(h_k-h_j)\dd\nu=N_I-F_j$. Here $N_I$ is the directional average of $G$ evaluated at the median. Since the averages at the two extremes agree, $N_I=\sum_{p\in I}(1-2\pi_p^{ijk})F_p-2B_G(I)$.
Thus integrating \eqref{eq:regodd6} gives \eqref{eq:gridcubic}. For $G(t)=-\Lambda t^2/4$ we have $F=m^0$. Writing $\mathcal A_I=A(x_i,x_j,x_k)$, we obtain from \eqref{eq:areageom}
\[
 B_G(I)=-\Lambda\kappa\mathcal A_I/\pi .
                                                 \tag{FG4}\label{eq:gridarea}
\]
Hold this $m^0$ fixed when differentiating with respect to the mean $m$.

\subsection{Reduction of two shifts to a single Gaussian variable}\label{sec:quartic6}
{\msrevisioncolor For $I=\{i,j,k\}$ define $z_p,Z:\sph^{d-1}\times\R\to\{0,1\}$ by $z_p(v,t)=\oneb{v^\top x_p>t}$ for $p\in I$ and $Z=\operatorname{med}(z_i,z_j,z_k)$. Set $e_{ij}=h_i-h_j=z_i-z_j$, $b_k=h_k-h_j-a_k^{ij}e_{ij}$ and} $\bar m_k^{ij}=m_k-m_j-a_k^{ij}m_{ij}$. {\msrevisioncolor The differences $z_p-Z$} have disjoint supports and squared norms $\gamma a_p$, where $\gamma=m_d/2$ and $a_i=(r_{ij}+r_{ik}-r_{jk})/2$, with the other indices obtained cyclically.
{For positive $a_p$ set $\ell_I=(\sum_{p\in I}a_p^{-1})^{-1}$ and $\lambda_p=\ell_I/a_p$. If $a_p=0$, put $\ell_I=0$, $\lambda_p=1$ and $\lambda_j=0$ for $j\ne p$. In either case $\lambda\in[0,1]^I$, $\sum_{p\in I}\lambda_p=1$, and we set $\phi_k^{ij}=\lambda_k$.} {\msrevisioncolor In particular $e_{ij},b_k$ and the residual $r_I$ below belong to $L^2(\nu)$, although the indicators themselves do not. For the two shifts define}
\[
 \begin{aligned}
 M_w&=\sum_{i<j}w_{ij}\left\{(m_{ij}^2/s_{ij}-1)c_{ij}
        -\sum_{k\ne i,j}[W(\chi_{ij}b_k)]_{ijk}\right\},\\
 r_I&=(\chi_{ij}-\phi_k^{ij})b_k,\qquad
 [W(\chi_{ij}b_k)]_I=-\phi_k^{ij}\bar m_k^{ij}C_I+[W(r_I)]_I .
 \end{aligned}                                                   \tag{FG5}\label{eq:quartic6}
\]
On the tie surface $W(b_k)=-\bar m_k^{ij}$. Since $a_k^{ij}=a_j/(a_i+a_j)$, we have $(1-\lambda_k)a_k^{ij}=\lambda_i$, and
\[
 \chi_{ij} b_k=Z-z_j-a_k^{ij}{\msrevisioncolor e_{ij}}
 =\tfrac12\chi_{ij}(2z_k-1)+(\tfrac12-a_k^{ij}){\msrevisioncolor e_{ij}} .          \tag{FG6}\label{eq:fourcut6}
\]
Thus $r_I$ is independent of the chosen edge. Its inner product with each $z_p-Z$ equals $-\gamma\ell_I$, so it is orthogonal to all score differences among the three points.
\[
 r_I=Z-\sum_{p\in I}\lambda_p z_p,\qquad
 \|r_I\|_2^2=\tfrac13\|r_I\|_1=\gamma\ell_I,\qquad
 \ell_I\le\min_{p\in I} a_p\le \tau_I .                       \tag{FG7}\label{eq:strip39}
\]
Here $\tau_I\le s_I$ denote the shortest and longest side lengths.

To express the second-order coefficient in terms of ties, sum over the cyclic orderings of $I=\{i,j,k\}$ and set
\[
 U_{I,w}(F)=\sum_{\rm cyc} w_{ij}\phi_k^{ij}
      \big\{F_k-F_j-a_k^{ij}F_{ij}\big\}+4J_{I,w}(F)
\]
and for $w=1$ abbreviate this to $U_I$.
At $m=m^0$ we obtain
\[
 \begin{aligned}
 \mathcal A_w(F)
 =D_F\bigg\{&-3\sum_{i<j} w_{ij}(1+m_{ij}^2/s_{ij})c_{ij}\\
 &+\sum_{|I|=3}
 \big[U_{I,w}(m)-24\bar w_I\Lambda\kappa\mathcal A_I/\pi
             -3\bar w_I W(r_I)\big]_I\bigg\}.
 \end{aligned}                                               \tag{FG8}\label{eq:weakbias6}
\]
On the right $m$ varies in both the coefficients and the tie surfaces, while $\Lambda$ and the Gaussian variables are held fixed. For $L_I(F)=\max_{i,j\in I,\,i\ne j}|F_i-F_j|/r_{ij}$,
\[
 |J_{I,w}(F)|+|U_{I,w}(F)|\le C_d\tau_I L_I(F),\qquad
 0\le\mathcal A_I\le \tau_I s_I/2 .                           \tag{FG9}\label{eq:weakcoef6}
\]
Indeed, substitute \eqref{eq:gridcubic}, \eqref{eq:gridarea} and \eqref{eq:quartic6} into \eqref{eq:gridcoef}. Varying the $m^0$ from $-\Lambda t$ along with $m$ adds
\[
 4\left\{-\sum_{i<j}w_{ij}\frac{m_{ij}F_{ij}}{s_{ij}}c_{ij}
          +\sum_{|I|=3}J_{I,w}(F)C_I\right\}
 =4L_w(g)-24\sum_{|I|=3}\bar w_I B_G(I)C_I.
\]
This gives exactly \eqref{eq:weakbias6}.

Let $i,j$ be the shortest edge and subtract a constant so that $F_i=0$. Both coefficients of $F_k$ are $O(\tau_I/s_I)$. Indeed, when $s_I>4\tau_I$ the interior angle at $k$, the quantities $a_j^{ki},a_i^{kj}$, and $\lambda_k=\ell_I/a_k$ are of at most this order. Otherwise boundedness suffices. For the area use the shortest edge as base.

\subsection{Weighted integrals on tie surfaces}\label{sec:pincharges}
\begin{lemma}[Comparison of weighted tie surfaces]\label{lem:pincharges}
Consider a centered Gaussian field satisfying $X(0)=0$ and $\E(X(x)-X(y))^2=\eta|x-y|$ ($\eta>0$) on $\R^d$. Pin its values on a set satisfying $0\in A$ ($\#A\le m$), and denote the recentered field and its covariance by $Z$ and $K_A$. Set $a_x=\operatorname{dist}(x,A)$. On a finite set $D$ disjoint from $A$ put $K=\Cov(Z_D)$ and $\|u\|_K^2=u^\top Ku$. {For $q,b\in\R^D$ let $w_q$ be the product of} $e^{q^\top Z_D}$ {and one factor for each $x\in D$, either} $\oneb{Z_x\le b_x}$ or $e^{-\phi_x(Z_x-b_x)}$, with {$\phi_x:\R\to[0,\infty)$} a nondecreasing $C^2$ convex function. {Write $\E_q F=\E(Fw_q)/\E w_q$ and use $L_q^p$ for this probability law. Set $\lambda_{q,x}(F)=(\partial_{b_x}\E(Fw_q))/\E w_q$, differentiating only the numerator (with a delta measure for an indicator), and $\lambda_q(F)=(\lambda_{q,x}(F))_{x\in D}$. Put $\lambda=\lambda_0$ and $l=\lambda_0(1)$. For locally Lipschitz $F:\R^D\to[0,\infty)$ evaluated at $Z_D$} with $F\in L_q^2,\nabla F\in L_q^1$,
\[
 \|\lambda_q(F)-\E_q\nabla F-l\E_q F\|_K
 \le \sqrt{\Var_q F}+\|q\|_K\E_q F .                           \tag{PC0}\label{eq:weightedface}
\]
Suppose further that $b_x\ge-Ba_x-D_0\sqrt{a_x}$, $B,D_0\ge0$, and for soft constraints impose the second inequality and summability condition of \eqref{eq:penalty0} on shells of $a_x$. Setting $U_r=B+(1+D_0)/\sqrt r$, we have, with $C=C(d,m,\eta,A_*)$,
\[
 \sum_{x\in D}\min(1,a_x/r)\,l_x\le C U_r\quad(r>0),\qquad
 |\E_0 Z(y)|\le C a_y U_{a_y}\quad(y\notin A).
                                                            \tag{PC1}\label{eq:pincharge}
\]
\end{lemma}
\begin{proof}
Gaussian integration by parts (truncate and pass to the limit) gives
\[
 \lambda_q(F)=\E_q\nabla F+(q-K^{-1}\E_q Z_D)\E_q F-K^{-1}\Cov_q(Z_D,F).
\]
By \eqref{eq:E9} we have $C_q=\Cov_q(Z_D)\preceq K$, approximating indicators by convex penalties. Thus $D_q\lambda_q(1)=\II-K^{-1}C_q$ is a contraction in the $K$ norm, and Cauchy--Schwarz bounds the last term by $\sqrt{\Var_q F}$. Integrating from $0$ to $q$ gives \eqref{eq:weightedface}.

The covariance after pinning satisfies the following bounds with {$\mathbf1=(1)_{x\in D}\in\R^D$ and} $T=\operatorname{diag}(\sum_{p\in A}|x-p|^{-1})_{x\in D}$.
\begin{align}
 K_A(x,x)&\ge c a_x,\qquad |K_A(x,y)|\le C\min(a_x,a_y),      \tag{PC2}\label{eq:pincov}\\
 TK+KT&\succeq c_*\mathbf 1\mathbf 1^\top,\qquad c_*=\eta/(2\#A). \tag{PC3}\label{eq:pininner}
\end{align}
{For $v\in\R^D$ choose coefficients $\alpha\in\R^A$ to express the projection} of $\sum_Dv_xX(x)$ onto $X(A)$ as $\sum_A\alpha_p X(p)$ with $\sum_A\alpha_p=\sum_Dv_x$. {For $p\in A$ let $K^p$ be the covariance matrix of $(X(x)-X(p))_{x\in D\cup(A\setminus\{p\})}$.} Then $u=(v,-\alpha_{A\setminus\{p\}})$ represents the projection residual, so $K^pu=(Kv,0)$. Apply \eqref{eq:E4} to $\operatorname{diag}(|x-p|^{-1})u$ and sum to obtain $2v^\top TKv\ge(\eta/2)\sum_A\alpha_p^2$, hence \eqref{eq:pininner}. The diagonal yields the lower bound of \eqref{eq:pincov}. The upper bound follows from vanishing at pinned points and uniform Lipschitz continuity in each variable. The latter is immediate with only the origin pinned, and both bounds show that subtracting $K_A(x,p)K_A(y,p)/K_A(p,p)$ preserves it.

To bound the total weighted face mass, set $Q=TK+KT$, $P=(\II+rT)^{-1}$, $\psi=P\mathbf1$, and $\Omega=TP^2=\operatorname{diag}(w_x)$. Then
\[
 K\succeq c_*r\psi\psi^\top,\qquad
 \Omega K+K\Omega\succeq(c_*/2)\psi\psi^\top .                \tag{PC4}\label{eq:pinblock}
\]
Indeed, conjugating the left sides by $P^{-1},P^{-2}$, respectively, gives $K+rQ+r^2TKT$ and $Q+4rTKT+r^2TQT$. Use \eqref{eq:pininner} and $aa^\top+bb^\top\succeq(a+b)(a+b)^\top/2$.

Set $v=Kl=-\E_0 Z_D$, $J=\psi^\top l$, and $M=\max_{x\in D}|Z_x+v_x|/(r+a_x)$. Integrating \eqref{eq:E9} twice under linear tilts shows that centered increments are sub-Gaussian with variance proxy $\eta|x-y|$. From each pinned point, at dyadic radius $s$ use meshes of width $s2^{-j}$. Summing the maximum absolute values over $O(2^{jd})$ parent-child increments at each level gives $\|M\|_{2,0}\lesssim\sum_s\sum_{j\ge0}\sqrt{s(1+j)2^{-j}}/(r+s)\lesssim r^{-1/2}$.
Since $w_x(r+a_x)\lesssim\psi_x$, on face $x$ we have $w_xv_x\lesssim\psi_x(U_r+M)$. For soft constraints, by \eqref{eq:penalty0} the integrated error is $O(w_xe_x)$ with sum $\lesssim\sum_s\min(s/r^2,1/s)\lesssim1/r$. Thus by \eqref{eq:pinblock} and \eqref{eq:weightedface} with $F=M$, using $|D_\psi M|\le1/r$ and $\|\psi\|_{K^{-1}}\lesssim r^{-1/2}$,
\[
 J^2\lesssim\sum_x w_xl_xv_x
 \lesssim U_rJ+\psi^\top\lambda(M)+r^{-1}\lesssim U_rJ+r^{-1}.
\]
Hence $J\lesssim U_r$, and $\psi_x\asymp1\wedge(a_x/r)$. Taking $r=a_y$, regression and \eqref{eq:pincov} give $|\E_0 Z(y)|=|\sum_x K_A(y,x)l_x|\lesssim a_yJ$.
\end{proof}

These estimates also control the addition of a tied point under an exponential tilt. Under the mean condition in \eqref{eq:gridcharge18}, {for $f\in L^2(\nu)$ assign each nonempty $A\subseteq T$ the weight $c_T^f(A)=[e^{W(f)}]_A\ge0$. Suppose $\#A\le k$.} For $Y_*$ with $A\subset\overline B(0,H)$ we may take $L=2\kappa H\Lambda,D_0=0$. For $\sigma>1/2$ and $r>0$,
\[
 \sum_{x\in T\setminus A}\min(1,\operatorname{dist}(x,A)/r)^\sigma c_T^f(A\cup\{x\})
 \le C_{d,k,\sigma}\big(U_r+\|f\|_2/\sqrt r\big)c_T^f(A).
                                                        \tag{PC5}\label{eq:pinmore}
\]
Further let $v>0$ and $w(a)=1\wedge(a/v)$. For {a direction $g:T\to\R$} with modulus of continuity $w$ write the regression in \eqref{eq:regodd6} as {$P_Ag(x)=c+\langle f_A,h_x\rangle$ with $f_A\in L^2(\nu)$}. With $a_x=\operatorname{dist}(x,A)$,
\[
 |P_Ag(x)-g_x|\lesssim w(a_x),\qquad
 \|f_A\|_2\lesssim v^{-1/2},\qquad
 |M_A(g)|+|D_g\log C_A|\lesssim U_v .                         \tag{ND1}\label{eq:regbounds6}
\]
\begin{proof}
Regression preserves a concave modulus of continuity $\omega$ on pinned points up to a constant. Indeed, adding a point at distance $b$ gives residual $O(\omega(b))$ by induction from the nearest point. At distance $a$ the change in the regression coefficient is $O(1\wedge(a/b))$ by \eqref{eq:pincov}. Thus taking one point as origin gives $b_x=P_A m(x)-m(x)\ge-C(La_x+D_0\sqrt{a_x})$.

After pinning, the regression coefficient $q$ of $W(f)$ on $Z_{T\setminus A}$ satisfies $\|q\|_K\le\|f\|_2$. The independent residual cancels, giving $c_T^f(A\cup\{x\})/c_T^f(A)=\lambda_{q,x}(1)$. Take the inner product of \eqref{eq:weightedface} for $F=1$ with $\psi$ and apply \eqref{eq:pinblock} and \eqref{eq:pincharge}. Summing over $j\ge0$ at radii $2^{-j}r$ with weights $2^{-j\sigma}$ gives \eqref{eq:pinmore}.

For $\omega=w$, the residual variance $\gtrsim b$ bounds the increments of $f_A,M_A(g)$ by $O(w(b)/\sqrt b),\allowbreak O(w(b)(L+D_0/\sqrt b))$, respectively. Apply \eqref{eq:pinmore} with $r=v,f=0$ in \eqref{eq:regodd6}.
\end{proof}

\subsection{Local comparison and differentiation of tie surfaces}\label{sec:trace6}
{\msrevisioncolor For $a>0$ and $\omega\in[0,1)^d$ set $T=a(\omega+\Z^d)$ and $T_0=a\Z^d$. First restrict the grid to a ball and then let its radius tend to infinity. On $T$ take} mean $-\Lambda\kappa|x|^2$ and increment variance $m_d|x-y|/2$. {\msrevisioncolor For $\Lambda\ge1$ set $u=\Lambda^{-2}$. Write $v'=v\wedge u$ for any distance $v\in[0,\infty]$ and $L(v)=1/\sqrt{v'}$ for $v>0$.} Denote expectation conditional on all points of $A$ attaining the maximum by $\E_A$ and the relative score at displacement $x$ from $i\in E\subseteq A$ by $Y(x)$. Let $A$ consist of a fixed number of points within radius $H\ge1$, with all points other than $i$ at distance at least $C_2s$ from $i$. Set $D=\operatorname{dist}(i,A\setminus E)$ {\msrevisioncolor and $D'=D\wedge u$, with $\inf\varnothing=\infty$.}

Assume $a\le C_0s$ and $s\le C_0u$. Within $C_0s$ of $i$ add $k$ distinct new points $B=(b_j)$ successively. {Write $\mathcal B$ for these sequences, identified with their ranges in set operations, and $\mathcal Y=C(\overline B(0,C_0s);\R)$ for the local field space. For an integrable test $Z:\mathcal B\times\mathcal Y\to\R$ write $Z_B=Z(B,Y|_{\overline B(0,C_0s)})$. Denote the distances} to the preceding set, including $A$, by $d_j$. Fix $k,C_0$ and sufficiently large $C_2$. For $0<t_j\le C_0s$ set $\omega_B=\prod_j\min(1,d_j/t_j)$ and
\[
 M=\prod_{j=1}^k t_j^{-1/2},\qquad
 \mu_A(B;Z)=\frac{C_{A\cup B}}{C_A}\,\E_{A\cup B}Z_B .                                       \tag{PT1}\label{eq:tracemeasure}
\]
{Define the finite measure $Q_A$ on $\mathcal B\times\mathcal Y$ by assigning to $Z$} the integral $\sum_B\omega_B\mu_A(B;Z)$. Impose constraints only on the grid. A superscript $\circ$ removes the linear term in the relative mean {while preserving displacements. Thus $Q_E^\circ$ is a finite measure on the same space.} In sums use the smallest admissible $H$ and allow $C_H$ to grow polynomially.

We study perturbations of the mean at fixed $R\ge1$ and $\Lambda=R^{3/2}$. {At fixed $R$ write $\mathcal L_R X=\limsup_{a\downarrow0}\sup_{\omega\in[0,1)^d}X(a,\omega)$ for quantities on grids of width $0<a\le1$ and phase $a\omega$.} Fix $0<\zeta\le1$ and assume $F\in C_c^{1,\zeta}(\R^d)$ satisfies $\|F\|_\infty+u\|\nabla F\|_\infty+u^{1+\zeta}[\nabla F]_\zeta\le C_0$, {where $[g]_\zeta=\sup_{x\ne y}|g(x)-g(y)|/|x-y|^\zeta$.}
Group distances into dyadic classes, combining all distances at least $u$. By \eqref{eq:pinmore} an addition at distance $v$ contributes a factor bounded by $C_H L(v)$. If joining $n$ points at distances at most $b$ gives $m$ components, at most $n-m$ additions are within $b$ and at least $n-m$ are within $(n-1)b$. Reordering preserves sorted distances up to constants, so match the $t_j$ by rank. Choose $C,N_0,H_0$ sufficiently large and set
\[
 P_T^*=\sum_z P_z (1+|z|)^{N_0}
\oneb{\operatorname{dist}(z,\operatorname{supp} F)\le C u\ \text{or}\ |z|>H_0}.
\]
The probability that the grid maximizer lies beyond radius $H>H_0$ is at most $Ce^{-cH^3\Lambda^2}$ by comparison with the point nearest the origin and \eqref{eq:P4}. Thus $P_T^*$ is uniformly bounded. If $\operatorname{supp}F\subset\{\big||x|-1\big|\le C_0u\}$, then \eqref{eq:hardgauss}, \eqref{eq:localslope}, and the upper bound for closed sets give $\mathcal L_R P_T^*\lesssim T_*(R)$.
{Define real functions $\mathcal C,\mathcal D$ on finite relative configurations $B$ in the zero-phase grid $T_0$ by}
\[
 \mathcal C(B)=\sum_{z\in T_0}C_{\{z\}\cup(z+B)},\qquad
 \mathcal D(B)=\sum_{i\in T}D_F C_{\{i\}\cup(i+B)}
\]
allowing points to be listed individually. The quantity $\mathcal C$ is invariant under point reflection, and in every phase exchanging endpoints gives $\mathcal D(y)=\mathcal D(-y)$.
\begin{theorem}[Comparison and centering of tie sequences]\label{lem:trace6}
The following bounds hold for some $\beta=1/2+\eta$ with $0<\eta<\min(\zeta,1/4)$. \par The comparison of the local fields also applies when $k=0$. {For finite positive measures $Q,Q'$ on the same space let $\xi=Q+Q'$ and, for $1\le p<\infty$, set $\mathsf H_p(Q,Q')=\|(\dd Q/\dd\xi)^{1/p}-(\dd Q'/\dd\xi)^{1/p}\|_{L^p(\xi)}$.} For a linear functional $X$ of the local field independent of the choice of $B$, with unconditional variance $\sigma_X^2$,
\[
 Q_A(e^{X-\E_A X})\le C_H M(1+\sigma_X)^k e^{\sigma_X^2/2},\quad
 \mathsf H_p(Q_A,Q_E^\circ)\le C_H M^{1/p}\sqrt{s/D'}\min\{1,(p^2s/D')^\eta\} .
                                                        \tag{PT2}\label{eq:tracepin}
\]
Thus for $q>1$, if the local test $Z_B/\omega_B$ has $L^q$ norm at most $C_H M^{1/q}$ under both measures, then $\sum_B|\mu_A(B;Z)-\mu_E^\circ(B;Z)|\le C_{H,q} M(s/D')^\beta$. The reference measure is invariant under simultaneous reversal of all displacements.
\par For the derivative with respect to the mean, start with $E=\{i\}$ or $\{i,i+y\}$ and add a sequence $B$ at scale $s$. Restrict $r=|y|\ge C_2s$ to a single class and let $L_E$ equal $1,L(r)$, respectively. Assume $Z/\omega_B$ is a bounded-degree polynomial in a fixed number of variables $Z_i(v)=W((h_{i+v}+h_{i-v})/2-h_i)/\sqrt{|v|}$ ($0<|v|\le C_0s$). Fix displacements and coefficients for each $E,B$ with coefficients $O(C_H)$. Then
\[
 \sum_{E,B}\left|D_F[Z]_{E\cup B}-\mu_E^\circ(B;Z)D_F C_E\right|
 \le C P_T^* M L_E\Lambda(s/u)^\beta .                         \tag{ND3}\label{eq:whole21}
\]
\par To sum over translations, fix $s$. For each sequence $B$ from the origin in the full grid $T_0$ choose $0<h_B\le s\le u$ and $J_B\subseteq\{1,\ldots,k\}$. At most one point satisfies $|b_j|'>2h_B$, and then require $j\in J_B$. Fix $0<t_j\le u$, $p_j\ge0$, and $\sum p_j<2\beta$. Replacing $t_j$ by $t_j(h_B/s)^{p_j}$ only in $\omega_B$ gives
\[
 \sum_B\omega_B\left|\mathcal D(B)-
   \sum_{j\in J_B}\mathcal D(b_j)\mathcal C(B\setminus\{b_j\})\right|
 \le C_p P_T^*\Lambda M (s/u)^\beta .                       \tag{ND4}\label{eq:oddnear6}
\]
If all $p_j=0$ and $|b_j|'\le R_j\le u$, we may multiply the right side by $\prod_j\min(1,\sqrt{R_j/t_j})$.
\end{theorem}
\subsection{A common likelihood score for comparison and mean variation}\label{sec:odd6}
\begin{proof}[Proof of Theorem~\ref{lem:trace6}]
The first bound in \eqref{eq:tracepin} follows from \eqref{eq:gridcharge18} with initial sequence $A$ and $U_{t_j}\lesssim H/\sqrt{t_j}$. {Center the finite net at $i$ and normalize the covariance to $K$ as in \ref{a:A03}. In each coordinate system below, let $I$ index the points within radius $r_{\rm loc}=Cs$ of the origin that are free under the initial pins $A$ ($C_0\ll C\ll C'\ll C_2$). During each deformation, let $Q=Q_\theta$ be the measure defined as $Q_A$ in \eqref{eq:tracemeasure} with the same weights $\omega_B$, retaining $(B,Y_I)$ with $Y_I\in\R^I$. On the face $P=A\cup B_{1:j}$, $0\le j\le k$, the additional pinned coordinates in $Y_I$ are zero.}

{Let $p_\theta$ be the joint Gaussian density of the relative scores away from the origin before imposing ties and inequalities. Its real-valued score is $\xi=\partial_\theta\log p_\theta$ (the centered tilting variable for an exponential tilt). Differentiating the exterior integral and the common denominator $C_A$ gives $m=\E_P[\xi\mid Y_I]-\E_A\xi$ on each face. Continuity of the exterior integral and its derivative gives the same $m$ on all faces. At $j=k$ this yields $\partial_\theta(\dd Q)=m\,\dd Q$.}

Remove the slope $\ell^\top x$ ($|\ell|\lesssim H\Lambda$) and successively remove $z\in A\setminus E$. Draw $\tau=Y(z)$ conditional on the points of the remaining set $A_-$ attaining the maximum. Setting $Y(z)=\theta\tau$ ($0\le\theta\le1$) in both integrals makes the density cancel the denominator at $\theta=1$. Adding $B$ preserves $\delta=\operatorname{dist}(z,A_-)$ up to constants. Hence after shifting the mean by $-\theta\tau$ we still have $(L,D_0)=CU(\Lambda,1)$, $U=H+|\tau|/(\sqrt\delta+\Lambda\delta)$ (elsewhere $U=H$). Apply \eqref{eq:gridcharge18} to the difference from the nearest point to obtain $\|U\|_p\lesssim H+\sqrt p$.

Put $h=|z|$, $\lambda=h/|x-z|$, and $w=z+\lambda^2(x-z)$. The scores $V=\theta\tau-Y(z),\lambda Y(x)+V|w|/h$ at $z,w$ have covariance $K$ since $|w-w'|=\lambda\lambda'|x-x'|$ and $\lambda K(x,z)=|w|+(\lambda-1)h$. At $V=0$ local distances are comparable and the Jacobian for new points is $\lambda\asymp1$.

For $-\ell^\top x,\tau|w|/h$ use $(b,S)=(u,\infty),(h',\infty)$, respectively. For tilting at zero by a standardized linear form at radii at least $b\in[C's,u]$ use $S=b$. {\msrevisioncolor Use the nonnegative upper bound $D_{2p}$ for $\|D_G\|_{4p}$ from \eqref{eq:E38}--\eqref{eq:E40} with $G=\xi$. We may take $D_{2p}\lesssim U/\sqrt b$} (in the last case by \eqref{eq:E9}). For each $P$, from the set $\mathcal T$ of dyadic shells $C's\le r<cb/U^2$ remove shells containing pinned points and their immediate neighbors to form $\mathcal T'$ (in $w$ coordinates under inversion). {\msrevisioncolor For either family use $b_{\mathcal S}(t)=2^{-\eta\#\{r\in\mathcal S:r\ge t\}}$ as in Theorem~\ref{be:regression}. Removing at most $3\#P$ shells gives} $b_{\mathcal T'}\le 2^{3\eta\#P}b_{\mathcal T}$. On the remaining shells, rounding the preimages of the reference points introduces an error of $O(a)$. The initial mean is $O(\sqrt r)$ by \eqref{eq:gridcharge18} and its rate of change is $O(rU/\sqrt b)=O(\sqrt r)$ by \eqref{eq:E38} with $\mathcal H=\varnothing$. Hence \eqref{eq:E19} holds.

Set $e_p=\min_{\alpha=1/2,\beta}(psU^2/b)^\alpha$ and $J=(e_p+|m|)^p$. By \eqref{eq:E40}, $\E_AJ\le(Ce_p)^p$. {\msrevisioncolor For each face $P$ with $j<k$, take $t=t_{j+1}$. The nonnegative bound $B_t$ on weighted face contributions in \ref{a:A31} satisfies $B_t\lesssim U/\sqrt t$} (by \eqref{eq:pincharge} in the original coordinates). By \eqref{eq:facemoment} with $a=e_p,c=\E_A\xi$ and Jensen's inequality, $\sum_x(1\wedge(d_{j+1}/t))[J]_{P\cup\{x\}}\le C^pU[J]_P/\sqrt t$. Hence
\[
 p^p\|\partial_\theta(\dd Q)^{1/p}\|_p^p
 =\int |m|^p\,\dd Q\le (C e_p)^p M U^k .                   \tag{PT4}\label{eq:tracecharge}
\]
Mixing and projection contract conditional $L^p$ norms. Integrate for $b\ge D'$ and use $\|U^{2\alpha+k/p}\|_p\le C_Hp^\alpha$ to obtain \eqref{eq:tracepin}. H\"older's inequality with $p=q/(q-1)$ gives the test bound. The quadratic drift and lowering finitely many scores via \eqref{eq:E2} imply that the maximization constraints hold with positive probability, allowing approximation by finite nets and cylinder functions.
\par In the centered derivative, $Z_i(v)$ cancels the slope on the original scale, and its unnormalized integrand has $L^1$ norm $O(|v|)$. By \eqref{eq:gridcharge18}, the quantity $Z/\omega_B$ and partial derivatives of its polynomial have fixed-order norms $O(C_H)$ on every face even after adding one point. Thus for a direction with modulus $B_0\min(1,a/v)$ ($v\le u$), equations \eqref{eq:gridtrace}, \eqref{eq:regbounds6}, and \eqref{eq:pinmore} give $\omega_B C_H B_0L(v)$ per face (use $\|f_A\|_2$ for contractions). This settles $s\gtrsim u$.

Suppose $s\ll u$. {Define $\Delta:\R^d\to L^2(\mathbb P)$ by $\Delta(z)=W(h_{i+z}-h_{i-z})$ and let $e\in\sph^{d-1}$} denote the gradient direction (arbitrary for zero gradient). Start with $G=2|\nabla F(i)|\Delta(ue)/m_d$. {For a second pin at displacement $y=rn$, $n\in\sph^{d-1}$, add $cG_1$ to $G$ using the real Gaussian variable $G_1$ below. Define $g,f:\R^d\to\R$ by $g(i+x)=\Cov(G,Y(x))$ and $f=F-F_i-g$, choosing $c$ so that $f$ vanishes on $E$.}
\[
 G_1=\Delta(r'n/2)-\Delta(r'n/4),\qquad
 \Cov(G_1,Y(y))=m_dr'/8,\qquad |c|\lesssim u^{-1}(r'/u)^\zeta .
                                                        \tag{ND5}\label{eq:evensum6}
\]
Since {$\Cov(\Delta(z),Y(x))=m_d(|x+z|-|x-z|)/4$}, we have $\nabla f(i)=0$. Taylor expansion up to half each observation radius and Lipschitz continuity beyond give the bound on $c$ and $\operatorname{Lip}_{B(i,v)}f\lesssim(v/u)^\zeta/u$ for $v\le u$.

Hold the reference fixed and set $R_A=\mu_A(B;Z)-\mu_E^\circ(B;Z)$. Each difference on the left equals $D_F(C_E R_E)$. Oddness cancels the contraction in \eqref{eq:gridtrace}, and taking $\xi=G$ gives $D_gR_E=\mu_E(B;mZ)$. The two terms of $G$ have standard deviations $O(\Lambda),O(\Lambda(r'/u)^{1/2+\zeta})$, so use \eqref{eq:tracecharge} and Cauchy--Schwarz with $b=u,r'/4$ ($\zeta>\eta$). For $R_E D_g\log C_E$ use \eqref{eq:tracepin} and \eqref{eq:regbounds6}.

Cut off $f$ smoothly around $i$, setting it to zero up to radius $Ks$ and leaving it unchanged beyond $2Ks$. {Denote the result by $V:\R^d\to\R$} ($K\gg C_2$). The contribution of $f-V$ is bounded by $\omega_B C_H L(s)(s/u)^{1+\zeta}$. Set $v=|z-i|'$, $a_z=\operatorname{dist}(z,E)$, and $\sigma=1\wedge(1+\zeta-\beta)>1/2$. Then
\[
 D_V(C_E R_E)=-\sum_{z\notin E\cup B}V_z C_{E\cup\{z\}}R_{E\cup\{z\}},
 \qquad |V_z|\lesssim(v/u)^\beta(a_z'/u)^\sigma .
\]
The equality uses $V|_{E\cup B}=0$ and \eqref{eq:gridtrace}. The inequality follows from the local Lipschitz bound $(v/u)^{1+\zeta}\min(1,a_z/v)$. Use the factor $(s/v)^\beta$ of \eqref{eq:tracepin} and \eqref{eq:pinmore} at $u$, summing first over the farthest point within $Cu$ of the support or beyond $H_0$. Reorder to absorb polynomial factors in the radius into $P_T^*$, giving \eqref{eq:whole21}.
\par When we sum over translations with one pinned point and $Z=\omega_B$, translation invariance and $\sum_iD_FP_i=0$ cancel the reference term of \eqref{eq:whole21}. In particular, $\sum_{|y|'\asymp r}|\mathcal D(y)|\lesssim P_T^*\Lambda^2(r/u)^\eta$ (use absolute bounds at $r=u$).

Take $h_B=s$. If $|b_j|'\le R_j<t_j$, extract $R_j/t_j$ and replace the scale by $R_j$ to obtain the stated gain. Hence for nearby points $|b_j|'\le Ks$ we may assume $t_j\lesssim s$. Removing nearby points increases the other weights, so use the preceding bound and \eqref{eq:pinmore} for the corresponding products. For sequences with all points nearby use one pinned point on an enlarged ball (absolute bounds for $Ks\ge u$).

Pinning the only distant point $y=b_j$ with $|y|'\asymp r$ first preserves local distances. In the sum over translations, replace $\mu_E^\circ(\cdot;1)$ of \eqref{eq:whole21} by $\mathcal C$. By \eqref{eq:tracepin}, removing $y$ and centering the single-point ratio introduces an error of $O(M\sqrt{t_j}(s/r)^\beta)$ times the preceding single-point sum. Thus we can sum by $\sum_r r^{-1/2}\min(1,r/t_j)\lesssim t_j^{-1/2}$.

In general, when $h_B\asymp v\le s$, using scales $t_j(v/s)^{p_j}$ gives the summable dyadic factor $(v/s)^{\beta-\sum p_j/2}$.
\end{proof}
\subsection{Contribution of nearby ties}\label{sec:even6}
For pairs, cancellation in the signed sum gives the following bound when $a\le b\le u$.
\[
 \sup_{a\le r\le b}\left|\sum_{|y|\ge r}\mathcal D(y)\right|
 +\sum_{y\ne0}\sqrt{1\wedge(b/|y|')}\,|\mathcal D(y)|
 \le C P_T^*\Lambda^2(b/u)^\eta .                            \tag{ND2}\label{eq:plateau6}
\]
\begin{proof}
The second term follows by dyadically summing the single-point bound ($\eta<1/2$). Fix a unit vector $n$. The second term bounds the error from replacing the indicator in the first term by $1+(2|y|-|y+bn|-|y-bn|)/(2b)$. By \eqref{eq:gridtrace} with $s=b$ the sum becomes $-4\sum_i D_F[Z_i(bn)]_i/(m_d\sqrt b)$, and the claim follows by \eqref{eq:whole21} and $\sum_i D_FP_i=0$.
\end{proof}
\phantomsection\label{lem:evensum6}
For triples, group the shortest edge $t=\tau_I\le u$ and the truncated longest edge $s_I\wedge u$ into dyadic classes with upper endpoints $t_0,S$. In each class, cancellation gives the following bound {for any translation-invariant real weight $\theta_I$ on triples with $|\theta_I|\le1$}.
\[
 \left|\sum_I\theta_I D_F[W(r_I)]_I\right|
 \le C P_T^*\Lambda^2\sqrt{t_0/S}\,(S/u)^\eta ,
 \qquad \eta=\beta-\tfrac12 .                              \tag{ND6}\label{eq:subtract6}
\]
For $t\le r$, $s_I\ge b$ and $B=r\vee b\le u$, summing first in $t_0$ gives a bound $C P_T^*\Lambda^2\sqrt{r/B}(B/u)^\eta$ since $0<\eta<1/2$.
\begin{proof}
By \eqref{eq:strip39} {the function $q_I:\R^d\to\R$ given by $q_I(x)=\langle r_I,h_x-h_i\rangle$} is independent of $i\in I$. Using the nearest vertex gives $|q_I(x)|\lesssim t\wedge d$ with $d=\operatorname{dist}(x,I)$. By \eqref{eq:gridtrace}, $[W(r_I)]_I=-\sum_{x\notin I}q_I(x)C_{I\cup\{x\}}$.

Set $I=\{0,j,k\}$, $|j|=t$, $|k|=s=s_I$, $q=q_I$, {and define $q_p^+:\R^d\to\R$ by $q_p^+(x)=(q(x)+q(p-x))/2$ for $p\in\R^d$}. The quantities $A_x=\mathcal C(j,x)\mathcal D(k)$ and $B_x=\mathcal C(j,k)\mathcal D(x)$ are invariant under $x\mapsto j-x,-x$, respectively. Set factors with repeated points to zero. Since $q|_I=0$, on the full grid we have
\[
 -\sum_i D_F[W(r_{i+I})]_{i+I}
 =\sum_x\big\{q(x)(\mathcal D(j,k,x)-A_x-B_x)+q_j^+(x)A_x+q_0^+(x)B_x\big\}.
                                                        \tag{ND9}\label{eq:qrem6}
\]
Set $D=|x|\wedge|x-j|$, $h=(D+t)\wedge S$ and $\psi(v)=t(1\wedge v)$. Then
\[
 |q(x)|\lesssim\psi(d/h),\qquad
 |q_j^+(x)|\lesssim\psi(D/s),\qquad
 |q_0^+(x)+\gamma\ell_I/2|\lesssim\psi(s/|x|)\quad(x\ne0).
                                                        \tag{ND10}\label{eq:oddweight6}
\]
Indeed $r_I=\sum_{p=0,k}\delta_p(z_p-z_j)$ {where $\delta_p:\sph^{d-1}\to\R$ is the indicator of a median projection at $p$, less $\lambda_p$. Here $\|\delta_k\|_1$ uses $\sigma$ and $\dd z$ integrates over the intercept in $\R$.} Since $\ell_I\le t$ and $a_k\ge s-t$ give $\lambda_k\lesssim t/s$ (trivially for $s\le2t$), and a median projection of $k$ requires both $|\omega^\top k|\le t$ and $|\omega^\top(k-j)|\le t$, we have $\|\delta_k\|_1\lesssim t/s$ and $\int|r_I|\dd z\lesssim t$ in each direction. Thus $|q|\lesssim t\wedge D$. Taking increments from $k$ of length $b=|x-k|$ also gives $|q|\lesssim tb/s$. For the $\delta_k$ term use its norm, and for the other term the overlap is at most $t\wedge b$ and requires $|\omega^\top k|\le t+b$. These bounds give the first inequality since $h\le D+t$ and $h\le 2s$. For the second use $q(j-x)=q_{j-I}(x)$ and $r_I+r_{j-I}=\delta_k(z_k+z_{j-k}-z_0-z_j)$ with increments from the nearer endpoint. Finally $z_x+z_{-x}=1$ on the support if $|\omega^\top x|>s$, and $\int r_I(1-2z_0)\dd\nu=-\|r_I\|_1+2\gamma\ell_I=-\gamma\ell_I$.

In \eqref{eq:qrem6} apply \eqref{eq:oddnear6} at $S$ with $h_B=h$, $J_B=\{2,3\}$, scales $(t_0,S,S)$ and $p=(0,0,1)$, using $|k-j|\ge s/2$. For $A_x,B_x$ use \eqref{eq:pinmore} at $(t_0,S)$ and \eqref{eq:plateau6} at $S$, summing the constant part of $q_0^+$ over $|x|\ge S$ with signs. Each bound is $O(P_T^*\Lambda^2\sqrt{t_0/S}(S/u)^\eta)$.
\end{proof}

To control the error from excluding configurations with a short edge, take {a smooth $\xi:[0,\infty)\to[0,1]$} equal to zero on $[0,1]$ and one on $[2,\infty)$ and set $\Xi_\epsilon(A)=\xi(\min_{x\ne y\in A}|x-y|/\epsilon)$.
\[
 \begin{aligned}
B_2(i,j)&=-3m_{ij}^2/(\Lambda^2 s_{ij}),\qquad
 B_3(I)=U_I(m)/\Lambda-24\kappa\mathcal A_I/\pi,\\
 B_4(A)&=3\sum_{x\in A}q_{A\setminus\{x\}}(x),\qquad
 S_\epsilon(T)=\sum_{k=2}^4\Lambda^{4-k}\sum_{|A|=k}\Xi_\epsilon(A) B_k(A)D_F C_A .
 \end{aligned}                                                 \tag{ND7}\label{eq:macro6}
\]
By \eqref{eq:strip39} and \eqref{eq:weakcoef6}, the functions $B_k$ are independent of $\Lambda$, continuous off the diagonal, and locally bounded by a constant times the shortest edge. {For $k=2,3,4$ regard $\Xi_\epsilon:(\R^d)^k\to[0,1]$ and $B_k:(\R^d)^k\to\R$ as symmetric functions, setting both to zero whenever two arguments coincide. Thus $S_\epsilon(T)\in\R$.}
\begin{proposition}[Removal of the diagonal]\label{pr:nearsum6}
Assume $u\le\epsilon\le1$. Uniformly over $0\le w\le1$ with $w=1$ on $[\epsilon,\infty)$,
\[
 \left|\mathcal A_w(F)-S_\epsilon(T)\right|
       \le C P_T^*(\epsilon\Lambda^4+\Lambda^2).               \tag{ND8}\label{eq:nearsum6}
\]
Define grid sums by expanding the ball. If $R=1$, the mesh satisfies $0<a\le1$, and $F\in C_b^{1,\zeta}$, then for any $0\le w\le1$,
\[
 \sup_\omega|\mathcal A_w(F;T)|\le C\|F\|_{C^{1,\zeta}}.              \tag{ND8a}\label{eq:fixedtest31}
\]
In this case we may also replace $P_T^*$ by $\|F\|_{C^{1,\zeta}}$ in \eqref{eq:subtract6} and \eqref{eq:power40}.
\end{proposition}
\begin{proof}
Absorb polynomial factors in the radius into $P_T^*$ and suppress it. First establish absolute bounds valid on finite balls. Expand $W(r_I)$ in \eqref{eq:weakbias6} by introducing a fourth point. By \eqref{eq:regodd6}, \eqref{eq:regbounds6}, and \eqref{eq:gridcharge18}, differentiation at a face contributes a factor $\Lambda$ and adding a point with shortest edge $t\asymp t_0\le u$ contributes a factor $t_0^{-1/2}$ (when $\Lambda=1$ group $t\ge1$ at one). By $|q_I(x)|\lesssim t\min(1,d_4/t)$ and \eqref{eq:weakcoef6} the nonconstant two-point term is bounded by $\Lambda^3\sqrt{t_0}$. The three-point scalar term is bounded by $\Lambda^2\sqrt{t_0/S}$ when the third point is at scale $S$. The total is $O(\Lambda/\sqrt{t_0})$.

For $S<u$ reflect the three-point scalar term about a vertex. For the linear parts of $m,F$, whose coefficients depend only on the edge lengths, \eqref{eq:whole21} and \eqref{eq:tracepin} respectively gain $(S/u)^\beta$. For the remainder including the area we gain $(S/u)^\zeta$. Thus as for the fourth point we may use the dyadic sum of \eqref{eq:subtract6}. Apply \eqref{eq:plateau6} to the constant two-point term. Let $\mathcal A_w^{[\delta]}$ denote the sum with $\Xi_{\delta u}$ multiplying the original pair and triple terms. Then
\[
 |\mathcal A_w(F)-\mathcal A_w^{[\delta]}(F)|
       \le C\delta^\eta\Lambda^2 P_T^*
       \qquad(0<\delta<1/8) .                         \tag{ND11}\label{eq:power40}
\]
For $t\ge u$ subtract \eqref{eq:macro6} from the four-point representation. The weights differ only if $t\wedge d\le2\epsilon$, and $|q_I(x)|\lesssim\epsilon\min(1,d/u)$. By \eqref{eq:pinmore} each added point contributes a factor of $\Lambda$, so \eqref{eq:weakcoef6} and $|F|\lesssim1$ give $O(\epsilon\Lambda^4+\Lambda^2)$ for each order. For $R=1$ take $\epsilon=1$ without subtracting. For fixed mesh, \eqref{eq:P4} and \eqref{eq:pinmore} applied from the farthest point allow approximation by bounded supports.
\end{proof}

\subsection{From tie integrals to the coefficient}\label{sec:transfer6}
\begin{proposition}[Grid representation of the second-order coefficient]\label{pr:transfer6}
Fix $R>0$ and $0<\zeta\le1$, let $F\in C_b^{1,\zeta}(\R^d)$ be radial, and set $T_\ell=\ell(\omega+\Z^d)$. Define full-grid sums by first sending the radius of the finite ball to infinity. Then
\[
 \int F(z/R) f_d(z)\dd z
  =\frac{1}{24R}\lim_{\ell\downarrow0}
        \mathcal A_1(F;T_\ell).                          \tag{TR1}\label{eq:transfer6}
\]
For any $b_\ell\downarrow0$, convergence is uniform over $\|F\|_{C^{1,\zeta}}\le1$, phases $\omega\in[0,1)^d$, and, when replacing $\mathcal A_1$ by $\mathcal A_{w_\ell}$, all weights $0\le w_\ell\le1$ equal to one on $[b_\ell,\infty)$.
\end{proposition}
\begin{proof}
We first bound the combined error from truncating near the diagonal and at the search boundary. Take $R=1$, $T=T_\ell$, $\ell\le1$, $B=B(y,H)$, and $|y|\le H/4$. For sufficiently large $H$ and $0<\delta<1/8$, uniformly over $F\in C_b^{1,\zeta}$ and weights equal to one on $[\delta,\infty)$,
\[
 |\mathcal A_w(F;T)-\mathcal A_1^{[\delta]}(F;T\cap B)|
 \lesssim \|F\|_{C^{1,\zeta}}(\delta^\eta+\delta^{-1/2}e^{-cH^3}).
 \tag{TR2}\label{eq:transfer62}
\]
By \eqref{eq:power40} only the ball error remains. After expansion the coefficients depend only on the tuple. Summing the absolute bounds in that proof over $t_0\gtrsim\delta$ gives $C_{H+|y|}\|F\|_{C^1(B)}\delta^{-1/2}$. Double the ball using common noise. Any gain or loss of a face requires an exterior point scoring at least as high as the grid point $o$ nearest the origin, so $\sup_{x\in 2B}|W(h_x-h_o)|\gtrsim H^2$. By \eqref{eq:gridcharge18} on both balls the increments are sub-Gaussian. Thus the nets of \eqref{eq:pincharge} bound the $L^p(\mu_\varnothing)$ norm of the supremum by $O(\sqrt{pH})$. Take $p=c_0H^3$ with sufficiently small $c_0$ to obtain $e^{-cH^3}$. The same holds for finite products of marks on bands by \eqref{eq:gridcharge18} and Cauchy--Schwarz. Sum the differences over successive doublings.

To identify the limiting variation, take $G(t)=\cos(\rho t)$, choose $F,g$ as in \eqref{eq:gridcoef} and set $w=\chi_b$. Send $\ell,b$ successively to zero and compare 24 times \eqref{eq:cw5} with \eqref{eq:gridcoef}. At fixed separation the preceding bounds allow the full grid in \eqref{eq:areacolor}. Fix the insertion bands. Conditioning the normalized exponential on the old ball's band restricts the derivative direction to this band. Use \eqref{eq:gridcharge18} to fix directions at points of $L^2$ continuity.

In the ball $\langle h_x,g_H\rangle=F(x)-F(0)$, so \eqref{eq:gridtrace} gives $[W(g_H)]_A=D_F C_A$. Summing both orientations in \eqref{eq:paircharges} and commuting derivatives identifies $F_Y,F_Q$ with the limits of $L_w(g),D_F L_w(-t)$. Since $Y=-W(g_H)$, summing both orders at the endpoint in \eqref{eq:cwparity} gives $-2D_F T_w$.

In \eqref{eq:gaplaw} the weight of a triple at width $b$ is $\chi_{b^2}(t)\bar w_I$ ($t=\tau_I$). For $s_I\ge b,t\le2b^2$, by \eqref{eq:S15} we have $|B_G(I)|\lesssim_\rho t$. Starting from the farthest point, apply \eqref{eq:pinmore} at scales $t,b$ in either order and sum using \eqref{eq:P4}. Removing the prefactor introduces an error of $O_\rho(\sum_{t\lesssim b^2}\sqrt{t/b})=O_\rho(\sqrt b)$ independently of the ball radius.

In $K_w(g)$ of \eqref{eq:cwparity} retain the first cutoff $\chi_\varepsilon$ ($\varepsilon\ll b$). The initial pair and first added mark are separated by $\gtrsim\varepsilon$. At final short distance $v$ the intercept width and \eqref{eq:gridcharge18} bound the contribution by $O_{H,b,\varepsilon,g}(\sqrt v)$. Even after removing the last separation, the proof of \eqref{eq:transfer62} gives error $O_{b,\varepsilon,g}(e^{-cH^3})$ in passing to the full grid. On a finite net reverse \eqref{eq:gridtrace} twice. Then $\epsilon_1\epsilon_2=-1$ cancels the negative sign of $Y$, and averaging the orders and summing the designations counts each separated pair once. Restoring the initially excluded terms gives
\[
 D_F\sum_{i<j} w_{ij}\int\chi_{ij}D_h^2 c_{ij}\dd\nu=D_F M_w .
 \tag{TR3}\label{eq:transfer63}
\]
Differentiate $D_h c_{ij}=-m_{ij}{\msrevisioncolor e_{ij}}\,c_{ij}/s_{ij}-\sum_{k\ne i,j} b_k C_{ijk}$ in \eqref{eq:regodd6} and use $\chi_{ij}{\msrevisioncolor e_{ij}}={\msrevisioncolor e_{ij}}$, $\int {\msrevisioncolor e_{ij}}^2\dd\nu=s_{ij}$, and $\int aD_h C_A\dd\nu=[W(a)]_A$. On the tie surface $W({\msrevisioncolor e_{ij}})=-m_{ij}$, giving \eqref{eq:quartic6}.

Let $p,y$ be the initial pair and $q$ the first discrepancy. Put $I=\{p,q,y\}$ and $t=r_{pq}\le2\varepsilon$. Since the insertion is constant near $p$, the difference is nonzero only if $z_p\ne z_q=z_y$ and then equals $z_p-Z$. After integrating the last shift, \eqref{eq:strip39} gives the excluded term as $w_{py}(1-\chi_\varepsilon(t))$ times the following expression.
\[
 D_F[W(z_p-Z)]_I
 =-D_F\Big[\sum_{j\in I}\lambda_j m_{pj}+W(r_I)\Big]_I .
 \tag{TR4}\label{eq:trfour}
\]
Bound \eqref{eq:trfour} on the full grid. Since $\lambda_y\lesssim t/s_I$, the scalar term and the derivative of its coefficient are $O_H(t)$ within radius $H$. For both designations, \eqref{eq:pinmore}, \eqref{eq:regbounds6}, and the outer annulus tail give $O_\rho(\sqrt{\varepsilon/b})$. The dyadic sum in \eqref{eq:subtract6} bounds the noise term by $O_\rho(\sqrt\varepsilon\,b^{\eta-1/2})$. These bounds are uniform in mesh and phase, so taking $\varepsilon\downarrow0$ after the net limit and enlargement of the ball identifies the limit of \eqref{eq:transfer63} with $K_w(g)$.

Thus for every phase sequence, $24\int F f_d=\lim_{b\downarrow0}\lim_{\ell\downarrow0}\mathcal A_{\chi_b}(F;T_\ell)$. Changing the weights below $2b$ introduces an error of $O_\rho(b^\eta)$ by \eqref{eq:power40}. By \eqref{eq:fixedtest31} and Fourier inversion, the result \eqref{eq:transfer6} for cosine averages extends to smooth compactly supported radial tests. In \eqref{eq:transfer62} first take $\delta$ small and then $H$ large. By truncation and smoothing, take from this test family a finite approximating net bounded in $C^{1,\zeta}$ norm for the $C^1(B(0,H))$ topology. The preceding absolute sum bound and $f_d\in L^1$ give uniformity.

On $RT_\ell$ apply the result to $F(\cdot/R)$ and $w(\cdot/R)$. Score differences scale by $\sqrt R$, so in \eqref{eq:weakbias6} the pair density and mean derivative each scale by $R^{-1/2}$, the triple density by $R^{-1}$, and the triple coefficient by $\sqrt R$. The combined factor is $1/R$.
\end{proof}
\subsection{Lower bound in the uniform spherical model}\label{sec:sharp6}\label{sec:nonvanishing}
\begin{theorem}[Density and tail of the second-order coefficient]\label{thm:sharp6}
Let $d\ge2$ and use the linear response in Section~\ref{sec:sphere} and an independent uniform direction. {Extend $\varphi\in C_c^\infty((0,\infty);\R)$ by zero on $(-\infty,0]$. Then as} $R\to\infty$,
\[
 \frac{\int \varphi(R^2(|z|-R)) f_d(z)\dd z}{R^5 T_*(R)}
   \longrightarrow -J_d\int_0^\infty\varphi(t)\,3I_d e^{-3I_dt}\dd t .
                                                               \tag{SL1}\label{eq:shell6}
\]
Convergence is uniform over tests with common compact support and bounded $C^2$ norm. The densities $p_*$ and $f_d$ extend to entire functions on $\mathbb C^d$, and
\[
 \frac{B_d(R)}{R^5 T_*(R)}\longrightarrow J_d>0.
 \tag{SL1a}\label{eq:ratio40}
\]
\end{theorem}

\begin{proof}
We express the derivatives of the two-, three- and four-point tie masses through the expected maximum on a finite grid. Set $u=R^{-3}$ {and define $F:\R^d\to\R$ by $F(x)=\varphi((|x|-1)/u)$. Take} the grid limit first. {Define $V:\R^T\to\R$ by} $V(m)=\E\max_{i\in T}\{m_i+W(h_i)\}$ and denote the maximizing grid point {by $X_T\in T$. With $\partial_A=\prod_{i\in A}\partial_{m_i}$ and $\partial_i=\partial_{m_i}$ we have} $\partial_i V=P_i$, and taking $J=0$ in \eqref{eq:gridtrace} gives $\partial_A V=(-1)^{|A|-1}C_A$ for distinct indices. Let $2\le k\le4$. For {$\psi_j\in C_c^\infty(\R^d;\R)$} with mutually separated supports use \eqref{eq:E2} to write {$\psi_j(x)-\psi_j(0)=\langle f_j,h_x\rangle$ with $f_j\in L^2(\nu)$.} Commuting derivatives and applying a Gaussian shift to $D_F V=\E F(X_T)$ gives
\[
 \sum_{i_1,\ldots,i_k}^{\ne}\Big(\prod_j \psi_j(x_{i_j})\Big)D_F C_{\{i_1,\ldots,i_k\}}
 =(-1)^{k-1}\E\big[F(X_T)\mathcal W_{f_1}\cdots\mathcal W_{f_k}1\big].
 \tag{SL2}\label{eq:macrotest6}
\]
After expanding the ball let the mesh tend to zero. On the right use $X_T\to X$ and dominated convergence. {\msrevisioncolor For any $v\in\sph^{d-1}$ choose an orthogonal matrix $O$ with $O\mathbf e_1=v$. Let $\lambda_v$ be the image of the finite positive measure $\lambda$ (averaged over rotations and reflections fixing $\mathbf e_1$) in \eqref{eq:mdcontact} under $q\mapsto v-Oq$. This measure is independent of the choice of $O$ by rotational symmetry. Define the finite signed measure $\rho_v$ on $\R^d$ and the constant $c_\varphi$ by}
\[
 \rho_v=\lambda_v(\R^d)\delta_v-\lambda_v,\qquad
 g_v=\int h_x\dd\rho_v(x),\qquad
 c_\varphi=\int_0^\infty\varphi(t)\,3I_d e^{-3I_dt}\dd t .
\]
Conditional on $|X|\ge1$, by \eqref{be:tilt} and H\"older's inequality we can replace $\Lambda^{-k}\mathcal W_{f_1}\cdots\mathcal W_{f_k}1$ by $\prod_j\int \psi_j\dd\rho_{X/|X|}$ with $L^1$ error $o(1)$. Contractions lower the degree by two. Fix $\epsilon$. With a smooth partition of unity on sets of diameter less than $\epsilon/3$, approximate $\Xi_\epsilon B_k$ on the ball by sums of products. Counting from a point in the support of $F$, including any added point, \eqref{eq:regodd6}, \eqref{eq:pinmore}, and \eqref{eq:regbounds6} bound the absolute sum of derivatives by $O_{H,\epsilon}(\Lambda^k P_T^*)$. Remove the outer annulus as in \eqref{eq:nearsum6}. By rotational invariance and \eqref{eq:localslope}, {\msrevisioncolor for every unit vector $v$,}
\[
 \frac{\lim_{a\downarrow0}S_\epsilon(T)}{\Lambda^4 T_*(R)}
 =c_\varphi\sum_{k=2}^4\frac{(-1)^{k-1}}{k!}
       \int\Xi_\epsilon B_k\dd{\msrevisioncolor \rho_v}^{\otimes k}+o(1).
\]
The factorial accounts for ordering. Total boundedness of the test family in the uniform norm gives uniform convergence.

The contact conditions now yield cancellation across these terms. Compact support bounds the error from removing $\Xi_\epsilon$ by $O(\epsilon)$. For repeated points set $r_I=0$. Since ${\msrevisioncolor \rho_v}$ has zero total mass and $q_I|_I=0$, we have $\int B_4\dd{\msrevisioncolor \rho_v}^{\otimes4}=12\int\langle r_I,g_v\rangle\dd{\msrevisioncolor \rho_v}^{\otimes3}$ even including atoms. Put $g=g_v$ and $\Lambda=1$. By \eqref{eq:mdcontact}, on the support $\langle g,{\msrevisioncolor e_{ij}}\rangle=\langle t,{\msrevisioncolor e_{ij}}\rangle=-m_{ij}$. Thus \eqref{eq:gridcubic}--\eqref{eq:quartic6} give
\[
 B_3(I)-3\langle r_I,g\rangle
  =\sum_{\{i,j\}\subset I}\langle 4t-g,\chi_{ij} b_k\rangle,\qquad
 \int b_k\dd{\msrevisioncolor \rho_v}(k)=g-{\msrevisioncolor e_{ij}}\langle g,{\msrevisioncolor e_{ij}}\rangle/s_{ij}\ (i\ne j).
\]
Set $b_k=0$ for repeated indices. Each edge contributes equally. Since $\chi_{ij}{\msrevisioncolor e_{ij}}={\msrevisioncolor e_{ij}}$, the projection term per pair equals $-3m_{ij}^2/(2s_{ij})$ and cancels $-B_2/2$. As $-\tfrac12\iint\chi_{ij}\dd{\msrevisioncolor \rho_v}(i)\dd{\msrevisioncolor \rho_v}(j)=g^2$,
\[
 \sum_{k=2}^4\frac{(-1)^{k-1}}{k!}\int B_k\dd{\msrevisioncolor \rho_v}^{\otimes k}
 =\int g^3(g-4t)\dd\nu=-24J_d .                            \tag{SL3}\label{eq:ref6}
\]
Since $\Lambda^4/R=R^5$, use \eqref{eq:nearsum6} and \eqref{eq:transfer6} and take $R\to\infty$ followed by $\epsilon\downarrow0$ to obtain \eqref{eq:shell6}.

To bound both Fourier transforms, we introduce a Gaussian coordinate independent of the score differences. {We allow tests $F:\R^d\to\mathbb C$ by treating real and imaginary parts separately. With $R=1$, average} $F(x)=e^{\mathrm i\rho\theta^\top x}$ over unit directions $\theta$ and a uniform grid phase. For $f_d$ apply \eqref{eq:transfer6} to the directional average, and for $p_*$ use $\E F(X_T)$. For sufficiently large $H$ and $0<\delta<1/8$ {each $p\in\{p_*,f_d\}$ satisfies}
\[
 |\widehat p(\rho {\msrevisioncolor \mathbf e_1})|\le C(1+\rho+H)^C
 \{\delta^\eta+\delta^{-1/2}(e^{-cH^3}+e^{-c\rho^2/H})\}.
                                                        \tag{SL4}\label{eq:fourier40}
\]
For an independent standard Gaussian $V$ set $h=\sqrt{d/H}\,V$. Shifting the grid by $h\theta$ preserves the uniform phase. Retain the points inside radius $H$ before the shift and for $f_d$ insert $\Xi_\delta$. The first two errors follow for $|h|\le H/4$ from \eqref{eq:transfer62} and \eqref{eq:P4}, and otherwise from the Gaussian tail and the full-grid bound after \eqref{eq:nearsum6} and the polynomial absolute bounds in \eqref{eq:transfer62}.

Translating the intercepts changes score differences only by the drift induced by $hg$. Indeed,
\[
 g(v,t)=-(v^\top\theta)\oneb{|t|\le H},\qquad
 \langle g,h_x\rangle=-2\kappa\theta^\top x,\qquad \|g\|_2^2=H/d.
\]
Set $U=W(g)/\|g\|_2$. Score differences depend only on $U+V$ and the orthogonal noise. Thus $Z=(V-U)/\sqrt2$ remains standard Gaussian on each face where the tied points attain the maximum. Applying $q_I$ and \eqref{eq:regodd6} to \eqref{eq:weakbias6} leaves $e^{\mathrm i s Z}P(Z)$ with $s=\rho\sqrt{d/(2H)}$. Since the kernels are translation invariant and mean differences are affine, coefficients have degree at most two and regression increases the degree by at most one. {Thus $P:\R\to\mathbb C$ is a polynomial of degree at most three, constant for $p_*$.} On the whole real line,
\[
 |\E_Z e^{\mathrm i s Z}P(Z)|\le C e^{-s^2/4}\E_Z|P(Z)|\qquad(\deg P\le3).
\]
This follows from Gaussian Fourier transforms of monomials and equivalence of norms. Bounding the absolute sum for each $h$ and passing to the grid limit gives \eqref{eq:fourier40}. Take $H=\sqrt\rho$ and $\delta=e^{-c_0H^3}$ with sufficiently small $c_0$ to obtain decay $Ce^{-c\rho^{3/2}}$. Fourier inversion then gives an entire extension satisfying $|p(x+\mathrm i y)|\le C e^{C|y|^3}$.

To recover the tail coefficient from the entire extensions, apply the shell limit \eqref{eq:shell6} for $(p,j,A)=(f_d,5,-J_d)$ and its counterpart for $(p_*,0,1)$ from \eqref{eq:localslope}, with $R^j$ in the denominator and coefficient $A$ {on the right. Write $p_{\rm rad}(s)=p(s{\msrevisioncolor \mathbf e_1})$ for $s\in\mathbb C$ and let $|\mathbb S^{d-1}|$ denote the unnormalized surface area. For $z\in\mathbb C$ define the entire function $G_R:\mathbb C\to\mathbb C$ by}
\[
 L=R^3/4,\qquad r_z=R+z/R^2,\qquad
 G_R(z)=\frac{|\mathbb S^{d-1}|\,r_z^{d-1}{p_{\rm rad}(r_z)}}{R^{j+2}T_*(R)}e^{3I_d z}.
\]
Then on $(0,2)$ we have $G_R\to3I_d A$ in the sense of distributions, and for $|z|\le2L$, by \eqref{eq:hardgauss} we have $|G_R|\le e^{CL}$. {For $\phi\in C_c^\infty((0,2))$ define $Z_\phi:\mathbb C\to\mathbb C$ by} $Z_\phi(z)=\int G_R(z+t)\phi(t)\dd t$. For $|x|\le L$ use the shell bound at $r_x$ with test $e^{3I_d a y}\phi(ay)$, where $a=(R/r_x)^2$. By $r_x^3-R^3\ge3x$ and \eqref{eq:localslope},
\[
 |Z_\phi(x)|\lesssim e^{3I_dx}T_*(r_x)/T_*(R)
 \lesssim e^{C L^{-(1-\beta)/2}|x|},\qquad \beta=d/(2d+1).
\]
The constants are uniform for common compact support and a common $C^2$ norm bound. Use the subharmonicity of $\log|Z_\phi|$ on the upper and lower half-disks of radius $L$. On compact sets, setting $\zeta=z/L$ and applying the map $\zeta\mapsto-(\zeta+1/\zeta)$ gives harmonic measure $O(1/L)$ for the arc. The half-plane Poisson kernel bounds the diameter contribution by $O(1+L^{-(1-\beta)/2}\log L)$. Thus $Z_\phi$ is locally bounded uniformly in $R,\phi$.

{For a smooth radial probability density $\Psi:\R^2\to[0,\infty)$ supported inside the unit disk, define $\phi_y:\R\to\R$ by $\phi_y(t)=\Psi(t-1,y)$ for each $y\in\R$.} By the mean value property $G_R(z)=\int Z_{\phi_y}(z-1+\mathrm i y)\dd y$ is also locally bounded. Montel's theorem and the distributional limit give, locally uniformly on $\mathbb C$,
\[
 \frac{{p_{\rm rad}(R+z/R^2)}}{R^{j+3-d}T_*(R)}
 \longrightarrow \frac{3I_d A}{|\mathbb S^{d-1}|}e^{-3I_d z}.
\]
At $z=0$ this gives {$f_d(r{\msrevisioncolor \mathbf e_1})\sim-J_dr^5p_*(r{\msrevisioncolor \mathbf e_1})$}. Since $B_d(R)=-\int_{|x|>R}f_d(x)\dd x$ and the exponential bound in \eqref{eq:localslope} gives $\E[(|U_*|/R)^5\mid |U_*|>R]\to1$, we obtain \eqref{eq:ratio40}. This proves Theorem~\ref{be:main} and \eqref{be:metrics}, including nonvanishing in \eqref{eq:cw5} by \eqref{eq:mdsign}.
\end{proof}

\appendix

\section{Weighted energy bounds for Gaussian fields under score constraints}\label{app:A}
We prove Theorem~\ref{be:regression}. We analyze the two regions jointly, allowing an infinite exterior radius for local regression.
\subsection{Finite configurations and the distance kernel}
\msstep{A02}
We allow more general convex penalties and write $R=r$, $S=s$ for the two radii in Theorem~\ref{be:regression}. {At distinct nonzero $x_i\in\R^d$, $1\le i\le m$, let $Y\in\R^m$ have the stated mean $\mu\in\R^m$} and covariance $\sigma_d^2(|x|+|y|-|x-y|)$, $\sigma_d>0$. Write $\Pc,\Ec$ for law and mean under \eqref{eq:soft26}, taking $\Phi_i=0$ at unconstrained points. {For $b_i\in\R$ and $\Phi_i,\phi_i:\R\to[0,\infty)$ take $\Phi_i(y)=\phi_i(y-b_i)$ with $\phi_i$} nondecreasing, convex and $C^2$. Constants and exponents may also depend on $d,\sigma_d$ and a fixed $A_*\ge1$. Assume on each shell $[s,2s)$, for all $v$,
\[
 \phi_i'(v)\le A_*\sqrt s\,\phi_i''(v),\quad
 (-v)_+\phi_i'(v)\le A_*\sqrt s\,\phi_i'(v)+e_i,\quad
 e_i\ge0,\quad \sum_{i:s\le|x_i|<2s}e_i\le A_* .              \tag{E0}\label{eq:penalty0}
\]
At reference points require $\phi_i(A_*\sqrt s)-\phi_i(0)\ge1$. In \eqref{eq:soft26} take $e_i=C/(1+n_s)$ by $w\lesssim\sqrt s$ and $u e^{-u}\le C e^{-u/2}$ for $u=-v/w>2\log(1+n_s)$.
\msstep{A03}
For $s_1\le\tau\le c_d(1+L)^{-2}$ impose the directional condition on the scales $\mathcal S$ of \eqref{be:linreg}. In each shell $\mathcal A_s=\{s\le|x|<2s\}$, $s\in\mathcal S$, fix reference points $|x_{i_l}-(3s/2)\theta_l|\le\nu_0s$ for every $l$. Put $r_i=|x_i|$ and $\omega_i=x_i/r_i$. For small $\nu_0$, displacements of at most $\nu_0s$ keep these points in the shell and the matrix with rows $(1,\omega_{i_l}^\top)$ uniformly invertible. Divide $Y,\mu,b_i,w,g$ by $\sigma_d$, rescaling the arguments of $\phi_i$ and adjusting $A_*$ accordingly. Add finitely many observations, excluding duplicates and the origin. Among free points outside the pins $\Pi$, let $I$ comprise all points within $R$ or none, and $O$ the remainder. {Index the enlarged configuration by $I\sqcup O\sqcup\Pi$, retaining $m$ for its size. Set}
\[
 \begin{aligned}
 K_{ij}&=r_i+r_j-|x_i-x_j|,\qquad A=K^{-1},\qquad M=\operatorname{diag}(r_i),\\
 X_{i\cdot}&=x_i^\top,\qquad r=(r_i)_i,\qquad U=(r,X),\qquad Q=MK+KM .
 \end{aligned}
\]
{Here $K,A,M,Q\in\R^{m\times m}$, $X\in\R^{m\times d}$, $r\in(0,\infty)^m$ is the vector of radii and $U\in\R^{m\times(d+1)}$. In this appendix} $A,B,Q,D$ denote matrices and $A_1,A_2$ denote the additional conditions of the theorem. Pin any fixed coordinates first by Gaussian regression. Write $\Pc,\Ec$ for the law and mean under all conditions.
\msstep{A05}
The interpolation bound follows from the Fourier representation {for $c,y\in\R^m$ with $\gamma=(d+1)/2$} and some $a_d>0$.
\[
 \|c\|_K^2=a_d\int_{\R^d}\Big|\sum_i c_i(e^{\mathrm i x_i^\top v}-1)\Big|^2
                                        |v|^{-2\gamma}\dd v .  \tag{E2}\label{eq:E2}
\]
The one-point integral is finite and proportional to $|x|$ by scaling. Polarization using two-point differences proves \eqref{eq:E2}, and Fourier uniqueness gives $K\succ0$. {For $F_x,b\in L^2(\R^d;\mathbb C)$ take $\langle F_x,b\rangle=\int F_x\overline b$. With} $F_x(v)=\sqrt{a_d}(e^{\mathrm i x^\top v}-1)|v|^{-\gamma}$ the least $L^2$ norm under $\langle F_{x_i},b\rangle=y_i$ is $\|y\|_A$, attained at $b_*=\sum_i(Ay)_i F_{x_i}$. Thus for $f=\phi(\cdot/s)$, {$\phi\in H^\gamma=H^\gamma(\R^d)$ (the $L^2$ Sobolev space), $\phi(0)=0$}, Fourier inversion gives
$\|(f(x_i))_i\|_A\lesssim\||v|^\gamma\widehat f\|_2\le s^{-1/2}\|\phi\|_{H^\gamma}$.
For {$\chi\in C_c^\infty(\R^d;\R)$ and $T=\operatorname{diag}(\chi(x_i/s))$},
\[
      \|Ty\|_A\le C\|y\|_A,\qquad \|Tc\|_K\le C\|c\|_K.          \tag{E3}\label{eq:E3}
\]
Rescale to $s=1$ and split $f(x)=\langle F_x,b_*\rangle$ at $|v|=1$. Since $|v|^{1-\gamma}\in L^2_{\rm loc}$, all derivatives of the low-frequency part are locally $O(\|b_*\|_2)$. The high-frequency part is $G-G(0)$ with $\|G\|_{H^\gamma}+|G(0)|\lesssim\|b_*\|_2$. Thus finitely many derivatives of $\chi$ give $\|\chi f\|_{H^\gamma}\lesssim\|b_*\|_2$. Apply interpolation and duality.
\msstep{A06}
For a lower bound with the linear radial weight, set $T_0=UU^\top$, $J_t=\operatorname{diag}(r_i e^{-2tr_i})$. Since $Q_{ij}=(T_0)_{ij}(1+K_{ij}\int_0^\infty e^{-2t(r_i+r_j)}e^{tK_{ij}}\dd t)$, Schur positivity allows retention of just $rr^\top$ and the constant exponential series term inside the integral. {For dyadic scales $s$ let $T_s=\operatorname{diag}(\chi_s(x_i/s))$ with uniformly smooth $\chi_s:\R^d\to\R$ supported in a fixed annulus. This yields}
\begin{align}
 Q&\succeq T_0+\int_0^\infty J_t K J_t\dd t,\tag{E4}\label{eq:E4}\\
 \sum_s s\|T_s c\|_K^2&\le C c^\top(Q-T_0)c .\tag{E5}\label{eq:E5}
\end{align}
Indeed, $sT_sJ_t^{-1}$ has the same smoothness on $[1/s,2/s]$. Integrate $s^2\|T_sc\|_K^2\lesssim\|J_tc\|_K^2$ from \eqref{eq:E3} on these disjoint intervals. For smooth annular $\psi_i=\sqrt s\,\phi(x_i/s)$ interpolation gives $\|\psi\|_A\lesssim_\phi1$, hence $\psi\psi^\top\preceq C_\phi Q/s$ by taking $T_s=1$ on its support.
\msstep{A07}
To estimate the interaction between two shells, let {nonzero $p_s,p_t\in\R^m$} have radial supports in $[s/2,2s],[t/2,2t]$, respectively. {For kernels $B,\Phi:\R^d\times\R^d\to\R$ write $B_{ij}=B(x_i,x_j)$. If $B(x,y)=a\Phi(x/s,y/t)$ with $\Phi$ uniformly smooth on fixed annuli and zero outside,} Fourier inversion subtracting one from each exponential (the axes vanish), \eqref{eq:E2} and Cauchy--Schwarz give
\[
 \frac{|p_s^\top Bp_t|}{\|p_s\|_K\|p_t\|_K}
 \lesssim\||\xi|^\gamma|\zeta|^\gamma\widehat B\|_2
 \lesssim |a|(st)^{-1/2}.\tag{E6}\label{eq:E6}
\]
For $s\le t/8$, Taylor expansion off the diagonal gives $K(x,y)=|x|+x^\top\omega_y+(s^2/t)\Psi(x/s,y/t;s/t)$ {with $\Psi(\cdot,\cdot;\lambda)$ real and uniformly smooth on slightly enlarged annuli for $\lambda=s/t\in(0,1/8]$. Thus for $V\in\R^{m\times(d+1)}$ with rows $V_i=(1,\omega_i^\top)$} and $k=|\log_2(s/t)|$,
\[
 |p_s^\top(K-\oneb{t\le s}VU^\top)p_t|
 \lesssim2^{-k}\sqrt{t/s}\,\|p_s\|_K\|p_t\|_K .\tag{E7a}\label{eq:ann23}
\]
Indeed apply \eqref{eq:E6} after cutoff to $K$ for $t\ge8s$ ($a=s$), to the transposed remainder for $s\ge8t$ ($a=t^2/s$), and to $VU^\top$ otherwise ($a=t$, using Cauchy--Schwarz for $K$).

Use a smooth nonnegative dyadic partition $\phi_s$ supported on $[s/2,2s]$ and put {${\msrevisioncolor c_s=\phi_s c\in\R^m}$, with $(c_s)_i=\phi_s(r_i)c_i$,} and $w_s\ge b_{\mathcal S}(s)^2$. Since $h_x$ and $F_x$ have proportional Gram kernels, their closed spans are isometric up to a constant factor. Hence $|g_0^\top c_s|\lesssim B_s(g_0)\|c_s\|_K$ gives
\[
 E(c)=\sum_s s w_s\|c_s\|_K^2,\qquad
 |g_0^\top c|^2\lesssim E(c)\sum_{s\le3P}\frac{B_s(g_0)^2}{s w_s}.
\]
For $w_s=1$, equations \eqref{eq:E4}--\eqref{eq:E5} give $T(c)+E(c)\lesssim c^\top Qc$ with $T(c)=|U^\top c|^2$. Minimization over decompositions gives $gg^\top\preceq C N^2 Q$ ($N=N_{\mathcal S}(g)$).
For smooth $g$ set $a=0$, $v=\nabla g(0)$, and $k=\lceil\gamma\rceil\ge2$. For a smooth radial cutoff $\rho$ equal to one on $[1/2,2]$ and zero outside $[1/4,4]$, interpolation and first-order Taylor expansion at $g(0)=0$ give
\[
 B_s(g_0)\lesssim s^{-1/2}\|\rho\,g_0(s\,\cdot)\|_{H^\gamma}
 \lesssim Hs^{-1/2}(s^2+s^k).
\]
Summing with $b_{\mathcal S}(s)^{-1}\le\max(1,\tau/s)^\eta$ yields $N\lesssim H(1+P)^{k-1}$.
\subsection{Variational representation under convex constraints}\label{a:A08}
{Suppose $y\in\R^k$ has density $p:\R^k\to[0,\infty)$ proportional to $e^{-V}$ with $V\in C^2(\R^k;\R)$} and $V''\succeq c\II$ ($c>0$). Using a {constant symmetric $k\times k$ matrix $B\succ0$} and the Jacobian $(G_u)_{ij}=\partial_j u_i$, {define the real bilinear form below on smooth compactly supported fields $u,v:\R^k\to\R^k$ and extend it to their completion.}
\[
 \mathcal E_B(v,u)=\E\!\left[
    \tr(G_v^\top B^{-1}G_u B)+v^\top V''u\right].
\]
\begin{lemma}[Variational representation]
{Suppose $f:\R^k\to\R$ and} its weak gradient belong to $L^2(p)$. In the completion of smooth compactly supported vector fields in the norm induced by $\mathcal E_B$, there is a unique $u$ satisfying
\[
 \mathcal E_B(v,u)=\E[v^\top\nabla f],\quad
 \mathcal E_B(u,u)=\Var(f),\quad \E u=\Cov(y,f) .               \tag{E8}\label{eq:E8}
\]
The first identity holds for all $v$. Moreover,
\[
 \Var(f)\le\E[\nabla f^\top(V'')^{-1}\nabla f].                  \tag{E9}\label{eq:E9}
\]
\end{lemma}
\begin{proof}
Set $y=B^{1/2}x$ and transform $u,v$ likewise. Since $G_{\widetilde u}=B^{-1/2}G_uB^{1/2}$, take $B=\II$. Normalize $V$ as in Johnsen~\cite{Johnsen}, (1.5). Lemma~4.2 and (4.39) identify $\mathcal E_{\II}$ as the closed form of {\msrevisioncolor the one-form operator $\mathscr A\succeq c\II$, densely defined in $L^2(p;\R^k)$}. Theorem~1.3 gives closed range for the scalar operator, so Proposition~4.5, (4.34) gives $\Cov(f,g)=\E[u^\top\nabla g]$ for the unique solution $u={\msrevisioncolor \mathscr A^{-1}}\nabla f$. Take $g=f,y_i$ for \eqref{eq:E8} and apply Cauchy--Schwarz with $V''$ at $v=u$ for \eqref{eq:E9}.
\end{proof}
\msstep{A09}
Conditioning on the interior scores separates the additional convex penalties in the two regions. For an inequality $l(y)\le0$ use the penalty $\exp(l(y)/w)$ and finally take $w\downarrow0$. {Given $Y_I=q\in\R^I$ denote the law, expectation and $|O|\times|O|$ covariance matrix of $Y_O$ by $\Pq,\Eq,C_q$.} Write $y=(q,y_O,y_\Pi)$, denote the sum of coordinate penalties on $O$ by $F$ and the additional penalty on $O$ {by $F_1$. These penalties and the conditional density $p_q$ map $\R^O$ to $[0,\infty)$. Then}
\[
 p_q(y_O)\propto\exp\{-\tfrac12(y-\mu)^\top A(y-\mu)-F(y_O)-F_1(y_O)\}.
                                                               \tag{E10}\label{eq:E10}
\]
Here $\Lambda=F''$ is diagonal, $\Lambda_1=F_1''\succeq0$ acts separately on the two regions, and $C_q\preceq A_{OO}^{-1}\preceq K_{OO}$. {In the interior of the admissible region for $q$, differentiate the negative log marginal density without the penalties on $I$ and the real function $m_G(q)=\Eq G$. The resulting $|I|\times|I|$ Hessian and gradient satisfy}
\[
 H_I=A_{II}-A_{IO}C_q A_{OI}\succeq K_{II}^{-1},\qquad
 \nabla m_G=\Eq\nabla_I\bar G-A_{IO}\Cov_q(Y_O,\bar G).                 \tag{E11}\label{eq:E13}
\]
Here $H_I\preceq A_{II}$. On compact sets of $q$ the derivatives are dominated by a Gaussian density times a polynomial.
\msstep{A10}
To represent covariance and regression by one variational formula, write $v=(x,u,0_\Pi)$ {with $x\in\R^I$ constant and $u:\R^O\to\R^O$ in the completion of the variational lemma for $p_q$ and $B\succ0$. On this product space $\mathcal V$, define $\mathfrak a:\mathcal V^2\to\R$ by polarization of}
\[
 \mathfrak a(v,v)=\Eq[v^\top Av+u^\top(\Lambda+\Lambda_1)u+
                  \tr(G_u^\top B^{-1}G_u B)].                 \tag{E12}\label{eq:E14}
\]
For a fixed configuration this is equivalent to $|x|^2+\mathcal E_B(u,u)$, so the Riesz {representative $v_G\in\mathcal V$} exists. Regress $Z_j$ on $Y$ with coefficients $Ag_j$ and integrate out the residuals. For \eqref{be:en},
\[
 \mathfrak a(v,v_G)=\Eq[v^\top\nabla\bar G]\quad(\forall v)
 \quad\Longrightarrow\quad \mathfrak a(v_F,v_G)=\Gamma_q(F,G).
 \tag{E13}\label{eq:E12}
\]
Indeed, first maximize $2\mathfrak a(v,v_G)-\mathfrak a(v,v)$ over $u$. Applying \eqref{eq:E8} to $\bar G-Y_O^\top A_{OI}x$ and using \eqref{eq:E13} yields $\Var_q\bar G+2x^\top\nabla m_G-x^\top H_I x$. Maximize over $x$ and polarize.

For a weighted estimate, choose a positive diagonal matrix $W$ {acting componentwise on $\mathcal V$ and preserving it} with $H(v)=\mathfrak a(Wv,v)\ge0$. Let $F$ depend only on scores with weight $a$ and write $\Gamma_F=\Gamma_q(F,F)$. {Both $H$ and the following $\alpha$ map $\mathcal V$ to $\R$. For $\theta\ge0$ set} $\alpha(v)=\mathfrak a((\II-\theta W)v,v_G)$. If for all $v$ we have $|\alpha(v)|\le\delta\sqrt{H(v)}$, then
\[
 (1+a\theta)^2|\Gamma_q(F,G)|^2\le a\Gamma_F\Delta^2,\qquad
 H(W^{-1}v_G)\le\Delta^2,\qquad\Delta^2=4\theta\Gamma_G+\delta^2.
 \tag{E14}\label{eq:Bfunc21}
\]
The first bound follows from the discriminant of $H(v)+t\alpha(v)+t^2\delta^2/4\ge0$ for $v=v_F+t\theta v_G$. The second follows by taking $z=W^{-1}v_G$ and using $\alpha(z)=H(z)-\theta\Gamma_G$. If $G$ also depends only on scores with weight $b$, take $(\theta,\delta)=(1/b,0)$.
When $B=\II$ and $W_O\Lambda_1=\Lambda_1 W_O$, it suffices to have $WK+KW\succeq0$, since then $WA+AW\succeq0$.
\subsection{Square-root bound and boundary contact}
\msstep{A13}
For a constant interior weight, choose a smooth cutoff $0\le\chi\le1$ equal to one on $[0,1]$ and zero from $2$ onward. Put $c_0=C_0R$, $D^0=M+c_0\II-M\chi(M/R)$. By \eqref{eq:E3} the last multiplier has $K$-norm $\le C'R$ by summing $Cs$ over dyadic annuli. Hence for $C_0\ge\max(2,C'+1)$,
\[
 D^0K+KD^0\succeq Q+RK,\qquad D^0_{ii}=c_0\ (r_i\le R) .                  \tag{E15}\label{eq:E15}
\]
\msstep{A14}
For moment bounds on the conditional mean, observe the field in Gaussian noise {with $0\le\rho\le\II$ diagonal of size $m$. For $\kappa>0$ and $0\le t<1$ define the $m\times m$ matrices} $T=\II-t\rho$, $P_t=\kappa t\mathcal L_T(\rho A\rho)$ (\eqref{eq:E26}), and $L_t=(\dot P_t)^{1/2}\succeq0$. {Using an independent standard Brownian motion $\mathcal B$ in $\R^m$, observe $X_t\in\R^m$ given by}
\[
 X_t=P_tY+\int_0^tL_s\dd\mathcal B_s,\qquad
 L_t^2=2\kappa\int_0^\infty x e^{-xT}\rho A\rho e^{-xT}\dd x .
 \tag{E17}\label{eq:E17}
\]
The product of increment likelihoods is $\exp(Y^\top X_t-Y^\top P_tY/2)$. {Let $\E_t$ condition on $\sigma(X_s:0\le s\le t)$. Writing $M_t=\E_t G$} for the posterior mean, its gradient in $X_t$ is $\Cov_t(Y,G)$. Thus $\dd\langle M\rangle_t/\dd t=\sigma_t^2$ with $\sigma_t=|\Cov_t(L_tY,G)|$. On the coordinates with $\rho_i=1$, the vector $(1-t)X_t$ converges in mean square to $\kappa/2$ times the principal submatrix of $A$ applied to the same coordinates of $Y$, recovering those scores.

Take $h(x)=x-M_0$ or, for $G\ge0,M_0>0$, $h(x)=\log((x+M_0)/(2M_0))$. For $p\ge2$, It\^o's formula, $(|h|^p)''\le p^2|h|^{p-2}(h')^2$ and H\"older applied to $(\E|h(M_t)|^p+\epsilon)^{2/p}$ yield as $\epsilon\downarrow0$
\[
 \frac{\ddo}{\ddo t}\|h(M_t)\|_p^2\le p\,\|h'(M_t)\sigma_t\|_p^2 .
 \tag{T18}\label{eq:T18}
\]
\msstep{A15}
To estimate threshold derivatives before imposing additional conditions, take $\Pi=\varnothing$ and set $k_i=\lambda_i(1)$, equal to $\Ec\Phi_i'(Y_i)$ for soft constraints. Since $b_i-\mu_i\ge-C(\sqrt{r_i}+Lr_i)$, applying \eqref{eq:pincharge} with only the origin pinned and $\eta=2$ gives
\[
\sum_i\min(1,r_i/s) k_i\le C(s^{-1/2}+L),\qquad
 |\Ec(Y_i-\mu_i)|\le C(\sqrt{r_i}+Lr_i).                      \tag{E18}\label{eq:E18}
\]
\msstep{A16}
Let $C_1\ge\max(4C_0,\sqrt d/(2\nu_0))$. For fixed $q$, select any set $\mathcal H$ of dyadic scales $C_1R\le s<S/8$ as follows. Each shell contains no pinned coordinate, and at every reference point of \ref{a:A03},
\[
                 b_i-\Eq Y_i\le C_*\sqrt s .                   \tag{E19}\label{eq:E19}
\]
Here $C_*$ is fixed, and exponents and constants may depend on it. On these shells use only monotonicity of the penalties, the first condition in \eqref{eq:penalty0}, and the increment condition at reference points. On other shells allow arbitrary nonnegative $C^2$ convex penalties. At each reference point take a smooth function $0\le\rho\le1$ with $\rho(0)=1$ supported in the unit ball and set $\psi_j=\sqrt s\,\rho((x_j-x_i)/(\nu s))$.
Fix $0<\nu\le\nu_0$ so the support lies inside the same shell. Then $\psi$ vanishes on $I,\Pi$ and on the coordinates of additional penalties.
\subsection{Radial weights and absorption by boundary contact}
\msstep{A17}
To obtain two estimates with a common remainder, use the partition of \ref{a:A07} with $\eta=\eps/2$ and $0<\eps\le1/5$ and set
\[
 w_s=b_{\mathcal H}(s)^2,\quad w_*=b_{\mathcal H}(R)^2,\quad
 D_*=M\sum_s w_s\phi_s,\qquad D=D_*+w_*(D^0-M).
\]
Put $c=Av$, $a_s=\sqrt{sw_s}\|c_s\|_K$, and $L_{st}=K-\oneb{t\le s}VU^\top$. With $k=|\log_2(s/t)|$, if $|\alpha_{st}|\le1+k$ then \eqref{eq:ann23} and $w_s/w_t\le2^{\eps k}$ give
\[
 \sqrt{sw_s}\left|p_s^\top\sum_t\alpha_{st} L_{st}c_t\right|
 \lesssim\|p_s\|_K A_s,\qquad A_s=\sum_t2^{-3k/4}a_t,\quad
 \sum_s A_s^2\lesssim E(c).                                   \tag{E21}\label{eq:E21}
\]
The support of $p_s$ lies in $[s/2,2s]$. Set $q_\lambda=\sum_{w_s>\lambda}c_s$, ${\msrevisioncolor M_s=U^\top\sum_{t\le s}c_t\in\R^{d+1}}$, {\msrevisioncolor and define $N:\R^m\to[0,\infty)$ by} $N(c)=\sum_{s\in\mathcal H}w_s|M_s|^2$. In the cross term of $2q_\lambda^\top MKc$ replace $MK$ by $UU^\top$ and integrate over $0<\lambda<1$ to obtain
\[
 2v^\top D_*c=\int_0^1 q_\lambda^\top(Q-UU^\top)q_\lambda\dd\lambda
       +T(c)-(2^\eps-1)N(c)+O(\eps E(c)).                     \tag{E22}\label{eq:E22}
\]
Indeed, $T(c-q_\lambda)=|M_s|^2$ corresponds to the interval $[w_s,w_{2s})$. Since $MV=U$, use \eqref{eq:E21} with $p_s=Mc_s$ and $\alpha_{st}=(w_s-w_t)_+/(\eps w_s)$ to bound the error by $\lesssim\eps\sum_s a_s A_s$ (\eqref{eq:E3}). For $\lambda<w_{s/2}$ we have $\phi_s q_\lambda=c_s$, so the integral is $\gtrsim E(c)$ by \eqref{eq:E5}. Inside, $D_{ii}=C_0Rw_*$, and by \eqref{eq:E15} and \ref{a:A07}, for small $\eps$ and $\mathcal H\subseteq\mathcal S$,
\begin{align}
 2v^\top DAv&\ge c_E E(c)+T(c)+Rw_*\|v\|_A^2-C\eps N(c),                    \tag{E23}\label{eq:E23}\\
 |g^\top c|^2&\lesssim N_{\mathcal S}(g)^2\{E(c)+T(c)\}.        \tag{E24}\label{eq:E24}
\end{align}
On $\mathcal I_s=\{i:s\le r_i<2s\}${\msrevisioncolor , let $e_i$ be the $i$th standard basis vector of $\R^m$. Applying} \eqref{eq:E21} with $p_s=e_i,\alpha_{st}=1$ gives
\[
 \sum_s w_s\max_{i\in\mathcal I_s}|v_i-V_i M_s|^2\lesssim E(c)
 \qquad(\max\varnothing=0).                                    \tag{E25}\label{eq:E25}
\]
\msstep{A21}
The integral in \eqref{eq:E4} is $\mathcal L_{2M}(MKM)$. Both diffusion and observation use the following matrix identity {for positive diagonal $T$ of size $k$, with $T_i=T_{ii}$ and $\mathcal L_T:\R^{k\times k}\to\R^{k\times k}$.}
\[
 \mathcal L_T(C)=\int_0^\infty e^{-xT}Ce^{-xT}\dd x
 =\left(\frac{C_{ij}}{T_i+T_j}\right)_{ij},\qquad
 T\mathcal L_T(C)+\mathcal L_T(C)T=C.                       \tag{E26}\label{eq:E26}
\]
On $O$ let $B$ be the direct sum {of blocks $B_s$ of size $|\mathcal I_s|$} ($s\in\mathcal H$) and a scalar matrix dominating the covariance on the remaining coordinates. Write $K_s,D_s$ for the principal submatrices on each shell and set
\[
 d_s=sw_s,\qquad B_s^{-1}=d_s\mathcal L_{D_s}(K_s^{-1}),\qquad
 D_s B_s^{-1}+B_s^{-1}D_s=d_s K_s^{-1}.                    \tag{E27}\label{eq:E27}
\]
After rescaling, $D_s/d_s$ is uniformly smooth and bounded below by a positive constant near the shell. Restrict \eqref{eq:E3} to the shell and dualize. The $K_s^{-1}$ multiplier norm of $e^{-xD_s}$ is $\lesssim e^{-cxd_s}$. Hence $B_s\succeq cK_s$. Across shells sum the $O(2^{-k/2})$ bound of \eqref{eq:ann23} and apply Cauchy--Schwarz to the remaining part, yielding $B\succeq cK_{OO}$.

Denote the row blocks of $X=G_u B^{1/2}$ {by $X_s\in\R^{|\mathcal I_s|\times|O|}$ and set} $J_s=\max_{i\in\mathcal I_s}\|\nabla u_i\|_B^2$. Since $K_{ii}\le4s$,
\[
 2\tr(X^\top D_OB^{-1}X)\ge\sum_{s\in\mathcal H}d_s\tr(X_s^\top K_s^{-1}X_s)
 \ge\tfrac14\sum_{s\in\mathcal H} w_s J_s.                    \tag{E28}\label{eq:E28}
\]
Retain the density and omit only $\Lambda_1$ from the form to obtain $\mathfrak a_0$. Since $D_s\succeq c d_s\II$,
\[
 \db(u):=2\mathfrak a_0(Dv,v)-2\Eq[v^\top DAv]
 \gtrsim\sum_{s\in\mathcal H}w_s\Eq\!\left[J_s+s\sum_{j\in\mathcal I_s}\Lambda_{jj}u_j^2\right].
 \tag{E29}\label{eq:E29}
\]
\msstep{A23}
To quantify contact at a reference point $i$, take the direction $\psi$ of \ref{a:A16} and set $H=\partial_\psi F\ge0$, $Z=\psi^\top A(Y-\mu)$, and $m=\Eq H$. Since $\partial_\psi F_1=0$, integration by parts as in \eqref{eq:weightedface} gives $\Eq\partial_\psi g=\Eq[(Z+H)g]$. Thus $\Eq Z=-m$, and by \eqref{eq:E9} under linear tilting, $Z$ is sub-Gaussian with variance proxy $\|\psi\|_A^2\lesssim_\nu1$.

Put $g=1\wedge\exp\{a((Y_i-b_i)/\sqrt s-A_*)\}$. By \eqref{eq:E19} and $\Var_qY_i\le4s$ we have $\Eq g\gtrsim e^{-Ca}$. On $g=1$, convexity and the increment condition of \ref{a:A02} give $H\ge1/A_*$. Since $\partial_\psi g=a(g-\oneb{g=1})$, for sufficiently large constant $a$,
\[
 (1+aA_*)m\ge a\Eq g-\Eq[Zg]\ge (a/2)\Eq g-\Eq(Z-a/2)_+\gtrsim_\nu1.
                                                               \tag{E30}\label{eq:E30}
\]
Next integrate by parts with $f=\min_{\psi_j>0}|u_j|$. A minimizing component supplies the weak derivative, so $A_{OO}^{-1}\preceq CB$ and \eqref{eq:E9} give $\Var_q f+\Eq|\partial_\psi f|^2\lesssim_\nu\Eq J_s$. Thus $m\Eq f\le\sqrt{m\Eq[Hf^2]}+C_\nu\sqrt{\Eq J_s}$, and since $\psi_j\Phi'_j\lesssim s\Phi''_j$,
\[
 \Eq f^2\lesssim_\nu\Eq[Hf^2+J_s]
 \lesssim_\nu\Eq\!\left[J_s+s\sum_{j\in\mathcal I_s}\Lambda_{jj}u_j^2\right]. \tag{E31}\label{eq:E31}
\]
Denote the $d+1$ minima in each shell by $f_l$. The corresponding rows of $V$ form a uniformly invertible matrix by \ref{a:A03}. Summing with \eqref{eq:E25} and \eqref{eq:E29} gives
\begin{align}
 |M_s|^2&\lesssim \max_{i\in\mathcal I_s}|v_i-V_i M_s|^2+\sum_l f_l^2,   \tag{E32}\label{eq:E32}\\
 \Eq N(c)&\lesssim\Eq E(c)+\db(u).                              \tag{E33}\label{eq:E33}
\end{align}
The constants are uniform for small $\eps$. Absorb the negative term in \eqref{eq:E23} and extend by continuity from smooth compactly supported fields to obtain
\[
 2\mathfrak a_0(Dv,v)\gtrsim\Eq[E(c)+T(c)+Rw_*\|v\|_A^2]+\db(u).             \tag{E34}\label{eq:E34}
\]

\subsection{Correlation decay and its consequences}
\msstep{A27}
For $S<\infty$ we make the weight constant on the exterior as well by setting
\[
 J=C_2 S^{-1}\II-\operatorname{diag}\{\chi(S/r_i)/(r_i+C_0R w_*)\},
 \qquad W=(D^{-1}+J)^{-1}.
\]
For $r_i\ge S/2$ we have $D_{ii}=r_i+C_0Rw_*$. Thus $W$ equals $a\asymp R b_{\mathcal H}(R)^2$ inside and $b=S/C_2$ outside. Summing \eqref{eq:E3} over shells of radius at least $S/2$ bounds the multiplier norms of the second term in $K$ and $A$ by $O(1/S)$.
Fixing $C_2$ large gives $JK+KJ\succeq K/S$ and hence $JA+AJ\succeq A/S$. Since $J$ is constant on each $\mathcal I_s$ ($s\in\mathcal H$), $J_O$ commutes with $B$ and the derivative term is also nonnegative. Put $y=Wv,\ z=D^{-1}y$. Then
\[
 \mathcal H_W(v):=\mathfrak a(Wv,v)
 \ge\mathfrak a_0(Dz,z)+\mathfrak a_0(Jy,y)
 \gtrsim\Eq\{E(Az)+T(Az)+a\|v\|_A^2+S^{-1}\|y\|_A^2\}.                    \tag{E35}\label{eq:E35}
\]
Here $W_O\Lambda_1\succeq0$, $v=z+Jy$, $a\lesssim S$, and $\|Jy\|_A\lesssim\|y\|_A/S$. If $S=\infty$ take $J=0,W=D$. Set $\mathcal H\subseteq\mathcal S$ and $n_j=N_{\mathcal S}(g_j)+\sigma_j/\sqrt S$. By $\|g_j\|_A\le\sigma_j$ (Gaussian projection) and \eqref{eq:E24},
\[
 \|g_j^\top Av\|_{2,q}+S^{-1}\|g_j^\top AWv\|_{2,q}
      \le C n_j\sqrt{\mathcal H_W(v)} .                        \tag{E36}\label{eq:E36}
\]
Here $\|\cdot\|_{2,q}$ is the root mean square under $\Pq$. The first bound remains valid with $g_j$ replaced by a field $w$ supported at radii at least $S/2$ with $\|w\|_A\le\sqrt S$, taking $n_j=1$. Indeed, only shells with $s\ge S/4$ contribute to $w^\top Az$, so apply Cauchy--Schwarz to $E(Az)$.

\msstep{A28}
For independent observations on both sides, assume $S\ge C_4R$ and $\mathcal H\subset[2C_1R,S/16)$. Apply \ref{a:A27} at $(2R,S/2)$. Denote the weight by $W_0$ and its endpoint values by $a,b$. If $S=\infty$ omit the exterior and set $1/b=0$. Using independent noises, observe \eqref{eq:E17} up to times $t_-,t_+$, respectively. Take $\chi$ as in \ref{a:A13} and let $n\ge1$ be the derivative order in \eqref{eq:E3}. {\msrevisioncolor Let $\rho_\pm$ be diagonal $m\times m$ matrices and $T_\pm=\II-t_\pm\rho_\pm$. Evaluate $P_\pm,L_\pm$ as in \ref{a:A14} at $(t_\pm,\rho_\pm)$. With $U$ now an $m\times m$ matrix, set}
\[
 \begin{gathered}
 {\msrevisioncolor (\rho_-)_{ii}=}1-\chi(2R/r_i)^{4n},\quad {\msrevisioncolor (\rho_+)_{ii}=}1-\chi(2r_i/S)^{4n},
 \\ U=\rho_+T_+^{-1},\qquad
 W=W_0T_-T_+^{-1}=W_0-at_-\rho_-+bt_+U .
 \end{gathered}
\]
In what follows take $\Pq,H_I,\mathfrak a$ after observation, adding $\Eq[v^\top(P_-+P_+)v]$ to \eqref{eq:E14}. With the interior pinned set $t_-=0$. The two supports are disjoint and avoid the selected shells satisfying \eqref{eq:E19} after observation. Thus contact shifts preserve the likelihood, and the blocks in \eqref{eq:E27} are unchanged. Let $H_0$ denote the expectation of the rightmost expression in \eqref{eq:E35} under the posterior density. For sufficiently large $\kappa$,
\[
 \begin{aligned}
 W(P_-+P_+)+(P_-+P_+)W
   &=\kappa(at_-\rho_- A\rho_-+bt_+UAU),\\
 H(v)=\mathfrak a(Wv,v)&\gtrsim H_0(v)+S\Eq\|Uv\|_A^2 .
 \end{aligned}
 \tag{E37}\label{eq:E37}
\]
On the two supports $W=aT_-,bT_+^{-1}$, respectively, so the first identity follows from \eqref{eq:E26}. Outside the selected shells $B$ is scalar, and on each region of additional penalties $W$ is constant. We may therefore omit the derivative and original penalty terms on these regions. For the cross term with $A$, equation \eqref{eq:E35} and the last bound of \eqref{eq:E36} give
\[
 |\Eq[v^\top(W-W_0)Av]|
 \lesssim\sqrt{H_0(v)}\left(t_-\sqrt{a\Eq\|\rho_-v\|_A^2}
             +t_+\sqrt{S\Eq\|Uv\|_A^2}\right),
\]
so this term can be absorbed. For $t_+\le1/2$ apply \eqref{eq:E3} to $Uv=UW_0v/b$. Hence \eqref{eq:E36} still holds for $\sqrt{H(v)}$ with $W$ on the right.

Set $\lambda_\pm=(1-t_\pm)^{-1/4}$. Substituting $\rho_- Wv=aT_-\rho_-v$ and $\rho_+v=T_+Uv$ into \eqref{eq:E17} gives
\[
 \|L_-Wv\|_{2,q}\lesssim\lambda_-\sqrt{aH(v)},\qquad
 \|L_+v\|_{2,q}\lesssim\lambda_+\sqrt{H(v)/S}.
\]
Indeed, the $A$ multiplier norm of $Te^{-xT}$ is $\lesssim(1+x)^{-3/4}e^{-x(1-t)/2}$. After rescaling, the derivative of $T$ of order $\ell$ is $O(T^{1-\ell/(4n)})$ for $\ell\le n$. Thus subtract the constant at infinity and use the chain rule and \eqref{eq:E3}.

We bound fluctuations without pinning and gradients with pinning together. For $I=\varnothing$ set $\mathcal R_I(G)=\|\Eq[G\mid\mathcal F_R]-\Eq G\|_{2,q}$, and when pinning up to radius $R$ set $\mathcal R_I(G)=J_G=\|\nabla m_G\|_{H_I^{-1}}$. Under the assumptions of \eqref{eq:Bfunc21}, if $a\theta\le1/2$ then
\[
 \mathcal R_I(G)+\oneb{I=\varnothing}\lambda_-^{-1}|\Cov_q(L_-Y,G)|
 \lesssim \sqrt R\,b_{\mathcal H}(R)D_G,\qquad
 D_G=\sqrt{\theta\Var_q G}+\delta .                            \tag{E38}\label{eq:E38}
\]
Indeed, in the first bound of \eqref{eq:Bfunc21} take the supremum over interior functions with $\Gamma_F\le1$ (over $x^\top Y_I$ when pinned). By \eqref{be:en} and $\Gamma_G\le\Var_q G+\mathcal R_I(G)^2$, for interior weight $x=a(1-t_-)$ this gives $(1-x\theta)^2\mathcal R_I(G)^2\le x(4\theta\Var_qG+\delta^2)$. Without pinning set $v=W^{-1}v_G$ and apply the second bound to $L_-\Eq[Wv]=\Cov_q(L_-Y,G)$.

For $G$ in the theorem take $\theta=(1-t_+)/b$ to cancel the direct exterior derivative. By \eqref{eq:E36} we have $\delta\lesssim d_G=\sum_j n_j\|\partial_jG\|_{2,q}$. If $G=e^\top L_+Y$ with $|e|=1$, the bound above gives $\theta=0$ and $\delta\lesssim\lambda_+/\sqrt S$.

\msstep{A29}\label{a:A29a}\label{a:C16}
To select scales after observation, first set $\mathcal H=\varnothing$ and track the conditional mean of $Y_i$ while observing the opposite region. In \eqref{eq:E38} use $G=Y_i$ ($\Var_qY_i\le2r_i$) for interior observation, and $G=e^\top L_+Y$ with interior test $Y_i$ for exterior observation. In either case $\int_0^1(1-t)^{-1/2}\dd t=2$ bounds the quadratic variation by $\lesssim r_i R/S$. The exponential martingale and Jensen's inequality give, for any event $E$ of probability $v$ on the full observation path (including recovered scores),
\[
 |\Ec[Y_i\mid E]-\Ec Y_i|\lesssim\sqrt{r_i(R/S)\log(1/v)} .    \tag{T19}\label{eq:T19}
\]
For $S<C_4R$ use \eqref{eq:E9} under exponential tilting. Starting from \eqref{eq:E18}, impose $A_1,A_2$ successively with probabilities $p_1,p_2$. Applying \eqref{eq:T19} on each shell at radii $(R,s),(2s,S)$ preserves \eqref{eq:E19} on $\mathcal T=\mathcal S\cap[C_3R\ell(p_1),S/(C_3\ell(p_2))]$.

For any $\mathcal T$ satisfying this mean condition, set $d_s=s/R$ for interior observation or pinning and $d_s=S/s$ for exterior observation. {\msrevisioncolor At time $t$ let $Z=Z_t$ be the maximum of $1$ and the $d_s$ for which a reference point's posterior mean differs from its initial mean by more than $\sqrt s$. For pinning use the mean conditional on the pinned values.} Set $\mathcal H=\{s\in\mathcal T:d_s>CZ\}$. Since \eqref{eq:T19} includes the independent noise, apply it to both tails. Dyadic summation and $b_{\mathcal T}(v)/b_{\mathcal T}(u)\lesssim(v/u)^\eta$ ($v\ge u$) give
\[
 \Pc(Z>x)\lesssim e^{-cx},\qquad
 \|b_{\mathcal H}(R)\|_{2p}\lesssim
 \begin{cases}
 b_{\mathcal T}(pR)&(d_s=s/R),\\
 p^\eta b_{\mathcal T}(R)&(d_s=S/s).
 \end{cases}                                                \tag{E39}\label{eq:E39}
\]
Also remove a bounded number of shells at both ends and allow for both interior and exterior changes in $C_*$. At each interior observation time and for pinning at radius $R$ assume $\|D_G\|_{2p}\le D_p$. Apply H\"older's inequality and \eqref{eq:E39} to \eqref{eq:E38}. For the mean, integrate \eqref{eq:T18} and apply conditional Jensen after recovery to obtain, for $p\ge2$,
\[
 p^{-1/2}\|m_G-\Ec G\|_p+\|J_G\|_p
       \lesssim\sqrt R\,b_{\mathcal T}(pR) D_p.                \tag{E40}\label{eq:E40}
\]
In the theorem conditional Jensen allows $D_p=C(\|G-\Ec G\|_{2p}/\sqrt S+\sum_j n_j\|\partial_jG\|_{2p})$. For a standardized exterior linear form \eqref{eq:E9} gives the bound $C/\sqrt S$. Since $b_{\mathcal T}\lesssim\{\ell(p_1)\ell(p_2)\}^\eta b_{\mathcal S}$, we obtain \eqref{be:joint28} (use \eqref{eq:E38} before observation for $p=2$ and Jensen's inequality for $S<C_4R$).

\msstep{A29b}
For the probability ratio in \eqref{eq:ratio27}, denote the interior and exterior events {\msrevisioncolor by $E,F$, retain $a=Q(E)$, $b=Q(F)$ and $V=\ell(a)\ell(b)$, and set} $\gamma=1/2+\eta$. Since $u=\sqrt{R/S}\,b_{\mathcal S}(R)$ is small, take $S\ge C_4R$. As exterior observation time $t$ increases, {\msrevisioncolor write $p=p_t=\PP_t(E)\in[0,1]$ for the probability given the observations through $t$}. Take the exterior $Z_t$ in \eqref{eq:E39} and set $\mathcal T_t=\mathcal S\cap[2C_1R,S/(64Z_t))$. The observation precision is supported where the exterior weight for $(R,s)$ is constant, so \eqref{eq:T19} also applies from the interior.

Under this conditional law apply \eqref{eq:E40} to $G=e^\top L_+Y$. Since $k=2+\log(1/p)$, $D_k=C\lambda_+/\sqrt S$, and $b_{\mathcal T_t}(kR)\lesssim(kZ_t)^\eta b_{\mathcal S}(R)$, H\"older's inequality ($p^{-1/k}\le\mathrm e$) and a supremum over unit $e$ give
\[
 \left(\frac{\ddo\langle p\rangle_t}{\ddo t}\right)^{1/2}
 =|\Cov_t(\one_E,L_+Y)|\lesssim
 (1-t)^{-1/4}u Z_t^\eta p\,\ell(p)^\gamma .                   \tag{E40a}\label{eq:signal82}
\]
{\msrevisioncolor Set $J_t=\log((p_t+a)/(2a))$. By bounded martingale convergence for $p_t$, the limits $p_{1-}=\lim_{t\uparrow1}p_t$ and $J_{1-}=\lim_{t\uparrow1}J_t$ exist almost surely.} Since $p\ell(p)^\gamma/(p+a)\lesssim\ell(a)^\gamma$, the logarithmic case of \eqref{eq:T18} and \eqref{eq:E39} give, for $m\ge2$,
\[
 \|J_{1-}\|_m^2\lesssim m u^2\ell(a)^{2\gamma}
 \int_0^1\frac{\|Z_t^\eta\|_m^2}{\sqrt{1-t}}\dd t
 \lesssim u^2(m\ell(a))^{2\gamma}.                            \tag{E40b}\label{eq:precision82}
\]
On $F$ apply H\"older's inequality of order $m+\ell(b)$ to obtain $\|J_{1-}\|_{m\mid F}\lesssim u(mV)^\gamma$. Expanding {\msrevisioncolor $|p_{1-}/a-1|\le2(e^{|J_{1-}|}-1)$} and using $\gamma<1$ and conditional Jensen's inequality given the exterior gives \eqref{eq:ratio27}.

\msstep{A30}
To pass to indicators and continuous observations, first impose the equalities by Gaussian regression. For \eqref{eq:ratio27} test with $\one_B T$ (exterior $|T|\le1$), approximating $\one_A,\one_B,T$ by cylinder events and a bounded cylinder function, respectively, and halving the smallness constant. On a finite net, as the weights approach indicators the reference point means converge, so increasing the constant in \eqref{eq:E19} by one suffices. Test \eqref{be:joint28} with bounded interior functions and use dominated convergence and duality. In \eqref{eq:E40} take limits using the explicit $D_p$ above. At interior points of the admissible region \eqref{eq:E13} and the marginal density converge, so Fatou's lemma applies on the left.

For mesh $\delta\le R$ and $s\ge C_1R$, the rounding error at reference points satisfies $\sqrt d\,\delta/2\le\nu_0s$. On the annulus $u\le|x|<3P$ ($u>0$), continuity and the Gaussian shift $-M|x|$ of Section~\ref{be:gauss} with large $M$ ensure that the probability of satisfying the score constraints is positive. Let finite nets containing the reference points become dense and exhaust the additional conditions by finite systems. Nonconstant linear forms have null boundaries, allowing finite-sum approximation. Include each finite collection of observations throughout and pass to the limit by the dual bounds above and density of cylinder functions. For exterior functions alone use $L^{p_*}$ approximation by smooth cylinder functions.

\msstep{A31}
For local moments on tie surfaces, impose only coordinate constraints with a bounded number of pinned points $\{0\}\cup\Pi$. In the notation of Lemma~\ref{lem:pincharges} set $0<t\le R/4$, $\omega_i=1\wedge(a_i/t)$, and $B_t=t^{-1/2}+\sum_{r_i<R}\omega_i l_i$. For $r=t$ take $\psi\asymp\omega$ from \eqref{eq:pinblock}, set it to zero at pinned points, and cut it off smoothly between $R/2,R$ to obtain $v$. By \eqref{eq:E3}, $\|v\|_A\lesssim t^{-1/2}$. If $m=m_G-c$ and $U=a+|m|$ (constants $c,a$, $a\ge0$), then \eqref{eq:E13} gives $|D_v U|\le\|v\|_A J_G$. Take the inner product of \eqref{eq:weightedface} for $q=0,F=U^p$ with $v$ and apply Cauchy--Schwarz and \eqref{eq:E40} to obtain, for $p\ge1$,
\[
 \sum_{r_i<R/2}\omega_i\lambda_i(U^p)
 \lesssim B_t(\|U\|_{2p}+\|J_G\|_2)^p
 \le B_t\big(a+|\Ec G-c|+C\sqrt{pR}\,b_{\mathcal T}(2pR)D_{2p}\big)^p .
 \tag{E41}\label{eq:facemoment}
\]
Here $x^p+px^{p-1}y\le(x+y)^p$. For \eqref{be:faceder} take $a=0,R=4s,p=1,G=\xi,c=\Ec\xi$. Indeed, $\partial_{b_i}\Ec\xi=\lambda_i(m)$ ($r_i<2s$), \eqref{eq:E18} gives $B_t\lesssim t^{-1/2}+L$, and for $\mathcal T=\mathcal S\cap[4C_1s,\tau)$ we have $D_2\lesssim N_{\mathcal S}(g)$ and $b_{\mathcal T}(8s)\lesssim b_{\mathcal S}(s)$.
\section{Poisson interpolation with local observations fixed}\label{app:B}
We keep the small-intercept observations fixed and track the mass and signed integral in \mseq{I4}. We center the likelihood score for a Gaussian exterior (\msref{a:B38}{}), integrate \mseq{I30} inward band by band and remove the centering by averaging over location in \eqref{eq:ratio29}.
\subsection{Interpolation theorem and bounds for contact events}
\msstep{B02}
We construct the score field and its likelihood score from Poisson measures and Gaussian white noise. For $d\ge2$ and $h>0$ small take $\delta=\sqrt h$, $1+\log(1/h)\le L\le2(1+\log(1/h))$, $P=L^2$, {$z\in\overline B(0,P)\subset\R^d$, and an odd measurable $g:\R\to[-1,1]$}. Fold negative relative intercepts by reversing the normal, intercept and sign. {On $D_P=\sph^{d-1}\times(0,3P]$ use} $\dd\mu=\dd\sigma(\omega)\dd t$, $u=t+\omega^\top z$, $v_x=\oneb{\omega^\top x>t}$, $b_z^0=-u$ and $b_z=-g(u)$. {Here $x\in\R^d$, $v_x:D_P\to\{0,1\}$ and $u,b_z^0,b_z:D_P\to\R$. Let $j$ index the triples of type} $l=1,2$ with proportions $(\alpha_1,\alpha_2)=(\tau,1-\tau)$, $0\le\tau\le1$, sign $D=\pm1$ and color $(c_j,\eta_j)=(1/8,0),(7/8,1)$. {Define $m_j:D_P\to[0,\infty)$ and $y_j:D_P\to\R$ by}
\[
 d_j=l\delta D,\quad m_j=\frac{\alpha_l(c_j-\eta_j d_j u)}{2l^2 h},
 \qquad y_j=\frac{\eta_j d_j b_z}{c_j-\eta_j d_j u}.
 \tag{I1}\label{eq:I1}
\]
For deterministic piecewise constant {$\lambda:(0,3P]\to[0,1]$ use independent Poisson counting measures $N_j$ on $D_P$} of intensities $(1-\lambda)m_j\dd\mu$ and {independent white noise, represented by the isonormal linear map $W:L^2(\mu)\to L^2(\Omega;\R)$.} Write {$\raw(f)=W(f)+\langle\sqrt\lambda b_z^0,f\rangle$ for $f\in L^2(\mu)$ and define $X:\R^d\to L^2(\Omega;\R)$ and $Y\in L^2(\Omega;\R)$ by}
\[
 X(x)=\sum_j d_j N_j(v_x)+\raw(\sqrt\lambda v_x),\qquad
 Y=\sum_j N_j(y_j)+W(\sqrt\lambda b_z).
 \tag{I2}\label{eq:I2}
\]
With $\E_z$ denoting expectation, $\sum_j m_j(d_j,d_j^2,y_j,d_j y_j)=(b_z^0,1,0,b_z)$ fixes the mean and covariance of $X$, $\E_zY=0$ and $\Cov_z(X(x),Y)=\langle v_x,b_z\rangle$ independently of $\lambda$. Since $|u|\le4P$, $|y_j|\lesssim\delta$ and $\sum_jm_j y_j^2\lesssim1$. Hence $\log\E_z e^{\beta Y}\lesssim\beta^2 P$ for $|\beta|\delta\le c_d$ and fixed moments on $|Y|>L^{12}$ are $O(e^{-c_d L^{15}})$.

\msstep{B03}
To separate local observations from exterior constraints, fix $r=3P\,2^{-j}\ge hL^K$ (integer $j\ge0$). Let $\mathcal A_r$ be the information generated by $(N_j,\raw)$ for $t\le r$ and by independent auxiliary randomness with a location-independent law including refinements of colors. {Take $V\in L^\infty(\mathcal A_r;\R)$ and an $\mathcal A_r$-measurable sequence of pairs $(x,d_{\rm thr}(x))\in B(0,3P)\times\R$ with $|d_{\rm thr}(x)|\le\delta L^{20}$. Use only relative observations, with no explicit dependence on $z$, and choose points dense in each shell (in each open part when cut). Let $H_I\in\{0,1\}$ indicate that $X(x)\le d_{\rm thr}(x)$ at all such points with $|x|\in I$. We also write $d$ for the thresholds when there is no risk of confusion with the dimension.} A subscript $\ge u$ denotes $[u,3P)$. Set $\EE=\int_{|z|\le P}\E_z h^{-d}\dd z$ and define
\[
 \mcol_r(V)=\EE |V| H_{\ge r},\qquad
 \sgnM_r(V)=\EE V H_{\ge r}Y.                                \tag{I3}\label{eq:I3}
\]
For $r\le L^{-C_0}$ set $c=8r$, $a=64r$, and $U=VH_{[r,c)}$. Compare two mixing proportions $\lambda=\theta_0,\theta$ agreeing up to $a$. In particular, they may be constant beyond $a$. Use shells $J_s=[s,2s)$ from $c$ (or $r$) to $3P$. Fix a rotated cubic grid of mesh $\ell\asymp h^3$ containing the origin. {Index its $N$ points in $B(0,3P)$ by $i$. For $w>0$ put $X_i=X(x_i)$ and $z_i=e^{X_i/w}$. Define $Z_I:\R^N\to[0,\infty)$ and $G_I:\R^N\to(0,1]$, suppressing their argument $(X_i)_i$, by}
\[
 Z_I=\sum_{|x_i|\in I}z_i,\quad G_I=e^{-Z_I},\quad G=G_{\ge c},\quad
 (M_\theta,J_\theta)(w)=\EE_\theta (|U|,UY)G . \tag{I4}\label{eq:I4}
\]
{For fixed $\theta$, $M_\theta,J_\theta:(0,\infty)\cup\{H\}\to\R$ include the indicator case. A superscript $H$ replaces} $G$ by $H_{\ge c}$, agreeing with \eqref{eq:I3} under the initial law.
\msstep{B04}
We center the likelihood score at each location before averaging. {Let $f:D_P\to[-1,1]$} be measurable and sample-independent. In \eqref{eq:I1}--\eqref{eq:I2} replace $b_z$ by $f$ to obtain the likelihood score $Y_f$. For the fully Gaussian field $Z(x)=W(v_x)+\langle b_z^0,v_x\rangle$ on the same grid set
\[
 \mathcal W=\{Z(x_i)\le0,\ 0<|x_i|<3P\},\quad
 p_*(z)=\PP_z(\mathcal W),\qquad j_z(f)=\E_z[W(f)\mid\mathcal W].
\]
{Here $p_*:\overline B(0,P)\to[0,1]$ and $j_z:L^2(\mu)\to\R$ is linear. This centering is independent} of $r$, the mixing proportions, and local observations. {Let $A$ denote the local observations in a measurable space $\mathsf A$, so $\mathcal A=\mathcal A_{\min(64r,3P)}=\sigma(A)$.} Allow an additive error $e^{-L^3}\Vn$ in the integral bounds below.

\begin{theorem}[Poisson local regression and comparison of mixing proportions]\label{thm:Binterpolation}
Fix sufficiently large $C_0,K$. In \eqref{eq:I3}--\eqref{eq:I4} replace $Y$ in the signed integral only by $\Psi$ as follows.
\[
 \Psi=\begin{cases}
 {\zeta(A)\{Y_f-j_z(f)\}} &\text{at fixed $z$ (use $\E_z$ for $\EE$)},\\
 Y,\ {\phi(z,A),\ \text{or }\phi(z,A)Y}&\text{after integrating over $z$}.
 \end{cases}                                                 \tag{B.11}\label{eq:B.11}
\]
{Take measurable $\zeta:\mathsf A\to[-1,1]$ and $\phi:\overline B(0,P)\times\mathsf A\to[-1,1]$, with $\phi$ odd in $z$ for fixed observations. We write $\zeta$ for $\zeta(A)$.} For $\phi$ or $\phi Y$ it suffices that $\int_{|z|\le P}\phi p_*j\,\dd z=0$ for every observation with $j=1$ or $j_z(b_z)$, respectively.
For all admissible radii and deterministic piecewise constant mixing proportions $\lambda$,
\[
                 |\sgnM_r(V)|\appr\sqrt r\,\mcol_r(V).          \tag{I5}\label{eq:I5}
\]
Suppose further that $r\le L^{-C_0}$ and $0<w\le\sqrt r\,L^{-60}$. Set $A(w)=\min(\delta,\delta^2/w)$ and $A(H)=\delta$. Writing $J_\theta(H)=J_\theta^H$ and $M_\theta(H)=M_\theta^H$ to include indicator tests (hard tests), we have
\[
 \begin{aligned}
 &\sup_{\theta:\,\theta|_{(0,a]}=\theta_0|_{(0,a]}}\!\!\left\{|J_\theta(w)-J_{\theta_0}(w)|+\sqrt r\,|M_\theta(w)-M_{\theta_0}(w)|\right\}\appr A(w) M_{\theta_0}^H .
 \end{aligned}\tag{I6}\label{eq:I6}
\]
Constants and logarithmic exponents are uniform in mixing proportions, $w,\tau,f,g$, local tests, thresholds, and grid orientation. Subscript $1$ denotes a Gaussian exterior. For $w\ge8\delta$ the mass on the right may also be $M_{\theta_0}(w)$. In \eqref{eq:I5}, when $8\delta\le w\le\sqrt r L^{-60}$, we may replace $H_{\ge r}$ on both sides by $G_{\ge r}(w)$.
\end{theorem}

For \eqref{eq:I5} alone we can relax the threshold bound to $\sqrt r\,L^{-40}$. Exterior conditions are restricted to pointwise upper bounds. We begin with the first case. In this case $\EE_\theta$ denotes expectation at fixed $z$, we assume $\Vn\le1$, and the exceptional error per step is at most $O(e^{-L^4})$.
In \eqref{eq:I4} we allow $U$ to be $V H_{[r,c)}$, $V G_{[r,c)}(w)$, or even $U=1$. All use only $t<c$, and lowering scores in bands with $t>r$ cannot decrease $|U|$.

\msstep{B05}
For simultaneous contacts on separated shells, take $8\delta\le w\le\sqrt r L^{-60}$, $q_s=w/\sqrt s$ and $W_0=wL^{30}\le W_s\le L^{-12}\sqrt s$. Write $m_s$ for the supremum over test points in $J_s$ and $A=\{m_s\le C'W_s\text{ for all }s\ge c\}$ with $C'$ large.
\begin{lemma}[Shell contact bound]\label{lem:Bcontact}
For any fixed number of shells $\mathcal J$ separated by factors of four, uniformly in the mixing proportions,
\[
 \EE_\theta |U|\one_A\prod_{s\in\mathcal J}\oneb{m_s\ge-C'W_s}
            \appr M_*\prod_{s\in\mathcal J}(W_s/\sqrt s),\qquad
 M_*=\min(M_\theta,M_\theta^H).                              \tag{I7}\label{eq:I7}
\]
With $\mathcal J=\varnothing$ the left side bounds both masses up to exponential error.
\end{lemma}
\textit{Proof.} In each shell, match the two sets to within distance $C_dh^3$. There are at most $e^{CL}$ grid points. At each point, truncate the band counts (mean $O(h^2)$) at $L^{10}$. On a net of width $2^{-k}h^3$ there are at most $e^{C(L+k)}$ parent-child edges, and Gaussian increment variances are $O(2^{-k}h^3)$. Sum $C(L^6+k)$ times the standard deviations and include the mean error $O(Ph^3)$. Except on an event of probability $O(e^{-c'L^{10}})$, the suprema differ by at most $C\delta L^{12}$. Thus outside $A$ we have $H_{\ge c}=0$ and $G\le\exp(-\exp(C'L^{30}/2))$.
\msstep{B06}\label{a:B07}
For the contact bound, take $f\ge0$ and $g=\sqrt\lambda f$. {\msrevisioncolor For the triples $j$ of \eqref{eq:I1} put $\widetilde N_j=N_j-(1-\lambda)m_j\mu$. Denote the weight after inserting $(\omega,t)\in D_P$ in $N_j$ by $B_j^+(\omega,t)$} and after shifting the noise to $W+\epsilon g$ by $B_\epsilon$. Assume $f$ is bounded and deterministic and neither insertion on its support nor this shift increases $B\ge0$. The Mecke formula and Gaussian translation give
\[
 \begin{aligned}
 \E_z\!\left[\sum_{d_{\msrevisioncolor j}>0}d_{\msrevisioncolor j}\!\int f(B-{\msrevisioncolor B_j^+})(1-\lambda)m_{\msrevisioncolor j}\dd\mu
  +\liminf_{\epsilon\downarrow0}\frac{B-B_\epsilon}{\epsilon}\right]
 &\le \E_z[B T_f],\\
 T_f&=-W(g)-\sum_{d_{\msrevisioncolor j}>0}d_{\msrevisioncolor j}\widetilde N_{\msrevisioncolor j}(f).
 \end{aligned}                                                \tag{I7a}\label{eq:contact22}
\]
Indeed Mecke's identity gives the first term exactly with compensated measure $\widetilde N_{\msrevisioncolor j}$. For bounded $B$ use $\E_z B_\epsilon=\E_z[B e^{\epsilon W(g)-\epsilon^2\|g\|^2/2}]$ and Fatou's lemma for the nonnegative difference quotients. Take starting radius $u$ (the last shell may be truncated), $W_j\ge\delta$, and $A^\pm=\{\forall j,\ m_j\le\pm C'W_j\}$. Assume $|U|\le|V|$ does not increase as scores increase at intercepts beyond $u/2$, and $V$ and the test points use only earlier observations. To remove the outermost designated contact $j$, let $B$ be $|U|\one_{A^+}$ multiplied by the indicators of the designated interior contacts and the following factor.
\[
 1\wedge\frac{(C'W_j+\delta-m_j)_+}{2C'W_j+\delta},\qquad
 f=j^{-1/2}\oneb{.55j<t<.59j}.
\]
The designated interior shells extend only to radius $j/2$ and remain unchanged. At contact choose a point $x$ within $\epsilon^2$ of the supremum. A crossing insertion raises the score by at least $\delta$, and translation raises it by $\epsilon\langle\lambda f,v_x\rangle$. Up to the upper endpoint the weight falls by the increment divided by $2C'W_j+\delta$. Beyond the endpoint $\one_{A^+}$ removes the remaining weight. Thus on the full designated event the brackets in \eqref{eq:contact22} per unit $|U|$ are bounded below, up to constants, by the lower limit of
\[
 \frac1{W_j}\int f v_x\left\{(1-\lambda)
       \sum_{d_{\msrevisioncolor j'}>0}\delta d_{\msrevisioncolor j'} m_{\msrevisioncolor j'}+\lambda\right\}\dd\mu
 \gtrsim\frac{\langle f,v_x\rangle}{W_j}\gtrsim\frac{\sqrt j}{W_j}.
\]
For positive jumps we used $\delta d_{\msrevisioncolor j'}\ge {\msrevisioncolor d_{j'}^2}/2$ and $\sum_{d_{\msrevisioncolor j'}>0}{\msrevisioncolor d_{j'}^2}m_{\msrevisioncolor j'}\gtrsim1$. {\msrevisioncolor For each finite shell set $\mathcal J$, let $H(\mathcal J)\ge0$ be the mass of $|U|\one_{A^+}$ with contact imposed in every shell of $\mathcal J$.} Truncating $T_f$ at $1\le T\le\sqrt j/\delta$ and using Bernstein's inequality and independence from $V$ gives
\[
 H(\mathcal J)\le C T\frac{W_j}{\sqrt j} H(\mathcal J\setminus\{j\})
           +C e^{-cT^2}\E_z|V|,\qquad j=\max\mathcal J.
\]
Take $u=c,T=L^7$. Apart from the tail error the sum over single contacts is $O(T\sum_j W_j/\sqrt j)=o(1)$ times $H(\varnothing)$. These events cover $A^+\setminus A^-$, and outside the exceptional net event both weights on $A^-$ are at least $1/2$, so $H(\varnothing)\lesssim M_*$. Iteration gives \eqref{eq:I7}.\Fin

For the shell comparison, denote the products over $[s,v_s)\subset I$ of the factors $0\le B_s,Q_s\le1$ by $B_I,Q_I$, respectively. For shell endpoints $D_s\ge v_s$, identity \eqref{be:first} gives
\[
 U(Q_{\ge c}-B_{\ge c})=\sum_{s\ge c} V_s B_{\ge D_s},\quad
 V_s=UQ_{[c,s)}(Q_s-B_s)B_{[v_s,D_s)} .                    \tag{I8}\label{eq:I8}
\]
Suppose $|Q_s-B_s|\le b_s$, a difference inside $A^+$ requires contact of width $W_s$, and the exterior contribution is negligible. Then by \eqref{eq:I7} the mass before regression at $D_s$ is $\appr b_sW_sM_*/\sqrt s$. For $B_s=G_{J_s}(w)$, $Q_s=H_{J_s}$ or $G_{J_s}(w')$ ($0<w'\le w$), and $D_s=\max(2s,a)$, the variable $V_s$ is local there with $\|V_s\|_\infty\le\Vn$. Below contact the product differs from one by at most $e^{CL-C'L^{30}/2}$, so the contribution is $\appr q_s M_*$ at width $W_0$.
\subsection{Projection of the small band onto the scores}
\msstep{B31}
To estimate the projection error on a narrow band, {let $P_u:L^2(\mu)\to L^2(\mu)$ be the restriction $P_u f=\oneb{t\le u}f$, extended by zero.}
\begin{lemma}[Small-band projection error]\label{lem:Bprojection}
For $0<R\le3P$ set $I_R=\overline{\mathrm{span}}\{v_x:|x|\le R\}$ and let {$\Pi_R:L^2(\mu)\to L^2(\mu)$ denote the orthogonal projection onto this closed subspace}. For $0<u<R/2$,
\[
 \begin{aligned}
 \sup_x\|(I-\Pi_R)P_u v_x\|_2
       &\le C\frac{u}{\sqrt R}\sqrt{1+\log(R/u)},\\
 \|(I-\Pi_R)P_u f\|_2&\le C\sqrt{m u/R}\|P_u f\|_2.
 \end{aligned}                                                  \tag{B.10}\label{eq:B.10}
\]
In the second bound assume $m\ge1$ and that for almost every $t$ the spherical harmonic expansion of $f(\cdot,t)$ has degree at most $m$. Both residuals are supported on $t\le R$ and have vanishing spherical harmonic components of degrees $0,1,2$ for almost every intercept.
\end{lemma}

\textit{Proof.}
We use the odd extension under $(w,t)\mapsto(-w,-t)$. {For $j=0,1,\ldots$, let $\mathsf L_j:[-1,1]\to\R$ be the degree-$j$ Legendre polynomial normalized by $\mathsf L_j(1)=1$. For $|x|\le R$, the} coefficient of $h_x$ against $\mathsf L_j(t/R)$ is proportional to $\int_0^{w^\top x}\mathsf L_j(t/R)\dd t$ and is a spherical polynomial of degree and parity $j+1$ (see \cite{ER24}). Conversely, for $0<S<R^2$ and integer $m>d+1$, integration by parts and integration over hyperplanes give
\[
 \int h_x\,(a^\top\nabla_x)^{j+1}(S-|x|^2)_+^{j+m-(d-1)/2}\dd x
 =c_{jm}(a^\top w)^{j+1}\partial_t^j(S-t^2)_+^{j+m},\quad c_{jm}\ne0 .
\]
The difference quotients in $S$ of order $m$ converge in $L^2$ to the left derivative at $R^2$ since the mixed derivative on the right is a bounded piecewise polynomial. By Rodrigues' formula and polarization, all products of such polynomials with $\mathsf L_j(t/R)$ belong to $I_R$. Thus in $I_R^\perp$ the intercept degree at angular degree $k$ is at most $k-3$.
\msstep{B32}
We sum the squared residuals over intercept degrees $j$, using the {projection $Q_j:L^2(\mu)\to L^2(\mu)$ at each intercept onto angular degrees} $>j+1$. Set $J=\lfloor R/u\rfloor$. For $|t|\le u$ use $(2j+1)\mathsf L_j(t/R)^2\lesssim1$ and Cauchy--Schwarz, and for the tail use Parseval's identity, to obtain
\[
 \|(I-\Pi_R)P_u f\|^2
 \lesssim \frac uR\sum_{j<J}\|P_u Q_j f\|^2+\|P_u Q_J f\|^2 .
\]
For degree $m$ only $j<m$ contribute, and $J<m$ implies $mu/R>1$. For integer $b\ge0$, $n=1+\lfloor b/d\rfloor$, {let $S_b:L^2(\sigma)\to L^2(\sigma)$ average over directions at each intercept} with kernel $K(\theta)=|\sum_{l<n,\ l\ge0}e^{\mathrm i l\theta}|^{2d}$ at angle $\theta$, normalized to mass one. This symmetric Markov operator contracts $L^2,L^\infty$ and has polynomial range of degree $\le b$. Before normalization, mass is $\gtrsim n^{d+1}$ on $[0,1/n]$ and the first moment is $\lesssim\int_0^\pi\theta^{d-1}\min(n,1/\theta)^{2d}\dd\theta\lesssim n^d$. At fixed angle a change in a product $Y$ of $p$ cap indicators requires some polar angle (of bounded density) within $\theta$ of a boundary. Hence
\[
 \|Y-S_bY\|_2^2\le\|Y-S_bY\|_1\lesssim_p(b+1)^{-1}.\tag{B.10a}\label{eq:cap101}
\]
For $g=Y$ times a polynomial of degree $m$ bounded by $M$ at each intercept, $Q_j$ annihilates the product with $Y$ replaced by $S_{\lfloor j/2\rfloor}Y$ for $j\ge2m$. Thus $\|P_uQ_jg\|_2^2\lesssim_p M^2u(\oneb{j<2m}+1/(j+1))$. Summing and using $mu/R>1/2$ if $J<2m$ for the tail gives squared error $\lesssim_p M^2(u^2/R)(m+1+\log(R/u))$. Take $m=0$, $M=p=1$ for $v_x$. Mixtures and degreewise contractions preserve these bounds.\Fin

\msstep{B33}
Set $v_i=v_{x_i}$ and $r_i=|x_i|$, and {let $S_i\in\R$ be the score $X(x_i)$ in \eqref{eq:I2} with all integrals restricted to $t\le a$. In both comparisons use a Gaussian exterior and replace the noise on $t\le a$ by independent white noise, retaining $S_i$. For the resulting white noise $\wt W$ put $\wt W_z(f)=\wt W(f)+\langle b_z^0,f\rangle$ for $f\in L^2(\mu)$ and $Z_i=\wt W_z(v_i)$.} For dyadic radii $R_0\le R\le T$ put $e_R=\sqrt{a/R}$ and $F=UG(X)$. Here $R_0\asymp aL^{K_1}$, $60<K_1<C_0-2$, $1/2<T\le1$, $\chi_i=0$, and $\Delta=L^{16}\sqrt a$. In \ref{a:C21} use the setting there {with $L=L_*$. Define the score vector $X^R\in\R^N$ by}
\[
 \begin{aligned}
 X_i^R&=Z_i+S_i-(1-\chi_i)\wt W_z(\Pi_RP_av_i)+\Delta e_R\oneb{R<T}
                    &&(r_i<R),\\
 X_i^R&=Z_i+\chi_i S_i+\Delta\oneb{r_i<T} &&(r_i\ge R),\\
 A_R&=UG(X^R),\qquad O_R^-=G_{\ge R}(X^R).
 \end{aligned}\tag{I35}\label{eq:I35}
\]
By \eqref{eq:B.10} the omitted direction has zero drift and norm $\appr a/\sqrt R$. Outside Bernstein and Gaussian tail events (in Appendix~\ref{app:C} use \ref{a:C05}), we have $X^R\ge X^T$ and, on shell $j$, $|X_i^R-X_i|\lesssim D_j=\Delta\min(1,\sqrt{j/R})$.

{On the $N_G$ grid coordinates entering $G$, use common independent unit-rate Poisson processes with first arrivals $E_i$ and counts $\kappa_i$ up to $z_i$. For $\kappa\in\mathbb N_0^{N_G}$ set $m=|\kappa|=\sum_i\kappa_i$ and $Z=-\log G$. The count probabilities $P_\kappa:\R^{N_G}\to[0,1]$ at fixed scores give}
\[
 G(X+wy)=\sum_\kappa P_\kappa\prod_i(1-e^{y_i})^{\kappa_i},\qquad
 P_\kappa=Gz^\kappa/\kappa!.
\]
For a set $S$ of required indices and $b\ge0$,
\[
 \sum_{\kappa:\, S\subseteq\operatorname{supp}\kappa} b^m P_\kappa
 =e^{-(1-b)Z}\prod_{i\in S}(1-e^{-bz_i}).
\]
For $|y_i|\le1/4$ the products above are bounded by $2^{-m}$, so the terms with $m>0$ sum in absolute value to at most $\sqrt G-G$. {Let $D=w\nabla$ act on the grid scores in $G$, with $U$ fixed. For $k\ge1$, $D^k$ collects $w^k\partial_{i_1}\cdots\partial_{i_k}$ over ordered tuples of grid indices, including repetitions. In $D_{\ge u}^k$ retain the tuples with $\max_{1\le j\le k}r_{i_j}\ge u$. Use the sum of absolute entries for $\|\cdot\|_1$ and set $D^0$ equal to the identity.} The majorant $(e^t-1)^m$ bounds each weight in $\|D^kG\|_1$ by $k![t^k](e^t-1)^m$. For an integral $\mathcal I$ satisfying \eqref{eq:I7} with mass $M$ and fixed $k\ge0$,
\[
 \mathcal I\|D^k(A_R-F)\|_1\appr e_R M,\qquad
 \mathcal I\|D_{\ge u}^k F\|_1\appr wM/\sqrt u\quad(k\ge1,\ u\ge c).
 \tag{I36}\label{eq:I36}
\]
Shift one shell $j$ at a time. By \ref{a:B05} the error is negligible off contact of width $C(D_j+wL^{30})$, and otherwise $O_k(1\wedge D_j/w)$ by the order $k,k+1$ bounds. By \eqref{eq:I7} it costs $\appr M D_j/\sqrt j\le M\Delta/\sqrt{R\vee j}$ up to logarithms. Summing dyadically proves the first bound. A differentiated point beyond $u$ requires contact, costing $\appr M\sum_{j\gtrsim u}w/\sqrt j\appr Mw/\sqrt u$. Similarly $\mathcal I|U|(\sqrt G-G)(X^R)\appr(w/\sqrt a+e_R)M$.
\msstep{B34}
To separate local and exterior conditions, let $R_*$ be the first radius $R$ at which all counts for $X^R$ vanish, or zero if none exists. {Fix $R$ and the scores, and write $\PP_E$ for probability over the independent arrivals alone.} For all $S\le R$, thresholds outside $R$ agree. Thus, putting $C_S=\bigcap_{r_i<R}\{E_i>\exp(X_i^S/w)\}$,
\[
 \PP_E(R_*=R)=O_R^-\,\PP_E\Big(C_R\cap\bigcap_{S<R}C_S^c\Big).
\]
The second factor is local by projection, using approximants with summable squared errors. Outside exceptional events $X^S\ge X^T$ for all $S$, so $R_*>R$ implies survival at $T$ and failure at $R$. By \eqref{eq:I36},
$\mathcal I(|U|\oneb{R_*>R})\le\mathcal I|A_T-A_R|\appr e_R M$
up to negligible error. With regression cost $\appr R^\gamma$ per unit mass, $\gamma\ge1/2$, summing the dyadic tail gives
\[
 |\mathcal I(A_T\Psi)|\appr\mathcal I(|U|R_*^\gamma)
 \appr (R_0^\gamma+\sqrt a\,T^{\gamma-1/2})M .
 \tag{I36a}\label{eq:I36a}
\]
\subsection{Grid normalization and local regression at fixed location}
\msstep{B37}
For grid averaging, let the domain $|t|\le4P$ carry white noise $W_0$ with control measure $\dd\sigma\dd t/2$. Set $Z(y)=W_0(h_y)-|y|^2/(4d)$. Folding about $t=\omega^\top z$ as in \ref{a:B02} gives relative scores $Z(z+x)-Z(z)$. {\msrevisioncolor By oddness, the real Gaussian variables $\Xi_0=W_0(-g(t))$ and $\Xi=\wt W(b_z)$} differ by independent centered noise outside $|t-\omega^\top z|\le3P$.

For a uniformly distributed grid phase, normalize the weights $e^{Z(y)/w}$ over $|y|\le4P$ for $0<w\le1$. At parameter value zero, assign unit mass to the unique maximizer. After renormalization over $|y-z|<3P$ denote the mass of $z$ by {\msrevisioncolor $q_z^{\rm loc}\in[0,1]$}. Every comparison set contains the ball of radius $P$. With $b$ the total mass outside this ball,
\[
 1-b\le N:=\sum_{|z|\le P}{\msrevisioncolor q_z^{\rm loc}}\le1,\qquad
 \E b\lesssim(P/\ell)^d(e^{-cP^3}+e^{-cP^2/w}).
\]
Indeed, for $\ell\ll P$ the score at each exterior point minus the score at the grid point nearest the origin has mean $\le-2cP^2$ and variance $O(P)$. Phase averaging gives $\ell^{-d}\int_{|z|\le P}\E_z[{\msrevisioncolor q_z^{\rm loc}\,(1,\Xi)}]\dd z=(\E N,\E[(N-1)\Xi_0])$, with second component $O(\sqrt{P\E b})$.
\msstep{B35}
Centering uses the fact that, by \eqref{eq:E9} and reflection, $p_*$ is maximal at zero, where the conditional mean location score vanishes. Jensen's inequality for the tilt and \ref{a:B37} at $w=0$ give
$p_*(z)\ge p_*(0)e^{-3P|z|^2/(2d)}\ge\ell^d e^{-3P|z|^2/(2d)}/(2|B(0,P)|)\ge e^{-CL^6}$,
so Gaussian tails give $|j_z(f)|\le CL^4$. In $O_R^-$ fix the bounds $Z_i\le b_i=w\log E_i-\Delta\oneb{r_i<T}$ for $r_i\ge R$, excluding $|\log E_i|>L^9$. Write $\E^b=\Ec$ for expectation under these bounds, $T_a=I-P_a$, $\xi=\wt W(T_af)$. For $\mathcal F_R$-measurable $|B|\le1$,
\[
 |\Ec[B(\xi-j_z(T_af))]|\appr\sqrt R\,\Ec|B|+e^{-L^7}.\tag{I37}\label{eq:I37}
\]
Restricting $T_af$ to $t\le2s$ gives $B_s(\Cov(Z,\xi))^2\le2s\oneb{2s>a}$, so $N_\varnothing^2\lesssim1+\log(3P/a)\lesssim L$. Since $\|b\|_\infty\le wL^9+\Delta=o(\sqrt R)$, \eqref{be:linreg} and H\"older give, for $m_B=\E^b|B|$, $p=L^8$,
$|\E^b[B(\xi-\E^b\xi)]|\lesssim\sqrt{pRL}\,m_B^{1-1/p}\le\sqrt{pRL}(e m_B+e^{1-p})$.
Moving $b$ to zero costs $\appr\sqrt a$ in $\E^b\xi$ by integrating \eqref{be:faceder} ($t=s$, $\mathcal S=\varnothing$) and summing over $s\ge R$. Then condition also on the origin winning within $R$, an event of probability $\ge p_*(z)$. Applying the preceding moment bound at zero to its indicator and dividing by its probability costs $\lesssim\sqrt{pRL}\,p_*(z)^{-1/p}\appr\sqrt R$ and gives $j_z(T_af)$.
\msstep{B38}\label{a:B39}\label{a:B40}
With a Gaussian exterior, condition on $\mathcal A_a$ including $\zeta$ and apply \eqref{eq:I37} to \eqref{eq:I36a} with $\gamma=1/2$. After truncation, use \eqref{eq:I36} at $T$ to return to $F$. This gives
\[
 |J_1|\appr(\sqrt{R_0}+\sqrt a)M_1\appr\sqrt r\,M_1 .
 \tag{I41}\label{eq:I41}
\]
Here $Y_f-\xi$ and $j_z(P_af)$ are $\appr\sqrt a$ by Bernstein's inequality and the lower bound on $p_*$. Starting from $D\ge a$, the contribution of a local coefficient multiplied by $G_{\ge D}$ is $\appr\sqrt D$ for a Gaussian exterior. At or above $L^{-C_0}$ use truncation.
\subsection{Replacing bands in decreasing order of intercept}
\msstep{B08}\label{a:B09}
We group the weights for the second variations by their farthest active point. Suppose $U$ is unchanged beyond $r_*/2$, $8\delta\le w\le\sqrt{r_*}$, and restrict $I=\operatorname{supp}\kappa\ne\varnothing$ to $r_i\ge r_*$. The farthest point $j\in I$ (ties in fixed order) determines the first dyadic endpoint $D\in(r_j,2r_j]$ beyond which the exterior is empty. Put $d_{ij}=|x_i-x_j|$.
\[
 \begin{aligned}
 m_{ij}&=w+\sqrt{r_i\wedge r_j\wedge d_{ij}},
 \quad B_\kappa=2^{-m}\max_{i\in I}m_{ij}/w,\\
 \sum_\kappa&\sqrt D\,B_\kappa\E |U|P_\kappa\appr wM,\qquad M=\E|U|G^{1/4}.
 \end{aligned}\tag{I12}\label{eq:I12}
\]
Group $UP_\kappa$ by $D$ while retaining $G_{\ge D}$. If the local coefficient has absolute value at most $KB_\kappa$, the total contribution is $\appr KwM/\sqrt{r_*}$, or $\appr KwM$ if regression supplies an additional factor of $\sqrt D$.

Assume $B\ge0$ is invariant on the support of $f\ge0$. {\msrevisioncolor For negative jumps use $T_f^-=-W(\sqrt\lambda f)-\sum_{d_j<0}d_j\widetilde N_j(f)$ in the analogue of \eqref{eq:contact22}, shifting the noise in direction $-\sqrt\lambda f$.} For fixed $\beta>0$,
\[
 \E B G^\beta\sum_i z_i\langle f,v_i\rangle
 \lesssim w\E B G^\beta |T_f^-|.
\]
A negative jump decreases $Z$ by $\gtrsim |d_{\msrevisioncolor j}|\sum_i z_iv_i/w$ or more. Use the Mecke formula, $e^x-1\ge x$, and Gaussian integration by parts.

Split the maximum in \eqref{eq:I12} into its constant and distance terms. For one or two designated points $S$ the sum in \ref{a:B33} at $b=1/2$ is at most $G^{1/2}\prod_{i\in S}z_i$.
Order the two points by $r_i\ge r_j$ and set $u_j=\omega^\top x_j$. Taking $B=|U|z_j$ and $f_j=\oneb{t>\max(u_j,r_*/2)}/\sqrt{w^2\vee(t-u_j)}$ preserves the score at $j$. Since $x_i^\top(x_i-x_j)\ge0$, on a spherical cap of measure bounded below we have $u_i>.6r_i$ and $u_i-u_j>.6d_{ij}$. As $d_{ij}\le2r_i$, the available intercept length there is $\gtrsim d_{ij}$ or greater. Hence
\[
 \langle f_j,v_i\rangle\gtrsim\frac{d_{ij}}{w\vee\sqrt{d_{ij}}},
 \qquad
 \sqrt{r_i}\sqrt{r_j\wedge d_{ij}}\lesssim \sqrt{r_j}\,(w+\langle f_j,v_i\rangle).
\]
The last step uses $r_i\le r_j+d_{ij}$ and $w^2\le r_j$. Since $\delta f_j\le1$ and $\|f_j\|^2\appr1$, truncate $T_{f_j}^-$ using Bernstein's inequality. With $\beta=1/2$, the two-point contribution is bounded by
\[
 \frac Cw\sum_j\sqrt{r_j}\,\E |U|z_jG^{1/2}
           \Big(wZ+\sum_i z_i\langle f_j,v_i\rangle\Big)
 \appr \E |U|G^{1/4}\sum_j\sqrt{r_j}\,z_j\appr wM .
\]
Here we used $ZG^{1/2}\lesssim G^{1/4}$. In the final one-point bound including the constant term, place an auxiliary point at the origin ($z=1$) and use $\beta=1/4$ and $\langle f_0,v_i\rangle\gtrsim\sqrt{r_i}$.
\msstep{B10}
Halving $b$ from $3P/2$ to $a$, we take $\lambda_p=\lambda+p(1-\lambda)$ for $0\le p\le1$ on $(b,2b]$, with $\lambda$ inside and one outside. Set $\dd\nu=(1-\lambda)\oneb{b<t\le2b}\dd\mu$ and $n_b=\nu(1)>0$ (omit the band for zero mass). {For real $\gamma$ near zero, let $\E^{(\gamma)}$ use $u-\gamma f$ in both the Poisson intensities $m_j^{(\gamma)}$ and the Gaussian drift in \eqref{eq:I1}--\eqref{eq:I2}, holding the functions of the raw observations fixed. With $T_\gamma=\E^{(\gamma)}BG\in\R$} and $B=|U|,U\zeta$, summing colors and differentiating the likelihood with respect to the drift in \eqref{eq:I1}--\eqref{eq:I2} give
\[
 u_\gamma=u-\gamma f,\qquad
 \sum_{j:d_j=\pm l\delta}m_j^{(\gamma)}=\frac{\alpha_l(1\mp l\delta u_\gamma)}{2l^2h},\qquad
 \partial_\gamma T_\gamma|_0=\E[BGY_f].
 \tag{W1}\label{eq:drift56}
\]
\msstep{B11}\label{a:B12}
To expand the Poisson contribution, set $D_v=v\cdot\nabla$ without rescaling, $a_l=l\delta$, and $F(t)=G(X+tv)$. The type $l$ Mecke term before multiplication by $\alpha_l$ is the central second difference divided by $2a_l^2$ minus $u_\gamma$ times the central first difference divided by $2a_l$. Its integral form is $\tfrac12\int_{-1}^1\{(1-|s|)F''(sa_l)-u_\gamma F'(sa_l)\}\dd s$. In \ref{a:B33} take $y_i=sa_lv_i/w$. The zero-count term cancels the Gaussian generator, leaving, with $v_\kappa=\prod_{i\in I}v_i$,
\[
 \begin{aligned}
 -\partial_pT_\gamma&=\sum_{\kappa\ne0}\E^{(\gamma)} B\int v_\kappa
 (q_m D_v^2-u_\gamma\tilde q_m D_v)P_\kappa\,\dd\nu ,\\
 (q_m,\tilde q_m)&=\tfrac12\sum_l\alpha_l\int_{-1}^1
 (1-|s|,1)(1-e^{sl\delta/w})^m\dd s .
 \end{aligned}\tag{I15}\label{eq:I15}
\]
By symmetry for $m=1$ and since $e^{1/4}-1<1/3$, for fixed $k\ge1$,
\[
 |q_m|+|\tilde q_m|\lesssim (h/w^2)3^{-m},\qquad
 w^k\|\nabla^k G\|_1\lesssim Ze^{-2Z/3}.
 \tag{I17}\label{eq:I17}
\]
For the marked version used in Appendix~\ref{N:sec:base}, a derivative indexed by an ordered list containing $S$ requires every index of $S$ in the count support. The majorant of \ref{a:B33} at $b=e^t-1$, $t>0$, gives
\[
 \sum_{j\ge0}\frac{(wt)^j}{j!}\sum_{|I|=j,\,S\subset I}|\partial_I G|
 \le e^{-(1-b)Z}\prod_{i\in S}(1-e^{-b z_i}).\tag{I17a}\label{ax:eq:I16}
\]
For $S=\varnothing$, subtract the constant $e^{-Z}$ on both sides. At $t=1/4$ the right side is at most $bZe^{-(1-b)Z}$ with $b<1/3$, giving the derivative bound in \eqref{eq:I17}. Since $w\partial_iP_\kappa=\kappa_iP_\kappa-(\kappa_i+1)P_{\kappa+\mathbf e_i}$, in \eqref{eq:I15} the operator $wD_v$ acts on both coefficient sequences by $q_m\mapsto m(q_m-q_{m-1})$ with $q_0=0$. Exponential decay permits termwise differentiation.
\msstep{B13}
{For Gaussian integration by parts take $X$ affine in white noise $W$ on $L^2(\nu)$. For $k\in L^2(\nu)$ put $D_k^W F=\left.\partial_t F(W+t\langle k,\cdot\rangle_\nu)\right|_{t=0}$, $\Delta_k F=W(k)F-D_k^W F$ and $c_i(k)=D^W_kX_i$.} Up to an antisymmetric part write $K_{ij}=c_i(e)c_j(e)+c_j(k_i)+R_{ij}$. Require $k_i,R_{ij}$ to vanish if an index belongs to $I$ and set $R_{ii}=0$. {Write $K:H=\sum_{ij}K_{ij}H_{ij}$. For directions fixed independently of $W$ and real $L'$ in the domains of $\Delta_e^2$ and each $\Delta_{k_i}$, with all terms integrable,}
\[
 \E[L' K:\nabla^2 P_\kappa]=\E\left[P_\kappa\Delta_e^2 L'
 -\sum_i P_{\kappa+\mathbf e_i}\Delta_{k_i}L'/w
 +\sum_{i\ne j}P_{\kappa+\mathbf e_i+\mathbf e_j}R_{ij}L'/w^2\right].
 \tag{I20}\label{eq:I20}
\]
Indeed $\Delta_k$ is adjoint to $D^W_k$. Apply this twice to $(D_e^W)^2P_\kappa$ and once to $\sum_j c_j(k_i)\partial_{ij}P_\kappa=D^W_{k_i}\partial_iP_\kappa$. For $i\notin I$ we have $w\partial_iP_\kappa=-P_{\kappa+\mathbf e_i}$, used twice for the off-diagonal remainder.

On $L^2(\nu)$ add $\sqrt p\,W(v_i)-p\langle u_\gamma,v_i\rangle_\nu$ to realize $\lambda_p$ (the orthogonal complement is independent and centered). At $\gamma=0$ take $L'=1$. After $\partial_\gamma-j_z(f)$ take $L'=Y_f-j_z(f)$ and add $f\tilde q_m D_vP_\kappa$ separately. For $p\int v_\kappa D_v^2\dd\nu$ use
\[
 e=v_\kappa/\|v_\kappa\|_\nu,\qquad k_i=\sqrt p\,(v_\kappa v_i-e\langle e,v_i\rangle_\nu),\qquad R=0
 \quad(\|v_\kappa\|_\nu>0).
\]
On $I$ we have $k_i=0$, and for farthest point $j$ we have $\|k_i\|_\nu\le\min_{\epsilon=0,1}\|v_\kappa(v_i-\epsilon)\|_\nu\lesssim m_{ij}$. For first derivatives use $\Delta_{\sqrt p\,u v_\kappa}$ or $\Delta_{\sqrt p\,f v_\kappa}$.

In \eqref{eq:I12} take $r_*=b$ and truncate at most $e^{CL(1+m)}$ directions at $L^8\sqrt{1+m}$ standard deviations. We bound the same expression with two multipliers to cover $p=0$.
For $p$, use \eqref{eq:I20} with $\Delta_e^2 L'=(W(e)^2-1)L'-2W(e)D^W_e L'$. The factor $\|k_i\|_\nu/w\lesssim m_{ij}/w$ is covered by $B_{\kappa+\mathbf e_i}$ since the farthest point is $i$ or $j$. There are at most $m+1$ preimages, and \eqref{eq:I17} retains $2^{-m}$ after polynomial losses.
For $w^2/n_b$, apply the coefficient formula of \ref{a:B11} once or twice and use $\int v_\kappa\dd\nu\le n_b$, leaving factors $w$ and $1$, respectively.
Both give $K\appr h/w^2$. In signed terms retaining $L'$ use \eqref{eq:I41} at $D\ge2b$. The others gain the same $\sqrt D$ since $|D_k^W L'|=\sqrt p\,|\langle f,k\rangle_\nu|\le\sqrt b\,\|k\|_\nu$, $\|\sqrt p\, f v_\kappa\|_\nu\le\sqrt b$ and $w\le\sqrt b$. By \eqref{eq:I7} take $M=\E^{(0)}|U|G$ in \eqref{eq:I12}, obtaining
\[
 \sqrt b\,|\partial_p T_0|+
 \left|\left[(\partial_\gamma-j_z(f))\partial_p T_\gamma\right]_{\gamma=0}\right|
 \appr\frac{hM}{w(p+w^2/n_b)} . \tag{I30}\label{eq:I30}
\]
\msstep{B16}
Comparing each admissible mixture with a Gaussian exterior costs, by integration of \eqref{eq:I30}, $\log(1+n_b/w^2)\lesssim L$ per band. Thus for $\overline M=\sup_\theta M_\theta(w)$,
$|J_\theta-J_1|+\sqrt r\,|M_\theta-M_1|\appr(h/w)\overline M$.
For $w\ge8\delta$, $h/(w\sqrt r)\le L^{-K/2}/8$, so comparison through $1$ gives $\overline M\le M_{\theta_0}(w)+o(1)\overline M$ for large $K$. Absorb and use \eqref{eq:I7} and \eqref{eq:I41} for \eqref{eq:I6} and the exponential version of \eqref{eq:I5}.
For $1\le P\le L^2$ and $a\le3P$ truncate the uncentered likelihood score without regression, which increases the bound by a factor $\appr1/\sqrt r$. Applying \eqref{eq:I8} at width $8\delta$ at both endpoints gives
\[
 \sup_\theta\{|M_\theta^H-M_{\theta_0}^H|+|J_\theta^H-J_{\theta_0}^H|\}
       \appr \sqrt{h/r}\,M_{\theta_0}^H .                     \tag{I31}\label{eq:fixedmass29}
\]
Put $P=L^2$ and $w_*=8\delta$ and apply the exponential version at radius $D_s$ to each term in \eqref{eq:I8}. Since $\sqrt{D_s}q_s\le\sqrt8 w_*$, for $w'<w_*$ or $w'=H$ we have
\[
 |J_\theta(w')-J_\theta(w_*)|+\sqrt r\,|M_\theta(w')-M_\theta(w_*)|
 \appr w_* M_\theta^H .\tag{I44}\label{eq:I44}
\]
Now \eqref{eq:fixedmass29} gives \eqref{eq:I6}. For the hard version of \eqref{eq:I5} apply the exponential version to $UG_{[c,a)}$ at radius $a$ and use \eqref{eq:I7} and \eqref{eq:I44}. For relaxed thresholds take $w_*=\sqrt rL^{-60}$ only here, so $w_*L^{30}$ covers the thresholds.
\msstep{B36}\label{a:B37a}
For the location average, apply \eqref{eq:push50} with $p=p_*$ and $\pi(\dd z)\propto p\dd z$. {Let $\chi_z,\nu_{f,z}$ be finite signed measures on $\mathsf A$. For measurable $B\subseteq\mathsf A$ define $(\chi_z(B),\nu_{f,z}(B))$ by taking expectations} of $(1,Y_f)/p$ multiplied by $VH_{\ge r}$ in \eqref{eq:I5} or by $UG$ in \eqref{eq:I6} (the difference between $\theta,\theta_0$). {Include the factor $\oneb{A\in B}$ in these expectations. Suppress the index $z$ and write $M(B)=\int\chi_z(B)\,\pi(\dd z)$, distinct from the scalar $M_\theta(w)$. Including the permitted replacements,}
\[
 M=\pi\chi,\qquad (\nu,m)=(\chi,1),\ (\nu_{b_z},j_z(b_z)),\qquad
 \partial_i\chi=\nu_{-\omega_i}-j_z(-\omega_i)\chi.
 \tag{I45}\label{eq:ratio29}
\]
Differentiate the likelihood in $L^1$ with raw observations fixed for the last identity. Test \eqref{eq:push50} against $\phi_z=\phi(z,\cdot)$ (one for $Y$ alone). Since $M=\pi\chi$, bound the two residuals $\nu-m\chi,\nabla\chi$ against arbitrary $|\zeta|\le1$ by the fixed-location result after multiplying by $h^{-d}\int p\dd z$. Centering cancels $M(\int m_z\phi_z\dd\pi)$ by hypothesis or reflection. For $Y$ alone, \ref{a:B37} gives $|\pi m|\lesssim e^{-cL^5}$. Since $\|m\|_\infty\le CL^4$, the additive error is at most $e^{-L^3}\Vn$, proving Theorem~\ref{thm:Binterpolation}.\Fin
\section{Mixed-field bounds under exterior score constraints}\label{app:C}
\msguide{To improve on the order $\sqrt a$ in \mseq{C.1} and \mseq{C.35}, we reflect the field at threshold zero before expanding the tilt. This leaves only the equatorial band in \mseq{C.23}, treated by a single insertion at short distances in \msref{a:D20}{}.}
\subsection{Two normalizations}
\msstep{C03}
For the exterior score constraints, set $l_s=1+\log(1/s)$, $P=l_s^2$, $r\asymp s$, $c=8r$, and $a=64r$. On $|x|<3P$ use the coordinates of \ref{a:B02} with the first fine box $z$ as origin and put {$\omega=w$, $\rho\in\R$, $g(t)=\sin(\rho t)$}, and $\lambda(t)=\oneb{t>a}$ (allow subdivisions of the constant color). Set $T_u=I-P_u$, $S(f)=\sum_jN_j(d_j f)$, and $Y^a=\sum_jN_j(y_j)$. {Here $S$ maps bounded measurable $f:\sph^{d-1}\times(0,3P]\to\R$ linearly into $L^2(\Omega;\R)$, which also contains $Y^a$. Supplement the noise} independently up to $a$, set $\raw(f)=W(f)+\langle b_z^0,f\rangle$, {and define $X,Z:B(0,3P)\to L^2(\Omega;\R)$ and $Y,\Xi\in L^2(\Omega;\R)$ by}
\[
 X(x)=S(v_x)+\raw(T_a v_x),\quad Y=Y^a+W(T_a b_z),\qquad
 Z(x)=\raw(v_x),\quad \Xi=W(b_z).                          \tag{C.2}\label{eq:C.2}
\]

As in \ref{a:B03}, the quantities $V,d,H_I$ use only Poisson observations up to $r$ and independent randomness. Assume $|d|\le s^4$ and set $U=VH_{[r,c)}$. Keep the countable test points fixed when changing the exterior. In applications $d$ is constant on each open part, so continuity within cells and density detect interior violations.
\msstep{C04}
To bound the absolute mass, write $\langle\cdot\rangle$ {for the linear functional integrating real-valued integrable tests over the sample}, auxiliary variables, $h^{-d}\dd z$, and the sequence measure divided by $hp_s$. Set $p_s=\sqrt{h/s}$ and assume the following bounds from \ref{a:M49}--\ref{a:M55}.
\[
 \Mabs=\langle|V|H_{\ge r}\rangle\le C l_s,\qquad
 \langle |V|(1+|B|)^k\rangle\le C_k s^{-D_1}.                 \tag{C.3}\label{eq:C.3}
\]
Impose the second bound also on the band at zero location, with $D_1$ independent of $k$. Here $B$ ranges over $B_q$ of \eqref{eq:M.52b} and the normalized counts and sums of \ref{a:M51}, centered under each law. Include angular restrictions in the parent band and use the same scale on subsets. In $Q_\rho=C(1+|\rho|)^C$ the constant $C$ may vary.
\hlbox{Use uniform probability for location and include $|V|h^{-d}|B(0,P)|$ in the sequence measure. The factor $h^{-d}$ need not be polynomial in $1/s$, so integrate errors using \eqref{eq:C.3} as well.}
\begin{proposition}[Conditional bounds at long distances]\label{pr:hyb}
Assume the local measurability and restrictions on location dependence above and \hyperref[eq:C.3]{(C.3)}. For each $0<\eta<\xi$ in \eqref{eq:C.31} there exist $s_1,\theta>0$ such that for fixed ${J_{\rm dist}}$, $L^{-{J_{\rm dist}}}\le s\le s_1$, and $|\rho|\le\min(L^3,s^{-\theta})$,
\[
            |\langle V H_{\ge r}Y\rangle|
                 \le C Q_\rho s^{1/2+\eta}. \tag{C.1}\label{eq:C.1}
\]
\end{proposition}

\msstep{C36}
For a single sequence, fix the time and the grid $qO\Z^d$ with $O$ orthogonal and $q\asymp h^3$. In \ref{a:C03} take $P=L^2$, $|\rho|\le L^3$, $r=3P\,2^{-k}\in[hL^K,L^{-J'}]$, and $|d|\le\delta L^{20}$. Assume $V$ is bounded and the test points are dense in each open part. Write $\EE_{\rm G}$ {for the integral under the mixed law \eqref{eq:C.2} against $h^{-d}\dd z$, without the sequence measure or its normalization}. With $\xi$ of \eqref{eq:C.31}, sufficiently large fixed $K,J'$, and any $N>0$,
\[
 |\EE_{\rm G}[V H_{\ge r}Y]|
 \le CL^C(\delta+a^{1/2+\xi})\,\EE_{\rm G}[|V|H_{\ge r}]
           +C_N h^N\Vn .                                      \tag{C.35}\label{eq:C.35}
\]
The constants are uniform over admissible inputs. Fix $K,J'$ before the exponent $J$ of Section~\ref{sec:sum}.

\msstep{C37}
We prove both estimates together, with truncation levels and errors depending on the distance range.
\begin{proof}
At intermediate distances take $\Vn\le1$ and $\langle\cdot\rangle=\EE_{\rm G}$. Set $M=\langle|V|H_{\ge r}\rangle$. In $\appr$ allow the following losses and additive integration errors for arbitrary $N$.
\[
\begin{array}{c|ccccc}
&L_*&q&\text{width }\epsilon&\text{loss}&\text{additive error}\\ \hline
\text{Long}&l_s&s^{K_2},\ K_2\ge20&s^4&C_\lambda s^{-\lambda}\ (\forall\lambda>0)&O_N(s^N)\\
\text{Intermediate}&L&\asymp h^3&\delta L^{30}&CL^C&O_N(h^N)
\end{array}
\]
Include $Q_\rho$ in the loss at intermediate distances. Write $O_*(u)$ for a quantity of absolute value $\appr u$. Denote the exponent in Theorem~\ref{be:regression} by $\eta_G$ and set $\beta=1/2+\eta_G$. Below we use
\[
 \xi=\frac{\eta_G}{1+2\eta_G},\qquad 0<\eta<\xi .
 \tag{C.31}\label{eq:C.31}
\]
Balancing the first zero-count contribution $\sqrt a\,T^{\eta_G}$ with the projection error $a/\sqrt T$ gives $T=a^{1-2\xi}$ since $(1-2\xi)\eta_G=\xi$. Increase $T$ to control the tilt in \ref{a:C28}, rounding $T,R_0$ to shell endpoints.
\[
T=L_*^{100}a^{1-2\xi},\qquad
 (R_0,w_0)=
 \begin{cases}
(as^{-\lambda_1},a^{1/2+\xi}) &\text{long distances},\\
(aL^{K_1},\max\{\delta L^{450},a^{1/2+\xi}\}) &\text{intermediate distances}.
 \end{cases}
\tag{C.35b}\label{eq:C.35b}
\]
Choose $0<\lambda_1<(\eta_G-\xi)/\beta$ arbitrarily small and $K_1$ large. Then take $s_1$ small and $K,J'$ large to ensure $q\ll a\ll R_0\ll T$ and $T\le L_*^{-2C_0}$.

\msstep{C05}
At long distances, \eqref{eq:C.3} shows that discarding $|B|>s^{-\lambda}$ costs at most $C_ks^{k\lambda-D_1}$. Choose $k$ after the other parameters to accommodate polynomially many tests and fixed-degree products. At intermediate distances for $|f|\le1$, Bernstein's inequality bounds the deviation of $S(f)$ by $O_*(\|P_af\|+\delta)$. Truncate Gaussian deviations at $L_*^{10}$ standard deviations. Hence $|Y^a|\appr\sqrt a$ and $|Y|+|\Xi|\appr1$.
Round as in \ref{a:B05}, using $B_q$ and $h\ll q$ at long distances. Projection cannot increase Gaussian increment variances. Round inward allowing mean error $CPq$ and merge a thin final shell. Integrate over exceptional events and use location suprema only for relative tests.
\subsection{Comparison with the scores inside a ball fixed}
\msstep{C06}
For regression under the exterior constraints, denote integration {over the Gaussian field alone at each $z$, followed by integration against $\gamma_0\dd z$ on $|z|\le P$,} by $[\,\cdot\,]$. Suppose $|\log\gamma_0|+|\log q|\le CL_*$. {On the $N$ grid points from $q\le R'\le1$ outward, take thresholds $\mathbf d=(d_i)_{i=1}^N\in\R^N$. Let $O_{\mathbf d}:\R^N\to[0,1]$ be} the weight for hard constraints with upper bounds $|d_i|\le4\sqrt j$ on shells $J_j=[j,2j)$ or for \eqref{eq:soft26} ($wL_*^{10}\le\sqrt{R'}$). {Let $O=O_{\mathbf d}$ and take $O':\R^N\to[0,1]$} equal to $O$ or to the product from $R\ge R'$ outward. For $|B|\le e^{CL_*}$ depending only on scores up to radius $R$, and $\Psi=\Xi+c(z)$ {with $c:\overline B(0,P)\to\R$ satisfying $|c(z)|\appr Q_\rho$},
\[
 |[BO'(\Psi-\bar\Psi)]|\appr Q_\rho R^\beta [|B|O'],\qquad
 \bar\Psi=[O\Psi]/[O].
 \tag{C.9}\label{eq:C.9}
\]
For $A=O,O'$ write $p=\E_z A$, {$m_G(z)=\E_z(AG)/p$ and $m=m_\Psi$. For scalar $G$ the weighted conditional mean $m_G:\overline B(0,P)\to\R$ is taken at fixed location. For vectors use it componentwise}. By \eqref{eq:E9}, $\pi(\dd z)\propto p\dd z$ is log-concave. The kernel argument of \ref{a:B36} applies at fixed thresholds. {\msrevisioncolor In expectations at $z$, let $D$ differentiate in $z$ through the score weight $A$ alone, holding $\Xi$, $c$ and the thresholds fixed. For} $\chi=D\log p,\ \nu=D(pm)/p$ we have $D(m\pi)=(\nu-m\pi(\chi))\pi$, $\nu-m\chi=Dm_\Xi$ and $\nabla\chi=Dm_\zeta$, ${\msrevisioncolor \zeta=(W(-\omega_i))_{i=1}^d}$. Since
$\Cov(Z(x),\Xi)=-\frac12\int\!\int_0^{\omega^\top x}\sin\{\rho(t+\omega^\top z)\}\dd t\,\dd\sigma$
is smooth, integration by parts and \eqref{eq:E18} give ${\msrevisioncolor b=\|m\|_\infty\appr Q_\rho}$.

{\msrevisioncolor For $A=O'$ now let $\chi=\chi_z$ be the law of the local score vector up to $R$ under $O'/p$ and $\nu=\nu_z$ the finite signed measure on the same space obtained by weighting by $\Psi$ before projection.} Writing $m_{G,R}$ for the corresponding conditional mean, the residuals in \eqref{eq:push50} are $(m_{G,R}-m_G)\chi$ for $G=\Xi,\zeta$. {\msrevisioncolor Let $K$ be the $L^k(\pi(\dd z)\chi_z)$ norm of the residual density $g$ following \eqref{eq:push50}, with ball radius $P$. By \eqref{be:reg} at all scales} (round the simplex), $K\appr Q_\rho R^\beta$ at $k=L_*^6$ (use \eqref{eq:E9} for $R>1$). Factor $O=O'H$ and apply the centering following \eqref{eq:push50} to $B^\circ=B-H[BO']/[O]$. Then $[B^\circ O'\Psi]=[BO'(\Psi-\bar\Psi)]$. By \ref{a:B35} near the origin and \eqref{eq:E18}, $M(H)\ge [O]/[1]\ge e^{-CL_*^2}$ (lower the soft thresholds by $wL_*^{10}$), so the tail $2^{1-k}K$ remains negligible after centering.
\msstep{C11}
In $\langle\cdot\rangle$ {now replace the Poisson law on $t\le a$ at every $z$ by its law at zero, keeping the integration weights fixed}, retaining the original law for $M$. Sign summation in \eqref{eq:I1} cancels total intensity changes. {\msrevisioncolor Only residual colors contribute to the ratio. For each such observation $i$ let $w_i\in\sph^{d-1}$ be its normal and $\Delta_i=l_i\delta D_i$ its jump. With $b_i=\Delta_iw_i/(7/8-\Delta_i t_i)\in\R^d$ and $B\in\R^d$ now a vector,}
\[
 D_z=\prod_{i\in{\rm res}}(1-z^\top b_i)=1+z^\top B+O_*(a),\qquad
 B=-\sum_{i\in{\rm res}} b_i,\quad |B|\appr\sqrt a .\tag{C.10}\label{eq:C.10}
\]
Indeed \ref{a:C05} bounds the linear term under either law and $|\log D_z-z^\top B|\lesssim P^2\sum_i {\msrevisioncolor \Delta_i^2}\appr a$.
\msstep{C15}\label{a:C17}
To bound the second derivative of the tilted mean, we average over intercepts. Take the absolute thresholds to be at most $2\sqrt j$ {and define the real-valued function $\mathcal J(K)=[Oe^{W(K)}\Xi]/[Oe^{W(K)}]$ on a neighborhood of zero in $L^2(\mu;\R)$. Its Hessian is a real bilinear form on this space. We use directions $d,k,v$ in the same space and complexify their scalar coefficients for analytic continuation.} If $k=P_R k$, $\|k\|\le1$, $K=tk$, and $|t|\le L_*^{-12}$, then
\[
 \big|[BO'e^{W(K)}(\Xi-\mathcal J(K))]\big|\appr Q_\rho R^\beta[|B|O'],
 \qquad |D^2\mathcal J(K)[k,k]|\appr Q_\rho R^\beta .
 \tag{C.35j}\label{eq:C.35j}
\]
For real $\|K\|\le2L_*^{-6}$ set {$\mathbf t=(\langle K,v_i\rangle)_{i=1}^N$} and $c(z)=\langle K,b_z\rangle$. Gaussian translation gives
\[
 \mathcal J(K)=\frac{[{O_{\mathbf d-\mathbf t}(\Xi+c(z))}]}{[{O_{\mathbf d-\mathbf t}}]},\qquad
 |t_i|\le \|K\|\sqrt{r_i}.
\]
The same shift preserves locality of $B$, so \eqref{eq:C.9} applies. In each unit direction the estimate for real radius $L_*^{-6}$ extends to complex radius $L_*^{-10}$ and, by Cauchy's formula, to fixed-order derivatives. Indeed, truncating the Gaussian coordinate at $L_*^4$ makes the denominator comparable to $[O]$. In each half-disk the arc has harmonic measure $O(L_*^{-4})$. Retain $e^{-cL_*^3}$ and apply the maximum principle to the logarithm of the absolute value.

For $R\le s\le1$, let $d=P_sd$ integrate to zero in the intercept for each normal. {\msrevisioncolor With $\Gamma,\Gamma_0$ as in \ref{a:D12} for the shifted weights, \eqref{eq:D.41} gives}
$|D_d\mathcal J(K)|=|\langle d,P_s(\Gamma-\Gamma_0)\rangle|\appr Q_\rho s^\beta\|d\|$.
Cauchy's formula in direction $v$ for real $\|K\|\le L_*^{-7}$ and the same extension to $|t|\le L_*^{-12}$ yield $|\mathcal H[d,v]|\appr Q_\rho s^\beta\|d\|\|v\|$, $\mathcal H=D^2\mathcal J(K)$.

Replace $k$ by $k_s(\omega,u)=s^{-1}\oneb{u\le s}\int_0^R k(\omega,y)\dd y$ first at $s=R$, then doubling to $1$. Consecutive directions $u,v$ at scales $s,s'\le2s$ have norms $\le\sqrt{R/s}$ and intercept integrals agree. Thus each change $|\mathcal H[u-v,u+v]|$ costs $\appr Q_\rho R s^{\beta-1}$. Summing dyadically gives $\appr Q_\rho R^\beta$ since $\beta<1$. Truncation alone gives $O_*(R)$ for $k_1$ and suffices also when $R>1$.
\subsection{Contact and Gaussian comparison}
\msstep{C18}
To control the mass near a threshold, apply the single-contact recursion of \ref{a:B06} with $u=c$, $W_j\ge8\epsilon$. Take $(W_j/\sqrt j,T_{\rm cut})$ bounded by $(s^{2\lambda},s^{-\lambda})$ at long distances ($\delta=o(s^4)$) or $(L^{-12},L^7)$ at intermediate distances, with equality for the truncation level $T_{\rm cut}$. The score constraints hold on $A^-$, and \eqref{eq:C.3} controls exceptional events. The sum of single contacts costs at most $CT_{\rm cut}\sum_j W_j/\sqrt j=o(1)$ times the mass on $A^+$ since there are $O(L_*)$ shells. Absorbing and reapplying the recursion gives
\[
 \left\langle |U|\one_{A^+}\left(1+\frac{\sqrt j}{W_j}\oneb{m_j\ge-C'W_j}\right)\right\rangle
 \appr M . \tag{C.35c}\label{eq:C.35c}
\]
\msstep{C20}\label{a:C22}
{For $f\in L^2(\mu)$ write $A(f)=W(P_af)+\langle b_z^0,P_af\rangle$ for the auxiliary Gaussian integral. Let $F_u\in\R$ and $l=(l_i)_{i=1}^N\in\R^N$, with $|F_u|\le e^{CL_*}$ and $\|l\|_\infty=O_*(\sqrt a)$,} depend on relative observations up to a shell endpoint $u\ge a$. For the Gaussian comparison, take $B=H$ or the smoothed weight $G(X+l)$ of width $w_0$. {Let $\phi$ map these observations and $z$ measurably into $[-1,1]$, with odd dependence on $z$ for fixed observations.} Then for $K'=\Xi,\phi,\phi\Xi$,
\[
 |\langle VF_u B_{\ge u}K'\rangle|\appr Q_\rho\sqrt u\,\langle|VF_u|B_{\ge u}\rangle .
 \tag{C.35a}\label{eq:C.35a}
\]
Set $u'=u\vee R_0$ and take $h'=s$ or $h$. Include $B_{[u,u')}$ in the test and apply \eqref{eq:I5} to $Z$. The upper bounds are $Z-X=A-S$ plus $d$ or $w_0\log E_i-l_i$. By \ref{a:C05} (loss less than $\lambda_1/4$), \eqref{eq:C.3}, and $\sqrt{u'}\appr\sqrt u$ truncate at $\sqrt{u'}L_*^{-40}/2$ and impose twice this bound off the grid of $G$. With no shift set $F^0=UB_{\ge c}$. Then
\[
 \langle D_z F^0Y\rangle=\langle F^0\Xi\rangle+O_*(Q_\rho aM).
 \tag{C.19}\label{eq:C.19}
\]
At fixed location $W(P_ab_z)$ is centered and independent of $F^0$. For $t_i\le a$, expanding \eqref{eq:I1} by \ref{a:C05} gives
$Y^a=B_2(z)+O_*(Q_\rho a)$ with $B_2(z)=-\tfrac87\sum_{\rm res}d_i\sin(\rho w_i^\top z)$.
Thus by \eqref{eq:C.10} only $\langle F^0(z^\top B\,\Xi+B_2)\rangle$ remains at first order. Truncate both odd coefficients symmetrically at $O_*(\sqrt a)$, then gain another $\sqrt a$ from \eqref{eq:C.35a} at $u=a$ with mass bounded by \eqref{eq:C.35c}.
\subsection{Threshold shifts and reflection}
\msstep{C25}
To center the exterior contribution, compare the two weights at width $w=w_0\ge a^{1/2+\xi}$ and set $F=UG(X)$. For $B=H$ use \eqref{eq:I8} at $D_j=\max(a,2j)\le8j$. By \eqref{eq:C.35c} and \eqref{eq:C.35a}, shell $j$ costs $\appr Q_\rho M(w/\sqrt j)\sqrt{D_j}$, so $|\langle(F^0-F)\Xi\rangle|\appr Q_\rho wM$. The difference vanishes for $B=G$. Set $\chi_i=(2r_i/T-1)_+\wedge1$ and
\[
 s_i=\chi_i S(v_i),\quad l_i=\chi_i A(v_i),\qquad
 X_i+l_i=Z_i+s_i+(1-\chi_i)(S-A)(v_i).
 \tag{C.35f}\label{eq:C.35f}
\]
Outside the exceptions of \ref{a:C05} fix $S$. Remove truncation in the original integral {\msrevisioncolor and the first-order term. For $s=(s_i)\in\R^N$ define $J:[0,1]\to\R$ using $j$ from \ref{a:D12} with $c=0$ and the exterior weight from $R_0$ onward.}
\[
 O_R(u)=G_{\ge R}(Z+us),\quad O=O_{R_0}(u),\quad
 \mathcal Z_u=[O],\quad J(u)=j(-us),\quad 0\le u\le1.
 \tag{C.35i}\label{eq:C.35i}
\]
Write $J_K(u)=\mathcal J(K)$ for this weight. By \eqref{eq:D.43}, $|J(0)|\appr Q_\rho R_0^\beta$. For the real tilt of \ref{a:C15} put $b_i(K,u)=-\partial_{d_i}J_K(u)$, $\kappa_i(u)=\partial_{d_i}\log\mathcal Z_u$. Only $r_i>T/2$ enters. Summing \eqref{eq:D.39} over $j\ge T/2$ with $|s_i|\appr\sqrt a$ gives
$|\partial_u J_K|=|\sum_i b_i(K,u)s_i|\appr Q_\rho\sqrt a$ and
$|(\log\mathcal Z_u)'|=|\sum_i\kappa_i(u)s_i|\appr\sqrt{a/T}$.
\msstep{C26}\label{a:C27}
For the second variation of the first weight, fix the Poisson band and Gaussian observations up to intercept $a$. For the second, fix only the Poisson band. Since $a<T/8$, the following directions can be held fixed during integration by parts on the Gaussian band $T/8<t<T/4$. Average over the fixed observations afterward. {\msrevisioncolor Index these cases by $\iota=1,2$. Take $(P_0,H,L')$ to be $(G(X+ul),l,\Xi)$ or $(O,s,\Xi-J(u))$, respectively, with real weight $P_0$ and direction $H\in\R^N$.} To $HH^\top$ apply \eqref{eq:I20} with $e=0$, $\psi=T^{-1/2}\oneb{T/8<t<T/4}$, $c_i=c_i(\psi)$, and $k_i=\psi H_i^2/c_i$ ($0/0=0$). Put $b_T=a/\sqrt T+(h/w){\msrevisioncolor \oneb{\iota=2}}$. Then
\[
 \|k_i\|\appr b_T,\qquad
 -2R_{ij}=c_ic_j(H_i/c_i-H_j/c_j)^2\appr b_T m_{ij}.
\]
Indeed $c_i\asymp\sqrt T$ above $T/2$ and $\sqrt T\chi_i/c_i$ is $C/T$-Lipschitz. The remainder vanishes if either radius is below $T/8$. Otherwise write $H_i=\chi_i B_i'$ with $B_i'=A(v_i)$ or $S(v_i)$. By \ref{a:C05} and \ref{a:M51},
\[
 |R_{ij}|\lesssim |B_i'-B_j'|^2+\max_{k=i,j}|B_k'|^2\min(1,d_{ij}/T)^2
 \appr a\min(1,d_{ij}/T)+h{\msrevisioncolor \oneb{\iota=2}}\lesssim b_T m_{ij}.
\]
Let $\mathcal I$ denote integration weighted by $U$ or bracket integration, with masses $M_0=M,\mathcal Z_u$ by \eqref{eq:C.35c}, \eqref{eq:E18}, respectively. Use \eqref{eq:I20} with $\kappa=0$. In the one-point terms $\Delta_{k_i}L'=W(k_i)L'-D^W_{k_i}\Xi$, with $W(\psi)$ local and its drift independent of location by \ref{a:B31}. All terms retaining $L'$ gain $\sqrt D$ by \eqref{eq:C.35a} or \eqref{eq:C.9}, and $|D^W_\psi\Xi|\lesssim\sqrt T\lesssim\sqrt D$. Since $m_{ii}=w$, the bounds above and \eqref{eq:I12} at $T/8$ give
\[
 |\mathcal I(L'\partial_u^2P_0)|
 \appr Q_\rho\,\frac{b_T}w
 \sum_{1\le|\kappa|\le2}\sqrt D\,B_\kappa\mathcal I_{\rm abs}(P_\kappa)
 \appr Q_\rho b_T M_0 .
\]
Here $r_i\ge T/8$ on the count support and $\mathcal I_{\rm abs}$ uses $|U|$. The normalization correction and initial derivative are
\[
 \begin{aligned}
 J''&=\mathcal Z_u^{-1}[(\Xi-J)\partial_u^2 O]-2J'(\log\mathcal Z_u)',\\
 \left.\partial_u\langle UG(X+ul)\Xi\rangle\right|_{u=0}
 &=\left\langle U\sum_i\chi_i\partial_i G(X)
 \big\{(\E_z A(v_i))W(T_a b_z)+\langle P_a v_i,b_z\rangle\big\}\right\rangle .
 \end{aligned}
\]
The product correction is $O_*(Q_\rho a/\sqrt T)$ by \ref{a:C25}. In the second identity we averaged at fixed location over $A$ independent of $(X,U)$. The expression in braces is $O_*(a)$, and the gradient integral is $O_*(M/\sqrt T)$ by \eqref{eq:I36}. Integrating the second derivative against $1-u$ gives
\[
 |\langle U\{G(X+l)-G(X)\}\Xi\rangle|\appr Q_\rho aM/\sqrt T,\quad
 |J(1)-J(0)-J'(0)|\appr Q_\rho(a/\sqrt T+h/w).
 \tag{C.26}\label{eq:C.26}
\]
\msstep{C21}\label{a:C29}
For the term with no arrivals, use \eqref{eq:I35} with $S_i=S(v_i)$ and $\Delta=L_*^{16}\sqrt a$ (at long distances $s^{-\lambda}\sqrt a$, $0<\lambda<\lambda_1/4$). By \ref{a:C05} and \eqref{eq:C.35c} we may apply \eqref{eq:I36}. Denote the Gaussian mean under $O_{R_0}^-$ by $J^-$. Apply \eqref{eq:I36a} with $\gamma=\beta$ using \eqref{eq:C.9} for $O_R^-,O_{R_0}^-$. By \eqref{eq:D.39}, restoring the thresholds gives $|J^--J(1)|\appr Q_\rho\Delta\sum_{R_0\le j<T}j^{\eta_G}\lesssim Q_\rho\Delta T^{\eta_G}$. Since $\beta-1/2=\eta_G$,
\[
 |\langle A_T(\Xi-J(1))\rangle|\appr Q_\rho M(R_0^\beta+\Delta T^{\eta_G})
 \appr Q_\rho M a^{1/2+\xi}.
\]
\msstep{C28}
Before tilting, apply \eqref{eq:D.41} with $d=0$, $u=T$ and $F_i=\chi_i$. We invoke symmetry only at $K=0$ and $u=0$ in $J_K(u)$. Indeed $O_{R_0}(0)=G_{\ge R_0}(Z)$ has zero thresholds, so simultaneous reflection of position and normals preserves the weight and pairs $x_i$ with $-x_i$. Thus $\bar b(\cdot,0)=0$ by oddness in position and $b_{-i}=b_i$. {\msrevisioncolor Since the angular indicators of \ref{a:D12} satisfy $E_i^{\rm ang}+E_{-i}^{\rm ang}=1$} almost everywhere,
\[
 \Gamma_0=\tfrac12\sum_i b_i\chi_i=O_*(Q_\rho T^{\eta_G}),\qquad
 \|P_T\Gamma\|\le\|P_T(\Gamma-\Gamma_0)\|+\|P_T\Gamma_0\|\appr Q_\rho T^\beta.
\]
For the tilt in \eqref{eq:C.35j} with $R=T$, Taylor expansion at $K=0$ now gives $|J_K(0)-J(0)|\appr Q_\rho T^\beta$ since the gradient is $\Gamma$ and the Hessian satisfies \eqref{eq:C.35j}. The same bound holds at $u=1$, since complexifying \ref{a:C25} as in \ref{a:C15} gives $|\partial_u J_K|+|J'|\appr Q_\rho\sqrt a$ and $\sqrt a\lesssim T^\beta$. Centering at $J_K(1)$ in \eqref{eq:C.35j} and truncating the tilt as in \ref{a:C15} {therefore give, for the complex-valued function $\Phi_B$ on the corresponding ball in $P_T L^2(\mu;\mathbb C)$,}
\[
 \Phi_B(K):=[BO_T(1)e^{W(K)}(\Xi-J(1))],\quad |\Phi_B(K)|
 \appr Q_\rho T^\beta[|B|O_T(1)] .
\]

Put $h_i=-(1-\chi_i)(I-\Pi_T)P_av_i/w$. By \eqref{eq:B.10}, $X_i+l_i=X_i^T+wW(h_i)$ with $\|h_i\|\le p:=C L_*^{1/2}a/(w\sqrt T)\le L_*^{-48}$. In the expansion of \ref{a:B33} the term $B=UP_\kappa(X^T_{<T})$ contributes $\big(\prod_i(1-\tau_{th_i})^{\kappa_i}\Phi_B\big)(0)$ at $t=1$, {where $(\tau_h\Phi_B)(K)=\Phi_B(K+h)$ whenever both arguments lie in this ball}. For $1\le m=|\kappa|\le L_*$ this function vanishes to order at least $m$ at zero. On $|t|=(pL_*^{14})^{-1}$ all arguments lie in the tilt disk. Retain the $e^{-cL_*^3}$ error of \ref{a:C15} through the sum over $e^{O(L_*^2)}$ terms. Cauchy's estimate thus bounds the term by
$O_*(Q_\rho T^\beta[|B|O_T(1)](2pL_*^{14})^m)$.
Since $(2pL_*^{14})^m\le4pL_*^{14}2^{-m}$ and $e_T=\sqrt{a/T}\le w/\sqrt a$, the $\sqrt G-G$ bound following \eqref{eq:I36} gives a total cost
$\appr Q_\rho T^\beta p(w/\sqrt a+e_T)M\appr Q_\rho\sqrt a\,T^{\eta_G}M$.
When $\max_i|W(h_i)|\le L_*^{-20}$, products with $m>L_*$ are $o(a^N)2^{-m}$ for each fixed $N$. On the exceptional set apply Gaussian tails to the original weight and Cauchy--Schwarz to the $e^{O(L_*^2)}$ retained exponentials.

\msstep{C32}\label{a:C33}
Use \ref{a:C21} for $m=0$. Returning from $UG(X+l)$ to $F$ costs $O_*(Q_\rho aM/\sqrt T)$ by \eqref{eq:C.26} and the shell shifts of \eqref{eq:I36} since $|J(1)|\appr Q_\rho\sqrt a$. To isolate the equatorial contribution, write $B_i={\msrevisioncolor E_i^{\rm ang}-v_i}$. Then
$J'(0)=\sum_i b_i\chi_i S(v_i)=S(\Gamma_0)-\sum_i b_i\chi_i S(B_i)$.
By \ref{a:C05}, $|S(\Gamma_0)|\appr Q_\rho\sqrt a\,T^{\eta_G}$. Thus \eqref{eq:D.43} and \eqref{eq:C.26} give
\[
 \left|\left\langle F\left(\Xi+\sum_i b_i\chi_i S(B_i)\right)\right\rangle\right|
 \appr Q_\rho(a^{1/2+\xi}+h/w)M . \tag{C.23}\label{eq:C.23}
\]
By \eqref{eq:C.19}, \ref{a:C25}, \eqref{eq:C.23} and \eqref{eq:D.39},
\[
 |\langle D_z F^0Y\rangle|\appr Q_\rho\left\{
 (a^{1/2+\xi}+h/w+w\oneb{B=H})M+
 \sup_{|x_i|\ge T/2}\langle |F S(B_i)|\rangle\right\}.
 \tag{C.32}\label{eq:C.32}
\]
For $r_i\ge T/2$, $\|P_aB_i\|^2=\int_0^a\sigma\{0<\omega^\top x_i\le t\}\dd t\lesssim a^2/T$ by the equatorial width $O(t/r_i)$. Thus \ref{a:C05} gives $|S(B_i)|\appr a/\sqrt T+\delta$.
At long distances, for every fixed $k$ we have $\delta\ll s^k$. Take $\lambda_1$ and the losses small and absorb them along with $M\le Cl_s$ into $s^{\xi-\eta}$ to obtain \eqref{eq:C.1}. For \eqref{eq:C.35}, after fixing the logarithmic degrees and $C_0,K_1$, choose $K/2-450,J'\xi,J'/4-2C_0$ large and restore $\Vn$ without dividing by $M$.
\end{proof}

\section{Restoring short-range score constraints and comparing two centers}\label{app:D}
\subsection{Short-distance bounds and localization}
\msstep{D03}
To bound the sum over short distances, write $C_s(\rho)$ for the band integrals in \ref{a:R16}--\ref{a:R19}, with the same ranking direction $\Theta$ throughout. We prove, for some $\omega_0,\gamma>0$ depending only on $d$,
\[
 \sup_{|\rho|\le L^3}\sum_{s<h^{1-\omega_0}} |C_s(\rho)|
                      \le C h^{3/2+\gamma}.                   \tag{N1}\label{eq:N1}
\]
To prove \eqref{eq:N1}, we bound $\sum_s\epsilon_s C_s$ for arbitrary coefficients $\epsilon_s\in[-1,1]$. Set $P=L^2,c=8r,a=64r$ and fold the intercepts about the first center, where $|z|\le P$. For each sequence, take $V,d,H_I,U=VH_{[r,c)}$, the dense set of test points, and the mixed and Gaussian fields as in \ref{a:C03} and \eqref{eq:C.2}, replacing the threshold bound $s^4$ by $\delta L^{20}$.
\msstep{D04}
To count configurations at both short and intermediate distances, take any family $\mathcal B$ from \ref{a:R04}, \ref{a:R16}--\ref{a:R19} with $s\le b$, $h\le b\le1$. Put $\EE=h^{-d}\int_{|z|\le P}\E_z\dd z$. {Let $\EE_{\rm P}$ denote this integral under \eqref{eq:I2} with $\lambda=0$. For integrable sequence functions $F$ write $\int_{\mathcal B,\tau}F$} for summation over relative box indices and branches and integration over cuts and auxiliary {variables. Include time by setting $\int_{\mathcal B}F=\int_0^1(\int_{\mathcal B,\tau}F)\dd\tau$ and write $\int_s$ for one band}. Absorb signs and $\epsilon_s$ in $V$.

For mean count $\lambda<1$ expand directly, otherwise truncate at $L^{10}(1+\lambda)$ and truncate crossings of the first box (mean $O(1)$) at $L^{10}$, bounding ratios by $2L^{10}$. Dropping selection for fixed sequences, Poisson tails $O(e^{-cL^{10}})$ and bounded ratio moments by factorial moments give error $\Oinf$ by H\"older even with polynomial position weights. Since $2\Omega s\le4b$, at most five further marks have $O((b/h)^d)$ choices each. With intercept length $O(b)$, $O(L^C)$ classes and probability kernels for insertion this gives $\sup_\tau\int_{\mathcal B,\tau}\Vn\appr b(b/h)^{5d}$.
\msstep{D05}
Since the distances to predecessor marks sum to $O(b)$ and insertions lie in the projection gap or near its endpoints, the marks, initial groups and relative intercepts of the insertion bands all lie within $r_m/10$, where $r_m=C_db$. Comparisons at distance $r_m$ or greater follow the discrepancy, so they use only the normals $u_i$ of the cuts, artificial hyperplanes, and projection ranking (a fixed number, counting $\Theta$ once).
{For $x\ne0$ put $\wh x=x/|x|$. Let $f_\nu:\sph^{d-1}\to\{0,1\}$ indicate the open sign regions of $(u_i^\top x)_i$, with $f_\nu=0$ on their boundaries. Define $k_A:\sph^{d-1}\to\Z$ by the sum below.} Since the displacement within a box is $O_d(h)$,
\[
 \min_i|u_i^\top x|>Cr_m
 \quad\Longrightarrow\quad d(x)=\delta k_A(\wh x),\qquad
 k_A=\sum_\nu k_\nu f_\nu .
\]
The integers $k_\nu$ are determined locally and vanish on unused regions. The count of hyperplanes crossing the first box and the bounded level gaps between marks imply $|d|+\delta\max_\nu|k_\nu|\lesssim\delta L^{10}$. For the short-distance family $\mathrm f=\{s<h^{1-\omega_0}\}$, \ref{a:D04} gives
\[
 \sup_\tau\int_{{\rm f},\tau}\Vn\appr h^{1-(5d+1)\omega_0}.       \tag{N2}\label{eq:N2}
\]

\msstep{D52}
Averaging over the uniform phase replaces the sum over the first box by integration against $h^{-d}\dd z$. Recentering the exterior tests at that box preserves constant-color means on the support and the insertion law. Marks lie within boundedly many levels of the maximum and insertions change boundedly many levels. Thus restricting to $|z|\le P,|x|<3P$ costs $\Oinf$ by \ref{a:D04} and the $O(e^{-cP^3})$ tail in \ref{a:R06} for scores $\ge-C\delta$ beyond $P/4$. The exterior likelihood term is independent and centered. For $r\ge r_m$ put interior tests into $V$ and use the minimum in \ref{a:M59} for $d$ (zero if $V=0$). Both use only the auxiliary variables and observations within relative intercept $r$. By the dense tests of \ref{a:C03}, under the Poisson law
\[
 \sum_{s\in\mathcal B}\epsilon_s C_s
  =\int_{\mathcal B}\EE_{\rm P}[V H_{\ge r}Y]+\Oinf
  =\int_{\mathcal B}\EE_{\rm P}[U H_{\ge c}Y]+\Oinf .
\]

\subsection{Choice of scales and local interpolation}
\msstep{D06}
For the initial mass bound, take $r\asymp h^{1-\eps}$ dyadic relative to $3P$. For each sequence $\iota$ divide $V$ by $K_\iota=\|V_\iota\|_\infty>0$, omitting zero terms. Write $M_{\rm P}=\widetilde M_\iota=M_{{\rm P},\iota}/K_\iota$ for the normalized mass, $M_{{\rm P},\iota}=\EE_{\rm P}|U_\iota|H_{\ge c}$. Independent uniform signs undo folding since $D(t+\omega^\top z)$ is unchanged. This gives a common absolute-coordinate law.

For $h\le u<P$, $0\le q\le C/L$, impose $X(x)\le C(\sqrt u+q\sqrt{|x|})$ on $u\le|x|<3P$. The integrated mass is $O((u/h)^d)$ by \eqref{eq:windows35} on $B(0,2P)$ with mark measure $u^{-d}\oneb{|z|\le P}\dd z$. A window of width $D$ on the maximum over $j\le|x|<\min(2j,3P)$, $j\ge u$, {\msrevisioncolor gains the factor $\pi(j,D)=\min\{1,(\delta+D)/\sqrt j\}$ for $D\ge0$}. On $V\ne0$ at least one side of each discrepancy passes, including its leader. All parts are marked or bounded relative to marks by \ref{a:R17}. Thus \ref{a:D05} and bounded insertion jumps imply $X\le C\delta L^{10}$ within $r$, also outside when $H_{\ge r}=1$. Taking $u=hL^{40},q=0$ gives $\widetilde M_\iota\appr1$, so by \eqref{eq:N2}
\[
 \int_{\rm f}M_{{\rm P},\iota}=\int_{\rm f}K_\iota\widetilde M_\iota\appr h^{1-D_0\omega_0},\qquad D_0=5d+1. \tag{N3}\label{eq:N3}
\]
\msstep{D07}
For the radii and smoothing width, use \eqref{eq:C.31}--\eqref{eq:C.35b} to choose $\eps>0$ so that $\eps<(1-\eps)\xi$ and $6d\eps<1/40$. For the two-center comparison take
\[
 \tb=h^{1-2\eps},\quad R=h^{1-3\eps},\quad
 \vn=h^{\eps/(100d)},\quad\bsz=\vn^2,\quad s_*=h^\zeta .
\]
The notation $O_*$ and $\starle$ allows a factor $CL^C s_*^{-C_d}$. First choose $C_d$ to cover all fixed losses, then take $0<\zeta<\eps/(100d(C_d+1))$ and finally choose $0<\alpha\le\eps/6$ sufficiently small. Set
\[
 w=\delta h^{-\alpha},\quad W_0=wL^{30},\quad
 r_0=hL^{40},\quad A=(r_0/h)^{2d}=L^{80d},\quad \omega_0=\alpha^2 .
\]
Then $r_0\ll r_m\ll W_0^2\ll r\ll\tb\ll R\ll s_*$ and $W_0/\sqrt c\lesssim h^{\eps/2-\alpha}L^{30}=o(\vn^4)$. On $\ell O\Z^d$, $\ell=h/\lceil h^{-2}\rceil$, with independent uniform orthogonal $O$, use \eqref{eq:I4}. Since $r\gg hL^K$, $w\ll\sqrt rL^{-60}$ and $|d|\le\delta L^{20}$, \eqref{eq:I5}--\eqref{eq:I7} apply to normalized sequences, also at $8\delta$.

\subsection{Grid constraints and exponential weights}
\msstep{D12}
For the threshold derivatives on each shell, apply \ref{a:C06} with $L=L_*$ and $R'\le u\le1$. {For a threshold vector $\mathbf d\in\R^N$ (abbreviated $d$ below), define $p_d:\overline B(0,P)\to[0,1]$ by $p_d(z)=\E_z O_d$. Set} $\kappa_i=\partial_{d_i}\log[O_d]=\pi(\partial_{d_i}\log p_d)$, {$j(d)=\bar\Psi$ (usually $c=0$), and $b_i=-\partial_{d_i}j(d)$. The function $j:\R^N\to\R$ is distinct from the shell index $j$. For these scalar derivatives, $\kappa_i\ge0$ and}
\[
 \sum_{i\in J_j}\kappa_i\appr j^{-1/2},\qquad
 |b_i|\appr Q_\rho j^\beta\kappa_i+e^{-cL^3},\qquad
 \sum_{i\in J_j}|b_i|\appr Q_\rho j^{\eta_G}.
 \tag{D.39}\label{eq:D.39}
\]
For $D=(\partial_{d_i})_{J_j}$ average \eqref{eq:E18} in \ref{a:C06}. With $l_i=\partial_{d_i}\log p_d$ we have $-b_i=\pi(\partial_{d_i}m_\Xi+(m_\Psi-j(d))l_i)$. Apply \eqref{eq:facemoment} to $\Xi/Q_\rho,\zeta$ with $a=0,c=\Ec G,R=4j,t=j,p=L^6$ and Jensen's inequality on each face. Since $j^{-1/(2p)}\lesssim1$, this gives $K\appr Q_\rho j^\beta$ (for $4j>1$ treat all points as interior and use the first bound and \eqref{eq:E9}). By \eqref{eq:push50}, $\sum_{i\in J_j} (|b_i|-2K\kappa_i)_+\le2^{1-p}K$, giving both remaining bounds.

{For $F\in[0,1]^N$ write $\partial_F=F^\top\nabla_{\mathbf d}$. Let $F_i$ vanish} below $u/2$ and equal one from $2u$ onward, {\msrevisioncolor and set $E_i^{\rm ang}(\omega)=\oneb{\omega^\top x_i>0}$ on $\sph^{d-1}$. Regard the angular functions $E_i^{\rm ang}$ and $\Gamma_0$ below as constant in $t$, so $\Gamma,\Gamma_0\in L^2(\mu)$.} {Write $\overline{T}=[O_{\mathbf d}T]/[O_{\mathbf d}]$, {\msrevisioncolor and define $\bar b:\sph^{d-1}\times[0,3P]\to\R$ by $\bar b(\omega,t)=\overline{b_z(\omega,t)}$, taking $b_z(\omega,0)=-g(\omega^\top z)$.} Translating the noise gives}
\[
 \overline{W(k)(\Psi-j(d))}=\langle k,\Gamma\rangle,\qquad
 \Gamma=\bar b+\sum_i b_i v_i,\quad
 \Gamma_0=\bar b(\cdot,0)+\sum_i b_i F_i {\msrevisioncolor E_i^{\rm ang}} .
\]
For $t\le u$, $j>2u$, the angular measure where $v_i\ne {\msrevisioncolor E_i^{\rm ang}}$ is $O(u/j)$. By the Lipschitz bound on $b_z$ and \eqref{eq:D.39}, the first norm below is bounded up to logarithms by
$Q_\rho(u^{3/2}+\sqrt u\sum_{j\le2u}j^{\eta_G}+u\sum_{j>2u}j^{\eta_G-1/2})\lesssim Q_\rho u^\beta$.
For $k=P_u1/u$, $W(k)$ is local up to $4u$ with position-independent drift by \ref{a:B31}. Truncate by normal tails and use \ref{a:C06} with $\overline{W(k)^2}\appr1/u$ to get $|\langle k,\Gamma\rangle|\appr Q_\rho u^{\beta-1/2}$, hence the same for $\Gamma_0$ by $\|k\|=u^{-1/2}$. Since $b_z(\cdot,0)$ has mean zero,
\[
 \|P_u(\Gamma-\Gamma_0)\|\appr Q_\rho u^\beta,\qquad
 |\partial_Fj|=2\left|\int\Gamma_0\,\dd\sigma\right|\appr Q_\rho u^{\eta_G}.
 \tag{D.41}\label{eq:D.41}
\]

\msstep{D14}
For $R_0\le R'=R\le T$ in Appendix~\ref{app:C}, the threshold estimates give the following bound under the exponential weights.
\[
 |j(0)|\appr Q_\rho R^\beta . \tag{D.43}\label{eq:D.43}
\]
Split the nonorigin grid weight at $R$ into $B_t,O_t$ with factors $\exp(-te^{Z_i/w})$. By \ref{a:B37}, ${\msrevisioncolor q_z^{\rm loc}}=\int_0^\infty e^{-t}B_tO_t\dd t$. For $|\log t|\le L^{10}$, \eqref{eq:C.9} at $d_t=-w\log t\,\mathbf1$ gives $|[B_tO_t(\Xi-j(d_t))]|\appr Q_\rho R^\beta[B_tO_t]$, and \eqref{eq:D.41} with $u=R,F_i=1$ gives $|j(d_t)-j(0)|\appr Q_\rho R^{\eta_G}w|\log t|\appr Q_\rho R^\beta$. Integrate (tails $O(e^{-cL^{10}})$) and use $[{\msrevisioncolor q_z^{\rm loc}}]\ge\gamma_0q^d/2$, $[{\msrevisioncolor q_z^{\rm loc}}\Xi]/[{\msrevisioncolor q_z^{\rm loc}}]=O(e^{-cL^4})$.

\subsection{Short-distance error}
\msstep{D15}\label{a:D20}
Normalize $\Vn\le1$ and set $F^0=UG_{\ge c}(X)$. Use \eqref{eq:C.32} at $w_0=w\ge\max(\delta L^{450},a^{1/2+\xi})$ and \eqref{eq:C.10} for positive mass. Inserting one hyperplane in the equatorial band gives $|U'|\le I:=\oneb{\sup_{|x|<c}X(x)\le\delta L^{20}}$ by \ref{a:D06} and $G'\le G^{1/2}$ since $2\delta/w\le1/4$. By Mecke, the band measure $O(a^2/T)$ and $\sum_{\msrevisioncolor j}|d_{\msrevisioncolor j}|m_{\msrevisioncolor j}\le1/\delta$,
\[
 \langle|F^0 S(B_i)|\rangle\appr \frac{a^2}{T\delta}\EE_{\rm G} I G^{1/2}
 \appr\frac{a^2}{T\delta}.
\]
For the second bound and $M\appr1$, apply \ref{a:B06} from $r$ with width $W_0$, taking $|U|$ to require the same bounds as $I$ up to $r$ and $|V|=1$. Transfer hard mass by \eqref{eq:I6} using this interior indicator and apply \ref{a:D06} at $hL^{40}$.

By \ref{a:D07}, $a^{1/2+\xi}\asymp\delta h^\theta$, $\theta=(1-\eps)\xi-\eps/2>\alpha$, and $a^2/(T\delta)\lesssim\delta h^{2\theta}$. Both are $o(h/w)$. Thus \eqref{eq:C.32} bounds $|\EE_{\rm G}[F^0Y]|$ by $CL^C\delta h^\alpha+C_Nh^N$. Restoring the Poisson law by \eqref{eq:I6} costs $\appr\delta h^\alpha M_{\rm P}$. Multiply by $K_\iota$ and undo truncation by \ref{a:D04} with $\E Y^2=O(P)$. By \eqref{eq:N2}--\eqref{eq:N3}, choosing $N$ large for each $B>0$,
\[
 \int_{\rm f}|\EE_{\rm P}[U G_{\ge c}Y]|
 \le CL^C h\delta h^{\alpha-D_0\omega_0}+C_B h^B .
 \tag{D.46}\label{eq:D.46}
\]
\subsection{Partial shells and counting a third candidate}
For dyadic endpoints $hL^K\le u\le L^{-J'}$ use \ref{a:C36} {with $r=u,a=64u$ and $V=V_u\in L^\infty(\mathcal A_u;\R)$ satisfying the location restriction of \ref{a:B03}}. Write $M_{\rm P}=\EE_{\rm P}|V_u|H_{\ge u}$. Replacing $t>64u$ by a Gaussian exterior in \eqref{eq:I6} costs $\appr\delta M_{\rm P}$ in the signed integral and $\appr(\delta/\sqrt u)M_{\rm P}=o(1)M_{\rm P}$ in mass, up to the allowed additive error. Thus \eqref{eq:C.35} gives
\[
 |\EE_{\rm P}[V_u H_{\ge u}Y]|
 \appr(\delta+u^{1/2+\xi})\EE_{\rm P}|V_u|H_{\ge u}
                                    +\Oinf\|V_u\|_\infty .     \tag{D.35}\label{eq:D.35}
\]

\msstep{D25}
To compare the two constraints, split a shell at an independent cutoff $S\in(s_*,2s_*)$. For $c\le j<S$ use \eqref{eq:I8} with $B_j=H_{J_j}$, $D_j=2j$, $b_j=\min(2j,S)$ and $Q_j=G_{[j,b_j)}H_{[b_j,2j)}$. {Then $V_j$ is $\mathcal A_{2j}$-measurable by \eqref{eq:I8}. Adding the resulting sum} $\sum_{j<S}V_jH_{\ge2j}$ to $U(H_{\ge c}-G_{\ge c})$ gives
\[
 U G_{[c,S)}(H_{\ge S}-G_{\ge S}).\tag{D.48}\label{eq:D.48}
\]
Even for $S-j$ below the mesh, $H_{[S,2j)}$ and oscillation $\le\delta L^{12}$ at distance $O_d(\ell)$ force the upper bounds on every shell and contact on the modified shell within $CW_0$. Hence $\int_{\rm f}\EE_{\rm P}|V_j|H_{\ge2j}\appr(w/\sqrt j)\int_{\rm f}M_{{\rm P},\iota}+\Oinf$ by \eqref{eq:I7}. Apply \eqref{eq:D.35} at $2j<4s_*<L^{-J'}$. Since $\|V_{j,\iota}\|_\infty\le K_\iota$ and $\sum_{c\le j<S}(\delta/\sqrt j+j^\xi)\lesssim\delta/\sqrt c+s_*^\xi$ by geometric summation, \eqref{eq:N2}--\eqref{eq:N3} yield
\[
 \sum_{j<S}\int_{\rm f}|\EE_{\rm P}V_jH_{\ge2j}Y|
      \appr h^{1-D_0\omega_0} w(\delta/\sqrt c+s_*^\xi)+\Oinf .       \tag{D.47}\label{eq:D.47}
\]

\msstep{D26}
We bound the mass of a gap interval, allowing a further restriction on a distant maximum. Normalize $\Vn\le1$ in \eqref{eq:D.48}. Set $g_w=w/\delta$ and draw $S\sim{\rm Unif}(s_*,2s_*)$ independently of $O,\Theta$ and the sequence. Write $\Itwo$ for integration over $|z|\le P$ against $h^{-d}\dd z$ and summation over $y\in hO\Z^d$ with $S\le|y|\le P/2$. Set {$g=X(y)\in\delta\Z$ under the pure Poisson law} and $\sigma_0=c_ds_*$. Let $\mathcal H_u(q)$ impose the bounds of \ref{a:D06} on $X(i+x)-X(i)$ for $i=0,y$ and $u\le|x|\le\sigma_0$, where $h\le u\le\sigma_0/2$, $0\le q\le C/L$.
For every interval $I$ of width $D\ge\delta$, we have
\[
 \Itwo\PP(\mathcal H_u(q),\ g\in I)
 \le C(1+P/s_*)^{2d}(u/h)^{2d}\min(1,D/\sqrt{s_*}).          \tag{B1}\label{eq:B1}
\]
We may omit the level-gap window, replacing the last factor by one. On a specified region at distance at least $j$ from both centers, further restrict the maximum of $X(x)-p(x)g$ to an interval of width $D'\ge\delta$. For $u\le j\le\sigma_0/2$ and {any prescribed continuous $p:B(0,3P)\to[0,1]$}, this gives an additional factor $\min(1,D'/\sqrt j)$.
Cover position pairs by $O((1+P/s_*)^{2d})$ pairs of fixed open boxes of diameter $\sigma_0$. Each subpair of side $u$ has $\Itwo$-mass $\lesssim(u/h)^{2d}$ uniformly in $O$, by volume for $z$ and grid counting for $z+y$. Normalize as in \ref{a:D06} and apply \eqref{eq:windows35} with $a_2=s_*/2,u_1=j$ and reference $(1-p)X(0)+pX(y)$. For small $c_d$ separation holds down to $|y|\ge s_*/2$. Set $\mathcal H=\mathcal H_{r_0}(C\vn^4)$.
\msstep{D28}
Set $J_\tau=\EE_{\rm P}[U G_{[c,S)}(H_{\ge S}-G_{\ge S})Y]$ and $F_A=U\oneb{\sup_{c\le |x|<\tb}X(x)\le0}$. To define the second local coefficient, partition the ball about $y$ of radius $\tb$ using boxes of side $h$ centered on $hO\Z^d$ and compare the maxima on their open parts.
Break ties by the translation-invariant lexicographic order of box indices, separately from the sequence ranking. Let $F_B$ indicate that this tie-breaking rule selects the central box among those attaining the maximum. {Write $\delta m_B$ for the relative maximum in the ball, with $m_B\in\Z$. Define $Z_B>0$ and $D_y:\Z\to[-1,1]$ by}
\[
 Z_B=\sum_{\substack{x\in\ell O\Z^d\\ |x|<\tb}}\exp((X(y+x)-g)/w),
 \qquad D_y(k)=\oneb{k\le k_A(\wh y)-m_B}-e^{-Z_Be^{k\delta/w}} .
\]
Let $O_{\tb}$ require every point with $|x|<3P$ outside both balls of radius $\tb$ to score at most as high as its nearest center (use a fixed order for equal distances). Approximate $J_\tau$ by
\[
 \Itwo\E[F_AF_B\one_{O_{\tb}}\oneb{|g|\le W_0}D_y(g/\delta)Y].
                                                               \tag{B2}\label{eq:B2}
\]
Truncating the within-box oscillation at $C\delta L^{10}$ and $|Y|$ at $L^{12}$ introduces an error of $\Oinf$ by \ref{a:B05} and the tail bound following \eqref{eq:I2}. If $F_B=1$, then $0\le m_B\le CL^{10}$ and $1\le Z_B\le h^{-C}\exp(m_B/g_w)$. Truncate local quantities using local information alone.

\msstep{D29}
In either representation, the center of the selected distant box (designated in \eqref{eq:B2}) satisfies $|g|\le W_0$ and all scores are at most $CW_0$, up to negligible error. Indeed, the original difference requires the distant maximum to lie within $\pm W_0/4$ of zero, by \ref{a:D06}, the width of the upper bounds, and rounding within the same radial interval. Use the same lexicographic order for box ties. If $|y|>P/2$, one absolute position has norm at least $P/4$, so \ref{a:D52} excludes this case.

If $\big||y|-S\big|\le2\tb$ or any normal in \ref{a:D05} satisfies $|u_i^\top y|\le C(\tb+r_m)$, retain only $\mathcal H_{W_0^2}(0)$ and the level-gap window. Use the density of $S$ and the equatorial band bound, fixing the sequence and rotating $O,z$ and the sample together. Then \eqref{eq:B1} gives
\[
 O_*\!\left((W_0^2/h)^{2d}W_0\tb/s_*\right)
 =O_*\!\left(Aw h^{1-2\eps-4d\alpha}/s_*\right)=O_*(Aw\bsz).
\]
The last step uses $1-2\eps-4d\alpha-\zeta>\eps/(50d)$ from \ref{a:D07}. The remaining cases satisfy $\mathcal H$. Within $c$ of the first center use \ref{a:D06}, within $\tb$ of the second use the within-box oscillation and the maximality of the selected box, and at larger distances use $W_0\ll\vn^4\sqrt c$.
If a point at distance at least $c/2$ from both centers scores at least $-4W_0$, both the gap $g$ and the maximum for the third candidate lie in their respective windows. Applying \eqref{eq:B1} with $p=0,j=c/2$ bounds this contribution by
\[
 C(1+P/s_*)^{2d} A\frac{CW_0}{\sqrt{s_*}}\frac{CW_0}{\sqrt c}
 =O_*(Aw h^{\eps/2-\alpha})=O_*(Aw\bsz).
\]
Hence the remaining distant high-scoring boxes lie in the second ball, and the local and distant comparisons select the same box. The upper bound in the second ball is $\delta k_A(\wh y)$. Discarding the distant exponential sum outside it and imposing an exact zero threshold on $[c,\tb)$ introduce an error of $\Oinf$. This proves \eqref{eq:B2} in both directions.
\msstep{D30}
Set $b=\bsz$. If $\tau<b$, then \eqref{eq:B2} is $O_*(Aw)$ by \eqref{eq:B1}. For the remaining case $\tau\ge b$ we prescribe the gap using a single count. In absolute intercept coordinates $t$ use the band $E_N=\{\omega^\top\wh y>.8,\ s_*/4<t-\omega^\top z<s_*/3\}$ and a constant-intensity color $j_*$ with $d_{j_*}=\delta$.
Denote the count by $N$, its mean by $\Lambda\asymp\tau s_*/h$, and the mean increment at $x$ from one hyperplane, in levels, {by $p(x)$. This choice of $p$ is continuous by integration over the band. On the two balls} of radius $\sigma_0$ we have $p=0,1$, respectively. Denote the exterior test $O_{\tb}$ with upper bound $p(x)g$ by $O_{\tb}^p$.

Fix the rest of the sample and one independent location sequence for this band. The factors $F_A,F_B,Y$ and $N-g/\delta$ are count-invariant. Write $X^{(n)},O_{\tb}^{(n)}$ for the field and test at count $n$. Set $v=\delta^2\Lambda$, $u=g-\delta(N-\Lambda)$ and {\msrevisioncolor let $\varphi_v:\R\to(0,\infty)$ be the centered normal density of variance $v$. Use the Poisson mass $\pi_\Lambda$ of \eqref{eq:poisson50} and the count map $n:\Z\to\Z$ below.} Apart from $F_AF_BY$, the conditional average in \eqref{eq:B2} is
\[
 \sum_{\substack{|k\delta|\le W_0\\ n(k)\ge0}}
 D_y(k)\,\pi_\Lambda(n(k))\,\one_{O_{\tb}^{(n(k))}},
 \quad n(k)=N-g/\delta+k,\quad X^{(n(k))}(y)=k\delta .
\]
By Appendix~\ref{sec:poisson-local} for a single count and $\|\varphi_v'\|_\infty\lesssim1/v$,
$\pi_\Lambda(n(k))/\delta=\varphi_v(k\delta-u)+O(\delta/v)=\varphi_v(u)+O(W_0/v)$.
Retain $N$ for comparison. Up to $\Oinf$, $|g|+|N-\Lambda|/\sqrt\Lambda\le L^C$ and $n=n(k)\ge0$. {Let $q:B(0,3P)\to\{0,1\}$ indicate} that $y$ is the nearest center. The $|n-N|\le L^C/\delta$ modified indices are independent of the location sequence, so \ref{a:R06} gives
\[
 X^{(n)}(x)-q(x)k\delta
 =X(x)-p(x)g+(p(x)-q(x))k\delta+O_*(h^{1/4}).
\]
Inside both balls of radius $\sigma_0$ we have $p=q$ and zero error. Passing either test requires $\mathcal H$. Disagreement with $O_{\tb}^p$ implies $|\sup_{\min(|x|,|x-y|)\ge\sigma_0}(X-pg)|=O_*(h^{1/4})$ within the search ball. Without the gap window, taking $j=\sigma_0/2$ in \eqref{eq:B1} gives mass $O_*(A)$ and an extra factor $O_*(h^{1/4})$ for disagreement. The total error over $O(L^Cg_w)$ levels is
\[
 O_*\big(Aw(W_0/v+h^{1/4}/\sqrt v)\big)=O_*(Awb),\qquad
 e_b(\tau)=\oneb{\tau<b}+b\oneb{\tau\ge b}.                   \tag{B4}\label{eq:B4}
\]
\msstep{D31}
The tails cost $\Oinf$ by \ref{a:D28} since $W_0/w=L^{30}$. To sum over integer gaps, take a unit exponential $E$ and set $Z_{\rm top}=Z_Be^{-m_B/g_w}$ and $T=g_w\log(E/Z_{\rm top})$. At $j=k+m_B$ the exponential term is $\PP_E(j\le T)$. For real $a,t$ the difference $\oneb{j\le a}-\oneb{j\le t}$ has constant sign and sums over $\Z$ to $\lfloor a\rfloor-\lfloor t\rfloor$. Hence by $\E|T|<\infty$,
\[
 \sum_k D_y(k)=k_A(\wh y)+C_B,\qquad
 C_B=-\E_E\lfloor T\rfloor
 =g_w(\log Z_{\rm top}+\gamma_{\rm E})+\E_E\{T\}.
                                                               \tag{B5}\label{eq:B5}
\]
Here $\gamma_{\rm E}=-\E_E\log E$ and $\{T\}=T-\lfloor T\rfloor$. By \ref{a:D28} we have $|C_B|\appr g_w$.

\msstep{D32}
Equation \eqref{eq:B5} separates the integer sum into local and directional factors, giving $\delta F_AF_B\sum_k D_y(k)=w\sum f(\wh y)A_0 B'_0$, where the triples $(f,A_0,B'_0)$ are $(f_\nu,F_Ak_\nu/g_w,F_B)$ from \ref{a:D05} and $(1,F_A,F_BC_B/g_w)$ once. Both local factors are bounded by $L^C$. For $\tau\ge b$ put
\[
 \mathcal K=\Itwo\E\big[f(\wh y) A_0 B_0'\one_{O_{\tb}^p}
               \varphi_v(g-\delta(N-\Lambda))Y\big].            \tag{B6}\label{eq:B6}
\]
For $\tau<b$ set $\mathcal K=0$. Then $\E_{S,O}J_\tau=w\sum\E_{S,O}\mathcal K+O_*(Aw e_b(\tau))$.
\subsection{Conditional comparison on the tie surface}
Place a single center at $z$. {For bounded real local functions $F$, including $A_0,B'_0$, define the real linear functional} $a(F)=\EE_{\rm P}[F\oneb{X(x)\le0,\ \tb\le |x|<3P}]$. On $hO\Z^d$ at points satisfying $0<|x_i|<3P$, use $p_d,j$ from \ref{a:D12} and set $B(d)=\int_{|z|\le P}p_d(z)h^{-d}\dd z$ {and $D_S(i)=\oneb{|x_i|\ge S}$. With $N$ such points, $B:\R^N\to[0,\infty)$, $D_S\in\{0,1\}^N$ and $(Bj)(d)=B(d)j(d)$.}
\begin{theorem}[Two-center level gaps and the derivative of the grid constraint probability]\label{pr:tworoot22}
For each tuple in \ref{a:D32}, if $\tau\ge b$ and $s_*<S<2s_*$, then
\[
 \E_O\mathcal K=a(A_0)a(B'_0)\Big(\int f\,\dd\sigma\Big)
       \partial_{D_S}(Bj)(0)+O_*(A b).                         \tag{T24}\label{eq:T24}
\]
Both coefficients $a$ are independent of $O$. Their absolute values are $\appr\sqrt A$ and the derivative is $\appr s_*^{\eta_G}$.
\end{theorem}
\begin{proof}
\msstep{D33}
To retain the local contributions at both centers, fix $y,z$, use absolute intercept $t$, and set $t_i=t-\omega^\top(z+i)$ and $\mathcal B_i=\{|t_i|\le\tb\}$ ($i=0,y$). Construct white noise $W$ with control measure $\dd\nu=\dd\sigma\,\dd t/2$ independently of both narrow bands.
{For $f\in L^2(\nu)$ supported on a bounded intercept band, set $W_z(f)=W(f)-\int tf\dd\nu$. Put $H_{i,x}=h_{z+i+x}-h_{z+i}\in L^2(\nu)$.} Folding gives $Z(x)=W_z(H_{0,x})$ and $\Xi=W(-\sin(\rho t)\oneb{|t_0|<3P})$ as in \ref{a:D03}.
{Let $\Pi_i:L^2(\nu)\to L^2(\nu)$ project orthogonally} onto the closed linear span, over $|x|\le R$, of $H_{i,x}$. Let $X_i^{\rm in}$ denote the relative score from $\mathcal B_i$. For $|i+x|<3P$ {approximate the increment from center $i$ by the real random field}
\[
 \widehat X_i(x)=
 \begin{cases}
 X_i^{\rm in}(x)+W_z(\Pi_i\one_{\mathcal B_i^c}H_{i,x}) & |x|<R,\\
 W_z(H_{i,x}) & |x|\ge R .
 \end{cases}
\]
In the first line $\Pi_i H_{i,x}=H_{i,x}$, so we need only Gaussian increments in the ball and the narrow band. For $|x|<\tb$ the Gaussian term vanishes. Multiply $A_0,B'_0$ by the respective indicators on $[\tb,R)$ of the constraints $\widehat X_i\le0$ at each center to obtain $\wh A,\wh B$.

\msstep{D34}\label{a:D35}
For the joint coupling of scores, level gap and likelihood term, set $\Delta=h^{\eps/(2d)}=\vn^{50}$. Partition the region in $|t_0|<3P$ outside the narrow bands by normal regions of diameter $\Delta$, type, color, sign, membership in the reserved band $E_N$, the signs of the $t_i$, and intervals of relative width $\Delta$ for $|t_i|$. There are $O(\Delta^{1-d}(L/\Delta)^2)$ regions. Independently in each region couple a count of mean $m>0$ with $m+\sqrt m\,\xi$ ($\xi$ standard normal) to within $L^2$, except for an error $\Oinf$.
Indeed, with $n=\lfloor m\rfloor$ summands having the centered $\mathrm{Pois}(1)$ law, apply equation (6) of Mason and Zhou \cite{MZ24}. Adding an independent $\mathrm{Pois}(m-n)$ variable and using $|\sqrt m-\sqrt n|\le1$ gives exponential tails even for $n=0$.
Given the counts, draw locations independently from the normalized intensities. For white noise $W_j$ of intensity $m_j\dd\nu$, assign $\xi$ to the normalized constant direction and fill in the orthogonal complement and the narrow bands independently. In absolute coordinates in \eqref{eq:I1}, set $u=t$ and $b_z=-\sin(\rho t)$ to obtain
\[
 W=\sum_j d_j W_j,\qquad Y^G=\sum_j W_j(y_j),\qquad
 e=W_{j_*}(\one_{E_N})/\sqrt\Lambda,\qquad v=\delta^2\Lambda .
\]
For one center omit the reserved band and second center. Otherwise $j_*$ is the reserved color. By the identity following \eqref{eq:I2}, $\sum_jd_j^2m_j=1$ and $\sum_j y_jd_jm_j=b_z$ in absolute coordinates. Hence $W$ is white noise and Gaussian projection gives $\E[Y^G\mid W]=\Xi$. Match the means exactly and use representative points of the regions in the centered integrals. Since $|y_j|\lesssim\delta$ and the oscillation within a region is $\appr\delta\Delta$, the error in $Y$ is $\appr\sqrt{\tb}+\Delta+\delta\Delta^{-d-1}$.

For $\tb\le l\le|x|<2l$ the regions where $H_{i,x}$ varies lie in $|t_i-\omega^\top x|\le Cl\Delta$. The error variances from representative points and the other narrow band are $O(l\Delta)$ and $O(\tb l/s_*)$, respectively (use $|\omega^\top y|\le2l+\tb$), with jumps $O(\delta)$. The center's own band costs $O(\sqrt{\tb})$ in standard deviation at $|x|\ge R$. Below $R$ its projection error is $W_z(D)$ for $D=(\Pi_i-I)\one_{\mathcal B_i^c}H_{i,x}=(I-\Pi_i)\one_{\mathcal B_i}H_{i,x}$. Folding and \eqref{eq:B.10} give $\|D\|_2\appr\tb/\sqrt R$ and $\langle t,D\rangle=0$, since $t=t_i+\omega^\top(z+i)$ has angular degree at most one. Both errors divided by $\sqrt l$ are $\appr\sqrt{\tb/R}$. Hence the maximum shell error $\mathcal E_l$ satisfies
\[
 \begin{aligned}
 \frac{\mathcal E_l}{\sqrt l}+|g-Z(y)|+|Y-Y^G|+
 |\delta(N-\Lambda)-\sqrt v\,e|
 &\appr \sqrt\Delta+\sqrt{\tb/s_*}+
     \frac{\delta\Delta^{-d-1}}{\sqrt{\tb}}+\sqrt{\tb/R}\\
 &\appr \vn^{25}.
 \end{aligned}
\]
The third term is $h^{\eps(d-1)/(2d)}$. The exceptional contribution is uniformly $\Oinf$. Apply exponential tails to a net of mesh $h^3$ on both sides of each boundary and fill in the gaps using the counts in \ref{a:B05} and Gaussian increments of variance $\lesssim|x-x'|$.
\msstep{D36}
We now use this coupling for both the exterior constraints and the gap density. Let $Q_R$ be the event that at grid points outside the two balls of radius $R$ with $|x|<3P$ we have $Z(x)\le p(x)Z(y)$. For one center require $Z(x)\le0$ outside the ball about the origin, and {let $I$ be the linear functional integrating bounded real local tests subject to this constraint}, including $h^{-d}\dd z$. In both cases use independent zero-position laws for the narrow bands.
\[
\begin{aligned}
 I(\widehat F)&=a(F)+O_*(\sqrt A\,b),\\
 \mathcal K&=\Itwo\E[f(\wh y)\wh A\wh B\one_{Q_R}
       \varphi_v(Z(y)-\sqrt v\,e)Y^G]+O_*(Ab).
\end{aligned}                                                  \tag{T13}\label{eq:T13}
\]
The first line applies to $A_0,B'_0$ and their absolute values. Resample the overlap in the second narrow band independently. Truncate both overlap counts at $L^{10}$. Either test implies $\mathcal H$ by local maximality within $\tb$ (changes $O(\delta L^{10})$) and \ref{a:D34} beyond. Thus the respective masses before weighting by the density are $\appr\sqrt A$ and $O_*(A)$ by \ref{a:D06} and \eqref{eq:B1}. The overlap count $N_\cap$ has mean $\lesssim\tb^2/(hs_*)$ since $|\omega^\top y|\le2\tb$. By Mecke,
$\PP(\mathcal H,N_\cap>0)\le\E N_\cap\,\PP(\mathcal H^+)$,
relaxing the bounds by $2\delta$. For the copy use independence.

Otherwise disagreement requires a window of width $C\vn^4\sqrt l$ about zero for a relative maximum on a shell $l\ge\tb$. Indeed near $y$, $p=1$ and \ref{a:D34} applies to $W_z(H_{y,x-y})$. Beyond $\sigma_0/4$ from both centers use width $CP\vn^4$ for $X-pg$. Rounding by $O_d(h)$ changes scores by $\appr\delta$ and bounds by $O_*(h)$ since $\Lip(p)\le12/s_*$. Thus the window costs $O_*(\vn^4)$ relative to the mass bound. Returning each band to zero position costs $O_*(\sqrt{\tb})$ by \eqref{eq:C.10}. This gives the first line. For two centers, use \ref{a:D34}, $\|\varphi_v\|_\infty\lesssim v^{-1/2}$, $\|\varphi_v'\|_\infty\lesssim v^{-1}$ and $v\gtrsim b s_*$ to bound the error by
\[
 O_*\left(A\left\{\frac{\tb^2/h+\vn^4+\sqrt{\tb}}{\sqrt v}
                +\frac{\vn^{25}}v\right\}\right)=O_*(Ab).
\]
Also $a(A_0)$ uses no grid. For $a(B'_0)$, rotating positions, hyperplanes, and both grids by $O^{-1}$ preserves the lexicographic order and $Z_{\rm top}$. Thus both coefficients are independent of orientation.
\msstep{D41}
For the comparison on the tie surface, let $\mu_y$ denote the Gaussian law conditional on $Z(y)=0$ multiplied by the density of the gap at zero. {This finite positive measure has mass $p_{Z(y)}(0)$, unchanged on adjoining the independent narrow bands.} Local functions use the Gaussian increments within distance $R$ of their center and their own narrow band. They may use $O$ but have {no direct dependence on $z,y,S$. For bounded real local functions $F,G$ at the two centers, define the real bilinear forms}
\[
 \mathcal L(F,G)=\Itwo f(\wh y)\mu_y[FG\one_{Q_R}\Xi],\qquad
 \mathcal P(F,G)=\Itwo\mu_y[FG\one_{Q_R}].
\]
In $Z(x)=Z^\perp(x)+\sqrt v\,p(x)e$, $p(y)=1$ and $p$ is constant on each local ball. Hence $T=\wh A\wh B\one_{Q_R}$ and $Y^G$ depend only on complementary coordinates and narrow bands ($y_{j_*}=0$). The conditional gap density at zero is $\varphi_v(Z^\perp(y))$. Projecting $Y^G$ onto $W$ on $|Z(y)|\le t$ and passing to zero gives
\[
 \E[T\varphi_v(Z^\perp(y))Y^G]=\mu_y[T\Xi],\qquad
 \mathcal K=\mathcal L(\wh A,\wh B)+O_*(Ab)
\]
by \eqref{eq:T13}. Using $t=e^{-L^2}$ and dividing by $2t$ costs $\Oinf$ since the density times $\Xi$ is Gaussian times affine in the gap and the integrated derivative bound, grid size and integration volume are polynomial in $h^{-1}$.
Let $H$ indicate that no grid point with $0<|x|<R$ has a higher score than the center. By \ref{a:B37} we have $I(H)=1+O(e^{-cP^3})$. Assume $|F|,|G|\le L^C$, set $J_F=I(|F|)$, and suppose that with the other narrow band fixed, $G$ is a constant multiple of the indicator of local linear constraints. Then
\[
 \mathcal L(F,G)= I(F)I(G)\mathcal L(H,H)
        +O_*(\sqrt R\,J_FJ_G)+\Oinf .                         \tag{T23}\label{eq:T23}
\]
At either center take $E$ to consist of $Q_R$, the gap window and, when needed, the other local constraints given their narrow band. Let $\chi,\nu$ be the conditional local laws with weights $1,B'$ for $B'=1,\Xi$. In \eqref{eq:push50} fix the position, $M=I/I(1)$ and $m=\E[B'\mid E]$. Since $1/2\le I(1)\le e^{CL}$, discard masses below $e^{-L^3}$ even after division by $2t$.

Use outer radius $6P$, $s=\sigma_0/4$ and no selected scales. Given the grid constraints on $R\le|x|<s$, \eqref{be:lininfo} bounds the local probability after changing position by $e^{CP^2\sqrt R}a^{1-\sqrt R}$ for initial probability $a$. For $a\ge e^{-2L^3}$ apply this both ways and \eqref{eq:ratio27} to the remaining exterior constraints. Smaller probabilities remain $O(e^{-cL^3})$ after conditioning. Mixing over positions and taking both excesses gives $|\chi-M|\le CL^C\sqrt{R/s}\,M{\msrevisioncolor +\sigma_{\rm err}}$ {\msrevisioncolor for a finite nonnegative measure $\sigma_{\rm err}$ on the local observation space with $\sigma_{\rm err}(1)=O(e^{-cL^3})$.}

By \eqref{be:joint28} at $k=L^6$, \ref{a:C06}, \ref{a:A07} and normal tails, $K\appr\sqrt{R/s}$ (extend $\Xi$ by independent centered noise). Center in \eqref{eq:push50} with $F^\circ=F-HI(F)/I(H)$. Since $I(H)=1+\Oinf$, $M(H)\ge e^{-CL}/2$ and $M(|F|)=J_FM(H)/I(H)\le2J_F\chi(H)$, we obtain
\[
 |\E[(F-I(F)H)B'\mid E]|
 \le CL^C\sqrt{R/s}\,J_F\PP(H\mid E)+O(e^{-cL^3}). \tag{T20a}\label{eq:T20a}
\]
Apply \eqref{eq:T20a} first with the narrow band of $G$ fixed, imposing its constraints and then averaging. With $a_R=CL^C\sqrt{R/s}$, the cost of replacing $F$ by $I(F)H$ in $\mathcal L(F,G)$ is at most $a_R J_F\mathcal P(H,|G|)$ up to $\Oinf$. Interchange centers, imposing $H$. Taking $B'=1$ gives $\mathcal P(H,|G|)\le(1+a_R)J_G\mathcal P(H,H)$, and $B'=\Xi$ bounds the second replacement cost by $a_R J_FJ_G\mathcal P(H,H)$ since $|I(F)|\le J_F$. For $\wh B$, continuity on each open part and mean-square approximation allow countably many linear constraints.
\msstep{D46}
Imposing both $H$ constraints restricts the integral to ties at the grid maximum, allowing us to sum over the second maximizer before taking absolute values. Extending the integral to $|y|<3P$ introduces an error of $\Oinf$. Indeed, for $|y|>P/2$ one absolute position has norm at least $P/4$. Its score difference $D$ from the grid point nearest the absolute origin has mean $\le-cP^2$ and variance $O(P)$. Bounding the indicator of maximality by $e^{c'PD}$, for small $c'$ the mass is $O(e^{-c''P^3})$ and the tilted gap density is $O(s_*^{-1/2})$. Use Cauchy--Schwarz for the signed integral.
Conditioning on the score at $y$ identifies $\partial_{d_y} B(0)$ with the $h^{-d}\dd z$ integral of $\mu_y$ over all other grid constraints, and $\partial_{d_y}(Bj)(0)$ with the same integral weighted by $\Xi$. Hence
$\mathcal P(H,H)=\partial_{D_S}B(0)+\Oinf\appr B(0)\sum_{j\ge S/2}j^{-1/2}+\Oinf\appr s_*^{-1/2}$
by \eqref{eq:D.39} and \ref{a:B37}, proving \eqref{eq:T23}. At zero gap the conditional mean and variance of $\Xi$ are $O(P^2)$ and $O(P)$, so truncating at $L^6$ gives $|\mathcal L(H,H)|=O_*(1)$. Rotating the grid and position together gives
\[
 \E_O\mathcal L(H,H)=\Big(\int f\,\dd\sigma\Big)\partial_{D_S}(Bj)(0)+\Oinf,\qquad
 |\partial_{D_S}(Bj)(0)|\appr s_*^{\eta_G}.                   \tag{D.50}\label{eq:D.50}
\]
Indeed \ref{a:B37} gives $B(0)=1+\Oinf$ and $j(0)=\Oinf$. Since $\partial_{D_S}B(0)\appr S^{-1/2}$ by \eqref{eq:D.39}, the product rule gives $\partial_{D_S}(Bj)(0)=\partial_{D_S}j(0)+\Oinf$. Use \eqref{eq:D.41} at $u=S/2$. Substitution in \eqref{eq:T13} and \eqref{eq:T23} with $\sqrt R\ll b$ yields \eqref{eq:T24}.
\end{proof}
\msstep{D47}
To restore the remaining short-range constraints, normalize to $\Vn=1$ and let $J_{\rm rec}=\int_{\rm f}K_\iota\E_{S,O}J_\tau$ as in \ref{a:D28}. In \eqref{eq:B6} apply \eqref{eq:T24} and take absolute values only after \eqref{eq:D.50}. Both local coefficients are $\appr\sqrt A$, so the main term costs $\appr wA s_*^{\eta_G}\oneb{\tau\ge\bsz}$ per sequence and the error $\appr wA s_*^{-C_d}e_{\bsz}(\tau)$. Since $w=\delta g_w$ and $\int_0^1 e_{\bsz}(\tau)\dd\tau=\bsz+(1-\bsz)\bsz\le2\vn^2$, \eqref{eq:N2} yields
\[
 |J_{\rm rec}|\appr
 h^{1-(5d+1)\omega_0}\delta g_w A
       \{s_*^{\eta_G}+s_*^{-C_d}\vn^2\}+\Oinf .                \tag{D.51}\label{eq:D.51}
\]
The factor $s_*^{-C_d}$ occurs only in the error term. At each frequency set $\epsilon_s=\sgn C_s(\rho)$ and use the exponent calculation in \ref{a:M62} to obtain, for $\gamma=\alpha/2$, the bound \eqref{eq:N1}.

\section{Remainders of the characteristic function and high frequencies}\label{app:E}
For Proposition~\ref{pr:tail} we derive \eqref{eq:S24} by inversion and \eqref{eq:S38} by center averaging.

\subsection{A common reflection for three remainders}
\msstep{E44}
Use the notation and likelihood-band conventions of \ref{a:E41} and \ref{a:R03}. The same derivative bound holds for all three remainders in \eqref{eq:S7}. For each $R=S_\tau,R_{Q,\tau},R_{Y,\tau}$ and any fixed $j,m$,
\[
       \sup_\rho(1+|\rho|)^m|\partial_\rho^j R(\rho)|\le C_{j,m}h .
                                                                    \tag{S8}\label{eq:S8}
\]
For distance classes $[0,2h),[2h,4h),\ldots$, \eqref{eq:S9} gives $p_r=\delta/\sqrt r$ per successive high $h$-box at nearest preceding distance of class $r$. Theorem~\ref{th:kernel36} makes the remaining $O(h)$ per class summable.

\msstep{E51}
For small $r$, control both orientations at every scale using search radius $P=C_4(1+\log(1/r))^2$ and $|a|\le P/2$. Set $u_0=C_5r^{3/4}$, $u_k=2^ku_0$, and $u_{M_0}\le r^{1/4}<2u_{M_0}$. Place at most three designated high-scoring boxes in $B(a,u_0/4)$.
Group hyperplanes by $|t-v^\top a|\in[0,u_0],(u_0,u_1],\ldots$. {The configuration involution $R_k$ fixes types, colors and all planes outside bands $0,\ldots,k$. On these bands it acts plane by plane as}
\[
        R_k\colon\quad(v,t,D)\longmapsto(v,2v^\top a-t,-D).     \tag{S11}\label{eq:S11}
\]
{Write $F(y)=S(a+y)-S(a)$ in levels and let $F_j$ be its contribution from band $j$. On the translated search ball $\mathcal L-a$, $F,F_j,B_k$ are integer valued. Set $m_-=\max_{|y|<u_0}F(y)$ over open regions and $K_0=20$. Define}
\[
 B_k(y)=F(y)+\sum_{j=0}^k(F_j(-y)-F_j(y))_+,\quad
 d_k=m_--K_0-\sup_{a+y\in\mathcal L,\ |y|>u_k} B_k(y).       \tag{S12}\label{eq:env34}
\]
Reflecting band $j$ exchanges $F_j(\pm y)$ off all original and reflected planes, enough for open-region suprema. Outer bands are constant on $B(a,u_k)$, so $R_k$ reflects $F$ there, preserving $m_-$. It preserves $B_j$ globally and hence $X_j=\min(1,(d_j)_+/\sqrt{u_j/h})$ for $1\le k\le j\le M_0$. Thus $w_k>0$ in Theorem~\ref{th:kernel36} forces exterior scores in both orientations at most $m_--K_0$.

\msstep{E52}\label{a:E53}\label{a:E54}
For cancellation about one center, apply \eqref{eq:kernel36} with the numerator for the residual color in the band of width $U=u_{M_0}$ replaced by $7/8$ under the reference measure. Multiplying the integrand on the left of \eqref{eq:S9} by $r_*$ gives a factor $Cr^\beta$ on the right. Indeed, in \eqref{eq:poisson36} take $m=a,\ H=P,\ v_0=u_0$, let $\mathcal L=D$ be the search ball, and designate the entire innermost ball. The innermost maximum is high. Since $P\sqrt U\le1$ and $2^{-M_0}\le Cr^{1/2}$, any $0<\beta<\gamma/(2\log 2)$ suffices.
The box sequence may determine the center, or we may average over it with a kernel of bounded mass independent of the sample.

\msstep{E55}
To bound the change in density and likelihood under reflection, assume $|a|\le P/2$, $h\le U\le1$, $P\sqrt U\lesssim1$ and take $a$ within $O(U)$ of a designated box ($U=u_{M_0}$ here and $a=m,P=H$ in Appendix~\ref{app:G}). Reflection \eqref{eq:S11} up to $u_k$ preserves volume, counts and constant colors. For residual colors and $t'=2v^\top a-t$,
\[
 \log\frac{7/8-l\delta Dt}{7/8+l\delta Dt'}=-2l\delta D v^\top a/(7/8)+O(hP^2).
\]
{\msrevisioncolor Let $p$ and $q=p\circ R_k$ be the input and reflected band densities relative to the same reflection-invariant measure. Under the input law let $Y_*$ be the nonnegative sum of the weights $Y_U(z)$ of \ref{a:R05} on the enlarged bands of width $CU$ about the designated box center $z$. Sum over the types, signs and colors used and the fixed multipliers $1$, the normal coordinates and the likelihood multipliers below, each scaled to have modulus at most one.} The linear term uses fixed multipliers $v_i$ and affine cuts, with mean $O(P^2U)$ after summing signs. The remainder costs $O(hP^2)$ per point. For the likelihood sum on the reflected or full $U$-band, the absolute-coordinate multipliers are $O(\delta\|f\|_\infty)$ and intensity cancels the denominator, centering before taking cut suprema. Thus
\[
 \frac{|p-q|}{p+q}\le\min(1,|\log(p/q)|)\le CP^C\sqrt U\,Y_*,
 \qquad |Z_{\rm in}(f)|\le C\|f\|_\infty\sqrt U\,Y_* .\tag{S13}\label{eq:S13}
\]
For the full $O(P)$ region or outside the band replace $\sqrt U$ in the likelihood bound by $\sqrt P$, keeping $\sup_f$ outside expectation. For $f=\partial_\rho^jg_\rho$ use $\|f\|_\infty\le C_jP^{C_j}(1+|\rho|)$.
{In all three applications write the finite measure on configurations and auxiliary variables as $\Pi=p_0\ell\nu$ with $\ell\ge0$.} Under $\nu$ replace the numerator on this band by $7/8$ and restore it with $p_0$. The exterior weight $\ell$ equals one here. {\msrevisioncolor Write $Z$ for the likelihood sum, using $Z_{\rm res}$ when colors are reserved for insertions. Split it as} $Z=Z_o+Z_{\rm in}$, also allowing $1=1+0$. {For a $\Pi$-integrable real or complex test $f$ on this space take both suprema over all $k$ with $w_k>0$, writing} $D_\ell=\sup(1-\ell\circ R_k/\ell)_+$ and $\Omega_f=\sup|f+f\circ R_k|$ (zero for the empty set). On the support of $\Pi$,
\[
 |\Pi(Z f)|\le\Pi\!\left[|Z_{\rm in} f|+
 |Z_o|\{\Omega_f/2+|f|(r_*+D_\ell+CP^C\sqrt U Y_*)\}\right].           \tag{W3}\label{eq:reflect54}
\]
Indeed, $Z_o$ is invariant and $1-a_k\le D_\ell+2|p_0-p_0\circ R_k|/(p_0+p_0\circ R_k)$, so apply \eqref{eq:kernel36} and \eqref{eq:S13}. In particular, if $w_k>0$ implies $\pi\circ R_k=T\circ\pi$, apply this to all odd tests $f=F\circ\pi$ with $|F|\le1$. The right-hand side with $\Omega_f=0$ and $|f|=1$ then bounds \eqref{eq:win54}.
\subsection{Correcting the support function and inserting hyperplanes}
\msstep{E56}
To approximate $A=A_0$ by two points, let $r$ be its diameter class and $s$ the class of the smallest common radius of two balls covering it. {For $A\in\mathcal K_d$, $v\in\sph^{d-1}$ and $q:\R\to\mathbb C$ Lipschitz on $[-h_A(-v),h_A(v)]$, compare the support point in a uniform direction $\omega$ with the two projection endpoints via the complex functional}
\[
 D_v(A;q)=\E_\omega q(v^\top p_A(\omega))
              -\tfrac12\{q(h_A(v))+q(-h_A(-v))\},
 \qquad |D_v(A;q)|\le Cs\Lip(q).                            \tag{S15}\label{eq:S15}
\]
For $s\ll r$ replace $A$ by diametral points $x,y$, one per ball. Each is then selected with probability $1/2$, so the difference vanishes. Projection endpoints move by $O(s)$ and a cluster switch costs $O(r)$ only on $|\omega^\top(x-y)|\le Cs$, of probability $O(s/r)$. Otherwise use the diameter bound. For $s\gg h$ some third point has nearest endpoint distance $\asymp s$, or two smaller balls suffice. Count its box only then, using just one box if $r=h$. By \eqref{eq:R2} and $rp_r^2=h$,
\[
              \sum_{s\le Cr}s\,p_r p_s\le C h.                \tag{S16}\label{eq:S16}
\]
Average over $v$, sample and center at $q(t)=e^{i\rho t}$ to recover $S_\tau$. Reflect the classes determined by $A$ without choosing endpoints.

\msstep{E57}
For small $r$, we exploit cancellation by averaging the reflection in \ref{a:E51} uniformly over $\{a:A\subset B(a,4r)\}$, a set of volume $\asymp r^d$. Include the density in $f$. It is bounded by $Cr^{-d}\oneb{|a-z_1|\le Cr}$ for first box center $z_1$ and invariant when $w_k>0$ since $A'=2a-A$.

{\msrevisioncolor For each $R=S_\tau,R_{Q,\tau},R_{Y,\tau}$ in \eqref{eq:S7}, let $R_{P,r}:\R\to\mathbb C$ denote its contribution at search radius $P$ restricted to distance class $r$ (diameter for $S_\tau$ and the separation in \ref{a:E58} for the other two). For $q(t)=(it)^je^{i\rho t}$} reverse the support direction in \eqref{eq:reflect54}. The paired test $q(t)+q(2v^\top a-t)$ has zero derivative at $v^\top a$, so \eqref{eq:S15} costs $Crs\sup|q''|$. With $Cs\Lip(q)$ for the other terms use \eqref{eq:S13}, \ref{a:E52} and \eqref{eq:S16}. Since $U\le r^{1/4}$, for some $b>0$ and all $N$,
\[
 |\partial_\rho^j R_{P,r}|
   \le C_{j,N} h (1+|\rho|)^{C_j}
                  \{P^{C_j}r^b+P^{-N}\}.                    \tag{S17}\label{eq:S17}
\]
Here $P^{-N}$ covers $|a|>P/2$ by \ref{a:R13}.

\msstep{E58}
When both sides of the cut $(v,z)$ are nonempty, let $m$ be the maximum level on the positive side minus that on the negative side. Set $e_j=\oneb{m=j}$ and $b(m)=e_{-1}-e_1=\tfrac12\sum_{\epsilon=\pm1}\epsilon(e_{-\epsilon}-e_\epsilon)$. Use ordered pairs of open box parts on the respective sides of a uniformly phased $h$-grid. Within a pair redefine $m$ using these parts. Break ties in direction $\omega$ to obtain $x,y$, counting coincidences separately by side. Let $K_r$ indicate the distance class and $W$ that both rank first on their sides. Summing with $W$ recovers both corrections since phase avoids support-point boundaries, also after insertion by absolute continuity per pair. For $r\le C_dh$ direct expansion with intercept width $Cr$ and \eqref{eq:S9} costs $Crp_r\lesssim h$.

\msstep{E59}
For $r>C_dh$, the box centers are a distance $\asymp r$ apart. To shift the level gap, use the band about their midpoint $a$ defined by $|t-v'^\top a|<cr$ with $v'$ in a small cap in the direction from negative to positive center. This separates the boxes including $c'r$ neighborhoods. Insert $G$ of sign $\epsilon$ as in \ref{a:R18} (one two-step or two one-step hyperplanes from distinct constant colors), preserving $x,y$ and sending $m$ to $m+2\epsilon$. Let $W^G$ denote the updated indicator and $Q_\epsilon$ the product of count-to-mean ratios. {\msrevisioncolor Both choices $B=zZ_{\rm res}(g_\rho)$ and $B=g_\rho(z)$ ignore the insertion colors.} Hence by \eqref{be:count},
\[
 \E K_r B W(e_{-\epsilon}-e_\epsilon)
 =\E K_r B\{e_\epsilon W(Q_\epsilon-1)
       +e_{-\epsilon}\E_G(W-W^G)\}.                          \tag{S19}\label{eq:S19}
\]
\msstep{E60}
Since $Q_\epsilon-1$ costs $O(p_r)$ times a fixed polynomial in deviations, the first term costs $O(rp_r^2)=O(h)$. In the second term, when $W\ne W^G$ and $|m|=1$, the two-level shift puts both candidates and a third candidate witnessing the ranking change within boundedly many original levels of the maximum, even for ties. If its nearest distance class $s$ to the pair is $\ll r$, increments agree locally so the cut must separate the boxes or intersect one. With overlaps assigned to $h$, \eqref{eq:R2} and its geometric tail give
\[
 C p_r\sum_s\min(r,s)p_s\le C'h,\qquad
 C r p_r\sum_{s>r^{3/4}}p_s\le C'h r^{1/8}.                   \tag{S20}\label{eq:S20}
\]
Use the third box only for the upper bound. Reflect the sum of the differences in \eqref{eq:S19} weighted by $\epsilon/2$.

\msstep{E61}
For small $r$, we preserve the indicator difference by applying $R_k$ at the midpoint, including \eqref{eq:S11} on inserted planes, and sending $(v,z,\omega,\epsilon)$ to $(v,2v^\top a-z,-\omega,-\epsilon)$. Boxes and sides interchange even for parts in one box, preserving labels by side, $K_r$ and the normalized insertion law. Thus $m\mapsto-m$, $Q_\epsilon\mapsto Q_{-\epsilon}$. On $w_k>0$ a contributing term requires both marks within three levels of the maximum, while exterior scores are at least 20 levels below the inner maximum. Thus rankings, $W,W^G$ correspond in both directions and only $\epsilon/2$ reverses sign (use oddness of $b$ for direct differences).

After \ref{a:R13} for $|a|>P/2$, the paired error in \eqref{eq:reflect54} comes from moving $z$ by $O(r)$, changing the derivatives of $g_\rho$ by $O(C_jP^{C_j}(1+|\rho|)^2r)$. For $r_*$ use the tail in \eqref{eq:S20} for a distant witness and otherwise \ref{a:E52} with larger $C_5$ for two or three boxes. Hence both corrections satisfy \eqref{eq:S17}.

\subsection{Frequency decay and Fourier inversion}
\msstep{E62}
We bound each class contribution $R_{P,r}$ in \eqref{eq:S7} at high frequencies and its change for concentric balls of radii $P/2\le P'\le P$, $P'\ge8$. For any fixed $j,M,N$,
\[
 \begin{aligned}
 |\partial_\rho^j R_{P,r}|&\le C h P^{C_{j,M}}(1+|\rho|)^{-M},\\
 |\partial_\rho^j(R_{P,r}-R_{P',r})|
            &\le C_{j,M,N}h P^{-N}(1+|\rho|)^{-M}.
 \end{aligned}\tag{S22}\label{eq:S22}
\]
Translate grid phase and comparison and insertion regions with $\xi$, restricting to $|t|\le H+2$ for $H=P$ by \ref{a:R03}. {For deterministic sign-independent multipliers $f_i\in\mathbb C$, define the polynomial $\mathcal P:\mathbb C^d\times\mathbb C\to\mathbb C$ for a fixed configuration by}
\[
 c_i=7/8-l_i\delta D_i(t_i+v_i^\top\xi),\quad
 (a_i,b_i)=-\frac{l_i\delta D_i}{c_i}(v_i,f_i),\quad
 \mathcal P(z,u)=\prod_{\rm res}(1+z^\top a_i+u b_i).
\]
{Write $\|Z\|_{2,\xi}=(\E_\xi|Z|^2)^{1/2}$ under the law at center $\xi$. For small real $z$,} $\mathcal P(z,0)$ is the displacement likelihood ratio and $\partial_u\mathcal P(z,0)$ its product with $\sum_i b_i/(1+z^\top a_i)$. For $\|f\|_\infty\le1$ sign summation centers both kernels. By \ref{a:M71}, $c_i\ge c$ and intensity $O(H/\delta^2)$ give $\|\mathcal P\|_{2,\xi}\le e^{CHv_0^2}$ on the complex polydisc of radius $v_0>0$. Thus for $j=|\alpha|$, $k=0,1$, Cauchy's formula and homogeneity give $\|\partial_z^\alpha\partial_u^k\mathcal P(0,0)\|_{2,\xi}\le\alpha!v_0^{-j-k}e^{CHv_0^2}\|f\|_\infty^k$.

\msstep{E63}
To retain the likelihood sum under integration by parts, differentiate in frequency and extract the phase $e^{\pm i\rho(t+v^\top\xi)}$ from each term. Here $t$ is zero for support differences, a relative cut position for $g$, or the relative intercept for each summand of $Z$. Integrate by parts with $(1-\Delta_\xi)^m$ relative to the law at zero, gaining $(1+\rho^2)^{-m}$. At each $\xi$ factor out its density ratio. For $Z$ recombine the sum using the phase times the differentiated intercept polynomial as $f_i$. Apply \ref{a:E62} to derivatives of the likelihood and denominator with $k=1$ ($k=0$ otherwise), $v_0=H^{-1/2}$. This weight is independent of boxes and insertion colors. Thus \ref{a:R13} retains $h$ in \eqref{eq:S19}--\eqref{eq:S20} and \eqref{eq:S16}, with the relative support distance preserved by \eqref{eq:S15}. Other factors including derivatives of $\psi$ cost a polynomial in $H,|\rho|$ of frequency degree independent of $m$.

\msstep{E64}
Before summing over classes, compare the two balls on their common band. A change of maximizers or of a term in \eqref{eq:S19} requires contact in the outer annulus enlarged inward by $C_dh$ within boundedly many levels of the nonnegative maximum. Otherwise exterior tests pass and coefficients agree, empty sides contributing zero. Thus \ref{a:R13} supplies arbitrary tail powers, proving both bounds in \eqref{eq:S22} for large $m$.

For small $r\ge h$ take the geometric mean of \eqref{eq:S17} and \eqref{eq:S22} at $P_0=C_4(1+\log(1/r))^2<R_*$. Double to $R_*$, shortening only the last step. Summing \eqref{eq:S22} for differences and choosing frequency order before tail order gives for arbitrary $M,N$,
\[
   |\partial_\rho^j R_{R_*,r}|
    \le C h (1+|\rho|)^{-M}
             \{P_0^{C'} r^{b/2}+P_0^{-N}\}.                  \tag{S23}\label{eq:S23}
\]
This is summable over small dyadic classes for $N>1$. For the remaining classes start at a fixed radius and use the necessary condition $P\ge cr$ for a contribution. This proves \eqref{eq:S8}.

\msstep{E65}
To pass from \eqref{eq:S8} to weighted total variation, use radial extension of even functions and continuity of Fourier inversion as in the proof of Proposition~\ref{be:oct}. For the inverse transform of $\mathcal R(|\cdot|)$, denoted by $q_{\mathcal R}$, we obtain
\[
 |q_{\mathcal R}(x)|\le C_N h(1+|x|)^{-N}\qquad(N\ge0).        \tag{S24}\label{eq:S24}
\]
The radial extension argument here is independent of \eqref{be:pair}.
\subsection{High-frequency part of the leading covariance}
\msstep{E66}
For $s=1-|\xi|^2>0$, use the center density $\psi(\xi)=c_d\exp(-e^{1/s})$ in \eqref{eq:S7} and set it to zero elsewhere. On $|z-\xi|\le c_0s^2$ we have $|(1-z^\top z)^{-1}-1/s|\le1/2$. Thus Cauchy's formula gives, for $j=|\alpha|$,
$|\partial^\alpha\psi(\xi)|\le C^{j+1}j!\,s^{-2j}e^{-c e^{1/s}}\le C_1^{j+1}j!\log^{2j}(2+j)$.
Double the radius from $8$ to $R_*$ as in \ref{a:E64}. Let $F$ denote the difference in $3\mathcal W_0-\mathcal W_1$ at larger radius $H$ (one ball initially). Directional averaging makes $F$ translation invariant. Since $|F|\le CH$ and a difference requires a point in the outer annulus within one level of the maximum, \ref{a:R06} gives $\|F\|_{2,\xi}\le CH e^{-cH^3}$, enlarging constants for the initial term.

\msstep{E67}
Splitting the sine into exponentials lets us integrate by parts in the center average as in \ref{a:E63}. In \ref{a:E62} take $v_0=k=1,|f|=1$ and pair with $F$. The total contribution from the derivatives of order $j$ of the likelihood and denominator is bounded by $Cj!\sum_H He^{CH-cH^3}\lesssim j!$. By \ref{a:E66} and the product rule, $(1+\rho^2)^m|C_W^\psi(\rho)|\le C^{m+1}(2m)!\log^{4m}(2+2m)$. For sufficiently small $c_0$, take $m=\lfloor c_0|\rho|/\log^2(2+|\rho|)\rfloor$ to obtain
\[
 |C_W^\psi(\rho)|\le C\exp\{-c|\rho|/\log^2(2+|\rho|)\}. \tag{S37}\label{eq:S37}
\]
Returning the center to zero can make a difference only if a point at radius at least $R_*-1$ lies within one level of the maximum. The root mean square of $Z$ on the common band and the support value are polynomially bounded in $h^{-1}$. By \ref{a:R06} and \eqref{eq:S37},
\[
 \sup_\rho |C_W^\psi(\rho)-C_W(\rho)|
 +\int_{L\log^3(2+L)}^\infty \rho^d |C_W^\psi(\rho)|\dd\rho
 =\Oinf . \tag{S38}\label{eq:S38}
\]
\section{Level gaps near the maximum and measure comparison by multiple involutions}\label{app:F}
Appendix~\ref{app:D} integrates over positions, whereas Appendices~\ref{app:E} and \ref{app:G} count grid boxes. In both cases shifting each successive score difference while preserving the preceding ones gives one factor for each window width.

\subsection{Measure comparison near the maximum}
\msstep{R05}
We bound score differences and exterior maxima jointly for the field $X$ of \ref{a:E41} and \ref{a:R03}, with one level equal to $\delta=\sqrt h$. Assume $h\le r\le H_{\rm ext}$, fix the number of marks $b$ and exterior windows $m$, and assign each mark $z_i$ a fixed open region $D_i\subset B(0,H_{\rm ext})$.
{Let $\nu$ be a sample-independent positive measure on $(\R^d)^b\times\mathsf U$, with marks $(z_1,\ldots,z_b)$ and auxiliary variables in a measurable space $\mathsf U$. Assume $\nu$ satisfies}, for arbitrary half-open boxes $J_i$ of side $r$, the bound $\nu\{z_i\in J_i,\ 1\le i\le b\}\le1$. Fix $C_0\ge1$. At a specified point or on a nonempty open part of $D_i\cap B(z_i,C_0r)$ {denote the maximum of $X$ in score units by $M_i\in\delta\Z$.}
Denote the following condition by $\mathcal H_r$.
\[
 X(y)-M_i\le C_0(\sqrt r+\eta\sqrt{|y-z_i|})
 \quad(y\in D_i,\ |y-z_i|>C_0r),\qquad 0\le\eta\le C_0/L .
\]

To control fluctuations near a mark $z$, we introduce a weight on its parent band $|u-\omega^\top z|\le Ct$, where $u$ is the intercept and $t\ge r$. {For each type, sign and color, let $N$ be the counting measure on this band and $\Lambda=\E N$ its mean measure with density $\le C\theta/h$. Define}
\[
 Y_t(z)=1+\frac{\sup_B|\int_B f\,\dd(N-\Lambda)|}{1\vee\sqrt{\theta t/h}}.
\]
Here $B$ is a Boolean combination of a fixed number of affine conditions on the parent band, {and $f$ is a measurable multiplier on the band with $|f|\le1$, independent of the sample and marks.} Enlarge the parent band to include shifts of the center of order $O(t)$. {Each $Y_t(z)\in[1,\infty)$, and $Y$ denotes a prescribed finite product of fixed powers of these weights.} Prescribe $t$ in advance. We may choose $f$ from a list of fixed length by type and sign.
The color intensity coefficient $\theta$ can be bounded below by a positive constant if the color includes a fixed fraction of the dominant type.

\begin{theorem}[Joint anti-concentration of level gaps near the maximum]\label{lem:count5}
Denote the following two kinds of interval constraints collectively by $\mathcal W$. All specifications, including the designated parts, are measurable functions of the marks and auxiliary variables. Fix the scales, window widths, and constrained indices. Either kind may be omitted.
\begin{enumerate}
\item For any mark with $i>1$ satisfying $\min_{l<i}|z_i-z_l|\ge a_i\ge C_1r$,
restrict $M_i-M_1$ to an interval of length $D_i'$. Take $C_1$ sufficiently large.
\item {For one to $b$ centers let $d_*:\R^d\to[0,\infty)$ give the distance to the nearest center.}
Assume $r\le u_1<\cdots<u_m\le H_{\rm ext}$ and separate distinct centers by at least $C_1u_m$. Each ball of radius $u_1/3$ about a center contains at least one mark. Their union contains all marks and their designated parts. With $A_j\subset\{u_j\le d_*<u_{j+1}/2\}$ and $u_{m+1}=\infty$, restrict $\sup_{x\in A_j}\{X(x)-M_{\iota(x)}\}$ to an interval of length $D_j''$.
{Prescribe a measurable index $\iota:A_j\to\{1,\ldots,b\}$. The reference $M_{\iota(x)}$ may also be a convex combination of the $M_i$ with prescribed measurable weights mapping $A_j$ into the probability simplex in $\R^b$,} since layers of the second kind raise all $M_i$ equally.
\end{enumerate}
{Define $\pi:(0,\infty)\times[0,\infty)\to[0,1]$ by $\pi(t,D)=\min\{1,(\delta+D)/\sqrt t\}$.} Take suprema over open parts or prescribed countable sets of points. Then
\[
 \int\E[\one_{\mathcal H_r\cap\mathcal W}Y]\,\dd\nu
 \le C\prod_i\pi(a_i,D_i')\prod_j\pi(u_j,D_j'').             \tag{S9+}\label{eq:windows35}
\]
Alternatively, omit all restrictions on the configuration of the centers and take $d_*(x)=\min_i|x-z_i|$. In this case impose $u_1\ge C_1r$ and $A_j\subset\{u_j\le d_*<c_bu_{j+1}\}$ for sufficiently small $c_b>0$. Products range only over imposed constraints. Constants are independent of time, domains, window locations, and scale ratios.
\end{theorem}

We first apply this bound to count boxes near the maximum. In an open set $D$, call a box of side $h$ high if it meets the closure of an open region scoring within $k_0$ levels of the maximum. For an ordered sequence of $b$ boxes $\mathcal I$, repetitions allowed, let $\mathcal N$ be the event that all are high. Specify dyadic classes for the nearest preceding center distances, floored at $h$, using intervals $[a_i,2a_i)$. With $p_t=\sqrt{h/t}$ we have
\[
 {\E\sum_{\mathcal I}\one_{\mathcal N}Y\le CP_*,
               \qquad P_*=\prod_{i=2}^b p_{a_i}.}.             \tag{S9}\label{eq:S9}
\]
Take $r=h$, $\eta=0$, $D_i=D$, maximizing on tripled open boxes intersected with $D$. Gaps are $\le k_0\delta$ in absolute value. For $a_i<C_1h$ omit the restriction since $p_{a_i}\gtrsim1$. Even on a rotated grid, bounded center multiplicity per $h$-box allows counting measure divided by a constant. We prove \eqref{eq:windows35}.

\msstep{R06}
To control band counts and high scores far from the origin, {let $N$ count a Poisson or fixed-size i.i.d.\ sample on a deterministic region $\mathsf D$ and put $\lambda=\E N(\mathsf D)$. Consider a pointwise separable class of measurable $f:\mathsf D\to[-1,1]$ with uniform} $L^2$ covering numbers $\le C\epsilon^{-C}$ over finitely supported probability measures. {If $T=\sup_f|\int_{\mathsf D} f\dd(N-\E N)|$,} then for $x\ge1$ and $b>0$,
\[
 \PP\{T>C(\sqrt{\lambda x}+x)\}\le Ce^{-cx},\qquad
 \E\exp\{bT/(1\vee\sqrt\lambda)\}\le C_b .
\]
Given count $m$, the conditionally centered supremum has mean $O(\sqrt m)$ by the entropy integral (\cite{VW}, Theorem~2.14.1) and sub-Gaussian deviations at scale $\sqrt m$ by bounded differences. Add $|m-\lambda|$ and use the Poisson or binomial generating function also for $\exp(C_b m/(1+\lambda))$. For half-spaces apply \cite{VW}, Theorem~2.6.4. For a fixed number of Boolean operations sum indicator differences. Fixed bounded multipliers preserve the covering bound. Shifting thresholds before rational approximation handles open and closed inequalities.

On the search region in a shell $1\le R\le|y|\le2R$, suppose the mean is $\le-cR^2$, jumps are $O(\delta)$, $\lambda\lesssim R/\delta^2$, and $\delta R\lesssim1$. Then the probability of a point scoring $\ge-C\sqrt R$ is $O(e^{-c'R^3})$. For small $c_0$ take $x=c_0R^3$ and absorb bounded radii and center shifts into the constants.
\msstep{R42}
For $h\le u\le H_{\rm ext}$, we construct a layer that raises the score equally near each of at most $b$ centers separated by $C_*u$. Choose $q>bd$ disjoint small normal caps. Require each unit vector to have absolute inner product $\ge.65$ with all normals in some cap. Also require determinants from the convex hulls of any $d$ distinct caps to be bounded away from zero, as well as absolute inner products with prescribed directions including all center differences. Perturb a fine net into general position off those equators and shrink the caps. For boundedly many prescriptions compactness gives a finite list of choices.

One layer inserts for each center and cap a negative and a positive hyperplane with respective relative intercepts in $\pm[.55,.59]u$ using a constant color of dominant type $l_*$. Up to a common constant the pair contributes $l_*,0,-l_*$ levels on the inner sides of $2,1,0$ hyperplanes. Within $Ku$ of one center the others contribute zero for $C_*$ sufficiently large. Thus all $.55u$-balls receive $ql_*$ levels, with a strict loss beyond $u$ by the covering property. Farther than $Ku$ from every center a positive pair requires absolute relative projection $\le.59u$ onto a convex combination of its normals. For large $K$ the determinant bound permits at most $d-1$ such pairs per center, giving $\le b(d-1)l_*<ql_*$.

For one center the layer can also avoid $b$ other points by $c_bu$. Prescribe directions to points beyond $Ku$. For the others use central halves of $2b+1$ equal intercept subintervals as options and shrink each cap so each point projects to width at most one tenth of a subinterval, leaving an admissible choice per sign. Each band has mean count $\asymp u/h$.

\msstep{R07}
We count possible mark locations using local maxima. For each $r$-box $I$ centered at $z_I$, put $B=C_0+2\sqrt d$ and $M_I=\max_{D\cap B(z_I,Br)} X$, excluding empty intersections. Given $\beta_t\ge0$ on $t=2^jr\le4H_{\rm ext}$ ($j\ge0$), $\sum_t\beta_t\le A$, let $N$ count the boxes $\mathcal C$ satisfying
\[
 X(y)-M_I\le A\sqrt r+\sum_{t<|y-z_I|}\beta_t\sqrt t
       \quad(y\in D).                                      \tag{S10a}\label{eq:contact26}
\]
Exclude the spheres. Under $\mathcal H_r$ take $\beta_t=C\eta$ at all $O(L)$ scales to cover every marked box, since points within $Br$ need no slack. An extra $C\sqrt s$ beyond distance $cs$ is absorbed at the preceding scale or in the base term.

\msstep{R08}
{\msrevisioncolor Fix an enumeration of $D\cap\mathbb Q^d$. Let $x_*$ be its first maximizer and $J_*$ the half-open grid box of side $t\ge h$ containing $x_*$. For $A\ge0$ let $H_J(A)$ indicate that $J$ meets the closure of the open parts of $D$ scoring within $A\sqrt t$ of the maximum. For $V_J:\Omega\to\R$ measurable with respect to the bands of width $Ct$ at $J$, the one-stage estimate of \ref{ax:a:R09} ($p=B_h=1$) gives}
\[
 \|V_{J_*}\|_2^2\le \E\sum_J H_J(1)V_J^2\lesssim\sup_J\|V_J\|_4^2.\tag{S10b}\label{eq:peak26}
\]
That estimate uses only \ref{a:R06}, \ref{a:R42} and constant colors.

\msstep{R09}
For $2Br>H_{\rm ext}$ we count directly. Otherwise, to force a maximizer near a candidate box, absorb $t<8Br$ into the base and apply \ref{a:R42} at $z_I$ for $I\in\mathcal C$. Insert $\lceil C_A\sqrt{r/h}\rceil$ layers at width $2Br$ with a separate color and $\lceil2\beta_t\sqrt{t/h}\rceil$ at the remaining disjoint widths $t/4$. All layers maximize on $B(z_I,Br)$, so \eqref{eq:contact26} forces the output maximizer within $2Br$, leaving boundedly many preimages given the location sequences and auxiliary choices.

Choose the cap system uniformly once and the intercept options independently and uniformly by band. Each other candidate is avoided by fixed fractions of all widths with probability $\ge c$ since a system avoiding its direction leaves only boundedly many comparable widths to check. It then survives with relaxed common coefficients, since relative changes vanish within $ct$ and are otherwise $O_A(\alpha_t\sqrt t)$, $\alpha_t=\beta_t+\sqrt{r/t}$ including the base, $\sum_t\alpha_t=O_A(1)$. Thus with probability $\gtrsim1$ the new count $N'$ exceeds $cN/2$.

{For $z\in\R^d$, let $Y_t^+(z)$ be the sum of the weights $Y_t(z)$ in \ref{a:R05} over the insertion colors and both signs of type $l_*$, with $f=1$, $\theta=1$ and parent band $|u-\omega^\top z|\le4Bt$. Take the supremum in each weight over intersections of this band with a normal cap and two affine half-spaces. At the output maximizer $x_*$ these bands cover all insertions since $|x_*-z_I|\le2Br$ and the base width $2Br$ is indexed by $t=r$.} By Theorem~\ref{th:kernel36} and band means $\asymp t/h$, the density cost is at most {$R_{\rm ins}=\exp(C_A\sum_t\alpha_tY_t^+(x_*))$. For $x_*\in J_*$ we can center the bands at the center of $J_*$ with half-width $(4B+\sqrt d)t$ and allow the two original band inequalities as additional cuts. Convexity, \ref{a:R06} and \eqref{eq:peak26} then bound every fixed moment.} Summing over $I$ gives $\E N^p\lesssim_{p,A}\E[(N')^{p-1}{R_{\rm ins}}]$. Start at $p=1$ and iterate by half steps using H\"older with $N'$ in $L^{p-1/2}$. Thus
\[
 \|N\|_p\le C_{p,A},\quad
 \|\max_{I\in\mathcal C}V(z_I)\|_p\lesssim_{p,A} M_{8p}(V),\quad
 M_l(V)=\sup_J\|\sup_{a\in C'J} V(a)\|_l . \tag{S10}\label{eq:S10}
\]
{In the second bound $V(a)\ge0$ depends on $a\in\R^d$ and the sample in its parent band of width $t\ge r$. Assume it decreases by at most a constant factor on insertion. In $M_l(V)\in[0,\infty]$, $J$ ranges over grid boxes of side $t$ and $C^{\prime}J$ is a fixed concentric enlargement.} Sum $V^p$ over candidates, use the same transport, and apply Cauchy--Schwarz to {$R_{\rm ins}$} and the supremum over $C'J_*$, then \eqref{eq:peak26}. This includes $\exp(CY_t)$, since only insertions of width $s\lesssim t$ can reach the band and $\sum_{s\lesssim t}\alpha_s\sqrt{s/t}\lesssim_A1$.
\msstep{R12}
To preserve earlier windows in \eqref{eq:windows35}, shift those of the first kind in mark order and then those of the second kind in radius order, using layers from \ref{a:R42} of a separate color for each window. For the first kind use center $z_i$ and width $\epsilon a_i$. Taking $\epsilon$ small and then $C_1$ large keeps every hyperplane at distance at least $ca_i$ from all marks. The increment is constant on each designated part, zero at preceding marks, and at mark $i$ equal to $ql_*\delta$.
For the second kind use the prescribed centers and width $u_j$. For arbitrary configurations take the first width $v=u_j K^{-l}$, $0\le l\le\binom b2$, $K>8C_*$, for which $[v/8,C_*v]$ contains no intermark distance. The intervals are disjoint. Centers forming a maximal $v/8$-separated subset have spacing at least $C_*v$. Choose $p=\binom b2$, $C_1\ge16C_0K^p$, and $c_b\le K^{-p}/16$. Then $C_0r+c_bu_j\le v/8$, so all designated parts and preceding sets of the second kind lie in the union of the balls of radius $v/3$ about these centers, and $A_j$ lies outside all balls of radius $v$. There are a fixed number of choices and $v\asymp u_j$. In either case a layer gives all marks the common maximum, lowers the relative maximum on $A_j$ by at least one level, and preserves earlier windows.
Thus at scales $s=a_i,u_j$ take $b_j=\lfloor\sqrt{s/h}\rfloor$ and $\delta_j=\delta$ to obtain the product in \eqref{eq:windows50}.

The second kind preserves $\mathcal H_r$. For the first kind the change relative to each mark is zero within distance $ca_i$ and $O(\sqrt{a_i})$ outside. Thus the output boxes containing the marks are candidates with common coefficients as in \ref{a:R07}. The position measure is bounded by the product of candidate counts. Each center has a mark within the layer width, so enlarged parent bands control the density ratios of \ref{a:R08} and weights of \ref{a:R09}. Apply \eqref{eq:S10} and Hölder's inequality to the maximum over candidates to prove \eqref{eq:windows35}.
For local weights $V$ satisfying the same transport condition, with $p$ sufficiently large depending on the number of factors, we may include the factor $M_p(V)$.\Fin

\msstep{R13}
When $0\in D$ and $R\ge1$, a mark beyond $R/2$ or a point beyond $R$ scoring at least $-C\sqrt R$ in the search region gives an extra factor $Ce^{-cR^3}$ in \eqref{eq:S9}. Indeed transport changes relative scores by $O(\sqrt s)$ for $s=\max(h,a_2,\dots,a_b)$. If $s<R$ retain that point or mark. Otherwise use a high mark at distance $\gtrsim s$. In either case the output has a point beyond $cR$ with score $\ge-C'\sqrt{|y|}$ at distance $|y|$. After extracting $P_*$ sum \ref{a:R06} dyadically.

A common box-independent nonnegative weight $B$ ignoring insertion colors costs $\|B\|_2$ by H\"older with exponents $(4,2,4)$ for the weighted candidate sum, $B$ and the tail indicator. Split sums by color, moving a different constant color per term. For a constant type 1 color take $\theta=\tau$ and leave it fixed in the minority. In the residual likelihood the intensity cancels the denominator, giving centered sums at scale $\delta\sqrt{t/h}=\sqrt t$.

\subsection{Exponential bound on the mass left by reflection}
\msstep{R14}
To bound the mass of near-maximizers left after reflection, {use a sample-independent kernel assigning each box sequence in \eqref{eq:S9} a positive measure of mass at most $D_*<\infty$ on the auxiliary choices below.} Assume $h\le v_0,\ u_j=2^jv_0\ (0\le j\le n),\ n=\lfloor\log_2(U/v_0)\rfloor\ge1$, $U\le1$, $|m|\le H/2$, $1\le H\le H_{\max}$, and $H\sqrt U\le1$.
Use either the single center $m$ or the pair $m,z_B$. Each ball of radius $v_0/3$ contains a designated box and their union contains all designated boxes. Assume $B(m,U)\subseteq\mathcal L\subseteq D$ and, for two centers, $U+\sup_{\mathcal L}|x-m|\le c_d|z_B-m|$.
The box sequence and kernel determine the centers, local region, and one or two designated open parts in the innermost balls. In \eqref{eq:env34} take $a=m$, {let $m_-=\min_E\max_{x\in E}F(x-m)$ over the designated open parts $E$ using the same score difference also outside $\mathcal L$,} and fix $K_0$. Require all designated boxes and $m_-$ to lie within a fixed number of levels of the maximum on $D$. {For each sequence restrict the product of its kernel measure and the sample law to these high-score conditions, and sum over sequences to obtain $\mu$.}
Set $\sigma_j=\sqrt{u_j/h}$ and $X_k=\min\{1,(d_k)_+/\sigma_k\}$ ($1\le k\le n$, with value one {for an empty exterior). Thus $X_k\in[0,1]$ and $r_*=\exp(-\sum_{k=1}^n X_k)$. Then}
\[
  \mu(Y r_*)\le C D_* P_* e^{-\gamma n}
\qquad\text{(with weight $Y$ from \eqref{eq:S9})}.                  \tag{F4}\label{eq:poisson36}
\]
Choose $\gamma>0$ sufficiently small that the result also holds with the exponent doubled, subject to $2\gamma\le(\log 2)/4$.

We bound the effect of reflection by the fluctuations of the counts in each band. In band $j$ of each center, for each type, color and sign, take the supremum of absolute centered counts over Boolean combinations of a fixed number of affine cuts, including the insertion sets. Divide by $\sigma_j$, sum, and add one to obtain $Y_j$. With $Z_k=\sum_{j=0}^k2^{(j-k)/2}Y_j$ we have
\[
 |F^{R_k}(y)-F(y)|\vee |B_k(y)-F(y)|\le C\sigma_k Z_k
 \le C\sqrt{U/h}\, Z_n .                                      \tag{F5}\label{eq:G.28}
\]
Indeed, for a hyperplane of relative intercept $z=t-\omega^\top m$ the change is $lD(\oneb{-\omega^\top y>z}-\oneb{\omega^\top y>z})$. In band $j$ the deviation is $C\sigma_jY_j$ and summing over signs gives mean $O(Hu_j/\delta)=O(\sigma_j)$. This formula needs only the bands about $m$.

Since $\sum_k Z_k\lesssim\sum_j Y_j$, apply \ref{a:R12} to $\exp(c\sum_jY_j)$ maximized over centers within $v_0$ of each corresponding mark. This weight uses width $u_n$. Insertions in \ref{a:R09} and \ref{a:R12} change its exponent by $\lesssim\sum_s\alpha_s\sum_{u_j\gtrsim s}\sqrt{s/u_j}\lesssim1$, adding a constant to $\alpha_s$ at finitely many window scales. In the enlarged box of \eqref{eq:S10} use a net of $O(2^{dn})$ points of mesh $v_0/10$. About each net point use bands $[u_j/4,2u_j]$ ($[0,2v_0]$ for $j=0$) retaining the cuts. Independence within residue classes modulo four, H\"older and \ref{a:R06} give $M_p\le C_p^{n+1}$ after summing over the net. Thus $\mu(\exp(c\sum_kZ_k))\le C^{n+1}D_*P_*$, while $\mu(1+Y^2)\lesssim D_*P_*$ by \eqref{eq:S9}.

To restrict insertions to scales with controlled deviations, set $\chi_k=(1-Z_k/A)_+$ for $1\le k\le n$. When $\chi_k>0$, use \ref{a:R42} to insert, at width $u_k$, a total of $\lceil B\sigma_k\rceil$ layers. Since $.55u_k>v_0$, all designated sets receive the common maximum. Translating counts along independent location sequences gives means $\asymp\sigma_k^2$ and output deviations $O_{A,B}(\sigma_k)$, so the density ratio is bounded.

Each layer increases each finite $d_j$ for $j\ge k$ by at least one and at most a constant number of levels. Distant hyperplanes are constant on $\mathcal L$ and avoid the reflection band. On the $m$ side, the score decreases by one level in both orientations outside radius $u_k$. By \eqref{eq:G.28} initially $d_k\ge-C(1+A)\sigma_k$, so choosing $B$ large gives $X_k'=1$. At each center only band $k$ changes, so for $j>k$ we have $|\chi_j'-\chi_j|+|X_j'-X_j|\lesssim_{A,B}2^{(k-j)/2}$. Thus \eqref{eq:rem36} and $\sum\chi_k\ge n-\sum Z_k/A$ give
\[
 \mu(r_*)\le(1+q)^{-n/2}\mu(1)+e^{-cAn/2}\mu(\exp(c\textstyle\sum Z_k)).
\]
First take $A$ large and use $\mu(Y^2)$ and Cauchy--Schwarz. For $0<c_0\le\gamma/2$ the bound with $2\gamma$ also allows us to replace $r_*$ by $\oneb{\#\{k:X_k\ge c_0\}<c_0n}\le e^{2c_0n}r_*$.\Fin
\begin{corollary}[Uniformity in multipliers on fixed regions]\label{co:weight}
Let $0<s<1$. Consider at most $Cs^{-C_2}$ tuples $(\mathcal A,a_B,\{f_\vartheta\})$ independent of the sample and box sequence, satisfying $\Lambda(\mathcal A)\le Ca_B/h$, $|f_\vartheta|\le1$, and $\|f_\vartheta-f_{\vartheta'}\|_\infty\le Cs^{-C_0}|\vartheta-\vartheta'|$ ($\vartheta,\vartheta'\in[0,1]^{p_0}$). {Here $C_0,C_2\ge0$ and $p_0\in\{0,1,\ldots\}$ are fixed, $\mathcal A$ is a measurable observation region, $a_B\ge0$, and $f_\vartheta:\mathcal A\to\mathbb C$ is measurable, possibly real valued.}
Let $D'$ be a Boolean combination of a fixed number of affine conditions. Let $B_*$ be the maximum over tuples of the following quantity $B$.
\[
 \begin{gathered}
 B=\frac{\delta}{\sqrt{a_B\vee h}}\sup_{\vartheta,D'}
 \left|\int_{\mathcal A\cap D'} f_\vartheta\dd(N-\Lambda)\right|,
 \\
 \E\sum_{\mathcal I}\one_{\mathcal N}Y B_*^k
 \le C_k (1+(p_0C_0+C_2)|\log s|)^k P_* \quad(k\in\mathbb N).
 \end{gathered}
\]
\end{corollary}
\begin{proof}
Dividing each side into $\lceil s^{-C_0}\rceil$ equal parts bounds the uniform covering numbers of the multipliers on each subcube by $C\epsilon^{-p_0}$. Products with cuts also have polynomial covering numbers, and continuity permits a countable reduction. Since $\delta(1\vee\sqrt{\Lambda(\mathcal A)})\lesssim\sqrt{a_B\vee h}$, \ref{a:R06} and a union bound give $\PP(B_*>x)\le 1\wedge(Cs^{-p_0C_0-C_2}e^{-cx})$.
Hence $\|B_*\|_{2k}\lesssim_k 1+(p_0C_0+C_2)|\log s|$. The same holds by color, so apply \ref{a:R13}, moving another color in each term.
\end{proof}

\section{Reflection comparison retaining distant candidates}\label{app:G}
To prove \eqref{eq:F1} we bound high candidates straddling the boundary of the distant region once and reuse the same sum after reflection.
\subsection{Reduction to the highest distant level}
\msstep{R20}
For all three types in \ref{a:R19}, let $a,c$ be the centers of the nearby positive and negative marks, respectively, and set $m=(a+c)/2$, $x=v/s\ll1$, and $B_s=hp_s=vp_v^2p_s$. {\msrevisioncolor For a cut $J=(u,t_J)\in\sph^{d-1}\times\R$ write $-J=(-u,-t_J)$. With sign $\epsilon\in\{-1,1\}$ and step $k\in\{1,2\}$ the ideal increment on side $\sigma\in\{-1,1\}$ is $k\epsilon\sigma/2$. In I, if the nearby initial mark is negative, use $(-J,-\epsilon)$ in place of $(J,\epsilon)$.}
For $k=2$ use the dominant type. In \eqref{eq:cwunit} for $k=1$ use the one-level type when $\tau\ge\lambda>0$, allowing constants to depend on $\lambda$. Direct differences produce no discrepancy marks. This also applies to the second shift in III.

Use search radius $H$ and assume $|m|<H/3,\ s<c_dH$. Allow $C_H$ to absorb a fixed polynomial in $H$ (\ref{a:R47}). Let $\mathcal L$ denote the interior of the union of closed fine boxes with centers within $c_ds$ of $m$. Choose $c_d$ much smaller than the initial group radius ratio and the radius ratio for constant increments in \ref{a:R18}.
Take $K_0$ larger than ten times the sum of the absolute corrections in levels. Choose $\gamma>0$ so that \eqref{eq:poisson36} holds even with $2\gamma$, and set
\[
\alpha=\gamma/\log 2\le1/8,\quad
 \vartheta=\frac{2\alpha}{1+8\alpha},\quad
 \lambda_x=x^\vartheta,\quad d_0=s\lambda_x^2,\quad
 U=d_0\lambda_x^2\sqrt\tau .                                  \tag{G.25}\label{eq:G.25}
\]

\msstep{R53}
To bound the local difference, start from the three-mark estimate $C_Hvp_vp_s$ of \ref{a:R19}, which includes the intercept width and likelihood. For the remaining shift, \ref{a:R18} and \eqref{eq:R2} give the multipliers of $C_H B_s$ for a count or direct difference and for a discrepancy at nearest distance class $r$ from $a,c$, respectively,
\[
 \frac{q_v}{p_v}\le\tau^{-1/2},\qquad
 \frac{\min(v,r)p_r}{vp_v}=\sqrt{\min(v,r)/\max(v,r)}=:\lambda(r).
                                                               \tag{G.27}\label{eq:class37}
\]
Thus $\tau<\lambda_x^2$ costs $C_HB_s\lambda_x$. Otherwise $v/U\le x/\lambda_x^5\ll1$. Exclude preceding discrepancies in III beyond $c_*U$ for small fixed $c_*$ at cost $C_HB_s\sum_{r>c_*U}\lambda(r)\lesssim C_HB_s\sqrt{v/U}$.

\msstep{R21}
We form the distant region by grouping fine boxes around the distant mark's box, whose center we denote by $z$. In I and II restore children at or above the upper endpoint of \ref{a:R19} with error at most $C_HB_s\sqrt x$. Retaining all children and integrating over $\Omega$ {attaches the weight $\chi_s:(0,\infty)\to[0,1]$ given by} $\chi_s(l)=(1-|\log_2(l/s)-1|)_+$ to the first long distance $l$.

{Use distance weights $\psi,\Phi:(0,\infty)\to[-1,1]$ with} $|\psi(l)-\psi(l')|\le C|\log(l/l')|^{1/2}$. In I set $\Phi=\chi_s\psi$. In II and III keep $\psi$ separate and take $\Phi=\chi_s$. Superimpose a grid of mesh $d_0$ with independent uniform phase. {For a coarse grid box $\mathcal Q$ centered at $b$, let $B\subset\R^d$ be} the union of all fine boxes with centers in it.
Including terms with $\Phi(l)=0$, in the group containing $z$ replace $\Phi(l)$ by $\Phi(|b-m|)$. For the cut normal, the ranking direction $\Theta$, and all normals $\omega$ of artificial hyperplanes constructed in II and III using only local marks up to the distant mark, impose
\[
                |\omega^\top(b-m)|>C_d d_0 .                  \tag{R3}\label{eq:R3}
\]
If either weight is nonzero, $|b-m|\asymp s$ and $|l-|b-m||\lesssim d_0$. Fix all marks and the phase, relax to the high-score event, and extract the intercept width. The normal densities are bounded, so the exceptional contribution is $O(d_0/s)$. Thus without renormalizing, \ref{a:R53} bounds the error, including the change in weight, by $C_HB_s\tau^{-1/2}\sqrt{d_0/s}=C_HB_s\tau^{-1/2}\lambda_x$.
The relevant hyperplanes pass within $O(U)$ of $m$. The first actual hyperplane in I, excluded from the condition, avoids a neighborhood of $z$ of radius $cs$. Thus side and increment are constant throughout $B$. Since the changes depend on parent labels and phase, sum all children in I and II to undo the final shift.

\msstep{R56}\label{a:R22}\label{a:R39}\label{a:R57}
To isolate the distant gap, {let $S$ be the integer level function on the search region relative to $m$. For the designated maxima $A,C\in\Z$ on the positive and negative sides, respectively,} put $X=A-C$ and $M=\lfloor(A+C)/2\rfloor$. {Thus $X,M\in\Z$, as is $B_*=\max_B S$. In bounds, $C$ still denotes a generic constant.} Outside $\mathcal L\cup B$ replace the test by $H_{\rm e}=\oneb{\max_{\rm ext}S\le M}$. {By \ref{a:R23}, on the passing side $|X|=O(1)$,} and the global maximum, marks, and upper bounds are $M+O(1)$. A change requires the gap $G_{\rm e}$ between global and exterior maxima to be $O(1)$. {Set $G_{\rm e}=+\infty$ for an empty exterior.}

In II and III the local parts precede $B$. Factoring out $H_{\rm e}$ reduces \eqref{be:first} to $\prod_{i\in B}f_i^T-\prod_{i\in B}f_i^V$ even if exterior parts intervene. In I the distant mark leads $B$. The nearby opposite-side group contains the negative side of $\mathcal L$ and the other group misses it. Since the first actual increment is constant separately on $\mathcal L,B$, integrate over the actual hyperplane and group order and sum the leader indicators. In every case \eqref{eq:R3} makes the tie test common throughout $B$, leaving only $B_*$.

As in \ref{a:D30} choose a normal cap with $\omega^\top(b-m)>cs$. In a band of width $c's$ midway between the projections take positive one-level hyperplanes of an unused constant-intensity color. They avoid the reflection bands and add one level to $B$ and zero to $\mathcal L$. Fix the remaining sample and the independent location sequence. Denote the maximum on $B$ excluding this count by $b^\circ$ and change variables from the count $N$ to $i$.
\[
 b_*:=B_*-M=i,\quad N=M+i-b^\circ,\quad
 \ell_i=\pi_\Lambda(N)I(N),\quad\Lambda\asymp\tau s/h\gtrsim1 .\tag{G.26}\label{eq:G.26}
\]
{With the remaining sample and location sequence fixed, $I:\{0,1,\ldots\}\to\{0,1\}$ is the exterior test as a function of the count,} and negative counts have zero mass. Local quantities, the ranking in $B$, and $Z$ ignore $N$. For upper bounds undo the substitution and mark the leader of $B$, denoted by $z$, on the passing side.

Keep the band and location sequence fixed. Vary $M,i$ and the levels excluding the band by at most $r_{\rm e}=C\sqrt{w/h}\,V$. Keep exterior bounds within $O(1)$ of $M$. For $w=h$ take $V=1$, and for $w=U$ take $V\ge1$, using local weights from \ref{a:R05} or positive combinations with bounded coefficient sum. Since $|N'-N|\le3r_{\rm e}$, \eqref{eq:poisson50} bounds the relative loss on the passing side as follows.
\[
 \sup(1-\ell'_{i'}/\ell_i)_+
 \lesssim \frac{r_{\rm e}}{\sqrt\Lambda}
 (1+|N-\Lambda|/\sqrt\Lambda)+\oneb{G_{\rm e}\le Cr_{\rm e}}. \tag{G.39}\label{eq:G.39}
\]
Given the high marks, the phase density of the distance from $z$ to its box boundary, denoted by $t$, is at most $2d/d_0$. For $t\ge C_1'h$ all marks are at least $ct$ from the exterior. Let $D$ be the absolute score difference between the exterior maximum and the maximum on the tripled first box. Insufficient slack implies $D\le C\sqrt w V$. Bound this indicator by $C'V^2/(1+D^2/w)$. By conditioning on the phase and using convexity, apply \eqref{eq:windows35} at radius $ct$ with window $D\le y\sqrt w$ and weight $YV^2$ and integrate against $2y(1+y^2)^{-2}\dd y$. For small $t$ and the counts use \eqref{eq:S9}. The additional multiplier is
\[
 \sqrt{w/(\tau s)}+d_0^{-1}\int_0^{d_0}(1\wedge\sqrt{w/t})\dd t
 \lesssim\sqrt{w/(\tau d_0)} . \tag{G.34}\label{eq:G.34}
\]
For bounded $i$ replace $\ell_i$ by $\ell_0$, using $w=h$ in both directions. Including the first exterior change and summing the preceding branches of III by \eqref{eq:R2} gives the bound $C_Hvp_vp_s\sqrt{h/(\tau d_0)}\le C_HB_s\lambda_x/\sqrt\tau$. Suppress the factor $H_{\rm e}\oneb{b_*=0}$ after restoring the count.
\subsection{Summing distant integer levels and one local difference}
\msstep{R23}
Within $\mathcal L$, let $P$ indicate that both designated candidates lead their respective sides, as required in all three types. {For $j\in\Z$ use indicators $e_j,U_j:\Z\to\{0,1\}$ and $\iota:\R\to\{0,1\}$ with $e_j(y)=\oneb{y=j}$ and $\iota(t)=\oneb{t\le0}$. Omitted arguments of $e_j$ and the sums $U_j$ in \eqref{eq:R6} mean evaluation at $X$.}

In type I the distant witness is an initial mark, so its rank in a tie matters. In $B$ take any fine box center $z$ and set $\theta=\oneb{\Theta^\top(z-m)<0}$. By \eqref{eq:R3} this indicates that, in a tie, the witness ranks below the leading candidate of the opposite group, whose score is $C$. Apart from $P$, the two terms of $I-V_{-\epsilon}$ are, for $j=0,1$,
\[
 (-1)^j e_{-k\epsilon(1-j)}(A-B_*)
 \{\iota(\theta-X+jk\epsilon)-\iota(\theta-X-(1-j)k\epsilon)\}.       \tag{R5}\label{eq:R5}
\]
Indeed, the first actual increments agree at $A,C$ and the ideal increments agree at the witness and $C$. For $j=1$ the opposite ideal increment is added. Only $b_*=\lceil X/2\rceil+k\epsilon(1-j)$ and $|X|+|b_*|\le C$ occur. For both signs the integer sum is
\[
 L_\theta=2\iota(\theta-X)-\iota(\theta-X-k)-\iota(\theta-X+k)
          =U_\theta-U_{\theta-k},\qquad U_j=\sum_{i=0}^{k-1}e_{j+i}.       \tag{R6}\label{eq:R6}
\]

In types II and III the distant witness is an additional mark and the local comparison is already ideal. Let $B$ lie on side $\sigma$, set $\delta_\epsilon=k\epsilon\sigma/2$ and {write $\beta,d\in\tfrac12\Z$ for the actual and ideal increments} on $B$. The integer identity of \ref{a:D31} removes the common offset $t$ and gives
\[
 \sum_{i\in\Z}\{\iota(i+t+\beta)-\iota(i+t+d)\}
     =\lfloor-t-\beta\rfloor-\lfloor-t-d\rfloor=d-\beta.       \tag{R7}\label{eq:R7}
\]
Endpoint values are $\pm k/2$ and jumps are integral, so $d-\beta\in\Z$. Absorb half-integers, tie rankings, and the first actual increment remaining after $q$ in III into $t$. For $X=0,\pm k$ the upper bound is $M+O(1)$, so only bounded levels matter. Denote the first and second actual increments by $\beta_\epsilon,\beta'_{-\epsilon}$. {The resulting integer coefficients in II and III are, respectively,}
\[
 \zeta=\delta_\epsilon-\beta_\epsilon,\qquad
 \zeta'=-\delta_\epsilon-\beta'_{-\epsilon}.                       \tag{R8}\label{eq:R8}
\]

\msstep{R26}
To obtain a local difference, add a constant on each side of $\mathcal L$ so that $(M,X)$ becomes $(M,X+k\eta)$. {Write $O_\eta$ ($\eta=\pm1$) for this map on integer level configurations. On real tests $T$ it acts by $O_\eta T=T\circ O_\eta$, with difference $\Delta_\eta T=T-O_\eta T$.} Since $A=M+\lceil X/2\rceil,\ C=M-\lfloor X/2\rfloor$, the operation is unique. It preserves $M,P,H_{\rm e},B_*$ and satisfies $O_\eta e_j=e_{j-k\eta}$.
The products of the local factors and distant coefficients for the three types are
\[
 \begin{array}{c|l}
 \mathrm{I} &\tfrac12\{\Delta_+(PU_\theta)-\Delta_-(PU_{\theta-k})\}\\
 \mathrm{II}&-\zeta\,\Delta_\epsilon(Pe_0)\\
\mathrm{III}&\displaystyle\sum_{\text{branch }q}\zeta'_q\, [\Delta_\epsilon(Pe_{k\epsilon})]_q .
 \end{array}                                                  \tag{R9}\label{eq:R9}
\]
Type I follows from \eqref{eq:R6}. In II the two terms of $I-V_{-\epsilon}$ leave $P(e_{-k\epsilon}-e_0)$. In III the second ideal increment shifts the gap by $-k\epsilon$, so apply the first difference of \ref{a:R17} to $Pe_{k\epsilon}$ and multiply each branch by $\zeta'_q$ determined by its designated marks.
Omit branches whose second shift is a direct difference. For count branches take $q=\varnothing$. In a discrepancy branch let $G_q$ denote the initial group (or $\{q\}$ for a singleton), $P_{q,G_q}$ the indicator of group leadership, {and $F_i$ the map from local increment functions to $\{0,1\}$ with $F_i(f)$ indicating that} part $i$ ranks below the originally designated part on the same side after increment $f$, with ties resolved by the prescribed ranking. For $f(y)=T_\epsilon(y)-k\epsilon\sigma(y)/2$,
\[
 D_q=e_0P_{q,G_q}\prod_{i<q,\ i\notin G_q} F_i(0)
       \{F_q(f)-F_q(0)\}\prod_{i>q,\ i\notin G_q}F_i(f).      \tag{R10}\label{eq:R10}
\]
Restrict products to local parts. The second ideal increment cancels the first ideal increment, leaving $f$ on the actual side. Since $q$ is designated at the second shift, its increment agrees in both arguments, and group members are compared against $q$.

In I and II also use \eqref{be:count} to transform $\Delta_\eta$ into a count term and a difference involving the actual increment $T$, namely $T-O_\eta$. If $e_j\ne0$ after the shift, then $X=j-k\eta$ before it, so fix each term's increments at this value. On the normal cap of \ref{a:R18} impose $|\omega^\top(b-m)|\ge cs$. In projection order set both outer endpoints to zero and the two marks to the levels of $O_\eta$.
For each level use a different unused color in uniformly random order. For $k=2$ use four hyperplanes with $(\eta,-\eta)$, and for $k=1$ use two giving one side one level. Place the inner band near a uniformly chosen endpoint and the outer bands at distances from $cv$ to $2cv$ from the nearer endpoint. If the marks lie within $C_dh$ of each other or any mean is below one, retain the direct difference.

The increment $T$ matches the ideal at the marks and vanishes within $cs$ of $B$, preserving $B_*=M$. Compare in increasing distance order. The same tail sum in \ref{a:R53} bounds omitted discrepancies beyond $c_*U$ by $C_H B_s\sqrt{v/U}$. Both arguments retain exterior bounds $M+O(1)$.

\msstep{R28}\label{a:R33}\label{a:R34}
To track signs under reflection, send local box centers $y$ to $2m-y$, reverse the ranking direction to $-\Theta$, and transform the cut and each local artificial hyperplane by
\[
 t_J\mapsto2u^\top m-t_J,\qquad
 (\omega,t,D)\mapsto(\omega,2\omega^\top m-t,-D) .             \tag{G.23}\label{eq:G.23}
\]
Interchanging sides and roles fixes $(a,c)$ even for coincident boxes. The fine phase $p$ satisfies $2m-2p\in h\Z^d$. Transport group order and equal-distance keys, preserving projection and distance rankings. At fixed coarse phase $B,\Phi(|b-m|)$ and \eqref{eq:R3} remain unchanged. Caps use absolute projection differences and $|\omega^\top(b-m)|$. Reversing projection order and transporting endpoints and colors preserve band widths, means and intercept measure. Under \eqref{eq:G.23} the signs reverse, preserving count ratios for both step sizes. Direct differences correspond as well.

Fix the reflection-invariant distance class $r$ determined by the marks, setting $r=v$ for counts and direct differences. Use $v_0=C_0\max(v,r)$, $u_j=2^jv_0$ and $n=\lfloor\log_2(U/v_0)\rfloor\ge1$. Large $C_0$ then small $c_*$ put all local marks in $B(m,v_0/4)$ and local insertion bands in band zero.

Under reflection $X\mapsto-X$, $M$ is invariant, and $\Delta_\eta\mapsto\Delta_{-\eta}$. In I, $\theta\mapsto1-\theta$ and $U_j(-X)=U_{1-j-k}(X)$ interchange the two terms of \eqref{eq:R9} with opposite signs.
In II and III, also reverse the sign of $\epsilon$. Actual and ideal increments each agree at corresponding reflected points. The local difference is invariant, including the group ranking and both arguments in \eqref{eq:R10}. Meanwhile the side of $B$ is unchanged by \eqref{eq:R3}, so $\delta_\epsilon,\beta_\epsilon,\beta'_{-\epsilon}$ all reverse signs, reversing the sign of \eqref{eq:R8}.

\msstep{R31}
We apply the reflection bound \eqref{eq:reflect54} with $P=H$ and $H\sqrt U\le1$, taking as the weight $\ell$ in \eqref{eq:G.26} the value $\ell_0$ with each branch's actual exterior test. For $\nu$ omit the dedicated count but retain the location sequence, branches, rankings, phases, cuts, and artificial hyperplanes. Summing over signs preserves total intensity. In the local coefficient $f$ including count ratios and geometric weights substitute $B_*=M$.

Combining $R_j$ with \ref{a:R28} preserves $\nu$. It interchanges the designated parts and preserves $M,m_-=\min(A,C)$ and the variables in \ref{a:R14} denoted by $X_k$ ($k\ge j$). When $w_j>0$ the interior is reflected, and in the part of $\mathcal L$ outside the ball both orientations score at most $m_--K_0$ before correction. Violations on open parts cannot be confined to a sphere. Thus $f\circ R_j=-f$ and $\Omega_f=0$ in \eqref{eq:reflect54}. Using only bands about $m$, \eqref{eq:G.28} bounds every level change by $C\sqrt{U/h}\,Z_n$. Apply \eqref{eq:G.34} to $D_\ell$ and use \ref{a:R53} to obtain
\[
 |\Pi(Zf)|\le\Pi(|Z_o f|r_*)+
 C_HB_s\tau^{-1/2}\{\sqrt U+\sqrt{U/(\tau d_0)}\}.             \tag{G.38}\label{eq:G.38}
\]
Restore the count sum and mark the leader of $B$, dropping its priority but retaining $X_k$. All marks and $m_-$ are high and the centers are separated by $\asymp s$. Include cuts and artificial hyperplanes in the kernel. By \eqref{eq:poisson36} each branch gains $e^{-2\gamma n}\lesssim(v_0/U)^{2\alpha}$. As $2\alpha<1/2$, \eqref{eq:class37} gives $\sum_r\lambda(r)\max(1,r/v)^{2\alpha}\lesssim1$, hence $\Pi(|Z_o f|r_*)\lesssim C_H B_s\tau^{-1/2}(v/U)^{2\alpha}$.
\msstep{R47}
To remove the restriction on the search ball, start at $H=H_0(1+\log(1/x))^{1/3}=o(H_{\max})$ since $v\ge h$, $s\lesssim h^{-1/2}$. Double from $H$ to the terminal radius, keeping rankings, orders and count bands fixed. A difference at $T,2T$ requires a mark or high point near the outer annulus since extending a group matters only for high members and artificial increments are bounded in levels. Even if only the smaller ball passes, an exterior violation scores at least $-C\delta$ since the smaller ball contains the origin. Use the larger likelihood by exterior centering. Then \ref{a:R13} and \ref{a:R19} give $CB_se^{-cT^3}$. Likewise $|m|\ge H/3$ or $s\ge c_dH$ forces a distant mark. For large $H_0$ the total is $O(B_sx)$.

\msstep{R48}
For $s<c_dH$, we obtain a positive power of the distance ratio by choosing $x_0$ small enough that $H\sqrt U\le CH^{3/2}\lambda_x\le1$. By \eqref{eq:G.25},
$\sqrt{v/U}\le(v/U)^{2\alpha}=\lambda_x\tau^{-\alpha}\le\lambda_x\tau^{-1/4}=\sqrt{U/(\tau d_0)}$.
The bound $C_H B_s\lambda_x\tau^{-3/4}$ on $\tau\ge\lambda_x^2$ is integrable. Restoring small times and ball differences gives $CB_s\{(1+H)^C\lambda_x+x\}$. For $x$ bounded below use absolute counting in a fixed ball and sum the differences.

\hlbox{Combining the reflection bounds gives, for every fixed $0<b<\vartheta=2\gamma/(\log 2+8\gamma)$,
\[
      \sup_{|g|\le1}|\widetilde D_{s,v}[g]|
                 \le C hp_s \min(1,(v/s)^b).                  \tag{F1}\label{eq:F1}
\]
{For bounded measurable, sample-independent real $g$ on the intercept interval, $\widetilde D_{s,v}[g]\in\R$ sums the contributions in \ref{a:R04} of class $(s,v)$ with {\msrevisioncolor likelihood term $Z_{\rm res}(g)$} in each. Taking $g(t)=\sin(\rho t)$ recovers their contribution to \eqref{eq:S7}.} Constants may depend on $b$.} Since \ref{a:R28} preserves type, the bound applies to each type separately. We may simultaneously restrict the time integral, include a measurable function of the distance between the nearby centers bounded in absolute value by one, and use the weight in \ref{a:R21} denoted by $\psi$. Constants may depend on the Hölder constant of order $1/2$ in log distance.

\phantomsection\label{a:R55}
For $M_0 b>1/2$, summing this bound over $v<s b_s^{M_0}$ gives at most $C h^{3/2}s^{-1/2}b_s^{M_0 b}$, which is summable in $s$ at both ends. The same holds after interpolation in \ref{a:M64} provided $M_0 b\lambda>1/2$. This is the bound used in \ref{a:M65}.\Fin

\renewcommand{\theHtheorem}{\theHsection.\arabic{theorem}}
\renewcommand{\theHequation}{\theHsection.\arabic{equation}}
\renewcommand{\theequation}{\thesection.\arabic{equation}}
\newcommand{\axstep}[2]{\subsubsection{#2}\label{ax:a:#1}}

\section*{Proofs for selection rules and model extensions}\label{ext:guide}
Appendices~\ref{ax:app:A}--\ref{ax:app:F} extend the regression and counting bounds to ties. Sections~\ref{sec:even}--\ref{sec:flatnew} treat the model extensions. For Supplement~\ref{be:uniform}, Appendix~\ref{L:sec:reduce} separates small diameters, three separated maximizers and two distant clusters. The last case requires the Gaussian comparison near two endpoints.

In the reference model the normals and intercepts are $(V_i,X_i)=(\omega_i,T_{0i})$, and $r_n=e=n^{-1/3}$. Appendices L--O compare the two endpoints at fixed sample size with $\delta=e$ and $h=e^2$. When comparing sample sizes $n$ and $8n$ the finer mesh uses $\delta=e/2$ and $h=e^2/4$. The cutoff $H_*$ for exponential tests equals the constant in \eqref{merge:baseline} denoted by $H$. The total variation norm $\|\cdot\|_{(0)}$ equals twice the supremum over sets of the absolute probability difference.

\setcounter{section}{0}
\renewcommand{\thesection}{J\arabic{section}}
\renewcommand{\theHsection}{extraJ.\arabic{section}}

\section{Weighted energy bounds under equality constraints}\label{ax:app:A}
{Use \ref{a:A03} for a configuration of $N$ points, a fixed pin index set $F=\Pi$, coordinate upper bounds and observations $Y_I=h\in\R^I$ on any free subset within radius $R$.} Write $E_c,E_h$ for expectations before and after observation, $H=H_I$ and $C_h=\Cov_h(Y_O)$. {For a real random variable $S$ jointly Gaussian with $Y$ before conditioning, set $g=\Cov(Y,S)\in\R^N$ on the full configuration. For admissible $h$ put $m(h)=E_h S\in\R$ and $G(h)=\|\nabla m(h)\|_{H^{-1}}\ge0$.} Regression in \eqref{eq:E13} gives
\[
 H=A_{II}-A_{IO}C_hA_{OI}\succeq K_{II}^{-1},\quad
 \nabla m=(Ag)_I-A_{IO}C_h(Ag)_O.\tag{J-E1}\label{ax:eq:E13}
\]
Approximate the bounds by exponential penalties as in \ref{a:A30}. Dropping the interior penalty Hessian in \eqref{eq:E9} gives $\Var_c f(h)\le E_c\|\nabla f\|_{H^{-1}}^2$. For $Z=m-E_cm$ this yields
\[
 \|Z\|_{2k}^{2k}\le\|Z\|_k^{2k}+k^2\|G\|_{2k}^2\|Z\|_{2k}^{2k-2},
 \qquad \|Z\|_p\le2p\|G\|_p\quad(p=2k\ge2). \tag{J-E3}\label{ax:eq:E17}
\]
Apply the variance bound to $|Z|^k$ and H\"older, then halve $p=2k$ until $p\le2$, using $\|Z\|_{2k}\le\|Z\|_k+k\|G\|_{2k}$. Truncation follows from \eqref{ax:eq:E13}.

For $W=D$ equal to $a\II$ on $I$ with $\mathfrak a(Dv,v)>0$ for $v\ne0$, use \eqref{eq:Bfunc21} with $\theta=0$, interior test $(\nabla m)^\top Y_I$ at fixed $h$, and $\alpha(v)=E_h[g^\top Av]$ by \eqref{eq:E12}. Both $\Gamma_{F_0}$ and $\Gamma_h(F_0,S)$ equal $G^2$ for this test $F_0$, so $G\le\sqrt a\sup_v|\alpha(v)|/\sqrt{\mathfrak a(Dv,v)}$ over positive denominators. With $B=\II$, $D=D^0$ of \eqref{eq:E15}, $2\mathfrak a(Dv,v)\ge E_h[v^\top AQA v]$, {giving the following bound, where $\beta\in\R^d$ is an arbitrary coefficient vector}
\[
 gg^\top\preceq c_g^2Q\ \Longrightarrow\ G\le c_g\sqrt{2C_0R}
 \qquad(c_g=|\beta|\text{ for }g=X\beta). \tag{J-E5}\label{ax:eq:E16}
\]
For $S=Y_i$, $r_i\ge4C_0R$, instead take $(\theta,\delta)=(1/b,0)$, $b=a+r_i$, $a=C_0R$. Since $\Gamma_S=(C_h)_{ii}+G^2$, $(b-a)^2G^2\le4ab(C_h)_{ii}\le8abr_i$, again giving $G\lesssim\sqrt R$.

For any collection of pin-free dyadic shells $\mathcal H$ at $s\ge C_1R$ take the constrained reference points of \ref{a:A16} with
\[
 |x_{i_l}-(3s/2)\theta_l|\le\nu_0s,\qquad b_{i_l}-E_hY_{i_l}\le C_*\sqrt s.\tag{J-E6}\label{ax:eq:E19}
\]
Using $D$ of \ref{a:A17} and $B$ of \eqref{eq:E27}, the same argument with \eqref{eq:E34} gives, since $|g^\top Av|^2\le|\beta|^2T(Av)$ and $a=C_0R2^{-\eps\#\mathcal H}$,
\[
 g=X\beta\quad\Longrightarrow\quad G\lesssim|\beta|\sqrt{R\,2^{-\eps\#\mathcal H}}.\tag{J-E7}\label{ax:eq:E34}
\]
Indeed contact shifts vanish on $I\cup F$, and the penalized means satisfy \eqref{ax:eq:E19} with $C_*+1$ by Gaussian domination.

\section{Sequential observations at pinned points}\label{ax:app:I}
In the normalization of Appendix~\ref{ax:app:A}, condition on a tie at finitely many points and upper bounds on any subset of the remaining increments relative to the tie. For a jointly Gaussian $S$ assume $\Cov(S,Y(x)-Y(z))=\beta^\top(x-z)$ before conditioning, also for added observations. At each of $k$ pinned centers observe finitely many increments from it within radius $u$. {Let $\mathcal D_j$ be the $\sigma$-field generated by all observations through step $j$, with $\mathcal D_0$ trivial. Given earlier observations, $M_j=E_c[S\mid\mathcal D_j]$ is real valued on the admissible subset of $\R^{k_j}$ for $k_j$ new, linearly independent coordinates modulo the previous ones. With the $k_j\times k_j$ matrix $H$ in \eqref{ax:eq:E13}, set $G_j=\|\nabla M_j\|_{H^{-1}}\ge0$ for $k_j>0$ and $G_j=0$ otherwise.}

\begin{lemma}[Local regression]\label{L:lem:joint}
For $p\ge2$,
\begin{equation}
 G_j\le C|\beta|\sqrt u,\qquad
 \|M_k-M_0\|_p\le 2p\sum_{j=1}^k\|G_j\|_p\le Ckp|\beta|\sqrt u .
 \label{L:eq:tower102}
\end{equation}
Suppose there are exactly two pinned points at distance $q$, and observe either or both centers. For each observed center and each dyadic scale $C_1u\le s<cP^{-2}$, $P\ge2$, except $q/8<s<8q$, assume there are constrained reference points as in \eqref{ax:eq:E19} with $E_c$ in place of $E_h$. Then uniformly in $q$ and the configuration, for some $\eta>0$,
\begin{equation}
 \|G_j\|_p\le C|\beta|\sqrt u\min\{1,(p^2 P^2u)^\eta\}.
 \label{M:eq:commonGrad}
\end{equation}
\end{lemma}
\begin{proof}
Rebase at each tied center, pin earlier observations and take $I$ to be the new ones. Since $g=X\beta$ before pinning, apply \eqref{ax:eq:E16} and \eqref{ax:eq:E17} conditionally on $\mathcal D_{j-1}$, integrate and telescope for \eqref{L:eq:tower102}.

On each allowed shell both centers are at distance at least $7s/8$ from its points. For large $C_1$ the exterior estimate following \eqref{ax:eq:E16} thus gives the same argument for $Y_i$ with gradient norm $O(\sqrt u)$, whence $\|E_c[Y_i\mid\mathcal D_j]-E_cY_i\|_l\le Cl\sqrt u$. By Markov with $l\asymp\sqrt{s/u}$, a change exceeding $C'\sqrt s$ at any reference point or step costs $Ce^{-c'\sqrt{s/u}}$ per shell. Let $T$ be the maximum of one and $\sqrt{s/u}$ over failures. Dyadic summation gives $\PP_c(T>t)\le Ce^{-c't}$, hence $\|T\|_p\le Cp$.

The allowed shells above $C_1uT^2$ avoid pins and earlier observations, satisfy \eqref{ax:eq:E19} with $E_h=E_c[\,\cdot\mid\mathcal D_j]$ and constant $C_*+C'$, and number at least $\log_2(cP^{-2}/(C_1uT^2))-8$. Thus \eqref{ax:eq:E34} with $\eta=\eps/2$ gives $G_j\lesssim|\beta|\sqrt u\min\{1,(P^2uT^2)^\eta\}$. Take norms using $2\eta\le1$. The bounds on $M_k-M_0$ extend to entire balls by continuity and $L^p$ martingale convergence on increasing finite subsets dense in the limit. Closed linear spans remain observable since pinning is Gaussian projection and the inequalities have positive conditional probability.
\end{proof}

\section{Counting near-maximizers at several scales}\label{ax:app:F}
\subsection{Dependence on the score tolerance and the intensity}\label{ax:a:R05}
On a deterministic nonempty open $D\subset B(0,H_{\rm ext})$ {take a Poisson field $X(x)=\delta\sum_i m_i h_x(\omega_i,u_i)$ relative to zero, with bounded integer jump marks $m_i$, $\delta\asymp\sqrt h$ and total intensity density} $\le C/h$ relative to $\dd\sigma(\omega)\dd u$. Require density $\ge c/h$ for both signs of one jump size $l$ on $|u|\le(1+c')H_{\rm ext}$, $c'>0$, only in the insertion bands. Split off independent constant colors there. In \eqref{eq:S9} replace $k_0$ by any integer $k\ge0$ {and let $\mathcal N_k$ be the event that all designated boxes are high at this tolerance. For a fixed exponent $B$ independent of $k,h$, uniformly} over $0<h\le H_{\rm ext}$, domains, phases and distance classes, with the same weights and normalizations,
\begin{equation}
 \E\sum_{\mathcal I}\one_{\mathcal N_k}Y\le C(1+k)^B P_* .
 \label{M:eq:poly}
\end{equation}
We track $k$ and allow local weights for Appendix~\ref{M:sec:weighted}. In the uniform spherical model the sign density $(1-D_i\delta u)/(4h)$ on $|\delta u|\le1$ has this margin if $\delta H_{\rm ext}\le c_0<1$. The mean is $-|x|^2/(4d)$ there and the mean shell count is $O(R/h)$.

\axstep{R06}{Weighted counts}
Prove all bounds first with $B_h=1$ ($K=0$, $b_0=1$) at arbitrary widths, omitting limsups. For fixed ratios $t/h$ also allow {uniformly bounded sample weights $B_h:\Omega\to[0,\infty)$} with $\E B_h\to b_0$. Require changes on a band of width $O(t)$ centered within $O(t)$ of $D$ to change $B_h$ by at most $K$ times the uniform score change on the search ball including zero. Keep macroscopic parameters and $K$ fixed. Limiting constants are independent of $K$ and the bound on $B_h$. {Define the finite measure $\dd\gamma_h=B_h\dd\PP$.}

\axstep{R07}{Boxes near a maximum}
{For $A\ge0$ let $Q_t(A):\Omega\to\{0,1,\ldots\}$ count} boxes of side $t\ge h$ meeting the closure in $\R^d$ of the open parts of $D$ scoring within $A\sqrt t$ of the maximum. Uniformly over grids, for $A\ge1$ and integers $j\ge1$,
\[
 \limsup_h\int Q_t(A)^j\dd\gamma_h\le C_j A^{2dj} b_0 .\tag{J-S10}\label{ax:eq:S10}
\]
Take $M_j$ to be the supremum at $A=1$ over domains, widths and phases at fixed $h$ without weights, and the supremum of limsups over all fixed $t/h$ with weights. Finiteness follows from bounded domain size, then from the unweighted estimate and bounded $B_h$. Grouping at width $A^2t$ costs $O_j(A^{2dj})$. For $t>c_dH_{\rm ext}$ count directly, taking $c_d$ small depending also on $c'$.
For a tuple of $j$ qualifying boxes take maximal $C_*u$-separated representatives, $u=2\sqrt d\,t$. Let $Z$ be the maximum of the absolute count deviations in units $1\vee\sqrt{\lambda}$ (band mean $\lambda$) and absolute centered band scores in units $\sqrt t$, uniformly on the search ball, over their insertion bands. On $Z\le L$ add $\lceil4\sqrt t/\delta\rceil$ layers of \ref{a:R42} using distinct constant colors. The representatives stay high since their boxes lie inside the $.55u$-balls. All output contacts meet the closed $u$-balls, so only $O_j(1)$ representative tuples and hence original tuples are possible. Each band has mean $\asymp t/h$, so the log density ratio in Theorem~\ref{th:kernel36} is $O_{j,L}(1)$. The weight changes by $O_j(K\sqrt t)$, giving a limiting contribution $\le C_{j,L}b_0$.

\axstep{R08}{Replacing exceptional bands}
{Write $H_I(A):\Omega\to\{0,1\}$ for the indicator that $I$ is counted by $Q_t(A)$.} For each tuple replace the sample on the union of a fixed number of prescribed bands of width $O(t)$ near $D$ by an independent copy, including their nonempty disjoint atoms in the maximum defining $Z$. For $V\ge0$ depending only on those bands with $\|V\|_2\le1$, uniformly in the tuple,
\[
 \int\sum_{I_1,\dots,I_j}V\oneb{Z\ge L}\prod_l H_{I_l}(A)\dd\gamma_h
 \lesssim_j \sum_{i\ge\lfloor L\rfloor}e^{-ci}\int Q_t(A+C_j(1+i))^j\dd\gamma_h+o(1).
\]
Indeed, \ref{a:R06} gives $\E[V\oneb{Z\ge i}]\lesssim e^{-ci}$. On $i\le Z<i+1$, bounded deviations for the copies (probability at least $1/2$) preserve contact at the indicated tolerance. Transfer $B_h$ and drop the restriction on the copies. The old bands are independent of the new field, whose law is common to all tuples. The error $O_j(K(1+i)\sqrt t)$ per replacement, multiplied by the exponential tail and the enlarged count, sums to $o(1)$ by the unweighted bound, and is zero when proving that bound. Taking $A=V=1$ and grouping gives
$M_j\le C_{j,L}b_0+C_jM_j\sum_{i\ge\lfloor L\rfloor}e^{-ci}(1+i)^{2dj}$.
Absorb the sum for large $L$. For weights the unweighted bound and bounded $B_h$ justify limsups, including after grouping at any fixed multiple of the width.

\axstep{R09}{Path sums with local weights}
Starting with $Q_t(C)$, decrease widths for finitely many stages. At each step intersect the parent region with a fixed open enlargement of the chosen box and multiply by a nonnegative weight from a concentric band of comparable width, with uniform moments through a sufficiently high fixed order. Enlargements cost bounded multiplicity. Write $S=\sum_I H_I(C)V_I$ {with $V_I\ge0$ the weight times the descendant sum, measurable with respect to the sample in one enlarged first band containing all planes needed for descendant score differences and weights.} For fixed $I$, $\|V_I\|_{4p}\lesssim_p1$ by induction and H\"older (use order $8p$ next, ending with product one). Apply \ref{ax:a:R08} with $j=1$, $L=0$, $V=V_I^{2p}/(1+\|V_I\|_{4p}^{2p})$. By \eqref{ax:eq:S10} the limsup of $\int\sum H_I(C)V_I^{2p}\dd\gamma_h$ is $O_p(b_0)$. Thus
$S^p\le Q_t(C)^{p-1/2}(\sum_I H_I(C)V_I^{2p})^{1/2}$
and Cauchy--Schwarz give $\limsup_h\int S^p\dd\gamma_h\lesssim_p b_0$ for $p\ge1$. Products retain this single factor by H\"older.\Fin
\subsection{Nearest distances and count shifts}
\axstep{R10}{Shifting gaps in the original order}
Apply the first windows of \ref{a:R12} to maxima on the tripled open boxes intersected with $D$, using gaps in $[-k\delta,k\delta]$. For each $a_i\ge C_1h$ one pair from \ref{a:R42} suffices. Use a separate color, a cap avoiding equators of all center differences and width $\eta a_i$ with $\eta$ small enough for the intensity margin. The subinterval choice there keeps cuts at distance $\ge ca_i$ from all centers for large $C_1$. Earlier boxes receive equal increments and the current one gains $l\delta$ relative to them. Thus \eqref{eq:windows50} with $b_i=\lfloor\sqrt{a_i/h}\rfloor$ bounds the output density on necessary events by
\[
 C(1+2k)^{b-1}P_*\exp(C\textstyle\sum_i Z_i).
\]
Indeed each gap leaves at most $2k+1$ reverse choices, omitted indices have $p_{a_i}\gtrsim1$, and the log ratios are bounded by a constant times the summed absolute standardized output deviations $Z_i$ since the two bands have means $\asymp a_i/h$.

\axstep{R12}{Output path counts}
After integrating over location sequences all tuples use the same output law. For each mark apply \ref{ax:a:R09} at the weight widths, all shift scales $\gamma a_i$ and $h$ in decreasing order, enlarging boxes to retain contact. Choose $\gamma$ small relative to $c$ and the enlargements, then $C_1$ large so $\gamma a_i\ge h$. At width $t$, shifts with $\gamma a_i>t$ act constantly on the parent region since its width is at most each such $\gamma a_i$. The rest change score differences by $O(\sum_{a_i\le t/\gamma}\sqrt{a_i})=O(\sqrt t)$, so tolerance $C(1+k)\sqrt t$ suffices.

At width $\gamma a_i$ on path $i$, dominate $Z_i$ by taking suprema over affine cuts with their own means in a concentric band of width $Ca_i$. For an original weight at width $t$, only shifts with $a_i\lesssim t$ can reach its band. Their colors have intensity bounded below in units $1/h$, so the normalized change is $O(\sum_{a_i\lesssim t}\sqrt{a_i/t})=O(1)$. Take the same suprema with multipliers fixed. All resulting path weights, including the exponentials, have bounded fixed moments by \ref{a:R06}. Apply H\"older to the path sums. In \ref{ax:a:R09} the enlarged tolerance costs only a polynomial in $1+k$ by \eqref{ax:eq:S10} and $\sum_{j\ge0}(1+k+j)^a e^{-cj}\lesssim_a(1+k)^a$ for $a>0$. This proves \eqref{M:eq:poly}.\Fin

\axstep{R13}{Position tails} For fixed $k$, $0\in D$ and the shell hypotheses of \ref{a:R06}, multiply \eqref{M:eq:poly} by $Ce^{-cB^3}$, $B\ge1$, for a high point beyond $B$ or a point there scoring at least $-C_1\sqrt B$ relative to zero (possibly outside $D$ within the shell range). Apply \ref{a:R13} with path sums from \ref{ax:a:R09} in place of candidate sums. The total displacement in score is still $O(\sqrt{\max(h,a_2,\ldots,a_b)})$. Halve distance thresholds for closures. The same H\"older exponents $(4,2,4)$ allow any common nonnegative weight $Z$ invariant under gap insertions at cost $\|Z\|_2$.
\axstep{R14}{Simultaneous bounds for many shells}
{For an integer $N_0\ge1$ take $u_j=2^j v_0$}, $0\le j<N_0$, $v_0\ge h$ and any fixed number of centers within $O(v_0)$ of marks. {Let $Y'_j:\Omega\to[1,\infty)$ be} one plus the sum over centers $a$, colors and signs of absolute centered count suprema divided by $\sqrt{u_j/h}$. Allow a fixed number of affine cuts and finitely many caps in $u_j/2<|u-\omega^\top a|\le u_j$, including the inner half for $j=0$. {For fixed $k$ and any fixed $K>0$, choose $A_0>0$ sufficiently large depending on $K$ and the fixed model parameters. Then}
\[
 \E\sum_{\mathcal I}\one_{\mathcal N_k}
      \oneb{\sum_{j<N_0}Y'_j>A_0N_0}
                         \le C_K P_*2^{-K N_0}.               \tag{J-G.36}\label{ax:eq:G.36}
\]
For growing $k$ include the factor $(1+k)^B$ of \eqref{M:eq:poly}. Indeed a gap shift of width $g$ changes the sum by $O(\sum_{u_j\gtrsim g}\sqrt{g/u_j})=O(1)$. On a path with a large output sum add a stage of width $u_{N_0-1}$. The net and independent residue classes following \eqref{eq:G.28} bound the exponential moment of the supremum over centers in its enlarged box by $C^{N_0}$. Hence for large $A_0$ the exceptional indicator times $2^{KN_0}$ has all the finitely many bounded moments required in \ref{ax:a:R09}.

\setcounter{section}{0}
\renewcommand{\thesection}{T\arabic{section}}
\renewcommand{\theHsection}{extraT.\arabic{section}}
\section{Selection in an independent direction}\label{sec:even}
{For an independent direction with law $\pi\in\mathcal P(\sph^{d-1})$, possibly atomic, write $\mu_n^\pi\in\mathcal P(\R^d)$ for the law of the selected point in the reference model.} By rotational invariance and Lemma~\ref{lem:selection}, the probability of nonuniqueness is constant over directions with spherical average zero.
\begin{corollary}[Optimal rate for an independent direction]\label{pr:symmetric}
For every independent direction the radius has the same law as $|U_n|$. For $\pi$ symmetric about the origin and each fixed $q\ge0$, uniformly in $\pi$,
$\|\mu_n^\pi-\mu_*\|_{(q)}\asymp W_1(\mu_n^\pi,\mu_*)\asymp n^{-2/3}$.
\end{corollary}
The radius law is constant over fixed directions by the same invariance. To obtain a translation-equivariant kernel on every compact set, break ties among support points by a second uniform direction, using the measurable maximum theorem and Lemma~\ref{lem:selection}. For symmetric $\pi$, joint sign reversal of $K_n$ and the direction preserves their law, so $\mu_n^\pi$ is symmetric. Apply \eqref{O:eq:utv} and use parts (i) and (iii) of Theorem~\ref{thm:sharp} for the lower bounds. The proof of \eqref{O:eq:utv} uses the local estimates of Supplement~\ref{sec:evennew} independently of this corollary.

% ===== supplement/S07_diameter =====
\section{Local perturbations of the response curve and distributional error}\label{sec:driftproof}
In the notation of Section~\ref{sec:drift}, include the endpoint $\alpha=2$. {\msrevisioncolor Define $b_0:\R\to\R$ by $b_0(t)=b(t)\chi(t)$ and write $b(w,t)=b_0(t)$ on $\sph^{d-1}\times\R$, independently of $w$. Put $G_n=X_n$ as in \eqref{eq:M0}.} {For $z\in[-1/4,1/4]$ write $\PP_z,\E_z$ for the joint law and expectation of the sample and the independent uniform direction at response coefficient $z$. For $|c|\le1/4$ let} $\mu_{n,c}$ and $\bar\mu_{n,c}$ denote the vector and radius laws for $\E_c[D\mid V,X]=-X-c\,b(V,X)$, and put $\rho_{n,c}=W_1(\bar\mu_{n,c},\Law(|U_*|))$.
\begin{proposition}[Nonlinear response terms determining the error in the radial law]\label{pr:responsecompare}
Choose $b$ and the scale $a_n$ from either row of the following table. Define functions involving logarithms to vanish at zero.
\[
 \begin{array}{c|c|c}
 b(w,t)&a_n&p\\ \hline
 t|t|^\alpha\chi(t),\quad 0<\alpha\le2 & r_n^\alpha &1+\alpha\\
 t^3\log(1/|t|)\chi(t)&r_n^2\log(1/r_n)&3
 \end{array}
\]
For every $c$ the limiting law of $U_n$ is $\mu_*$. {For $f:[0,\infty)\to[0,1)$ given by $f(r)=r/(1+r)$} there exists $K_{d,p}>0$ such that
\[
 \E_c f(|U_n|)-\E_0 f(|U_n|)=-cK_{d,p}a_n+o(a_n).
 \tag{Dr1}\label{eq:Dr1}
\]
For fixed distinct $c,c'$ and any fixed $q\ge0$,
\[
 \|\mu_{n,c}-\mu_{n,c'}\|_{(q)}=O_q(a_n),\qquad
 W_1(\bar\mu_{n,c},\bar\mu_{n,c'})\asymp a_n .
 \tag{Dr2}\label{eq:Dr2}
\]
\end{proposition}
\begin{proof}[Proof of Proposition~\ref{pr:responsecompare}]
{\msrevisioncolor Put $e=r_n$ and use} a common direction for {the selections $U_{n,R}\in\overline B(0,R)$ over all radii} $1\le R\le1/(2e)$. For $|z|\le1/4$ the proof of \eqref{eq:P4} applies under $\PP_z$, since the mean score is at most $-(1-|z|)\kappa|x|^2$ by $|b_0(X)|\le|X|$ and the band counts are unchanged. {For measurable $F:\R^d\to\R$ with $|F(x)|\le(1+|x|)^q$, differentiating the product of sign probabilities on the relevant band gives $A_R:[-1/4,1/4]\to\R$ in terms of the scaled likelihood score $S_R=S_R(z)\in\R$ as follows.}
\[
 A_R(z)=a_n^{-1}\partial_z\E_z F(U_{n,R})
 =\E_z[F(U_{n,R})S_R],\qquad
 S_R=-\frac1{a_n}\sum_{|X_i|\le eR}
 \frac{D_i b_0(X_i)}{1-D_i(X_i+zb_0(X_i))}.
\]
The summands are conditionally centered given the covariates, with denominators bounded below by $3/8$. Thus
$\E_z S_R^2\lesssim n a_n^{-2}\E[b_0(X)^2\oneb{|X|\le eR}]\lesssim R^{2p+1}$
by $X=et$, $ne^3=1$ and integrability of $t^6\log^2|t|$ near zero. For $R\le R'\le2R$ within range we may use $S_{R'}$ in both expectations by centering. The selections agree unless a nonnegative score occurs beyond $R$. Hence $|A_1|\lesssim_q1$ and Cauchy--Schwarz gives
$|A_{R'}-A_R|\lesssim_q R^{q+p+1/2}e^{-c_0R^3}$.
Sum dyadically to the full radius and integrate in $z$ to get both upper bounds in \eqref{eq:Dr2}, using $q=1$ for centered Lipschitz tests. Weak convergence follows by Theorem~\ref{thm:sharp}.

{For fixed $R,z$, define $g_R\in L^2(\sph^{d-1}\times\R,\nu)$ by} $g_R(w,t)=-\sgn(t)|t|^p\oneb{|t|\le R}$. Under $\PP_z$,
$(U_{n,R},S_R)\Rightarrow(\argmax_{|x|\le R}G(x),W(g_R))$.
Indeed $-b_0(et)/(ea_n)\to g_R$ boundedly on the band and the denominators are $1+O_R(e)$. Thus \eqref{eq:M0} and $ne^3=1$ give summands of order $O_R(e)$, limiting covariance the Gram matrix of $h_x,g_R$ in $L^2(\nu)$ and a score drift change $O_R(a_n)$. Apply the joint central limit theorem, \ref{a:R06} as in \ref{a:M68}, and uniqueness by Lemma~\ref{lem:exist}. For $F(x)=f(|x|)$ the second moment and dyadic bounds allow integration over $z$ followed by $R\to\infty$ along dyadic radii. Replacing the Gaussian ball maximizer by $U_*$ costs $o(1)$ by \eqref{eq:P4} and $\|g_R\|_2=O(R^{p+1/2})$. Hence
\[
 a_n^{-1}(\E_c-\E_0)F(U_n)\longrightarrow c\lim_{R\to\infty}\E[F(U_*)W(g_R)].
\]
For $0\le A<R$ put {$k=g_R-g_A\in L^2(\nu)$} with $g_0=0$. Then
$-\langle h_x,k\rangle=H(|x|)$ {for the radial function $H:[0,\infty)\to[0,\infty)$ given by}
$H(r)=\tfrac12\int\!\int_A^R v^p\oneb{v<r|w_1|}\dd v\,\dd\sigma(w)$,
{where $w_1$ is the first coordinate of $w$. The function $H$ is nondecreasing and, when $A=0$, strictly increasing since $d\ge2$.} {Put $Z=W(k)/\|k\|_2$. The real field $G^\perp(x)=G(x)+ZH(|x|)/\|k\|_2$ on $\R^d$ retains the deterministic drift and is independent of $Z$. Conditional on this field, maximize $G^\perp(x)-ZH(|x|)/\|k\|_2$.} Adding two optimality inequalities shows the maximizing radius is nonincreasing in $Z$ almost surely, as equality of the two $H$ values makes both points optimal at both parameters. For $A=0$ the radius tends to zero as $Z\to+\infty$ by comparison with the origin since $G^\perp$ is bounded above, and is positive almost surely by Proposition~\ref{pr:density}. By the independent-copy identity, the conditional covariance of $F(U_*)$ with $Z$ is nonpositive, strictly so for $A=0$. The finite limit before multiplication by $c$ is at most $\E[F(U_*)W(g_1)]<0$. Its negative gives $K_{d,p}$ in \eqref{eq:Dr1}. Subtract at $c,c'$ and use $\Lip(f)\le1$ for \eqref{eq:Dr2}.
\end{proof}

By rotation invariance and radial coupling, $\Delta_n=\rho_{n,c}$. For $0<\alpha<2$ and for the logarithmic perturbation, $a_n/r_n^2\to\infty$. For fixed $c\ne0$, the triangle inequality, \eqref{eq:Dr2} at $c'=0$ and $\rho_{n,0}=O(r_n^2)$ thus give Theorem~\ref{thm:drift}. For the logarithmic term the second derivative near zero, $6t\log(1/|t|)-5t$, has modulus $O(s\log(1/s))$, giving every stated H\"older exponent. For $\alpha=2$, \eqref{eq:Dr2} gives the endpoint comparison in Section~\ref{sec:drift}.

% ===== supplement/S09_coordinates =====
\section{Gaussian covariates and projective selection}\label{sec:gaussprep}\label{sec:geo}
In the model of Section~\ref{sec:model}, denote the search region by {$\mathcal B$ and factor $\Sigma_0=LL^\top$. With invertible $L,M\in\R^{d\times d}$, $\gamma\in\R^d$ and positive scalars $A,B,c,\ell$, use}
\[
 M=L^{-\top},\quad \gamma=M^\top a,\quad A=f(0)\E R,\quad B=m'(0)d/\E R,\quad
 c=2A/B,\quad {\ell=B^{-1}c^{-1/3}} .
\]
By Gaussian regression $L^{-1}V_0=R\omega$ with $R,\omega,Z$ independent and $\omega\sim\sigma$. Since $MM^\top=\Sigma_0^{-1}$, take {$Y_*=\ell U_*\in\R^d$, $U=MY_*\in\R^d$} by isotropy. Thus $p_U$ is Schwartz by Proposition~\ref{pr:density}. {The coordinates $\delta=\beta-\beta_0$ and $y$ range over neighborhoods of zero in $\R^d$ where both denominators are positive. The map $y=L^\top\delta/(1-a^\top\delta)$ has inverse $\delta=My/(1+\gamma^\top y)$, and}
\[
 V^\top\beta-X=V_0^\top\delta-(1-a^\top\delta)Z
       =\frac{R\omega^\top y-Z}{1+\gamma^\top y}.               \tag{G4}\label{eq:G4}
\]
Open cells correspond under this map. The new intercept $s=Z/R$ has {ordinary and sign-weighted densities $p:\R\to[0,\infty)$ and $q:\R\to\R$ relative to $\dd\sigma\,\dd s$, with $|q|\le p$, given by}
\[
 p(s)=\E[R f(Rs)]=A+O(s^2),\qquad
 q(s)=-\E[R f(Rs)m(Rs)]=-ABs+O(|s|^3).                        \tag{G5}\label{eq:G5}
\]
The Taylor bounds for $f,fm$ extend globally by boundedness and $\E R^4<\infty$ suffices. Take $b$ small with $|\gamma|b\le1/16$ and $|y|\le b$ mapping into $\mathcal B$. The loss $\E[|m(Z)|\oneb{\oneb{V^\top\delta>Z}\ne\oneb{0>Z}}]$ is continuous by null boundaries and positive off zero by full support. Outside the image of $|y|<b/2$ in $\overline{\mathcal B}$ its infimum is positive. By \ref{a:R06} (expected uniform deviation $O(\sqrt n)$) and bounded differences all maximizing cells lie within $|y|<b$ except on probability $Ce^{-cn}$, at cost $O(r_n^{-1}e^{-cn})$.

We next account for the change in selection direction. In coordinates $x=y/r_n$, let $K$ be the closed maximizing set in the sense of Section~\ref{sec:setting} for $|x|<H=b/r_n$, with $R_K=\max_K|x|$, $D_K=\diam K$. {The maps $H_{r_n},F_{r_n}:\overline B(0,H)\to\R^d$ given by $H_{r_n}(x)=x/(1+r_n\gamma^\top x)$ and $F_{r_n}=MH_{r_n}$ are uniformly bi-Lipschitz. The localized set in the original normalized coordinates is $F_{r_n}(K)$.}

{For the global bijection $T_K:\R^d\to\R^d$ given by $T_K(w)=w+r_n h_K(w)\gamma$,}
\[
 h_K(w)-T_K(w)^\top H_{r_n}(x)
 =\frac{h_K(w)-w^\top x}{1+r_n\gamma^\top x}\ge0\qquad(x\in K).
\]
{\msrevisioncolor Let $G\sim N(0,\II_d)$ be independent of the sample and set $v=M^\top G\in\R^d$. The selection is almost surely $F_{r_n}(p_K(T_K^{-1}v))$, where $p_K(w)=p_K(w/|w|)$ for $w\ne0$ as in Supplement~\ref{supp:notation}.} Indeed $T_K-\II$ has Lipschitz constant $\epsilon\le r_n|\gamma|R_K\le1/16$, so $T_K$ is bi-Lipschitz onto by contraction, with Jacobian $1+r_n\gamma^\top p_K(w)$ almost everywhere. For {\msrevisioncolor the density $\phi_M:\R^d\to[0,\infty)$ of $v$}, the segment from $w$ to $T_K(w)$ stays outside radius $15|w|/16$, giving
$|\phi_M(T_K(w))\det DT_K(w)-\phi_M(w)|\lesssim r_n|\gamma|R_K(1+|w|^2)e^{-c|w|^2}$.
Hence using ${\msrevisioncolor Y_n=p_K(v)\in K}$ costs $O(r_n|\gamma|R_KD_K)$ conditionally by test oscillation.

For the score $G_n(x)=r_n\sum_i D_i h_x(\omega_i,s_i/r_n)$ apply \eqref{eq:jetcount} with $h=r_n^2/4$, $m=n$, mixing parameter zero and the bounded count ratio of Appendix~\ref{sec:poisson-local}. One box gives $\E R_K\lesssim1$, and the two endpoint boxes give
$\E[(1+R_K)\oneb{r\le D_K<2r}]\lesssim(1+r)^{-2}\sqrt{h/r}$ for $r>C_dh$ (weight exponent three). Summing $2r$ times this bound dyadically and adding $O(h)$ below $C_dh$ gives $\E[(1+R_K)D_K]\lesssim r_n$, hence
\[
  W_1(\Law(U_n),\Law(F_{r_n}(Y_n)))
                  \le C r_n^2 |\gamma|+C r_n^{-1}\exp(-cn).        \tag{G15}\label{eq:G15}
\]

% ===== supplement/S13_correction =====
\section{First-order correction for Gaussian covariates}\label{sec:finish}
On $|s|\le4b$ replace $p,q$ by $A,-ABs$ (Supplement~\ref{sec:jets}) and rescale (Supplement~\ref{sec:flatnew}). Both errors are $O(r_n^2)$ in $W_1$. {The nearest-point projection $P_H:\R^d\to\overline B(0,H)$ gives the uniformly Lipschitz extension $\widetilde F_{r_n}=F_{r_n}\circ P_H:\R^d\to\R^d$, which agrees with $F_{r_n}$ on $K$.} Hence, using \eqref{eq:G15},
\[
 W_1(\Law(Y_n),\Law(Y_*))+W_1(\Law(U_n),\Law(\widetilde F_{r_n}(Y_*)))\le C r_n^2 .\tag{G17}\label{eq:G17}
\]
On $|M^{-1}z|\le H/2$, the inverse of $z=t/(1+r_n a^\top t)$ for $t=MY_*$ is $t=z/(1-r_n a^\top z)$ with $|M^{-1}t|<H$. No projected boundary point enters. Thus the rank-one determinant formula and Taylor expansion give
\[
 p_U\left(\frac{z}{1-r_n a^\top z}\right)(1-r_n a^\top z)^{-(d+1)}
   =p_U(z)+r_n b_a(z)+O_N(r_n^2(1+|z|)^{-N}).\tag{G19}\label{eq:G19}
\]
The remainder follows from Schwartz decay since intermediate norms are comparable to $|z|$. The exterior requires $|Y_*|\ge H/3$ and the image is $O(H)$. Integrating against $|F(z)|\le |z|$ and using \eqref{eq:G17} gives the expansion in Theorem~\ref{thm:main} uniformly for $F\in\mathcal F_1$.
\begin{corollary}\label{cor:gauss}
With $C_a$ of Theorem~\ref{thm:main}, $\Delta_n=r_n C_a+O(r_n^2)$, $\rho_n=O(r_n^2)$ and $C_a>0$ exactly when $a\ne0$.
\end{corollary}
Take suprema in this expansion. Schwartz decay gives finiteness, oddness gives the radius bound, and the projection test in Section~\ref{sec:model} gives $C_a\ge\E[(a^\top U)^2]/|a|>0$ for $a\ne0$. For $a=0$, $b_a=0$.

% ===== supplement/S14_comparison =====
\section{Replacing the intercept densities by their leading terms}\label{sec:jets}
{Let $P_0,P_1$ be laws of $(w,T,D)\in\sph^{d-1}\times\R\times\{-1,1\}$, separate from the law of the independent selection direction. Take $P_0$ with} the densities in \eqref{eq:G5}, {and $P_1$ with their leading terms} $A,-ABt$ for $T=Z/R$, $|T|\le4b$, completed arbitrarily elsewhere. Decrease $b$ so the band has probability at most $1/2$ under both. By \eqref{eq:G5}, every mixture $P_v=(1-v)P_0+vP_1$, $0\le v\le1$, {has ordinary and sign-weighted intercept densities $p_v,q_v$ on this band, giving sign densities} $(p_v\pm q_v)/2\asymp1$ there, with $-q_v(t)/t\asymp1$ for $t\ne0$. Put $h=r_n^2/4$. {For selections $U_{n,i}\in\overline B(0,H)$ as in Supplement~\ref{sec:geo} under $P_i^{\otimes n}$, $i=0,1$,} we show
\[
 W_1(\Law(U_{n,1}),\Law(U_{n,0}))\le C r_n^2 .
 \tag{J1}\label{eq:jetW}
\]

We first count boxes near the maximum under Poisson intensity $mP_v$, $m=n-1,n$. Each sign density in $(w,T/r_n)$ is uniformly comparable to $1/h$, allowing constant colors. {\msrevisioncolor Keep $h=r_n^2/4$ and $\delta=r_n$. For $j$ boxes of side $h$ with centers $z_i$ and distance classes $r_i\ge h$, let $\mathcal N$ be the event that all are high at the fixed tolerance of \eqref{M:eq:poly} and $Y$ a nonnegative random weight as there. Set $p_r^\circ=\sqrt{h/r}\in(0,1]$ for $r\ge h$.} Uniformly in classes, phase and $v$, for $a\ge0$,
\[
 \E_{\rm P}\sum_{\rm boxes}\one_{\mathcal N}
          (1+\max_i|z_i|)^a Y\le C_{a,j}\prod_{i=2}^j p_{r_i}^\circ .
 \tag{J2}\label{eq:jetcount}
\]
Indeed $\E_{\rm P}G_n(x)=mr_n\int\!\int_0^{r_n w^\top x}q_v(t)\dd t\dd\sigma(w)\le-c'|x|^2$. A shell of radius $R\le H$ uses mean count $O(R/h)$ with $r_nR\le b$. Thus \ref{ax:a:R13} absorbs the weight by dyadic summation, also allowing an extra nonnegative factor invariant under gap insertions with second moment at most one.
\begin{proof}[Proof of \eqref{eq:jetW}]
For $F\in\mathcal F_1$ {define $\Phi:[0,1]\to\R$ by the expectation of $F$ at the selection under $P_v^{\otimes n}$, averaging also over the direction.} Let $\E_m$ average over $m=n-1$ draws from $P_v$ and the independent direction. {For $J=(w,u)\in\sph^{d-1}\times(-H,H)$ write $U,U^\pm\in\overline B(0,H)$} for the selections in that direction before and after adding $\pm1$ level on $\{w^\top x>u\}$. Differentiating and subtracting $F(U)$ against $P_1-P_0$ gives
\[
 \Phi'(v)=\frac{n r_n}{2}\int_{|u|<H}
    \left\{\Delta p(r_n u)\E_m A_J+\Delta q(r_n u)\E_m B_J\right\}
                       \dd\sigma(w)\dd u ,
\]
where $\Delta p=p_1-p_0$, {$\Delta q=q_1-q_0$, and the sample and direction determine the real variables} $A_J=F(U^+)+F(U^-)-2F(U)$ and $B_J=F(U^+)-F(U^-)$. We show for fixed $\tau\ge0$,
\[
 \int |u|^\tau|\E_m A_J|\dd\sigma(w)\dd u\le C_\tau r_n^2,\qquad
 \int |u|^\tau\E_m |B_J|\dd\sigma(w)\dd u\le C_\tau r_n .             \tag{J4}\label{eq:jetcut}
\]
Let $K$ count the observations with $|T|\le4b$. {\msrevisioncolor Let $R:\mathbb N_0\to[0,\infty)$ be the bounded count ratio of Appendix~\ref{sec:poisson-local} at sample size $m$. For $K=0$ interpret $R(K-1)$ as $R(0)$.}

To express the two differences in terms of score gaps, partition the uniformly shifted open $h$-boxes along $J$. For pieces $I_+,I_-$ on opposite sides let $x,y$ be their local support selections, {$M\in\Z$ their score difference in levels and $\Gamma\in\{0,1\}$ the indicator that both are selected on their respective sides. For the same direction, let $\theta\in\{0,1\}$ indicate preference for $x$ in a tie. Put $\Delta=F(x)-F(y)\in\R$ and define $e_j:\Z\to\{0,1\}$ by $e_j(m)=\oneb{m=j}$ for $j\in\Z$. The positive side wins with indicator} $\oneb{M>0}+\theta e_0(M)$, so
\[
 \begin{aligned}
 A_J&=\sum_{I_+,I_-}\Delta\Gamma\big\{
       (1-\theta)(e_0-e_1)+\theta(e_{-1}-e_0)\big\}(M),\\
 |B_J|&\le\sum_{I_+,I_-}|\Delta|\Gamma\oneb{|M|\le1}.
 \end{aligned}                                                  \tag{J6}\label{eq:jetdiff}
\]
If $x=y$ the difference vanishes. Otherwise the direction density and phase ensure uniqueness and avoid grid faces even after insertion. At distance scale $r$ both $|\Delta|$ and intercept width are $O(r)$. On $\Gamma=1,|M|\le1$ both boxes are high. Absorbing $|u|^\tau(1+r)^N$ by \eqref{eq:jetcount} gives $C_{\tau,N}(1+r)^{-N}r^2p_r^\circ$, summing to $O(r_n)$ for $B_J$ and $O(h^2)$ for $A_J$ on $r\le C_dh$.

For $r>C_d h$, we exploit the adjacent level differences by reserving a positive constant color in a cap about $z_+-z_-$, with midpoint-relative intercepts in $[-c_3r,c_3r]$. For small $c_3,c_4$ and large $C_d$, these planes separate the $c_4r$-neighborhoods of the boxes. {\msrevisioncolor Write $Q=N/\mu\ge0$ for the reserved count $N$ divided by its mean $\mu\asymp r/h$. Inserting one independent point $G$ drawn from the normalized reserved intensity raises $M$ by one and leaves the real variables $F_0=\theta\Delta$ and $F_1=(1-\theta)\Delta$ unchanged.} Mecke's formula as in \eqref{be:count} gives for $j=0,1$
\[
 \begin{aligned}
 &\E_{\rm P}[R(K)F_j\Gamma(e_{j-1}-e_j)(M)]\\
 &\quad=\E_{\rm P}[F_j\Gamma e_j(M)\{Q R(K-1)-R(K)\}]\\
 &\qquad+\E_{\rm P,G}[R(K)F_j e_{j-1}(M)(\Gamma-\Gamma^G)] .
 \end{aligned}\tag{J7}\label{eq:jetshift}
\]
Here $\Gamma^G$ transfers to density $Q$ with input count $K-1$. Since $|Q-1|\lesssim p_r^\circ Y$ for a width-$r$ weight and $|R(K-1)-R(K)|\lesssim m^{-1/2}\lesssim p_r^\circ$, the first term gains $p_r^\circ$.

A change in $\Gamma$ requires a competitor on the same side as one designated box. All three boxes are high in the input since $|M|\le1$ and each score changes by at most one level. Split cut boxes into open parts. For distance class $t<c_5r$ to the nearer designated center, the competitor and nearer box shift identically with unchanged tie priority. Thus they must lie on opposite sides of $J$, giving intercept width $O(t\wedge r)$ for all $t$. By \eqref{eq:jetcount} the cost is bounded by
$C_{\tau,N}(1+r)^{-N}r p_r^\circ\sum_{t\ge h}(t\wedge r)p_t^\circ \lesssim_{\tau,N}(1+r)^{-N}hr$
by dyadic summation. The first term has the same bound since $r^2(p_r^\circ)^2=hr$. Summing over $r$ with $N>2$ gives \eqref{eq:jetcut}. Now \eqref{eq:G5} gives $|\Delta p|\lesssim t^2$, $|\Delta q|\lesssim|t|^3$, hence $|\Phi'|\lesssim n r_n(r_n^2r_n^2+r_n^3r_n)=O(r_n^2)$. Integrate and use duality for \eqref{eq:jetW}.
\end{proof}

% ===== supplement/S15_direction =====
\section{Location averages and reflections for the reference model}\label{sec:evennew}
In \eqref{eq:jetcount} use $m=n$, $A=1/2$, $B=1$ and the reference law on $B(\xi,P)$, $|\xi|\le1$, $8\le P\le H=b/r_n$ (the drift bound holds up to $H+1$). Let $r,s$ be dyadic classes of the maximizing set's diameter and two-ball covering radius, starting with $[0,2h)$. Every point lies within $4s$ of a diametral endpoint, since the covering balls either separate the endpoints or the diameter is at most $4s$. Count the endpoint boxes and, for $s>C_dh$, a third box at distance $\asymp s$ from the nearer endpoint by minimality of the covering radius. Use one box for $r=O(h)$, allowing $O_d(h)$ errors in distances. This gives the count bound
\[
                  C p_r^\circ p_s^\circ.                       \tag{G24}\label{eq:G24}
\]
For changes between nested radii $8\le P'\le P\le2P'$ a point beyond $P'-1\ge P/3$ must match or beat zero, gaining $Ce^{-cP^3}$ in either count by \ref{ax:a:R13}.
\subsection{Averaging over the center}
In relative coordinates {let $\Lambda$ be the law of a finite marked Poisson configuration $N$ with intensity} $A\,\dd\sigma(w)\dd t/(2r_n^2)$ per sign on $|t|\le P+2$, split into constant colors of total proportion $\zeta=1/8$ and a residual color. Let $\psi$ be a smooth density supported on $|\xi|\le1$. {Translating the center to $\xi$ changes only the density. Take a measurable test $f:\R^d\to\R$ that is bounded or satisfies $|f(x)|\le1+|x|$ as in Supplement~\ref{L:sec:stable}.} {Let $K_P(N)\in\mathcal K_d$ be the relative maximizing set. Define the nonnegative configuration density $p_\xi$, the averaged test $\mathcal F_N:\R^d\to\R$ and the weights $J_j\ge0$ by}
\[
 p_\xi(N)=\prod_{i\in{\rm res}}\frac{1-\zeta-r_n D_i(t_i+w_i^\top\xi)}{1-\zeta},
 \quad \mathcal F_N(y)=\int\psi(\xi)p_\xi(N)f(y+\xi)\dd\xi,\quad
 J_j=\|\nabla^j(\psi p_\cdot)\|_1 .\tag{G25}\label{eq:G25}
\]
Indeed, under $p_\xi\dd\Lambda$ the absolute intercept is $t+w^\top\xi$. Summing over signs removes $\xi$, so for fixed size use the bounded factor $R_n(k)$ of Appendix~\ref{sec:poisson-local} with band probability $2A r_n(P+2)\le1/2$, unchanged by reflections.

With weight $J_j$, \eqref{eq:G24} retains both distance factors and the annulus gain at cost $C_j(1+P)^{j/2}$ (use the larger band when nesting). Indeed, on a complex polydisc of radius $c/\sqrt P$, the ratio to $p_\xi$ has factors $1+g$ with $\E g=0$ by sign cancellation and $|g|\lesssim r_n/\sqrt P$. As in \ref{a:M71}, the product has bounded fourth moment since the mean count is $O(P/r_n^2)$. Hence $\|\partial^jp_\xi/p_\xi\|_4\lesssim_j P^{j/2}$ by Cauchy's formula under $p_\xi\dd\Lambda$. These residual weights are invariant under constant-color insertions. Apply \eqref{eq:jetcount} after $L^2$ normalization and integrate in $\xi$. For unmarked data average over marks before taking absolute values. Changing reference to the unmarked law at zero cancels its density on integration.

\subsection{Successful reflection and failure at every scale}
To gain a positive power in each small diameter class, try reflections about a center at several radii. Let $r$ be sufficiently small and set $P=C_0(1+\log(1/r))^2$. Since $r\ge h$, for large $n$ we have $P\le H$. If $K=K_P(N)$ has diameter class $r$, then
\[
     \mathcal A(K)={\{z\in\R^d:K\subset B(z,4r)\}}
\]
has volume comparable to $r^d$. Choose the reflection center $z$ uniformly on this set. Given the first box, within distance $Cr$ of it the distribution is dominated by $C r^{-d}$ times Lebesgue measure. For $|z|>P/3$ the first high box has distance at least $P/4$ from zero, so \ref{ax:a:R13} gives $C p_r^\circ p_s^\circ e^{-cP^3}$. Otherwise $|z+\xi|\le P/2$. This margin keeps the widest band of width $CU$ and its enlargement within $|t|\le P+2$.

Partition the hyperplanes for nested reflections into bands. {Use positive bandwidths $u_j=2^j u_0$ for $0\le j\le m$, where $u_0=C_1r^{3/4}$ and $U=u_m\le r^{1/4}<2u_m$.} For small $r$ we have $m\ge1$ and all designated boxes, at most three, lie in $B(z,u_0/4)$. In terms of $|t-w^\top z|$ take band zero as $[0,u_0]$ and band $j$ as $(u_{j-1},u_j]$. For every observation in each such band apply
\[
                     (t,D)\longmapsto(2w^\top z-t,-D).           \tag{G27}\label{eq:G27}
\]
For paired constant-intensity colors reverse the sign keeping the color index. Map residual colors to residual colors. These band operations are commuting involutions preserving $\Lambda$. Denote simultaneous reflection from band zero through band $k$ by $R^{[k]}$. In $B(z,u_k)$ score differences are reflected by $x\mapsto2z-x$.

At fixed $z$, use \eqref{eq:env34} in the search ball with $K_0=20$ and {$m_-$ the maximum level relative to $z$ on the open regions in $B(z,u_0)$.} Let $I$ be the largest successful scale index $1\le k\le m$, meaning that $d_k>0$, or $\infty$ if all trials fail. On $I=k$ the involution $R^{[k]}$ preserves each $d_j$ for $j\ge k$, {hence preserves $I$. Thus for fixed $z$, $R^{[I]}$ maps the successful configurations involutively onto themselves.} The envelope excludes all exterior maximizers in both orientations. Thus the maximizing set becomes $2z-K$ and the admissible center volume is unchanged.

If all designated boxes lie in $B(z,u_0/4)$, the bound in \eqref{eq:G24} for failure at every scale ($I=\infty$) gains a factor $Cr^\eta$ for some $\eta>0$, even after averaging over centers.
Fix $\xi$ and dominate the center distribution as above. Require the designated boxes to meet the maximizing set in the search ball and keep their prescribed distances. Drop any further restriction on the shape of $K$. Use the one-center argument of \eqref{eq:poisson36} under $p_\xi\dd\Lambda$ with $v_0=u_0$, $H=P$, $U=u_m$, center $z+\xi$ in absolute coordinates and $\mathcal L=D$ the search ball. Its interior contains the $U$-ball about this center, $P\sqrt U\le1$, and the dominating kernel has bounded mass per sequence. On this event $m_-$ is globally maximal. By definition $\oneb{I=\infty}\le\exp(-\sum_{k=1}^m X_k)$.

To verify the change of intensity in \eqref{eq:poisson36}, use \eqref{eq:jetcount} for the initial mass. The integer jumps have size one and the sign intensities contain constant colors of order $h^{-1}$. In \eqref{eq:G.28} the signed mean is $O(Pu_j/r_n)=O(\sqrt{u_j/h})$. The net argument of \ref{ax:a:R14} bounds the exponential moment of the deviation sum by $C^{m+1}p_r^\circ p_s^\circ$ by taking the exponential itself as the weight at width $U$. The layers of \ref{a:R42} fit in the band, raise every designated box equally and preserve the retained conditions. Their count ratios and effects on later margins are therefore bounded as in \ref{a:R14}. Applying \eqref{eq:rem36} gives the factor $Ce^{-\gamma m}\lesssim r^{\gamma/(2\log 2)}$.
\subsection{Change in likelihood under reflection}
On success put $N'=R^{[I]}N$, $p=p_\xi(N)$ and $p'=p_\xi(N')$. Each reflected residual point contributes $-2r_nD w^\top(z+\xi)/(1-\zeta)+O(r_n^2(1+P)^2)$ to $\log(p/p')$ by \eqref{eq:G25}. Thus
\[
 |p-p'|\le(p+p')|\log(p/p')|
 \lesssim (1+P)^C\sqrt U\{pY(N)+p'Y(N')\}.\tag{G30}\label{eq:G30}
\]
Indeed $Y$ is one plus the normalized deviation for the first box's width-$CU$ band. The residual count and $\sum D w$ have means $O(U/r_n^2)$ and $O(PU/r_n)$, with fluctuations bounded by $C\sqrt U Y/r_n$. Take suprema over affine cuts for the random center and width, representing coordinate multipliers by integrals over upper sets. Apply this argument in each orientation separately, changing variables back in the image term.

% ===== supplement/S16_sample_size =====
\section{Rescaling sample size and recovering fixed-sample expectations}\label{sec:flatnew}
For the absolutely continuous symmetric direction in \eqref{eq:jetW}, Proposition~\ref{pr:density} allows Poissonization and its reversal at unit intensity multiplier for $O(n^{-1})$ in $W_1$ since $|F(z)|\le|z|$ for $F\in\mathcal F_1$. {\msrevisioncolor Recall $c=2A/B>0$ from Appendix~\ref{sec:geo}. For large $n$, let $m$ be a nearest integer to $cn$ and set $s'=Bs\in\R$, $x'=B(m/n)^{1/3}x\in\R^d$.} This preserves predictions and direction, giving intensity $(cn/2)\dd\sigma(w)\dd s'$ and conditional sign mean $-s'$ on $|s'|\le Bb$. Extend to the reference model with multiplier $cn/m$ and restore radius $m^{1/3}/2$ from $Bb m^{1/3}$ at exponentially small cost by \eqref{eq:P4}. Replacing $cn/m$ by one costs $O(m^{-1})$ by the uniform derivative and approximation bounds of Proposition~\ref{pr:density}. Return to size $m$ and use Corollary~\ref{pr:symmetric}. Since {$B^{-1}(n/m)^{1/3}=\ell+O(n^{-1})$} and $\E|U_*|<\infty$, \eqref{eq:jetW} now gives the first bound in \eqref{eq:G17}, completing Theorem~\ref{thm:main}.

\begingroup
\setcounter{section}{0}
\renewcommand{\thesection}{L\arabic{section}}
\renewcommand{\theHsection}{selL.\arabic{section}}
\providecommand{\ind}[1]{\mathbf 1_{\{#1\}}}
\providecommand{\wt}{\widetilde}
\providecommand{\diam}{\operatorname{diam}}
\providecommand{\osc}{\operatorname{osc}}
\providecommand{\co}{\operatorname{conv}}
\providecommand{\QQ}{Q^\sigma}
\providecommand{\bE}{\mathcal E}
\providecommand{\bT}{\mathcal T}
\providecommand{\bG}{\mathcal G}
\providecommand{\PPc}{\mathbb P_c}
\providecommand{\Ec}{\mathbb E_c}

\section{Two-ball coverings and comparison of selection rules}\label{L:sec:stable}
We bound \eqref{eq:corelift99} directly. {For $K\in\mathcal K_d$, let $c(K)\in\R^d$ be the center of its smallest enclosing ball and put $T(K)=K-c(K)$. The diameter and the least common radius of two closed balls covering $K$ are
\[
 q(K)=\diam K,\qquad
 t(K)=\inf_{a,b\in\R^d}\max_{x\in K}\min\{|x-a|,|x-b|\}.
\]
Both maps $\mathcal K_d\to[0,\infty)$ are Lipschitz in Hausdorff distance, with constants $2$ and $1$, respectively, by the triangle inequality. The midpoint identity gives uniqueness of $c(K)$, and compactness and uniqueness give continuity. Thus $T:\mathcal K_d\to\{K\in\mathcal K_d:c(K)=0\}$ is continuous as well.}
Henceforth $h=n^{-2/3}$, $\delta=\sqrt h=r_n$, and $t_i=X_i/\delta$, and $S(x)=S_n(\delta x)$ denotes the open-cell score. It corresponds to \eqref{eq:M0} through $\delta\{S(x)-S(0)\}=X_n(x)$.
Denote the cutoff constant for $F_R$ in the main text by $H_*>2b_*+1$. Thus $F_R(x)=\exp(R^2\min(|x|,H_*R))$ and $D_R=\E F_R(U_*)$.

\subsection{Small diameters}
{\msrevisioncolor Write $q,t$ for the class labels of $q(K),t(K)$, respectively. The label $u=2^jh$, $j\in\mathbb N_0$, denotes $[u,2u)$, enlarged to $[0,2h)$ for $j=0$. Set $p_u=\sqrt{h/u}$ for $u>0$. The truncation at one in Appendix~\ref{N:sec:boxes} agrees for $u\ge h$.} Grouping a fixed number of classes accounts for the factor four in the mesh of Supplement~\ref{sec:evennew}. By \eqref{eq:G24} the expected count of the required boxes is at most $Cp_qp_t$, with an extra $Ce^{-cP^3}$ for changes on doubling radius $P$.

For small $q$ take any shape event $A$ in the joint diameter and covering-radius class $(q,t)$ and absorb $\one_A$ into $D_T$ of \eqref{eq:corelift99}. For even $f$, symmetry of $({c(K_n)},T_n)$ allows us to replace $D_T$ by $(D_T+\iota_\#D_{-T})/2$, {where $\iota:\R^d\to\R^d$ sends $x$ to $-x$.} Only the joint class needs to be reflection invariant. Translating the symmetrized kernel by $c(K)$ {gives $D_K\in\mathcal M(\R^d)$. Writing $D_K(g)=\int g\dd D_K$ for integrable real tests, we have}
\[
 |D_K(g)|\le w\Lip_{\co K}(g),\quad w=2q,\qquad
 D_{2z-K}(g)=D_K(g(2z-\cdot)).
\]
For $|f(x)|\le1+|x|$ the center integral is $R_n(k)D_K(\mathcal F_N)$, with derivatives of order $j\le2$ of $\mathcal F_N$ bounded by $C(1+P)J_j$ on $|y|\le P+2$ by \eqref{eq:G25}. Average over $z\in\mathcal A(K)$ as in Supplement~\ref{sec:evennew}. On success, pair $K$ with $K'=2z-K$. {Using the real functions $\mathcal F_N,V:\R^d\to\R$, we obtain the following sum before the common count factor.}
\[
 D_K(\mathcal F_N+\mathcal F_N(2z-\cdot))+D_{K'}(V),\qquad V=\mathcal F_{N'}-\mathcal F_N .
\]
The first test has zero gradient at $z$, hence Lipschitz constant $O((1+P)qJ_2)$ on $\co K\subset B(z,4q)$. For $V$ use a first difference of step $b=U^{1/4}$ with error $O((1+P)b[J_2(N)+J_2(N')])$. By \eqref{eq:G30} and \eqref{eq:G24} the paired cost is at most $C(1+P)^C w p_qp_t(q+\sqrt U/b+b)$.
On failure, Cauchy--Schwarz at fixed $\xi$ with the box count and dominating center measure keeps both distance factors. The squared log-gradient costs a polynomial in $P$ by \eqref{eq:G25}, while failure gains $q^{\eta/2}$ after the square root. Centers $|z|>P/3$ and successive outer annuli up to $P_n=C(1+\log n)^2$ cost $O(wp_qp_t e^{-cP^3})$ by the annulus estimate with $J_1$. The remaining error is $O_M(h^M)$ by \eqref{eq:P4}. With $P=C'(1+\log(1/q))^2$, $U\asymp q^{1/4}$ and $\gamma=\min(1/16,\eta/2)$, for even tests this gives
\begin{equation}
 \mathcal D_n(f;A)\le C q p_qp_t(1+|\log q|)^C q^\gamma+O_M(h^M).
 \label{L:eq:onescale}
\end{equation}
\section{Distance sums on finite grids}\label{L:sec:face}
{On a finite grid $\Lambda\subset\R^d$ define $h_x:\sph^{d-1}\times\R\to\{-1,0,1\}$ by $h_x(\omega,l)=\ind{\omega^\top x>l}-\ind{0>l}$. Let $W:L^2(\nu)\to L^2(\Omega)$ be isonormal for $\nu(\dd\omega\dd l)=\sigma(\dd\omega)\dd l/2$. For the field $W(h_x)+\mu(x)$ with $\mu:\Lambda\to\R$, $\Lip(\mu)\le CP$,} {\msrevisioncolor let $T_J=[1]_J\ge0$ denote the tie density times the conditional probability of maximality for $\varnothing\ne J\subseteq\Lambda$.} Changing the reference point has absolute Jacobian one. {\msrevisioncolor Write $T_{y_1\cdots y_k}=T_{\{y_1,\ldots,y_k\}}$ for distinct grid points. Put $p_y=T_{\{y\}}$} {and $A_r=P+r^{-1/2}$ for $r>0$. For $y,z\in\Lambda$ define $d_{y,z}:\Lambda\to[0,\infty)$ by $d_{y,z}(w)=\min(|w-y|,|w-z|)$, abbreviated $d(w)$ for fixed $y,z$. Set $\chi_r(t)=1\wedge(t/r)$ for $\chi_r:[0,\infty)\to[0,1]$.} Apply \eqref{eq:gridcharge18} with $I=(y)$ and $X=0$, first with $k=2$, $r_2=l$, then with $k=3$, $(r_2,r_3)=(l,s)$. Summing over distinct points gives
\begin{equation}
 \sum_z\chi_l(|z-y|)\left(T_{yz}+A_s^{-1}\sum_w{\chi_s(d_{y,z}(w))}T_{yzw}\right)
 \le C A_l p_y \qquad (l,s>0).\label{L:eq:finalsum}
\end{equation}
Thus a lower bound by a fixed multiple of a scale allows us to omit the corresponding weight.
\section{Comparison of selection rules conditional on shape}\label{L:sec:reduce}
By \eqref{eq:kernel-conditional}, $\E[F(Y_n^Q)\mid T_n]=\int g_{T_n}(x)Q(T_n,\dd x)$. Since $T_n$ is compact and $g_T$ is measurable in $T$ and Lipschitz in $x$, the measurable maximum theorem gives a measurable maximizer of $g_{T_n}$ on $T_n$. Translating it by ${c(K_n)}$ gives \eqref{eq:selection-gain}. {\msrevisioncolor For $A=\{t(K_n)\ge h^{\kappa_*}\}$, with $t(K_n)$ the actual covering radius in Appendix~\ref{L:sec:stable}, we bound $\mathcal D_n(F;A)$ directly by \eqref{eq:corelift99}.} After aggregation on three cubes each signed kernel gives a linear combination of two differences along the long edges of a triangle. {\msrevisioncolor On $A^c$} we use \eqref{L:eq:onescale} or project onto the diameter endpoints (Corollary~\ref{L:cor:reduce}).
\begin{theorem}[Range admitting three separated points]\label{L:th:away}
For every sufficiently small fixed $\kappa_*>0$ and all sufficiently large $R$,
\begin{equation}
 \limsup_{n\to\infty}h^{-1}\mathcal D_n(F_R;\ t(K_n)\ge h^{\kappa_*})\le CR^2D_R .
 \label{L:eq:partial}
\end{equation}
For the same $\kappa_*$, there are $\eta_0,s_0>0$ such that for $h^{\kappa_*}/2\le s\le s_0$ and even tests,
\begin{equation}
 \sup_{\Lip(F)\le1}\mathcal D_n(F;\ s\le t<2s,\ t\ge h^{\kappa_*})
 \le Ch s^{\eta_0}.
 \label{L:eq:distance}
\end{equation}
\end{theorem}

We compare the Gaussian three-point tie densities under reflection and control the conditional law of the local cutting hyperplanes, which the scores alone need not determine. We then impose two integer gaps and sum over distances. Marked points are points designated to tie. Throughout, $C,c$ may depend on $d,H_*$ unless otherwise indicated.

\section{Local conditional means and differences of three-point tie integrals}\label{L:sec:local}
{Use the grid $\Lambda\subset\R^d$ in a radius-$P$ ball} ($P\ge4$) with mesh $a$, $M=2+P+\log(1/a)$ and mean $-|x|^2/(4d)$ plus an affine term of slope $O(P)$. Write {$X\in\R^{\Lambda\setminus\{y\}}$ for the increments from $y$ before pinning, $A=\Cov(X)^{-1}$}, $L_w=T_{yzw}/T_{yz}$, and $\partial_S$ for {differentiation at $t=0$ under the tilt proportional to $e^{tS}$ for a jointly Gaussian score $S$. For $\beta\in\R^d$, take $S_\beta=W(\dot b)$ with $\dot b(w,l)=2d\,w^\top\beta$ on planes meeting the ball and zero elsewhere. Then $\dot b\in L^2(\nu)$ and $\langle h_x-h_y,\dot b\rangle=\beta^\top(x-y)$.}

Under the maximal tie at $y,z$ {let $I\subseteq\Lambda\setminus\{y,z\}$ index the inner increments and define $m:\R^I\to\R$ by $m(X_I)=\Ec[S\mid X_I]-\Ec S$ on their support}, $G=\|\nabla m\|_{\mathfrak H^{-1}}$ as in \eqref{ax:eq:E13}. For $w\in I$, $\partial_S L_w=L_w\E_{yzw}m$ by differentiation, with continuous regression up to the face by Gaussian domination. For {$\psi:\Lambda\to[0,\infty)$ vanishing off $I$} put $B=\sum_w\psi_w L_w$. Then
\begin{equation}
 \Big(\sum_w\psi_w|\partial_S L_w|\Big)^2\le B\sum_w\psi_wL_w\E_{yzw}m^2
 \lesssim B(B+\|\psi\|_A)\|G\|_4^2 .\label{L:eq:master100}
\end{equation}
Indeed apply Cauchy--Schwarz and \eqref{eq:weightedface} with $q=0,F=m^2$. The pinned precision is the free block of the original precision $A$, so $|\partial_\psi m|\le\|\psi\|_A G$ by $\mathfrak H\preceq A_{II}$, and \eqref{ax:eq:E17} gives $\|m\|_4\le8\|G\|_4$ (finite by \eqref{ax:eq:E13} and \eqref{eq:E9}). The same proof applies to any mean and any fixed positive variance slope.

On a grid invariant under $\iota(x)=y+z-x$, interpolate linearly from $\mu_0(x)=-|x|^2/(4d)$ to $\mu_1=\mu_0\circ\iota$. Reflection preserves the increment law of the noise and exchanges the pins. Hence $T_{yz}^1=T_{yz}^0$ and, with $w$ fixed,
$|T_{yzw}^1-T_{yzw}^0|\le T_{yz}^0\int_0^1|\partial_\theta L_w^\theta|\dd\theta$.

\section{Gaussian comparison retaining information on cutting hyperplanes}\label{L:sec:raw}
\begin{lemma}\label{L:lem:raw}
Suppose the three grid points $J=\{y_1,y_2,y_3\}$ have minimum separation at least $cs$, and put $U=\bigcup_i\{(w,l): |l-w^\top y_i|\le C_1 u\}$. Assume $0<a<u^2$ and $\sqrt u\ll s$. The distance from the ball to the origin is at most $CP$.
{For $\theta\in[0,1]$ and $m_0\in\R^d$, shift the Gaussian noise to mean} $b_\theta(w,l)=-l+\theta w^\top m_0$, $|m_0|\le CP$ on hyperplanes intersecting the ball. Extend this formula to all of $U$ and to hyperplanes intersecting the neighborhoods of radius $\sqrt u$ about the marked points. This adds only independent noise outside both the ball and $U$, so the joint law of the conditioning variables and observations is unchanged.
The extended mean still has norm at most $CP^{3/2}$. {For $g\in\mathcal H=L^2(\nu)$ put $W_\theta(g)=W(g)+\langle b_\theta,g\rangle$, extending the mean by zero elsewhere. Represent $W_\theta|_U$ by its coordinates in a fixed orthonormal basis of $L^2(U,\nu)$.} Conditional on the three-point tie and all upper bounds, for any common measurable {function $V:\R^{\mathbb N}\to[-1,1]$},
\begin{equation}
 \left|\E_{J,1}V(W_1|_U)-\E_{J,0}V(W_0|_U)\right|
 \le C (M+1/s)^C u^{1/4}.
 \label{L:eq:raw}
\end{equation}
The constant on the right also depends on $C_1$. In the proof, $W_\theta$ means $W+b_\theta$.
\end{lemma}
\begin{proof}
Put $L=M+1/s$. We may assume $L^C u^{1/4}$ is small, since otherwise $|V|\le1$ gives \eqref{L:eq:raw} after enlarging the constant.

We first bound the effect of perturbing the upper thresholds. {All projections below are orthogonal on $\mathcal H$, with $L^2(U)=L^2(U,\nu)$ embedded by zero extension. Let $H$ project off} the two equality directions $h_{y_i}-h_{y_1}$, $i=2,3$. Under the equalities alone use $X(g)=W_\theta(Hg)$. For $x\notin J$ let $y_i$ be its nearest pin, $\lambda_x=|x-y_i|$, {$k_x=h_x-h_{y_i}$, and define $p:\R\to[0,1]$ by}
$p(t)=\PP\{X(k_x)\le t\sqrt{\lambda_x}\ \forall x\notin J\}$.
{Let $l_x$ be the partial derivative of $\log\PP\{X(k_i)\le b_i,\ i\in\Lambda\setminus J\}$ in $b_x$ at $b_i=t\sqrt{\lambda_i}$. By projection,} standardized means are $O(P^{3/2})$ and variances bounded, so $p(CM^2)\ge1/2$ by a union bound over $\le e^{CM}$ points. For $t\ge-1$ use \eqref{eq:pincharge} with $B=0,D_0=C(1+P^{3/2})$ for the individual log derivatives $l_x$ to get
\[
 0\le(\log p)'(t)=\sum_x\sqrt{\lambda_x}l_x
 \lesssim\sum_{a/2\le r\le CP}^{\rm dyadic}\sqrt r
 \sum_{r\le\lambda_x<2r}l_x\lesssim M(1+P^{3/2}).
\]
Thus $p(0)\ge e^{-CM^C}$ and $p(\eps)-p(-\eps)\lesssim M^C\eps p(0)$ for $M^C\eps$ small.

To resample the band while preserving the equalities, {let $R:\mathcal H\to\mathcal H$ multiply by $\one_U$}. The equality Gram matrix has least eigenvalue $\gtrsim s$ because excluding narrow equatorial belts for all three differences leaves a set of normals of positive measure with fixed projection order and disjoint adjacent intervals of lengths $\gtrsim s$. Each equality direction has band norm $O(\sqrt u)$, so $\|(1-H)R\|\lesssim\sqrt{u/s}$. Thus {$C_U=RHR|_{L^2(U)}$ acts on $L^2(U)$ with $C_U=I+O(u/s)$} and the projection $D=HR C_U^{-1}RH$ onto $HL^2(U)$ satisfies $\|D-R\|\lesssim\sqrt{u/s}$. With $X'$ an independent copy put
$X^\#(g)=X((1-D)g)+X'(Dg)$.
Since $HD=DH=D$ and $DR=HR$, this has law $X$ and band restriction $X'|_U$.

Put $v=\sqrt u$ and project by $\Pi$ onto the closed span of increments within radius $v$ of the pins. Approximate $X^\#(k_x)$ by $X(k_x)$ for $\lambda=\lambda_x\ge v$ and by
$X(k_x)-X(\Pi R k_x)+X'(Rk_x)$ otherwise. Replacing $D$ by $R$ costs $O(\sqrt{\lambda u/s})$ in direction norm. Outside use $\|Rk_x\|\lesssim\sqrt u$. Inside, $\Pi k_x=k_x$ and $Rk_x=k_x$ if $\lambda\le C_1u$. For $\lambda>C_1u$, fold the central band about $y_i$ onto positive intercepts in \eqref{eq:B.10}. Hitting another band requires $|w^\top(y_i-y_j)|\le\lambda+C_1u$, of normal measure $O(\lambda/s)$. Thus
\[
 \|(1-\Pi)Rk_x\|\lesssim (u/\sqrt v)\sqrt{1+\log(v/u)}+\sqrt{\lambda u/s}.
\]
All errors divided by $\sqrt\lambda$ therefore have direction norm $O(L^C u^{1/4})$. By Gaussian tails, $\|b_\theta\|\lesssim P^{3/2}$, $a<u^2$ and the bound on $p(0)$, they are simultaneously at most $\eps=CL^Cu^{1/4}$ except on probability $u^2p(0)$. The constraint events then differ with probability at most $p(\eps)-p(-\eps)+u^2p(0)$, costing $O(L^Cu^{1/4})$ in the conditional expectation of the unchanged $V(X'|_U)$.

We can now differentiate in the mean parameter. {Write $P_o$ for the law of $X$ conditioned on the bounds at $\lambda_x\ge v$, augmented by the independent copy $X^\prime$, and $E_o$ for its expectation.} The approximate inner event $A$ and $V$ are measurable in $\mathcal F$, generated by the increments of $X$ about the pins within $v$ and $X'|_U$. We have $P_o(A)\ge p(0)/2$. Holding shifted coordinates fixed, use Gaussian scores $S=W(H\dot b_\theta)$ and $S'=W'(D\dot b_\theta)$, the latter projected onto the observed band. The former differs from the linear-shift score only by a constant under pinning, and $\|D\dot b_\theta\|\le\|R\dot b_\theta\|+C\sqrt{u/s}\|\dot b_\theta\|\lesssim L^C\sqrt u$. By Lemma~\ref{L:lem:joint} (pass from finite spans by martingale convergence) and H\"older,
\[
 |\partial_\theta E_o[V\mid A]|
 =|\operatorname{Cov}_o(V,E_o[S\mid\mathcal F]+S'\mid A)|
 \lesssim L^C P_o(A)^{-1/p}(p\sqrt v+\sqrt{pu}).
\]
Here subtract $E_o S$ before applying H\"older. Take $p=CM^C$ so $P_o(A)^{-1/p}\le2$, integrate and restore the endpoint errors.
\end{proof}

\section{Finite-sample ties and three-point Gaussian integrals}\label{L:sec:pass}
\subsection{Choice of distances and grid}
In \eqref{eq:corelift99} restrict $t\ge h^{\kappa_*}$ and take $s\le t<2s$, $l\le q<2l$ dyadically. Fix $R\ge2$ ($R=2$ for Lipschitz tests) and set
\begin{equation}
 N=1+\max\{R^3,|\log s|\},\quad
 P=C_0N^{1/3},\quad u=\exp(-A N),\quad a=u/\lceil u^{1-B}\rceil .
 \label{L:eq:scales}
\end{equation}
Choose $B,A,C_0$ sufficiently large in that order and then choose $\kappa_*>0$ sufficiently small. We hold $R$ fixed as $n\to\infty$. For large $s$ include classes violating $s\le CP$ in the spatial tail. Below, set $L=2+P+\log(1/a)+1/s$.

For the comparison with a Poisson sample, restrict the search to radius $P_n=C L_h^2$, $L_h=1+\log(1/h)$, with error $O_M(h^M)$ by \eqref{eq:P4}. For $p=\delta P_n$ the count ratio is $1+O(\delta L_h^C)$ by \eqref{eq:fixband} on $|k-np|\le\sqrt{np}L_h^2$, with exceptional probability $O_M(h^M)$ by Chernoff. Thus Poissonization costs
$O_R(h\delta L_h^C\sum_{s\ge h^{\kappa_*}/2}\sum_{l\gtrsim s}(ls)^{-1/2})=o(h)$
by \eqref{eq:G24}, subtracting $F(0)$ for Lipschitz tests. Restriction to a radius-$P$ ball centered within $P/8$ of zero costs an extra event of probability $O(h(ls)^{-1/2}e^{-cP^3})$ per class. Apply \ref{ax:a:R13} to the three high boxes and a point beyond $7P/8$ matching or beating zero, summing over outer shells.
\subsection{Restriction to three cubes}
Take cubes of side $u$ with uniform phase in $\{0,a,\ldots,u-a\}^d$, keeping $a\Z^d$ fixed. Except for a fraction $O(u+a/u)$ of phases, the three points of \eqref{eq:G24} have depth at least $2w_0$, $w_0=u^2$. A fourth maximizer at distance $\ge w_0/2$ from these three costs $O(h^{3/2}/\sqrt{lsw_0})$ by \eqref{eq:S9}. Otherwise exactly three cubes contain maximizers, all at depth $\ge w_0$ (the interior).

For each triple require its local maxima to tie strictly above all exterior open-cell scores ($E_3$). Let $K$ be the union of the closed local maximizing sets, imposing the interior, class and cutoff restrictions on $K$. This identifies the triple uniquely. {Write $C_i\subset\R^d$ for these half-open cubes and $z_i\in\R^d$ for their centers. Order the centers} so $|z_1-z_2|\ge|z_1-z_3|\ge|z_2-z_3|$ with lexicographic tie breaking. Since $K$ is within $C_du\ll s$ of the centers in Hausdorff distance, diameter and two-ball radius differ from the longest and half the shortest edge by $O(u)$. Thus both edges from $z_1$ have length $\asymp l$ and the third has length $\asymp s$.

By \eqref{eq:G24} replacing points by centers costs $O(h(1+R^2)e^{H_*R^3}u/\sqrt{ls})$. The masses $m_i=D_T(T\cap(C_i-c(K)))$ sum to zero and $|m_i|\le1$. Pair each $m_i$ ($i=2,3$) with $-m_i$ at $z_1$, absorb the restrictions and ordering into $m_i$ to form $V$, and relabel $(z_i,z_1)$ as the first pair. This gives
\begin{equation}
 [F(z_1)-F(z_2)]\,\E[V\one_{E_3}].
 \label{L:eq:cubeterm}
\end{equation}
Only planes meeting the cubes affect the local sets, measurable by maximization on countable dense subsets and closure. The restrictions are translation invariant, so $V$ is {a common measurable map from finite configurations of relative intercepts, normals and signs to $[-1,1]$}. The pair has separation $\asymp l$, with the third center at distance $\asymp s$ from the pair.

Retain $|a_0|,l\le P/16$, $a_0=(z_1+z_2)/2$, and search in $B(a_0,P)$. Discarded triples have a maximizer at radius $\gtrsim P+l$, costing $Ch(ls)^{-1/2}e^{-c(P^3+l^3)}$ in probability. The change-of-ball bound per retained triple allows $C(P/u)^{3d}$ choices in \eqref{L:eq:cost}, including the sum over $l\gtrsim s$ with Lipschitz factor $Cl$.

\subsection{Local limit with two prescribed counts}
Let $U_0=\bigcup_i\{|l'-w^\top z_i|\le 2\sqrt d\,u\}$ be the band near the three cubes, where $l'$ is the intercept. Write {$\varphi_c:\R\to[0,\infty)$ for the centered Gaussian density of variance $c>0$}. The triple $J=(y_1,y_2,y_3)$ consists of one grid point from each cube.
Impose upper bounds at all grid points in the search ball. Assign boundary grid points uniquely using half-open cubes.

\begin{proposition}\label{L:pr:pass}
For the multiplier $V$ incorporating the preceding interior condition, there exists a measurable function {$\bar V:\R^{\mathbb N}\to[-1,1]$ of the coordinates of the shifted Gaussian noise on $U_0$ as in Lemma~\ref{L:lem:raw}}, common to all translations of the three cubes, such that
\begin{equation}
 h^{-1}\E[V\one_{E_3}]
 =\sum_{J} T_J \E_J\bar V+\mathcal R .
 \label{L:eq:pass}
\end{equation}
The sum includes only triples with all three points in their respective cube interiors. The absolute error is bounded by
\begin{equation}
 C(P/u)^C\{a^{1/4}+h^{c_d}(1+\log(1/h))^C\}
 +C\sum_{J:\,\text{some point within }2w_0\text{ of a boundary}}T_J.
 \label{L:eq:passerror}
\end{equation}
Here $c_d>0$ and the first $C$ are independent of $A,B,C_0,\kappa_*$. The translation assertion means that the function is constructed in common coordinates, with only the mean varying.
\end{proposition}
\begin{proof}
To enforce the three-way tie, use the projection order in Lemma~\ref{L:lem:raw} and reserve in the middle of each adjacent gap an independent positive color of intensity $\nu/(4h)$ on a band of width $cs$ disjoint from $U_0$ ($\delta P=o(1)$). {For $j=1,2$, the count $k_j\in\Z_{\ge0}$} of mean $c_j/h$, $c_j\asymp s$, raises its own unscaled adjacent difference (larger projection minus smaller) by $k_j$. {Let $b_j:B(a_0,P)\to[0,1]$ be the mean of $\ind{w^\top x>l^\prime}$ for a draw from reserve $j$.} In the scaled field keep the reserve means $c_j b_j/\delta$ and the centered location sums from the first $k_j$ independent draws, omitting count deviations. The centered sums vanish on the cubes. Hence {adjacent maximum differences $d_j\in\R$ in this field determine the required integer counts} by $\delta(k_j-c_j/h)=-d_j$ independently of these draws. Subtract $\sum_j d_j b_j(x)$ for the exterior comparison. By Appendix~\ref{sec:poisson-local},
$\delta^{-1}\pi_{c_j/h}(k_j)=\varphi_{c_j}(-d_j)+O(\delta/s)$
even for negative counts (zero mass). Both terms are $O(s^{-1/2})$, giving product error $O(\delta s^{-3/2})$.

Before passing to the grid, we couple the field to a Gaussian field. Put $L_0=1+\log(1/h)$ and suppress factors $C_D(1+P+L_0)^C$ in this step, with exceptional probability $O(h^D)$ for arbitrary fixed $D$. First use independent Poisson counts in the centered reserve sums. Half-space deviations and the quadratic mean bound the scaled maximum differences and count deviations by $O(1)$, so at most $O(h^{-1/2})$ locations change per band. The scaled contribution of these centered terms is $O(h^{1/4})$ uniformly over the polynomially many count intervals. Indeed symmetrization and a signed-sum tail bound suffice since two samples of size $k$ admit at most $(2k+1)^{C_d}$ indicator patterns.

Use the cell coupling of \ref{a:D34}, now at mesh $\Delta_{\rm mesh}=h^{1/(8d)}$ in normals and intercepts, splitting by $U_0$, reserve bands and sign. Each of $O(h^{-1/8})$ counts differs by $O(L_0^2)$ from its Gaussian counterpart, giving total scaled error $O(\delta h^{-1/8})$. Cells with varying indicator lie within $C(1+P)\Delta_{\rm mesh}$ of the cut, so replacing indicators by cell representatives in centered integrals costs $O(\sqrt{\Delta_{\rm mesh}}+\delta)$. For uniformity use a spatial $\Delta_{\rm mesh}$-net and the preceding pattern bound on each enlarged band, also counting representative patterns. For Gaussian increments within net balls use dyadic chaining. Project out the two Gaussian count directions to match subtraction of the reserve count deviations times $b_j$. Replacing residual intensities by their leading terms costs $O(\delta)$ by the same net argument since their square roots differ in $L^2$ by $O(\delta P^{3/2})$ in scaled units. Keeping the exact total mean gives error $C_D h^{c_d}(1+P+L_0)^C$.

To retain the local multiplier, first couple the observations on $U_0$ under a reference Poisson law with equal intensities for both signs. {In the original coordinates let $I_0=\{i:(w_i,l_i')\in U_0\}$ index the observed planes of both signs and set $b_i=b(w_i,l_i')=-l_i'$. The intensity ratio for sign $D$ is $1+\delta D b(w,l')$. In coordinates centered at $a_0$, the intercept is $s'=l'-w^\top a_0$, so $b(w,l')=-s'-w^\top a_0$.}
Writing $W_U$ for the normalized signed Gaussian noise, the log density ratio relative to the reference law is
\[
 \delta\sum_{i\in {I_0}}D_i b_i-\tfrac h2\sum_{i\in {I_0}}b_i^2+
 O\left(\delta^3 P^3\# {I_0}\right)
 = W_U(b)-\tfrac12\|b\|_{L^2(U_0,\nu)}^2+
 O_D(h^{c_d}(1+P+L_0)^C).
\]
The total intensities agree. The linear term uses the same cell coupling as above. Since $b$ varies by at most $CP\Delta_{\rm mesh}$ within a cell, Bernstein's inequality applies to the centered variation. Split the quadratic term into its mean and deviation. Both density ratios have second moments bounded by $\exp(CP^2u)$, so the error has the same order in $L^1$, including the exceptional event.
Use the Gaussian likelihood $L_U=\exp\{W_U(b)-\|b\|_{L^2(U_0,\nu)}^2/2\}$ and define $\bar V(W_U)=\E_{\rm base}[V\mid W_U]$ in common relative coordinates. Given $W_U$, the two reserve directions give the gaps at each grid triple a nonsingular density. Hence the band law remains absolutely continuous after imposing ties and upper bounds. Keep $V$ until the grid comparison, as only $V$ enforces the interior condition.

For the exterior comparisons, include the grid approximation error by taking $\xi=C(P/u)^C\{a^{1/4}+h^{c_d}(1+L_0)^C\}$. By a dyadic net, Gaussian increments at scale $Ca$ are bounded outside an event of probability $O(a^D)$ by $C(1+P)a^{1/4}$. Approximate points on the sphere from inside and points on cube boundaries from each side. Including changes in the prescribed coefficients and in $\varphi_{c_j}$, the errors in differences between maxima and in comparisons with the exterior are at most $\xi$.
When $V\ne0$, each cube contains a grid point at distance at least $w_0/2$ from the boundary whose score is within $\xi$ of its maximum.

Bound the probability that the exterior maximum is within $\xi$ of the prescribed maximum under these Gaussian interior conditions. Shift by a smooth function in $[0,1]$ equal to one at depth $\ge w_0/2$ and zero outside the cubes, ignoring the common constant at zero. The nonreserved Gaussian variance dominates $\nu/2$, so \eqref{eq:E2} with a partition of width $cw_0$ realizes the shift at norm $O(u^{-C})$. Between two occurrences $\Delta>0$ apart, the first near-maximizers force each uncorrected maximum to increase by an amount in $[\Delta-\xi,\Delta]$. The prescribed differences thus change by at most $\xi$ and the exterior correction by $2\xi$, forcing $\Delta\le C\xi$. Conditional on the orthogonal component the shift density is $O(u^{-C})$. Absorb this factor and the density product $O(1/s)$ into \eqref{L:eq:passerror}.

On the grid, condition on $\mathscr W$, generated by $W_U$ on $U_0$ and all Gaussian noise off $U_0$ except the two reserve directions. The grid comparison indicator, prescribed densities and $L_U$ are $\mathscr W$-measurable. Independence across $U_0$ and its complement gives $\E_{\rm base}[V\mid\mathscr W]=\bar V(W_U)$. Reintegrate the two reserve coordinates. The almost surely unique cube maximizers are independent of them and the adjacent gaps have unit Jacobian. Each interior triple thus contributes $T_J\E_J\bar V$. Including all triples first and then discarding those with a grid maximizer within $w_0$ of a face costs at most the second term of \eqref{L:eq:passerror} by $|\bar V|\le1$.
\end{proof}

\subsection{Common search region and total error}
For centers within $P/8$ of zero and pins in $B(0,P/3)$, restoring $B(0,P)$ changes a tie integral by at most $C(P/a)^Ce^{-cP^3}/s$ per triple. Since the common grid contains the origin, a changed constraint requires $G(x)\ge G(0)$ for some grid point $|x|\ge7P/8$. Majorize by $\exp(c_1 P[G(x)-G(0)])$ for small $c_1>0$. Its expectation is $O(e^{-cP^3})$ by the quadratic drift and linear variance. Under this Gaussian tilt the equality density is still bounded by $C/s$ by the reserve bands, as the tilt leaves covariances unchanged. Sum over points, translating back first for a reflected mean.

In the boundary term of \eqref{L:eq:passerror}, each ordered triple determines its cubes and at most a fraction $C(u+a/u)$ of phases put a point near a face. Apply \eqref{L:eq:finalsum} without counting cubes. Likewise restore the common ball before summing nonnegative tie integrals below.

We summarize the choice of error bounds. After division by $h$, collecting a fixed number of factors bounds the error per distance class by $C e^{H_*R^3}$ times
\begin{equation}
 L^C u^{1/4}+
 (P/u)^C\{a^{1/4}+h^{c_d}(1+\log(1/h))^C\}
 + (P/a)^C e^{-cP^3}.
 \label{L:eq:cost}
\end{equation}
This includes the error from Lemma~\ref{L:lem:raw} below. Replace the exponential weight by $C(1+P)$ for Lipschitz tests. Decrease $c_d$ to absorb the four-box term. Since $u^B/2\le a\le u^B$ and $1/s\le e^N$, the three terms without $h^{c_d}$ including weights are polynomial in $N$ times exponentials with rates at most $H_*+C-A/4$, $H_*+A(C-B/4)$ and $H_*+ABC-cC_0^3$. Choose $B,A,C_0$ successively to get $O(e^{-2N})$. As $h^{\kappa_*}/2\le s\le CP_n$, $N\le R^3+\kappa_*\log(1/h)+O(1+\log L_h)$. Taking $AC\kappa_*<c_d/2$ and $2A\kappa_*<1$ ensures $h=o(w_0)$ and bounds the remainder by $O_R(h^{c_d/2} L_h^{C'})$ per class, negligible over $O(L_h^2)$ classes.
\section{Summing reflection differences for three-point ties and comparing small diameters}\label{L:sec:sum}
For each edge in \eqref{L:eq:cubeterm}, translate the three cubes by $-2a_0$. This involution takes the pair to $-z_2,-z_1$ and the phase $\phi$ to $-\phi\bmod u$ on the same grid since $2a_0\in 2\phi+u\Z^d\subset a\Z^d$. The translation preserves $V$ and the cutoff, and evenness reverses the sign of the test function difference. Average \eqref{L:eq:pass} with its translate to obtain half a difference with second mean $-|x-2a_0|^2/(4d)$ up to a constant.

Set $(y,z,w)=J$, $a_1=(y+z)/2$. Use the preceding tail bound to switch to $B(a_1,P)$ and replace $2a_0$ by $2a_1$ in the second mean. This shift has norm $O(\sqrt P u)$ on the relevant planes. Its density ratio differs from one by $O(M^C u)$ in conditional $L^1$ by Gaussian tails and the lower bound on $p(0)$ in Lemma~\ref{L:lem:raw}, holding the arguments of $\bar V$ fixed. Enlarge $U_0$ to width $C_1u$ about the three grid points. The same lemma bounds the conditional change of $\bar V$ by $CL^Cu^{1/4}$. Thus \eqref{L:eq:finalsum} charges these errors to \eqref{L:eq:cost}, leaving $|T_J^1-T_J^0|$ for reflection about $a_1$. The ball depends only on $y,z$.

We bound the remaining difference by grouping the third points according to $d(w)=\min(|w-y|,|w-z|)$. The retained diameter classes $l\le P/16$ put both unit neighborhoods inside $B(a_1,P)$. Throughout the interpolation the mean has Lipschitz constant at most $CP$, and the slope of its change has norm $|\beta|\le CP$. For $P\sqrt s\le c$, apply \eqref{M:eq:agtrace} below to $S_\beta/|\beta|$ (up to a fixed normalization) on the bounded number of dyadic shells with $d(w)\asymp s$ (the case $\beta=0$ is immediate). Multiplying by $|\beta|$ and integrating the bound on $|\partial_\theta L_w^\theta|$ as in Appendix~\ref{L:sec:local} gives
\begin{equation}
 \sum_{d(w)\asymp s}|T_{yzw}^1-T_{yzw}^0|
 \le C P (P^2s)^\eta T_{yz}^0 .
 \label{L:eq:trace}
\end{equation}
For $P\sqrt s>c$, use the sum of the two endpoint bounds and reindex the reflected sum by $\iota(w)$.

Put $m_R(l)=1\wedge(R^2l)$. Since $R^2u\le1$, we have $|F_R(z_1)-F_R(z_2)|\le C m_R(l)(F_R(y)+F_R(z))$. After restoring the common ball, for each phase the three points determine their half-open cubes uniquely, and the number of pairs of classes satisfying $l\asymp|z-y|$ and $s\asymp d(w)$ is bounded. Thus taking $l$ equal to $R^{-2}$ in \eqref{L:eq:finalsum} bounds the sum over all diameter classes.
For Lipschitz tests take weight one and $R=2$, using $|z-y|\le CP m_2(|z-y|)$. Let $Y_a$ maximize $G$ on $a\Z^d\cap B(0,P)$. To prove $\E F_R(Y_a)\lesssim D_R$ at the scales in \eqref{L:eq:scales}, let $b=a^{1/8}$ and let $Z$ maximize $G(x)+b|x|^2/(4d)$ on $\R^d$. By self-similarity $Z\stackrel{d}=(1-b)^{-2/3}U_*$. If $|U_*|>P$, then $|Y_a|\le |U_*|\le|Z|$ by optimality. Otherwise $G(U_*)-G(Y_a)\le Cb^2$ except with probability $O((P/a)^d e^{-c/\sqrt a})$ by a $C_da$-net (move boundary points inward by $2\sqrt d\,a$ before rounding), Gaussian oscillation on each ball (Fernique and scaling), and $Pa\lesssim b^2$. Hence $b(|Y_a|^2-|Z|^2)\le4d(G(U_*)-G(Y_a))$ and $|Y_a|\le|Z|+C\sqrt b$ there. The inequality $\min(cr,H_*R)-\min(r,H_*R)\le(c-1)H_*R$ for $c\ge1$ gives $\E F_R(Y_a)\le e^{C(R^2\sqrt b+R^3 b)}D_R+O(1)$. Here $a\le e^{-ABN}$ makes the exceptional probability times $e^{H_*R^3}$ bounded.

We sum separately above and below $s_*=c_*R^{-2}$, taking $c_*$ sufficiently small. For large $R$ and $s_*\le s\le CP$, $|\log s|\le R^3$, so all classes use the same $P\asymp R$ and mesh. Sum absolute values, reindexing $w$ by $\iota(w)$ in the reflected sum. This preserves $d(w)$ and bounded multiplicity. After division by $h$, apart from \eqref{L:eq:cost}, \eqref{L:eq:finalsum} at $s_*$ gives $C(P+R)(P+s_*^{-1/2})\sum_y F_R(y)p_y\le CR^2D_R$.

For $s\asymp 2^{-j}s_*<s_*$ we have $P\lesssim R(1+j)^{1/3}$, hence $P\sqrt s\le c$. Use \eqref{L:eq:trace} and only the pair term of \eqref{L:eq:finalsum}, obtaining
\[
 C D_R\sum_{s<s_*} P(P+R)(P^2s)^\eta
 \lesssim R^2 D_R\sum_{j\ge0}(1+j)^{(2+2\eta)/3}2^{-j\eta}
 \lesssim R^2 D_R.
\]
The terms $e^{-2N}$ of \eqref{L:eq:cost} are summable, and the remainder vanishes for fixed $R$. This proves \eqref{L:eq:partial}.

For \eqref{L:eq:distance} take $R=2$ and a single $s$ class. After division by $h$, \eqref{L:eq:trace}, \eqref{L:eq:finalsum} and \eqref{L:eq:cost} summed over $l$ give
$C(1+|\log s|)^C(s^\eta+s^2)+Ch^{c_d}s^{-C}L_h^C$,
decreasing $c_d>0$ to include the sample size error. This is $O(s^{\eta_0})$ for $0<\eta_0<\min(\eta,1)$ and sufficiently small $\kappa_*$ since $s\ge h^{\kappa_*}/2$. This proves Theorem~\ref{L:th:away}.\Fin

\begin{corollary}[Reduction to two separated clusters]
Let $0<\kappa_*<1$ be the exponent in Theorem~\ref{L:th:away}.\label{L:cor:reduce} For $\gamma$ from \eqref{L:eq:onescale}, choose $0<\zeta_*<\min(\kappa_*/2,\gamma\kappa_*/2)$. Set
\begin{equation}
 E_n=\{\,t(K_n)<h^{\kappa_*},\quad
       q(K_n)>h^{-\zeta_*}\max(t(K_n),h)\,\}.
 \label{L:eq:event}
\end{equation}
For some $\xi_2>0$ and all large $R$, the following bounds hold for even Borel tests, with $F$ Lipschitz in the last line.
\begin{align}
 \sup_{|F(x)|\le1+|x|}\mathcal D_n(F;E_n^c,\ t<h^{\kappa_*})&\le Ch^{1+\xi_2},\label{L:eq:small}\\
 \limsup_{n\to\infty}\frac{\mathcal D_n(F_R;E_n^c)}{hD_R}&\le CR^2,\label{L:eq:compexpr}\\
 \mathcal D_n(F;E_n)&\le2\mathcal H_n(F;E_n)+Ch^{1+\zeta_*/3}\Lip(F).
 \label{L:eq:boundedlift}
\end{align}
\end{corollary}
\begin{proof}
Put $B=h^{-\zeta_*}$ and $L_h=1+\log(1/h)$. On the event in \eqref{L:eq:small}, $l\le CBs$ and $l p_l p_s=h\sqrt{l/s}$ for dyadic diameter and radius classes $l,s$. Thus \eqref{L:eq:onescale} gives
\[
 Ch L_h^C\sum_{s\le h^{\kappa_*}}\sum_{l\le CBs}l^\gamma\sqrt{l/s}+O(h^2)
 \lesssim h L_h^C B^{\gamma+1/2} h^{\gamma\kappa_*}+h^2.
\]
Take $0<\xi_2<\gamma\kappa_*-(\gamma+1/2)\zeta_*$. Apply this to $e^{-H_*R^3}F_R$ at fixed $R$ and add \eqref{L:eq:partial} for \eqref{L:eq:compexpr}.

On $E_n$, $q>4t$ for large $n$, so any minimizing cover separates the endpoints. {Projection to the nearer endpoint, breaking ties in favor of $x_T$,} moves points by at most $2t$ and sends $D_T$ to $\beta(T)(\delta_{x_T}-\delta_{y_T})$, {where $\beta:\mathcal K_0\to[-1,1]$ is the $D_T$-mass of $\{x\in T:|x-x_T|\le |x-y_T|\}$}. Use \eqref{eq:shape-dual} for the bound $2\mathcal H_n(F;E_n)$. The error is bounded by $4\Lip(F)\E[t\one_{E_n}]$. By \eqref{eq:G24}, the bounded count ratio and \eqref{eq:P4},
$\E[t\one_{E_n}]\lesssim\sum_{h\le s\le h^{\kappa_*}}\sum_{l\gtrsim Bs}s p_l p_s+O(h^2) \lesssim h B^{-1/2}L_h\lesssim h^{1+\zeta_*/3}$.
\end{proof}

\endgroup

\begingroup
\setcounter{section}{0}
\renewcommand{\thesection}{M\arabic{section}}
\renewcommand{\theHsection}{selM.\arabic{section}}
\providecommand{\dist}{\operatorname{dist}}
\section{Gaussian surface integrals for ties at the maximum}\label{M:sec:ag}
{On a finite grid $\Lambda\subset\R^d$, pin the Gaussian vector $Y:\Omega\to\R^\Lambda$ with increment variance $2|x-x'|$ and mean $\mu:\Lambda\to\R$ at a fixed number of tied points $D\subset\Lambda$}, using one as origin. {For $i\in\Lambda$ write $d_i=\dist(i,D)\ge0$ and $\mu_D:\Lambda\to\R$} for the conditional mean. Use either a Lipschitz mean ($\kappa=0$, $P\ge2$ bounding the slope and diameter) or $\mu(x)=-\kappa|x+y|^2$ up to a constant ($\kappa>0$, $P=P_*=2+|y|+\max_{z\in D}|z|$). The regression argument following \eqref{eq:regbounds6} gives $\Lip(\mu_D-\mu)\lesssim\Lip(\mu|_D)\lesssim P$. Subtract at a nearest pin to get $\mu_D(i)=-\kappa d_i^2+O(Pd_i)$.

\phantomsection\label{M:sub:jointmove}Allow a further shift of bounded reproducing kernel Hilbert space norm and impose any subset of bounds $Y(i)\le b_i$, $|b_i|\lesssim\sqrt{d_i}$. The shift after pinning is $O(\sqrt{d_i})$ by projecting the nearest-pin increment, so centered thresholds are at least $-C(Pd_i+\sqrt{d_i})$. Write $E_D,\PP_D$ for this law and {$l_i\ge0$ for the derivative of the log probability of the bounds given the pins with respect to the free threshold $b_i$ (zero at pins and for omitted bounds)}. By \eqref{eq:pincharge},
\begin{equation}
 |E_DY(i)+\kappa d_i^2|\lesssim Pd_i+\sqrt{d_i},\qquad
 \sum_i (1\wedge d_i/s)l_i\lesssim P+s^{-1/2}.\label{M:eq:face102}
\end{equation}
For all zero bounds without a shift, $l_i=T_{Di}/T_D$ by cancellation of the pin density, where $Di=D\cup\{i\}$.

For the quadratic mean and
$s\ge C_*P_*$ the means on $s/2\le d_i\le4s$ are at most $-2c_0s^2$. By \eqref{eq:E9} under linear tilts the centered increments are sub-Gaussian with variance proxy $2|i-j|$. Chain nets of mesh $2^{-k}s$ to the pins with $O(2^{kd})$ edges at level $k$ and thresholds $c's^2 2^{-k/4}$ summing to $c_0s^2$. The union bound gives
\begin{equation}
 \PP_D\{\max_{s/2\le d_i\le4s}Y(i)\ge-c_0s^2\}
 \le C\sum_{k\ge0}2^{kd}e^{-cs^3 2^{k/2}}\lesssim e^{-c's^3}. \label{O:eq:outertail}
\end{equation}
\section{Regression and derivatives at two tied maximizers}\label{M:sec:joint}
Take $D=\{A,B\}$, $E_c=E_D$, {the real Gaussian score $S$ of Lemma~\ref{L:lem:joint} with $|\beta|\le1$, and the $\sigma$-field $\mathcal F$ generated by the observed increments within $u$ of either or both endpoints.} Assume the grid of minimum spacing $a$ is a $C_da$-net in each unit neighborhood. Allow the preceding shifts and omit bounds only for $d_i<u$. For $u\ge a$, choose $C_1$ large and $c$ small in that lemma. On each retained shell the net supplies reference points ($C_da\le\nu_0s$, $2s\le1$) with $d_i\ge7s/8>u$ and $b_i-E_cY(i)\lesssim s^2+Ps+\sqrt s\lesssim\sqrt s$ by \eqref{M:eq:face102}. Extra unconstrained observations integrate out. Thus \eqref{L:eq:tower102} and \eqref{M:eq:commonGrad} give, for $p\ge2$ and $\eta_0=\eta$,
\begin{equation}
 \|E_c[S\mid\mathcal F]-E_cS\|_p\le Cp\sqrt u\min\{1,(p^2P^2u)^{\eta_0}\}.
 \label{M:eq:joint102}
\end{equation}
For $u<a$ use $Cp\sqrt u$. Both the constants and $\eta_0$ may depend on the shift and threshold bounds.

To quantify the effect of a third point tying with the endpoints, return to the original law with all upper bounds zero and put $L_i=T_{Di}/T_D$. For a nonempty shell $v\le d_i<2v$, $4v\ge a$. Take a smooth cutoff {$\chi:\R^d\to[0,1]$} equal to one on the unit ball and zero beyond radius $3/2$. At endpoint $A$ use
\[
 \psi_i=\sqrt v\,\chi((i-A)/(2v))\prod_{z=A,B}(1-\chi(2(i-z)/v)).
\]
This equals $\sqrt v$ on the part of the target shell nearest $A$, vanishes off $v/2\le d_i\le3v$ and has precision norm $O(1)$ by \eqref{eq:E2} (uniform smoothness after rescaling by $v$). Thus $\sum_i\psi_i L_i\lesssim1+P\sqrt v$ by \eqref{M:eq:face102}. Apply \eqref{L:eq:master100} at each endpoint with observation radius $4v$, use \eqref{M:eq:commonGrad} at $p=4$ and divide by $\sqrt v$ to get
\begin{equation}
 \sum_{v\le d_i<2v} L_i|E_{Di}S-E_c S|
 =\sum_{v\le d_i<2v}|\partial_S L_i|
 \le C(1+P\sqrt v)\min\{1,(P^2v)^\eta\}. \label{M:eq:agtrace}
\end{equation}

\section{Exponentially weighted counts of candidates in two separated regions}\label{M:sec:weighted}
For a Poisson sample in the uniform spherical model set $h=n^{-2/3}$, $\delta=\sqrt h$ and rescale to step $\delta$. To retain the weight $F_R$ we prescribe only the gap between regional maxima and apply the local counts of Appendix~\ref{ax:app:F} within each region.
\begin{lemma}[Exponential weight and product of nearest distances]\label{M:lem:weighted}
Fix $R\ge2$, $q>0$, $C_0>0$, and integers $k\ge0,m\ge2$. A box of side $h$ is high if it meets the closure of the open set within $k$ steps of the maximum score. Assume the search region contains the ball of radius $C_2R$ centered at the origin, where $C_2>2C_0+2$.
Consider {ordered sequences $\mathcal I$ of $m$ boxes, allowing repetitions,} with centers $z_1,\ldots,z_m$ satisfying $|z_i|\le C_0 R$ and $|z_1-z_2|\in[q,2q)$. For $i\ge3$ prescribe the dyadic class $d_i$ of $\min_{j<i}|z_i-z_j|$, using the interval $[0,2h)$ only for the smallest class $d_i=h$.
Hold each $d_i/h$ fixed as $h$ tends to zero. Each subsequent box thus lies within a fixed multiple of $h$ of one of the first two boxes. Let $\mathcal N$ be the event that all boxes are high and {$Y:\Omega\to[0,\infty)$ a product} of a fixed number of standardized within-band deviations allowed in \eqref{eq:S9}. Also fix the ratio of each parent band width to $h$. Set $p_t=\sqrt{h/t}$ and $m_R(q)=1\wedge R^2q$.
Use a grid $\Lambda_a=a\Z^d\cap B(0,C_2R)$, $a=2^{-j}\downarrow0$ common to all $q$. Use $T_{yz}$ from Appendix~\ref{L:sec:face} with $\mu(x)=-|x|^2/(4d)$. {Define $B_{a,R},\mathcal B_R:(0,\infty)\to[0,\infty)$ by}
\[
 B_{a,R}(q)=\sum_{y\in\Lambda_a}F_R(y)
      \sum_{\substack{z\in\Lambda_a\\q/16\le |y-z|\le16q}}T_{yz},
 \qquad \mathcal B_R(q)=\liminf_{a\downarrow0} B_{a,R}(q).
\]
Then
\begin{align}
 \limsup_{h\downarrow0}\frac1\delta
 \E\sum_{\mathcal I}\one_{\mathcal N}Y\max\{F_R(z_1),F_R(z_2)\}
 &\le C\mathcal B_R(q)\prod_{i=3}^m p_{d_i},                   \label{M:eq:weight}\\
 \sum_{q\in 2^{\Z}}m_R(q)\mathcal B_R(q)&\le CRD_R.          \label{M:eq:weightedpair}
\end{align}
Constants may depend on $m,k,C_0,C_2$ and the fixed constants of \eqref{eq:S9}, and are uniform in the ratios of microscopic distances and parent band widths to $h$ and in $q,R$. On the left one may use distances in $[q/8,8q]$, multiply by a fixed power of the count of all high boxes in the scope of \eqref{eq:S9}, and take the supremum of $F_R$ over high points.
\end{lemma}

\begin{proof}
To prescribe a single gap between cube maxima, discard comparisons outside $B(0,C_2R)$ and partition this ball into cubes of side $\epsilon\ll\min(q,1)$ with uniform phase. Restrict to phases placing $z_1,z_2$ at least $2\beta\epsilon$ from the boundaries, at cost $(1-8d\beta)^{-1}$ for fixed $\beta<1/(16d)$. Fix the two cubes $C_i'$ with center distance in $[q/2,3q]$. For small $h$ all specified boxes lie at depth $\ge\beta\epsilon$ in these cubes. Let $L_h$ sum $Y$ over these sequences, requiring each box high relative to its own cube. Its fixed moments are bounded uniformly in $h$ by \ref{ax:a:R09} and H\"older, inserting parent widths and $h$ in decreasing order along each path.

Apply the construction of \eqref{eq:areacolor} with two cubes, step $\delta$ and gap $\ell\in[-k,k]\cap\Z$ (first minus second). A cap about the center difference permits disjoint projections and a positive reserve color of mean $\lambda=c_*/h$, $c_*\asymp q$, raising the first cube. The reserve misses all microscopic bands for small $h$ and leaves $L_h$ unchanged. In the scaled field without the reserve write $D$ for the difference of cube maxima. The required count is $n_\ell=\ell-D/\delta$. Given the remaining configuration and reserve location sequence use its first $n_\ell\vee0$ locations to form {the real-valued random field $W_\ell$ on the open cells in $B(0,C_2R)$}, with weight $\rho_\ell=\delta^{-1}\pi_\lambda(n_\ell)\lesssim q^{-1/2}$, zero for negative counts.

{Take $\chi_i:C_i^\prime\to[0,1]$ linear} in boundary distance from zero at depth $\beta\epsilon/2$ to one at $\beta\epsilon$, clipped to $[0,1]$, and {define $f:C_1^\prime\times C_2^\prime\to[0,\infty)$ by $f(x_1,x_2)=\chi_1(x_1)\chi_2(x_2)\max_i F_R(x_i)$. For $\tau>0$ use the cutoff $\chi_\tau^{\rm gap}:\R\to[0,1]$ given by $\chi_\tau^{\rm gap}(u)=\min(1,(2-u/\tau)_+)$. Write} $M_i=\sup_{C_i'}W_\ell$ and $E$ for the open exterior. Use
\[
 B_h=\rho_\ell {\chi_\tau^{\rm gap}}(\sup_E W_\ell-M_2)
 \sup_{x_i\in C_i'}\Big[f(x_1,x_2)\prod_i {\chi_\tau^{\rm gap}}(M_i-W_\ell(x_i))\Big].
\]
Use open cells and approach their boundaries from inside. On the high event all required deficits and exterior excess are at most $k\delta\le\tau$. Thus the normalized contribution is at most $\E[B_hL_h]+o(1)$ by continuity of $F_R$ over displacements $O(h)$. A uniform change $r$ of the nonreserve field changes $n_\ell$ by at most $2r/\delta$, $W_\ell$ by $3r$ using the same sequence, and $\rho_\ell$ by $O(r/q)$ by Appendix~\ref{sec:poisson-local}. Hence $B_h$ is uniformly Lipschitz at fixed $q,R,\epsilon,\tau$.

Use the joint convergence in the proof of \eqref{eq:areacolor} with $b=\delta$. The cube closures have separated projections, the closures and exterior admit grid approximation, and the reserved Gaussian coordinate changes the gap at unit speed. At fixed $\tau$ the functional is bounded and continuous. Letting $\tau\downarrow0$ recovers the same tie integral by uniqueness within each cube and absence of exterior ties when $f\ne0$ as proved there. Thus
\begin{equation}
 \lim_{\tau\downarrow0}\lim_{h\downarrow0}\E B_h
 =\lim_{a\downarrow0}\sum_{y\in\Lambda_a\cap C_1',\,z\in\Lambda_a\cap C_2'}f(y,z)T_{yz}.
 \label{M:eq:tie100}
\end{equation}

The remaining distance factors come from gaps within the two cubes. For products of path sums, the Lipschitz bound and fixed microscopic ratios allow us to apply \ref{ax:a:R06}--\ref{ax:a:R09}, giving by \eqref{ax:eq:S10}
\begin{equation}
 \limsup_{h\downarrow0}\E[B_h\textstyle\prod_j S_j]\lesssim\lim_{h\downarrow0}\E B_h.\label{M:eq:positive}
\end{equation}
Apply \ref{ax:a:R10}--\ref{ax:a:R12} in the original order within each cube with distinct colors. For $i\ge3$ the nearest predecessor lies in the same cube. Exclude a fixed narrow belt about the equator normal to the center difference. This leaves $\eta$ uniform in $\epsilon,q,R$ and makes each shift constant on the other cube. The within-cube gaps give $\prod_{i=3}^m p_{d_i}$ up to constants and output weights. The shifts miss the reserve and change the nonreserve field by $O(\sum_{i=3}^m\sqrt{d_i})=o(1)$. Use unweighted path moments for this error in $B_h$ and \eqref{M:eq:positive} jointly for all output paths. Hence
$\limsup_h\E[B_h L_h]\lesssim(\lim_h\E B_h)\prod_{i=3}^m p_{d_i}$.

Let $\tau\downarrow0$ and sum \eqref{M:eq:tie100} over the $2k+1$ gaps and finitely many cube pairs. For almost every phase no grid hits a boundary. Each ordered grid pair occurs at most once per gap, within the range in $B_{a,R}(q)$. Thus by symmetry and $f(y,z)\le F_R(y)+F_R(z)$ the sum is at most $2(2k+1)\mathcal B_R(q)$. Reverse Fatou over phases is justified by the uniform moment bound for $L_h$ and $\rho_\ell\lesssim q^{-1/2}$. This proves \eqref{M:eq:weight}.

For the grid maximizer $U_a$, \eqref{L:eq:finalsum} at $P=\max(4,C_2R)$ and $l=R^{-2}$ yields
$\sum_q m_R(q)B_{a,R}(q)\le CR\E F_R(U_a)$,
since each pair occurs at most nine times with $m_R(q)\le16m_R(|y-z|)$. The grid expectation converges by uniqueness and bounded convergence to at most $D_R$, since the global maximizer either agrees with the ball maximizer or has larger radius. Apply Fatou for \eqref{M:eq:weightedpair}.

To extend the estimates to powers of the high-box count and to the supremum weight, use cube distances in $[q/10,10q]$ for endpoint distances in $[q/8,8q]$. Enlarge $C_0$ slightly within its margin. Round prescribed parent widths up to dyadic multiples of $h$ with the original cuts (normalizations differ by at most $\sqrt2$). For bounded ratios pass to subsequences of constant rounded ratios. The finite list in \ref{ax:a:R05} may vary with $h$, since the $B_h$ limit is independent of it and the moment bounds are uniform.

Append $r$ high boxes with nearest distances in classes $2^{j_i}h$ to include the $r$th power of their count. After division by $\delta\prod_{i=3}^m p_{d_i}$, each class contributes at most $C_r e^{H_*R^3}q^{-1/2}2^{-\sum j_i/2}$ by \eqref{eq:S9}. For fixed $\mathbf j$ the new centers are within $O_{\mathbf j}(h)$ of the pair. Apply \eqref{M:eq:weight} and sum limsups by domination at fixed $q,R$ to obtain $C_r\mathcal B_R(q)(\sum_{j\ge0}2^{-j/2})^r$. Take $T$ larger than twice the original cluster radii in units of $h$, plus $4\sqrt d$. A high point farther than $Th$ from both endpoints can be appended first at cost $O_{q,R,r}(T^{-1/2})$ by the same domination. Otherwise the supremum weight costs a factor at most $e^{R^2Th}$. Send $h$ to zero before $T$ to infinity. This argument applies only to nonnegative counts.
\end{proof}
\endgroup

\begingroup
\setcounter{section}{0}
\renewcommand{\thesection}{N\arabic{section}}
\renewcommand{\theHsection}{selN.\arabic{section}}
\providecommand{\mG}{m_{\rm G}}
\providecommand{\lp}{\lesssim_L}
\providecommand{\jcal}{\mathcal J}
\providecommand{\mc}{\mathcal M}
\providecommand{\sumx}{\mathop{\sum}\limits^*}
\providecommand{\ind}[1]{\mathbf 1_{\{#1\}}}
\section{Locations and reflection of two clusters}\label{N:sec:boxes}
For $E_n$ in \eqref{L:eq:event}, $T_n,X_n^\pm$ in \eqref{eq:shape-dual}, {a measurable shape function $\beta:\mathcal K_0\to[-1,1]$ and an even Borel test $\varphi:\R^d\to\R$ with integrable endpoint difference, define the real-valued functional}
\begin{equation}
 Z_n(\beta;\varphi)=\E[\one_{E_n}\beta(T_n)
       \{\varphi(X_n^+)-\varphi(X_n^-)\}],\qquad
 Z_n(\beta)=Z_n(\beta;F_R). \label{N:eq:Z}
\end{equation}
For $F_R(x)=\exp\{R^2\min(|x|,H_*R)\}$ we have $2\mathcal H_n(F_R;E_n)=\sup_{|\beta|\le1}|Z_n(\beta)|$. We work uniformly for $\Lip(\varphi)\le1$ and rescale by $\Lip(F_R)\le R^2e^{H_*R^3}$ at fixed $R$. Theorem~\ref{N:th:reduce} replaces only the exterior sample by a Gaussian field.

\subsection{Two boxes and their midpoint}
Use $h=n^{-2/3}$, $\delta=\sqrt h$, $L=2+\log(1/h)$ and an independently and uniformly phased cubic $h$-grid. For membership use half-open boxes, for contacts their closures. The endpoints a.s. avoid boundaries. {\msrevisioncolor Write the centers as $p+A,p+B$ with $p,A\in\R^d$, $B=-A$ and the first nonzero component of $A$ positive. The exact separation is $q_{\rm ex}=2|A|$. Use dyadic labels $q,s\in\{2^jh:j\in\mathbb N_0\}$ such that $q\le q_{\rm ex}<2q$ and $s\le t(K_n)\vee h<2s$.} Since $2|A|=\diam K_n+O(h)$, \eqref{L:eq:event} gives for $0<\xi_0<\zeta_*$
\[
 s\le C h^{\kappa_*},\quad s/q\le Ch^{\zeta_*},\quad
 H=h/q\le h^{\xi_0},\quad p_u=1\wedge\sqrt{h/u}.
\]
For $q\le L^2$ this gives $s/q\le H^\zeta$ for each fixed $0<\zeta<\zeta_*$. The diameter endpoints lie in different covering balls of diameter $<4s$. Thus the maximizers lie within $(4+\sqrt d)s$ of a center, inside disjoint local balls of radius $a_0=C_ds$ for large fixed $C_d$.

For $P=L^2$ and $|p|+2|A|\le P/8$, vary the search ball $B(tp,P)$ over $|t|\le2$ to compare the actual and reflected positions at $t=\pm1$. {Orient normals in $\Sigma=\{u\in\sph^{d-1}:u^\top A>0\}$, reversing the intercept $X'\in\R$ and sign $\sigma\in\{-1,1\}$} together with $u$ to preserve score differences on open cells. {Put $l=X'/\delta-tu^\top p\in\R$. On $\mathcal P_A=\Sigma\times[-P,P]$ set $H_z(u,l)=\ind{u^\top z>l}\in\{0,1\}$ and use $\mu_t:\mathcal P_A\to\R$, $f:\Sigma\to\R$ below.} For $\nu$ uniform hemisphere probability times $\dd l/2$, the law on $|l|\le P$ per sign is
\[
 \frac{\delta}2(1+\delta\sigma\mu_t)\dd\nu,\qquad \mu_t=-l+t f,\qquad f=-u^\top p .
\]
Thus the count is $\operatorname{Bin}(n,\delta P)$ and only the conditional sign probabilities depend on $t$. Write $\PP_t,\E_t$ for the law and expectation, with superscript $\rm P$ for a Poisson sample of mean $n$. Unless stated otherwise, scale scores by $\delta$.

{Write $\mathcal N_r^{\rm loc}$ for the finite configuration of triples $(u,l,\sigma)$ with $\min_{Q=A,B}|l-u^\top Q|\le r$. Relative scores in the two local balls and their maximizing sets (closures of maximizing open cells) depend only on $\mathcal N_{a_0}^{\rm loc}$.} {Let $C_{\mdlgwhtsquare}$ be the event requiring} equal ball maxima $M_A=M_B$, each box meeting its local maximizing set, and strictly lower exterior scores. Then the union of the two local sets is the global maximizing set.

\subsection{Counts and reflection}
Let $\sumx$ sum over pairs in classes $q,s$ and average over phase. Couple all balls at $t=1$ by one sample. By \ref{a:R06} and \eqref{eq:P4}, under either law points within $k\delta\le1$ of the maximum lie in $B(0,P/32)$ up to $O_N(h^N)$, even over polynomially many specifications. Indeed $v^2/(4d)$ absorbs unit slack beyond $P/32$. All balls thus share this high set and $|p|+2|A|\le P/8$ for its endpoints.

For the Poisson sample {let $N_k:\Omega\to\Z_{\ge0}$ count} the $h$-boxes touching the closed high set and $\mathcal N_k$ require such contacts for a sequence $\mathcal I$ of $b$ boxes, with nearest-distance classes $d_i$. For $Y$ in \eqref{M:eq:poly}, fixed integer $m\ge0$ and {$a_i:\{2^jh:j=0,1,\ldots\}\to[0,\infty)$},
\begin{equation}
 \E\!\left[N_k^m\sum_{\mathcal I}\one_{\mathcal N_k}Y\prod_{i=2}^b a_i(d_i)\right]
 \le C(1+k)^B\prod_{i=2}^b\sum_{u\ge h}p_u a_i(u).           \label{N:eq:boxcost101}
\end{equation}
Apply \eqref{M:eq:poly} after appending $m$ boxes, allowing repetitions, since $\sum_{j\ge0}p_{2^jh}<\infty$. For many bands use \eqref{ax:eq:G.36}. For fixed size use the bounded ratio in Appendix~\ref{sec:poisson-local} on $|X|\le\delta P$.

{Define $F_0,F$ as measurable maps from local configurations $\mathcal N_{a_0}^{\rm loc}$ to $[-1,1]$. On the union of local maximizing sets} let $F_0=\pm\beta(T_n)$ according as $X_n^+$ lies on side $A$ or $B$, requiring $E_n$, class $s$ and the specified endpoint boxes, and set $F_0=0$ otherwise. The involution $\iota(u,l,\sigma)=(u,-l,-\sigma)$ reflects scores and sends $t$ to $-t$. Thus $F=(F_0-F_0\circ\iota)/2$ is odd, {with $|F|\le\one_{J_{\mdlgwhtsquare}}$, where $J_{\mdlgwhtsquare}$ is the event that the specification or its reflection holds}. This event and $C_{\mdlgwhtsquare}$ are invariant. Count the endpoint boxes and, for $s\gg h$, one more at nearest-center distance $\asymp s$, forced by $t(K_n)\ge s$ and $a_0=C_ds$. Then
\begin{equation}
 \sumx \PP_1(C_{\mdlgwhtsquare})\le C p_q,\qquad
 \sumx \PP_1(C_{\mdlgwhtsquare}\cap J_{\mdlgwhtsquare})\le C p_qp_s .
 \label{N:eq:twofixed}
\end{equation}
This also holds under $\PP_1^{\rm P}$. Rounding the test arguments costs $O(h)\PP(E_n)\lesssim h\sum_{q\gtrsim h^{1-\xi_0}}p_q=O(h^{1+\xi_0/2})$. {\msrevisioncolor Define $D_\varphi:\R^d\times\R^d\to\R$ by $D_\varphi(p,A)=\varphi(p+A)-\varphi(p-A)$. Reflection preserves the phase law and sends $(p,A)$ to $(-p,A)$ after reordering, so evenness of $\varphi$ reverses the sign of $D_\varphi$.} Averaging gives
\begin{equation}
 Z_n(\beta;\varphi)=\sum_{q,s}\sumx D_\varphi(p,A)\E_1[F\one_{C_{\mdlgwhtsquare}}]+O(h^{1+\xi_0/2}),
 \quad |D_\varphi|\le2q . \label{N:eq:boxsum}
\end{equation}
{\msrevisioncolor For the exponential test we write $D_{F_R}(p,A)$ and reserve $D_R$ for the constant $\E F_R(U_*)>0$.}

\section{Interpolation at two endpoints and upper bounds on exterior scores}\label{N:sec:base}
Proposition~\ref{N:pr:weak} compares two positions after normalization by a common Gaussian factor. Lemma~\ref{N:le:mass} controls near contacts in its proof.
\subsection{Poisson sample and two positions}
Until Section~\ref{N:sec:gauss}, $\E_t$ uses the following mixture. {Define the distances $d_{\rm pl}(u,l)=\min_{P'=A,B}|l-u^\top P'|$ on $\mathcal P_A$ and $d_0(z)=\min_{P'=A,B}|z-P'|$ on $\R^d$, both in $[0,\infty)$.} {For a piecewise constant $\lambda:[0,\infty)\to[0,1]$ evaluated at $d_{\rm pl}$, take independent Poisson measures $N_\sigma$ on $\mathcal P_A$} of intensities $(1-\lambda)(1+\sigma\delta\mu_t)\dd\nu/(2h)$ and independent white noise $W+\sqrt\lambda\mu_t\dd\nu$. {Define $\mathcal X:L^2(\nu)\to L^2(\Omega)$ by}
\[
 \mathcal X(\psi)=\delta\sum_\sigma\sigma N_\sigma(\psi)
       +W(\sqrt\lambda\psi)+\langle\lambda\mu_t,\psi\rangle.
\]
Here $W$ is centered with control $\nu$. Functions of these observations (including means) are held fixed as position varies. We may split off constant Poisson intensities as independent colors.

To vary the height difference independently of the other comparisons, choose a symmetric band $E$ where $H_A=1,H_B=0$, with intercept distance at least $c_0 q$ from both endpoints. For example, take $u^\top A\ge c q$ and $|l|\le c q/2$. Then $\nu(E)\asymp q$. {For $i\in B(0,P)$ define $\chi:B(0,P)\to[0,1]$ with $\chi_i=\chi(i)$, and $v_*,v_i,e\in L^2(\nu)$ by}
\[
 \chi_i=\nu(E)^{-1}\int_E H_i\dd\nu,\quad v_*=H_A-H_B,\quad
 v_i=H_i-H_B-\chi_i v_*,\quad e=\one_E/\sqrt{\nu(E)}.
\]
Near the two endpoints $\chi$ equals one and zero, respectively, and has Lipschitz constant at most $C/q$. {Let $m_A,m_B$ be real-valued local random adjustments to the endpoint scores and define the real random variables}
\[
 D=\mathcal X(v_*)+m_A-m_B,\qquad X_i=\mathcal X(v_i)-\chi_i m_A-(1-\chi_i)m_B .
\]
Taking $m_{P'}=M_{P'}-\mathcal X(H_{P'})$ gives the original comparisons at $D=0$. The direction $e$ varies $D$ alone, since $\langle e,v_*\rangle=\sqrt{\nu(E)}$ and $\langle e,v_i\rangle=0$.

Set $w=\delta L^{B_1}$ and $x=\delta/w$ with $B_1$ fixed sufficiently large. {Define $K_w:\R\to(0,1]$ by}
\[
 K_w(D)=\frac{\exp(-D^2/(2w^2))}{\sum_{k\in\Z}\exp(-k^2h/(2w^2))}.
\]
Then $K_w(0)\asymp x$. For dyadic $r\ge hL^{K_1}$ let $|V|\le1$, $|m_A|+|m_B|\le\delta L^{30}$ depend only on observations with $d_{\rm pl}\le r$, and take $\lambda=\theta_0$ outside. {Let $H_I:\Omega\to\{0,1\}$ indicate $X_i\le-\delta/2$ throughout a dense set avoiding hyperplanes in the region $d_0(i)\in I$. On the grid $\Lambda$ below use $\Lambda_I=\{i\in\Lambda:d_0(i)\in I\}$ and $G_I:\R^{\Lambda_I}\to(0,1]$ given by $G_I(X)=\exp(-\sum_{i\in\Lambda_I}e^{X_i/w})$.} At a Poisson tie the hard bound means strict inferiority to the local maxima. {For such $(V,r)$ define $\jcal_t(V,r)\in\R$ and $\mc_t(V,r)\ge0$ by}
\[
 \jcal_t(V,r)=\E_t[V K_w(D)H_{\ge r}],\qquad
 \mc_t(V,r)=\jcal_t(|V|,r).
\]
Here $\ge r$ means $[r,\infty)$. For small $r$ fix large dyadic $C_1,C_8$ and set $c=C_1r$, $a=C_8c$, $U=VH_{[r,c)}$. Interpolate on $d_{\rm pl}>a$ alone from $\theta_0$ to $1$, independently of $U$. Write $\jcal_{t,\theta},\mc_{t,\theta}$ for the integrals of $UK_wG_{\ge c},|U|K_wG_{\ge c}$.

For the fully Gaussian field {define $Z:[-2,2]\to(0,\infty)$ by taking $Z(t)$ to be} the density of $\mathcal X(v_*)$ at zero times the conditional probability there of $\mathcal X(v_i)\le0$ throughout the grid. Put $\mG=(\log Z)'$.

For $G_I,Z(t)$ we use one grid at all radii, starting with the reflection-invariant mesh $\Delta_0=h/\lceil h^{-2}\rceil$ through $A,B$ ($A-B\in h\Z^d$). Round local radii up to shell boundaries $2^kP/3$ without changing $h,q,s$. To obtain nets inside every shell of lower radius $\ge h$, process even then odd $k$. In each batch extend the grid maximally by symmetric pairs within each shell with spacing $\gamma$ equal to $1/100$ of the previous minimum. Same-parity shells are at least $h$ apart. Within a shell take a segment of length $12\gamma$ from any point, moving toward the nearer center near the outer edge, orthogonally to $A-B$ with nonnegative radial component near the inner edge, or toward zero near the search sphere ($2P/3<d_0<4P/3$). Its $\gamma$-neighborhood meets at most one old point. A segment point $\gamma$ away from it and zero must be within $\gamma$ of a new point by maximality. Thus spacing and covering radius are of order $h^3$.
\begin{proposition}\label{N:pr:weak}
For sufficiently large fixed $C_2,B_1,K_1$, whenever $|t-t'|\le L^{-C_2}$ and $|t|,|t'|\le2$,
\begin{equation}
 |\jcal_t(V,r)-Z(t)\jcal_{t'}(V,r)/Z(t')|
 \le L^{C_3}\sqrt{r/q}\{\mc_t(V,r)+\mc_{t'}(V,r)\}
       +e^{-L^{10}}\|V\|_\infty .                         \label{N:eq:weak}
\end{equation}
The same $Z$ applies to all radii and local functions.
\end{proposition}
Below $\lp$ denotes an upper bound up to fixed logarithmic powers. We allow additive error $O(\exp(-c' L^{12}))\|V\|_\infty$ per interpolation step. In applying Appendix~\ref{app:B} here, raise the truncation powers. Specifically, truncate Gaussian deviations at $L^8$ standard deviations and count deviations at $L^8$ standard deviations plus $L^{16}$. Use tolerance $wL^{40}$ for the upper bounds. Take $K_1$ sufficiently large relative to $B_1$.
Neither $C_2$ nor the logarithmic powers required in the Gaussian comparison depend on $B_1,K_1$.

\subsection{One or two regions near the upper bound}
Fix the position and $\theta$ and assume $r\le q L^{-C_0}$, with $C_0$ sufficiently large and fixed. For shells $j\le d_0<2j$ with $j\ge c$ choose widths $W_j\ge wL^{40}$ satisfying $W_j/\sqrt j\le L^{-30}$. Restrict the first and last shells to the search ball as needed.
Write $\mathcal R$ for the relaxed constraints $|D|\le C w L^{40}$ and $X_i\le C W_j$ on all shells. Let $B_j$ denote the condition that the shell supremum is at least $-C W_j$. The next lemma allows every mixing proportion, including on the band $E$.
\begin{lemma}\label{N:le:mass}
Let $M$ be the smaller of the expectations of $|U|K_w$ multiplied by $H_{\ge c}$ and by $G_{\ge c}$. Then
\[
 x\E|U|\one_{\mathcal R}\lp M,\qquad
 x\E|U|\one_{\mathcal R\cap B_j}\lp (W_j/\sqrt j)M .
\]
If two shells are separated by a sufficiently large fixed factor, multiply the two factors. When $W_j=wL^{40}$ throughout, put $z_i=e^{X_i/w}$ and $Z_0=\sum_{d_0(i)\ge c}z_i$. For grid point pairs on shells within a fixed factor of $j$ and satisfying $\max(d_0(i),d_0(k))\ge a$,
\begin{equation}
 \E|U|K_w(D)e^{-Z_0/2}\!
   \sum_{i,k}z_i z_k\min(\sqrt{|i-k|},\sqrt j)
       \lp w\,\frac{w}{\sqrt j}M .                          \label{N:eq:dist}
\end{equation}
Any fixed positive constant can replace $1/2$.
Add $O(\exp(-c'L^{12}))\|V\|_\infty$ to every bound. Any $\delta\le w\le L^{-80}\sqrt c$ is admissible, and the bounds persist with any fixed positive coefficient in the exponent of $G$.
\end{lemma}
\begin{proof}
We can bound the difference between the grid and full shell suprema by $\delta L^{25}$. Indeed, the count intersecting a $C h^3$ neighborhood of a net point has mean $O(h^2)$ and may be truncated at $L^{15}$. For Gaussian increments connect nets of mesh $h^3 2^{-k}$ and truncate at $L^8+k$ standard deviations.
For variation of $\chi$ use the cutoff $\|\mathcal X(v_*)\|\le L^{12}\sqrt q$. These exceptions meet the stated precision, including on the supplemented grid.

\phantomsection\label{N:sub:layergeom}
We construct a layer that raises the score equally near all designated centers and by less outside their neighborhoods. For a fixed number $m$ of centers $P_b$ separated by $\gtrsim j$, take $0<r_b\le j$ and $J>m(d-1)$ small caps. Require $|u^\top(P_b-P_{b'})|\gtrsim|P_b-P_{b'}|$ throughout each cap for $b\ne b'$, and any $d$ cap centers uniformly linearly independent. General position and compactness of the tuples of difference directions give a finite list of choices.

In each cap and at each center add a positive and a negative plane with $l-u^\top P_b$ in $\gamma r_b[-2,-1]$ and $\gamma r_b[1,2]$, respectively. For small fixed $\rho>0$ and sufficiently small cap radii and $\gamma$, {\msrevisioncolor the added score in integer steps is a function $R_{\rm layer}:\R^d\to\Z$ satisfying}
\begin{equation}
 {\msrevisioncolor R_{\rm layer}\le J,\quad R_{\rm layer}|_{B(P_b,\gamma r_b/2)}=J,}\quad
 {\msrevisioncolor R_{\rm layer}\le J-1}\ \text{ on }\ \Big(\bigcup_b B(P_b,\rho r_b)\Big)^c .
                                                               \label{N:eq:protect101}
\end{equation}
Near any center only its $J$ pairs contribute, each at most one. Outside, a contributing cap center has absolute projection on the unit direction from $P_b$ at most the cap radius plus $2\gamma/\rho$, allowing at most $d-1$ caps per center.

For $A,B$ take widths $j$, first using their midpoint instead if $q<\gamma j/4$ with the merged constants, otherwise treating them separately with new constants. All other centers are $\gtrsim j$ from both. With $\gamma$ small compared with this separation ratio, both endpoint neighborhoods are protected and each band has measure $\asymp r_b$ with $d_{\rm pl}\gtrsim j$. Extend independently to $|l|\le4P$ if needed.

To bound the change of measure due to this layer, consider one band $D'$ of measure $t$. If $\int_{D'}\lambda\dd\nu\ge t/2$, shift the white noise by $g=\pm\delta\sqrt\lambda\one_{D'}/\int_{D'}\lambda\dd\nu$. {\msrevisioncolor This averages the effect of adding a plane in the band. The resulting $R_{\rm layer}$ can be real-valued and still satisfies \eqref{N:eq:protect101} by linearity.} Otherwise $\nu(D'\cap\{\lambda\le3/4\})\ge t/3$, so extract a color of fixed intensity with the specified sign and add one hyperplane. For overlapping bands allocate independent colors or variance components in fixed proportions (use $g/\sqrt\beta$ for variance fraction $\beta$).
{\msrevisioncolor For $N\sim\mathrm{Pois}(\mu)$ with $\mu\asymp t/h$, take locations in order from an independent i.i.d.\ sequence. At a realized count $j\in\mathbb N_0$, put $L_k(j)=\pi_\mu(j+k)/\pi_\mu(j)$ for $k\in\Z$. The shift requires $j+k\ge0$, and the ratio is zero otherwise. For $|j-\mu|+|k|\le\mu/2$,}
\begin{equation}
 {\msrevisioncolor \log L_k(j)=\log\frac{\PP(N=j+k)}{\PP(N=j)}}
 =\log\frac{\mu^k {\msrevisioncolor j}!}{({\msrevisioncolor j}+k)!}
 =-\frac{k({\msrevisioncolor j}-\mu)}{\mu}
 +O\!\left(\frac{k^2+|k|}{\mu}+\frac{|k|({\msrevisioncolor j}-\mu)^2}{\mu^2}\right).  \label{N:eq:countshift101}
\end{equation}
This follows by summing the Taylor expansion of $-\log(1+({\msrevisioncolor j}-\mu+i)/\mu)$ over $1\le i\le k$ (negate the sum over $k<i\le0$ for $k<0$). A single addition has density ${\msrevisioncolor L_{-1}(j)}={\msrevisioncolor j}/\mu$ even at zero, and a Gaussian shift has density $e^{W(g)-\|g\|^2/2}$. For independent Poisson bands of widths $t_i\gtrsim u\ge h$, expand the product to get
\begin{equation}
 W_{\rm P}=\prod_i N_i/\mu_i,\qquad
 |W_{\rm P}-1|\le C p_u \prod_i(1+|N_i-\mu_i|/\sqrt{\mu_i}) . \label{N:eq:band101}
\end{equation}
{\msrevisioncolor Let $\mathcal T$ act on observations augmented by the independent location sequences, applying all count increments and Gaussian shifts with the sequences fixed. Write $F^\prime=F\circ\mathcal T$ for any test on this space. Even for mixtures,} if $t_{\min}=\min_{D'}\nu(D')\gtrsim h L^{40}$ then $\|g\|$ or $\mu^{-1/2}$ is $O(\delta/\sqrt t)$. Truncating deviations before and after the shift $\mathcal T$ at $L^8$ standard deviations gives
\begin{equation}
 |\E[F\circ\mathcal T]-\E F|\le CL^8\delta\,t_{\min}^{-1/2}\E|F|
     +O(e^{-c L^{12}})\|F\|_\infty .                           \label{N:eq:layer100}
\end{equation}

We use the layer to lower relative scores on a region $S$ in shell $j$ while preserving the endpoint gap. Put $m_S=\sup_{i\in S}X_i$ and $B_S=\{m_S\ge-CW_j\}$. In \eqref{N:eq:protect101} set all $r_b$ equal to $j$, protect both endpoints and the region to retain, and place $S$ outside the balls of radius $\rho j$. For sufficiently large $C_1$ we have $d_{\rm pl}>r$, so $V,m_A,m_B$ are unchanged and
\[
 D'=D,\qquad X'_i-X_i=\delta\{{\msrevisioncolor R_{\rm layer}(i)-J}\}\le0,\qquad m'_S\le m_S-\delta .
\]
If needed, multiply $F_0=|U|\one_{\mathcal R}$ by the indicator of contact in the protected region. The admissible set $I_D$ for $D$ is arbitrary. Since $F_0'\ge F_0$ and $m_S\le CW_j$ on the support of $F_0$,
\[
 F=F_0\min\left(1,\frac{(CW_j-m_S)_+}{2CW_j+\delta}\right)
 \quad\Longrightarrow\quad F'-F\ge\frac{\delta F_0\one_{B_S}}{2CW_j+\delta}.
\]
Thus \eqref{N:eq:layer100} with $t_{\min}\asymp j$ gives
\begin{equation}
 \E[F_0\one_{B_S}]\le C'L^8(W_j/\sqrt j)\E F_0
                   +O(e^{-c L^{12}})\|F_0\|_\infty .          \label{N:eq:contact101}
\end{equation}
The estimate holds for every bounded $F_0\ge0$ with the same monotonicity and support properties. For separated shells remove contact in the larger shell first. The smaller shell lies in regions of constant shift about the endpoints.

Since $\sum_jL^8W_j/\sqrt j=O(L^{-21})$, \eqref{N:eq:contact101} allows us to remove contacts at a loss of at most half the relaxed mass under any restriction on the height difference, including $D=0$. Off contacts both $H_{\ge c},G_{\ge c}\ge1/2$ allowing for the net error. Partition $|D|\le CwL^{40}$ into $O(L^{40})$ intervals of length $w$, shifting each back to $|D|\le2w$ by the nearest integer number $k$ of steps in $E$. Use the Gaussian shift if its fraction is at least half, otherwise shift the positive count. By \eqref{N:eq:countshift101} or Gaussian translation the absolute log ratio is $O(L^8|k|\delta/\sqrt q+k^2 h/q)=o(1)$ on the cutoffs, which allow removal. Endpoint neighborhoods are unchanged and all other comparisons move by $O(wL^{40})$. Remove contacts after enlarging the widths by a fixed factor and use $K_w\gtrsim x$ there. Applying \eqref{N:eq:contact101} before this transfer gives both contact bounds.

For shells of comparable radii, we also need the distance between the two grid points. Given $d_0(i)\asymp j$, set $F_i=|U|K_w(D)z_i e^{-Z_0/2}$. Then $\E\sum_iF_i(1+Z_0)\lp(w/\sqrt j)M$ by single contact at $j$, since $Z_0(1+Z_0)e^{-Z_0/2}\lesssim1$ and the complement of $\mathcal R\cap B_j$ is negligible. This suffices for $|i-k|\le hL^{40}$ since $\sqrt h\le w$. For $hL^{40}\le l\le j$ take $S_i(l)=\{k:d_0(k)\asymp j,\ |i-k|\ge l\}$. Protect $A,B,i$ with widths $j,j,l$ in \eqref{N:eq:protect101}. Small $\rho$ excludes $S_i(l)$ and large $C_8$ ensures $d_{\rm pl}>c$ since $j\gtrsim a$. Thus $U,D,X_i$ stay fixed, other comparisons do not increase, and $x\le1$ gives
\[
 F_i'-F_i\ge F_i(Z_0-Z_0')/2\ge(x/4)F_i\sum_{k\in S_i(l)}z_k .
\]
Thus \eqref{N:eq:layer100} gives $\sqrt l\,\E\sum_i F_i\sum_{k\in S_i(l)}z_k\lp (\delta/x)\E\sum_i F_i$. Sum over dyadic $l$ including both endpoints. Polynomial grid size absorbs additive errors. Any fixed positive exponential coefficient works.
\end{proof}

\section{Terms differentiating the tie approximation}\label{N:sec:actualpin}
An exterior derivative forces a near contact, whereas a derivative of the tie kernel alone need not. We recover the missing factor by varying the height difference.

In Appendix~\ref{N:sec:base} retain $U=VH_{[r,c)}$, $G=G_{\ge c}$ and $H=h/q\le h^{\xi_0}$. Put $\gamma=w/\sqrt q$ and $x=\delta/w\le L^{-B_0}$ for large fixed $B_0$. Subject to Lemma~\ref{N:le:mass}, take $w=\delta H^{-\alpha}$, $0<\alpha<1/2$, or $w=\delta L^{B_1}$, $B_1\ge B_0$. Allow logarithmic powers and additive $O(e^{-cL^{12}})\|V\|_\infty$ in $\lesssim_L$. Restrict directions to $d_{\rm pl}>a$, keeping $E$ since $a=o(q)$. Hence
\begin{equation}
 \langle e,v_*\rangle=\sqrt{\nu(E)},\qquad
 \langle e,v_i\rangle=0,\qquad
 |v_i|\le1,\quad \nu(\operatorname{supp}v_i)\lesssim u_i:=d_0(i).
 \label{N:eq:pinorth}
\end{equation}
Indeed $v_i$ is the nearer-endpoint increment for $u_i<c_0q$ and otherwise has extra support of measure $O(q)$.

For $\mathcal R,B_u$ in Lemma~\ref{N:le:mass} take $W_u=wL^{40}$ and any $M$ satisfying, also at fixed multiples of these widths,
\begin{equation}
 x\E |U|\one_{\mathcal R}\lesssim_L M,\qquad
 x\E |U|\one_{\mathcal R\cap B_u}\lesssim_L (w/\sqrt u)M.      \label{N:eq:pinmass}
\end{equation}
This includes common majorants of the original masses by that lemma.

\begin{proposition}\label{N:pr:pininterp}\label{N:co:pinlog}
Under \eqref{N:eq:pinmass} and the preceding assumptions, differentiate $\E[U K_w(D)G(X)]$ with respect to the interpolation fraction and expand in the contribution of one hyperplane. The contribution of terms involving at least one derivative of $K_w$ is bounded for $h^{10}\le\theta\le1$ by
\begin{equation}
 C L^C\theta^{-1}x^2\gamma M+O(\exp(-cL^{12}))\|V\|_\infty,
 \qquad x^2\gamma=\sqrt H\,x.                           \label{N:eq:pinrate}
\end{equation}
Take absolute values after taking expectations term by term. For $w=\delta L^{B_1}$ we have $x^2\gamma=\sqrt H L^{-B_1}$. If the logarithmic exponent in \eqref{N:eq:pinmass} is independent of $B_1$, the exponent $C$ in this bound is also independent of $B_1$.
Integrating over $0\le\theta<h^{10}$ gives a bound $\lesssim_L h^9 M$ plus the same additive error.
\end{proposition}

\begin{proof}
For either smoothing width, {take $F=K_wG:\R\times\R^{\Lambda_{\ge c}}\to\R$ in coordinates $(D,X)$. At each $(u,l)$, $D_v$ is the directional derivative along $v=(v_*,(v_i)_i)$ evaluated there.} Gaussian differentiation and Poisson insertion give
\[
 \partial_\theta \E_\theta[U F]=
 \E_\theta\!\left[U\int_{d_{\rm pl}>a}
 \left\{\tfrac12D_v^2F+\mu_t D_v F-
 \sum_{\sigma=\pm1}\frac{1+\sigma\delta\mu_t}{2h}
       \big(F(\cdot+\sigma\delta v)-F\big)\right\}\dd\nu\right].
\]
The grid is finite, derivatives are bounded for fixed $n$ and the intensity is finite, justifying differentiation under both laws. Since $\delta^2=h$, orders one and two cancel. For $3\le k\le m=\lceil L\rceil$ the Taylor coefficient is $-\delta^{k-2}c_k/k!$, with $c_k=1,\delta\mu_t$ and $a_k=1,\delta$ at even and odd orders, respectively. {For an ordered exterior list $I$, $\partial_I$ differentiates successively in the listed coordinates, allowing repetitions, and $S\subset I$ requires} every label in the set $S$ to occur. With $z_i,Z_0$ from \eqref{N:eq:dist}, $j\le2m$, $b_*=e^{1/2}-1$,
\begin{align}
 |K_w^{(j)}(D)|&\le C^{j+1}j!\,x w^{-j} e^{-D^2/(4w^2)},\notag\\
 \frac{w^j}{2^j j!}\sum_{|I|=j,\,S\subset I}|\partial_I G|
 &\le e^{-(1-b_*)Z_0}\prod_{i\in S}(1-e^{-b_*z_i})
 \le e^{-Z_0/4}\prod_{i\in S}z_i .                         \label{N:eq:marked102}
\end{align}
Use Cauchy's estimate at radius $w$ and \eqref{ax:eq:I16} at $1/2$. These bounds suppress violations of the relaxed constraints and, for a differentiated label in shell $u$, failure of $B_u$, even after shifts by $\delta$ with fixed tolerance enlargement. Thus \eqref{N:eq:pinmass} bounds the integral remainder by $\lesssim_L w^{-2}(Cm)^{Cm}x^{m-1}M\lesssim_L h^{11}M$, since $w^{-2}\le h^{-1}$ and $x\le L^{-B_0}$ with $B_0$ large. On $\theta<h^{10}$ Taylor expansion to order two costs $\lesssim_L h^{10}w^{-2}xM$ after integration.

For terms involving the tie coordinate, we integrate by parts twice under the Gaussian law. First remove an exterior derivative $D_{v,0}=\sum_i v_i\partial_i$ if present, and otherwise remove $D_{v,*}=v_*\partial_D$. Denote it by $D_{v,l}$, the remaining list by $I$ and put $v_I=\prod_{j\in I}v_j$. By \eqref{N:eq:pinorth} and $\|v_*\|_2^2\asymp q$, {on $\mathcal H=L^2(\nu|_{\{d_{\rm pl}>a\}})$ the bounded linear projections} $T_*g=e\langle g,v_*\rangle/\sqrt{\nu(E)}$ and $T_0=1-T_*$ isolate these derivatives. For $f=T_l(c_kv_I)$,
\begin{align}
 \E\left[U\int c_kv_I D_{v,l}\partial_I F\dd\nu\right]
 &=\theta^{-1/2}\E[U W(f)\partial_I F]\label{N:eq:pinfirst}\\
 &=\theta^{-1}\E[U Z_2\partial_{I'}F],\qquad
 Z_2=\frac{W(e)W(f)-\langle e,f\rangle}{\sqrt{\nu(E)}}.\label{N:eq:pinagain}
\end{align}
For tie terms $I$ retains a $*$. Remove one to form $I'$ in the second line, using $\partial_e=\sqrt{\theta\nu(E)}\partial_D$ on $F$. After integration, truncating $e^{O(L^2)}$ Gaussian directions at $L^6$ standard deviations costs $O(e^{-cL^{12}})\|V\|_\infty$. Suppress $(Ck)^{Ck}$, including binomial factors, until summation.

For the smallest exterior shell $u$ in $I'$ (or $q$ if absent), $\|f\|_2\lp a_k\sqrt u$, so $|Z_2|+|\partial_e Z_2|\lp a_k\sqrt{u/q}$. We seek the factor $\gamma$ beyond $\theta^{-1}a_k x^{k-2}M$. With an exterior label, \eqref{N:eq:marked102} and \eqref{N:eq:pinmass} give $\sqrt{u/q}\,(w/\sqrt u)=\gamma$. Otherwise the term is
\begin{equation}
 \theta^{-1}\delta^{k-2}\E[U Z_2 K_w^{(k-2)}(D)G(X)].          \label{N:eq:pinpure}
\end{equation}
For $\theta\ge1/2$ integrate along $e$ once more, replacing $Z_2$ by $W(e)Z_2-\partial_e Z_2$ and gaining $w/\sqrt{\theta\nu(E)}\lesssim\gamma$.

For $\theta<1/2$, we obtain the same gain by varying a single Poisson count. For one positive color in $E$, condition on its i.i.d.\ location sequence, the other colors and the noise. {\msrevisioncolor Only $N\sim\mathrm{Pois}(\lambda_E)$ varies, with $\lambda_E>0$ of order $q/h$.} Thus $U,Z_2$ are fixed and $D_{N+1}=D_N+\delta$. {\msrevisioncolor Set $G_N=G(X_N)$ and $G_{-1}=0$. For a scalar test $F:\R\to\R$ use the forward difference $\Delta_\delta F:\R\to\R$ given by $(\Delta_\delta F)(y)=F(y+\delta)-F(y)$. For integrable terms the Poisson recurrence gives}
\begin{equation}
 \E_N[(\Delta_\delta F)(D_N)G_N]
 =\E_N[F(D_N)\{{\msrevisioncolor (N/\lambda_E-1)G_N+(N/\lambda_E)(G_{N-1}-G_N)}\}].
 \label{N:eq:pindisc}
\end{equation}
Off negligible tails {\msrevisioncolor $|N/\lambda_E-1|\le L^6/\sqrt{\lambda_E}$}. Only shells $u\ge c_0q/2$ change, by at most $\delta$, so \eqref{ax:eq:I16} along the segment gives $|G_{N-1}-G_N|\lesssim x\sum_{u\ge c_0q/2}\one_{B_u}$ under relaxation, with both products negligible outside. For $|F(y)|\le Ax e^{-y^2/(8w^2)}$, \eqref{N:eq:pinmass} therefore gives
\[
 |\E[UZ_2(\Delta_\delta F)(D)G]|\lp Aa_k M({\msrevisioncolor \lambda_E^{-1/2}}+x\gamma)\lesssim Aa_k M\delta/\sqrt q .
\]
For $j=k-2\ge1$ take $F(y)=\delta\sum_{r\ge1}K_w^{(j)}(y-r\delta)$, so $\Delta_\delta F=\delta K_w^{(j)}$. By \eqref{N:eq:marked102}, $A=C^{j+1}j!w^{1-j}$ works for $y\le0$ and for the negative sum over $r\le0$ when $y>0$. The difference has Fourier coefficients $\sqrt{2\pi}w K_w(0)(2\pi\mathrm i r/\delta)^j e^{-2\pi^2 r^2/x^2}$ by Gaussian integration. Their absolute sum is $\lesssim xw^{1-j}e^{-c/x^2}$ for $j\le m$, $B_0\ge8$, negligible even after multiplying by $e^{CL^2}$. Thus \eqref{N:eq:pinpure} costs $\lp\theta^{-1}a_k x^j\gamma M$.
Treating $k=3,4$ separately and summing geometrically for $5\le k\le 2L$ with $x\le L^{-B_0}$ gives $\sum_{k=3}^m(Ck)^{Ck}a_kx^{k-2}\lesssim x^2+\delta x=(1+w)x^2$. Since $w\le L^{-80}\sqrt c$ and $c$ grows at most polynomially in $L$, this proves \eqref{N:eq:pinrate}.
\end{proof}

\section{Interpolation error as a function of exterior candidate distances}\label{N:sec:dist}
On $d_{\rm pl}>a$, the Lipschitz bound on $\chi$ gives
\begin{equation}
 \|v_i-v_k\|_2\le C\sqrt{|i-k|},\quad
 \|v_i\|_2\le C\sqrt{d_0(i)},\quad
 \|v_i\|_1\le C d_0(i).                                      \label{N:eq:4a}
\end{equation}
Indeed $|\chi_i-\chi_k|\lesssim 1\wedge(|i-k|/q)$. Use either position for positive bounds by Lemma~\ref{N:le:normal} for the ratios of $Z$.

\begin{lemma}
Replace the coefficient $L^{C_3}$ on the right of Proposition~\ref{N:pr:weak} by $A_0\ge1$.\label{N:le:step} Assume that proposition for all dyadic radii larger than $r$. Write $M_t^0=\mc_t(V,r)$ for the absolute mass at each position before interpolation. Between $\theta_0$ and one, the changes in the smoothed integrals satisfy
\begin{align}
 |\mc_{t,\theta}-\mc_{t,\theta_0}|
  &\lp x^2(w/\sqrt r)\mc_{t,\theta_0},                       \label{N:eq:masschange}\\
 |(\jcal_{t,\theta}-\jcal_{t,\theta_0})
 -\tfrac{Z(t)}{Z(t')}(\jcal_{t',\theta}-\jcal_{t',\theta_0})|
  &\lp (1+A_0)x^2(w/\sqrt q)(M_t^0+M_{t'}^0).               \label{N:eq:signchange}
\end{align}
We collect additive errors later. Assume $r\le q L^{-C_0}$ with $C_0$ sufficiently large.
\end{lemma}
\begin{proof}
Proposition~\ref{N:pr:pininterp} bounds the tie-coordinate terms. Integrate once by parts using \eqref{N:eq:pinfirst} for terms of orders $k=3,\ldots,\lceil L\rceil$ with derivatives only on exterior coordinates. With $|I|=k-2$, suppressing the common coefficient $-\delta^{k-2}/k!$ gives
\[
 \theta^{-1/2}\E\left[UK_w(D)\sum_I\sum_l
 W(T_0(c_k v_I v_l))\,\partial_l\partial_I G\right].
\]
Truncate noise only after integration by parts. Using $\theta^{-1/2}\le\theta^{-1}$ and removing the order factor $(Ck)^{Ck}$ and $\theta^{-1}x^{k-2}$ leaves derivative scale $1/w$. For odd orders let $u$ denote the smallest shell of all labels. By $c_k=\delta\mu_t$, $\|v_I v_l\|_2\lesssim\sqrt u$ and the contact from \eqref{N:eq:marked102}, we obtain $\delta\sqrt u(w/\sqrt u)/w=\delta$. Restoring the factors gives $\delta x=w x^2\lp x^2w/\sqrt q$.

For the remaining even orders, $c_k=1$. Let $i$ be the first label in the smallest shell of $I$. Terms with $n_i=\|v_i\|_2=0$ vanish. For $n_i>0$, we decompose the last direction using {the orthogonal projection $P_i:\mathcal H\to\mathcal H$ onto the span of $v_i$. Define $e_i,g_I,h_{Il}\in\mathcal H$ by}
\[
 e_i=T_0v_i/n_i,\qquad g_I=T_0(v_Iv_i)/n_i,\qquad
 h_{Il}=T_0\{v_I(1-P_i)v_l\}.
\]
By definition of $T_0$ we have $\langle e_i,v_*\rangle=0$ and $\langle e_i,v_l\rangle=\langle v_i,v_l\rangle/n_i$. Hence $T_0(v_Iv_l)=g_I\langle e_i,v_l\rangle+h_{Il}$ and $h_{Ii}=0$ give
\begin{equation}
 \sum_l W(T_0(v_Iv_l))\partial_l\partial_I G
 =\theta^{-1/2} W(g_I)\partial_{e_i}\partial_I G
   +\sum_{l\ne i}W(h_{Il})\partial_l\partial_I G .            \label{N:eq:nodiag101}
\end{equation}
Sum over all $l$ in the first term before integrating again. The directional derivative of $UK_w$ vanishes, so
\[
 \E[UK_w W(g_I)\partial_{e_i}\partial_I G]
 =\E[UK_w\{W(g_I)W(e_i)-\langle g_I,e_i\rangle\}\partial_I G].
\]
Since $|v_I|\le1$, $\|e_i\|_2+\|g_I\|_2\le C$. Contact in the largest shell $b$ of $I$ gives the factor $w/\sqrt b$.

To recover the same factor for the residual $h_{Il}$, we use two contacts. Let $u,b$ be the smallest and largest shells among the labels in $I,l$ and put $s_j=d_0(j)$. Up to a constant, $\|h_{Il}\|_2$ is bounded both by $\|(1-P_i)v_l\|_2\le\min(\|v_l\|_2,\|v_l-v_i\|_2)$ and by
$\|v_Iv_l\|_2+\|v_Iv_i\|_2|\langle v_i,v_l\rangle|/n_i^2\le n_i+\|v_i\|_1/n_i\lesssim\sqrt{s_i}$
since $i\in I$, $|v_l|\le1$ and $\nu(\operatorname{supp}v_i)\lesssim s_i$. Thus \eqref{N:eq:4a} gives $\|h_{Il}\|_2\lesssim\min(\sqrt u,\sqrt{|i-l|})$ as $u\asymp\min(s_i,s_l)$. For separated shells two contacts give $(\sqrt u/w)(w/\sqrt u)(w/\sqrt b)=w/\sqrt b$. For comparable shells retain $z_i z_l$ in \eqref{N:eq:marked102} and apply \eqref{N:eq:dist} to get the same factor $w^{-1}w(w/\sqrt b)$.
If $s_i<a$, then $v_i=0$ on the interpolation region, so every nonzero term satisfies $s_i\ge a$.

The factor $w/\sqrt b$ suffices for $b\gtrsim q$. For smaller $b$, we replace the Gaussian coefficients by local functions common to both positions. Each $T_0g$ above has input supported on $d_{\rm pl}\le Cb$, so
$\|T_*g\|_2=|\langle g,v_*\rangle|/\sqrt{\nu(E)}\lesssim\sqrt{b/q}\|g\|_2$
and $|\langle\mu_t,g\rangle|\lp\sqrt b\|g\|_2$. Replace $W(T_0g)$ by the observation $W(g)+\sqrt\theta\langle\mu_t,g\rangle$ clipped at $\pm L^{10}\|g\|_2$, keeping $\langle g_I,e_i\rangle$ fixed. The input norms are at most one for $e_i,g_I$ and obey both residual bounds for $h_{Il}$. The change therefore costs a factor $\lp(w/\sqrt b)(\sqrt{b/q}+\sqrt b)\lp w/\sqrt q$, with the same exceptional error for all $e^{O(L^2)}$ directions.

To apply the induction hypothesis, choose a dyadic cutoff $D_0\asymp b$ with $D_0\ge a$, taking $D_0/b$ large enough for the two-contact estimate and the range of labels. Use the product identity \eqref{N:eq:shellswitch} below to replace $G_{\ge D_0}$ by $H_{\ge D_0}$ plus shell corrections, keeping $K_w$ fixed. For the correction at $l\ge D_0$ require contact in $l$ and one original shell ($b$ or $u$ for the respective terms of \eqref{N:eq:nodiag101}). By Lemma~\ref{N:le:mass} the mass factors are at most
\[
 (w/\sqrt b)(w/\sqrt l)\le w/\sqrt l,\qquad
 (\sqrt u/w)(w/\sqrt u)(w/\sqrt l)=w/\sqrt l .
\]
Hence the hard term costs $\lp(w/\sqrt b)\mc_{t,\theta}$ by subtraction and geometric summation. At cutoff $D_{\rm cut}=D_0$ or $2l$, the coefficient of the absolute masses at both positions is $\lp w/\sqrt{D_{\rm cut}}$. For $D_{\rm cut}<c_0q$ the multiplier is observable within this radius $>r$ and the mixing fraction is constant beyond it. Induction thus adds a factor $A_0\sqrt{D_{\rm cut}/q}$, with normalization by the sup norm affecting only additive errors. Above this range use absolute values. Both cases give $\lp A_0w/\sqrt q$.

For the absolute masses, $w/\sqrt b\le C w/\sqrt r$ allows us to integrate the derivative bound without the recursion. Sum the order factors $(Ck)^{Ck}$ and logarithmic powers together with $x^{k-2}$ as at the end of Proposition~\ref{N:pr:pininterp}. Over $\theta\ge h^{10}$ the integral of $\theta^{-1}$ is $O(L)$. On $[0,h^{10}]$ use the same type of upper bound. The integral of the derivative coefficient for the positive mass is $CL^C x^2 w/\sqrt r=o(1)$. Gronwall's inequality gives \eqref{N:eq:masschange}, which together with Lemma~\ref{N:le:mass} yields $\mc_{t,\theta}\lp M_t^0$. Using this in the signed estimate proves \eqref{N:eq:signchange}.
\end{proof}

\section{Bounds with supplementary Gaussian observations and recovery of the fixed-size sample}\label{N:sec:gauss}
\subsection{Common normalization and conditional means in two balls}
We first justify using $Z(t)$. {For real $g\in L^2(\nu)$ on the observed band, let $\mathcal Y(g)=W(g)+\langle g,\mu_t\rangle$ be the square-integrable Gaussian random variable obtained from the centered white noise $W$ with control $\nu$. The score at $z$ in the search ball is $Y(z)=\mathcal Y(H_z)$. Pin $Y(A)-Y(B)=\mathcal Y(v_*)$ to zero and impose $Y(i)\le Y(A)$ at all grid points with $d_0(i)\ge R$.} {Let $Z_R(t)$ be the density of this difference at zero times the conditional probability of the grid constraints given the tie.} The case $R=0$ gives $Z(t)$.
\begin{lemma}\label{N:le:normal}
Suppose $R\ll q$ and $h^3\le R$. {Let $\mathcal F$ be the $\sigma$-field generated by the relative scores including their means in the two endpoint balls of radius $R$. Write $\PP_o,E_o$ for the law and expectation given the tie and exterior grid constraints above. Define $I_{R,t}:L^\infty(\mathcal F,\PP_o)\to\R$ by $I_{R,t}(F)=Z_R(t)E_o F$. For a bounded measurable function $F$ of these scores independent of position, we have}
\[
 |I_{R,t}(F)-Z(t)I_{R,t'}(F)/Z(t')|
 \lp \sqrt R\,\{I_{R,t}(|F|)+I_{R,t'}(|F|)\}+ e^{-c'L^{13}}\|F\|_\infty .
\]
Here $|t-t'|\le L^{-C_2}$. We may ensure $|\mG(t)|\le L^C$ and $1/2\le Z(t)/Z(t')\le2$.
\end{lemma}
\begin{proof}
After centered pinning the increments from the nearer endpoint are bounded by $CL^2\sqrt j$ on each shell $[j,2j]$ simultaneously with probability at least $1/2$ by a grid union bound. Subtract $C'L^2\sqrt j$ there by smooth radial cutoffs at both endpoints supported on $[j/2,4j]$, zero within $j/4$ of the other endpoint and unmodified beyond $j/2$. This preserves the pin and costs $O(L^2)$ in norm per scale by \eqref{eq:E2}. The $O(L)$ scales and projected mean of norm $\le\|\mu_t\|\lesssim L^3$ give probability $\ge e^{-CL^6}$ by the shift density second moment. The pin density is between $e^{-CL^6}$ and $C/\sqrt q$ by variance $\asymp q$ and the same mean bound.

{The centered score for changes in $t$ is $Y_f=W(f)$.} {Before conditioning, integration in $l$ and the identity $\int uu^\top\dd\sigma_+(u)=\II/d$ for the uniform hemisphere law give, for $P'\in\{A,B\}$,
\[
 \Cov(Y_f,Y(i)-Y(P'))=\langle f,H_i-H_{P'}\rangle=-(i-P')^\top p/(2d).
\]} Hence \eqref{L:eq:tower102}, with $|\beta|\lesssim |p|$ after normalization, gives
\begin{equation}
 \|E_o[Y_f\mid\mathcal F]-E_o Y_f\|_{L^k(\PP_o)}
 \le C k L^C\sqrt R,\qquad k\ge2.                            \label{N:eq:reg}
\end{equation}

{\msrevisioncolor For each $t$ define $u_t:L^1(\PP_o)\to\R$ by $u_t(X)=E_o X$. Let $J_R$ indicate that $Y(i)\le Y(A)$ at every grid point with $d_0(i)<R$. Its conditional probability is $\pi_{R,t}=u_t(J_R)=Z(t)/Z_R(t)\ge e^{-CL^6}$.} The Gaussian likelihood $e^{sY_f-s^2\|f\|^2/2}$ at a shift $s$ applies also to the joint integral at the pin by Gaussian regression. Thus $(\log Z)'=E_o[J_R Y_f]/{\msrevisioncolor \pi_{R,t}}$ is polynomial in $L$ by truncation at $L^8$ standard deviations, proving the ratio assertion.

We record the normalization argument for reuse. Write $\mathfrak a=\sqrt R$. {\msrevisioncolor For a fixed measurable function $X$ of the local scores with $\|X\|_\infty\le h^{-C}$}, $k\ge L^{D+1}$ and fixed $D\ge13$, splitting at $u_t(|X|)=e^{-2L^D}$ gives $\|X\|_{1+1/k,o}\le C u_t(|X|)+e^{-L^D}$. For $k=\lceil L^{D+1}\rceil$, apply \eqref{N:eq:reg} at $k+1$ and H\"older with $1+1/k$ to obtain
\[
 |u_t'(X)|=|\Cov_o(X,Y_f)|\lp \mathfrak a u_t(|X|)+e^{-L^D}.
\]
Taking $X=J_R$ gives $|(\log {\msrevisioncolor \pi_{R,t}})'|\lp \mathfrak a$. {\msrevisioncolor For fixed $X$, any differentiable real function $t\mapsto b_t(X)$ with} $|b_t(X)|\lp u_t(|X|)+e^{-L^D}$ and $|b_t'(X)|\lp \mathfrak a\, u_t(|X|)+e^{-L^D}$ satisfies $|(b_t(X)/{\msrevisioncolor \pi_{R,t}})'|\lp \mathfrak a u_t(|X|)/{\msrevisioncolor \pi_{R,t}}+e^{-L^D/2}$. On intervals with $L^C \mathfrak a |t-t'|\le1$ for the implied power, integrate first for $b_t=u_t$ on $|X|$ by Gronwall, then for $b_t(X)$. This gives the lemma with $D=13$ for $X=F/\|F\|_\infty$ when $F\ne0$ since $I_{R,t}(X)/Z(t)=u_t(X)/{\msrevisioncolor \pi_{R,t}}$. Independent auxiliary variables are allowed.
\end{proof}

\subsection{The interpolation endpoint retaining the inner sample}
At $\theta=1$ complete the outer Gaussian field $\mathcal Y$ independently inside $d_{\rm pl}\le a$ {\msrevisioncolor and retain the original $U$. For $g\in L^2(\nu)$ define the difference of the inner random integrals by $\Lambda(g)=(\mathcal X-\mathcal Y)(\one_{\{d_{\rm pl}\le a\}}g)$.} Given all but $W(e)$ (information $\mathcal D$), write {\msrevisioncolor $D=d_*+\sigma_E W(e)+u$ with $\mathcal Y(v_*)=d_*+\sigma_E W(e)$ and $\sigma_E=\sqrt{\nu(E)}>0$ satisfying $\sigma_E^2\asymp q$}, $u=\Lambda(v_*)+m_A-m_B$. The other comparisons are $\mathcal D$-measurable. {\msrevisioncolor For the standard normal density $\phi:\R\to(0,\infty)$} and $c_w=\int K_w\asymp\delta$, Gaussian convolution gives
\begin{equation}
 \frac{\E[K_w(D)\mid\mathcal D]}{(c_w/{\msrevisioncolor \sigma_E}){\msrevisioncolor \phi}(d_*/{\msrevisioncolor \sigma_E})}
 =\frac{{\msrevisioncolor \sigma_E}}{\sqrt{{\msrevisioncolor \sigma_E}^2+w^2}}
   \exp\!\left\{\frac{d_*^2w^2/{\msrevisioncolor \sigma_E}^2-2d_*u-u^2}{2({\msrevisioncolor \sigma_E}^2+w^2)}\right\}. \label{N:eq:gaussconv}
\end{equation}
Gaussian and Poisson tails allow $|d_*|\lp\sqrt q$, $|u|\lp\sqrt a$ since both weights are $\lesssim c_w/\sqrt q$. The absolute log ratio is then $\lp w^2/q+\sqrt{a/q}\lp\sqrt{a/q}$, small for large $C_0$. For relaxed constraints under the denominator, return to $K_w$, restrict to $|D|\le wL^{40}$ and use $K_w\lesssim x$ and Lemma~\ref{N:le:mass}.

Next take dyadic radii from $R_0\asymp a L^{C_5}$ to $R_m\asymp q L^{-C_6}$. Choose $C_5,C_6$ sufficiently large and $C_0$ larger than their sum. Let $\Pi_R$ project orthogonally onto the relative score directions in the two balls. For inner grid points use
\[
 X_{i,R}=\mathcal X(\one_{d_{\rm pl}\le a}v_i)
 +\mathcal Y(\Pi_R\one_{d_{\rm pl}>a}v_i)
 -\chi_i m_A-(1-\chi_i)m_B.
\]
The two-band consequence \eqref{N:eq:collarproj} of \ref{a:B32} applies for $a<R/4$. For $d_0(i)<R$, $v_i$ is exactly the increment from the nearer endpoint. The norm of the narrow-band component omitted by projection thus bounds the discrepancy from the true mixed score by $CL^C a/\sqrt R$, with zero discrepancy for $d_0(i)<a$.
In the outer region the error from replacing the score by $\mathcal Y(v_i)$ is at most $CL^C\sqrt a$. These cutoffs follow from a union bound over the finite grid and exponential Poisson and Gaussian tail bounds. Pinning the center difference does not increase variance and shifts the mean by at most $CL^3$ times the norm.

Let $A_R$ be $U$ times the product of exponential factors based on $X_{i,R}$ over $[c,R)$ and the indicator of $\mathcal Y(v_i)\le0$ over $[R,\infty)$. Under the same density-weighted integral with the dedicated coordinate removed,
\begin{equation}
 c_w\int|A_R-U G_{\ge c}(X)|\lp \sqrt{a/R}\,\mc_{t,1}.      \label{N:eq:5a}
\end{equation}
{\msrevisioncolor Let $\varepsilon_j\ge0$ bound the discrepancy on shell $[j,2j)$ as above, taking $\varepsilon_j=0$ if $2j\le a$. Set $W_j=C(wL^{40}+\varepsilon_j)$.} Telescope over shells as in \eqref{eq:I8}. Both products are negligible outside relaxation, and changed factors agree up to negligible errors without contact. Inside $R$ use also $\|\nabla G\|_1\le C/w$. Returning by \eqref{N:eq:gaussconv}, Lemma~\ref{N:le:mass} for large $C_5$ gives the coefficient of $\mc_{t,1}$, also for partial shells,
\begin{equation}
 \sum_{j<R}\min(1,{\msrevisioncolor \varepsilon_j}/w)\frac{W_j}{\sqrt j}
 +\sum_{j\ge R}\frac{W_j}{\sqrt j}
 \lp\sum_{a\lesssim j<R}\frac{a}{\sqrt{Rj}}
       +\sum_{j\ge R}\sqrt{a/j}
 \lp\sqrt{a/R},                                                \label{N:eq:uniformcost}
\end{equation}
where we used $\min(1,{\msrevisioncolor \varepsilon_j}/w)(w+{\msrevisioncolor \varepsilon_j})\le2{\msrevisioncolor \varepsilon_j}$ and $w\le\sqrt a$.

The projected Gaussian integrals are measurable from local scores by $L^2$ approximation, with a common version by equivalence of the shifted laws. After factoring out exterior bounds beyond $R_0,2R$, respectively, apply Lemma~\ref{N:le:normal} to $A_{R_0},A_{2R}-A_R$. Changing the original inner law costs $\lp\sqrt a$ relatively under both cutoffs. Indeed the Poisson log ratio has centered linear variance $\lp a$ and remainder $\lp a+hN_a$ for local count $N_a$ ($hN_a\lp a$), and Gaussian translation gives the same bound. By \eqref{N:eq:5a} the coefficient of the two absolute masses is thus
$\lp\sqrt{R_0}+\sum_{R<R_m}\sqrt R\sqrt{a/R}+\sqrt{a/R_m}\lp\sqrt{r/q}$,
including the final error and \eqref{N:eq:gaussconv}.

\subsection{Descending induction and recovery of ties}
\begin{proof}[Proof of Proposition~\ref{N:pr:weak}]
Start at $r\ge qL^{-C_0}$ by absolute values, then halve $r$. Lemma~\ref{N:le:step} uses only radii $\ge a>r$. For dyadic shells, {\msrevisioncolor the signed difference $\Delta_j=H_{[j,2j)}-G_{[j,2j)}\in[-1,1]$} gives by telescoping
\begin{equation}
 H_{[a',b')}-G_{[a',b')}=
  \sum_{a'\le j<b'}G_{[a',j)}\Delta_j H_{[2j,b')}.
 \label{N:eq:shellswitch}
\end{equation}
At $\theta_0$ multiply by $UK_w(D)$ on $[c,\infty)$. Each summand costs $\lp(w/\sqrt j)M_t^0$ by Lemma~\ref{N:le:mass}. For $2j<c_0q$ its local multiplier is observable within $2j>r$, gaining $A_0\sqrt{2j/q}$ by induction for differences between positions. Otherwise absolute values suffice. Summing over $O(L)$ shells and applying Lemma~\ref{N:le:step} and the Gaussian endpoint gives coefficient
\[
 C L^{C_9}\{\sqrt{r/q}+(1+A_0)w/\sqrt q\}.
\]
Here $C_9$ is independent of $K_1$. Fix $B_1$ to satisfy Proposition~\ref{N:pr:pininterp}. Choose $C_3>C_9+C_0+3$, $A_0=L^{C_3}$, and $K_1/2>B_1+C_9+100$, respecting all previous lower bounds on $K_1$. Dividing the preceding expression by $A_0\sqrt{r/q}$ gives, by $r\ge hL^{K_1}$ and $w=\sqrt h\,L^{B_1}$, the bound $C L^{C_9-C_3}+2C L^{C_9+B_1-K_1/2}=o(1)$.

The additive errors through step $j$ are bounded by $e_j\|V\|_\infty$, where $e_0=0$ and $e_{j+1}\le e^{CL^3}(e_j+e^{-cL^{12}})$. Indeed $k\le\lceil L\rceil$, a grid of size $e^{O(L)}$, $w^{-1}\le h^{-1/2}$ and $\theta^{-1}\le h^{-10}$ allow the factor $e^{CL^3}$ for labels, derivatives, the discrete antiderivative and position cutoffs. The stated truncations, using $L^8$ standard deviations also in \eqref{N:eq:pinrate}, give the additive term. The $h^9$ Taylor error multiplies the mass separately. After $O(L)$ steps $e_j\le e^{-L^{10}}$.
\end{proof}

\phantomsection\label{N:sub:restore}
In the pure Poisson case, we recover the exact tie $D=0$ by shifting a single band count. Assume $r/q\le L^{-C_0}$ and $\delta\le w\le L^{-80}\sqrt q$. Let $V,m_A,m_B$ depend only on $d_{\rm pl}\le r$, with $m_A,m_B\in\delta\Z$. Fix the location sequence of one positive color in the dedicated band $E$. {On configurations augmented by this sequence, $\mathcal T_k$ replaces the count $n_E$ of mean $\mu\asymp q/h$ by $n_E+k$, leaving the sequence fixed. Its domain requires $k\in\Z$ and $n_E+k\ge0$.} Write $b_k=K_w(k\delta)$, $J=w/\delta$, and {\msrevisioncolor $L_k=L_k(n_E)$ as in \eqref{N:eq:countshift101}}. Truncate to $|k|\le JL^8$ and $|n_E-\mu|\le L^8\sqrt\mu$, incorporating these restrictions in the sums and right-hand expectations below. In either direction the tails beyond half the cutoffs are $O(e^{-cL^{12}})$. We suppress this error times $\|V\|_\infty$.
Since $D\circ\mathcal T_k=D+k\delta$ and $V\circ\mathcal T_k=V$, {for measurable functions $A',B'$ of the augmented configuration with values in $[-1,1]$} we have
\begin{equation}
 \begin{aligned}
 &\E_t^{\rm P}[V\{K_w(D)B'-\ind{D=0}A'\}]\\
 &=\E_t^{\rm P}\!\left[V\ind{D=0}\left\{
 A'\left(\sum_k b_kL_k-1\right)+\sum_k b_kL_k(B'\circ\mathcal T_k-A')\right\}\right].
 \end{aligned}                                               \label{N:eq:shift101}
\end{equation}
Indeed, in the integral on $D=k\delta$ we rewrote the count as $n_E+k$. By \eqref{N:eq:countshift101}, $b_{-k}=b_k$, and $\sum_k k^2 b_k\le CJ^2$,
\[
 L_k=1-k(n_E-\mu)/\mu+O(L^{16}(k^2+|k|)/\mu),\qquad
 \left|\sum_k b_kL_k-1\right|\lp J^2/\mu\lesssim w^2/q .
\]

{For a bounded local function $V$ and admissible radius $r>0$, define the real-valued integral} $I_t(V,r)=\E_t^{\rm P}[V\ind{D=0}H_{\ge r}]$. For $A'=B'=H_{\ge r}$,
\begin{equation}
 |\jcal_t(V,r)-I_t(V,r)|\lp(w/\sqrt q)I_t(|V|,r).              \label{N:eq:restore101}
\end{equation}
Only $d_0(i)\ge c_0q$ can change, by at most $wL^8$. Let $M'$ be the absolute tie mass after relaxing only these bounds by $wL^8$. Both $M'-I_t(|V|,r)$ and the second term of \eqref{N:eq:shift101} require contact there. By \eqref{N:eq:contact101} with $I_D=\{0\}$ they cost $\lesssim L^{16}\sum_{j\gtrsim q}(w/\sqrt j)M'=o(M')$, so $M'\le2I_t(|V|,r)$. A common integer step increase in both corrections preserves $D$ and the argument.

To recover the fixed sample size, we reweight the band count $N$, whose Poisson mean is $\lambda_0=n\delta P=P/h$, independent of position. For $Y=(N-\lambda_0)/\sqrt{\lambda_0}$ with $|Y|\le L^8$, \eqref{eq:fixband} with $p=\delta P$ gives, on exponentiating,
\[
 B(N)=R(N)=1+\tfrac12\delta P(1-Y^2)+O(L^C\delta^2).
\]
Indeed $|N-\lambda_0|\le\sqrt{\lambda_0}L^8=O(L^C/\delta)$. The ratio is bounded globally and both laws have exponential tails outside this range.

\section{Matching the endpoint heights and the linear likelihood term}\label{N:sec:twocollar}
We adjust the two heights by redistributing mass between opposite sides of each endpoint without changing the angular moment. Use {$tp$, $A=-B$, {\msrevisioncolor the exact distance $q=q_{\rm ex}=|A-B|$}, $e=(A-B)/q\in\sph^{d-1}$, $\Sigma=\{u\in\sph^{d-1}:u^\top e>0\}$}, $\nu=\sigma_+\otimes\dd l/2$ and $\mu_t=-l+tf$ as in Appendix~\ref{N:sec:boxes}, with {$\sigma_+$ the uniform probability measure} on $\Sigma$. The intercept interval covers all bands and, like the positions, is bounded by a fixed power of $L$. For fixed $\xi,\chi>0$ take $H=h/q\le h^\xi$, $H\le v=a/q\le H^\chi$,
\[
 b=qv^\tau,\quad qv^{\tau/2}\le T\le q/8,\quad
 m=\lceil v^{-\kappa}\rceil,\quad \lambda=m^{-1}+b/T.
\]
Choose $0<\tau<1/2$ small and then $\kappa>0$ sufficiently small depending on $\tau,d$, allowing fixed rounding factors. Below $C_d$ is a dimension-dependent exponent that may increase finitely often.

Partition $I=I_a=\{\min_{P=A,B}|l-u^\top P|\le a\}$ into $I_P$ by the nearer endpoint, resolving ties consistently. {For the observed points of both signs, write $\mathcal J_a=\{k:(u_k,l_k)\in I_a\}$ and $N(I_a)=\#\mathcal J_a$.} Let $S(\psi)=\sqrt h\sum_{i\in {\mathcal J_a}}\sigma_i\psi(u_i,l_i)$ use independent Poisson measures of intensities $(1+\sigma\sqrt h\,\mu_t)\dd\nu/(2h)$. {We take $S,G^{\rm old},\Lambda:L^2(\nu)\to L^2(\Omega)$, with $\Lambda(u)=(\Lambda(u_j))_{j=1}^d$ a random vector in $\R^d$. For independent Gaussian white noise} $G^{\rm old}$ of mean $\mu_t\dd\nu$ and control $\nu$ on the entire interval, put
\[
 \Lambda(\psi)=S(\psi)-G^{\rm old}(\one_I\psi),\qquad X(x)=G^{\rm old}(H_x)+\Lambda(H_x).
\]
{For the real field $X$ on the search region, the local maximum within radius at most $a$ of $P$ minus $X(P)$, denoted $m_P\in\R$,} uses only Poisson observations on $I$. We truncate at $L^C\sqrt a$ by the uniform estimates below since increment variance is $O(a)$ and the mean is $O(L^Ca)$.

\begin{lemma}[A shift matching both endpoints simultaneously]\label{N:le:twocollar}
Using only the values of $G^{\rm old}$ on $I$ and the Poisson observations on $I$, one can choose $g\in L^2(\nu)$ supported on
\[
u^\top e>10b/q,\qquad b<|l-u^\top P|<2b\quad(P=A\text{ or }B)
\]
so that the following identities hold exactly before truncation.
\begin{align}
 \langle g,H_P\rangle&=\Lambda(H_P)+m_P\quad (P=A,B),
 & \int g(u,l) u\dd\nu&=\Lambda(u).                         \label{N:eq:collarc}
\end{align}
In particular, setting $G=G^{\rm old}+g\dd\nu$ gives $G(H_P)=X(P)+m_P$, preserving the difference of the two local maxima even before imposing a tie. Put $R_x=\Lambda(H_x)-\langle g,H_x\rangle$. For any fixed $N$, with probability at least $1-O_N(h^N)$,
\begin{align}
 \|g\|_2 &\le CL^C m^{C_d}\sqrt{a/b},
 &\sup_x|R_x|&\le CL^C\sqrt a,\notag\\
 \sup_{d_0(x)\ge T}|R_x|
 &\le CL^C(\sqrt{a\lambda}+\sqrt h),
 &d_0(x)&=\min_{P=A,B}|x-P|.                              \label{N:eq:collard}
\end{align}
The suprema are over the search region, and constants may depend on $N$.
\end{lemma}

\begin{proof}
To preserve the angular moment of the shift, we construct an averaging operator that fixes linear functions. Set $D=\{u\in\Sigma:u^\top e>10b/q\}$, let $\langle\cdot\rangle_+$ denote averaging under $\sigma_+$, and put {$C_D=\langle\one_D uu^\top\rangle_+\in\R^{d\times d}$}. Since $C_D\to I_d/d$, the inverse is uniformly bounded.
{Define $\ell_\phi:\Sigma\to\R$ and $\mathcal A_m:L^2(\sigma_+)\to L^2(\sigma_+)$ as follows. For the full-sphere average $S_m$ in \eqref{eq:cap101}, extend the input by zero outside $D$ and restrict the output to $\Sigma$.}
\begin{equation}
 \ell_\phi(z)=z^\top C_D^{-1}\langle\one_D u\phi\rangle_+,\qquad
 \mathcal A_m\phi=\ell_\phi+S_m[\one_D(\phi-\ell_\phi)]\big|_\Sigma .
 \label{N:eq:angular103}
\end{equation}
This fixes linear functions and is uniformly bounded on $L^2$ and $L^\infty$ by $\|\ell_\phi\|_\infty\lesssim\|\phi\|_2$ and contraction of $S_m$. For a cap indicator $\phi$, including $1$, $\|\phi-\mathcal A_m\phi\|_2\lesssim\sqrt{b/q}+m^{-1/2}$. Indeed $\sigma_+(D^c)\lesssim b/q$, and \eqref{eq:cap101} applies to $\one_D\phi$ and, by $u_j=\int_0^1(\one_{\{u_j>t\}}-\one_{\{-u_j>t\}})\dd t$, to $\one_D\ell_\phi$.

By \ref{a:B32}, $S_m$ has a polynomial kernel of degree $\le m$ and supremum $O(m^{d-1})$. This yields a finite expansion for the shift $g$. {In real orthonormal spherical harmonics $Y_j:\sph^{d-1}\to\R$} of degrees $\le m$,
$\mathcal A_m\phi=\sum_j Y_j\langle\one_D a_j\phi\rangle_+$.
By \eqref{N:eq:angular103} and the addition formula, {the $a_j:\Sigma\to\R$ are restrictions of polynomials} of degree $\le m$, and the number and suprema of all these functions are $O(m^{C_d})$. Write $\Lambda_P=\Lambda(\one_{I_P}\,\cdot)$ and set
$\alpha_P=\one_D\sum_j a_j\Lambda_P(Y_j)$, $\gamma=\one_D/\sigma_+(D)$, $E_P^\pm=(2/b)\one_{\{b<\pm(l-u^\top P)<2b\}}$. {Here $\alpha_P,\gamma:\Sigma\to\R$, whereas $E_P^\pm$ are real functions of the normal and intercept on the support of $\nu$. Put}
\[
 \begin{aligned}
 d_B&=\Lambda(H_B)+m_B,\qquad
 d_A=\Lambda(H_A)+m_A-\Lambda_B(\mathcal A_m1),\\
 g&=\sum_{P=A,B}\{\alpha_P E_P^++d_P\gamma(E_P^--E_P^+)\}.
 \end{aligned}
\]
On $D$ these disjoint bands avoid $I$, each with unit intercept mass. On $(E_A^+,E_A^-,E_B^+,E_B^-)$, $H_A,H_B$ have values $(0,1,1,1),(0,0,0,1)$. Since $\langle\alpha_P\phi\rangle_+=\Lambda_P(\mathcal A_m\phi)$, this gives the two heights and $\langle g,\phi\rangle=\Lambda(\mathcal A_m\phi)$ for angular $\phi$, hence \eqref{N:eq:collarc}.

To bound the residual $R_x$, we separate the angular averaging error from the correction to each endpoint height. {For $\bar H_{P,x}^\pm:\Sigma\to\R$ and $\psi_{P,x}$ real-valued on the same normal--intercept space as $H_x$, setting} $\bar H_{P,x}^\pm=\int E_P^\pm H_x\dd l/2$ and $\psi_{P,x}=H_x-\mathcal A_m\bar H_{P,x}^+$ gives
\[
 R_x=\sum_{P=A,B}\{\Lambda_P(\psi_{P,x})
          -d_P\langle\gamma(\bar H_{P,x}^--\bar H_{P,x}^+)\rangle_+\}.
\]
Each $\psi_{P,x}$ is uniformly bounded. For $|x-P|\ge T$ the three functions $\bar H_{P,x}^\pm,H_x|_{I_P}$ agree with $\phi(u)=\one_{\{u^\top(x-P)>0\}}$ except for $|u^\top(x-P)|\le2b$, of angular measure $O(b/T)$. Thus the coefficient of $d_P$ is $O(b/T)$ and, by the cap estimate and $L^2$ boundedness,
$\|\one_{I_P}\psi_{P,x}\|_2\lesssim\sqrt a(\sqrt{b/T}+\sqrt{b/q}+m^{-1/2})\lesssim\sqrt{a\lambda}$.

For $U=\int_I\psi^2\dd\nu$, the two centered log moment generating functions sum to $O(z^2U)$ for $|z|\sqrt h\|\psi\|_\infty\le1/2$. Even with different positions the bias is $O(L^C\sqrt{aU})$. Hence $|\Lambda(\psi)|\lp\sqrt U+\sqrt h\|\psi\|_\infty$ off probability $O(e^{-cL^{16}})$. As $h\le a$, applying this to the height and harmonic coefficients gives $|d_P|+m^{-C_d}\|\alpha_P\|_2\lp\sqrt a$. Now $\|E_P^\pm\|_2\lesssim b^{-1/2}$ gives the norm estimate, and the same deviation bound on $\psi_{P,x}$ gives \eqref{N:eq:collard} pointwise.

Use an $h^4$-net with $T$ reduced to $T/2$. As in Lemma~\ref{N:le:mass}, counts of mean $O(h^3)$ near net points are $\le L^{18}$ and Gaussian errors sum to $O(\sum_{j\ge0}(1+j)L^8 h^22^{-j/2})$. For the shift use $\|g\|_2\|H_x-H_y\|_2\lesssim\|g\|_2\sqrt{|x-y|}$. This gives uniformity off probability $O(e^{-cL^{12}})$.
\end{proof}

\subsection{Projection onto scores in both balls}\label{N:sub:project}
Let $\Pi_T$ project in $L^2(\nu)$ onto the closed span of $H_x-H_P$, $P=A,B$, $|x-P|\le T$, before conditioning. Assume both balls lie in the search region. For $0<r<T/2$ let $J_P$ be supported on $|l-u^\top P|\le r$ and at each relative intercept be a polynomial of degree $\le m$, bounded by $M$ on the sphere, times a fixed number of cap indicators. By linearity we allow a fixed number of such terms. Then
\begin{equation}
 \|(1-\Pi_T)J_P\|_2\lesssim M(r/\sqrt T)\sqrt{m+1+\log(T/r)} . \label{N:eq:collarproj}
\end{equation}
Indeed fold $(u,r')$, $r'=l-u^\top P$, to $(-u,-r')$ with negated value for $r'<0$. This preserves the norm for full-sphere probability times positive Lebesgue measure, sends $H_x-H_P$ to $\one_{\{u^\top(x-P)>r'\}}$ and adds only hemisphere restrictions. Apply the product estimate of \ref{a:B32} with $(u,R)=(r,T)$ at one endpoint, then enlarge the span. To split $I=I_a$ between endpoints, assign to $A$ when $l\ge u^\top(A+B)/2$, another cap at fixed relative intercept. Thus for $a<T/2$ the error for $\one_I H_x$ or $\one_I(H_x-H_{P'})$ is $O((a/\sqrt T)\sqrt{1+\log(T/a)})$ uniformly in $x$.

In the finite expansion write each deterministic band factor multiplied by $\sqrt b$ {as $e_l\in L^2(\nu)$, $1\le l\le n_m$ (here $l$ is an index)}, including $\one_D a_j$ or $\gamma$. Since $g$ vanishes on $I$,
\begin{align}
 g=\sum_{l=1}^{n_m}g_l e_l,\qquad
 g_l=b^{-1/2}\{S(J_l)-G(\one_I J_l)+\sum_{P=A,B}c_{lP}m_P\},\qquad
 n_m\le C m^{C_d}.                                           \label{N:eq:collarbasis}
\end{align}
{The $g_l$ are real random variables and $\one_I J_l\in L^2(\nu)$ is} $\one_{I_P}Y_j$ or $\one_I H_P-\one_{\{P=A\}}\one_{I_B}\mathcal A_m1${. Use one term for each $d_P$, so $c_{lP}=1$ for that term and $0$ otherwise.} Replace $G(\one_I J_l)$ by $G(\Pi_b\one_I J_l)$, including its mean, to define {$g_l^b$ and $g^b=\sum_lg_l^b e_l\in L^2(\nu)$.} By \eqref{N:eq:collarproj} the discarded direction has norm $\lp m^{C_d}a/\sqrt b$. For Gaussian $G$ of mean norm $\le L^C$ this gives, off probability $O_N(h^N)$,
\begin{equation}
 \max_l|g_l-g_l^b|\lp m^{C_d}a/b,\qquad
 \sup_x|\langle g-g^b,H_x\rangle|\lp m^{C_d}a/\sqrt b.\label{N:eq:collarcoeff}
\end{equation}
Indeed, $\sup_x|\langle e_l,H_x\rangle|\le Cm^{C_d}\sqrt b$. The Gaussian tail estimate also holds after pinning $G(H_A-H_B)$ at any value of size $O(L^C\sqrt q)$, since pinning decreases variance and shifts each residual mean by at most $CL^C$ times its norm.

\section{Error from smoothing distant comparisons and the endpoint tie}\label{N:sec:hardfar}
Work under the Poisson law and common-ball convention of Appendix~\ref{N:sec:boxes}, with classes $q,s$, midpoint $y=p$, $a=C_ds$ and $H=h/q$. {\msrevisioncolor Here $S$ is the integer score on the open cells of the search ball in relative coordinates. For $P\in\{A,B\}$ put $M_P=\sup_{|z-P|<a}S(z)$ and $m_P=M_P-S(P)$. Both are integers, as is $K=M_B-M_A$.} The symmetric band of Appendix~\ref{N:sec:base} gives $\chi(-z)=1-\chi(z)$ with $\chi$ constant within $c_1q$ of each endpoint. {\msrevisioncolor On the same cells define the real field $X(z)=\delta\{S(z)-\chi(z)M_A-(1-\chi(z))M_B\}$.}

Take $F$ odd under reflection, bounded by one and depending only on relative scores and intersecting hyperplanes in the two balls, excluding colors and unused locations. Separate constant shifts therefore preserve $F$. Require on its support both box contacts and, for $s\gg h$, a local maximizer at $d_0\asymp s$ as in \eqref{N:eq:twofixed}.

For $0<\varepsilon<1/32$ and $s\le qH^{1-\varepsilon}$ take {\msrevisioncolor a positive dyadic distance threshold} ${\msrevisioncolor D_f}\asymp qH^\tau$, $w\asymp\delta H^{-\alpha}$, $J=w/\delta$. Allow fixed pair-dependent factors but use common reflection scales $R_0,V$ and intermediate steps within each class, counting at the largest tolerance. Write $H_{<{\msrevisioncolor D_f}}=H_{[a,{\msrevisioncolor D_f})}$, $G=G_{\ge {\msrevisioncolor D_f}}$, $b_k=K_w(k\delta)$. By integrality $X<0$ means $X\le-\delta/2$ for $d_0<{\msrevisioncolor D_f}<c_1q$, and everywhere at $K=0$, the only case requiring $H_{\ge {\msrevisioncolor D_f}}$. Use the common symmetric grid of mesh $\asymp h^3$ and localization of \eqref{N:eq:boxcost101}.

\begin{proposition}\label{N:pr:hardfar}
There exist $c>0$ and finite $B_0$ such that for all sufficiently small $0<\alpha<\tau<1/64$,
\begin{align}
 &\sumx\left|\E\big[F H_{<{\msrevisioncolor D_f}}
       \{b_K G-\ind{K=0}H_{\ge {\msrevisioncolor D_f}}\}\big]\right|
 \le C L^{B_0}p_qp_s\left\{J^2 H+
           J^{B_0}{\msrevisioncolor p_{D_f}} H^c\right\}+O(h^N) .                    \label{N:eq:farbound}
\end{align}
Here $N$ can be arbitrarily large and $c,B_0$ are independent of $\tau,\alpha$. Thus choosing $\tau$ and then $\alpha$ sufficiently small bounds the right-hand side by $C p_qp_s\sqrt H\,H^{c'}$ for some $c'>0$.
\end{proposition}

\subsection{Comparing samples while preserving the tie}
\begin{proof}
We reduce the comparison to $K=0$ by shifting the band count in both directions. Use \eqref{N:eq:shift101} with difference $-\delta K$, {\msrevisioncolor $T_k=\mathcal T_{-k}$ and weight $L_{-k}(n_E)=\pi_\mu(n_E-k)/\pi_\mu(n_E)$, denoted by $L_{-k}$. For $n_E-k<0$ this weight is zero and we omit the term.} This lowers only $M_A$ by $k$ steps, preserving $F H_{<{\msrevisioncolor D_f}}$ since ${\msrevisioncolor D_f}<c_1q$. With $A'=H_{\ge {\msrevisioncolor D_f}},B'=G$ the first term costs $\lp J^2H p_qp_s$ by \eqref{N:eq:boxcost101}. On ties it remains to bound
\begin{equation}
 F H_{<{\msrevisioncolor D_f}}\,Q,\qquad
 Q=\sum_{|k|\le JL^8} b_k {\msrevisioncolor L_{-k}} (G_k-H_{\ge {\msrevisioncolor D_f}}),\qquad G_k=G\circ T_k .
                                                               \label{N:eq:qfar}
\end{equation}
Use separate colors for the shift and subsequent operations. Put $M=M_A=M_B$, $B_*=JL^{20}$. Up to $O(h^N)$ we need only $|\sup_{d_0\ge {\msrevisioncolor D_f}}(S-M)|\le B_*$. Indeed $G_k$ uses level $M-\chi k$, relative changes are $\le3|k|$ and the shell net misses at most $L^{10}$ steps by the $O(h^2)$ mean band count within $C_dh^3$ of each grid point.

{In a fixed total order, take the first} $h$-box contacting the closure of the exterior open region with $S-M\ge-B_*$. {Its center $C'\in\R^d$ is} $\ge {\msrevisioncolor D_f}/2$ from both endpoints. Count the endpoints, the mark at $d_0\asymp s$ when required, then $C'$ at nearest dyadic distance $t$. All lie within $2B_*+O(1)$ steps of the maximum, so $\delta B_*=o(1)$ and \eqref{N:eq:boxcost101} give mass
\begin{equation}
 C(1+B_*)^C p_q p_s\sum_{t\gtrsim {\msrevisioncolor D_f}}p_t
 \le C L^B J^B p_q p_s {\msrevisioncolor p_{D_f}}=:\mathfrak m .                       \label{N:eq:farmass}
\end{equation}
We may increase $B$ finitely often.

\subsection{Local reflection and protection of the third box}
We choose the reflection radius by successive trials using the length scales
\[
 R_0=qH^{7/8},\qquad V=qH^{13/16},\qquad U=qH^{5/8}.
\]
Thus $a\ll R_0\ll V\ll U\ll {\msrevisioncolor D_f}$. {Let $\ell_\rho$ be the band of planes meeting either radius-$\rho$ endpoint ball. The map $I_\rho$ on observed configurations replaces $(u,l,\sigma)$ by $(u,-l,-\sigma)$ on $\ell_\rho$ alone, interchanging relative scores in the balls.} Start at $\rho=R_0$. Stop if all scores at $a\le d_0<c_0{\msrevisioncolor D_f}$ are strictly below the nearer local maximum, choosing $c_0$ small enough to avoid the restoration bands. Otherwise take $8v$ as next radius for the first violating annulus $v\le d_0<2v$, $v=2^iR_0$, $i\ge0$. Fail above $V$. After success, restarting from the image repeats every earlier first violation class since reflections commute and the final radius contains those annuli and all closer points. The last trial restores the original strict inequalities. This uses only relative scores, hence permits separate constants on the $c_0{\msrevisioncolor D_f}$ balls.

Failure requires violations at successive scales. We show that the mass of such configurations is $\lesssim\mathfrak m H^{c_2}$ for some $c_2>0$. For each $R_j=2^jR_0\le V$, failure implies a violation at $R_j/8\le d_0<c_0{\msrevisioncolor D_f}$ after some trial $\rho'\le R_j$ (the last before passing $R_j$). There are $m=(\log_2(1/H))/16+O(1)$ indices. {Let $Y_j:\Omega\to[1,\infty)$ equal one plus the sum over $P\in\{A,B,C'\}$, colors and signs of the suprema of absolute centered counts divided by $\sqrt{R_j/h}$. Take each supremum over the affine cuts and caps of \eqref{ax:eq:G.36} in $R_j/2<|l-u^\top P|\le R_j$, including the inner half for $j=0$.} By \eqref{ax:eq:G.36}, off mass $O(\mathfrak m2^{-m})$, $\sum_jY_j\lesssim m$. Indeed $R_0,V$ are common per class, $v_0=R_0\ge h$, $N_0=m$, the net has $O(2^{dm})$ points and each gap shift of width $g$ costs $O(\sum_{R_j\gtrsim g}\sqrt{g/R_j})=O(1)$. All orientation, reflection-band and half-space cuts are finite Boolean combinations of affine conditions. Count all sequences before selecting $C'$ and absorb $(1+B_*)^B$ in \eqref{N:eq:farmass}.

For at least half the indices $\sum_{i\le j}2^{-(j-i)/2}Y_i\lesssim1$ by summation. At such indices all trials $\rho'\le R_j$ give relative scores $\le C_3\sqrt{R_j/h}$ on $a\le d_0<c_0{\msrevisioncolor D_f}$, by the original inequalities, these deviations and $L^C\sqrt V=o(1)$ for the mean.

Use \eqref{N:eq:protect101} at $A,B,C'$ with widths $R_j$, $\rho=1/8$, $J_0>3(d-1)$ caps from a finite list and $\gamma$ a small negative power of two. Both planes of a pair occupy the same dyadic interval, so each trial reflects both or neither, interchanging reflected pairs at $A,B$ and leaving $C'$ fixed by projection separation $\gtrsim {\msrevisioncolor D_f}\gg V$. Thus the layer adds $J_0$ on local boxes, at most $J_0$ everywhere, lowering the relative score on $R_j/8\le d_0<c_0{\msrevisioncolor D_f}$ by between one and $C_4$ steps even after a trial.

For $C_5>2C_3+2$ take $n_j=\lceil C_5\sqrt{R_j/h}\rceil$ layers at any subset of good indices in their most frequent residue class modulo $l_0$, choosing $C_4(C_5+1)/(2^{l_0/2}-1)<C_5-C_3$. For each residue this is injective given location sequences. Undo common additions above the largest differing index $j$. On the side adding at $j$, all trials $\rho'\le R_j$ in the stated region now have relative scores $\le-(C_5-C_3)\sqrt{R_j/h}$. On the other side a violation survives above this threshold since $C_4\sum_{i<j,\,i\equiv j\bmod l_0}n_i<(C_5-C_3)\sqrt{R_j/h}$. Thus the subsets agree and counts recover the input. Each good index has band means $\asymp R_j/h$ and deviations $O(\sqrt{R_j/h})$, giving a fixed lower probability ratio $c_*>0$ per addition of $n_j$ layers by \eqref{N:eq:countshift101}. All boxes remain high. Summing outputs by \eqref{eq:S9} bounds input mass by $Cl_0(1+c_*)^{-m/(2l_0)}\mathfrak m$ plus the exception above.

After a successful reflection at radius $\rho$, we adjust two counts to restore the tie and the height of the third box relative to $M_A$. Use colors distinct from $T_k$ on a cap with the three projections separated by $\gtrsim {\msrevisioncolor D_f}$. For $P=B,C'$ take positive and negative bands below and above its projection, of width and offset $\asymp {\msrevisioncolor D_f}$. Each pair raises only the corresponding $c_0{\msrevisioncolor D_f}$ ball among the three, outside all reflection bands. Fix location sequences and count differences. {Writing $\mathbf k\in\Z_{\ge0}^2$} for the two pair counts after setting aside excesses, we have
\[
 (M_B-M_A,S(C')-M_A)^\top=d_0'+\mathbf k,
 \qquad \mathbf k'=\mathbf k+d_0'-d_0'\circ I_\rho
\]
{with $d_0'\in\Z^2$ computed} without pairs. This preserves both differences and is invertible since the trials ignore $\mathbf k$.

Off $O(h^N)$ for polynomially many sequences, truncate signed sums in the reflection band and count deviations at $L^C$ parent standard deviations by the affine-cut bounds of Appendix~\ref{ax:app:F}. Thus for the restored configuration $\mathcal N'$,
\[
 |\mathbf k'-\mathbf k|+\sup_z|(S'(z)-M'_A)-(S(z)-M_A)|
 \le L_*:=L^C\sqrt{V/h}\ll {\msrevisioncolor D_f}/h .
\]
Counts stay nonnegative. The reflection band $\ell_\rho$ is invariant, so its log likelihood change is $2\sqrt h\sum_{\ell_\rho}\sigma_i u_i^\top y+O(hL^C\#\ell_\rho)$ up to sign. The restoration ratios follow from \eqref{N:eq:countshift101} with means $\asymp {\msrevisioncolor D_f}/h$. {Hence $\mathscr L$, the nonnegative ratio of the image weight to the original weight, satisfies} $|\log\mathscr L|\lp\sqrt V+V+\sqrt{V/{\msrevisioncolor D_f}}+V/{\msrevisioncolor D_f}$ for each fixed $C'$.

\subsection{Preserving all grid values around the third box}
Exclude reflected-band planes cutting $B(C',2U)$ before or after reflection. Each must meet a radius-$V$ ball at $A$ or $B$ and a radius-$2U$ ball at $\pm C'$, restricting normals to measure $O(U/{\msrevisioncolor D_f})$ (bounded projection density near zero) and intercepts to length $2V$. Poisson removal with one extra step in \eqref{N:eq:boxcost101} costs
\begin{equation}
 C\mathfrak m\,VU/(h{\msrevisioncolor D_f}). \label{N:eq:farcut}
\end{equation}

Put $D_*=\{z:d_0(z)\ge c_0{\msrevisioncolor D_f},\ |z-C'|\ge U\}$ within the search ball, $Y=\delta(\sup_{D_*} S-M_A)$ and $W=3\delta(L_*+B_*)$. Let $F_0$ require the specified boxes within $2B_*+O(1)$ steps of the maximum and $\sup S\le M_A+B_*$. A layer at scale $U$ protects all these boxes and local balls, so $F_0$ cannot decrease, $Y$ falls by at least $\delta$ and $Y\le\delta B_*$ on $F_0$. Thus \eqref{N:eq:contact101} and \eqref{N:eq:farmass} give
\begin{equation}
 \sum_{\text{sequences}}\PP(F_0,Y\ge-W)
 \le CL^8(W+\delta)\mathfrak m/\sqrt U.
 \label{N:eq:fargap}
\end{equation}

On good inputs, reflection and restoration shift all scores in $B(C',2U)$ by the same amount. Restoring $S(C')-M_A$ therefore preserves all relative scores there. On $D_*$ both relative scores are below $-B_*$. Together with trial success below $c_0{\msrevisioncolor D_f}$ this preserves $H_{<{\msrevisioncolor D_f}}$, the first box $C'$ and $H_{\ge {\msrevisioncolor D_f}}$. The dedicated band avoids the reflected region and uses a separate color, preserving ${\msrevisioncolor L_{-k}}$ and all changes under $T_k$, including the shift of the reference level. Thus the grid values entering $G_k$ agree on $B(C',2U)$ and elsewhere are below $-B_*+3|k|$ steps. Polynomial grid size implies $|Q(\mathcal N)-Q(\mathcal N')|=O(h^N)$.

For the signed integral, use separate auxiliary sequences for each $C'$ and pair good inputs with their images on the union of these sets. Uniqueness of $C'$ and the common trial history give an involution. Since $F$ changes sign, the paired integrand on a good side is $F(\mathcal N)\{Q(\mathcal N)-\mathscr L Q(\mathcal N')\}/2$. Bounding unpaired inputs by excluded mass, the contribution in \eqref{N:eq:qfar} is at most
\[
 C L^C\mathfrak m\left\{ H^{c_2}+\sqrt{V/{\msrevisioncolor D_f}}
                  +\frac{VU}{h{\msrevisioncolor D_f}}+\sqrt{V/U}\right\}+O(h^N).
\]
Here we used $B_*\lesssim L_*$. The last three exponents are $13/32-\tau/2,\ 7/16-\tau,\ 3/32$, respectively. This proves \eqref{N:eq:farbound}. Since ${\msrevisioncolor p_{D_f}}\asymp H^{1/2-\tau/2}$, when $c-\tau/2-B_0\alpha>0$ and $1/2-2\alpha>0$ we can absorb fixed logarithmic powers to obtain the claimed precision.
\end{proof}

\section{Signed expectations for two clusters and the exterior Gaussian field}\label{N:sec:reduce}
We first control the signed error in Poissonizing \eqref{N:eq:boxsum}, then replace exterior observations by a Gaussian field.

\subsection{Sign of the Poissonization difference}\label{N:sub:fix}
For each pair take $F$ from Appendix~\ref{N:sec:hardfar}, $J=F\one_{\{K=0\}}H_{<{\msrevisioncolor D_f}}H_{\ge {\msrevisioncolor D_f}}$ and $M_{\rm P}=\E^{\rm P}_1|J|$. In normalized units include the symmetric cutoff $|m_A|+|m_B|\le\delta L^{30}$ in $F$. By box contact and bounded expected plane count per box the total error is $O_N(h^N)$.

On a partition $-1=t_0<\cdots<t_m=1$ of mesh $\le L^{-C_2}$ with $m=O(L^{C_2})$, let $u_i\ge0,v_i$ be the mass and signed integral divided by $Z(t_i)$. Suppose $v_0=-v_m$ and
$|a_i-a_{i+1}|\le b(u_i+u_{i+1})+\rho$ for $(a,b)=(u,\xi),(v,\eta)$ with $m\xi=o(1)$ and $0\le\eta\le1$. Since $[(1+\xi)/(1-\xi)]^m\le2$, iterate and telescope to get
\begin{equation}
 \max_i u_i\le2u_m+4m\rho,\qquad
 |v_m|\le\tfrac12\sum_{i<m}|v_i-v_{i+1}|\le2m\eta u_m+5m^2\rho .
 \label{N:eq:chain}
\end{equation}
Reflection gives $Z(t_0)=Z(t_m)$, adjacent ratios lie in $[1/2,2]$ by Lemma~\ref{N:le:normal}, and $e^{-CL^6}\le Z(t_i)\le C/\sqrt q$ permits $\rho=e^{-L^{10}/3}$.

We bound the first two derivatives at zero using bounds on a real interval and a complex disk. {For $G$ holomorphic on a neighborhood of the closed disk with} $|G|\le M$ on $|z|\le r$, the degree-$m$ Taylor {polynomial $P_m:\mathbb C\to\mathbb C$ is} bounded by $B=\sup_{[-a,a]}|G|+2M(a/r)^{m+1}$ on $[-a,a]$, $0<a\le r/2$. Bernstein's inequality for the trigonometric {polynomial $Q:\R\to\mathbb C$, $Q(t)=P_m(a\sin t)$, gives}
\begin{equation}
 |G^{(j)}(0)|=a^{-j}|Q^{(j)}(0)|\le C_j(m/a)^j B,\qquad j=1,2,\quad m\ge j.
 \label{N:eq:analytic99}
\end{equation}
{For a finite Poisson intensity $\Lambda$ and a bounded measurable real function $g$ on its observation space, the complex random variable} $L_z=e^{-z\int g\dd\Lambda}\prod_i(1+zg_i)$ satisfies $\E|L_z|^2=e^{|z|^2\|g\|_2^2}$. Thus $\E[J L_z]$, $|J|\le1$, is entire by domination and bounded by $e^{1/2}$ on $|z|\le2a$ for $a=L^{-b}$, $2a\|g\|_2\le1$. For sums of polynomially many such terms with affine coefficients bounded by $h^{-C}$ use $r=2a$, $m=\lceil L^2\rceil$ to obtain
\begin{equation}
 |G^{(j)}(0)|\le C(L^2/a)^j\sup_{[-a,a]}|G|+O_N(h^N),\qquad j=1,2. \label{N:eq:poissonder101}
\end{equation}

We apply this estimate to the correction for fixing the sample size. For the band count $N_{\rm obs}$ in Appendix~\ref{N:sec:gauss} set $\lambda_0=P/h$, $g=1/\sqrt{\lambda_0}$ and $Y=g(N_{\rm obs}-\lambda_0)$. We claim
\begin{equation}
 |\E_1J-\E^{\rm P}_1J|\lp(\delta\sqrt{s/q}+\delta^2) M_{\rm P}+O_N(h^N).
 \label{N:eq:depois}
\end{equation}
{Indeed the entire function $B_J:\mathbb C\to\mathbb C$ given by} $B_J(z)=\E_1^{\rm P}[J L_z]$ for constant $g$ satisfies $B_J''(0)+gB_J'(0)=\E_1^{\rm P}[J(Y^2-1)]$. For real $|z|\le L^{-20}$ let $\E_t^{b'}$ use intensity multiplier $b'=1+zg$ at $t$. Proposition~\ref{N:pr:weak} for integer ties applies with $(h,\mu_t,\delta)$ replaced by $(h/b',\sqrt{b'}\mu_t,\delta/\sqrt{b'})$ and $Z(t)$ adjusted correspondingly. Keep integer cutoffs fixed and use $w=\delta L^{B_1}/\sqrt{b'}$. Take the first dyadic $r\ge\max(a_0,2hL^{K_1})$, retaining contacts, classes, symmetric cutoff and strict inequalities out to $r$ in the local multiplier. Since $\sqrt{r/q}+w/\sqrt q\lp\sqrt{s/q}$, \eqref{N:eq:weak} and \eqref{N:eq:restore101} give \eqref{N:eq:chain} for
$(u_i,v_i)=Z(t_i)^{-1}\E^{b'}_{t_i}(|J|,J)$ with $\xi=\eta=CL^C\sqrt{s/q}$. Reflection negates $J$ and $s/q\le Ch^{\zeta_*}$. Hence $|B_J(z)|\lp\sqrt{s/q}\,M_{\rm P}+O_N(h^N)$, since $\log L_z=zY+O(z^2)$ on $|Y|\le L^8$ with negligible tails under both laws. By \eqref{N:eq:poissonder101} the first two derivatives at zero obey the same bound. Apply this to $\delta P(1-Y^2)/2$ in $B(N_{\rm obs})$ and bound the remainder by $CL^C\delta^2$ off the tails to obtain \eqref{N:eq:depois}.

\subsection{Precision for smoothed integrals}\label{N:sub:smtransfer}
With $H=h/q$, $s/q\lesssim H^\zeta$, $0<\zeta<\zeta_*$, choose $0<\epsilon<1/32$ and $0<\alpha\ll\tau\ll\min(\epsilon,\zeta)$ as in Appendix~\ref{N:sec:hardfar}. Round radii up dyadically, setting
\[
 w=\delta H^{-\alpha},\quad D_f\asymp q H^\tau,\quad
 r\asymp \max(a_0,hH^{-2\epsilon}),\quad c=C_1r\ll D_f.
\]
Here $D_f$ is the distant boundary and $D$ again the normalized height difference. Keep the corrections from radius $a_0$ throughout. For a reflection-odd $V$ determined within $r$ with corrections interchanged under reflection, put $\mathscr G(V,r)=\E_1^{\rm mix}[V H_{[r,C_1r)} K_w(D)G_{\ge C_1r}]$, using Poisson observations on $d_{\rm pl}\le C_8 C_1r$ and Gaussian observations outside. Write $\mathscr P(V,r)$ for {its pure Poisson counterpart. We write $\mathscr G_{t,w},\mathscr P_{t,w}$ when varying $t$ or the smoothing width $w$, suppressing $t=1$ and the current width. Like $A_{b,w}$ below, each maps a bounded local function and an admissible radius $r>0$ to a real number.}
For $r\le CD_f$ and any common smoothing width $w$ with $x=\delta/w\le H^{\alpha_1}$ and $w/\sqrt r\le H^{\alpha_2}$ for fixed $\alpha_1,\alpha_2>0$, we have
\begin{equation}
 |\mathscr P(V,r)-\mathscr G(V,r)|
 \lp \frac{\delta^2}{w\sqrt q}\mathscr P(|V|,r)+O_N(h^N)\|V\|_\infty . \label{N:eq:smtransfer}
\end{equation}
Allow $\mu_t=-l+t(f+zY)$ {with $Y:\Sigma\to\R$ bounded, measurable and deterministic given the pair, extended by $Y(u,l)=Y(u)$}, $\|Y\|_\infty\le L^C$, $|z|\|Y\|_\infty\le1$ and $\int uY\dd\sigma_+=0$. Then $\langle Y,H_i-H_j\rangle=(i-j)^\top\int uY\dd\sigma_+/2=0$, preserving $Z(t)$ and the regression difference in \eqref{N:eq:reg}. Even coefficients are unchanged and odd coefficients and local likelihoods retain their logarithmic bounds.

Run Proposition~\ref{N:pr:weak} down to $r$. The powers of $H\lesssim h^{\xi_0}$ absorb logarithmic losses in Proposition~\ref{N:pr:pininterp}, Lemma~\ref{N:le:mass}, the dedicated change of variables and \eqref{N:eq:5a}, in particular $L^{C_9}w/\sqrt r=o(1)$. By \eqref{N:eq:weak} for $|V|$ and \eqref{N:eq:signchange} for $V$, use \eqref{N:eq:chain} with $(u_i,v_i)=Z(t_i)^{-1}\big(\mc_{t_i}(V,r),(\mathscr P_{t_i}-\mathscr G_{t_i})(V,r)\big)$. Take $\xi=CL^C\sqrt{r/q}$ and $\eta=CL^Cx^2w/\sqrt q$. Then $m\xi=o(1)$ by $r/q\lesssim H^\tau$, and $v_0=-v_m$ by grid symmetry, $\chi(-z)=1-\chi(z)$ and evenness of $K_w$. Lemma~\ref{N:le:mass} now gives \eqref{N:eq:smtransfer}.

\subsection{A formula including all initial radii}\label{N:sub:expand}
For admissible $r,w$ as above, including the perturbation $zY$, and dyadic $b\ge C_1r$, set $I=I_1$ and $A_{b,w}(V,r)=\E_1^{\rm P}[V K_w(D)H_{[r,b)}G_{\ge b,w}]$, so $A_{C_1r,w}=\mathscr P$. Up to $O_N(h^N)\|V\|_\infty$ we have
\begin{equation}
 |A_{b,w}(V,r)-I(V,r)|\lp I(|V|,r)
 \begin{cases}
 w/\sqrt q & \text{under the reflection assumptions},\\
 w/\sqrt{\min(b,q)} & \text{in general}.
 \end{cases}                                                   \label{N:eq:bridge101}
\end{equation}
Indeed, for $W_l=V H_{[r,b)}G_{[b,l)}\Delta_l$, \eqref{N:eq:shellswitch} gives
$A_{b,w}-I=\jcal_1(V,r)-I(V,r)-\sum_{l\ge b}\jcal_1(W_l,2l)$.
Retaining $|V|H_{[r,C_1r)}$ and contact at $l$, Lemma~\ref{N:le:mass} and \eqref{N:eq:restore101} give $\mc_1(W_l,2l)\lp(w/\sqrt l)I(|V|,r)$. Geometric summation proves the general bound. Under reflection and $2l/q\le L^{-C'}$ for large $C'$, $\chi$ is locally constant, making $W_l$ odd and observable within $2l$. Equations \eqref{N:eq:weak} and \eqref{N:eq:chain} with $\xi=\eta=CL^C\sqrt{l/q}$ give $|\jcal_1(W_l,2l)|\lp\sqrt{l/q}\,\mc_1(W_l,2l)$. Otherwise $1\lp\sqrt{l/q}$ suffices. Sum over $O(L)$ shells.

Choose a dyadic $C_{10}'$ exceeding the two-shell separation ratio in Lemma~\ref{N:le:mass}. For $c\le j<D_f$ {define the reflection-odd multipliers $V_0,V_j,\widehat V_j$ as measurable functions into $[-1,1]$ of the local configurations within radii $r,2j,r_j$, respectively.}
\[
 \begin{aligned}
 V_0&=F H_{[a_0,r)},\qquad V_j=V_0 H_{[r,c)}G_{[c,j)}\Delta_j,\qquad r_j=C_{10}'j,\\
 \widehat V_j&=V_j H_{[2j,r_j)\cap[2j,D_f)}G_{[2j,r_j)\cap[D_f,\infty)} .
 \end{aligned}
\]
Here $H_{[a_0,r)}$ requires strict inequalities below the nearer local maximum, and empty products equal one. We have
\begin{equation}
 I(|V_0|,r)=M_{\rm P},\qquad I(|\widehat V_j|,r_j)\lp(w/\sqrt j)M_{\rm P}.
                                                               \label{N:eq:cost101}
\end{equation}
Indeed, \eqref{N:eq:restore101} gives $I(|\widehat V_j|,r_j)\le2\mc_1(\widehat V_j,r_j)$. Return to radius $r$ retaining $|F|H_{[a_0,c)}$, full exterior relaxation and contact at $j$. Lemma~\ref{N:le:mass} bounds the latter mass by $CL^C(w/\sqrt j)\mc_1(V_0,r)\lp(w/\sqrt j)M_{\rm P}$ without requiring layer invariance of $\widehat V_j$. For $l\ge b\ge r_j$, two-shell contact similarly gives $\mc_1(W_l,2l)\lp w^2M_{\rm P}/\sqrt{jl}$ with $(V,r)=(\widehat V_j,r_j)$. Thus the reflection argument above yields
$|A_{b,w}(\widehat V_j,r_j)-I(\widehat V_j,r_j)|\lp w^2M_{\rm P}/\sqrt{qj}$ even for $r_j\le b<C_1r_j$.

\begin{theorem}\label{N:th:reduce}
For some $\xi>0$, uniformly for $|\beta|\le1$ and even $\varphi$ with $\Lip(\varphi)\le1$,
\begin{equation}
 Z_n(\beta;\varphi)=\sum_{q,s}\sumx D_\varphi(p,A)
 \left\{\mathscr G(V_0,r)+\sum_{c\le j<D_f}\mathscr G(\widehat V_j,r_j)\right\}+O(h^{1+\xi}). \label{N:eq:reduce}
\end{equation}
\end{theorem}
\begin{proof}
By \eqref{N:eq:depois} and \eqref{N:eq:twofixed}, Poissonization costs at most $CL^Cq p_qp_s(\delta\sqrt{s/q}+h)\lesssim CL^Ch(\delta+\sqrt{qh})$ per class. Replace $I(V_0,r)$ by $A_{D_f,w}(V_0,r)$ using Proposition~\ref{N:pr:hardfar} for $s\le hH^{-\epsilon}$. For larger $s$ use \eqref{N:eq:bridge101}, since
$\sum_{s>hH^{-\epsilon}}q p_qp_s w/\sqrt{D_f}\lesssim hH^{\epsilon/2-\alpha-\tau/2}$.
By \eqref{N:eq:shellswitch} on $[c,D_f)$,
\[
 A_{D_f,w}(V_0,r)
 =\mathscr P(V_0,r)+\sum_{c\le j<D_f}A_{\max(r_j,D_f),w}(\widehat V_j,r_j).
\]
Replacing each boundary by $C_1r_j$ via the common $I(\widehat V_j,r_j)$ costs $\lp M_{\rm P}\sum_{j\ge c}w^2/\sqrt{qj}\lesssim M_{\rm P}\sqrt H\,H^{\epsilon-2\alpha}$ by the two-shell estimate after \eqref{N:eq:cost101} and $r\ge hH^{-2\epsilon}$.

For $(V,\rho)=(V_0,r),(\widehat V_j,r_j)$ change only the exterior width to any admissible $\omega\ge w$ in Appendix~\ref{N:sub:smtransfer}. Subtract $I$ at both widths if they differ. By \eqref{N:eq:bridge101} for $V$ and $|V|$, then \eqref{N:eq:smtransfer},
\begin{equation}
 |(\mathscr P_w-\mathscr G_\omega)(V,\rho)|
 \lp \left(\one_{\{\omega>w\}}\frac{\omega}{\sqrt q}
             +\frac{\delta^2}{\omega\sqrt q}\right)I(|V|,\rho).
 \label{N:eq:width103}
\end{equation}
At $\omega=w$ the cost summed over multipliers is $\lp\sqrt H H^\alpha M_{\rm P}$ by \eqref{N:eq:cost101} since $\sum_{j\ge c}w/\sqrt j\lesssim H^{\epsilon-\alpha}$. With $c'$ from \eqref{N:eq:farbound} put $\gamma=\min(c',\epsilon/2-\alpha-\tau/2,\epsilon-2\alpha,\alpha)>0$. Now \eqref{N:eq:boxsum}, \eqref{N:eq:twofixed}, $qp_q\sqrt H=h$ and $\sum_s p_s\lesssim1$ give total error $\lp h^{1+\xi_0/2}+h\delta+h\sum_q H^\gamma=O(h^{1+\xi})$ since $H\le h^{\xi_0}$. Choose $N$ large enough to absorb polynomially many additive errors.
\end{proof}

\endgroup

\begingroup
\setcounter{section}{0}
\renewcommand{\thesection}{O\arabic{section}}
\renewcommand{\theHsection}{selO.\arabic{section}}
\providecommand{\dist}{\operatorname{dist}}
\providecommand{\ind}[1]{\mathbf 1_{\{#1\}}}
\providecommand{\diam}{\operatorname{diam}}
\providecommand{\Cov}{\operatorname{Cov}}
\providecommand{\av}{\operatorname{av}}
\providecommand{\sumx}{\mathop{\sum}\limits^*}
\providecommand{\lp}{\lesssim_L}

\section{Angular perturbations and maximizers}\label{O:sec:angle}
{For the uniform law $\sigma_0\in\mathcal P(\sph^{d-1})$, a $\sigma_0$-integrable perturbation $Y:\sph^{d-1}\to\R$} with $\int uY(u)\dd\sigma_0(u)=0$ preserves mean score differences since $\int(H_z-H_x)\dd l=u^\top(z-x)$. {For odd perturbations we may orient normals by $u^\top A>0$ as in Appendix~\ref{N:sec:boxes}, with $\sigma_+=2\sigma_0|_\Sigma$. From \eqref{N:eq:reduce}} we derive \eqref{O:eq:globalangle} and bound its triple differences for Theorems~\ref{O:th:Zhigh} and~\ref{O:th:uniformup}. Use Appendix~\ref{N:sec:boxes} with $H_*=H$ of Section~\ref{be:uniform}, distinguishing $D_R=\E F_R(U_*)$ from {\msrevisioncolor $D_{F_R}(p,A)$}. Put $K=K_n$, $K^\circ=T_n$, $X^\pm=X_n^\pm$.

\section{Grid probabilities and local multipliers}\label{O:sec:tiltgauss}
\subsection{Directional derivatives}
Use a finite grid $A,z_0=B,z_1,\ldots,z_M$ of spacing $\Delta$ forming a $C_d\Delta$ net in both endpoint unit balls. {\msrevisioncolor Here use the exact distance $q=q_{\rm ex}=|A-B|$} and let $P\ge2$ bound the search diameter and mean Lipschitz constant. For centered white noise $W$ of control $\nu$ on an intercept interval of length $O(P)$ covering all increments, including off-grid observations, set $F_j=H_{z_j}-H_A$, $Y(z_j)=W(F_j)+m_j$ {with mean relative to $A$. Here $Y$ denotes a real Gaussian field on the grid, with $Y(A)=0$ and mean vector $\mathbf m=(m_j)_{j=0}^M\in\R^{M+1}$ off $A$.} Write {$\mathbf F=(W(F_j))_{j=0}^M\in\R^{M+1}$, $K_F=\Cov(\mathbf F,\mathbf F)\in\R^{(M+1)\times(M+1)}$}. Increment variance is proportional to distance, so a common fixed rescaling gives Appendix~\ref{M:sec:ag}'s normalization.

For $Y(B)=0$, $Y(z_i)\le0$ ($i\ge1$), {write $\mathcal T:\R^{M+1}\to(0,\infty)$ for the density times conditional probability as a function of $\mathbf m$. Denote conditional quantities by subscript $*$}, appending $i$ for an additional equality at $z_i$. Suppose $S=W(f)$ has $\Cov(W(F_j),S)=\mathbf v_j=\beta^\top(z_j-A)$, $|\beta|\le1$, as for $f=-u^\top e$ with $|e|=1$ and $\beta=-e/(2d)$.

{For this direction $\mathbf v\in\R^{M+1}$, set $w=-\nabla_{\mathbf m}\log\mathcal T\in\R^{M+1}$ and $\lambda=\partial_{\mathbf v}w\in\R^{M+1}$.} The $F_i$ are linearly independent as vectors in $L^2(\nu)$, by varying $l$ at generic $u$, so $K_F$ is invertible. Gaussian differentiation gives $K_F^{-1}E_*\mathbf F=-w$. Since $Y(B)=0$, taking coordinate zero after multiplication by $K_F$ yields
\[
 \lambda_0=\frac{\mathbf v_0}{\|F_0\|_2^2}-\sum_{i\ge1}c_i\lambda_i,\qquad
 c_i=\frac{\langle F_i,F_0\rangle}{\|F_0\|_2^2}
     =\frac{|z_i-A|+q-|z_i-B|}{2q}\in[0,1].
\]
The first ratio is $O(1)$ as $|\mathbf v_0|\le q$. For $i\ge1$, $w_i=\mathcal T_i/\mathcal T$ by varying the upper threshold. Tilting by $S$ gives $\lambda_i=w_i(E_{*i}S-E_*S)$. {Here and in Appendix~\ref{O:sec:highdirection}, let $\alpha_{\rm reg}>0$ denote the exponent $\eta$ in \eqref{M:eq:agtrace}.} With $d_i=\min(|z_i-A|,|z_i-B|)$, \eqref{M:eq:agtrace} for quadratic means $m_i=-\kappa(|z_i+p|^2-|A+p|^2)$, $A=-B$, gives for $P_*=2+q+|p|$,
\begin{equation}
 \sum_{v\le d_i<2v}|\lambda_i|\lesssim (1+P_*\sqrt v)\min\{1,(P_*^2v)^{\alpha_{\rm reg}}\}.
 \label{O:eq:tiltsum}
\end{equation}
The dyadic sum up to $C_*P_*$, split at $P_*^{-2}$, is $O(P_*^{3/2})$. We show that, uniformly in mesh and search radius,
\begin{equation}
 \sum_{j=0}^M|\lambda_j|\le CP_*^{3/2}. \label{O:eq:outertilt}
\end{equation}
For $v\ge C_*P_*$ put $J=\{i:v/2\le d_i\le4v\}$ and $H(a)=\PP_*(\max_{i\in J}Y(z_i)\le-a)$. Since $H(0)=1$, log-concavity and \eqref{O:eq:outertail} for large $C_*$ give
$\sum_J w_i=-(\log H)'(0+)\le-\log H(1)\le Ce^{-cv^3}$.
Use the cutoff of \eqref{M:eq:agtrace} divided by $\sqrt v$ at each endpoint. It equals one on the corresponding part of the shell and is supported on $J$, with $\|\psi\|_{K_F^{-1}}\lesssim v^{-1/2}$ and $B_\psi=\sum_i\psi_i w_i\lesssim e^{-cv^3}$. Observe the free increments within $4v$ of that endpoint. By \eqref{L:eq:master100} and $G_1\lesssim\sqrt v$ in \eqref{L:eq:tower102},
$\sum_i\psi_i|\lambda_i|\lesssim [B_\psi(v^{-1/2}+B_\psi)]^{1/2}\sqrt v\lesssim v^{1/4}e^{-c'v^3}$.
Summing proves \eqref{O:eq:outertilt}.

\subsection{Covariance expansion retaining the mean of the multiplier}
Take $\|f\|_2\le C\sqrt P$ and let $\mathcal F_T$ record increments relative to $A,B$ in the respective radius-$T$ balls, including means. Allow off-grid increments with fixed mean extension and the same linear shift, and independent auxiliary variables. Only grid points are constrained. Write $Z^\circ=Z-E_*Z$.
\begin{proposition}\label{O:pr:tiltthird}
Suppose $\Delta\le T\le P$ and $k\ge2$, {with $X\in L^{1+1/k}(\Omega,\mathcal F_T,\PP_*)$ under the conditional law $\PP_*$}. For some fixed $\eta>0$ and every deterministic direction $D\in L^2(\nu)$,
\begin{equation}
 \begin{aligned}
 &\left|\Cov_*(X W(D)^\circ,S)-(E_*X)\Cov_*(W(D),S)\right|\\
 &=\left|E_*[X^\circ W(D)^\circ S^\circ]\right|
 \le CP^C k^C T^{1/2+\eta}\|D\|_2\|X\|_{1+1/k,*}.
 \end{aligned}                                                \label{O:eq:tiltthird}
\end{equation}
The constants are independent of $k,\Delta,q,T$. Since $q\le P$, increasing the power of $P$ allows $T^\eta$ to be replaced by $(T/q)^\eta$.
\end{proposition}
\begin{proof}
Normalize both norms on the right to one. For $Z=W(D)^\circ$, $U=S^\circ$ and an independent copy $(Z',U')$, {define $M,H:\mathbb C\to\mathbb C$ by} $M(z)=E_*e^{zZ}$ and $H(z)=E_*[X(U-U')e^{z(Z+Z')}]$. Then $H'(0)=E_*X^\circ UZ$. Under the real tilt $e^{zZ}/M(z)$, $H(z)=M(z)^2\Cov_z(X,S)$. For $|z|\le1$ the Cameron--Martin norm of the shift on any grid including additional observations is at most $\|zD\|_2\le1$ by projection. Hence the \hyperref[M:sub:jointmove]{mean shift estimate} and \eqref{M:eq:joint102} give
\begin{equation}
 \|E_z[S\mid\mathcal F_T]-E_zS\|_{p,z}
 \le Cp\sqrt T\min\{1,(p^2P^2T)^{\eta_0}\},\qquad p\ge2 .      \label{O:eq:tiltreg}
\end{equation}

Take $r=k^{-1/2}$. Variance contraction under real tilts yields $M(x)\le e^{x^2/2}$, $\|U\|_{p,*}\le C\sqrt{pP}$. Hence $H$ is holomorphic on $|z|\le r$ and bounded by $C\sqrt{kP}$ by H\"older with exponents $1+1/k,2(k+1),2(k+1)$. For real $|z|\le r$, $p=4k$ and $p'=p/(p-1)$, H\"older gives $\|X\|_{p',z}^{p'}\le\|e^{zZ}/M(z)\|_{s,*}\lesssim1$ for $1/s=1-p'/(1+1/k)\gtrsim1/k$. Thus \eqref{O:eq:tiltreg} yields $|H(z)|\le CP^C k^C T^{1/2+\eta_0}$. Apply \eqref{N:eq:analytic99} with $\eta=\eta_0/2$, $a=r(1\wedge T)^\eta/2$ and $m\eta\ge1/2+\eta$ to obtain \eqref{O:eq:tiltthird}.
\end{proof}

\section{An angular representation of the conditional mean difference}\label{O:sec:highdirection}
On the symmetric grid of Appendix~\ref{N:sec:base} take $A=-B$, $H=h/q\le Ch^{\xi_0}$, $|t|\le1$. Let $\E_{t,*}$ condition on both endpoints maximizing for white noise $\mathcal Y$ of mean $\mu_t=-l+tf$, $f=-u^\top p$. {With $\mathbf m(tp)=(\langle\mu_t,F_j\rangle)_{j=0}^M$, write $w(tp)=w(\mathbf m(tp))$ and define $\lambda_j:[-1,1]\to\R$ by $\lambda_j(t)=\tfrac{\dd}{\dd t}w_j(tp)$. Let $d_{\rm loc}\in L^2(\nu)$ represent the mean difference $\langle D,d_{\rm loc}\rangle=\tfrac12(\E_{1,*}-\E_{-1,*})\mathcal Y(D)$ for $D\in L^2(\nu)$. Gaussian regression and $K_F^{-1}\E_{t,*}\mathbf F=-w(tp)$ give}
\begin{equation}
 {d_{\rm loc}=f}-\sum_{j=0}^M b_j F_j,\qquad
 2b_j=w_j(p)-w_j(-p)=\int_{-1}^1\lambda_j(t)\dd t .
                                                               \label{O:eq:highedge}
\end{equation}
Set $r=P_*^{-2}$ and $d_i=\min(|z_i-A|,|z_i-B|)$. For $d_i\ge r$ sum $2|b_i|\le w_i(p)+w_i(-p)$ by \eqref{M:eq:face102} with thresholds at least $-CP_*d_i$, at cost $C(P_*+r^{-1/2})$. For $0<u\le r$, integrate \eqref{O:eq:tiltsum} to obtain $\sum_{0<d_i\le u}|b_i|\lesssim |p|\sum_{v\le u}(P_*^2v)^{\alpha_{\rm reg}}\lesssim |p|(P_*^2u)^{\alpha_{\rm reg}}$ dyadically. Since $\langle {F_0,d_{\rm loc}}\rangle=0$,
\begin{equation}
 b_0=\frac{\langle F_0,f\rangle}{\|F_0\|_2^2}-\sum_{i\ge1}c_i b_i,\qquad
 \sum_{j=0}^M |b_j|\le C|p|+2\sum_{i\ge1}|b_i|\le C'P_* .     \label{O:eq:endpoint102}
\end{equation}
Consequently $\sum_{0<d_i\le u}|b_i|\lp(u/q)^{\alpha_{\rm reg}}$ for all $u$. Reflection negates observations and $l$, so ${d_{\rm loc}(u,l)=d_{\rm loc}(u,-l)}$ a.e.

\begin{proposition}\label{O:pr:highmean}
{For each position $p$, endpoint $A$ and relative grid, there is a function $Y_*:\Sigma\to\R$, extended constantly in $l$, satisfying the following bounds for a common $\eta_2>0$.}
\begin{align}
 &\int_\Sigma uY_*(u)\dd\sigma_+=0,\quad
 \|Y_*\|_\infty\le C P_*,\notag\\
 &\int_{I_b}|{d_{\rm loc}-Y_*}|^2\dd\nu\lp b(b/q)^{2\eta_2},
 \qquad I_b=\{\min_{P'=A,B}|l-u^\top P'|\le b\}                \label{O:eq:highmean}
\end{align}
for $h\le b\le q H^{c_0}$ with any fixed $c_0>0$. The function $Y_*$ is a linear combination of a constant, linear functions and hemisphere indicators, with sum of absolute coefficients at most $CP_*$.
With $A$ and the relative grid fixed, {the gradient $\nabla_pY_*:\Sigma\to\R^d$ satisfies $\|\nabla_pY_*\|_\infty\le CP_*^{3/2}$}.
\end{proposition}
\begin{proof}
{Set $r'=l-u^\top A$ and define $Y^0:\Sigma\to\R$ below.} For $|r'|\le b$ replace $H_{z_j}$ in \eqref{O:eq:highedge} by $\one_{\{u^\top(z_j-A)>0\}}$. For $|z_j-A|<\sqrt{bq}$ use the small-shell sum, otherwise exceptional angles have measure $O(\sqrt{b/q})$. Thus to $L^2$ error $\lp\sqrt b(b/q)^{\min({\alpha_{\rm reg}}/2,1/4)}$,
\[
{d_{\rm loc}(u,l)}=Y^0(u)-\tfrac12\sgn(r')\sum_j b_j+\text{error},\quad
 Y^0(u)=f(u)-\tfrac12\sum_j b_j\sgn(u^\top(z_j-A)).
\]
Fold $r'$ onto the positive half-line as in \eqref{N:eq:collarproj}. The leading terms are the odd extension of $Y^0$ and a constant. Let $\Pi_b$ project onto the closed span of increments in both balls. For unit $D$ in this span, $\mathcal Y(D)$ is measurable from these increments $\mathcal F_b$ by mean square approximation, preserved by Gaussian pinning and then conditioning on a positive-probability grid event. Differentiating in $t$, \eqref{O:eq:tiltreg} and variance contraction give
\[
 |\langle {D,d_{\rm loc}}\rangle|=\tfrac12\left|\int_{-1}^1 \Cov_{t,*}\big(\mathcal Y(D),\E_{t,*}[\mathcal Y(f)\mid\mathcal F_b]\big)\dd t\right|
 \lp\sqrt b(b/q)^\eta.
\]
The span contains angular degrees zero and one by Appendices~\ref{a:B31}--\ref{a:B32}, so dropping both projections incurs only these errors. This gives $Y_*$ as $Y^0$ minus its linear projection, the same at $B$ by reflection. The projection has $L^\infty$ norm at most $d$ since $\langle uu^\top\rangle_+=\II/d$. Thus \eqref{O:eq:endpoint102} and \eqref{O:eq:outertilt}, applied to the two derivatives in $2b_j=w_j(p)-w_j(-p)$, give the coefficient and gradient bounds.
\end{proof}

\subsection{Coefficients of the mean shift based on local observations}
Apply Lemma~\ref{N:le:twocollar} with $I=I_a$, $v=a/q$, $a/h$ bounded below by a negative power of $H$ and $v$ above by a positive power. Set $b=qv^\theta$, $m=\lceil v^{-\kappa}\rceil$, $T=qv^\gamma$ with $0<\theta<1/16$, $C_d\kappa\ll\theta\min(\eta,\eta_2,1)/100$ for all dimension exponents and $0<\gamma<\kappa/1000$. Use the minimum $\eta$ including \eqref{O:eq:tiltthird}. In $\Lambda$ take $G^{\rm old}=\mathcal Y$ independent of the Poisson observations, with means bounded by powers of $L$. All truncations allow errors $O_N(h^N)$ for arbitrary fixed $N$.

By the angular identity in Lemma~\ref{N:le:twocollar}, $\langle g,f\rangle=\Lambda(f)$ and $\langle g,Y_*\rangle=\Lambda(Y_a)$ with {$Y_a=\mathcal A_mY_*:\Sigma\to\R$, again constant in $l$}. Use \eqref{N:eq:angular103} on the cap expansion and \eqref{O:eq:highmean} on the support $I_{2b}$ of $g$ to obtain
\begin{align}
 \|Y_a-Y_*\|_2&\lesssim P_*(m^{-1/2}+\sqrt{b/q})\lp v^{c_2},\qquad \|Y_a\|_\infty\lesssim P_*,\label{O:eq:angapprox}\\
 |\langle {g,d_{\rm loc}}\rangle-\Lambda(Y_a)|
 &\le\|g\|_2\|\one_{I_{2b}}({d_{\rm loc}-Y_*})\|_2
 \lp m^{C_d}\sqrt a(b/q)^{\eta_2}\lp\sqrt a\,v^{c_3},\label{O:eq:highadj}
\end{align}
where $c_2=\kappa/2$, $c_3=\theta\eta_2-C_d\kappa>0$. Only this inner product uses $Y_a$. With $\Pi_T$ of Appendix~\ref{N:sub:project}, for $d_0(i)<T$ take $v_i$ relative to the nearer center and $J_i=\one_{I_a}v_i$. Then
\begin{equation}
 |\langle\Pi_T {J_i,d_{\rm loc}}\rangle|\lp a (T/q)^\eta ,\qquad
 \|(1-\Pi_T)J_i\|_2\lp a/\sqrt T .                            \label{O:eq:prproj}
\end{equation}
Indeed \eqref{N:eq:collarproj} gives the second estimate for $4a\le U\le T$ in place of $T$. Hence $\|(\Pi_{2U}-\Pi_U)J_i\|_2\lp a/\sqrt U$, also stopping at $T$, and $\|\Pi_{4a}J_i\|_2\lesssim\sqrt a$. Pair each term with {$d_{\rm loc}$} as above and sum $\lp a(U/q)^\eta$ dyadically.

\section{Comparison of integrals with a Gaussian exterior}\label{O:sec:highbridge}
\subsection{Local factors and positive masses}
As in Appendix~\ref{N:sec:base}, set $H=h/q$, $c=C_1r$, $a=C_8c$, $v=a/q$, $U=V H_{[r,c)}$. Let $|V|\le1$ be odd under reflection and measurable from Poisson observations within $r$. Cap $m_A,m_B$ at $\delta\lfloor L^{30}/4\rfloor$. Reflection interchanges them and a deletion changes each by at most $\delta$. Even off the tie, local factors do not depend on the observation means or the threshold $-\delta/2$. For fixed $c_4,c_5>0$ require at every width
\begin{equation}
 v^{1/8}\le w/\sqrt a\le H^{c_5},\qquad \delta/w\le H^{c_4}.
                                                        \label{O:eq:widthhigh}
\end{equation}

For $Y=Y_*$ and $|z|\le L^{-C_6}$ with $C_6$ large, use $\mu_{t,z}=-l+t(f+zY)$, Poisson intensities $(1+\sigma\delta\mu_{t,z})\dd\nu/(2h)$ on $I_a$ and Gaussian mean $\mu_{t,z}$ outside. Full Gaussian increments have law independent of $z$ by the angular moment condition. Set $\mathscr G_{t,z}=\E_{t,z}^{\rm mix}[U K_w(D)G_{\ge c}(X)]$, so reflection gives $\mathscr G_{-1,z}=-\mathscr G_{1,z}$.

\begingroup
For a Poisson configuration $\mathcal N$ on $I_a$ with sign marks, fix a measurable, reflection-invariant $V^+(\mathcal N)\in[0,1]$ depending only on $d_{\rm pl}\le r$ and dominating both $|V(\mathcal N)|$ and $|V(\mathcal N+\delta_y)|$ for every unit point mass $\delta_y$ on $I_a\times\{-1,1\}$ ($V^+\equiv1$ is admissible). Write $H^\pm,G^\pm$ for $H,G$ evaluated at $X\mp2\delta$. With corrections recomputed on $\mathcal N$, define the nonnegative masses
\[
 M_t=\E_{t,0}^{\rm mix}[|U|K_w(D)G_{\ge c}],\qquad
 M_t^+=\E_{t,0}^{\rm mix}[V^+ H^+_{[r,c)}K_w(D)G^+_{\ge c}],\qquad
 M=\sum_{t=\pm1}(M_t+M_t^+).
\]
Insertion changes $\mathcal X(v_i)$ and the convex combination of corrections by at most $\delta$ each, since $|v_i|\le1$. Thus $|\Delta X_i|\le2\delta$ and $|U(\mathcal N+\delta_y)|\le V^+(\mathcal N)H^+_{[r,c)}(\mathcal N)$. Raising both corrections by $2\delta$ gives $X-2\delta$ and preserves $D$ and the lattice condition in Lemma~\ref{N:le:mass}.\endgroup{} Likelihood tails below allow restoring $z$ at constant cost plus $O_N(h^N)$.

\begin{proposition}[Difference between locations and first variation in an angular direction]\label{O:pr:affine}
There exist $c_7>0$ and a number $\mathfrak B$ independent of $z$ such that
\begin{equation}
 \mathscr G_{1,z}=(1+z)\mathfrak B+
 O\left(L^C\left\{\sqrt v\,v^{c_7}+\frac{w^2}{q}\right\}M\right)+O_N(h^N).
                                                               \label{O:eq:aff}
\end{equation}
We choose $c_7$ independently of the constants $c_4,c_5$ in \eqref{O:eq:widthhigh}.
\end{proposition}

\subsection{Tie density and exterior constraints}
\begin{proof}
To compute the density after matching the endpoint heights, apply Lemma~\ref{N:le:twocollar} with auxiliary mean $\mu_0$ on $I=I_a$. The shift $g$ vanishes on $I$ and is fixed given the inner observations, yielding $D=\mathcal Y(v_*)$, $X_i=\mathcal Y(v_i)+R_i$ by the two height identities. Relative to independent time-zero Poisson observations on $I$ and Gaussian $\mathcal Y$ of mean $\mu_{t,z}$, write $d_z=f+zY$. The inner Poisson log ratio is $tS(d_z)+O(L^Ch{N(I_a)})$ by sign cancellation and Taylor expansion. The Gaussian log ratio on $I,I^c$ combined is
\[
 -t\mathcal Y(\one_I d_z)+\mathcal Y(g)-\langle\mu_{t,z},g\rangle-\|g\|_2^2/2+O(L^Ca)
\]
by disjoint support. Thus $\Lambda(f)=\langle f,g\rangle$ gives density
\begin{align}
 1+B_{t,z}+O\big(L^Cm^{C_d}a/b\big),\quad
 B_{t,z}=\mathcal Y(g)-\langle\mu_0,g\rangle+
        tz\{\Lambda(Y)-\langle g,Y\rangle\}.                \label{O:eq:densityhigh}
\end{align}
Under both laws $h{N(I_a)}\lp a$ by Poisson concentration and $|B_{t,z}|\lp m^{C_d}\sqrt{a/b}$ by \eqref{N:eq:collard} and conditional Gaussian tails, allowing shifts $\|g\|_2^2$ on $I^c$ and $O(L^Ca)$ on $I$. The finite expansion gives polynomial second moments, so Cauchy--Schwarz absorbs the tails. Since neither $g$ nor $R_i$ uses $E$, \eqref{N:eq:gaussconv} at $u=0$, $|d_*|\lp\sqrt q$ replaces $K_w$ by $c_w$ times the tie density at relative cost $\lp w^2/q$. Undo both changes before invoking Lemma~\ref{N:le:mass} for positive bounds.

To isolate large contributions from individual observations in the narrow band $I_a$, consider a family of deterministic functions $\psi_i$ on that band of cardinality at most a fixed power of $h^{-1}$. Assume $\|\psi_i\|_\infty\le L^C$ and $\|\psi_i\|_2\le\Delta$. Put $\rho=\Delta/\delta>0$, $B_i=|\psi_i|\one_{\{|\psi_i|>\rho\}}$ and $N_i=\sum_{k\in {\mathcal J_a}} B_i(u_k,l_k)$. Uniformly on the truncation event,
\begin{equation}
 \begin{aligned}
 |\Lambda(\psi_i)|&\le CL^C\Delta+\delta N_i,\qquad N_i\le L^{C'},\\
 \frac{\delta}{h}\int_{I_a} B_i\dd\nu
 &\le\frac{\Delta^2}{\delta\rho}=\Delta .
 \end{aligned}                                                \label{O:eq:heavy103}
\end{equation}
The Gaussian term and the Poisson part below $\rho$ have standard deviations and jumps $\le\Delta$ and means $\lp\sqrt a\,\Delta$. Apply the concentration bound of Lemma~\ref{N:le:twocollar} and a grid union bound, since the remaining expected count is $\le\Delta^2/(h\rho^2)=1$ and $B_i\le\psi_i^2/\rho$.

We use the same Poisson removal twice. After returning to the mixed field, removing one point in $N_i$ by Mecke changes $D,X_j$ by at most $C\delta$. Thus in positive bounds a factor $\delta N_i$ costs $\lp\Delta$ by \eqref{O:eq:heavy103}, replacing $|U|$ by its deletion envelope and enlarging relaxation constants. Indeed $K_w$ changes by a bounded ratio for $|D|\le wL^{10}$, each $Z_j=e^{X_j/w}$ by $1+O(\delta/w)$, and the coefficient in $e^{-\sum_j Z_j/2}$ can be reduced to $1/4$. Outside the cutoff use the Gaussian kernel tail.

We use this estimate to remove $R_i$ at grid points with $d_0(i)\ge T$. For these points put $\psi_i=\sum_{P=A,B}\one_{I_{a,P}}\psi_{P,i}$, where $I_{a,P}$ is the band assigned to $P$. By Lemma~\ref{N:le:twocollar} we may take $\lambda=m^{-1}+b/T$ and $\Delta=C\sqrt{a\lambda}$ in \eqref{O:eq:heavy103}.
Since the $d_P$ term is also $O(L^C\sqrt a\,b/T)$, split $R_i$ into parts bounded by $\delta N_i$ and $CL^C\Delta$, removing the former first.

Since $\delta N_i\ll w$, the first change is bounded after density restoration by
\[
 \frac{C\delta}{w}\E_{t,z}^{\rm mix}\!
 \left[|U|K_w(D)e^{-\frac12\sum_i Z_i}\sum_{d_0(i)\ge T}N_i Z_i\right]+O_N(h^N).
\]
Apply the removal bound termwise, then sum on shell $j$. The contact estimate of Lemma~\ref{N:le:mass} gives $\lp(\Delta/w)(w/\sqrt j)M_t^+$. For the second change \eqref{N:eq:uniformcost} gives the same coefficient since $(wL^{40}+\Delta')\min(1,\Delta'/w)\lp\Delta$ for $\Delta'=CL^C\Delta$. Summing costs $\lp M\sqrt{a\lambda/T}\lesssim M\sqrt v\,v^{(\kappa-\gamma)/2}$ by $\lambda\lesssim v^\kappa$. We suppress additive truncation errors below.

We next compare the exponential weight at distant points with the corresponding hard constraints. {\msrevisioncolor For each free grid point $z_i$ write $d_i=d_0(z_i)$ and let $\bar i$ index $z_{\bar i}=-z_i$. Under the zero pin the real increment is $Y_i=\mathcal Y(v_i)=\mathcal Y(H_{z_i}-H_A)$. For $4a\le l\le T$ define the weight $\mathcal V_l\in[0,1]$ and local indicator $J_l^{\rm loc}\in\{0,1\}$ by}
\[
 \mathcal V_l=\left(\prod_{l\le d_i<T}\one_{\{Y_i\le0\}}\right)
        \exp\!\left(-\sum_{d_i\ge T}e^{Y_i/w}\right),
 \qquad {\msrevisioncolor J_l^{\rm loc}}=\prod_{d_i<l}\one_{\{Y_i\le0\}} .
\]
Products run over free points only. Let the integral with tie density and weight $\mathcal V_l {\msrevisioncolor J_l^{\rm loc}}$ be $Z_w(t)$. It is independent of $l,z$. Reflection sends $t\mapsto-t$ and $d_i\mapsto d_{\bar i}=d_i$, so $Z_w(1)=Z_w(-1)$. Let $Z(t)$ denote the analogous integral with all upper bounds set to zero. For $\|D'\|_2\le1$,
\begin{equation}
 \left|Z_w(t)/Z(t)-1\right|+
 \left|E_{w,t}\mathcal Y(D')-E_{*,t}\mathcal Y(D')\right|
 \lp w/\sqrt T .                                            \label{O:eq:shiftupper}
\end{equation}
Here $E_{w,t},E_{*,t}$ use normalizations $Z_w,Z$. Let $J_\pm$ be the hard constraints with distant bounds changed to $\pm wL^{20}$. For $m_*$ grid points,
$(1-m_*e^{-L^{20}})J_-\le\mathcal V_l {\msrevisioncolor J_l^{\rm loc}}\le J_++\exp(-e^{L^{20}})$.
Enclose $J_\pm$ between shifts of the zero bounds by $\pm wL^{20}\rho_T$ for a smooth cutoff in $[0,1]$ vanishing near both centers and one for $d_i\ge T$. By \eqref{eq:E2}, the Cameron--Martin norm of $\rho_T$ is $O(T^{-1/2})$, so the likelihood ratios are $1+O(L^C w/\sqrt T)$ on truncating the normal coordinate at $L^C$. Lemma~\ref{N:le:normal} bounds the probability below by $e^{-L^{C_0}}$, making Gaussian tails relatively negligible. Truncate $\mathcal Y(D')$ likewise and bound the absolute weight difference by $J_+-J_-$ plus the displayed errors.

\subsection{Local functions, first variations and remainder bounds}
To compare the two locations, we track both a normalized local expectation and its counterpart with a linear Gaussian factor. Let $E_{o,t}$ denote expectation conditional on a zero center difference with weight $\mathcal V_l$ alone. {Let $X$ be an integrable real random variable measurable with respect to} raw increments in both balls of radius $l$ and independent time-zero Poisson observations, with no explicit $t,z$ dependence. Set $p_t^o=E_{o,t}{\msrevisioncolor J_l^{\rm loc}}$ {and define the real linear functional $[X]_{t,l}=E_{o,t}X/p_t^o$, independent of $z$ for such local $X$. Write $\Delta_t a_t=a_1-a_{-1}$ and $\av_t a_t=(a_1+a_{-1})/2$.} With $B_l(X)=\sum_{t=\pm1}[|X|]_{t,l}$ {and $A:(0,\infty)\to(0,\infty)$ given by $A(l)=\sqrt l(l/q)^\eta$} for some $\eta>0$,
\begin{align}
 |\Delta_t[X]_{t,l}| &\lp A(l)B_l(X),                         \label{O:eq:raw1}\\
 \Delta_t[X\mathcal Y(D')]_{t,l}
 &=2\av_t[X]_{t,l}\,\langle D',{d_{\rm loc}+zY}\rangle\notag\\
 &\quad+O\left(L^C\|D'\|_2\{A(l)+w/\sqrt T\} B_l(X)\right).
                                                                    \label{O:eq:raw2}
\end{align}
Here $D'$ is deterministic. For truncated functions satisfying $\|X\|_\infty\le h^{-C}$ we allow additive errors $\exp(-L^{C'})$, taking $C'$ as large as needed. After joining the intervals in $t$ we multiply by $c_w Z_w(1)$.

Only the bounds at $d_i<l$ are removed. On every shell $d_i\asymp s$ carrying $\phi(y)=e^{y/w}$ we have $s\gtrsim T$. By \eqref{O:eq:widthhigh}, $w\log(2+m_*)=o(\sqrt T)$, so $\phi(\sqrt s)-\phi(0)\ge1$ and $(-y)\phi'(y)\le Ce^{-\sqrt s/(2w)}\le(1+m_*)^{-1}$ for $y<-\sqrt s$. Together with $\phi'=w\phi''$ this verifies \eqref{eq:penalty0}, also on the shells of \eqref{M:eq:commonGrad}. Retain the penalty in \eqref{eq:pincharge} and \eqref{ax:eq:E34}, approximating only hard bounds. For $\Delta\le l\le cq$ this gives \eqref{O:eq:tiltreg} and \eqref{O:eq:tiltthird}, since the \hyperref[M:sub:jointmove]{mean shift bound} under unit tilts and variance contraction hold with convex penalties.
By Lemma~\ref{N:le:normal} and \eqref{O:eq:shiftupper}, $p_t^o\ge e^{-L^{C_0}}$. Use the normalization argument with $\mathfrak a=A(l)$, $p_t=p_t^o$ and $D>\max\{13,C'+C_0+2\}$. For unit $D'$ set $W'=\mathcal Y(D')$, $u_t(X)=E_{o,t}X$, $b_t(X)=\Cov_{o,t}(X,W')$. {With the centered location score $S_t^\circ=\mathcal Y(f+zY)-E_{o,t}\mathcal Y(f+zY)$}, differentiation gives
\[
 u_t'(X)=E_{o,t}[X S_t^\circ],\qquad
 b_t'(X)=E_{o,t}[(X-u_t(X))(W'-u_t(W'))S_t^\circ].
\]
The centered $Y$-direction is independent of all increments by its zero angular moment, so its derivative contributions vanish, even in the second identity by centering $X$. {Thus $f$ alone suffices in $S_t^\circ$ in these identities. The $Y$-direction shifts} $u_t(W')$ by $tz\langle D',Y\rangle$. For $k=\lceil L^{D+1}\rceil$, \eqref{O:eq:tiltreg} at $p=k+1$ and \eqref{O:eq:tiltthird} at $k$ give both derivative bounds $\lp A(l)u_t(|X|)$ up to the stated errors. Truncation of $W'$ at a power of $L$ by pinned tails gives $|u_t(W')|\lp1$, $|b_t(X)|\lp u_t(|X|)$ to the same precision. Since $L^C A(T)=o(1)$, the normalization argument proves \eqref{O:eq:raw1} and the same difference bound for $b_t(X)/p_t^o$.

The full-grid mean equals $u_t(W')+b_t({\msrevisioncolor J_l^{\rm loc}})/p_t^o$. Hence by the latter bound and \eqref{O:eq:shiftupper},
$\Delta_t u_t(W')=2\langle D',{d_{\rm loc}+zY}\rangle+O(L^C\{A(l)+w/\sqrt T\})$.
Expand the difference of $[XW']_{t,l}=[X]_{t,l}u_t(W')+b_t(X)/p_t^o$ using endpoint averages and differences and rescale to obtain \eqref{O:eq:raw2}. Truncate local functions individually to preserve measurability.

To express the inner comparisons in terms of local scores, replace $g$ by $g^b$ in the integral. By \eqref{N:eq:collarcoeff}, this leaves $X_i$ unchanged below $b$ and changes it by at most $\Delta'=CL^Cm^{C_d}a/\sqrt b$ elsewhere. Since $\Delta'/w\lesssim L^C m^{C_d}v^{3/8-\theta/2}=o(1)$, \eqref{N:eq:uniformcost} costs $\lp\Delta'/\sqrt b$. This also bounds the density change by the coefficient estimate and truncation of each Gaussian basis integral at $CL^Cm^{C_d}$. No further Gaussian shift is made.

For $4a\le l\le T$ compare points with ${\msrevisioncolor d_i}<l$ {using the real random variables}
\[
 X_{i,l}=\mathcal Y(v_i)+S(v_i)-\mathcal Y(\Pi_l J_i)
          -\langle g^b,v_i\rangle-\chi_i m_A-(1-\chi_i)m_B.
\]
Here $S$ uses only the narrow bands. {For all $4a\le l\le T$ set $A_l=U G_{[c,l)}(X_{\cdot,l})\in[-1,1]$. For $l<b$ the $g^b$ term vanishes, so $A_l$ is local to radius $l$.} Evaluating the positive masses at both endpoints with factor $c_wZ_w(1)$, we obtain, for $l_0\asymp a v^{-\omega}$, $0<\omega\ll\theta$ and $l_0\le l\le T$,
\begin{align}
 c_w Z_w(1)\av_t[|A_l|]_{t,l} &\lp M,\notag\\
 c_w Z_w(1)\av_t[|A_{2l}-A_l\one_{\{\mathcal Y(v_i)\le0,\ l\le {\msrevisioncolor d_i}<2l\}}|]_{t,2l}
 &\lp \sqrt{a/l}\, M .                                        \label{O:eq:al}
\end{align}
Stop $2l$ at $T$. For $d_i<l$ the discrepancy is $\mathcal Y((1-\Pi_l)J_i)+\langle g-g^b,v_i\rangle$. The second term already costs $\lp m^{C_d}a/b\lp\sqrt{a/l}$. For the rest use \eqref{N:eq:uniformcost} with $R=l$, since \eqref{O:eq:prproj} gives $\Delta_j\lp a/\sqrt l$ inside, and \eqref{N:eq:collard} gives $\Delta_j\lp\sqrt a$ outside. Indeed $(wL^{40}+\Delta_j)/\sqrt j\lp w/\sqrt a+\sqrt{a/l_0}=o(L^{-30})$. Returning to the mixed field and applying Lemma~\ref{N:le:mass} to both radii now gives \eqref{O:eq:al}.

The common normalization lets us telescope the local comparisons over successive radii before restoring the factor $c_wZ_w(1)$. Use $l_0\asymp av^{-\omega}$ with $(1-\omega)\eta>\omega/2$ and insert $b,T$ into the dyadic sequence, keeping adjacent ratios at most two. For adjacent $l,l'$,
$[A_l]_{t,l}=[A_l\one_{\{\mathcal Y(v_i)\le0,\ l\le {\msrevisioncolor d_i}<l'\}}]_{t,l'}$
by the common normalization. Apply \eqref{O:eq:raw1} to $A_{l_0}$ and the differences in \eqref{O:eq:al}. Since $Z_w(1)=Z_w(-1)$, the coefficient of $M$ in $c_w|\Delta_t\{Z_w(t)[A_T]_{t,T}\}|$ is bounded up to logarithmic factors by
\[
 A(l_0)+\sum_{l_0\le l<T}\sqrt{a/l}\,A(2l)
 \lesssim\sqrt a\{v^{(1-\omega)\eta-\omega/2}+(T/q)^\eta\}
 \lp\sqrt v\,v^{c_9}
\]
for some $c_9>0$. Use the same normalization for both first-order terms.

For the first-order correction to the inner constraints, take ${\msrevisioncolor d_i}<T$ and set {$D_i=(1-\Pi_T)J_i\in L^2(\nu)$}. Apart from the error already accounted for by $g^b$, the true comparison differs from $X_{i,T}$ by $-\mathcal Y(D_i)$. Since $\max_i|\mathcal Y(D_i)|\lp a/\sqrt T\ll w$, expand once and retain the linear term. The absolute second derivatives sum to at most $C/w^2$, so the coefficient of the remainder is at most $CL^C a^2/(Tw^2)\le CL^Cv^{3/4-\gamma}$.
To multiply this bound by the positive mass, retain the upper bound $CL^{40}w$ at every point whenever the exponential product is nonnegligible, and use Lemma~\ref{N:le:mass}. For the product with the linear density term, a factor $CL^C m^{C_d}\sqrt{a/b}\,a/(w\sqrt T)$ suffices.

{The real first-order multiplier} is $X'_i=-U\partial_i G_{[c,T)}(X_{\cdot,T})$. On returning to the original mixed field, the upper bounds change by at most $CL^C(m^{C_d}a/\sqrt b+a/\sqrt T)=o(w)$. Summing over shells using $C/w$ for the sum of absolute derivatives on one shell and $CL^Cw/\sqrt j$ for the contact probability gives
\begin{equation}
 c_w Z_w(1)\sum_i B_T(X'_i)\lp M/\sqrt a .                    \label{O:eq:ord1}
\end{equation}
The exterior bounds may be relaxed by $CL^C\sqrt a$. Hence the error in \eqref{O:eq:raw2} is at most $CL^C\sqrt{a/T}\{A(T)+w/\sqrt T\}M$. For the leading term,
\begin{equation}
 \langle D_i,{d_{\rm loc}+zY}\rangle
 =(1+z)\langle J_i,Y_*\rangle+O(L^C a v^{c_{10}}).            \label{O:eq:nearangular}
\end{equation}
Indeed, $\langle\Pi_T J_i,Y\rangle=0$ follows from the zero first moment of $Y$. For $\langle\Pi_T {J_i,d_{\rm loc}}\rangle$ use \eqref{O:eq:prproj}, and for the narrow-band inner product use $Y=Y_*$ and \eqref{O:eq:highmean}.
The average $\av_t[X'_i]_{t,T}$ is independent of $z$. Thus, up to the stated error, the linear term in the upper bounds is proportional to $1+z$.

For the linear term in the density \eqref{O:eq:densityhigh}, replace $A_T$ by $A_b$ with hard bounds from $b$ to $T$. By \eqref{O:eq:al} this costs $\lp m^{C_d}\sqrt{a/b}\sum_{l\ge b}\sqrt{a/l}\lesssim m^{C_d}a/b$. For $g^b=\sum_l g_l^b e_l$, \eqref{N:eq:collarbasis} and \eqref{N:eq:collarcoeff} give $\sum_l\|e_l\|_2|g_l^b|\lp m^{C_d}\sqrt{a/b}$. Truncate the coefficients and apply \eqref{O:eq:raw2} to $A_b g_l^b$, and \eqref{O:eq:raw1} to $-A_b\langle\mu_0,g^b\rangle$. The error coefficient is $\lp m^{C_d}\sqrt{a/b}\{A(b)+w/\sqrt T\}$. In the leading term $2\av_t[A_b\langle g^b,{d_{\rm loc}+zY}\rangle]_{t,b}$ the $zY$ part cancels with that from the explicit $tz$ term, leaving
\begin{equation}
 2\av_t\left[A_b\{\langle {g^b,d_{\rm loc}}\rangle+z\Lambda(Y)\}\right]_{t,b}.
 \label{O:eq:lrmain}
\end{equation}
Restoring $g$ in the inner product costs $\lp m^{C_d}a/b$ since ${\|d_{\rm loc}\|_2}\lp1$. Equation \eqref{O:eq:highadj} leaves $\Lambda(Y_a)$.

To use the same angular direction $Y_*$ at every radius, we bound the contribution of $\psi=Y_a-Y_*$. Take $\Delta=CL^C\sqrt a\,v^{c_2}$ by \eqref{O:eq:angapprox}. Apply \eqref{O:eq:heavy103} with $B=|\psi|\one_{\{|\psi|>\Delta/\delta\}}$, then \eqref{O:eq:al} and the same removal bound to obtain
\begin{equation}
 c_w Z_w(1)[|A_b\Lambda(\psi)|]_{t,b}
 \lp \Delta M+\frac{\delta}h\int_{I_a}B\dd\nu\,M_t^+
 \lesssim \Delta M,\qquad t=\pm1 . \label{O:eq:single103}
\end{equation}
Indeed the Poisson count weight survives density restoration, and in Lemma~\ref{N:le:mass} we may use widths $L^C(w+a/\sqrt b)$ below $b$ and $L^C\sqrt a$ above, also after deletion. Hence \eqref{O:eq:lrmain} becomes $2(1+z)\av_t[A_b\Lambda(Y_*)]_{t,b}$ to this precision. Coupling with $z=0$ by common centered noise preserves increments, $A_b$ and $S(Y_*)$ by angular cancellation. Only $\mathcal Y(\one_{I_a}Y_*)$ changes, by $tz\|\one_{I_a}Y_*\|_2^2=O(L^Ca)$, so the average can be taken at zero.

Add the bounds, restore the common factor $c_w Z_w(1)$ and divide the difference between locations by two. By $w\le\sqrt a$, $b=qv^\theta$, $T=qv^\gamma$ and the choice of $\kappa,\gamma$, all the preceding coefficients except $w^2/q$ are, for some fixed $c_7>0$, bounded by $CL^C v^{1/2+c_7}$. For clarity, the following table lists the exponents of $v$ after division by $\sqrt v$. Absorb the finitely many factors that are powers of $m$ into $v^{-C_d\kappa}$.
\[
 \begin{array}{c|l}
\text{Term}&\text{Lower bounds on exponents}\\ \hline
\text{Density remainder and projection}&1/2-\theta-C_d\kappa\\
\text{Distant comparisons}&(\kappa-\gamma)/2\\
\text{Local differences and normalization}&(1-\omega)\eta-\omega/2,\quad
        \gamma\eta,\quad 1/2-\gamma\\
\text{Inner constraints}&1/4-\gamma,\quad
   3/8-(\theta+\gamma)/2-C_d\kappa,\quad c_{10}\\
\text{Linear density term}&\theta\eta-C_d\kappa,\quad
   (1-\theta-\gamma)/2-C_d\kappa,\quad c_2,\quad c_3
 \end{array}
\]
For $c_{10}$ in \eqref{O:eq:nearangular} we may take $\min(\gamma\eta,\eta_2)$. All exponents are positive, and $c_4,c_5$ are used only to verify smallness relative to logarithmic powers. This proves \eqref{O:eq:aff}.
\end{proof}

\section{Returning to derivatives for integer scores}\label{O:sec:hightransfer}
For each pair in \eqref{N:eq:boxsum} take $\mu_{1,z}=-l+f+zY$, with $Y=Y_*$ on its hemisphere, retaining the truncations of Appendices~\ref{N:sec:gauss} and~\ref{N:sec:reduce}. {For $J$ of Appendix~\ref{N:sub:fix} and real $z$ near zero, define the real function} $B(z)=\sum_{q,s}\sumx D_\varphi(p,A)\E^{\rm P}_{1,z}J$. Uniformly for even $\varphi$ with $\Lip(\varphi)\le1$ and $|\beta|\le1$, $B(0)=Z_n(\beta;\varphi)+O(h^{1+\xi})$ by \eqref{N:eq:boxsum} and \eqref{N:eq:depois} as in Theorem~\ref{N:th:reduce}. We compare $B(0)$ with $B'(0)$.

We express $B'(0)$ through the Poisson likelihood in the angular direction $Y$. For $\mu=-l+f$ and $\dd\Lambda_\sigma=(1+\delta\sigma\mu)\dd\nu/(2h)$, {set $\Lambda=\sum_{\sigma=\pm1}\Lambda_\sigma\otimes\delta_\sigma$. The likelihood in Appendix~\ref{N:sub:fix} extends $B$ to complex $z$. Use \eqref{N:eq:poissonder101} with $g(u,l,\sigma)=g_\sigma(u,l)$, $g_\sigma:\mathcal P_A\to\R$, where}
\[
 g_\sigma=\frac{\delta\sigma Y}{1+\delta\sigma\mu},\qquad
 \int g\dd\Lambda=0,\qquad
 \|g\|_2^2=\int\frac{Y^2}{1-h\mu^2}\dd\nu\le CL^C .
\]
For $g$ restricted to any band $D'$ in use and real $|z|\le L^{-C_6}$,
$\log L_z=z(\sum_i g_i-\int g\dd\Lambda)+O(z^2\sum_i g_i^2)$. Since $\|g\|_\infty\le CL^C\delta$, the Poisson exponential bound after enumerating boxes and representatives bounds the centered sum by $CL^C(\sqrt{\nu(D')}+\delta)$ and the sum of squares by $CL^C(\nu(D')+h)$ off negligible tails. For white noise use the corresponding Gaussian integral and remainder $-z^2\|\one_{D'}Y\|_2^2/2$. Choosing $C_6$ last bounds second moments and keeps ratios below two off the tails, also at $t=-1$ by reflection.
Thus we may return to $z=0$ before summing. For width $\le V$, $|\int_{D'}g\dd\Lambda|\le CL^CV/\delta$, so standardized counts shift by at most $CL^C\sqrt V$. Keep the deviations in \eqref{ax:eq:G.36} at zero tilt, avoiding pair-dependent weights in \eqref{eq:S9}. The reflection log ratio in Appendix~\ref{N:sec:hardfar} has the same bound by the two restricted likelihoods. Gaussian increments and $Z(t)$ are unchanged by $\int uY\dd\sigma_+=0$.

To control the positive masses as the smoothing width changes, apply the Poisson part of Theorem~\ref{N:th:reduce} at $1,z$ up to \eqref{N:eq:width103}, with error $O(L^C hH^\gamma)$ per scale. Retain the radii and multipliers from Appendix~\ref{N:sub:expand} and local width $w_0=\delta H^{-\alpha}$. For $(V,\rho)=(V_0,r),(\widehat V_j,r_j)$ set $a=C_8 C_1\rho$, $a'=C_8 C_1r$, $v=a/q$ and $\omega=w=\max(w_0,\sqrt a\,v^{1/8})$. Then $w_0/\sqrt a\lesssim H^{\epsilon-\alpha}$ and $v\lesssim H^\tau$ give \eqref{O:eq:widthhigh}. In \eqref{N:eq:width103} the two coefficients are bounded by $\sqrt v\,v^{1/8}$ and $\sqrt H H^\alpha$ respectively.
{For $V_0$ take $V_0^+=F^+H^+_{[a_0,r)}$, where $F^+$ requires each endpoint box to meet the closure of the points within $2\delta$ of the corresponding ball maximum. For $s\gg h$ also require such a point at $d_0\asymp s$ in either ball. These conditions persist after deleting one observation from a configuration with the original contacts. On this event each uncapped correction is bounded by $\delta$ times the corresponding box plane count plus $2\delta$, so the cap is inactive except on negligible tails. To define $\widehat V_j^+$, use the product for $\widehat V_j$ with $V_0,H,G$ replaced by $V_0^+,H^+,G^+$ at width $w_0$, replacing $\Delta_j$ by $\max\{H^+-G^-,G^+-H^-\}$ on $[j,2j)$. Monotonicity places each factor between its minus and plus versions, so this bounds the absolute difference both before and after insertion. The bound is negligible outside contact within $CL^{40}w_0$ by the grid estimate in the proof of Lemma~\ref{N:le:mass}.
At $z=0$ define $A^+,I^+$ from $A,I$ of Appendix~\ref{N:sub:expand} by replacing $H,G$ by $H^+,G^+$ and put $M_{\rm P}^+=I^+(V_0^+,r)=\E^{\rm P}_{1,0}[V_0^+\one_{\{D=0\}}H^+_{\ge r}]$. With $b_0=1$, $b_j=w_0/\sqrt j$, up to $O_N(h^N)$,}
\begin{equation}
 \begin{aligned}
 M&\lp {A^+_{C_1\rho,w}(V^+,\rho)\lp I^+(V^+,\rho)}\lp b_j M_{\rm P}^+,\\
 \sumx M&\lp b_j\sumx M_{\rm P}^+\lp b_jp_qp_s .             \label{O:eq:mplus}
 \end{aligned}
\end{equation}
Use successively reflection at $z=0$ and \eqref{N:eq:masschange}, then \eqref{N:eq:bridge101} since $L^Cw/\sqrt\rho=o(1)$. As in \eqref{N:eq:cost101}, restore width $w_0$ at radius $\rho$ before \eqref{N:eq:contact101} at $r$ to avoid losing $w/w_0$. The final count is \eqref{N:eq:boxcost101} with fixed slack.

To sum the errors over scales, apply Proposition~\ref{O:pr:affine} and decrease $c_7$ to at most $1/8$ if necessary. We have $w^2/q\le v$. By $q p_qp_s\sqrt v/h=\sqrt{a/s}$, after multiplication by the coefficients and division by $h$ the errors are bounded up to logarithmic powers by $H^{\zeta' c_7-\epsilon}$ for the initial term and, for shell $j$, by $p_s H^{\tau c_7-\alpha}$. Here $a'/q\le C H^{\zeta'}$ with $\zeta'>0$ uniform for small $\epsilon$.
Choose $\epsilon<\zeta'c_7/2$, then $\tau$, then $\alpha<\tau c_7/2$ sufficiently small as in Appendix~\ref{N:sec:reduce}. Since $H\le Ch^{\xi_0}$, summing and evaluating the affine approximation at zero gives $B(z)=(1+z)B(0)+O(h^{1+\xi})$ uniformly. Apply \eqref{N:eq:poissonder101} to the difference with $a=L^{-C_6}$, $2a\|g\|_2\le1$. Thus $|B'(0)-B(0)|\le CL^{2+C_6}h^{1+\xi}$. Decrease $\xi$ to absorb the logarithms.

We can now combine the derivatives for all pairs into a single perturbation by restoring the original locations and the full sphere of normals. The likelihood derivative has polynomially bounded second moment, so we can remove the correction cutoff in $J$ and use the common ball of Appendix~\ref{N:sec:boxes} by Cauchy--Schwarz. Then $J$ depends only on the maximizing set and phase for each pair. Hyperplanes not meeting the ball contribute only independent centered likelihood terms. Reversing $(u,l,\sigma)$ shifts all scores equally and preserves the quotient below with $Y_*$ extended oddly. Hence
\begin{equation}
 Z_n(\beta;\varphi)=\E\left[\delta\sum_i
 \frac{\sigma_i{\Phi_{\varphi,\beta}}(K,u_i)}{1-\delta\sigma_i l_i}\right]+O(h^{1+\xi}).
 \label{O:eq:globalangle}
\end{equation}
{Here $\Phi_{\varphi,\beta}:\mathcal K_d\times\sph^{d-1}\to\R$ is given by $\Phi_{\varphi,\beta}(K,u)=\sum_{q,s}\sumx D_\varphi(p,A)J(K)Y_*(u)$. For each pair and phase, $J(K)\in[-1,1]$ uses $\beta$ and the global maximizing set, and $Y_*$ is extended oddly in $u$. The sum $\sumx$ includes the phase average.} At each phase only the ordered endpoints of $K$ and the reflected choice can contribute. For $\varphi=F_R$ rescale by $\Lip(F_R)$ and write {$\Phi=\Phi_{F_R,\beta}$ (we also suppress $\beta$ in $\Phi_f$ below)}, $Q=\diam K$. Then
\begin{align}
 \int u\Phi(K,u)\dd\sigma_0(u)&=0,\notag\\
 |\Phi(K,u)|&\le C(2+\max_{x\in K}|x|)
         \min(1,R^2 Q)\max_{x\in K}F_R(x).                      \label{O:eq:globalbound}
\end{align}
Here $\sigma_0$ is uniform probability on the sphere. We use only specifications with $Q\gg h$ and use $\exp(CR^2h)\le2$ when replacing points by centers.

\section{Angular likelihoods and the actual set of maximizers}\label{O:sec:poissonthree}
We bound the effect of a single insertion on tests of the maximizing set. The angular coefficient may depend on that set and must be constant in the intercept.

\subsection{One-observation representation and third differences}
Put $\delta=\sqrt h$. Consider {a deterministic nonempty bounded open set $D\subset\R^d$ with score $S:D\to\Z$ given by} $S(z)=\sum_i\sigma_i\one_{\{u_i^\top z>l_i\}}$. {Let $\mathcal K(\overline D)$ denote the nonempty compact subsets of $\overline D$. Define $K(S)\in\mathcal K(\overline D)$ as} the closure of the open maximizing region and put $p_t=1\wedge\sqrt{h/t}$.
With $\sigma_0$ uniform on the sphere, put $\dd\nu=\dd\sigma_0\dd l/2$ and take the Poisson intensity for each sign to be $(1+\sigma\delta\mu)\dd\nu/(2h)$. Assume $1+\sigma\delta\mu$ lies between fixed positive constants. {Here $\mu:\sph^{d-1}\times I\to\R$ is measurable, with $I$ the observed intercept interval containing all projections of $D$.} Supply any required exterior bands by adding independent hyperplanes that do not affect score increments.
For the box counts we use \eqref{eq:S9} under the domain and intensity assumptions of Appendix~\ref{ax:a:R05}.

\begin{theorem}[Vanishing first angular moment]\label{O:th:poissonthree}
{Let $\Psi:\mathcal K(\overline D)\times\sph^{d-1}\to[-1,1]$ be measurable}, supported on $\diam K\in[q,2q)$, $q>0$, with
\begin{equation}
 |\Psi(K,u)|\le1,\qquad \int u\Psi(K,u)\dd\sigma_0(u)=0\quad\text{for every } K .
 \label{O:eq:vectortrial}
\end{equation}
{{\msrevisioncolor For fixed $(u,l)$ define} the real score functional $F(S)=\Psi(K(S),u)$ and the insertion $H:D\to\{0,1\}$ by $H(z)=\one_{\{u^\top z>l\}}$.} Then
\begin{equation}
 \left|\delta\E\sum_i\frac{\sigma_i\Psi(K(S),u_i)}{1+\delta\sigma_i\mu(u_i,l_i)}\right|
 =|{\msrevisioncolor \mathcal I_\Psi(H)}|\le C\delta p_q,
 \label{O:eq:poissonthree}
\end{equation}
{\msrevisioncolor where the real functional of the test $\Psi$ and insertion rule $H$ is given by}
\begin{equation}
 {\msrevisioncolor \mathcal I_\Psi(H)}=\frac1{2\delta}\E\int \{F(S+H)-F(S+1-H)\}\dd\nu .
 \label{O:eq:ptadd}
\end{equation}
\end{theorem}
Poisson insertion cancels the intensity factor and gives the equality since $F(S-H)=F(S+1-H)$. Constant insertions have no effect, so the intercept integral extends to $\mathbb R$. We prove the bound below.

To see why the first term that can survive integration involves three parts, fix the score and a finite partition independent of $(u,l)$. {Only the parts $D_1,\ldots,D_m$ meeting the open region within one level of the maximum matter. Define $G:\{0,1\}^m\to[-1,1]$ by $G(v)=F(S+\sum_{i=1}^m v_i\one_{D_i})$.} For independent uniform bits, orthogonality of the products of $\epsilon_i=2v_i-1$ gives
\[
 G(v)-G(1-v)=2\sum_{|I|\ {\rm odd}}\epsilon_I\E_v[G(v)\epsilon_I],
 \qquad \epsilon_I=\prod_{i\in I}\epsilon_i .
\]
For $v_i=H(x_i)$ at fixed representatives, $\int_{-T}^T\epsilon_i\dd l=2u^\top x_i$ when $T>\max_i|x_i|$. Each fixed bit vector specifies a fixed modified set, so linear terms integrate to zero by \eqref{O:eq:vectortrial}. Thus $m\le2$ gives zero. For $m\le4$ only triples $I=\{i,j,k\}$ remain, with coefficient $\tfrac14\E_{v_{I^c}}[\Delta_i\Delta_j\Delta_kG]$, {where $\Delta_i G:\{0,1\}^{m-1}\to\R$ subtracts the value at bit $i$ equal to zero from that at one}. Each designated part must be within one level of the maximum. For $m\ge5$ the error of cubic truncation is at most $C(1+m)^3\|G\|_\infty$, charged only over intercepts where a bit changes in the parent--child comparison.

\subsection{Counting and shifts by one level}
Before averaging over the grid phase, we specify the $h$-boxes containing points within a fixed number of levels, say $30$, of the maximum. Round distances dyadically, flooring at $h$. In \eqref{N:eq:boxcost101} a further point at distance $\gtrsim t$ costs $\sum_{r\gtrsim t}p_r\lesssim p_t$, allowing \eqref{eq:S9} weights and fixed powers of the high-box count.

{Set $E_1=\Omega$. For $k=2,3$ such points, let $d_1\ge r\ge0$ denote the largest and smallest pair distances and let $E_k$ require} every pair to occupy different boxes of a uniformly phased $\ell$-grid or have distance $\ge c\ell$. {For $k=3$ and $h\le u\le\ell$ let $B_u$} mean $r\le Cu$ or a point within $Cu$ of a boundary. Then
\begin{equation}
 \PP_{\rm grid}(E_2)\lesssim1\wedge(r/\ell),\qquad
 \PP_{\rm grid}(E_3\cap B_u)\lesssim (1\wedge(d_1/\ell))\,\min(r,u)/\ell .
 \label{O:eq:phase101}
\end{equation}
Indeed one axis requires width $O(\min(r,u))$ for the closest pair or the designated boundary, and if $d_1\ll\ell$ a second needs width $O(d_1)$. Fixing $h$-boxes first adds only $O(h)$ to widths. Count the farthest pair first. Since $\sum_t p_t\min(t,u)/\ell\lesssim\sqrt{hu}/\ell$, the costs are $Cp_\ell^2\sqrt{u/\ell}$ for $E_3\cap B_u$ and $Cp_\ell^{k-1}$ for $E_k$ ($u=\ell$). For new points $\gtrsim\ell$ from a given sequence multiply by $Cp_\ell$ for the first. The later nearest distances are $\gtrsim d_1\wedge\ell,r\wedge\ell$, so the same sums apply.

To raise the score near one point by a single level, use one pair of bands from \hyperref[N:sub:layergeom]{the layer construction} at $x$ with projection gaps $\gtrsim |x-z|$ for finitely many $z$ at distance $\ge u$. At offset and width a small fixed multiple of $u$, this raises $B(x,cu)$ by one, misses each $B(z,cu)$ for small $c$, and changes other scores by at most two. Reverse signs to lower, or use two mutually avoiding pairs. Specify by cells of side $c'u$, $c'\ll c$, with separate colors and normalized band intensities. {The nonnegative density ratio $W$ of the shifted law to the original law obeys} \eqref{N:eq:band101} in parent bands of width $Cu$ fixed by the representatives' $h$-boxes.

We use this shift to transfer one difference $\Delta_i$ by a change of measure. First split the test so that each nonzero evaluation requires a maximizer in part $i$. Put $G_0=\Delta_j\Delta_kG$, so $j,k$ must also be high. Choose original maximizing representatives by dense enumeration in each open part. {Let $N,N'$ be the original and shifted configurations, with scores $S=S_N$ and $S'=S_{N'}$. The ideal score is $S^i=S_N+\one_{D_i}$. Both $M$ (the fine-box indicator times its coefficient) and the weight $w$ are real measurable functions of the configuration. With $B(N)=M(N)G_0(S_N)$, the identity $\E[w(N')B(N')]=\E[W\,w(N)B(N)]$ gives}
\begin{equation}
 \begin{aligned}
 &\E[{w(N)}{M(N)}\{G_0(S^i)-G_0(S)\}]\\
 &=\E[{w(N)}\{{M(N)}G_0(S^i)-{B(N')}\}]\\
 &\quad+\E[(W-1){w(N)}{B(N)}]+\E[({w(N)}-{w(N')}){B(N')}] .
 \end{aligned}                                               \label{O:eq:pas}
\end{equation}
Initially $w=1$. The first term vanishes for correct shifts of high points preserving specifications. Allow fixed extra levels in reverse. For the density term first sum over specifications on one output configuration, recomputing representatives there. Each designated part needs a high point, costing fixed powers of the high-box count. Only then maximize coefficients and deviations over parent-band cuts, gaining $Cp_u$ by \eqref{N:eq:band101}.

\subsection{Bound for one region}
First omit the diameter restriction. Evaluate $H$ at box centers on nested dyadic meshes with uniform phase, ending at one center at domain scale. The initial mesh $h$ costs $O(h/\delta)$ by width $O(h)$ per high box and \eqref{eq:S9}. With child mesh $\ell$, each triple costs width $O(\ell)$ since centers move $O(\ell)$, and the remainder changes only if a high box changes decision.

Three high child boxes cost $Cp_\ell^2\sqrt{u/\ell}$ on $B_u$. Otherwise their representatives have $c'u$-neighborhoods in distinct boxes. Any additional high point outside those neighborhoods costs $Cp_\ell^2 p_u$ by counting it last. This includes four or more boxes. Split by the child box $i$ of the modified maximizing representative. Outside these exceptions $i$ belongs to the triple. Transfer $\Delta_i$ by \eqref{O:eq:pas}, specifying fine boxes of the three original representatives. The shift is then correct and preserves the specifications. Count exceptions on both nonzero sides and use $Cp_u$ for the density difference. For $\ell\asymp h$ only the three-box count is needed. In all cases the scale bound is
\begin{equation}
 \frac{C\ell}{\delta}p_\ell^2\{\sqrt{u/\ell}+p_u\}
 =C\delta\{\sqrt{u/\ell}+\sqrt{h/u}\}
 =2C\delta(h/\ell)^{1/4},\qquad u=\sqrt{h\ell}.                \label{O:eq:ptscale}
\end{equation}
Summation over dyadic scales proves the unrestricted case.

\subsection{Decomposition with two separated maximizers}
For $q=O(h)$ the preceding bound suffices. Otherwise select the first pair $A_0,B_0$ of $\epsilon_0q$-boxes at separation in $[q/2,3q]$ whose interiors meet the maximizing set. Recompute from its closure after each change. Each meets a high $h$-box with boundedly many such choices, so sum by \eqref{eq:S9}.

For $\epsilon_0\ll c_0\ll1$ take balls at the two centers with independent radii uniform on $[c_0q,2c_0q]$, intersect with $D$ to form $A,B$ and call the remainder $C$, excluding boundaries. For original maximizing representatives $x_A,x_B,x_C$ in $A_0,B_0,C$ put $a=H(x_A),b=H(x_B),c=H(x_C)$, omitting the last variable for empty $C$. {For each region $P\in\{A,B,C\}$, let $H_P:P\to\{0,1\}$ be the restriction of $H$. Let $G(H_A,H_B,H_C)$ be the real test $F$ after adding each increment on its region, identifying bits with constant functions. Define the residual functional $E=E(H)$ by}
\begin{align}
 G(H_A,H_B,H_C)={}&G(H_A,b,b)+G(a,H_B,a)+G(a,a,H_C)\notag\\
 &+G(a,b,c)-G(a,b,b)-G(a,b,a)-G(a,a,c)+E .                  \label{O:eq:ptgroups}
\end{align}
Subtract the counterparts with $1-H$ before integration. Two-bit terms vanish, and the two required small-box points cost $Cp_q$.

Given the two endpoints, a high point in $C$ costs $Cp_q$. For a further high point in $A$ at distance $r$ from $x_A$, the total cost $Cp_q^2p_r$ is immediate for $r\ll q$. For $r\asymp q$ and distance $t\ll q$ to the point in $C$, the random spherical boundary separates them with probability $\lesssim(t+h)/q$ and $\sum_{h\le t\lesssim q}p_tt/q\lesssim p_q$. Two distinct high child boxes in $A$ thus cost $Cp_q^2p_\ell$ including the point in $C$, by choosing a child other than that of $x_A$ and summing with factor $C\min(1,r/\ell)$. Average radius and phase independently for fixed high $h$-boxes. The same holds for $B$.

For the functional $E$, the same count controls $E(H)$ with $b_0=q$ and $E(H)-E(H^0)$ with $h\le b_0\le q$. Here $H^0$ evaluates $H$ at the centers of a grid of mesh $b_0$ with uniform rotation and phase. In the latter allow bounded grid-dependent weights on the modified set independent of the inserted normal and intercept. Changing a decision at a high point costs width $Cb_0$, absorbing powers of the high-box count by \eqref{eq:S9}.

With a high point in $C$, either a point in $A$ or $B$ separates from its representative, or $a\ne b$ and separation occurs in $C$. For separation at distance $r$ the count is $Cp_q^2p_r$ by the spherical boundary estimate in the first case. In the second, both points in $C$ are at distance $\gtrsim q$ from the two boxes, and for $r\gg q$ count the distant point first. Actual width is $O(r\wedge b_0)$, as is grid width times phase probability $Cb_0\min(1,r/b_0)$. Hence the cost is $\lesssim\delta^{-1}p_q^2\sum_r p_r(r\wedge b_0)\lesssim\delta p_q\sqrt{b_0/q}$.

Without a high point in $C$, both $A,B$ require separation from their representatives at distances $r\le t\lesssim q$, costing $Cp_qp_rp_t$. Actual width integrated over normals is $O((r\wedge b_0)t/q)$ since representative projections must differ by $O(t)$. For the grid multiply $Cb_0(t+b_0)/q$ by the probability of separating both pairs. For $t\ge b_0$ use $C(1\wedge(r/b_0))$. For $t<b_0$, fix all four $h$-boxes. Distinct axes cost $Crt/b_0^2$. On the same axis the projected representative difference must lie within $Ct$ of $b_0\Z$. Dividing by length $\asymp q$ gives intervals of total length $O(t/b_0)$, of mass $O(\sqrt{t/b_0})$ under density $C_d(1-x^2)^{(d-3)/2}$. Multiply by $Cr/b_0$ for the shorter pair's phase. Thus the total is bounded by
\[
 \frac{Cp_q}{\delta q}\sum_{t\lesssim q}p_t(t+\sqrt{t b_0})\sum_{r\le t}p_r(r\wedge b_0)
 \lesssim\frac{\delta p_q}{q}\sum_{t\lesssim q}\sqrt{t b_0}
 \lesssim\delta p_q\sqrt{b_0/q}
\]
since the inner sum is $O(\delta\sqrt{t\wedge b_0})$.

When the inserted function is constant on each of $A,B,C$, only the triple difference of $G(a,b,c)$ survives integration. Its integrated coefficient is at most $Cq$. Indeed, setting $a=b$ leaves only two bits, with change over width at most $Cq$. Retain $\Delta_B\Delta_C$ and transfer $\Delta_A$ by \eqref{O:eq:pas}.
Specify three points in the two small boxes and $C$. The first two are distance $\asymp q$ apart and the point in $C$ is at least $cq$ from both. Specify representatives by fine boxes and use bands of width a fixed multiple of $q$. Multiply the three-point bound $Cp_q^2$ by the density ratio factor $Cp_q$. A failed shift requires a high point in the same region at distance at least a fixed multiple of $q$ from its representative.
For $A,B$ use the spherical boundary count and for $C$ use the distance to the small boxes. Each contribution is at most $Cp_q^3$. Including changes of representative gives $Cq p_q^3/\delta=C\delta p_q$.

\subsection{Moving the inserted hyperplane within one ball}
For $G(H_A,b,b)$ refine only $A$, treating $B,C$ as one bit. At mesh $\asymp q$ collapse $A$ to one point, giving zero by two-bit cancellation. The finest scale costs $C\delta p_q$ including the two small boxes, and each cubic coefficient difference costs width $C\ell$.

For a triple in $A$, apply \eqref{O:eq:ptscale} and count a high point in $B_0$ afterwards for $Cp_q$, then any extra $A_0$ point. Transfer the child bit of the output maximizing representative in $A_0$, avoiding the $B_0$ representative. If this bit is outside the triple, four boxes in $A$ are high, as for the remainder with five or more variables. A high point in $B$ outside the protected $c'u$-neighborhood costs another $Cp_u$, while one in $C$ gives total count $Cp_q^2p_\ell$ by the spherical boundary estimate.

For two bits in $A$, raising the exterior bit is equivalent to lowering $A$ by one. The required maximum in $B_0$ allows this transfer by \eqref{O:eq:pas}. Since the centers are $\ge q/2$ apart and $c_0$ small, bands of width $\asymp q$ lower all of $A$, preserving $B$ and the representative for $b$. Both the density difference on two child boxes and $B_0$, and a possible shift error at a high point in $C$, cost $Cp_q^2p_\ell$. The only additional scale cost beyond $Cp_q$ times \eqref{O:eq:ptscale} is therefore $C\ell p_q^2p_\ell/\delta=C\delta p_q\sqrt{\ell/q}$, summable for $\ell\lesssim q$. Interchange the sides for $G(a,H_B,a)$.

\subsection{The term retaining all exterior candidates}
For $G(a,a,H_C)$ apply \eqref{O:eq:ptscale} with $A\cup B$ evaluated at $x_A$ and $C$ at true positions. The original scores remain unchanged. Both $x_A,x_B$ must be high, giving cost $C\delta p_q$ at the finest mesh. Count them first, then two representatives of $C$ outside the child box $i$ of $x_A$, farther from $x_A$ first. Distances to $x_A,x_B$ are comparable and $\gtrsim q$, so the next nearest distances are comparable to the extreme triple distances. As in \eqref{O:eq:phase101}, close pairs, boundaries and extra high points of $C$ outside the three $c'u$-neighborhoods cost $Cp_qp_\ell^2(\sqrt{u/\ell}+p_u)$, covering also triples missing $i$.

Transfer bit $i$ by \eqref{O:eq:pas}, specifying its indicator and fine boxes in $M$ and recovering $x_A$ from the small-box maximum. For $u\le C_*q$ two pairs raise $x_A,x_B$, avoiding the other representatives, with neighborhoods of radius $\le c_0 q/10$ excluding $C$. For larger $u$ one pair at $x_A$ covers both balls by large $C_*$, with wrong assignments in $C$ covered by the boundary exception. An incorrectly shifted high point in $A,B$ is $\gtrsim u$ from both endpoints. If also separated from the other representatives it costs $Cp_u$ more. Otherwise, only in the two-pair case, a representative of $C$ is within $O(u)$ of a spherical boundary, costing $Cp_qp_\ell^2\min(1,u/q)$ by averaging the radius at fixed $h$-boxes. Thus the scale bound is $C\delta p_q\{(h/\ell)^{1/4}+\one_{\{u\le C_*q\}}\min(1,u/q)\}$. Sum over geometric $u=\sqrt{h\ell}$ and use \eqref{O:eq:ptgroups} and \eqref{O:eq:ptadd} to prove Theorem~\ref{O:th:poissonthree}.\Fin
\section{Two transfers of differences for three or more separated candidates}\label{O:sec:highcoarse}
To retain exponential weights at fixed $q$, allow the tests of Theorem~\ref{O:th:poissonthree} to depend on $n$, imposing pointwise bounds at every scale. In \eqref{O:eq:globalangle} fix phase and box specification. Represent almost-everywhere odd angular functions by the odd part of the limsup of spherical averages at radii $1/j$. Spherical differentiation preserves the first moment, bounds and pairwise difference bounds. Countably many specifications and absolute continuity of observed normals give agreement almost surely. Integrate phase or location last.

\subsection{The contribution at a fixed mesh size}
On a cubic grid of side $\ell_0=\varepsilon_0q\ge h$ with uniform rotation and phase {let $\Lambda_0$ be the set of box centers. For fixed rotation and phase, $[\cdot]:\R^d\to\Lambda_0$ maps each point to its box center and $H^0:D\to\{0,1\}$ is given by $H^0(x)=\one_{\{u^\top[x]>l\}}$.} Use open parts excluding boundaries. Here $\varepsilon_0$ is sufficiently small and may depend on $h$. Weight the modified test {by $b:\mathcal K_d\to[0,2]$, where $b(K)$ is the indicator} that both endpoints of a measurably chosen diameter pair lie at least $c_d\ell_0$ from boundaries divided by its phase probability. Then $\E_{\rm grid}b(K)=1$ and $b\le2$ since each endpoint fails with probability $\le2dc_d$. {\msrevisioncolor Write $\mathcal I_b(H^0)=\mathcal I_{b\Psi}(H^0)$ with $(b\Psi)(K,u)=b(K)\Psi(K,u)$.} {Let $T_\ell$ be the combined contribution of the first three terms of \eqref{O:eq:ptgroups} to the averaged change from mesh $2\ell$ to $\ell$ under successive halvings of $\ell_0$. Include at the finest mesh $\ell\in[h,2h)$ the final change to the actual hyperplane. Set $\mathcal R_{M,\varepsilon_0}={\msrevisioncolor \mathcal I_\Psi(H)}-\E_{\rm grid}\mathcal I_b(H^0)-\sum_{h\le\ell\le Mh}T_\ell\in\R$, summing only over these refinements.}
\begin{proposition}[Coarse grid and finer scales]\label{O:pr:coarsedouble}
For a Poisson sample in the uniform spherical model under the counting hypotheses of Appendix~\ref{ax:a:R05}, with search radius $P\ge1$, the following bounds hold uniformly in $M\ge2$, $q$ and $\varepsilon_0$ under the conditions above.
\begin{align}
 \sup_{\Psi}|\E_{\rm grid}\mathcal I_b(H^0)|
 &\le (CP/\delta)p_qp_{\ell_0}^3
 =CP h^{3/2}/(\sqrt q\,\ell_0^{3/2}), \label{O:eq:coarse101}\\
 |\mathcal R_{M,\varepsilon_0}|&\le C\delta p_q(M^{-1/4}+\sqrt{\varepsilon_0}).
 \label{O:eq:micromass}
\end{align}
\end{proposition}
\begin{proof}
We first bound the contribution of the coarse grid, writing $\ell=\ell_0$. After canceling the linear terms over a symmetric intercept interval of length $O(P)$ covering every center projection, fix the normal and intercept. Split by the endpoint boxes $I,J$ after modification. By $b$ and approximation from open maximizing cells their interiors already contain high points separated by $\asymp q$. For $k\le3$ additional high points at distance $\ge c\ell$ from both endpoints satisfying $E_k$ of \eqref{O:eq:phase101}, the resulting count is
\begin{equation}
 C p_q p_\ell^k .                                             \label{O:eq:anchored101}
\end{equation}
Thus five or more boxes cost $Cp_qp_\ell^3$, including when the triple misses both endpoints. Average the cubic coefficient with one common bit on the remaining boxes, without a cutoff on the number of boxes. This changes only configurations with at least five high boxes, and \eqref{N:eq:boxcost101} absorbs fixed powers of their count.

{\msrevisioncolor For an integer-valued increment $g$ on the search region set $(T_gF)(S)=F(S+g)$ for score functionals $F$. For a subregion $D$ write $T_D=T_{\one_D}$, $T_{-D}=T_{-\one_D}$ and $\Delta_D=T_D-\mathrm{Id}$.} Specify endpoint locations by splitting the test over small cells. For disjoint small cells $D_i$ split other differences using
\begin{equation}
 \Delta_{\cup_iD_i}=\sum_i\left(\prod_{j<i}T_{D_j}\right)\Delta_{D_i}.
                                                               \label{O:eq:splitcell}
\end{equation}
Take cell side length a sufficiently small fixed multiple of $\ell$, absorbing the bits associated with each cell into bounded fixed offsets. Each designated cell on a nonzero side requires a high point, with a bounded number of choices per box of side $h$.

For the last transfer, retain $\Delta_J$ and $k=1,2$ differences outside $J$ at distance at least $c\ell$ from both endpoint cells, requiring $E_2$ when $k=2$. {\msrevisioncolor For $k=1$ alone include $W^{(1)}-1$, where $W^{(1)}:\Omega\to[0,\infty)$ is the density ratio for the preceding shift of width $\asymp\ell$ in the first color. Use a separate color for the last transfer.} Shift by a pair raising the designated endpoint in $J$ and avoiding all other designated cells. Only separation from this endpoint is required, allowing width $\asymp\ell$.

The last term of \eqref{O:eq:pas} vanishes by coloring. A shift error needs a high point $y$ at distance $\ge c'\ell$ from both endpoints. Outside $J$ it must also be this far from all designated cells, while inside $J$ it lies in a different box from the $k$ additional points. Thus $E_{k+1}$ holds on either side with fixed enlargement of the level allowance. By \eqref{N:eq:band101} and \eqref{O:eq:anchored101} the shift error and density difference together cost
$Cp_\ell^{2-k}(p_qp_\ell^{k+1}+p_\ell p_qp_\ell^k)\lesssim p_qp_\ell^3$.

The number of endpoints in the three boxes determines how we apply this bound. If just one endpoint occurs, denote its box by $J$ and take $k=2$. If both endpoints occur, split the third-box difference by \eqref{O:eq:splitcell}, retaining the difference on $C'$. In the first color let $P_1$ be the increment from a pair adding one near the endpoint in $I$ and zero near $C'$ and throughout $J$.
We can ensure a projection gap of at least $cq$ from the endpoint in $J$, so for small $\ell/q$ we can avoid all of $J$. Let $T_{P_1}$ add this increment. Writing $G$ for the test including the fixed offsets gives
\begin{align}
 \E\Delta_I\Delta_J\Delta_{C'}G
 &=\E ({\msrevisioncolor W^{(1)}}-1)\Delta_J\Delta_{C'}G\notag\\
 &\quad+\E\Delta_J\Delta_{C'}(T_I-T_{P_1})G .                 \label{O:eq:coarseshift}
\end{align}
The first term has $k=1$. For the second, fix the auxiliary hyperplanes and partition the nonzero part of $\one_I-P_1$ by grid box and value. Expanding one level at a time with \eqref{O:eq:splitcell} and {\msrevisioncolor $T_{-D}-\mathrm{Id}=-T_{-D}\Delta_D$} leaves $\Delta_J\Delta_{C'}\Delta_D$. The region $D$ is disjoint from $J$, far from both endpoints and outside the fixed neighborhood of $C'$ even when in the same box. Thus $k=2$ applies.
The first auxiliary pair is sampled independently of the configuration for each fixed specification. Combine parts of equal value within each box and take the cells for the second transfer sufficiently small relative to the neighborhoods protected by the first bands. We can now apply \eqref{O:eq:anchored101} to every term. Multiplication by $O(P/\delta)$ gives \eqref{O:eq:coarse101}.

To estimate the contribution of finer meshes, retain $b$ on both sides of \eqref{O:eq:ptgroups}, using common $A_0,B_0$ distinct from $I,J$ and independent ball radii. This weight depends only on the modified set and grid. Keep one rotation and phase while halving the mesh to $[h,2h)$, so each marginal phase is uniform.

In each single-region refinement move the other evaluation points to the same grid centers. A triple in $A$ has sign product independent of the exterior bit. With two boxes in $A$ and the exterior bit, shifting $B_0$ uniformly preserves the evaluation point. The same holds for $B$. In $C$ include $A\cup B$ in the bit of the child containing $x_A$ and its indicator in $M$ of \eqref{O:eq:pas}. Thus the preceding section with $u=\sqrt{h\ell}\le\ell\le\ell_0$ gives per scale
\begin{equation}
 C\delta p_q\{(h/\ell)^{1/4}+\sqrt{\ell/q}\}.                 \label{O:eq:eachfine}
\end{equation}
Two-bit terms integrate to zero. For $G(a,b,c)$ the change costs width $C\ell_0$ times $Cp_q^3/\delta$ after transfer. For $E(H)-E(H^0)$ use $b_0=\ell_0$ in the common estimate above. Dividing by $\delta p_q$ gives $O(\ell_0/q+\sqrt{\ell_0/q})$ for these terms. Summing \eqref{O:eq:eachfine} over $Mh<\ell\le\ell_0$ thus gives \eqref{O:eq:micromass}.
\end{proof}

\section{Exponential tests and a uniform lower bound over selection rules}\label{O:sec:highresult}
\begin{theorem}[Exponential test differences at two endpoints]\label{O:th:Zhigh}
For the signed expectation in \eqref{N:eq:Z} and $R\ge2$ the following bound holds.
\begin{equation}
 \limsup_{n\to\infty}h^{-1}\sup_{|\beta|\le1}|Z_n(\beta)|
 \le C R^2\,D_R.                                            \label{O:eq:ZR}
\end{equation}
\end{theorem}
\begin{proof}
Split \eqref{O:eq:globalangle} by $\diam K'\in[q,2q)$ and $\max_{K'}|x|$ {where $K'$ is $K(S+H)$ or $K(S+1-H)$ in the respective terms of \eqref{O:eq:ptadd}.} Use $q\in2^{\Z}$ independent of $h$, with $q\gtrsim h$ on $E_n$. Put $m_R(q)=1\wedge R^2q$. {Let $E_q=\{K'\in\mathcal K_d:q\le\diam K'<2q,\ \max_{x\in K'}|x|\le C_0R\}$. Define $I_h:2^{\Z}\to[0,\infty)$ by $I_h(q)=h^{-1}\sup_{|\beta|\le1}|\mathcal I_{\Phi_{F_R,\beta}\one_{E_q}}(H)|$, with the subscript specifying the test in \eqref{O:eq:ptadd}.} By \eqref{O:eq:globalbound} and Theorem~\ref{O:th:poissonthree} applied to \eqref{O:eq:vectortrial},
\[
 I_h(q)\le C_R q^{-1/2}m_R(q),\qquad \sum_q q^{-1/2}m_R(q)\lesssim R
\]
by splitting at $R^{-2}$. On $B\le\max_{K'}|x|<2B$ append a high point at distance at least $B-O(h)$ on the output side after transferring differences to the density. Summing nearest distances by \ref{ax:a:R13} and \eqref{eq:S9}, the exterior contribution divided by $h$ is at most $CR\sum_{B\ge C_0R}(2+B)e^{H_*R^3-cB^3}\lesssim e^{-c'R^3}$ for large $C_0$.

Fix $q,R$ and set $\ell_0=qh^{1/4}$. By \eqref{O:eq:coarse101} and \eqref{O:eq:micromass} the coarse term and $\ell>Mh$ cost $C_{q,R}\{(1+P)h^{1/8}+M^{-1/4}\}$ after division by $h$, where $P\le CL^C$. For $\ell\le Mh$ take absolute values only after \eqref{O:eq:pas}. Count the endpoints first, at separation in $[q/8,8q]$, then boxes at nearest distances $d_i=2^{j_i}h$. Width $C\ell$ and \eqref{eq:S9} give the summable bound
\[
 C_R\frac{\ell}{h\delta}\,p_q\prod_{i\ge3}p_{d_i}
 \le C_{M,q,R}\prod_{i\ge3}2^{-j_i/2}.
\]
For fixed $\mathbf j$ every box lies within $O_{\mathbf j}(h)$ of an endpoint, excluding a high point in the exterior $C$ if counted last. Two boxes in $A$ and one in $B$ cost $C_R q^{-1/2}\sqrt{\ell/q}=o(1)$ by \eqref{O:eq:eachfine}, so bands of width $cq$ need no further estimate.

For the remaining terms, $K'$ lies in {$\mathcal U_k$, the closure of the union of open cells whose original scores are within $k$ levels of the maximum for a fixed integer $k\ge0$}. By \eqref{O:eq:endpoint102}, \eqref{O:eq:highmean} and \eqref{O:eq:globalbound}, $|\Phi(K',u)|\le CRm_R(q)\sup_{\mathcal U_k} F_R$ independently of the inserted normal. For a triple in $A$, count one point there and one in $B_0$, then the farthest from the first point among the other two, then the last. Their nearest distances retain the largest and smallest pair distances of the triple up to constants. On the output side extract $p_u$ from $|W-1|$ before weighting the remaining fixed-color affine deviations. Since $u/h=\sqrt{\ell/h}\le\sqrt M$, round parent widths up to dyadic multiples of $h$ and pass to subsequences with constant rounded ratios. Apply Lemma~\ref{M:lem:weighted} for each fixed sequence, absorbing powers of the box count $N_k$ for projected widths on a grid independent of both phases. Enlarge $C_0$ by a fixed factor for auxiliary balls and rounding, using one $C_2$ throughout. The same argument applies with $A,B$ interchanged. At the finest scale only the endpoints and $N_k$ are needed.

Thus in the limsup we replace only $p_q$ by $\delta\mathcal B_R(q)$ in \eqref{O:eq:ptscale}. Summing distances by the majorant above gives per scale
\[
 \frac{CRm_R(q)}h\,\delta\mathcal B_R(q)
 \frac{\ell}{\delta}p_\ell^2\left(\sqrt{u/\ell}+p_u\right)
 \lesssim Rm_R(q)\mathcal B_R(q)(h/\ell)^{1/4}.
\]
Sum from the first geometric width in $[h,2h]$ and send $M\to\infty$. The majorant in $q$ and \eqref{M:eq:weightedpair} give $\limsup_{h\downarrow0}\sum_q I_h(q)\le CR\sum_q m_R(q)\mathcal B_R(q)\le C'R^2D_R$. Include the exterior term to get \eqref{O:eq:ZR}.
\end{proof}

Since $R^2=o(R^5)$, this suffices for the lower bound in Section~\ref{be:uniform}.

\section{Uniform bounds for even tests}\label{O:sec:highuniform}
For $\bar\mu_n^Q=\{\Law(Y_n^Q)+\Law(-Y_n^Q)\}/2$, $\mu_n=\Law(U_n)$ and $\mu_*=\Law(U_*)$, symmetry permits even tests throughout, preserving radial envelopes and giving $\int f\dd\bar\mu_n^Q=\E f(Y_n^Q)$.

\begin{theorem}[Uniform bounds for the symmetrized vector and the radius]\label{O:th:uniformup}
For some $c>0$ and every fixed $j\ge0$, the following bounds hold over $Q\in\mathcal Q_{\rm tr}$.
\begin{align}
 \sup_Q\int_{\R^d} e^{c|x|^3}\dd|\bar\mu_n^Q-\mu_n|(x)&\le Ch,   \label{O:eq:tail103}\\
 \sup_Q\{W_1(\bar\mu_n^Q,\mu_*)+\|\bar\mu_n^Q-\mu_*\|_{(j)}\}&\le C_jh. \label{O:eq:utv}
\end{align}
Both bounds hold for the laws of the radii under the original rules. If $Q$ is reflection equivariant, $\bar\mu_n^Q=\Law(Y_n^Q)$.
\end{theorem}

Poisson insertion in \eqref{O:eq:globalangle} and scaling give, for some $\xi_1>0$ and uniformly over $|\beta|\le1$ and even Lipschitz $f$,
\begin{equation}
 |Z_n(\beta;f)-\mathcal I_{\Phi_f}(H)|\le Ch^{1+\xi_1}\Lip(f).
 \label{O:eq:liprem}
\end{equation}

\subsection{Averaging over location for bounded tests}
Use the unmarked version of \eqref{eq:G25}, with {a smooth probability density $\psi:\R^d\to[0,\infty)$ supported in the unit ball}, $8\le P\le CP_n$, $P_n$ a large multiple of $L^2$. {\msrevisioncolor For a fixed configuration $N$ let $v\mapsto p_v(N)>0$ be the likelihood ratio relative to location zero on $|v|<3$, where $\delta(|l_i|+3)<1$ for large $n$. Define the smooth weight $A_N:\R^d\to\R$ for $B(v,P)$ by zero extension of}
\[
 A_N(v)=a_v=\psi(v)p_v,\qquad
 p_v=\prod_{i\in N}\frac{1-\delta\sigma_i(l_i+u_i^\top v)}{1-\delta\sigma_i l_i}.
\]
The bounded fixed-size ratio may be included since sign summation removes $v$. {\msrevisioncolor Write $\omega_u=1\wedge\sqrt{h/u}$ for $u>0$. For a shape event $A$ put $m_A=1$, $\omega_l$ or $\omega_l\omega_s$} according as neither class, diameter $l$ alone or also covering radius $s$ is specified. By \eqref{eq:G24}--\eqref{eq:G25}, grouping the meshes differing by four and using ${\msrevisioncolor \sum_s\omega_s}\lesssim1$,
\begin{equation}
 \E_0\left[\one_A\sum_{|\alpha|=j}\|\partial^\alpha A_N\|_1\right]
 \le C_j(1+P)^{C_j}m_A . \label{O:eq:weight-layer}
\end{equation}
\phantomsection\label{O:sub:radius102}{On the larger band use a single configuration $N$ in coordinates relative to $v$. For $s\in\{P,2P\}$ let $K^s=K_s(N)\subset\overline B(0,s)$ be the closure of the union of the open cells maximizing the score in $B(0,s)$, as in \eqref{eq:G25}. The corresponding sets in the original coordinates are $v+K^s$. On $K^P\ne K^{2P}$ the bound gains a factor $Ce^{-cP^3}$.}

{Let $f:\R^d\to[-1,1]$ be measurable and even, and let $\rho:\R^d\to[0,\infty)$ be a smooth radial probability density supported in the unit ball. For integer $k\ge2$, $0<b\le1$ and $w=bu/k$, define $f_b:\R^d\to\R$ by} $f_b(x)=\int\rho(u)\sum_{j=1}^k(-1)^{j-1}\binom{k}{j}f(x-jw)\dd u$. This preserves evenness and $\|f_b\|_\infty+b\Lip(f_b)\le C_k$ by differentiating the kernels. Integrating $(f-f_b)(x+v)$ against $a_v$ moves the $k$th difference to $a_v$, with step $w$, at cost $C_k b^k\sum_{|\alpha|=k}\|\partial^\alpha A_N\|_1$ by iterated integration along segments. In \eqref{eq:corelift99} the relative signed measure (variation $\le2$) and $E$ are fixed in $v$. Telescope from $P_0\in[8,16)$ by doubling to $P_n$, cancelling equal sets. Apply \eqref{O:eq:weight-layer} on both sides of each change and sum the annular gains. Restoring the domain by \eqref{eq:P4} gives, {for any partition $\mathcal P_E$ of $E$ into the classes above and $W_E=\sum_{A\in\mathcal P_E}m_A$},
\begin{equation}
 \mathcal D_n(f;E)\le\mathcal D_n(f_b;E)+C_k W_E b^k+O_M(h^M).
 \label{O:eq:transfer99}
\end{equation}

\subsection{Averaging the single-observation insertion formula over location}
For $|f(x)|\le\one_{\{|x|\ge B\}}$ we show
\begin{equation}
 \sup_{|\beta|\le1}|\mathcal I_{\Phi_f}(H)|\le Ch e^{-cB^3}+O_M(h^M).
 \label{O:eq:boundedint}
\end{equation}
{For a test $\Psi$ in Theorem~\ref{O:th:poissonthree} of modified diameter class $q$,} take nested balls $D,D'$ of radii $8\le P\le CP_n$, $2P\le P'\le4P$, centers and $v$ within two units of zero, $-v\in D$, and one band of length $O(P)$ covering $D'$.
{On the common band let $N$ be the signed Poisson configuration with law at location $v$ (density $p_v$ relative to location zero). Write $S_N$ for its integer score and $K_D(S)$ for the closure of the open maximizing region of $S$ in $D$. For an integrable real weight $w$ on configurations, define the weighted form of \eqref{O:eq:ptadd} by
\[
 \mathcal I^D(\Psi;w)=\frac{1}{2\delta}\E_v\!\left[w(N)\int
 \{\Psi(K_D(S_N+H),u)-\Psi(K_D(S_N+1-H),u)\}\dd\nu(u,l)\right].
\]
Here $H(z)=\oneb{u^\top z>l}$. Evaluate $w$ on the same configuration $N$ before insertion for both domains. The following bounds hold for $w=1$ and for each $w(N)=\partial_{v_j}\log p_v(N)$, $1\le j\le d$.}
\begin{equation}
 |\mathcal I^D(\Psi;w)|\le C(1+P)^C\delta {\msrevisioncolor \omega_q},\qquad
 |\mathcal I^{D'}(\Psi;w)-\mathcal I^D(\Psi;w)|\le Ce^{-cP^3}\delta {\msrevisioncolor \omega_q} .
 \label{O:eq:weighttail102}
\end{equation}
{\msrevisioncolor For $x\in\R$ set $[x]_0^1=\min(1,\max(0,x))$. For the difference multiply} $w$ by $\chi=[2+\delta\sup_{D'\setminus D}\{S(x)-S(-v)\}]_0^1$, equal to one if modified sets differ as insertion changes gaps by at most one. Otherwise take $\chi=1$ for the first estimate. The log derivative is a centered band sum with $O(\delta)$ jumps, bounded by $C\sqrt P$ times a deviation in \eqref{M:eq:poly}. Thus adding boundedly many planes changes $w\chi$ by $O(\delta)(1+|w|)$ on the output side, sufficient in \eqref{O:eq:pas} since $\delta\lesssim\sqrt P\,{\msrevisioncolor \omega_u}$ for $u\le CP$. Linear cancellation persists since the weight precedes insertion. The counts of Theorem~\ref{O:th:poissonthree} apply, with \ref{ax:a:R13} absorbing polynomial costs in the difference because nonzero weights or changes require an exterior point at distance $\ge P/2$ within $2+O(\delta)$ normalized units below the origin score or higher.

Average over $v$ against $\psi$ on $B(v,P_n)$. By \eqref{O:eq:weighttail102} and \ref{ax:a:R13}, comparison with $B(0,3P_n)$ and smoothing the cutoff in $\sqrt{1+|p|^2}+2|A|$ (one up to $L^2/16$, zero from $L^2/8$) cost $O_M(h^M)$ since changes require distant high boxes. Intercept measure and phase are translation invariant. Fix the modified relative $K$ in $B(0,P)$, phase and endpoints, hence relative midpoint $x$, $A$ and $J(K)$. {Write $C_v=C(v,u)$ for $Y_*(x+v,A;u)$ times the cutoff, with $C:\R^d\times\sph^{d-1}\to\R$. Let $F:\R^d\times[0,1]\to\R$ be given by $F_t=F(v,t)=f(x+v+(1-2t)A)$.} Translating $v$ by $2A$ in the second term and integrating the density derivative gives
\[
 \int a_v C_v(F_0-F_1)\dd v
 =-\int_0^1\!\!\int F_t\,2A^\top\nabla_v(a_v C_v)\dd v\dd t
\]
with zero extension outside the support of $\psi$. This uses no derivative of $f$. Since $\nabla a_v=p_v(\nabla\psi+\psi\nabla\log p_v)$, only the two types of weight above occur. By Proposition~\ref{O:pr:highmean}, $C_v$ and its derivatives have zero first moment in $u$ and bounds $CP,CP^{3/2}$ respectively. Thus $|2A|\le2q+O(h)$ gives tests bounded by $CP^{3/2}q$ with the same cancellation after multiplication by $J(K)$ and averaging over endpoints and phases.

Take \hyperref[O:sub:radius102]{differences between successive search balls}. Both terms may use the larger likelihood derivative, whose conditional mean given the planes meeting the smaller ball is the smaller derivative by independence and centering of the exterior part. The segment stays within $2P+2$ of zero. Thus \eqref{O:eq:weighttail102}, with a larger constant for the first ball, gives \eqref{O:eq:boundedint} by the dyadic bound
\[
 C\sum_{P\gtrsim 1+B}P^{3/2}e^{-cP^3}\sum_{h\lesssim q\le4P}\delta {\msrevisioncolor \omega_q} q
 \lesssim h\sum_{P\gtrsim 1+B}P^2e^{-cP^3}\lesssim h e^{-c'B^3}.
\]

\subsection{Tail comparison and weighted total variation}
\begin{proof}[Proof of Theorem~\ref{O:th:uniformup}]
For even $|f(x)|\le\one_{\{|x|\ge B\}}$, \eqref{O:eq:weight-layer} at order zero gives $\mathcal D_n(f;\text{classes }q,s)\lesssim {\msrevisioncolor \omega_q\omega_s} e^{-cB^3}+O_M(h^M)$ since only $2P+1\ge B$ contributes. On $E_n$ take $\xi_1\le\zeta_*/3$, $b=h^{\xi_1/2}$ and $k\xi_1/2\ge2$. Apply \eqref{O:eq:transfer99}, then \eqref{L:eq:boundedlift}, \eqref{N:eq:Z} and \eqref{O:eq:liprem} to $f_b-f_b(0)$ with $\Lip(f_b)\le C_k/b$. By \eqref{O:eq:boundedint} for $f_b/C_k$ at $(B-1)_+$,
\[
 \mathcal D_n(f;E_n)\le\sup_{|\beta|\le1}|\mathcal I_{\Phi_{f_b}}(H)|
      +C_k(h^{1+\xi_1}/b+b^k+h^2)\lesssim_k h e^{-c'B^3}+h^{1+\xi_1/2}.
\]
On $E_n^c\cap\{t<h^{\kappa_*}\}$ use $Ch^{1+\xi_2}$ from \eqref{L:eq:small}.

For $A_s=\{s\le t(K_n)<2s,\ t(K_n)\ge h^{\kappa_*}\}$ take $M=4$. Summing ${\msrevisioncolor \omega_q\omega_s}$ over $q\gtrsim s$ gives $W_{A_s}\le Ch/s$ and $\mathcal D_n(f;A_s)\le C(h/s)e^{-cB^3}+O(h^3)$, summable for $s>s_0$. For $s\le s_0<1$ combine \eqref{L:eq:distance} and \eqref{O:eq:transfer99} at $b=s^{\eta_0/2}$ with $k\eta_0/2\ge1+\eta_0/2$. Interpolating with weight $\theta=\eta_0/(4+2\eta_0)$ on the tail bound gives
\[
 \mathcal D_n(f;A_s)\lesssim_k h\min\{s^{\eta_0}/b+b^k/s,\ s^{-1}e^{-cB^3}\}+O(h^3)
 \lesssim_k h s^{\eta_0/4}e^{-c\theta B^3}+O(h^3).
\]

We compare $\bar\mu_n^Q$ with $\mu_n$ before passing to the limiting law. {\msrevisioncolor For $T\in\mathcal K_0$ write $Q(T)=Q(T,\cdot)\in\mathcal P(\R^d)$ and $D_T=Q(T,\cdot)-Q^\sigma(T,\cdot)\in\mathcal M(\R^d)$. Applying \eqref{eq:corelift99} to $D_T$, we find that evenness} and dyadic summation with $\xi=\min(1,\xi_1/2,\xi_2)>0$ yield
\[
 |\bar\mu_n^Q-\mu_n|(\{|x|\ge B\})
 \le C\min\{he^{-cB^3}+h^{1+\xi},e^{-cB^3}\}\le C'h e^{-c\xi B^3/(1+\xi)} .
\]
The second input follows from \eqref{eq:P4} at $B/2$ for the closure. Integrating against $3c'r^2e^{c'r^3}\dd r$ with $0<c'<c\xi/(1+\xi)$ and including the mass at $B=0$ proves \eqref{O:eq:tail103}. This controls every polynomial weight and all unit Lipschitz tests vanishing at zero. Apply Theorem~\ref{be:main} to get \eqref{O:eq:utv} and lift tests of the radius by the norm for both bounds.
\end{proof}

\endgroup
\proofpart{V}
\providecommand{\ind}[1]{\mathbf 1_{\{#1\}}}
\providecommand{\wt}{\widetilde}
\providecommand{\diam}{\operatorname{diam}}
\providecommand{\osc}{\operatorname{osc}}
\providecommand{\co}{\operatorname{conv}}
\providecommand{\QQ}{Q^\sigma}
\providecommand{\bE}{\mathcal E}
\providecommand{\bT}{\mathcal T}
\providecommand{\bG}{\mathcal G}
\providecommand{\PPc}{\mathbb P_c}
\providecommand{\Ec}{\mathbb E_c}
\section{Symmetrizing selection rules and approximating the vector law}\label{sec:rules-inversion}
{\msrevisioncolor Let $h=n^{-2/3}$ and $Q\in\mathcal Q_{\rm tr}$. As in Section~\ref{sec:uniform-upper}, set $\nu=\Law(Y_n^Q)$ and $\check\nu=\Law(-Y_n^Q)$. Both kernels averaged to form $\overline Q:\mathcal K_d\times\mathcal B(\R^d)\to[0,1]$ are measurable and supported on $K$,} and $-(K+a)=-K-a$ gives translation equivariance. For $\mathsf d\in\{W_1,d_{\rm TV}\}$ and {\msrevisioncolor $\bar\nu=\Law(Y_n^{\overline Q})=(\nu+\check\nu)/2\in\mathcal P(\R^d)$}, \eqref{O:eq:utv} and duality give
\[
 \mathsf d(\bar\nu,\mu_*)\le Ch,\qquad
 \mathsf d(\nu,\bar\nu)=\tfrac12\omega_{n,\mathsf d}^Q.
\]
The triangle inequality gives the refined upper bound. Reflection invariance and symmetry of $\mu_*$ give the reverse bound $\omega_{n,\mathsf d}^Q\le 2\Delta_{n,\mathsf d}^Q$. The radius map contracts both distances, so \eqref{eq:uniform-test} supplies the remaining lower bound.

\section{Total variation bounds by diameter and the five selection rules}\label{sec:tv-coarse}
Coupling on $K_n$ and \eqref{eq:tielaw4} give $O(\sqrt h)$ in $W_1$. In \eqref{O:eq:weight-layer} fix the relative set $K$, $y\in K$ and $q=\diam K$. {Fix the auxiliary randomness and write the selection from $v+K$ as $v+x(v)$ with $x:\R^d\to K$ measurable. For translation-equivariant rules take a constant draw from $Q(K,\cdot)$. For rule~\msruleref{outer} with kernel $Q_{\rm out}$, take $x(v)$ maximizing $|v+x|^2$ over $x\in K$ with the prescribed tie resolution.} In both cases $(v-w)^\top(x(v)-x(w))\ge0$ by adding the optimality inequalities in the second case. {Thus for $0\le t\le1$ the map $T_t:\R^d\to\R^d$, $T_t(v)=v+y+t(x(v)-y)$, has a $1$-Lipschitz inverse $T_t^{-1}:T_t(\R^d)\to\R^d$} and $(T_t)_\#\dd v\le\dd v$ by Hausdorff measure. For Borel $E$ this gives
\[
 \int\one_E(T_1(v))A_N(v)\dd v-\int_E A_N(z-y)\dd z
 \le q\int_0^1\!\!\int|\nabla A_N(T_t(v)-y)|\dd v\dd t
 \le q\|\nabla A_N\|_1
\]
by comparing $A_N(v)$ with $A_N(T_1(v)-y)$. Apply also to $E^c$ and average with $y\sim Q^\sigma(K,\cdot)$. For dyadic diameter classes $[l,2l)$ starting at $h$ (include $[0,h)$ in the first), use \eqref{O:eq:weight-layer} with $m_A=\sqrt{h/l}$ at order one below $l=1$, zero otherwise. Telescope over doubling balls as in \eqref{O:eq:transfer99}, since equal sets cancel. The annular tails sum and restoring the domain costs $O(h^2)$. Thus by \eqref{eq:sharpTV}
\begin{equation}
 \sup_{Q\in\mathcal Q_{\rm tr}\cup\{Q_{\rm out}\}}d_{\rm TV}(\Law(Y_n^Q),\mu_*)\lesssim h+\sum_{l\in h2^{\Z_{\ge0}}}(1\wedge l)\sqrt{h/l}\lesssim\sqrt h .
 \label{eq:coarse-TV}
\end{equation}
This proves Theorem~\ref{thm:rules}. The bounded radial test in the proof of Proposition~\ref{be:ties} gives matching lower bounds for rule~\msruleref{outer} in both distances, also for the vector by contraction.

{\msrevisioncolor For fixed $u\in\sph^{d-1}$ let $\nu_\pm=\Law(U_n(\pm u))\in\mathcal P(\R^d)$. Choosing $u$ with probability $q_n\in[0,1]$ and $-u$ otherwise, independently of the sample, gives $\Law(Y_n^Q)=q_n\nu_++(1-q_n)\nu_-$. Reflection interchanges $\nu_+$ and $\nu_-$, so}
$\Law(Y_n^Q)-\Law(-Y_n^Q)=(2{\msrevisioncolor q_n}-1)(\nu_+-\nu_-)$.
By the preceding upper bounds and the bounded projection test in the proof of Proposition~\ref{be:ties}, $\mathsf d(\nu_+,\nu_-)\asymp n^{-1/3}$. Homogeneity and \eqref{eq:selection-rates} thus give $\Delta_{n,\mathsf d}^Q\asymp n^{-2/3}+|2{\msrevisioncolor q_n}-1|n^{-1/3}$ for both distances. This includes ${\msrevisioncolor q_n}=1,1/2$ in Table~\ref{tab:equiv}. The condition $|{\msrevisioncolor q_n}-1/2|=O(n^{-1/3})$ holds for the example in Section~\ref{sec:rules}, although the probabilities on $\{-u,u\}$ differ.

\proofpart{W}
\section{Local approximation for two candidates}\label{sec:two-local}
Fix {$x\in\R^d\setminus\{0\}$} and $r_n=n^{-1/3}$ with $r_n|x|<1/2$. One local bound yields both \eqref{eq:two-local} and the correction for conditioning on sample size.

\subsection{One observation and cancellation of the third cumulant at first order}\label{sec:two-cumulant}
The score increment {$J=D(\oneb{r_n V^\top x>X}-\oneb{0>X})\in\{-1,0,1\}$} equals $D\sgn(X)$ on disagreement. Since $\E[D\mid V,X]=-X$ and $X$ is uniform on $[-1,1]$,
\[
 \PP(J=\pm1)=\tfrac14\E\int_0^{r_n|V^\top x|}(1\mp u)\dd u
 =\tfrac12(v_x r_n\mp b_x r_n^2),
\]
where {$v_x=\E|V^\top x|/2>0$ and $b_x=\E[(V^\top x)^2]/4=|x|^2/(4d)>0$}. Since $|J-\E J|\le2$, $\E|J-\E J|^3\le2\Var J$ with $\Var J=v_xr_n-b_x^2r_n^4$. The fixed-sample Berry--Esseen ratio is at most $2/\sqrt{n\Var J}=O_x(r_n)$.

Poisson thinning gives {$Y_{n,x}=r_n(K_+-K_-)\in r_n\Z$} with independent counts of means $n\PP(J=\pm1)$. Its log characteristic function is $n\E(e^{itr_nJ}-1)=-ib_xt-v_xt^2/2+O_{x,t}(r_n^2)$ by Taylor expansion through degree three. {For the third cumulant $\kappa_3(Z)=\E[(Z-\E Z)^3]$, $nr_n^3=1$} and $J^3=J$ give
\[
 \kappa_3(Y_{n,x})=\E J^3=-b_xr_n^2,\qquad
 \E|J|^3=v_xr_n,\qquad nr_n^4\E J^4=v_xr_n^2 .
\]

\subsection{A local bound for Poisson differences}\label{sec:poisson-local}
{For independent $K_\pm\sim\mathrm{Pois}(\lambda_\pm)$ in $\mathbb N_0$, $\lambda_\pm\ge0$, put $K=K_+-K_-\in\Z$}, $\lambda=\lambda_++\lambda_-\ge1$, $m=\lambda_+-\lambda_-$ and $\epsilon=\lambda^{-1}+|m|\lambda^{-3/2}$. With $k\in\Z$, $z=(k-m)/\sqrt\lambda$ and {$\phi:\R\to(0,\infty)$ the standard normal density},
\[
 (1+z^2)|\PP(K=k)-\lambda^{-1/2}\phi(z)|\le C\epsilon/\sqrt\lambda .
\]
{For $|t|\le\pi\sqrt\lambda$ and $u=t/\sqrt\lambda$}, the log characteristic function of $(K-m)/\sqrt\lambda$ is {$L(t)=\lambda(\cos u-1)+im(\sin u-u)\in\mathbb C$. Set $G(t)=-t^2/2\in\R$, using primes for $t$-derivatives.} Then $\Re L\le-ct^2$, $|L'|\le C|t|$, $|L''|\le C$ and $|(L-G)^{(j)}|\le C\epsilon(1+|t|)^4$ for $0\le j\le2$ by Taylor's formula. Thus $e^L-e^G=(L-G)\int_0^1 e^{G+s(L-G)}\dd s$ and its first two derivatives are bounded by $C\epsilon(1+|t|)^6e^{-ct^2}$. Invert on $[-\pi\sqrt\lambda,\pi\sqrt\lambda]$ for the lattice and on $\R$ for the Gaussian, both with factor $(2\pi\sqrt\lambda)^{-1}$. For $z^2$ integrate twice by parts. The products of $e^{-itz}$ with $e^L$ and with $(e^L)'$ match at the endpoints since $K-k\in\Z$. Gaussian tails are exponentially small.

{\msrevisioncolor For the Poisson masses $\pi_\lambda:\Z\to[0,1]$ defined before \eqref{eq:poisson50},} $\lambda_-=0$ gives uniform error $O(1/\lambda)$, hence adjacent differences $O(1/\lambda)$ since $\phi'$ is bounded. In a Poisson sample of mean $n$, fix a band of probability $p\le1/2$. By independence of the exterior count, conditioning on size $n$ reweights each $k$-point configuration in the band {\msrevisioncolor by the count ratio $R:\mathbb N_0\to[0,\infty)$ given by $R(k)=\pi_{n(1-p)}(n-k)/\pi_n(n)$.} Since $\pi_n(n)\asymp n^{-1/2}$, the local bound gives $\sup_{k\ge0}R(k)\le C$ and $\sup_{k\ge0}|R(k+1)-R(k)|\le C/\sqrt n$. For $d_0=k-np$ with $|d_0|\le\sqrt n$, Stirling's formula at $n$ and $n-k$ gives
\begin{equation}
 \log R(k)=-\tfrac12\log(1-p)-\frac{d_0^2}{2n(1-p)}
    +O\left(\frac{1+|d_0|}{n}+\frac{|d_0|^3}{n^2}\right). \label{eq:fixband}
\end{equation}
Indeed, expand $(1-u)\log(1-u)$ through order two at $u=d_0/[n(1-p)]$ and retain the prefactor up to relative error $O(|d_0|/n)$. In particular $R(k)\ge c$ in this range for large $n$.

\subsection{Summation and rounding}\label{sec:midpoint}
Take $\lambda=v_x/r_n^2$, $m=-b_x/r_n$, so $\epsilon=O_x(r_n^2)$. For the $N(-b_x,v_x)$ {density $g_x:\R\to(0,\infty)$},
$|\PP(Y_{n,x}=kr_n)-r_ng_x(kr_n)|\lesssim_x r_n^3/(1+(kr_n)^2)$.
Take $k=0$ for ties and sum over $k>0$ at cost $O_x(r_n^2)$ by integral comparison. The trapezoidal rule with $r=r_n$ gives
\[
 \left|r\sum_{k\ge1}g_x(kr)+\tfrac r2 g_x(0)-\int_0^\infty g_x(u)\dd u\right|
 \le (r^2/8)\|g_x''\|_1
\]
by twice integrating against $(u-kr)((k+1)r-u)/2$ on each interval. This gives \eqref{eq:two-local} and \eqref{eq:two-choice} {for fixed $x\ne0$, uniformly in the tie-breaking probability $q\in[0,1]$ of Section~\ref{sec:why-rate}.}

\end{document}